\documentclass[11pt]{amsart}
\usepackage[letterpaper,margin=1.09in,top=1.0in,bottom=1.0in]{geometry}
\usepackage{amsmath,amssymb,amsthm}
\usepackage{tikz}
\usetikzlibrary{arrows.meta}
\newcommand{\R}{\mathbb R}
\newcommand{\eps}{\varepsilon}
\newcommand{\TV}{\operatorname{TV}}
\newcommand{\M}{\mathcal M}
\newcommand{\flux}{\mathcal F}
\newcommand{\DF}{D\flux(\bar U)}
\newcommand{\DM}{DM_{\bar U}}
\usepackage[hidelinks]{hyperref}
\newtheorem{mainthm}{Theorem}[section]
\newtheorem{suppthm}[mainthm]{Supplementary Theorem}
\newtheorem{lemma}[mainthm]{Lemma}
\newtheorem{proposition}[mainthm]{Proposition}
\newtheorem{corollary}[mainthm]{Corollary}
\numberwithin{equation}{section}

\newcommand{\HH}{\mathcal H}
\newcommand{\one}{\mathbf 1}

\hypersetup{pdftitle={Gas Dynamics from the Boltzmann Equation}}

\title{Gas Dynamics from the Boltzmann Equation}
\date{}
 
\hypersetup{linktoc=all,bookmarksdepth=2}
\begin{document}

\author{Hongxu Chen}
\address{School of Mathematical Sciences, Shenzhen University, Shenzhen, Guangdong 518060, China}
\email{hongxuchen.math@gmail.com}
\author{Chanwoo Kim}
\address{Department of Mathematics, University of Wisconsin--Madison, Madison, WI 53717, USA}
\email{chanwookim.math@gmail.com; chanwoo.kim@wisc.edu}

\begin{abstract}
We derive the global small-BV entropy flow of the full compressible
Euler equations from the hard-sphere Boltzmann equation in one space
dimension, allowing discontinuous and nonequilibrium initial data near
a Maxwellian. Following Bianchini and Bressan's use of space and time
derivatives in wave decomposition, we develop a kinetic two-time
interaction theory yielding global uniform variation and stability
estimates. Direct comparison across Knudsen numbers constructs the
Euler semigroup with a convergence rate of $O(\eps^{1/4})$ after
subtraction of the initial relaxation layer. Under additional weighted
square integrability of the initial microscopic part, we identify the
limiting collision entropy production as the sum of the initial relative
entropy and the entropy generated at Euler shocks, with no residual
defect measure.
\end{abstract}

\maketitle
\setcounter{tocdepth}{1}
\tableofcontents
\setlength{\abovedisplayskip}{6pt plus 2pt minus 2pt}
\setlength{\belowdisplayskip}{6pt plus 2pt minus 2pt}

\section{Introduction}\label{sec:introduction}

The derivation of global small-BV solutions of the
compressible Euler equations from the Boltzmann equation
was explicitly posed as an open problem by Golse
in Section~12 of \cite{GolseHandbook} and on p.~714
of \cite{GolseECM}.\footnote{``small BV solutions in the 1D case,
`\`a la Glimm/Bressan'? major open problem''
(p.~23 of \cite{GolseECMSlides}).}
In Chapter~6 of \cite{SaintRaymondBook}, Saint-Raymond
highlighted the concentration of entropy dissipation
on shocks and discontinuities as a central challenge.\footnote{``The main challenge is of course to understand how
the entropy dissipation concentrates on shocks and
discontinuities'' (p.~163 of \cite{SaintRaymondBook}).}
In Remark~1.3 of \cite{VillaniB}, Villani, following a
suggestion of Cercignani, Illner and Pulvirenti,
discussed the role of Boltzmann's $H$-theorem in the
physical selection of weak Euler solutions in the
presence of shocks.\footnote{Villani describes this motivation as one
``qui rel\`eve encore de l'utopie tr\`es lointaine !''
(p.~374 of \cite{VillaniB}).}

 The present work answers these questions in the affirmative
within the one-dimensional small-BV regime.

\subsection{Kinetic selection of the physical Euler flow}

Conservation of mass, momentum and total energy does not
suffice to determine gas dynamics in the presence of shocks.
The physical evolution must also satisfy the entropy inequality
\[
 \partial_t(\rho\mathfrak s_{\rm ph})
 +\partial_x(\rho u\mathfrak s_{\rm ph})\ge0,
\]
where $\rho$, $u$ and $\mathfrak s_{\rm ph}$ are density, velocity
and specific thermodynamic entropy. Can this admissible evolution,
including the formation and interaction of shocks, be derived from
the Boltzmann equation?

We study a monatomic gas governed by the hard-sphere Boltzmann equation
\[
 \partial_t F^\eps+\xi_1\partial_x F^\eps
 =\eps^{-1}Q(F^\eps,F^\eps),\qquad x\in\R,\quad\xi\in\R^3,
\]
where $\eps$ is the Knudsen number and $Q$ is symmetric bilinear.
Write
\[
 \M F=\int_{\R^3}(1,\xi_1,\tfrac12|\xi|^2)^{\mathsf T}F\,d\xi,
 \qquad U=(\rho,m,E)^{\mathsf T},\qquad \M M_U=U.
\]
Here $m=\rho u$ and $E$ are momentum and total energy densities.
The Maxwellian $M_U$ has density $\rho$, velocity $u=m/\rho$ and
temperature $\theta=(2\rho E-m^2)/(3\rho^2)$.
The full Euler system is $U_t+\flux(U)_x=0$, with
$\flux(U)=\M(\xi_1M_U)$ (see \eqref{eqtn:Euler}). Its convex entropy is
$\eta(U)=\int M_U\log M_U\,d\xi=-\rho\mathfrak s_{\rm ph}$
in a suitable normalization, with flux $q(U)=u\eta(U)$.
The Boltzmann $H$-theorem gives, for positive regular solutions with integrable collision logarithmic terms,
\[
 \partial_t\int F^\eps\log F^\eps\,d\xi
 +\partial_x\int\xi_1 F^\eps\log F^\eps\,d\xi
 =-\eps^{-1}D_{\rm H}(F^\eps),
 \qquad D_{\rm H}(F)=-\int Q(F,F)\log F\,d\xi\ge0.
\]
At a Maxwellian the kinetic entropy density and flux reduce to
$(\eta,q)$.
In Remark~1.3 of \cite{VillaniB}, Villani, recalling a suggestion of
Cercignani, Illner and Pulvirenti, discusses the $H$-theorem as
a shock selection mechanism. For a general Cauchy evolution,
one must in addition control the waves and their interactions
and identify the resulting flow.

We carry out this program for data of small total variation near a global Maxwellian.
Fix a reference Maxwellian $\mu=M_{\bar U}$. Let
$\HH_\beta=L^2(e^{2\beta|\xi|^2}\mu^{-1}d\xi)$, $\HH=\HH_0$,
and fix $\varrho>0$ sufficiently small. For nonnegative data $F_0$,
even in each transverse velocity, we assume
\[
 \|F_0-\mu\|_{L^\infty_x\HH_{3\varrho/2}}
 +\TV_x(F_0;\HH_{3\varrho/2})\le\delta
\]
with $\delta$ sufficiently small but independent of $\eps$.
Here $\TV_x(F_0;\HH_\beta)$ is the total variation of $F_0$ as an
$\HH_\beta$-valued function of $x$. The data may have jumps, zeros
and distinct end states; neither local Maxwellian initial data nor
spatial integrability of $F_0-\mu$ is required.

In Theorem~\ref{kg80:main} we construct, for every $0<\eps\le1$, a global nonnegative mild
solution $G^\eps[F_0]$, unique among distributional solutions
with the same initial data and sufficiently small weighted amplitude.
In contrast to the initial BV norm, the variation of the kinetic
solution is measured at each velocity before taking the velocity
norm. Uniformly in $t$ and $\eps$, we have
\[
 \big\|\TV_x(G^\eps(t,\cdot,\xi))\big\|_{\HH_{3\varrho/2}}
 +\TV_x(\M G^\eps(t))
 \le C\TV_x(F_0;\HH_{3\varrho/2}).
\]
For initial differences in $L^1_x\HH_{3\varrho/2}$, uniform
Lipschitz stability holds with the spatial $L^1$ norm taken
before the $\HH_{5\varrho/4}$ velocity norm.

Let $U_0=\M F_0$ and let $K_0(\tau)=f_0(\tau)-M_{U_0}$,
where $f_0(0)=F_0$ and $\partial_\tau f_0=Q(f_0,f_0)$ at each $x$
(see \eqref{kg80:hom}).
In particular, $\M K_0=0$. We construct a Lipschitz Euler semigroup
$\mathcal K$ on an invariant small-BV domain directly from the kinetic flow
(Theorem~\ref{intro:flow}). Our main estimate \eqref{kg81:limit} compares the kinetic
solution with the limiting Maxwellian after subtracting $K_0$:
\[
\begin{aligned}
 &\|G^\eps[F_0](t)-K_0(t/\eps)-M_{\mathcal K_tU_0}\|_{L^1_x\HH}\\
 &\quad\le C\min\{t,t^{3/4}\eps^{1/4}\}\TV_x(U_0)
       + C\min\{t,\eps\}\TV_x(F_0;\HH_{3\varrho/2}),\qquad t\ge0.
\end{aligned}
\]
Since $\M K_0=0$, the moment error vanishes in $L^1_x$ uniformly on bounded
time intervals, even for a spatially nonintegrable layer.
The limit is Riemann-consistent and unique in the small-BV entropy class.
The limit selects the same Euler trajectory for all data in this
class with moments $U_0$.

With an additional weighted spatial $L^2$ assumption on the
initial microscopic part, Theorem~\ref{intro:production} also identifies the entire limiting
collision production measure: entropy gained in the initial
relaxation and entropy subsequently generated at Euler shocks.

\subsection{From prescribed waves to general Cauchy dynamics}

Nishida \cite{Nis} and Caflisch \cite{Caf} justified the
compressible Euler limit of the Boltzmann equation for analytic
or smooth flows; see also Guo, Jang and Jiang \cite{GJJ}.
The acoustic limit in optimal scaling was established in
\cite{GJJAcoustic} using refined compressible Euler estimates.
Deng, Hani and Ma \cite{DHM} derived compressible Euler flow
from hard-sphere particle dynamics through the Boltzmann
equation on intervals of Euler regularity.

In the incompressible regime, foundational results on
hydrodynamic limits were developed in
\cite{BGL1,BGL2,LionsMasmoudi,GolseSaintRaymond1,
GolseSaintRaymond2,LevermoreMasmoudi};
see also \cite{Guo2006} for quantitative diffusive expansions.
The incompressible Euler limit was studied in
\cite{SaintRaymond2003,SaintRaymond2009}. Boundary effects were addressed in \cite{BGP,EGKM,JK,KN},
and the ghost effect in non-isothermal stationary flows
was rigorously justified in \cite{EGMW1,EGMW2}.
Kinetic limits toward rough Euler flows were studied
in \cite{KL,BK2026,BCK2026}.

Using kinetic layers, Yu \cite{Yu} justified the limit
toward prescribed piecewise smooth Euler flows with shocks.
For Riemann data, Huang, Wang and Yang \cite{HWYfan} and
Huang, Wang, Wang and Yang \cite{HWWY} treated two rarefactions
and a contact, and a rarefaction, a contact and a shock,
respectively. Choe, Kang and Kim \cite{CKK} obtained space-time
$L^2$ convergence for small Riemann patterns with shocks and
suitably prepared data.

The elementary waves of a single Riemann fan are ordered by speed.
For general data, small total variation bounds total wave strength,
not the number or separation of waves. Shocks can form, and
interactions change strengths and generate waves that interact again. Glimm's potential \cite{p:Glimm} controls the cumulative
nonlinear interaction. Stability of individual prescribed waves does
not provide such a bound.

Bianchini and Bressan \cite{BB} constructed the small-BV
semigroup from identity viscosity,
$U_t+\flux(U)_x=\nu U_{xx}$, by obtaining uniform BV and
$L^1$ estimates through viscous wave decompositions.
Bianchini \cite{JX} developed a related theory for Jin--Xin
relaxation \cite{jin1995relaxation}. For barotropic Navier--Stokes, Chen, Kang and
Vasseur \cite{CKV} proved an inviscid limit using BV comparison
flows and weighted relative entropy with shifts.

Ha \cite{Ha} obtained BV-type and uniform $L^1$ estimates
via kinetic functionals near vacuum for small, smooth, rapidly
decaying data. Ha, Yang and Yun \cite{HYY} developed $L^2$ stability
near a global Maxwellian. In the present setting, a nonzero equilibrium background
and distinct end states are allowed, and a physical interval
$[0,T]$ covers $T/\eps$ units of collision time. We require
interaction estimates uniform in this duration without a prescribed
wave pattern or an intermediate fluid regularization.

\subsection{Two-time interactions and directional dissipation}

In the Boltzmann equation the stress and heat flux are not determined
by the conserved fields alone. To recover the three Euler wave
families, we express the kinetic currents through moment histories.
This introduces interactions at unequal times. We first reconstruct
the currents, then reduce their nonlinear commutators to alternating
tensors propagated from common times, and finally obtain a summable
bound on these tensors.

Our approach is motivated in part by the kinetic interaction
functionals of Ha \cite{Ha} and the interaction identities
of Golse and Perthame \cite{GP}, as well as the area
functionals and determinant estimates developed for viscous
and relaxation systems \cite{BB,JX}.
Bianchini--Bressan's theory already controls interactions at
different times: the proof of Lemma~7.3 of \cite{BB} bounds
derivative products uniformly in forward time and spatial
shifts for drift-diffusion equations under their separation
and smallness hypotheses. Their area and length functionals
control alternating products and changes of direction within
a family (Lemmas~8.1--8.2). Determinant evolution also appears
in the Jin--Xin theory (Section~6.3.1 of \cite{JX}).
The distinction here is not the use of determinants or two
times by itself, but their role in recovering and controlling
history-dependent kinetic currents.

In collision coordinates $(s,y)=(t/\eps,x/\eps)$ the equation
is $F_s+\xi_1F_y=Q(F,F)$. For regular $F$, both
\[
 a=F_y,\qquad d=-F_s=\xi_1a-Q(F,F)
\]
solve $L_Fg=0$, where $L_Fg=g_s+\xi_1g_y-2Q(F,g)$.
Conservation gives $\M d=\M(\xi_1a)$ and
$\partial_s\M a+\partial_y\M d=0$.
The transport operator is independent of $F$; variation of
the collision term $2Q(F,g)$ in a direction $f$ produces
$2Q(f,g)$ without spatial derivatives.

To recover the currents, we add damping $\kappa\mathbf P$ to $L_F$,
where $\DM$ is the derivative of the Maxwellian map at $\bar U$
and $\mathbf P=\DM\M$ is the equilibrium projection.
For a moment field $V$, define the causal lift
\[
 (L_F+\kappa\mathbf P)T_\kappa V=\kappa\DM V,
 \qquad (T_\kappa V)(0)=0.
\]
The effective operator on moment histories is
$\mathcal A_\kappa=\DF+\flux_\perp T_\kappa$,
where $\DF$ is the Euler flux Jacobian at $\bar U$ and
$\flux_\perp g=\M(\xi_1(\mathbf I-\mathbf P)g)$; see \eqref{flux-split}.
The current is then $-U_s=\mathcal A_\kappa U_y+\flux_\perp E_\kappa a(0)$
by \eqref{eq:retardedflux}, where $E_\kappa$ is the damped homogeneous
evolution. For small $\kappa$ and sufficiently small coefficient perturbations,
$\mathcal A_\kappa$ has three causal Riesz
projections $\Pi_i$ associated with the reference Euler speeds
(Proposition~\ref{prop-projections}).
The following identity explains why the interaction estimate must
retain cancellation. For $T_{\kappa,z}=T_\kappa(z-\mathcal A_\kappa)^{-1}$
on the projection contours $\Gamma_i$, the lifted divergence satisfies
\[
 \mathcal L_z(\partial_sT_{\kappa,z}\M a+\partial_yT_{\kappa,z}\M d)
 =2Q(a,T_{\kappa,z}\M d)-2Q(d,T_{\kappa,z}\M a),
\]
where $\mathcal L_z$ is defined in \eqref{eq-contour}.
For a translating profile $F(s,y,\xi)=A(y-\sigma s,\xi)$,
$d=\sigma a$ and the interior source vanishes despite a persistent
gradient. The initial value of the lifted divergence need not vanish and is treated separately
by \eqref{new:pulse}.

Since $T_\kappa$ and the causal resolvent act on moment histories,
the two factors in the commutator can occur at different times.
We therefore estimate the alternating
tensor with independent times and positions,
\[
 \M a(s,y)\otimes\M d(s',y')
 -\M d(s,y)\otimes\M a(s',y').
\]
To estimate this tensor over a long time interval, we divide
collision time into steps of a fixed, sufficiently large integer
length $h$, with sampling times $t_n=nh$. The large step also permits
a diffusive approximation between successive samples.
Both derivative columns propagate by the same linearized kinetic
equation. Let $E_0(s,r)$ be its homogeneous propagator and take
$r=h\lfloor\min(s,s')/h\rfloor$, the last common sampling time
before or at the earlier of $s,s'$. Then
\[
\begin{aligned}
 &a(s)\otimes d(s')-d(s)\otimes a(s')\\
 &\quad=(E_0(s,r)\otimes E_0(s',r))
          (a(r)\otimes d(r)-d(r)\otimes a(r)).
\end{aligned}
\]
The right-hand tensor contains both columns at the same time $r$,
so proportionality of those columns is preserved even when $s\ne s'$.
Exponential history weights compensate for the growth of the
propagators over the intervening times. For forced columns, the
additional Duhamel terms are estimated by the size of the sources
and jumps. Proposition~\ref{kg31:sample} thus bounds the integrated
two-time moment interactions by a spatially weighted sum of the
sampled kinetic tensors and these input terms. It remains to
bound the sum independently of the number of steps.

To sum the interactions over arbitrarily many samples, we
use hard-sphere microscopic coercivity, spectral decay away
from low frequencies, and the diffusive slow modes at a
Maxwellian \cite{EP}.
For a slow branch of the Fourier generator with eigenvalue
$-\mathrm i k\lambda_i(k)$ and projection $\mathbf P_i(k)$,
collision invariance yields
\[
 \M((\xi_1-\lambda_i)\mathbf P_i(k))
 = (\lambda_i(k)-\lambda_i)\M\mathbf P_i(k),
 \qquad
 \lambda_i(k)=\lambda_i-\mathrm i\mathfrak D_i k+O(k^2),
 \quad\mathfrak D_i>0.
\]
Here $\lambda_i$ is the reference characteristic speed and
$\mathfrak D_i$ the diffusivity of the $i$th mode. The current in
the moving frame vanishes to first order at $k=0$. In coordinates
scaled by $\sqrt h$, this gives heat approximations for the
projected amplitude and the moving current multiplied by $\sqrt h$.

The approximation must be iterated without a fixed multiplicative
loss at each step. In every unit testing direction the projected error
is bounded by a small multiple of the exponentially weighted past
mass in that direction, plus a nonnegative remainder independent
of the testing direction. These remainders are controlled by the
initial and forcing costs and the interaction terms. The directional
dissipation estimate in Theorem~\ref{thm:directional} uses the
following cancellation. Let $u_n(X)$ denote the vector of sampled
amplitude and current components, not the fluid velocity, and write
$u_n=|u_n|\sigma_n$, with $\sigma_n$ a unit direction chosen
arbitrarily where $u_n=0$. For any unit testing direction $e$,
\[
 |u_n|-e\cdot u_n
 =\tfrac12|u_n|\,|\sigma_n-e|^2.
\]
In an exact heat step, testing the transported vector against the
output direction $e=\sigma_{n+1}(X)$ expresses the loss of its
$L^1$ norm as the integral of this quadratic difference against the
heat kernel (see \eqref{def-dissipation}). Testing the flux error
against a smoothed direction allows it to be absorbed by this loss
and a decaying history term.

The sampled pairs must also be summed near the spatial diagonal.
Different families drift relative to one another, so their cumulative
overlap is controlled by a moving interaction weight. Within one
family the leading antisymmetric component is odd under interchange
of the two positions. The common part of two Gaussian kernels
centered at reflected points therefore cancels, controlling repeated
overlap near the fixed diagonal (Theorem~\ref{thm-occupation}).

To state the resulting estimate, use the cell norms
$|f|_j=\sum_{k\in\mathbb Z}\|f\|_{H^j((k,k+1);\HH)}$, with the
Euclidean norm for moment fields (weak derivatives are taken before
restriction to cells). For regular initial data $F^{\rm in}$ set
\[
 \begin{aligned}
 \mathfrak v(F^{\rm in})&=|\partial_y\M F^{\rm in}|_1
 +|e^{3\varrho|\xi|^2/2}(F^{\rm in}-M_{\M F^{\rm in}})|_2,\\
 \mathfrak n(F^{\rm in})&=\|\M F^{\rm in}-\bar U\|_\infty
 +\mathfrak v(F^{\rm in}),\qquad
 D_*=D_*(F^{\rm in})=|a(0)|_1+|d(0)|_1.
 \end{aligned}
\]
For sufficiently small $\mathfrak n(F^{\rm in})$, the sampled
tensors and two-time interactions have a total cost $O(D_*^2)$
by \eqref{new:intrinsicest}, uniformly over the collision-time horizon. In particular,
with $a\wedge d=a\otimes d-d\otimes a$ in two independent
velocities,
\[
 \int_0^\infty\!\int_\R\|a\wedge d\|_{\HH^{\otimes2}}\,dy\,ds
 \le C |a(0)|_1\inf_{\sigma\in\R}|d(0)-\sigma a(0)|_1.
\]
The bound is \eqref{new:globalarea} in collision coordinates.
Mixed estimates with a perturbation yield linearized stability.
We construct decreasing functionals of the projected histories
and a translation-invariant potential depending only on the
current regular profile. The potential $\Phi_\delta$ in part~(ii) of Theorem~\ref{intro:kinetic}
vanishes precisely on traveling profiles
(including constant equilibria) and decreases strictly along
evolution from any other sufficiently small regular state.
It measures wave interactions rather than physical entropy production.

\subsection{Direct comparison and construction of the Euler semigroup}

Rather than extract subsequences of the moments, we use the
interaction estimates to compare kinetic solutions at different
Knudsen numbers. The aim is to obtain an integrable bound on the
sensitivity to the Knudsen number, so that the solutions form a
Cauchy family.
Fix initial data in physical coordinates in the regularity class
of Theorem~\ref{c33:main} and differentiate the solution
with respect to $-\log\eps$ at fixed $(t,x)$. In the collision
coordinates of the reference solution the derivative $w$ satisfies
\[
 L_F w=Q(F,F),\quad w(0)=0,
 \qquad L_F(ya-sd)=\xi_1a-d=Q(F,F).
\]
Hence $w-(ya-sd)$ solves the homogeneous equation with initial
value $-ya(0)$. This initial value need not be integrable: small BV
imposes no first spatial moment.

Instead of estimating the dilation itself in $L^1$, we estimate
centered pairs, whose spatial weight is a relative displacement.
For a translating profile, at equal times the alternating tensor of $a$
and $ya-sd$ equals $(y_2-y_1)a_1\otimes a_2$, with subscripts
denoting the two slots. We subtract the symmetric product
times the relative displacement clipped to $[-2L,2L]$, with
$L$ a length parameter. This cancels the translating contribution
on $|y_2-y_1|\le 2L$ (see \eqref{c33:pair}). A relative transport
estimate bounds the weighted
squared drift over $N$ sampling steps by $C(R+N/R)D_a^2$
at test length $R$, where $D_a=|a(0)|_1$ (see \eqref{c33:square}).
Cauchy--Schwarz bounds the corresponding first-power drift cost
by $C\sqrt{N(R+N/R)}D_a^2$. Choosing the test length $R\asymp\sqrt N$
gives a bound of order $N^{3/4}D_a^2$ for this cost.
The centered-pair estimate and the forced-column bounds then yield,
for a collision-time horizon $S$,
\[
 \sup_{0\le s\le S}\|w(s)\|_{L^1_y\HH}
 \le CD_*\min\{S,S^{3/4}\}.
\]
In physical coordinates the gain is
$\eps(T/\eps)^{3/4}=T^{3/4}\eps^{1/4}$.
The fourth-root rate and sharper rates are known for identity
viscosity \cite{BY,BHWY}; we make no claim of optimality.
The gain here comes from relative kinetic displacement
(see \eqref{c33:derivative}).

Let $F^\eps_\ell[U_0]$ start from $M_{\phi_\ell*U_0}$,
where $\phi_\ell$ is a spatial mollifier of width $\ell$.
For $0<\eps_1<\eps_2\le1$ and $\ell\ge\ell_0\eps_2$ with
fixed $\ell_0>0$, integration in $d\eps/\eps$ gives, by \eqref{c33:rate},
\[
 \sup_{0\le t\le T}\|F^{\eps_2}_\ell(t)-F^{\eps_1}_\ell(t)\|_{L^1_x\HH}
 \le CT^{3/4}\TV_x(U_0)(\eps_2^{1/4}-\eps_1^{1/4}).
\]
By \eqref{kg37:joint}, stability with respect to $\ell$ costs an additional
$C|\ell_2-\ell_1|\TV_x(U_0)$.
The increments $\M F^\eps_\ell-U_0$ converge in $C([0,T];L^1_x)$
as $\eps,\ell\to0$ with $\ell\ge\ell_0\eps$.
Relaxation and the conservation and entropy balances identify
the limit as the Maxwellian of an Euler entropy solution.
To prove the semigroup law, we must allow a restart from a state
that need not be a local Maxwellian. For
regular solutions with sufficiently small $\mathfrak n(F^{\rm in})$,
comparison with the Maxwellian preparation of the current moments
costs at most $C\eps\mathfrak v(F^{\rm in})$ in $L^1_x\HH_{3\varrho/2}$,
uniformly in restart and elapsed times (see \eqref{kg37:reset}). This gives
$\mathcal K_t\mathcal K_sU_0=\mathcal K_{t+s}U_0$.

To treat the original, possibly discontinuous initial data $F_0$
rather than their regularization, one must account for jumps transported along
$x=x_0+t\xi_1$. For a genuine jump and fixed $t,\eps>0$,
increments over a spatial displacement $\zeta$, after subtraction
of the homogeneous layer, have order $|\zeta|^{1/2}$ in $L^1_x\HH$
as $\zeta\to0$
by \eqref{kg82:joint}. Thus the solution is not locally BV as an
$\HH$-valued function of $x$, although the fixed-velocity variation
remains bounded as in \eqref{kg81:bv}.

To retain this weaker variation bound, we separate the rough part
of the solution from the regular part. In collision coordinates let
$K_\mu$ denote the linearized collision integral, $\mathcal T$ the
damped transport Duhamel operator, and $P$ a smoothing operator
in position and velocity, distinct from the equilibrium projection
$\mathbf P$. The rough remainder $R$ satisfies an integral
equation whose linear term is $\mathcal T(K_\mu-P)$.
Iterating Duhamel once more and changing the intermediate velocity
to a spatial displacement let the spatial differences fall on
the kernel, rather than on the rough input (cf. \cite{Guo,LYGreen}).
With a suitable choice of $P$, the square of
$\mathcal T(K_\mu-P)$ has norm less than one in the fixed-velocity
variation space. This yields a bounded causal inverse of
$I-\mathcal T(K_\mu-P)$ (Lemma~\ref{kg81:split}).
The smoothed rough remainder $PR$ then enters
the regular equation as a decaying source, whose response is
controlled by the regular kinetic stability estimates. This gives
\[
 \sup_{t\ge0}
 \|G^\eps[F_0](t)-K_0(t/\eps)-F^\eps_\eps[U_0](t)\|_{L^1_x\HH_{3\varrho/2}}
 \le C\eps\TV_x(F_0;\HH_{3\varrho/2}).
\]
In \eqref{kg81:comparison}, smoothing at length $\eps$ is used only for the
comparison solution. Combined with the joint limit, this yields
\eqref{kg81:limit} and the restart bound for the
original data.

No Euler existence or uniqueness theorem is used in constructing
$\mathcal K$. We subsequently establish Riemann consistency and
a local $L^1$ comparison on shrinking spatial intervals for
small-BV solutions satisfying the physical entropy inequality,
adapting the arguments of \cite{BB,BG,BDL}
(Theorem~\ref{kg100a:unique}).
Agreement with the classical vanishing-viscosity semigroup
then follows (Corollary~\ref{kg100b:visc}).

\subsection{The kinetic origin of irreversible entropy production}

Initial and shock layers occur in relaxation theory \cite{CLL}
and in Boltzmann limits \cite{UA,YuLayer}. Convergence to local equilibrium does not force the scaled
collision production $\eps^{-1}D_{\rm H}$ to vanish.
We identify the limiting measure for the entire interacting flow.

Write $U(t)=\mathcal K_tU_0$, $g_0=F_0-M_{U_0}$ and assume
in addition $g_0\in L^2_x\HH_{3\varrho/2}$, with no smallness
condition on this norm. Let $\mathcal P=-\partial_t\eta(U)-\partial_x q(U)$
on positive times, extended by zero at time zero. Then, for
every $T>0$, on $[0,T]\times\R$,
\[
 \eps^{-1}D_{\rm H}(G^\eps)\,dx\,dt
 \rightharpoonup \mathcal H_0(x)\,dx\,\delta_0(dt)+\mathcal P,
 \qquad
 \mathcal H_0(x)=\int_{\R^3}F_0\log\frac{F_0}{M_{U_0}}\,d\xi ,
\]
as finite measures against all bounded continuous tests (including
$1$), with $0\log0=0$; see \eqref{i:lead}. The entropy identity
remains valid when $F_0$ vanishes on some sets, using the nonnegative
production defined in \eqref{i:prod} and Lemma~\ref{i:H}.

The homogeneous $H$-theorem and conservation at each $x$
give $\int_0^\infty D_{\rm H}(f_0(\tau,x))\,d\tau=\mathcal H_0(x)$.
The initial atom is entropy gained at fixed conserved fields.
Even for a constant Euler state its mass can be positive; a
local Maxwellian initial distribution has none, even with jumps. If $g_0$ is
also in $L^1_x\HH_{3\varrho/2}$, the production up to $t=\eps S$
converges to
$\int_\R\int_0^S D_{\rm H}(f_0(\tau,x))\,d\tau\,dx$.

Write $\pi=\rho\theta$ for the pressure. For a.e.\ $t>0$ the nonzero pressure
jumps of $U(t)$ form the set $J_{\rm sh}(t)$ of compressive acoustic shocks.
At a shock of speed $\sigma$, write
$j=\rho^\pm(u^\pm-\sigma)$ for the mass flux and
$R=\pi_{\rm out}/\pi_{\rm in}>1$ for the downstream-to-upstream
pressure ratio. The BV chain rule and the monatomic
Rankine--Hugoniot relations give
\[
 d\mathcal P(t,x)=dt\sum_{y\in J_{\rm sh}(t)}
 |j(t,y)|\mathfrak d(R(t,y))\,\delta_y(dx),
 \qquad
 \mathfrak d(R)=\tfrac32\log R-\tfrac52\log\frac{4R+1}{R+4}.
\]
For the pressure ratio $R$, the function $\mathfrak d(R)$ gives the specific entropy gain. The classical cubic law takes the form $\mathfrak d(R)=\tfrac{16}{25}z^3+O(z^5)$,
where $z=|[\pi]|/(\pi^++\pi^-)$. In particular,
\[
 \mathcal P([s,t]\times\R)
 \asymp\int_s^t\sum_{y\in J_{\rm sh}(r)}|[\pi](r,y)|^3\,dr
 \le C(t-s)\TV_x(U_0)^3.
\]
Contacts may carry entropy jumps but have zero mass flux
in the moving frame: no mass crosses a contact. Neither contacts nor the diffuse
derivative produce entropy in the limit, and the time marginal
of $\mathcal P$ has no atoms, even at interaction times.
Let $Y(t,x)$ be the mass coordinate, defined by $Y_x=\rho$,
$Y_t=-m$ and $Y(0,0)=0$. Its inverse in space $X(t,y)$ traces the
motion of a fixed mass label $y$. Along almost every such path
the gain in specific entropy is a sum of shock increments, with
no continuous part
(Theorem~\ref{m:paths}).

Local weak convergence alone would not rule out loss of
production at spatial infinity. Let $M_-=M_{U_0(-\infty)}$,
$h_M(v)=v\log(v/M)-v+M$ and set
\[
 (\Delta\mathcal E,\Delta\mathcal J)=\int_{\R^3}(1,\xi_1)
 [h_{M_-}(G^\eps)-h_{M_-}(M_U)]\,d\xi.
\]
Subtracting the relative entropy balances gives
$\Delta\mathcal E(0)=\mathcal H_0$ and
$\partial_t\Delta\mathcal E+\partial_x\Delta\mathcal J=-\eps^{-1}D_{\rm H}(G^\eps)+\mathcal P$.
The layer current is in $L^2_x$ and the remaining flux
difference in $L^1_x$. Spatial cutoffs with gradients tending
to zero in both $L^2_x$ and $L^\infty_x$ permit integration over
the line. The signed
difference between the kinetic total mass and the two limiting
masses equals $-\int_\R\Delta\mathcal E(T,x)\,dx$ and
its absolute value is bounded, with $\omega_T(\eps)$ as in
\eqref{n:rate}, by
\[
 C\omega_T(\eps)\TV_x(F_0;\HH_{3\varrho/2})^2
 +Ce^{-cT/\eps}\|g_0\|_{L^2_x\HH_{3\varrho/2}}^2 .
\]
For exact local Maxwellian data we also obtain an $O(\eps^{1/4})$
error against bounded Lipschitz tests uniformly on time
subintervals of a fixed strip.

The initial atom depends on the molecular distribution, whereas
the positive-time production is determined by the selected Euler
flow. No additional defect measure appears, even when shocks form
and interact.

\section{Main Results}\label{sec:main}
\subsection{The Boltzmann equation and the Euler system}
For $t>0$, $x\in\R$ and $\xi\in\R^3$ we consider
\begin{equation}\label{eq:boltzmann}
 \partial_t F^\eps+\xi_1\partial_x F^\eps
    =\eps^{-1}Q(F^\eps,F^\eps),
\end{equation}
with the symmetric hard-sphere collision operator
\begin{equation}\label{eqtn-hard-spheres}
 Q(F,G)(\xi)=\frac{c_*}{2}\int_{\R^3\times\mathbb S^2}
 |(\xi-\xi_*)\cdot n|\big(F'G_*'+G'F_*'-FG_*-GF_*\big)\,d\xi_*\,dn .
\end{equation}
Here $c_*>0$, $dn$ is surface measure, and primes and subscripts
denote evaluation at the velocities
$\xi'=\xi-((\xi-\xi_*)\cdot n)n$, $\xi_*'=\xi_*+((\xi-\xi_*)\cdot n)n$
and $\xi_*$. Write $Q=Q^+-Q^-$, where $Q^+$ contains the two primed
products and
\[
 Q^-(F,G)=\tfrac12(\nu_G F+\nu_F G),\qquad
 \nu_F(\xi)=2\pi c_*\int_{\R^3}|\xi-\xi_*|F(\xi_*)\,d\xi_* .
\]
All kinetic data are real and even in $\xi_2$ and in $\xi_3$.
The conserved fields are
\begin{equation}\label{eq_moments}
 U=\M F=\int_{\R^3}\big(1,\xi_1,\tfrac12|\xi|^2\big)^{\mathsf T}
          F(\xi)\,d\xi=(\rho,m,E)^{\mathsf T}.
\end{equation}
Collisions conserve them: $\M Q(F,G)=0$ for $F,G\in L^1((1+|\xi|^3)\,d\xi)$.
For $\rho>0$ and $2\rho E>m^2$, set $u=m/\rho$ and
$\theta=(2\rho E-m^2)/(3\rho^2)$. With $e_1=(1,0,0)$, the Maxwellian
\begin{equation}\label{Maxwellian}
 M_U(\xi)=\frac{\rho}{(2\pi\theta)^{3/2}}
 \exp\!\left(-\frac{|\xi-ue_1|^2}{2\theta}\right)
\end{equation}
satisfies $\M M_U=U$. Bars denote values at a fixed state $\bar U$;
thus $\mu=M_{\bar U}$ is the reference Maxwellian and
$\bar c=\sqrt{5\bar\theta/3}$ is the reference sound speed.
The full Euler system of a monatomic gas is
\begin{equation}\label{eqtn:Euler}
 \partial_t U+\partial_x\flux(U)=0,\qquad
 \flux(U)=\M(\xi_1M_U)
     =\big(m,mu+\rho\theta,(E+\rho\theta)u\big)^{\mathsf T}.
\end{equation}
Near $\bar U$ we use the uniformly convex entropy
$\eta(U)=\int M_U\log M_U\,d\xi$ with flux $q(U)=u\eta(U)$.
An Euler entropy solution satisfies \eqref{eqtn:Euler} and
$\partial_t\eta(U)+\partial_xq(U)\le0$ in distributions.
A mild solution is a nonnegative measurable function $F^\eps$ such
that, at each time $t$ of its interval of existence and for a.e.\
$(x,\xi)$, the integral in \eqref{eq:mild} is finite and
\begin{equation}\label{eq:mild}
 F^\eps(t,x,\xi)=F^\eps(0,x-t\xi_1,\xi)
  +\frac1\eps\int_0^tQ(F^\eps,F^\eps)(s,x-(t-s)\xi_1,\xi)\,ds .
\end{equation}
Write $U^\eps=\M F^\eps$. For a state field $U_0$ set
\begin{equation}\label{size-data}
 D_0(U_0)=\|U_0-\bar U\|_{L^\infty(\R)}+\TV_x(U_0).
\end{equation}
Here $\TV_x$ is the total variation in the sense of distributions,
with values in the indicated Banach space. Put
\begin{equation}\label{def-HV}
 \HH=L^2(\mu^{-1}d\xi),\qquad
 \langle\xi\rangle=(1+|\xi|^2)^{1/2}.
\end{equation}
For $\beta\ge0$ let $\HH_\beta=L^2(e^{2\beta|\xi|^2}\mu^{-1}d\xi)$. Fix
$\varrho>0$ sufficiently small.
Fix a nonnegative $\phi\in C_c^\infty(\R)$ with
$\operatorname{supp}\phi\subset[-1,1]$ and $\int\phi=1$.
For $\ell>0$ the prepared trace of $U_0$ is
\begin{equation}\label{eq-preparation}
 F^\eps(0,x,\xi)=M_{(\phi_\ell*U_0)(x)}(\xi),\qquad
 \phi_\ell(x)=\ell^{-1}\phi(x/\ell),
\end{equation}
and $F^\eps_\ell[U_0]$ denotes the solution of \eqref{eq:boltzmann}
with this trace given by Supplementary Theorem~\ref{thm.main}.

We take $0<\eps\le1$. The end states of the data may differ.
Smallness thresholds and constants may depend on $\bar U$, $c_*$,
$\varrho$, $\phi$, the velocity weights and further parameters where
stated. Unless stated otherwise, they are independent of the data,
$\eps$ and time. The data are taken small enough for all stated
conclusions.

\subsection{The kinetic Cauchy problem}
For a datum $F_0$ write $U_0=\M F_0$ and $g_0=F_0-M_{U_0}$.
Let $F_0^0=F_0$ and $F_0^\ell=\phi_\ell*F_0$ for $\ell>0$.
For $\ell\ge0$, the homogeneous relaxation of $F_0^\ell$ at each
position and its microscopic part are
\begin{equation}\label{kg80:hom}
 \partial_s f_\ell=Q(f_\ell,f_\ell),\qquad f_\ell(0)=F_0^\ell,\qquad
 K_\ell=f_\ell-M_{\M F_0^\ell}.
\end{equation}

\begin{mainthm}[Global kinetic evolution]\label{kg80:main}
Let $F_0\ge0$ satisfy
\begin{equation}\label{kg80:data}
 \|F_0-\mu\|_{L^\infty_x\HH_{3\varrho/2}}+\TV_x(F_0;\HH_{3\varrho/2})\le\delta .
\end{equation}
\noindent\textup{(i) Existence and uniqueness.}
For sufficiently small $\delta$ and every $0<\eps\le1$,
\eqref{eq:boltzmann} with
\begin{equation}\label{kg80:trace}
 G^\eps(0,x,\xi)=F_0(x,\xi)
\end{equation}
has a global nonnegative mild solution with
$\|G^\eps-\mu\|_{L^\infty_{t,x}\HH_{3\varrho/2}}\le C\delta$. It is unique among
distributional solutions with the trace \eqref{kg80:trace} and
sufficiently small $\|G^\eps-\mu\|_{L^\infty_{t,x}\HH_{3\varrho/2}}$.
For every $\ell\ge0$ and a.e.\ $x$, the solution of \eqref{kg80:hom}
is nonnegative, $\M K_\ell=0$ and
\begin{equation}\label{kg80:decay}
 \|K_\ell(s,x)\|_{\HH_{3\varrho/2}}\le Ce^{-cs}\|F_0^\ell(x)-M_{\M F_0^\ell(x)}\|_{\HH_{3\varrho/2}}.
\end{equation}

\noindent\textup{(ii) Uniform variation and relaxation.}
For $t,t'\ge0$,
\begin{align}
 \big\|\TV_x(G^\eps(t,\cdot,\xi))\big\|_{\HH_{3\varrho/2}}
 +\TV_x(\M G^\eps(t))&\le C\TV_x(F_0;\HH_{3\varrho/2}),\label{kg81:bv}\\
 \|\M G^\eps(t)-\M G^\eps(t')\|_1&\le C|t-t'|\TV_x(F_0;\HH_{3\varrho/2}).
 \label{kg81:time} \\
 \|G^\varepsilon(t)-K_0(t/\varepsilon)
-M_{\mathcal M G^\varepsilon(t)}\|_{L^1_x\mathcal H}
& \leq C\min\{t,\varepsilon\}
\operatorname{TV}_x(F_0;\mathcal H_{3\varrho/2}). \label{relaxtion}
\end{align}
In the first term of \eqref{kg81:bv} the variation is taken at fixed
velocity, and then the $\HH_{3\varrho/2}$ norm in $\xi$.

\noindent\textup{(iii) Stability.}
Let $\widetilde G^\eps$ be the solution from a second datum
$\widetilde F_0$ satisfying the same hypotheses, with
$F_0-\widetilde F_0\in L^1_x\HH_{3\varrho/2}$. For $t\ge0$,
\[
 \left\|\int_\R |G^\eps(t)-\widetilde G^\eps(t)|\,dx
                  \right\|_{\HH_{5\varrho/4}}
 \le C\|F_0-\widetilde F_0\|_{L^1_x\HH_{3\varrho/2}},
\]
and hence
$\sup_{t\ge0}\|\M(G^\eps(t)-\widetilde G^\eps(t))\|_1
\le C\|F_0-\widetilde F_0\|_{L^1_x\HH_{3\varrho/2}}$. In $L^1_x\HH$,
\[
\begin{aligned}
 \|G^\eps(t)-\widetilde G^\eps(t)\|_{L^1_x\HH}
 &\le C\|F_0-\widetilde F_0\|_{L^1_x\HH_{3\varrho/2}}
 +C e^{-ct/\eps}\sqrt{\min\{t,\eps\}
                  \|F_0-\widetilde F_0\|_{L^1_x\HH_{3\varrho/2}}}\\
 &\quad\times
 \big(\TV_x(F_0;\HH_{3\varrho/2})+\TV_x(\widetilde F_0;\HH_{3\varrho/2})\big)^{1/2}.
\end{aligned}
\]
For every fixed $\eps,t>0$ the exponent $1/2$ of the initial
difference in the second term is sharp.

\noindent\textup{(iv) Increments and kinetic jumps.}
For $t,\tau\ge0$, $\zeta\in\R$ and $h=|\zeta|+\tau$,
\begin{equation}\label{kg82:joint}
\begin{aligned}
 &\big\|(G^\eps(t+\tau)-K_0((t+\tau)/\eps))(\cdot+\zeta)
         -(G^\eps(t)-K_0(t/\eps))\big\|_{L^1_x\HH}\\
 &\qquad\le C\big(h+e^{-ct/\eps}\sqrt{h\min\{t,\eps\}}\big)
        \TV_x(F_0;\HH_{3\varrho/2}).
\end{aligned}
\end{equation}
If $F_0(x_0+)\ne F_0(x_0-)$ in $\HH_{3\varrho/2}$ for some $x_0$, then for
each fixed $\eps,t>0$ the left side of \eqref{kg82:joint} is
comparable to $\sqrt h$ as $h\downarrow0$, uniformly in the direction
of $(\zeta,\tau)$. In particular, $G^\eps(t)\notin BV_{\rm loc}(\R;\HH)$.
\end{mainthm}

Parts \textup{(i)}, \textup{(ii)} and \eqref{kg82:joint} are proved
in Section~\ref{n:layersec}, and part \textup{(iii)} is
Theorem~\ref{kg83:stab}. The lower bound in \textup{(iv)} is
Proposition~\ref{kg82:persist}. In physical coordinates,
\eqref{kg82:atom} locates the jump at $x_0+t\xi_1$. On a bounded
interval the lower bound holds also for $G^\eps$ itself, without
subtraction of $K_0$.

\subsection{The Euler semigroup and the hydrodynamic limit}\label{intro:euler}
Write $G^\eps[F_0]$ for the solution of Theorem~\ref{kg80:main}.
For $\delta>0$ put $\Lambda_\delta=|\bar u|+\bar c+C\delta$, with
$C$ fixed sufficiently large. For an open interval $I$ and $t\ge0$ let
$I(t)=\{x\in I:\operatorname{dist}(x,\R\setminus I)>\Lambda_\delta t\}$,
with $I(t)=\R$ if $I=\R$.

\begin{mainthm}[The Euler semigroup and the quantitative hydrodynamic limit]\label{intro:flow} \ 

\noindent\textup{(i) Construction.} For sufficiently small $D_0(U_0)$ and
every $T>0$, the limit
\begin{equation}\label{intro:rawflow}
 \mathcal K_t U_0-U_0 :
 =\lim_{\eps\downarrow0}\big(\M G^\eps[M_{U_0}](t)-U_0\big)
 \quad\text{in } C([0,T];L^1(\R))
\end{equation}
exists. The trajectory $\mathcal K_tU_0$ is an Euler entropy
solution with trace $U_0$, and for $s,t\ge0$,
\[
 D_0(\mathcal K_tU_0)\le C D_0(U_0),\qquad
 \TV_x(\mathcal K_tU_0)\le C\TV_x(U_0),\qquad
 \|\mathcal K_tU_0-\mathcal K_sU_0\|_1
 \le C|t-s|\TV_x(U_0).
\]
Moreover $\mathcal K_t(\mathcal K_sU_0)=\mathcal K_{t+s}U_0$, and if
$D_0(\widetilde U_0)$ is also sufficiently small and
$U_0-\widetilde U_0\in L^1$, then
\[
 \sup_{t\ge0}\|\mathcal K_tU_0-\mathcal K_t\widetilde U_0\|_1
 \le C\|U_0-\widetilde U_0\|_1.
\]
Thus $\mathcal K$ is a Lipschitz semigroup, for the $L^1$ distance on
each class of data at finite distance, on an invariant domain that is
closed in $L^1_{\rm loc}$ and contains all sufficiently small data.
It fixes constants, commutes with translations and satisfies
$\mathcal K_t[U_0(\lambda\,\cdot)]=(\mathcal K_{\lambda t}U_0)(\lambda\,\cdot)$
for $\lambda>0$.

\noindent\textup{(ii) Finite propagation and uniqueness.}
Let $\delta$ be sufficiently small. If
$D_0(U_0),D_0(\widetilde U_0)\le\delta$, then for every open interval
$I$ and $t\ge0$,
\[
 \|\mathcal K_tU_0-\mathcal K_t\widetilde U_0\|_{L^1(I(t))}
 \le C\|U_0-\widetilde U_0\|_{L^1(I)}.
\]
Every speed with this property on this ball is at least
$|\bar u|+\bar c+c\delta$, with $c>0$ independent of $\delta$.
The trajectory from a single Riemann step is the ordered fan of Lax
shocks, centered rarefactions and a contact, with waves of zero
strength omitted. Let $U,V$ solve \eqref{eqtn:Euler} and the entropy
inequality for $(\eta,q)$ on $(0,T)\times I$, have distributional
initial traces, and satisfy
\[
 \mathop{\rm ess\,sup}_{0<t<T}
 \big(\|Z(t)-\bar U\|_{L^\infty(I)}+|D_xZ(t)|(I)\big)
 \le\delta,\qquad Z=U,V .
\]
Then $U$ and $V$ have representatives continuous in time with values
in $L^1_{\rm loc}(I)$, and
\[
 \|U(t)-V(t)\|_{L^1(I(t))}
 \le C\|U(0)-V(0)\|_{L^1(I)},\qquad 0\le t\le T .
\]
In particular, if $I=\R$, then $U(t)=\mathcal K_tU(0)$ for $0\le t\le T$.

\noindent\textup{(iii) Quantitative limit.}
Let $G^\eps=G^\eps[F_0]$ for $F_0$ as in Theorem~\ref{kg80:main} with
$\delta$ sufficiently small. For every $t\ge0$,
\begin{align}
 &\|G^\eps(t)-K_0(t/\eps)-M_{\mathcal K_tU_0}\|_{L^1_x\HH}\notag\\
 &\quad\le C\min\{t,t^{3/4}\eps^{1/4}\}\TV_x(U_0)
       +C\min\{t,\eps\}\TV_x(F_0;\HH_{3\varrho/2}).
 \label{kg81:limit}
\end{align}

\noindent\textup{(iv) Restart.}
For the same data and every $t\ge0$,
\begin{equation}\label{intro:restart}
\begin{aligned}
 &\sup_{s\ge0}\|\M G^\eps(s+t)-\mathcal K_t(\M G^\eps(s))\|_1\\
 &\quad\le C\min\{t,t^{3/4}\eps^{1/4}\}\TV_x(U_0)
       +C\min\{t,\eps\}\TV_x(F_0;\HH_{3\varrho/2}).
\end{aligned}
\end{equation}
\end{mainthm}

Theorem~\ref{kg37:selection}, Proposition~\ref{kg108:semigroup}
and Lemma~\ref{kg31:cone} construct the semigroup without an Euler
existence or uniqueness theorem. Riemann consistency and the local
comparison are Proposition~\ref{prop-Euler-local} and
Theorem~\ref{kg100a:unique}. Agreement with the vanishing viscosity
semigroup of \cite{BB} follows a posteriori
(Corollary~\ref{kg100b:visc}).
For prepared solutions with $\ell=\eps$, the exterior-data term
in \eqref{kg99:finite} decays exponentially in the distance beyond
the Euler cone measured in units of $\eps$.
Part \textup{(iv)} is \eqref{kg98:roughmom}; the supremum is over
the restart time $s$, and the bound depends on the elapsed time $t$.

\paragraph{The initial layer.}
Since $\M K_0=0$, \eqref{kg81:limit} bounds also
$\|\M G^\eps(t)-\mathcal K_tU_0\|_1$, up to a constant. The
microscopic part $g_0$ need not be spatially integrable. If
$g_0\in L^1_x\HH_{3\varrho/2}$, then \eqref{kg80:decay} gives convergence without
subtraction of the layer, uniformly on $[\tau,T]$ for every
$0<\tau<T$. At $t=0$ the uncorrected error equals
$\|g_0\|_{L^1_x\HH}$, which may be infinite.
For the exact local Maxwellian $F_0=M_{U_0}$ with $D_0(U_0)$
sufficiently small, including discontinuous $U_0$, we have $K_0=0$ and
\[
 \|G^\eps(t)-M_{\mathcal K_tU_0}\|_{L^1_x\HH}
 \le C\min\{t,t^{3/4}\eps^{1/4}\}\TV_x(U_0),\qquad t\ge0.
\]
No relation between a spatial length of the datum and $\eps$ is
imposed. We make no claim of optimality for the fourth-root rate.

\paragraph{Velocity weights.}
Under the hypotheses of part \textup{(iii)}, for $0\le\beta\le3\varrho/2$,
\[
\begin{aligned}
 &\|G^\eps(t)-K_0(t/\eps)-M_{\mathcal K_tU_0}\|_{L^1_x\HH_\beta}\\
 &\quad\le C\min\{t,t^{3/4}\eps^{1/4}\}\TV_x(U_0)
 +C\TV_x(F_0;\HH_{3\varrho/2})
 \begin{cases}
 \min\{t/\sqrt{3\varrho/2-\beta},\eps\},&\beta<3\varrho/2,\\
 \eps,&\beta=3\varrho/2,
 \end{cases}
\end{aligned}
\]
with $C$ independent of $\beta$.

\subsection{Entropy production in the hydrodynamic limit}
Write $U(t)=\mathcal K_tU_0$, $\pi=\rho\theta$ and
$\mathfrak s_{\rm ph}=\frac32\log\theta-\log\rho+C_{\rm gas}$,
where the constant is chosen so that $\rho\mathfrak s_{\rm ph}=-\eta(U)$.
The Euler production is the nonnegative measure
\[
 \mathcal P=-\partial_t\eta(U)-\partial_xq(U),
\]
extended to $t=0$ by zero.
The collision production of a nonnegative kinetic solution $F$ is
$\eps^{-1}D_{\rm H}(F)$, with $D_{\rm H}$ defined in \eqref{i:prod}.
For $F>0$ with $\int(Q^++Q^-)(F,F)|\log F|\,d\xi<\infty$ it equals
$-\eps^{-1}\int Q(F,F)\log F\,d\xi$. The weak entropy identity of
Lemma~\ref{i:H} defines the production also for data with zeros.
For $F_0$ as in Theorem~\ref{kg80:main} let
\[
 \mathcal H_0(x)=\int_{\R^3} F_0(x,\xi)
                     \log\frac{F_0(x,\xi)}{M_{U_0(x)}(\xi)}\,d\xi ,
\]
with $0\log0=0$. For $T>0$ set
\begin{equation}\label{n:rate}
 \omega_T(\eps)=C\min\{T,T^{3/4}\eps^{1/4}\},
\end{equation}
with $C$ independent of $T$ and $\eps$. Where $\ell\ge\ell_0\eps$ is
assumed, $C$ may depend on $\ell_0$, as in Supplementary
Theorem~\ref{thm.main}; otherwise it is the constant for $\ell_0=1$.

\begin{mainthm}[Entropy production]\label{intro:production}
\textup{(i) The limiting measure.} Let $F_0$ satisfy the hypotheses
of Theorem~\ref{kg80:main} with $\delta$ sufficiently small, and
assume $g_0\in L^2_x\HH_{3\varrho/2}$; its norm need not be small. As
$\eps\downarrow0$, on every $[0,T]\times\R$,
\begin{equation}\label{i:lead}
 \eps^{-1}D_{\rm H}(G^\eps)\,dx\,dt
 \rightharpoonup \mathcal H_0(x)\,dx\,\delta_0(dt)+\mathcal P
\end{equation}
as finite measures, against all bounded continuous tests, including
the constant $1$. Quantitatively,
\[
\begin{aligned}
 &\left|\int_0^T\!\!\int_\R\eps^{-1}D_{\rm H}(G^\eps)\,dx\,dt
           -\int_\R\mathcal H_0\,dx-\mathcal P([0,T]\times\R)\right|\\
 &\quad\le C\omega_T(\eps)\TV_x(F_0;\HH_{3\varrho/2})^2
       +Ce^{-cT/\eps}\|g_0\|_{L^2_x\HH_{3\varrho/2}}^2 .
\end{aligned}
\]

\noindent\textup{(ii) The shock law.}
Let $D_0(U_0)$ be sufficiently small. For a.e.\ $t>0$ let
$J_{\rm sh}(t)$ be the set of jumps of $U(t)$ with nonzero pressure
jump $[\pi]=\pi^+-\pi^-$. At such a jump let $\sigma$ be its speed,
$j=\rho^\pm(u^\pm-\sigma)$ its mass flux and
$R=\pi_{\rm out}/\pi_{\rm in}$, where in and out refer to the
upstream and downstream states. For a.e.\ $t>0$ every jump in
$J_{\rm sh}(t)$ is a compressive acoustic shock, $R>1$, and every
other jump is a contact. Moreover
\[
 d\mathcal P(t,x)=dt\sum_{y\in J_{\rm sh}(t)}
             |j(t,y)|\mathfrak d(R(t,y))\,\delta_y(dx),
 \qquad
 \mathfrak d(R)=\tfrac32\log R-\tfrac52\log\frac{4R+1}{R+4},
\]
so contacts, the diffuse part of the derivative and exceptional
times produce no entropy. With $z=|[\pi]|/(\pi^++\pi^-)$,
\[
 c z^5\le\mathfrak d(R)-\tfrac{16}{25}z^3\le C z^5 .
\]
Consequently, for every bounded nonnegative Borel function $\chi$
on $[0,T]\times\R$,
\begin{equation}\label{c:lead}
 \int_{[0,T]\times\R}\chi\,d\mathcal P
 \asymp\int_0^T\sum_{x\in J_{\rm sh}(t)}\chi(t,x)|[\pi](t,x)|^3\,dt
 \le CT\|\chi\|_\infty\TV_x(U_0)^3 ,
\end{equation}
and $\mathcal P([s,t]\times\R)\le C(t-s)\TV_x(U_0)^3$ for
$0\le s\le t$. The constants are uniform as the jumps tend to zero.

\noindent\textup{(iii) Exact Maxwellian data.}
Let $F_0=M_{U_0}$ with $D_0(U_0)$ sufficiently small, allowing jumps
in $U_0$. For $0\le s\le t\le T$ and every bounded Lipschitz $\chi$
on $[s,t]\times\R$,
\[
\begin{aligned}
 &\left|\int_s^t\!\!\int_\R\chi\eps^{-1}D_{\rm H}(G^\eps)\,dx\,dr
                    -\int_{[s,t]\times\R}\chi\,d\mathcal P\right|\\
 &\quad\le C\big(\|\chi\|_\infty+(t-s)\operatorname{Lip}\chi\big)
       \omega_T(\eps)\TV_x(U_0)^2 .
\end{aligned}
\]

\noindent\textup{(iv) Entropy along mass paths.}
Let $D_0(U_0)$ be sufficiently small. Let $Y$ be the mass coordinate,
$Y_x=\rho$, $Y_t=-m$, $Y(0,0)=0$, let $X(t,\cdot)=Y(t,\cdot)^{-1}$
and $s_L(t,y)=\mathfrak s_{\rm ph}(U(t,X(t,y)))$. Let $J_{\rm sh}$ be
the rectifiable space-time shock set of Section~\ref{m:sec}.
For a.e.\ $y$ the set $\mathcal T_y=\{t>0:(t,X(t,y))\in J_{\rm sh}\}$
is at most countable, and $s_L(\cdot,y)$ has a
nondecreasing representative with
\[
 \partial_ts_L(\cdot,y)=
 \sum_{\tau\in\mathcal T_y}
 \mathfrak d(R(\tau,X(\tau,y)))\,\delta_\tau
 \quad\text{on }(0,\infty).
\]
With the semigroup traces at the endpoints, for $0\le s\le t$ and
Borel $I\subset\R$,
\[
 \int_{[s,t]\times\R}\one_I(Y(r,x))\,d\mathcal P
 =\int_I(s_L(t,y)-s_L(s,y))\,dy,
 \qquad
 0\le s_L(t,y)-s_L(s,y)\le C\TV_x(U_0)
 \quad\text{a.e.}
\]
\end{mainthm}

Parts \textup{(i)}--\textup{(iv)} are Corollary~\ref{kg107:square},
Theorem~\ref{c:main}, Proposition~\ref{p:exact} and
Theorem~\ref{m:paths}. In particular, the entropy gained along almost
every mass path has no continuous part.

\paragraph{Resolution of the initial layer.}
Under the hypotheses of part \textup{(i)}, \eqref{i:lead} holds also
for the traces $\phi_\ell*F_0$ and $M_{\phi_\ell*U_0}+\phi_\ell*g_0$
as $\eps,\ell\to0$ independently, provided the second trace is
nonnegative. The bound on the total mass in part \textup{(i)} is
for the trace $F_0$.

Assume in addition $g_0\in L^1_x\HH_{3\varrho/2}$, with no smallness of its
norm. Fix $0<\ell_0\le1$ and let the data be small enough for
\eqref{n:ass} and Theorem~\ref{i:main}. Let $F_g^\eps$ be the
solution from one of the traces $M_{\phi_\ell*U_0}+\phi_\ell*g_0$,
assumed nonnegative, and $\phi_\ell*F_0$, both with $\ell\ge\ell_0\eps$,
or $F_0$, in which case $\ell=\eps$ in the bounds below. Then
\[
 \int_0^\infty D_{\rm H}(f_0(\tau,x))\,d\tau=\mathcal H_0(x)
 \quad\text{for a.e. }x ,
\]
and Theorem~\ref{i:main} bounds, uniformly in $0\le s\le t\le T$,
\[
 \left|\int_s^t\!\!\int_\R\chi\eps^{-1}
 \big(D_{\rm H}(F_g^\eps(r))-D_{\rm H}(f_0(r/\eps))\big)\,dx\,dr
           -\int_{[s,t]\times\R}\chi\,d\mathcal P\right|
\]
by \eqref{i:resolved}. For fixed data and bounded Lipschitz $\chi$, the
bound is $O(\omega_T(\eps)+\ell+(\eps+\ell)\log(1/(\eps+\ell)))$.
If $g_0\not\equiv0$, no such bound holds uniformly in $s,t$, even for
$\chi=1$, when the layer is replaced by its limiting atom: if
$0<t_\eps\le T$, $t_\eps\to0$ and $t_\eps/\eps\to s_*\in[0,\infty]$,
then for $\chi\in C_b([0,T]\times\R)$ (Corollary~\ref{i:windows})
\[
 \lim_{\eps,\ell\to0}\int_0^{t_\eps}\!\!\int_\R
             \chi\eps^{-1}D_{\rm H}(F_g^\eps)\,dx\,dt
 =\int_\R\chi(0,x)\int_0^{s_*} D_{\rm H}(f_0(\tau,x))\,d\tau\,dx ,
\]
and for $s_*=\infty$ the integral over $[t_\eps,T]$ tends to
$\int\chi\,d\mathcal P$. The $L^1_x$ bounds \eqref{i:flux} on the
stress defect and the conductive heat flux hold for
$g_0\in L^1_x\HH_{3\varrho/2}$; for the trace $\phi_\ell*F_0$ add
$C\ell e^{-ct/\eps}\TV_x(U_0)^2$ to the right side. The hypothesis
$g_0\in L^2_x\HH_{3\varrho/2}$ alone does not ensure integrability of the
conductive flux.

\paragraph{Kinetic measurements in mass coordinates.}
Under the hypotheses of the preceding paragraph, let $Y_g^\eps$ be the
kinetic mass coordinate \eqref{m:yg}, with labels aligned at the left
end, and let $\rho_0$ be the density of $U_0$. For fixed $T>0$,
Theorem~\ref{m:kinetic} gives
\[
 \sup_{I}\left|
 \int_0^T\!\!\int_{\{x:Y_g^\eps(t,x)\in I\}}
        \eps^{-1}D_{\rm H}(F_g^\eps)\,dx\,dt
 -\int_I\left(
 \frac{\mathcal H_0(X(0,y))}{\rho_0(X(0,y))}
     +s_L(T,y)-s_L(0,y)\right)dy\right|\longrightarrow0
\]
as $\eps,\ell\to0$, where the supremum is over all intervals $I$ of
mass labels, bounded or not. The estimate \eqref{m:intervals}
resolves the initial layer uniformly also in the endpoints of the
time interval.

\subsection{Kinetic wave interactions}\label{intro:inter}
In this subsection $s=t/\eps$ and $y=x/\eps$.
For $f\in H^j_{\rm loc}(\R;\HH)$ put
$|f|_j=\sum_{i\in\mathbb Z}\|f\|_{H^j((i,i+1);\HH)}$, with the
Euclidean norm for moment fields; weak derivatives are taken on $\R$
before restriction to the cells, as in \eqref{kg16-X}.
Theorem~\ref{global:energy} treats real traces $F^{\rm in}$ of either
sign with sufficiently small
\[
 \mathfrak n(F^{\rm in})
 =\|\M F^{\rm in}-\bar U\|_\infty+\mathfrak v(F^{\rm in}),\qquad
 \mathfrak v(F^{\rm in})=|\partial_y\M F^{\rm in}|_1
 +|e^{3\varrho|\xi|^2/2}(F^{\rm in}-M_{\M F^{\rm in}})|_2 .
\]
Write $F=F[F^{\rm in}]$ for its solution,
$F^\eps[F^{\rm in}](t,x)=F(t/\eps,x/\eps)$, and
$f\wedge g=f\otimes g-g\otimes f$ with independent velocities.
For a regular profile $A$ put
$D_*(A)=|A_y|_1+|\xi_1 A_y-Q(A,A)|_1$ and
\[
 D_{\min}(A)=\min_{\kappa_1^2+\kappa_2^2=1}
       |\kappa_1A_y+\kappa_2(\xi_1 A_y-Q(A,A))|_1 .
\]
For $I_j=(j,j+1)$ and $\vartheta_*>0$ as in Section~\ref{sec:equal-times}, set
\begin{align}
W(A)=\sum_{j,k\in\mathbb Z}e^{-\vartheta_*|j-k|}
\|A_y\wedge(\xi_1A_y-Q(A,A))\|_{L^2(I_j\times I_k;
\mathcal H^{\otimes 2})}. \label{WA}
\end{align}
By \eqref{kg100c:gram},
\[
 \int_\R\|A_y\wedge(\xi_1 A_y-Q(A,A))\|_{\HH^{\otimes2}}\,dy
 \le W(A)\le 2D_*(A)D_{\min}(A).
\]

\begin{mainthm}[Kinetic wave interactions and decreasing functionals]\label{intro:kinetic} \ 

\noindent\textup{(i) Interaction of the derivatives.}
For sufficiently small $\mathfrak n(F^{\rm in})$ and $0<T\le\infty$,
\[
\begin{aligned}
 &\int_0^T\!\!\int_\R
 \|\partial_xF^\eps[F^{\rm in}]\wedge
           \partial_tF^\eps[F^{\rm in}]\|_{\HH^{\otimes2}}\,dx\,dt\\
 &\quad\le C\min\{1,T/\eps\}\,|F^{\rm in}_y|_1
 \inf_{\sigma\in\R}|(\xi_1-\sigma)F^{\rm in}_y-Q(F^{\rm in},F^{\rm in})|_1 .
\end{aligned}
\]
In particular, the integral is at most $C\min\{1,T/\eps\}D_*(F^{\rm in})^2$.

\noindent\textup{(ii) A potential of the current distribution.}
For every sufficiently small $\delta>0$ there is a
translation-invariant function $\Phi_\delta$ on $\{\mathfrak n(A)<\delta\}$
such that, with constants independent of $\delta$,
\[
 cD_*(A)D_{\min}(A)\le\Phi_\delta(A)
 \le C D_*(A)D_{\min}(A).
\]
Along the flow with $\mathfrak n(F(0))\le c\delta$, the function
$s\mapsto\Phi_\delta(F(s))$ is continuous and
\[
 \Phi_\delta(F(s_2))+c\int_{s_1}^{s_2}W(F(r))\,dr
 \le\Phi_\delta(F(s_1)),\qquad 0\le s_1\le s_2 .
\]
The potential vanishes exactly at traveling profiles, including
constant equilibria, and decreases strictly on every nontrivial
interval starting at any other state.
\end{mainthm}

Part \textup{(i)} is \eqref{new:globalarea}. Part \textup{(ii)} and the
Lipschitz bound \eqref{kg100c:lip} are Theorem~\ref{kg100c:main}.
The potential is given by the variational formula
\eqref{kg100c:formula} and \eqref{kg100c:shift}; in general its value
is not determined by the moments.

\paragraph{Ordered interactions.}
Let $\rho,m$ be the density and momentum of $A$, and let primes denote
spatial derivatives. Under the smallness condition of part
\textup{(ii)}, Corollary~\ref{kg100f:ordered} gives two further
decreasing potentials comparable to $\Phi_\delta$,
\[
 \mathcal Q^\pm_\delta(A)
 =\iint_{x<y}[\pm(m'(x)\rho'(y)-\rho'(x)m'(y))]_+\,dx\,dy
       +R_\delta(A),
\]
with a common nonnegative correction $R_\delta$. They satisfy
\[
\begin{aligned}
 &\mathcal Q^\pm_\delta(F(s_2))+
 \int_{s_1}^{s_2}\Big(cW(F(r))+
 2\int_\R\Big[\pm\Big(
 \rho'\partial_y\int\xi_1^2F\,d\xi-(m')^2\Big)\Big]_+dy\Big)dr\\
 &\hspace{10mm}\le\mathcal Q^\pm_\delta(F(s_1)),
 \qquad 0\le s_1\le s_2 .
\end{aligned}
\]

\paragraph{Functionals of the kinetic history.}
Theorem~\ref{kg100b:pot} constructs two nonnegative decreasing
functionals of the history of projected waves, with initial values
at most $CD_*$ and $CD_*^2$, respectively, where $C$ depends on the
fixed sampling interval. Their stepwise decreases control the
cancellation, transversal, equal-family and alternating interaction
terms of that theorem. The estimates for forced columns in
Theorem~\ref{new:intrinsic} are uniform in the length of the time
strip and in the number and spacing of the jumps.

For arrays satisfying the hypotheses of Theorem~\ref{thm:directional},
directional dissipation bounds the total mass, its cumulative
increase and the directional losses by the initial mass and the
summed residual costs. Theorem~\ref{thm-occupation} bounds the
occupation in two spatial coordinates at every width $\ge1$ by a
multiple of the initial mass plus the residual cost $Z_*$. For the
fixed diagonal strip, with equal diffusivities and an antisymmetric
leading component, the multiple is quadratic in the width, provided
$\iota$ is at most a small constant divided by the width. For strips
moving monotonically by steps of size at least $d\in(0,1]$, it is the
width divided by $d$, up to a constant, provided $\iota\le cd$.
Here $\iota$, $Z_*$ and the occupation are those of
Sections~\ref{sec:dissipation}--\ref{sec-occupation}.

\paragraph{Stability of regular solutions.}
Theorem~\ref{global:energy} gives a global flow for small regular
traces of either sign. It preserves nonnegativity, is unique in the
class \eqref{local:unique} with sufficiently small weighted amplitude,
and satisfies the time-uniform bounds
\eqref{global:bound}--\eqref{global:reset} on both derivatives
$F_y,-F_s$ in the cell norms of \eqref{kg16-X}. On each finite time
strip the flow depends real analytically on perturbations of the
trace in the weighted cell norm (Theorem~\ref{new:general}). For two
such traces at finite distance in this norm,
\[
 X_2(e^{3\varrho|\xi|^2/2}(F[F^{\rm in}]-F[\widetilde F^{\rm in}]))
 \le C|e^{3\varrho|\xi|^2/2}(F^{\rm in}-\widetilde F^{\rm in})|_2 ,
\]
with $X_2$ as in \eqref{kg16-X} and $C$ independent of the time
horizon. For $U_0(x)=\M F^{\rm in}(x/\eps)$,
\[
 \sup_{0\le t\le T}\|F^\eps[F^{\rm in}](t)-M_{\mathcal K_tU_0}\|_{L^1_x\HH}
 \le C\eps\mathfrak v(F^{\rm in})+\omega_T(\eps)\TV_x(U_0).
\]
If $F^{\rm in}\ge0$, the estimate of
Theorem~\ref{intro:production}\textup{(iii)} holds for
$F^\eps[F^{\rm in}]$ with the additional term
$C(\|\chi\|_\infty+(t-s)\operatorname{Lip}\chi)\eps\mathfrak v(F^{\rm in})^2$
on the right (Proposition~\ref{p:exact}).
Let $F_0$ be a fixed real trace in physical variables and
$0<\eps_1<\eps_2\le1$, with $\mathfrak n(F_0(\eps_j\,\cdot))$
sufficiently small for $j=1,2$. The solutions $G^\eps$ from $F_0$,
$\eps_1\le\eps\le\eps_2$, satisfy
\[
 \sup_{0\le t\le T}\|G^{\eps_2}(t)-G^{\eps_1}(t)\|_{L^1_x\HH}
 \le C\int_{\eps_1}^{\eps_2}D_*(F_0(\eps\,\cdot))
           \min\{T,T^{3/4}\eps^{1/4}\}\,\frac{d\eps}{\eps},
\]
with $D_*$ the full initial cost \eqref{kg31:entry}. Moreover
$G^\eps-F_0$ is real analytic in $-\log\eps$ with values in
$C([0,T];L^1_x\HH_{3\varrho/2})$ (Theorem~\ref{c33:main}).

\subsection{Further estimates for prepared and averaged data}\label{intro:additional}
The prepared moments give the same flow as \eqref{intro:rawflow}:
for small $D_0(U_0)$ and every $T>0$,
\begin{equation}\label{kg100b:def}
 \mathcal K_t U_0-U_0
 =\lim_{\eps\downarrow0}\big(\M F^\eps_\eps[U_0](t)-U_0\big)
 \quad\text{in } C([0,T];L^1(\R)).
\end{equation}
A mild solution belongs to the Gaussian class if for each finite $T$
in its interval of existence there is $b>0$ with
\begin{equation}\label{Gaussian_class}
 e^{b|\xi|^2}F^\eps\in L^\infty([0,T]\times\R\times\R^3).
\end{equation}

\begin{suppthm}[Prepared Maxwellian data]\label{thm.main}
Fix $\ell_0>0$. There exist $\delta>0$ and $C<\infty$, depending
only on $\bar U$, $c_*$, $\phi$ and $\ell_0$, with the following
property. Let $U_0\in L^\infty(\R;\R^3)$ satisfy $D_0(U_0)\le\delta$,
and let $0<\eps\le1$ and $\ell\ge\ell_0\eps$. Write $F^\eps=F^\eps_\ell[U_0]$.

\noindent\textup{(i) Existence and uniqueness.} Equation
\eqref{eq:boltzmann} with the trace \eqref{eq-preparation} has a
unique global mild solution in the Gaussian class. It is even in
$\xi_2$ and in $\xi_3$, and
\begin{equation}\label{est-amplitude}
 \sup_{t\ge0}\big(\|F^\eps(t)-\mu\|_{L^\infty_x\HH}
       +\|U^\eps(t)-\bar U\|_{L^\infty_x}\big)\le C D_0(U_0).
\end{equation}

\noindent\textup{(ii) Uniform variation and relaxation.} For all $t\ge0$,
\begin{align}
 \TV_x(F^\eps(t);\HH)+\TV_x(U^\eps(t))&\le C\TV_x(U_0),
 \label{est_BV}\\
 \|F^\eps(t)-M_{U^\eps(t)}\|_{L^1_x\HH}&\le C\eps\TV_x(U_0),
 \label{est:relaxation}
\end{align}
and for all $s,t\ge0$,
\begin{equation}\label{est-time}
 \|F^\eps(t)-F^\eps(s)\|_{L^1_x\HH}
 +\|U^\eps(t)-U^\eps(s)\|_{L^1_x}
 \le C\TV_x(U_0)|t-s| .
\end{equation}

\noindent\textup{(iii) Euler limit.} For every $T>0$,
\begin{equation}\label{eqtn_limit}
 \sup_{0\le t\le T}\|F^\eps(t)-M_{\mathcal K_tU_0}\|_{L^1_x\HH}
 \le \big(\omega_T(\eps)+C\ell\big)\TV_x(U_0) .
\end{equation}
In particular, if $\ell_\eps\ge\ell_0\eps$ and $\ell_\eps\to0$, then
\begin{equation}\label{uniform-limit}
 \lim_{\eps\downarrow0}\ \sup_{D_0(U_0)\le\delta}\
 \sup_{0\le t\le T}
 \|F^\eps_{\ell_\eps}[U_0](t)-M_{\mathcal K_tU_0}\|_{L^1_x\HH}=0 .
\end{equation}
\end{suppthm}

\paragraph{Gaussian bounds.}
Let $0<\beta<1/(4\bar\theta)$ and decrease $\delta$ depending on $\beta$. Then
\begin{equation}\label{strong18}
 \sup_{0\le t\le T}
 \|e^{\beta|\xi|^2}\mu^{-1/2}(F^\eps(t)-M_{\mathcal K_tU_0})\|_{L^1_xL^\infty_\xi}
 \le C_\beta(\omega_T(\eps)+\ell)\TV_x(U_0),
\end{equation}
and Theorem~\ref{thm-kinetic} gives a continuously differentiable
representative and the time-uniform bounds
\[
\begin{aligned}
 \sup_{t\ge0}\|e^{\beta|\xi|^2}\mu^{-1/2}(F^\eps(t)-\mu)\|_{L^\infty_{x,\xi}}
 &\le C_\beta D_0(U_0),\\
 \sup_{t\ge0}\int_\R\sup_\xi e^{\beta|\xi|^2}\mu^{-1/2}
 \big(|\partial_xF^\eps|+|\partial_tF^\eps|
               +\eps^{-1}|F^\eps-M_{U^\eps}|\big)\,dx
 &\le C_\beta\TV_x(U_0).
\end{aligned}
\]

\paragraph{Comparison at two Knudsen numbers.}
For $0<\eps_1<\eps_2\le1$ and $\ell\ge\ell_0\eps_2$,
Theorem~\ref{c33:main} gives
\begin{equation}\label{kg36:comparison}
 \sup_{0\le t\le T}\|F_\ell^{\eps_2}(t)-F_\ell^{\eps_1}(t)\|_{L^1_x\HH}
 \le C\TV_x(U_0)\int_{\eps_1}^{\eps_2}
             \min\{T,T^{3/4}\eps^{1/4}\}\,\frac{d\eps}{\eps}.
\end{equation}
More generally, if $0<\eps_1\le\eps_2\le1$ and
$\ell_i\ge\ell_0\eps_i$, Theorem~\ref{kg37:selection} gives
\[
\begin{aligned}
 &\sup_{0\le t\le T}
 \|F_{\ell_2}^{\eps_2}[U_0](t)-F_{\ell_1}^{\eps_1}[U_0](t)\|_{L^1_x\HH}\\
 &\quad\le C\TV_x(U_0)
 \left(|\ell_2-\ell_1|+
 \min\{T,T^{3/4}(\eps_2^{1/4}-\eps_1^{1/4})\}\right).
\end{aligned}
\]

\paragraph{Stability and the preparation length.}
For $0<\beta<1/(4\bar\theta)$, with the smallness threshold for the data
depending on $\beta$,
\[
\begin{aligned}
 \sup_{0\le t\le T}\Big(
 &\|U^\eps(t)-\mathcal K_t(\phi_\ell*U_0)\|_1
 +\|e^{\beta|\xi|^2}\mu^{-1/2}
       (F^\eps(t)-M_{\mathcal K_t(\phi_\ell*U_0)})\|_{L^1_xL^\infty_\xi}\Big)\\
 &\le C_\beta\min\{T,T^{3/4}\eps^{1/4}\}\TV_x(U_0).
\end{aligned}
\]
Replacing $\phi_\ell*U_0$ by $U_0$ costs at most
$C_\beta\|\phi_\ell*U_0-U_0\|_1$ (Corollary~\ref{k23:sametrace} and
\eqref{kg100:prepared}).
If $(U_0,\ell)$ and $(\widetilde U_0,\widetilde\ell)$ satisfy the
hypotheses of Supplementary Theorem~\ref{thm.main} at the same $\eps$
and $U_0-\widetilde U_0\in L^1$, Theorem~\ref{new:stable} gives
\begin{align}
 &\sup_{t\ge0}\|F^\eps_\ell[U_0](t)-
          F^\eps_{\widetilde\ell}[\widetilde U_0](t)\|_{L^1_x\HH}
 \notag\\
 &\qquad\le C\big(\|U_0-\widetilde U_0\|_{L^1_x}
  +|\ell-\widetilde\ell|\min\{\TV_x(U_0),\TV_x(\widetilde U_0)\}\big).
 \label{new:lead-stability}
\end{align}
The stronger weighted cell norm in \eqref{new:stability-strong} obeys
this estimate with the constant $C(1+\ell_0^{-5/2})$.

\paragraph{Interaction and entropy production.}
By \eqref{new:globalarea} the solution of Supplementary
Theorem~\ref{thm.main} satisfies
\begin{equation}\label{new:lead-area}
 \int_0^\infty\!\!\int_\R
 \|\partial_xF^\eps\wedge\partial_tF^\eps\|_{\HH^{\otimes2}}\,dx\,dt
 \le C\TV_x(U_0)^2 .
\end{equation}
Without a lower bound on $\ell/\eps$ this quadratic bound cannot
hold uniformly for arbitrarily thin transitions
(Proposition~\ref{kg100c:jump}).
Let $\mathcal P^\eps=\eps^{-1}D_{\rm H}(F^\eps)$.
Propositions~\ref{prop:production} and~\ref{c:flux} give
\[
 \sup_{t\ge0}\int_\R\mathcal P^\eps(t,x)\,dx
 \le C\TV_x(U_0)^2,\qquad
 \sup_{t\ge0}\big(\|\Sigma(F^\eps(t))\|_1+
                       \|\mathfrak q_{\rm h}(F^\eps(t))\|_1\big)
 \le C\eps\TV_x(U_0),
\]
where $\Sigma$ and $\mathfrak q_{\rm h}$ are the stress defect and the
conductive energy flux \eqref{c:fields}.
For $0\le s\le t\le T$ and every bounded Lipschitz $\chi$,
Theorem~\ref{thm-production-line} gives
\[
\begin{aligned}
 &\left|\int_s^t\!\!\int_\R\chi\mathcal P^\eps\,dx\,dr
                    -\int_{[s,t]\times\R}\chi\,d\mathcal P\right|\\
 &\quad\le C\big(\|\chi\|_\infty+(t-s)\operatorname{Lip}\chi\big)
       (\omega_T(\eps)+\ell)\TV_x(U_0)^2,
\end{aligned}
\]
where $(\omega_T(\eps)+\ell)\TV_x(U_0)$ may be replaced by
$\|\phi_\ell*U_0-U_0\|_1+\min\{T,T^{3/4}\eps^{1/4}\}\TV_x(U_0)$.
For fixed $U_0$ and $T>0$, if $\ell=\ell_\eps\to0$ and
$\ell\ge\ell_0\eps$, then for every $\chi\in C_b([0,T]\times\R)$,
\begin{equation}\label{conv-production-line}
 \lim_{\eps\downarrow0}\sup_{0\le s\le t\le T}
 \left|\int_s^t\!\!\int_\R\chi\mathcal P^\eps\,dx\,dr
       -\int_{[s,t]\times\R}\chi\,d\mathcal P\right|=0 .
\end{equation}
For a Lipschitz curve $x=\gamma(t)$ on a subinterval of $[0,T]$,
Corollary~\ref{cor:production-curve} identifies the production on its
graph as $(\dot\gamma[\eta]-[q])\,dt$. The kinetic production in the
tube $|x-\gamma(t)|<h_\eps$ converges to it uniformly in the time
subintervals if $h_\eps\to0$ and $\omega_T(\eps)+\ell=o(h_\eps)$. If
the graph has zero $\mathcal P$-mass, $h_\eps\to0$ and $\ell\to0$
suffice.

\begin{suppthm}[Averaged nonequilibrium data]\label{n:main}
Fix $\ell_0>0$. For sufficiently small $\delta>0$ the following holds
uniformly in $0<\eps\le1$ and $\ell\ge\ell_0\eps$, with constants and
$\delta$ depending also on $\ell_0$ and $\phi$. Let $\M g_0=0$ and
suppose that, for $\beta=3\varrho/2$ or $\beta=2\varrho$,
\begin{equation}\label{n:ass}
 D_0(U_0)+g+W_0\le\delta,\quad
 g=\|g_0\|_{L^\infty_x\HH_\beta},\quad W_0=\TV_x(g_0;\HH_\beta).
\end{equation}
If $M_{\phi_\ell*U_0}+\phi_\ell*g_0\ge0$, this trace gives a global
nonnegative mild solution $F_g^\eps$, unique among distributional
solutions with this trace and sufficiently small
$\|F_g^\eps-\mu\|_{L^\infty_{t,x}\HH_{3\varrho/2}}$
(Proposition~\ref{n:large}). At each $x$ let
\begin{equation}\label{n:frozen}
 \partial_s K^\eps=Q(M_{\phi_\ell*U_0}+K^\eps,M_{\phi_\ell*U_0}+K^\eps),
 \qquad K^\eps(0,x)=(\phi_\ell*g_0)(x).
\end{equation}
Then $\M K^\eps=0$. In \eqref{n:K} take $1\le r\le\infty$ with
$g_0\in L^r_x\HH_\beta$. For $t\ge0$ and $F^\eps=F^\eps_\ell[U_0]$,
\begin{align}
 \|K^\eps(t/\eps)\|_{L^r_x\HH_\beta}
 &\le C e^{-ct/\eps}\|g_0\|_{L^r_x\HH_\beta},\label{n:K}\\
 \|F_g^\eps(t)-K^\eps(t/\eps)-F^\eps(t)\|_{L^1_x\HH_{3\varrho/2}}
 &\le C\eps(W_0+g\TV_x(U_0)).\label{n:comparison}
\end{align}
Consequently, for $t\ge0$,
\begin{equation}\label{n:corrected}
\begin{aligned}
 &\|F_g^\eps(t)-K^\eps(t/\eps)-M_{\mathcal K_t U_0}\|_{L^1_x\HH}\\
 &\quad\le C\|\phi_\ell*U_0-U_0\|_1+C\min\{t,t^{3/4}\eps^{1/4}\}\TV_x(U_0)
       +C\min\{t,\eps\}(W_0+g\TV_x(U_0)).
\end{aligned}
\end{equation}
For the trace $\phi_\ell*M_{U_0}$ the global nonnegative solution
$F_{\rm av}^\eps$ satisfies, for $t\ge0$,
\begin{equation}\label{n:average}
 \|F_{\rm av}^\eps(t)-F^\eps(t)\|_{L^1_x\HH_{3\varrho/2}}
 \le C(\eps+\ell e^{-ct/\eps})\TV_x(U_0)^2 .
\end{equation}
\end{suppthm}

No spatial integrability of $g_0$ enters \eqref{n:comparison} or
\eqref{n:corrected}. The condition $M_{\phi_\ell*U_0}+\phi_\ell*g_0\ge0$
is separate from $M_{U_0}+g_0\ge0$, whereas $\phi_\ell*(M_{U_0}+g_0)$
is nonnegative whenever $M_{U_0}+g_0$ is. For $F_{\rm av}^\eps$ the production
estimate \eqref{ineq_production_tests} holds as well, and the limit
has no initial atom (Corollary~\ref{i:avg}).

\paragraph{Averaging the full distribution.}
Let $F_0$ satisfy the hypotheses of Theorem~\ref{kg80:main}, and for
$\ell>0$ let $G_\ell^\eps$ be the solution from $F_0^\ell=\phi_\ell*F_0$.
With $K_\ell$ as in \eqref{kg80:hom}, \eqref{kg81:limit} gives
\begin{align}
 &\|G_\ell^\eps(t)-K_\ell(t/\eps)-M_{\mathcal K_tU_0}\|_{L^1_x\HH}\notag\\
 &\quad\le C\big(\ell+\min\{t,t^{3/4}\eps^{1/4}\}\big)\TV_x(U_0)
       +C\min\{t,\eps\}\TV_x(F_0;\HH_{3\varrho/2}),\label{kg80:limit}
\end{align}
since replacing $\mathcal K_t(\phi_\ell*U_0)$ by $\mathcal K_tU_0$ costs
at most $C\ell\TV_x(U_0)$ by \eqref{est-Euler-cone}. Replacing $K_\ell$
by $K_0$ costs at most $C\ell e^{-ct/\eps}\TV_x(F_0;\HH_{3\varrho/2})$, by the
pointwise estimate \eqref{kg80:two} and the BV translation bound for
$F_0$ and $U_0$. Both bounds hold for every $\ell>0$. If
$\ell\ge\ell_0\eps$ for a fixed $\ell_0>0$, then, with constants and
data radius depending on $\ell_0$,
\begin{align}
 \TV_x(G_\ell^\eps(t);\HH_{3\varrho/2})&\le C\TV_x(F_0;\HH_{3\varrho/2}),\label{kg80:bv}\\
 \|(G_\ell^\eps(t)-K_\ell(t/\eps))-(G_\ell^\eps(t')-K_\ell(t'/\eps))\|_{L^1_x\HH}
 &\le C|t-t'|\TV_x(F_0;\HH_{3\varrho/2}).\label{kg80:time}
\end{align}

\subsection{Sharpness and the onset of entropy production}
Let $\bar u=0$ and $\pi_0=\bar\rho\bar\theta$. Take the initial
density $\bar\rho$, the initial temperature $\bar\theta$ and the
initial velocity
\[
 u_0=\alpha\one_{(-L,0)}-\alpha\one_{(0,L)},\qquad \alpha>0,\quad L>0.
\]
For sufficiently small $\alpha$ there is a unique $R>1$ such that
\[
 \alpha=\pi_0(R-1)/j_0,\qquad j_0=\sqrt{\bar\rho\pi_0(4R+1)/3}.
\]
Up to the first interaction of the two shocks with the
rarefactions, the Euler production satisfies
(Corollary~\ref{c:example})
\[
 \mathcal P([0,T]\times\R)=2Tj_0\mathfrak d(R)
 =\frac{4\bar\rho^2}{9\pi_0}T\alpha^3
 \left(1+\frac{\alpha}{6\bar c}+O((\alpha/\bar c)^2)\right),
 \qquad 0<T\le\frac{L}{\bar c+j_0/\bar\rho}.
\]
In particular, the cubic power in \eqref{c:lead} is sharp.
A contact joining states at different temperatures produces no Euler
entropy, by \eqref{p:contact}--\eqref{p:cold}.

For a smooth compression replace $u_0$ by $\psi_r*u_0$, $0<r<L/4$,
with the nonnegative even mollifier $\psi_r$ of \eqref{p:data}, and
keep the initial density and temperature constant. Let $\mathcal P_r$
be the Euler production of these data. Fix a speed $\Lambda>\bar c$
in \eqref{est-Euler-cone} on a fixed small data ball.
By Theorem~\ref{p:smooth}
there are $\alpha_0,c_1,c_2,C_0,C>0$, independent of $\alpha$, $r$ and
$L$, such that for $0<\alpha<\alpha_0$,
\[
\begin{aligned}
 \mathcal P_r([0,t]\times\R)&=0, &&0\le t\le c_1r/\alpha,\\
 \big|\mathcal P_r([s,t]\times\R)-2(t-s)j_0\mathfrak d(R)\big|
 &\le C\alpha^2r, &&0\le s\le t<L/(2\Lambda),\\
 \mathcal P_r([T/2,T]\times\R)&\ge c_2T\alpha^3,
 &&C_0r/\alpha\le T<L/(2\Lambda).
\end{aligned}
\]
If $C_0r/\alpha<L/(2\Lambda)$, then
\[
 c_1r/\alpha\le\inf\{t>0:\mathcal P_r([0,t]\times\R)>0\}
 \le C_0r/\alpha .
\]
For the exact local Maxwellian of these data, Corollary~\ref{p:uniform}
gives, at every $0<\eps\le1$ and without further averaging, a global
nonnegative solution of Theorem~\ref{kg80:main} whose collision
production vanishes at $t=0$. For $T<L/(2\Lambda)$ and
$[s,t]\subset[0,T]$, its production integral differs from
$2(t-s)j_0\mathfrak d(R)$ by at most $C\alpha^2(r+\omega_T(\eps))$
and converges to $\mathcal P_r([s,t]\times\R)$ uniformly in $s,t$.

\section*{Acknowledgments}

The authors thank Moon-Jin Kang, Juhi Jang and Mingi Choe for related discussion. They also thank Yan Guo for the encouragement. C.K. is especially grateful to Chiara Saffirio for inspiring discussions on the kinetic Bony functional when they were both visiting scholars at SLMath in September 2025. H.C. is supported by grant from the National Natural Science Foundation of China (Project No.~12601434). C.K. is partly supported by NSF CAREER Grant DMS-2047681.

The authors have written and carefully verified all mathematical
statements and proofs and take full responsibility for the contents
of this paper. We used GPT-5.6 to search for counterexamples to
the estimates \eqref{kg11-excess} and \eqref{kg35:price}.
GPT-6 was used to proofread the final manuscript, correct
typographical errors and inconsistencies in notation, and search
for recent preprints.

\medskip
\noindent\textbf{Note added.} 
On December 20, 2026, as this manuscript neared completion,
a search for recent preprints using GPT-6 brought to our
attention a preprint by Bianchini and Talamini
(\href{https://hexagonmath.org/2612.03389v1}{Hexagon:2612.03389v1}),
posted on December 17, 2026, whose proof,
according to the authors, were proposed by AI.
The preprint reports uniform BV bounds and the vanishing
viscosity limit for hyperbolic systems with physical
viscosity, including the full Navier--Stokes--Fourier
system. The results and proofs of the present paper were
developed independently and do not rely on that work.

\section*{Part I. Kinetic derivatives and heat propagation}
Section~\ref{sec-reduction} reduces the kinetic estimates to a bound
on the space and time derivatives of the distribution and proves this
bound for a short time.
Section~\ref{sec:history} damps the conserved modes, expresses the
flux through its past and projects the two derivatives onto the
characteristic families.
Section~\ref{sec-spectrum} compares the projected equations with heat
flows along these families, with errors that the argument of Part II
can sum.

\section{Kinetic derivatives and local evolution}\label{sec-reduction}

The space and time derivatives of the distribution bound its
distance to local equilibrium. The key step is to divide the collision term by $\langle\xi\rangle$,
which also absorbs the factor $\xi_1$ in the transport term. We then prove the derivative
bound on a short time interval for kinetic data that need not be Maxwellian.

\subsection{The kinetic equation}\label{I:setting}
We use the equation \eqref{eq:boltzmann}, the collision operator
\eqref{eqtn-hard-spheres}, the moments \eqref{eq_moments}, the
Maxwellian \eqref{Maxwellian}, the spaces \eqref{def-HV}, the mild
formulation \eqref{eq:mild} and the Gaussian class \eqref{Gaussian_class}.
In collision integrals, write $\alpha=(\xi-\xi_*)\cdot n$, so that
$\xi'=\xi-\alpha n$ and $\xi_*'=\xi_*+\alpha n$; for a function $f$
of velocity, $f'$, $f_*'$ and $f_*$ denote its values at $\xi'$,
$\xi_*'$ and $\xi_*$. Kinetic data and coefficients are even in each
transverse velocity; uniqueness is proved first without this restriction.

For $U$ in a small closed ball about $\bar U$ we have
$\theta<2\bar\theta$, so there is $c>0$ with
\begin{equation}\label{I:margin}
 |D^mM_U(\xi)|\le Ce^{-c|\xi|^2}\mu(\xi)^{1/2},\qquad 0\le m\le4,
\end{equation}
where $D^m$ denotes the $m$th derivative of $U\mapsto M_U$. We call
\eqref{I:margin} the Gaussian margin. The exponent $\varrho$ of
Section~\ref{sec:main} is taken so small that
$\langle\xi\rangle^2e^{2\varrho|\xi|^2}D^mM_U$ is bounded in $\HH$
for $0\le m\le4$ and $U$ in this ball.

We prescribe the initial value
\[
 F^\eps(0,x,\xi)=F^{\rm in}(x/\eps,\xi),\qquad
 F^{\rm in}=M_{\M F^{\rm in}}+k,\qquad \M k=0,
\]
where $\M F^{\rm in}$ takes values in this ball. The prepared trace
\eqref{eq-preparation} is the case $k=0$, with $D_0(U_0)$ small.
In collision coordinates
\begin{equation}\label{eq:frame}
 F(s,y,\xi)=F^\eps(\eps s,\eps y,\xi),\qquad F_s+\xi_1F_y=Q(F,F),
\end{equation}
we write $U=\M F$.

\subsection{Uniqueness in the Gaussian class}
In this subsection, suprema in time are essential suprema.
Let $F$ and $G$ be mild solutions on $[0,T]$ with the same data, and
let $0<b\le1$ be an exponent in \eqref{Gaussian_class} for both. Suppose
that $F(t_0)=G(t_0)$, and let $t_0\le t\le t_1\le T$ with
$t_1-t_0\le b/2$. Since $Q$ is symmetric,
$Q(F,F)-Q(G,G)=Q(F+G,F-G)$, and
\begin{equation}\label{est-Gaussian}
\begin{aligned}
 e^{(b-t+t_0)|\xi|^2}&|Q(F+G,F-G)|(t,x,\xi)\\
 &\le C_b\langle\xi\rangle
 \sup_{[0,T]}\|e^{b|\xi|^2}(F+G)\|_{L^\infty_{x,\xi}}
 \sup_{t_0\le s\le t_1}\|e^{(b-s+t_0)|\xi|^2}(F-G)(s)\|_{L^\infty_{x,\xi}} .
\end{aligned}
\end{equation}
Indeed, $b/2\le b-t+t_0\le b$, and conservation of energy gives
\begin{equation}\label{eq_weight}
 e^{(b-t+t_0)(|\xi|^2-|\xi'|^2-|\xi_*'|^2)}
 =e^{-(b-t+t_0)|\xi_*|^2}\le e^{-b|\xi_*|^2/2}.
\end{equation}
The unprimed products obey the same bound, and
$|\alpha|\le|\xi|+|\xi_*|$.

Subtract the identities \eqref{eq:mild} for $F$ and $G$ started at $t_0$. Between
the times $s$ and $t$ the weight decreases by the factor
$e^{-(t-s)|\xi|^2}$, and $\sup_\xi\langle\xi\rangle e^{-r|\xi|^2}\le
Cr^{-1/2}$ for $0<r\le1$. Hence \eqref{est-Gaussian} gives
\begin{equation}\label{est:uniqueness}
\begin{aligned}
 \sup_{t_0\le t\le t_1}&\|e^{(b-t+t_0)|\xi|^2}(F-G)(t)\|_{L^\infty_{x,\xi}}\\
 &\le\frac{C_b\sqrt{t_1-t_0}}{\eps}
 \sup_{[0,T]}\|e^{b|\xi|^2}(F+G)\|_{L^\infty_{x,\xi}}
 \sup_{t_0\le t\le t_1}\|e^{(b-t+t_0)|\xi|^2}(F-G)(t)\|_{L^\infty_{x,\xi}} .
\end{aligned}
\end{equation}
Choose $t_1-t_0$ small, independently of $t_0$, so that the coefficient
on the right is less than one. Then $F=G$ almost everywhere and,
by \eqref{eq:mild}, at every time in $[t_0,t_1]$. Iteration gives
uniqueness on $[0,T]$.

Reflection of $\xi$, $\xi_*$ and $n$ in a transverse coordinate
preserves \eqref{eq:boltzmann} and \eqref{Gaussian_class}. By uniqueness,
solutions inherit the symmetries of their data. Henceforth we work
in the transversely even subspace unless otherwise indicated.

\subsection{Recovery from the moments and the collision term}
\begin{lemma}\label{lem-collision}
Let $F,G\in\HH$ be transversely even with $\|F-\mu\|_{\HH}+\|G-\mu\|_{\HH}$ sufficiently
small. Then
\begin{equation}\label{est_recovery}
 \|F-G\|_{\HH}\le C\big(|\M F-\M G|
 +\|\langle\xi\rangle^{-1}(Q(F,F)-Q(G,G))\|_{\HH}\big).
\end{equation}
\end{lemma}

For $F,G\in\HH$,
\begin{equation}\label{est:bilinear}
 \|\langle\xi\rangle^{-1}Q^\pm(F,G)\|_{\HH}\le C\|F\|_{\HH}\|G\|_{\HH}.
\end{equation}
Indeed, let $f=F/\sqrt\mu$ and $g=G/\sqrt\mu$. Since
$\mu'\mu_*'=\mu\mu_*$ and $|\alpha|\le\langle\xi\rangle(1+|\xi_*|)$,
the Cauchy--Schwarz inequality in $(\xi_*,n)$ gives
\begin{equation}\label{eqtn-gain}
 \|\langle\xi\rangle^{-1}Q^+(F,G)\|_{\HH}^2
 \le C\iiint\big(|f'g_*'|^2+|g'f_*'|^2\big)\,d\xi\,d\xi_*\,dn .
\end{equation}
For fixed $n$ the map $(\xi,\xi_*)\mapsto(\xi',\xi_*')$ is an
orthogonal involution. Hence each term on the right equals
$4\pi\|F\|_{\HH}^2\|G\|_{\HH}^2$. For the loss term,
$|\nu_G|\le C\langle\xi\rangle\|G\|_{\HH}$.

On $\{f:\langle\xi\rangle f\in\HH\}$, define $\nu$ and $K_\mu$ by
\begin{equation}\label{eq:linearization}
 -2Q(\mu,f)=\nu f-K_\mu f,\qquad
 \nu=\nu_\mu,\qquad K_\mu f=2Q^+(\mu,f)-\nu_f\mu .
\end{equation}
On the full velocity space, for hard spheres,
\begin{equation}\label{eq_null}
 \nu\asymp\langle\xi\rangle,\quad
 K_\mu\text{ is compact on }\HH,\quad
 \ker(\nu-K_\mu)=\mu\operatorname{span}\{1,\xi_1,\xi_2,\xi_3,|\xi|^2\};
\end{equation}
see (1.17)--(1.20) and the text following (1.20) of \cite{EGKM}, where the operators act on
$f/\sqrt\mu$. In the variable $(\xi-\bar ue_1)/\sqrt{\bar\theta}$, the
operator is $c_*\bar\rho\sqrt{\bar\theta}$ times the linearization at
unit density, unit temperature and zero velocity; the factor $2$ in
\eqref{eq:linearization} cancels the factor $\frac12$ in
\eqref{eqtn-hard-spheres}.

\begin{proof}[Proof of Lemma~\ref{lem-collision}]
For transversely even $f\in\HH$ we first show
\begin{equation}\label{est-linear}
 \|f\|_{\HH}\le C\big(|\M f|+\|f-\nu^{-1}K_\mu f\|_{\HH}\big).
\end{equation}
Otherwise there are transversely even unit vectors $f_j$ with $\M f_j\to0$ and
$f_j-\nu^{-1}K_\mu f_j\to0$. Since $\nu^{-1}K_\mu$ is compact, a subsequence
converges to a unit vector $f=\nu^{-1}K_\mu f$. By \eqref{eq_null} and
parity, $f/\mu$ is a combination of $1$, $\xi_1$ and $|\xi|^2$, and
$\M f=0$ forces $f=0$, a contradiction.

By \eqref{est:bilinear}, $\nu^{-1}$ times \eqref{eq:linearization}
extends to all of $\HH$, and
\begin{equation}\label{eqtn_remainder}
 (\mathbf I-\nu^{-1}K_\mu)(F-G)=\frac{Q(G,G)-Q(F,F)}{\nu}
 +\frac{Q(F+G-2\mu,F-G)}{\nu}.
\end{equation}
The last term has norm at most
$C(\|F-\mu\|_{\HH}+\|G-\mu\|_{\HH})\|F-G\|_{\HH}$. Apply
\eqref{est-linear} to $F-G$ and absorb this term.
\end{proof}

\subsection{The two derivatives}
\begin{proposition}\label{prop_derivatives}
Let $F\in C([0,S];\mathcal D')$ be a transversely even distributional
solution of \eqref{eq:frame} with $F(0)=F^{\rm in}$. Suppose
\begin{equation}\label{est-two-derivatives}
 \mathop{\rm ess\,sup}_{0<s<S}
 \big(\|F_y(s)\|_{L^1_y\HH}+\|F_s(s)\|_{L^1_y\HH}\big)\le\eta .
\end{equation}
If $\|F^{\rm in}-\mu\|_{L^\infty_y\HH}+\eta$ is sufficiently small,
then for $U^\eps=\M F^\eps$ and $0\le t,t'\le\eps S$,
\begin{align}
 \|F^\eps(t)-\mu\|_{L^\infty_x\HH}+\|U^\eps(t)-\bar U\|_{L^\infty_x}
 &\le C\big(\|F^{\rm in}-\mu\|_{L^\infty_y\HH}+\eta\big),\label{I:amplitude}\\
 \TV_x(F^\eps(t);\HH)+\TV_x(U^\eps(t))
 +\eps^{-1}\|F^\eps(t)-M_{U^\eps(t)}\|_{L^1_x\HH}
 &\le C\eta,\label{I:variation}\\
 \|F^\eps(t)-F^\eps(t')\|_{L^1_x\HH}+\|U^\eps(t)-U^\eps(t')\|_{L^1_x}
 &\le C\eta|t-t'|.\label{I:time}
\end{align}
The constants are independent of $S$ and $\eps$.
\end{proposition}

\begin{proof}
For every $s\in[0,S]$, distributional continuity and
\eqref{est-two-derivatives} give
\begin{equation}\label{eq-increment}
 F(s)-F(0)=\int_0^s\partial_rF(r)\,dr\quad\text{in }L^1_y\HH .
\end{equation}
For mild solutions in the Gaussian class this continuity follows by
testing \eqref{eq:mild} against compactly supported smooth functions.

\emph{Amplitude.}
For almost every $s$, by \eqref{eq-increment}, there are
$y_j\to-\infty$ with $\|F(s,y_j)-F(0,y_j)\|_{\HH}\to0$. Integrating
$F_y(s)$ from $y_j$ gives
\begin{equation}\label{bound-amplitude-collision}
 \|F(s)-\mu\|_{L^\infty_y\HH}
 \le\|F(0)-\mu\|_{L^\infty_y\HH}+\|F_y(s)\|_{L^1_y\HH}
 \le\|F^{\rm in}-\mu\|_{L^\infty_y\HH}+\eta .
\end{equation}
By continuity in $L^1_{\rm loc}(\R;\HH)$, this holds at every time.
Since $|\M f|\le C\|f\|_{\HH}$, taking moments keeps $U$ in the ball
of \eqref{I:margin} and gives \eqref{I:amplitude}.

\emph{Relaxation.}
For small data, Lemma~\ref{lem-collision} applies to $F$ and $M_U$,
which have the same moments, and $Q(M_U,M_U)=0$. By
\eqref{est:bilinear}, \eqref{est-two-derivatives} and
\eqref{bound-amplitude-collision}, the equation divided by
$\langle\xi\rangle$ holds in $L^1_{\rm loc}(ds\,dy;\HH)$. Hence, for
almost every $(s,y)$,
\begin{equation}\label{est-instant}
 \|F-M_U\|_{\HH}
 \le C\|\langle\xi\rangle^{-1}(F_s+\xi_1F_y)\|_{\HH}
 \le C\big(\|F_s\|_{\HH}+\|F_y\|_{\HH}\big).
\end{equation}
In physical variables
\begin{equation}\label{eq_lab}
 \eps\partial_xF^\eps=F_y,\qquad
 \eps\partial_tF^\eps=F_s,\qquad dx=\eps\,dy ,
\end{equation}
so \eqref{est-two-derivatives} and \eqref{est-instant} give, for
almost every $t$,
\begin{equation}\label{est:lab}
 \|\partial_xF^\eps(t)\|_{L^1_x\HH}
 +\|\partial_tF^\eps(t)\|_{L^1_x\HH}
 +\eps^{-1}\|F^\eps(t)-M_{U^\eps(t)}\|_{L^1_x\HH}
 \le C\eta .
\end{equation}
By \eqref{eq-increment}, $\|F^\eps(t)-F^\eps(t')\|_{L^1_x\HH}\le
\eta|t-t'|$, and taking moments gives \eqref{I:time}. By
\eqref{est:lab} and lower semicontinuity of the variation, the
variation bounds in \eqref{I:variation} hold at every time. By Fatou's lemma and continuity in $L^1_{\rm loc}(dx;\HH)$, the relaxation bound also
holds at every time, including $t=0$.
\end{proof}

At $t=0$, \eqref{I:variation} gives $\|k\|_{L^1_y\HH}\le C\eta$.
For the prepared trace \eqref{eq-preparation} the initial amplitude
is at most $C\|U_0-\bar U\|_\infty$, and \eqref{est-two-derivatives}
will be used with $\eta=C\TV_x(U_0)$.

\subsection{Weighted norms and collision estimates}
Let $I_i=(i,i+1)$, $i\in\mathbb Z$. A time strip $J$ is the
intersection of $[n,n+1]$, $n\in\mathbb Z$, with the time interval
under consideration. Put
\begin{align}
 \mathcal V&=L^2(\nu\mu^{-1}d\xi),\qquad
 \mathcal V'=L^2(\nu^{-1}\mu^{-1}d\xi),\qquad
 |f|_j=\sum_i\|f\|_{H^j(I_i;\HH)},\notag\\
 X_{j,i}(f;J)&=\sup_{s\in J}\|f(s)\|_{H^j(I_i;\HH)}
        +\|f\|_{L^2(J;H^j(I_i;\mathcal V))},\qquad
 Y_{j,i}(f;J)=\|f\|_{L^2(J;H^j(I_i;\mathcal V'))},\notag\\
 X_j(f;J)&=\sum_iX_{j,i}(f;J),\qquad
 Y_j(f;J)=\sum_iY_{j,i}(f;J),\qquad
 X_j(f)=\sup_JX_j(f;J).\label{kg16-X}
\end{align}
Then $\mathcal V'$ is the dual of $\mathcal V$ with respect to the
inner product of $\HH$. Derivatives are taken on $\R$ before restriction to the cells; the supremum in time
includes both one-sided traces at a jump; for moment fields, $|\cdot|_j$ uses the
Euclidean norm.

We have
\begin{equation}\label{est_formQ}
 \|Q(f,g)\|_{\mathcal V'}
 \le C\big(\|f\|_{\mathcal V}\|g\|_\HH+\|f\|_\HH\|g\|_{\mathcal V}\big).
\end{equation}
Indeed, each of $Q^\pm(f,g)$ is the average of two products
integrated against $c_*|\alpha|\,d\xi_*\,dn$, a measure under which
$\mu_*$ has integral $\nu$. The Cauchy--Schwarz inequality with
weight $\mu_*$ and convexity of the square give
\begin{equation}\label{eq-form-integral}
 \|Q^\pm(f,g)\|_{\mathcal V'}^2
 \le 2\pi c_*\iint|\xi-\xi_*|\,
 \frac{|fg_*|^2}{\mu\mu_*}\,d\xi\,d\xi_* .
\end{equation}
Here, reversing the collision, which preserves
$|\alpha|\,d\xi\,d\xi_*\,dn$ and $\mu\mu_*$, moves the gain products
to unprimed velocities, and interchanging $\xi$ and $\xi_*$
identifies the two products. By Jensen's inequality
$\nu(\xi)\ge2\pi c_*\bar\rho|\xi-\bar ue_1|$, so
$2\pi c_*\bar\rho|\xi-\xi_*|\le\nu(\xi)+\nu(\xi_*)$, and
\eqref{eq-form-integral} gives \eqref{est_formQ}.

For $\varrho\le\beta\le2\varrho$, uniformly in $\beta$,
\begin{align}
 \big\|e^{\beta|\xi|^2}Q(f,g)\big\|_{\mathcal V'}
 &\le C\big(\|e^{\beta|\xi|^2}f\|_{\mathcal V}\|e^{\beta|\xi|^2}g\|_\HH
 +\|e^{\beta|\xi|^2}f\|_\HH\|e^{\beta|\xi|^2}g\|_{\mathcal V}\big),
 \notag\\
 \big\|e^{\beta|\xi|^2}Q(f,g)
 &-Q\big(e^{\beta|\xi|^2}f,e^{\beta|\xi|^2}g\big)\big\|_{\mathcal V'}
 \notag\\
 &\le C\varrho\big(\|e^{\beta|\xi|^2}f\|_{\mathcal V}\|e^{\beta|\xi|^2}g\|_\HH
 +\|e^{\beta|\xi|^2}f\|_\HH\|e^{\beta|\xi|^2}g\|_{\mathcal V}\big),
 \label{kg16-weight}\\
 \big\|\nu^{-1}e^{\beta|\xi|^2}Q(f,g)\big\|_{\HH}
 &\le C\|e^{\beta|\xi|^2}f\|_{\HH}\|e^{\beta|\xi|^2}g\|_{\HH}.
 \notag
\end{align}
Since
$|\xi|^2+|\xi_*|^2=|\xi'|^2+|\xi_*'|^2$, in each product the weight
passes to both arguments at the cost of a factor
$e^{-\beta|\xi_*|^2}\le1$. Hence
$e^{\beta|\xi|^2}|Q^\pm(f,g)|\le
Q^\pm(e^{\beta|\xi|^2}|f|,e^{\beta|\xi|^2}|g|)$, which gives the
first bound as in the proof of \eqref{est_formQ} and the last by
\eqref{est:bilinear} and $\nu\asymp\langle\xi\rangle$. In the difference
the factor is $1-e^{-\beta|\xi_*|^2}\le2\varrho|\xi_*|^2$. On the
Gaussian side of the Cauchy--Schwarz inequality it replaces $\nu$ by
$C\varrho^2\int|\xi-\xi_*|\,|\xi_*|^4\mu_*\,d\xi_*\le C\varrho^2\nu$,
which gives the second bound. Since
$(K_\mu-\nu)(e^{\beta|\xi|^2}v)=2Q(\mu,e^{\beta|\xi|^2}v)$ and
$\|(e^{\beta|\xi|^2}-1)\mu\|_{\mathcal V}\le C\varrho$, the
second bound and \eqref{est_formQ} give
\begin{equation}\label{kg42:tilt}
 \|2e^{\beta|\xi|^2}Q(\mu,v)-(K_\mu-\nu)(e^{\beta|\xi|^2} v)\|_{\mathcal V'}
 \le C\varrho\|e^{\beta|\xi|^2} v\|_{\mathcal V}.
\end{equation}
For $0\le\beta\le2\varrho$ and $w\in\HH$, we also have
\begin{equation}\label{kg152:moment-tilt}
 |\M((1-e^{-\beta|\xi|^2})w)|\le C\varrho\|w\|_\HH .
\end{equation}
This follows from $1-e^{-\beta|\xi|^2}\le2\varrho|\xi|^2$ and
Cauchy--Schwarz against the Gaussian in the moment integrals.
On each cell and each strip,
\begin{equation}\label{local:product}
 Y_{0,i}(e^{\beta|\xi|^2}Q(u,v);J)
 \le CX_{1,i}(e^{\beta|\xi|^2} u;J)\,X_{0,i}(e^{\beta|\xi|^2} v;J).
\end{equation}
Indeed, in the first bound of \eqref{kg16-weight} put
$e^{\beta|\xi|^2} u$ in $L^2_sL^\infty_y\mathcal V$ in the first term
and in $L^\infty_{s,y}\HH$ in the second, and use
$H^1(I_i)\subset L^\infty(I_i)$. By symmetry and
the product rule, the same bound holds at orders $j=1,2$ with both
factors in $X_{j,i}$. Since no embedding in time is used, the constant
does not depend on the length of the strip.

\subsection{Free transport with loss}
\begin{lemma}[Transport energy]\label{kg152:transport}
Let $c=c(\xi)$ be real with $|c|\le C\nu$. On the open steps of a
finite time partition let $u$ satisfy
$(\partial_s+c\partial_y)u=R$ with $u\in L^2_{s,y}\mathcal V$,
$R\in L^2_{s,y}\mathcal V'$ and continuous $L^2_y\HH$ traces
on each closed step. Write $\|\cdot\|_2=\|\cdot\|_{L^2_y\HH}$.
Then on the steps
\[
 \tfrac12\partial_s\|u\|_2^2=\operatorname{Re}\int\langle R,u\rangle\,dy.
\]
If the updates satisfy $\|u_j^+-b_j\|_2\le\|u_j^-\|_2$, then
\[
 \|u_j^+\|_2^2-\|u_j^-\|_2^2\le2\|u_j^+\|_2\|b_j\|_2 .
\]
The same identities and inequality hold at a fixed spatial
frequency $\eta$, with $\partial_s+\mathrm i\eta c$ in place of
$\partial_s+c\partial_y$ and the spatial norms and integral omitted.
In either setting, if $R=-\nu u+G$, then
\begin{equation}\label{kg152:loss}
 \sup_s\|u(s)\|_2+\|u\|_{L^2_{s,y}\mathcal V}
 \le C\left(\|u(0-)\|_2+\sum_j\|b_j\|_2+\|G\|_{L^2_{s,y}\mathcal V'}\right),
\end{equation}
uniformly in the duration, the updates and (in the frequency
version) $\eta$. Both traces at each update are included.
\end{lemma}
\begin{proof}
The shear $u(s,y+sc(\xi),\xi)$ preserves the spatially integrated
velocity norms. Testing the equation after translation in $y$
(first on bounded velocity support) gives its time derivative
as the same shear of $R$ in $L^2_{s,y}\mathcal V'$. The Hilbert triple energy identity
therefore applies. At a fixed frequency the derivative lies in
$L^2_s\mathcal V'$ and the term $\mathrm i\eta c$ has zero real
part. The jump inequality follows by expanding the square of
$u_j^+-b_j$. For the loss equation, Young's inequality gives
$\partial_s\|u\|_2^2+\|u\|_{L^2_y\mathcal V}^2
\le\|G\|_{L^2_y\mathcal V'}^2$ on each step. Sum up to either
trace at $t$, taking the initial value at $0-$; the jump cost is
at most $2\sup_s\|u(s)\|_2\sum_j\|b_j\|_2$. Taking the supremum
of the energy and the integral at the final time, then absorbing
by Young's inequality, proves \eqref{kg152:loss}.
\end{proof}

For $z(0)\in L^2_y\HH$ and $f\in L^2_{s,y}\mathcal V'$, solve
$(\partial_s+\xi_1\partial_y+\nu)z=f$ along characteristics on $[0,S]$.
Lemma~\ref{kg152:transport} with no updates, using the step
inequality before the final Young estimate, gives
\begin{equation}\label{est_free}
 \sup_s\|z(s)\|_{L^2_y\HH}^2+\|z\|_{L^2_{s,y}\mathcal V}^2
 \le2\big(\|z(0)\|_{L^2_y\HH}^2+\|f\|_{L^2_{s,y}\mathcal V'}^2\big),
\end{equation}
first for bounded velocity support and then by completion in
$C([0,S];L^2_y\HH)\cap L^2_{s,y}\mathcal V$. Moreover, uniformly in $S$,
\begin{equation}\label{local:loss}
 X_j(z)\le C\big(|z(0)|_j+\sup_JY_j(f;J)\big),\qquad 0\le j\le2 .
\end{equation}
To see this, fix a small $\lambda>0$ and apply \eqref{est_free} to
$\chi_{ni}\partial_y^kz$ for $0\le k\le j$, where
$\chi_{ni}=e^{-\lambda(\langle s-n\rangle+\langle y-i\rangle)}$.
Since $1+|\xi_1|\le C\nu$, the commutator costs
$C\lambda\|\chi_{ni}\partial_y^kz\|_{L^2_{s,y}\mathcal V}$ and is
absorbed. On $[n,n+1]\times I_i$ we have
$\chi_{ni}\ge e^{-2\sqrt2\lambda}$, and on $[m,m+1]\times I_l$,
$\chi_{ni}\le e^{2\lambda-\lambda(|m-n|+|l-i|)}$. Summing over $i$ gives,
for $J_n=[n,n+1]\cap[0,S]$,
\[
 X_j(z;J_n)\le C\Big(e^{-\lambda n}|z(0)|_j+
       \sum_me^{-\lambda|m-n|}Y_j(f;J_m)\Big),
\]
and the supremum over $n$ gives \eqref{local:loss}. After a time
translation, \eqref{local:loss} also holds on an interval of length
at most one, with the incoming value at its left end. By
\eqref{est_free}, $z\in C([0,S];H^j_y\HH)$ for these data.

\begin{lemma}\label{kg152:finite-energy}
Suppose $u\in C_sL^2_y\HH\cap L^2_{s,y}\mathcal V$ solves
\[
 (\partial_s+\xi_1\partial_y+\nu)u
 = K_\mu u+2Q(A-\mu,u)+bu+G ,
\]
where $G\in L^2_{s,y}\mathcal V'$ and
$\|A-\mu\|_{L^\infty_{s,y}\mathcal V}+\|b/\nu\|_\infty$
is sufficiently small. Then
\begin{equation}\label{kg152:finite}
 \partial_s\|u\|_{L^2_y\HH}^2+c\|u\|_{L^2_y\mathcal V}^2
 \le C\|u\|_{L^2_y\HH}^2+C\|G\|_{L^2_y\mathcal V'}^2 .
\end{equation}
\end{lemma}
\begin{proof}
By \eqref{est_formQ}, the collision perturbation is bounded in
$L^2_y\mathcal V'$ by $C\|A-\mu\|_{L^\infty_y\mathcal V}
\|u\|_{L^2_y\mathcal V}$. The multiplication term costs
$\|b/\nu\|_\infty\|u\|_{L^2_y\mathcal V}$. Thus the regular
transport source lies in $L^2_{s,y}\mathcal V'$.
Apply Lemma~\ref{kg152:transport}, absorb these two perturbations
in the loss term, bound $K_\mu$ on $\HH$ by \eqref{eq_null},
and use Young's inequality on the source.
\end{proof}
The constants in \eqref{kg152:finite} are independent of the
interval length, but its Gronwall estimate is only a finite-time
estimate.

\subsection{Local evolution}\label{sec_initial}
At positive times the distribution may differ from the Maxwellian of
its moments, so we allow the initial value to have a microscopic
component.
In this subsection we work in collision coordinates; solutions are distributional
and may change sign. For a real initial value $F^{\rm in}(y,\xi)$ put
\begin{equation}\label{new:generaldata}
\begin{aligned}
 \mathfrak v(F^{\rm in})&=|\partial_y\M F^{\rm in}|_1+|e^{3\varrho|\xi|^2/2}(F^{\rm in}-M_{\M F^{\rm in}})|_2,
 \qquad
 \mathfrak n(F^{\rm in})=\|\M F^{\rm in}-\bar U\|_\infty+\mathfrak v(F^{\rm in}),\\
 M^{\rm in}(y,\xi)&=M_{(\phi*\M F^{\rm in})(y)}(\xi),\qquad
 (\phi*\M F^{\rm in})(y)=\int_\R\phi(y-z)\,\M F^{\rm in}(z)\,dz .
\end{aligned}
\end{equation}
The moments of $F^{\rm in}$ may have distinct end states. The reference state
$M^{\rm in}$ is the Maxwellian of these moments averaged over unit length.
It does not depend on time, $Q(M^{\rm in},M^{\rm in})=0$, and $F^{\rm in}-M^{\rm in}$ is square
integrable. The average bounds the third derivatives of the moments
of $M^{\rm in}$, which enter the source term of the equation for
$F-M^{\rm in}$.

\begin{proposition}\label{prop-local}
There are $\tau>0$ and $C$, independent of $F^{\rm in}$, such that for
sufficiently small $\mathfrak n(F^{\rm in})$ the problem
\begin{equation}\label{local:problem}
 F_s+\xi_1F_y=Q(F,F),\qquad F(0)=F^{\rm in}=M_{\M F^{\rm in}}+k,\qquad \M k=0,
\end{equation}
has a solution on $[0,\tau]$ with
$e^{3\varrho|\xi|^2/2}(F-M^{\rm in})\in C([0,\tau];H^2_y\HH)$ and
\begin{align}
 X_2(e^{3\varrho|\xi|^2/2}(F-M^{\rm in}))+X_1(e^{3\varrho|\xi|^2/2}F_y)+X_1(e^{\varrho|\xi|^2}F_s)
 &\le C\mathfrak v(F^{\rm in}),\label{est:localBV}\\
 |F_s(s)+\xi_1F^{\rm in}_y-Q(F^{\rm in},F^{\rm in})|_0&\le Cs\,\mathfrak v(F^{\rm in}),
 \qquad 0\le s\le\tau,\label{est-time-trace}
\end{align}
with the norms $X_j$ taken on $[0,\tau]$.
On every interval $[0,S]$ there is at most one solution with initial
value $F^{\rm in}$ such that
\begin{equation}\label{local:unique}
 F-M^{\rm in}\in C([0,S];L^2_y\HH)\cap L^2([0,S];L^2_y\mathcal V)
\end{equation}
and $\sup_{s,y}\|e^{3\varrho|\xi|^2/2}(F-\mu)\|_\HH$ lies below a threshold
independent of $F^{\rm in}$ and $S$. If $F^{\rm in}\ge0$, then $F\ge0$ on $[0,\tau]$.
\end{proposition}

\begin{proof}
\emph{Bounds on the data.} Let $V(y)$ be a moment profile with
$\|V-\bar U\|_\infty+|V_y|_1$ sufficiently small. Then for every
moment field $h$
\begin{equation}\label{new:chain}
 |e^{3\varrho|\xi|^2/2} DM_Vh|_j\le C|h|_j,\qquad j=1,2 .
\end{equation}
Indeed,
\begin{equation}\label{new:chain-rule}
 \partial_y^2(DM_Vh)=DM_Vh_{yy}+2D^2M_V[V_y,h_y]
 +D^2M_V[V_{yy},h]+D^3M_V[V_y,V_y,h],
\end{equation}
and each term is bounded on $I_i$ by \eqref{I:margin} and
$H^1(I_i)\subset L^\infty(I_i)$ applied to the factors with at most
one derivative; the case $j=1$ is simpler. If $V$ and $\widetilde V$
satisfy the smallness condition with half the threshold, integration
along the segment between them gives
$|e^{3\varrho|\xi|^2/2}(M_V-M_{\widetilde V})|_2\le C|V-\widetilde V|_2$.
Since $\operatorname{supp}\phi\subset[-1,1]$, every profile $V$
satisfies
\[
 |V-\phi*V|_0\le2|V_y|_0,\qquad
 |V_y-\phi*V_y|_1\le3|V_y|_1,\qquad
 (\phi*V)_{yyy}=\phi'*V_{yy}.
\]
With $V=\M F^{\rm in}$, \eqref{new:chain} and \eqref{I:margin} give
\begin{equation}\label{kg42:initial}
 |e^{3\varrho|\xi|^2/2}(F^{\rm in}-M^{\rm in})|_2+|e^{3\varrho|\xi|^2/2} F^{\rm in}_y|_1+
 \sum_i\|e^{3\varrho|\xi|^2/2}\,\xi_1\partial_yM^{\rm in}\|_{H^2(I_i;\mathcal V')}
 \le C\mathfrak v(F^{\rm in}).
\end{equation}
Moreover,
\begin{equation}\label{new:geninput}
 |F^{\rm in}_y|_1+|e^{\varrho|\xi|^2}(\xi_1F^{\rm in}_y-Q(F^{\rm in},F^{\rm in}))|_1\le C\mathfrak v(F^{\rm in}).
\end{equation}
Indeed, $Q(M_{\M F^{\rm in}},M_{\M F^{\rm in}})=0$ gives
$Q(F^{\rm in},F^{\rm in})=Q(F^{\rm in}+M_{\M F^{\rm in}},F^{\rm in}-M_{\M F^{\rm in}})$, and the last bound of
\eqref{kg16-weight}, applied also to the $y$-derivative, gives
\[
 |\nu^{-1}e^{3\varrho|\xi|^2/2}Q(F^{\rm in},F^{\rm in})|_1
 \le C\sup_i\|e^{3\varrho|\xi|^2/2}(F^{\rm in}+M_{\M F^{\rm in}})\|_{H^1(I_i;\HH)}\,
 |e^{3\varrho|\xi|^2/2}(F^{\rm in}-M_{\M F^{\rm in}})|_1 .
\]
Now use \eqref{kg42:initial}, $|\xi_1|\le C\nu$ and the boundedness of
$\nu e^{-\varrho|\xi|^2/2}$.

\emph{Construction.} Since $\partial_sM^{\rm in}=0$ and $Q(M^{\rm in},M^{\rm in})=0$,
we have $Q(F,F)=2Q(\mu,F-M^{\rm in})+Q(F+M^{\rm in}-2\mu,F-M^{\rm in})$, and
\eqref{local:problem} becomes
\begin{equation}\label{kg42:loc}
\begin{split}
 (\partial_s+\xi_1\partial_y+\nu)\big(e^{3\varrho|\xi|^2/2}(F-M^{\rm in})\big)
 &=K_\mu\big(e^{3\varrho|\xi|^2/2}(F-M^{\rm in})\big)-e^{3\varrho|\xi|^2/2}\xi_1\partial_yM^{\rm in}\\
 &\quad+e^{3\varrho|\xi|^2/2}Q(F+M^{\rm in}-2\mu,F-M^{\rm in})\\
 &\quad+\big[2e^{3\varrho|\xi|^2/2}Q(\mu,F-M^{\rm in})\\
 &\qquad-(K_\mu-\nu)\big(e^{3\varrho|\xi|^2/2}(F-M^{\rm in})\big)\big].
\end{split}
\end{equation}
Let $J=[0,\tau]$ with $\tau\le1$. In $Y_2(\,\cdot\,;J)$ the term with
$K_\mu$ and the bracket cost $C(\sqrt\tau+\varrho)X_2(e^{3\varrho|\xi|^2/2}(F-M^{\rm in});J)$ by
\eqref{eq_null} and \eqref{kg42:tilt}. By \eqref{I:margin},
$\sup_iX_{2,i}(e^{3\varrho|\xi|^2/2}(M^{\rm in}-\mu);J)\le C\mathfrak n(F^{\rm in})$, so by
\eqref{local:product} the collision term costs
\[
 C\big(\mathfrak n(F^{\rm in})+X_2(e^{3\varrho|\xi|^2/2}(F-M^{\rm in});J)\big)X_2(e^{3\varrho|\xi|^2/2}(F-M^{\rm in});J),
\]
with Lipschitz constant $C(\mathfrak n(F^{\rm in})+r)$ on a ball
of radius $r$ by bilinearity. The source and the initial value cost $C\mathfrak v(F^{\rm in})$ by \eqref{kg42:initial}. Take $\varrho$ and $\tau$ small, and then the size of the data. Freeze $F$ on the
right of \eqref{kg42:loc} and solve with datum $F^{\rm in}$. By \eqref{local:loss},
this map is a contraction on the set of $F$ with $e^{3\varrho|\xi|^2/2}(F-M^{\rm
in})\in C(J;H^2_y\HH)$ and $X_2(e^{3\varrho|\xi|^2/2}(F-M^{\rm in});J)\le C\mathfrak
v(F^{\rm in})$. Its fixed point
satisfies $e^{3\varrho|\xi|^2/2}(F-M^{\rm in})\in C(J;H^2_y\HH)$, and $\tau$ does not depend
on $F^{\rm in}$.

\emph{Uniqueness.} Let $F$ and $\widetilde F$ be two solutions on
$[0,S]$ as in the proposition, and put $z=F-\widetilde F$. Then
$z(0)=0$, $z\in C([0,S];L^2_y\HH)\cap L^2([0,S];L^2_y\mathcal V)$ by
\eqref{local:unique}, and
\[
 (\partial_s+\xi_1\partial_y+\nu)z=K_\mu z+Q(F+\widetilde F-2\mu,z).
\]
Since $\nu^{1/2}\le C_\varrho e^{3\varrho|\xi|^2/2}$, the
smallness assumed after \eqref{local:unique} gives the coefficient
required in Lemma~\ref{kg152:finite-energy} with
$A=(F+\widetilde F)/2$, $b=0$ and $G=0$. Gronwall's inequality
with zero initial value gives $z=0$ on every finite $[0,S]$.

\emph{The derivatives.} Since $F_y=\partial_yM^{\rm in}+\partial_y(F-M^{\rm in})$,
\eqref{new:chain}, \eqref{I:margin} and the construction give
$X_1(e^{3\varrho|\xi|^2/2}F_y)\le C\mathfrak v(F^{\rm in})$. Since
$F_s=Q(F+M^{\rm in},F-M^{\rm in})-\xi_1F_y$, the last bound of \eqref{kg16-weight}
and the boundedness of $\nu^{3/2}e^{-\varrho|\xi|^2/2}$ give
\[
 X_1(e^{\varrho|\xi|^2}F_s)\le C_\varrho\big(X_1(e^{3\varrho|\xi|^2/2}F_y)+X_2(e^{3\varrho|\xi|^2/2}(F-M^{\rm in}))\big)
 \le C_\varrho\mathfrak v(F^{\rm in}).
\]
The same estimates for differences give
$e^{\varrho|\xi|^2}F_s\in C([0,\tau];H^1_y\HH)$, and the first-order cell sums of $e^{3\varrho|\xi|^2/2}F_y$ and
$e^{\varrho|\xi|^2}F_s$ are continuous in time by dominated convergence. Hence the
increments of $F$ are $C^1$ in time with values in
$H^1_y\mathcal V$. Differentiating the equation in $y$ and in $s$,
with the product rule in $L^2_y\mathcal V'$, gives for $g=F_y$ and
$g=F_s$
\begin{equation}\label{eqtn-linearized}
 \partial_sg+\xi_1\partial_yg=2Q(F,g),
\end{equation}
with initial values $F^{\rm in}_y$ and $Q(F^{\rm in},F^{\rm in})-\xi_1F^{\rm in}_y$. Since $\M Q=0$, the
moments $U=\M F$ satisfy
\begin{equation}\label{eq-current-sign}
 -U_s=\M(\xi_1\partial_yF).
\end{equation}
Finally, $F_s(s)+\xi_1F^{\rm in}_y-Q(F^{\rm in},F^{\rm in})=F_s(s)-F_s(0)$. By
\eqref{eqtn-linearized}, the last bound of \eqref{kg16-weight} with
$e^{\varrho|\xi|^2}$ and the boundedness of $\nu e^{-\varrho|\xi|^2}$,
\[
 |\partial_sF_s(s)|_0\le|\xi_1\partial_yF_s(s)|_0+2|Q(F,F_s)(s)|_0
 \le C_\varrho|e^{\varrho|\xi|^2}F_s(s)|_1\le C\mathfrak v(F^{\rm in}).
\]
Integration gives \eqref{est-time-trace}.

\emph{Positivity.} Assume $F^{\rm in}\ge0$. Since $M^{\rm in}\ge0$, we have
$F_-\le|F-M^{\rm in}|$, so
$F_-\in C([0,\tau];L^2_y\HH)\cap L^2([0,\tau];L^2_y\mathcal V)$ and
$F_-(0)=0$. By \eqref{est:localBV} and $H^1(I_i)\subset L^\infty(I_i)$,
$\sup_{s,y}\|e^{3\varrho|\xi|^2/2}(F-\mu)\|_\HH\le C\mathfrak n(F^{\rm in})$. Thus
$\nu_F\ge\nu/2$ and
$\sup_{s,y}\|F_+-\mu\|_{\mathcal V}\le C_\varrho\mathfrak n(F^{\rm in})$.
By \eqref{est_formQ} the collision term is locally integrable, so $F$
is absolutely continuous in time along almost every characteristic,
and the chain rule applies to $\tfrac12F_-^2$ with a spatial cutoff.
Write $F=F_+-F_-$ in $Q^+(F,F)$. The gains $Q^+(F_+,F_+)$ and $Q^+(F_-,F_-)$ contribute nonpositively to the balance
of $\frac12\|F_-\|^2$. In the mixed gain write
$F_+=\mu+(F_+-\mu)$ and use $2Q^+(\mu,g)=K_\mu g+\nu_g\mu$ and
\eqref{eq-form-integral}. This gives
\begin{equation}\label{new:negative}
 \tfrac12\partial_s\|F_-\|_{L^2_y\HH}^2+
 \tfrac12\|F_-\|_{L^2_y\mathcal V}^2
 \le C\|F_-\|_{L^2_y\HH}^2+
 C_\varrho\mathfrak n(F^{\rm in})\|F_-\|_{L^2_y\mathcal V}^2 .
\end{equation}
The mixed gain has an integrable majorant by the same bounds, and the
cutoff error vanishes since $|\xi_1|\le C\nu$ and
$F_-\in L^2_{s,y}\mathcal V$. Absorbing the last term of \eqref{new:negative}
and applying Gronwall's inequality, we obtain $F_-=0$.
\end{proof}

\subsection{Prepared data}
For the prepared trace \eqref{eq-preparation} with $D_0(U_0)$
sufficiently small, $F^{\rm in}=M_{U(0)}$, where
\begin{equation}\label{eq_scaled_data}
 U(0,y)=(\phi_\ell*U_0)(\eps y)=[\phi_{\ell/\eps}*U_0(\eps\,\cdot\,)](y).
\end{equation}
For all $\ell,\eps>0$ the function
\begin{equation}\label{est-envelope}
\begin{aligned}
 \psi_\ell^\eps(y)&=\frac{\eps}{2\ell}\int_\R e^{-\eps|y-z|/\ell}
                         \,d|D[U_0(\eps\,\cdot)]|(z)
 \quad\text{satisfies}\\
 \|\psi_\ell^\eps\|_1&=\TV_x(U_0),\qquad
 \frac{2\ell}{\eps}\|\psi_\ell^\eps\|_\infty\le\TV_x(U_0),\qquad
 \psi_\ell^\eps(y')\le e^{\eps|y-y'|/\ell}\psi_\ell^\eps(y).
\end{aligned}
\end{equation}
Since $\partial_y^jU(0)=\phi_{\ell/\eps}^{(j-1)}*D[U_0(\eps\,\cdot)]$
and $\operatorname{supp}\phi\subset[-1,1]$,
\begin{equation}\label{est_W}
 |\partial_y^jU(0)|\le C(\ell/\eps)^{1-j}\psi_\ell^\eps,\qquad 1\le j\le4.
\end{equation}
Fix $b$ with $1/(4\bar\theta)<b<\inf_U1/(2\theta(U))$, the infimum
taken over the ball of \eqref{I:margin}; constants below depend on
$b$. On this ball the derivatives of $M_U$ through order four are
bounded by $Ce^{-b|\xi|^2}$. The chain rule, \eqref{est_W} and
$(\ell/\eps)\|\psi_\ell^\eps\|_\infty\le\TV_x(U_0)/2$ give
\begin{equation}\label{initial-profile}
 |M_{U(0)}|\le Ce^{-b|\xi|^2},\qquad
 |\partial_y^jM_{U(0)}|\le C(\ell/\eps)^{1-j}\psi_\ell^\eps e^{-b|\xi|^2},
 \quad 1\le j\le4 .
\end{equation}
The constants in \eqref{est-envelope}--\eqref{initial-profile} do not
depend on $\ell$ and $\eps$. For all $\ell,\eps>0$,
\begin{equation}\label{kg39:trace}
 \sum_i\big(\|\partial_yM_{U(0)}\|_{H^2(I_i;\HH)}
       +\|\xi_1\partial_yM_{U(0)}\|_{H^1(I_i;\HH)}\big)
 \le C\big(1+(\eps/\ell)^{5/2}\big)\TV_x(U_0) .
\end{equation}
If $\ell\ge\eps$, then by \eqref{est-envelope} the supremum of
$\psi_\ell^\eps$ on $I_i$ is at most $e$ times its integral there. If
$\ell\le\eps$, the $L^2(I_i)$ norm of
$\frac{\eps}{2\ell}e^{-\eps|\cdot-z|/\ell}$ is at most
$(\eps/\ell)^{1/2}e^{-\eps\operatorname{dist}(z,I_i)/\ell}$, and
Minkowski's inequality gives
$\sum_i\|\psi_\ell^\eps\|_{L^2(I_i)}\le C(\eps/\ell)^{1/2}\TV_x(U_0)$.
Now apply \eqref{initial-profile} through order three.

If $\ell\ge\ell_0\eps$, then \eqref{est-envelope}--\eqref{est_W} give
\begin{equation}\label{prepared:cost}
 \mathfrak v(F^{\rm in})=|\partial_yU(0)|_1\le C_{\ell_0}\TV_x(U_0),\qquad
 \mathfrak n(F^{\rm in})\le C_{\ell_0}\big(\|U_0-\bar U\|_\infty+\TV_x(U_0)\big),
\end{equation}
and, since $Q(F^{\rm in},F^{\rm in})=0$, \eqref{est-time-trace} gives
$F_s(0)=-\xi_1\partial_yM_{U(0)}$.

\subsection{Pointwise velocity bounds}
The following bounds are used in Section~\ref{sec_global}. Let
$w>0$ be a weight such that $\log w$ is a collision invariant, so that
$w'w_*'=ww_*$, and such that $w^{-1}$, $w\mu$ and $\mu^{-1/2}w^{-1}$
are bounded by Gaussians. Examples are $e^{b|\xi|^2}$ with $b$ as in
\eqref{initial-profile} and $e^{\beta|\xi|^2}\mu^{-1/2}$ with
$0<\beta<1/(4\bar\theta)$. In velocity norms, with constants depending
on $w$, we have
\begin{align}
 \|\nu^{-1}wQ^\pm(f,g)\|_\infty
 &\le C\|wf\|_\infty\|wg\|_\infty,\label{est:gain-weight}\\
 \|\nu wQ^+(\mu,g)\|_\infty+\|\nu wK_\mu g\|_\infty
 &\le C\|wg\|_\infty,\label{est-linear-weight}\\
 \|\nu^{-1}wK_\mu g\|_\infty
 &\le C_L\|g\|_\HH+CL^{-2}\|wg\|_\infty
 \qquad(L\ge1).\label{ineq_velocity_split}
\end{align}
For \eqref{est:gain-weight}, $w'w_*'=ww_*$ bounds $w|f'g_*'|$ and
$w|fg_*|$ by $w_*^{-1}\|wf\|_\infty\|wg\|_\infty$, and
$\int|\xi-\xi_*|w_*^{-1}\,d\xi_*\le C\nu(\xi)$.

For $\omega=(\xi-\xi_*)/|\xi-\xi_*|$ the outgoing direction is
$\sigma=\omega-2(\omega\cdot n)n$. On each hemisphere,
$\omega\cdot\sigma=1-2(\omega\cdot n)^2$ and the azimuth changes by a
constant, so $d\sigma=4|\omega\cdot n|\,dn$. Replacing $\sigma$ by
$-\sigma$ interchanges the outgoing velocities, so the two products
in $Q^+(\mu,g)$ have equal integrals. Write $\xi_*=\xi-\alpha n+z$
with $z\perp n$. Then $\xi'=\xi-\alpha n$, $\xi_*'=\xi+z$ and
$d\xi_*=d\alpha\,dz$. For $w$ as above, and also for $w=\mu^{-1/2}$,
\[
 \frac{w(\xi)}{w(\xi')}\mu(\xi_*')
 =\frac{w(\xi_*')\mu(\xi_*')}{w(\xi_*)}
 \le Ce^{-c(|\xi_*|^2+|\xi_*'|^2)} .
\]
Since $|\xi_*|^2+|\xi_*'|^2=2|\xi+z-\alpha n/2|^2+\alpha^2/2$,
integration over $z\in n^\perp$ bounds the last expression by
$Ce^{-c'\alpha^2}e^{-c'(\xi\cdot n-\alpha/2)^2}$. Drop the second
factor and substitute $\zeta=\xi-\alpha n$; summing over both
preimages, $|\alpha|\,d\alpha\,dn=2|\xi-\zeta|^{-1}d\zeta$. Thus
\begin{equation}\label{est-plane-gain}
 w(\xi)|Q^+(\mu,g)(\xi)|
 \le C\int_{\R^3}\frac{e^{-c'|\xi-\zeta|^2}}{|\xi-\zeta|}
                    w(\zeta)|g(\zeta)|\,d\zeta .
\end{equation}
If instead we keep the second factor and bound $w(\xi')|g(\xi')|$ by
$\|wg\|_\infty$, the gain part of \eqref{est-linear-weight} follows
from $\int_\R|\alpha|e^{-c'\alpha^2}\,d\alpha<\infty$ and
\[
 \int_{\mathbb S^2}e^{-c'(\xi\cdot n-\alpha/2)^2}\,dn
 =2\pi\int_{-1}^1e^{-c'(|\xi|t-\alpha/2)^2}\,dt
 \le C\langle\xi\rangle^{-1},
\]
uniformly in $\alpha$. For the loss part of $K_\mu$,
\[
 |\nu_g|\le C\nu\|g\|_\HH
 \le C\nu\|\mu^{-1/2}w^{-1}\|_{L^2}\|wg\|_\infty ,
\]
and $\nu^2w\mu$ is bounded. This proves \eqref{est-linear-weight}. On
$|\xi|\le L$, use \eqref{est-plane-gain} with $w=\mu^{-1/2}$, the
square integrability of its kernel and the bound for $|\nu_g|$. On
$|\xi|>L$, divide \eqref{est-linear-weight} by $\nu^2\ge cL^2$. This
proves \eqref{ineq_velocity_split}.

\section{Damped evolution and characteristic projections}\label{sec:history}

The flux identity \eqref{eq-current-sign} involves the full solution
of \eqref{eqtn-linearized}. Damping the conserved modes separates the
contribution of the initial value and expresses the rest of the flux
through the past of the moments. We decompose the resulting operator
along the three characteristic families, derive the equations of the
projected derivatives, and bound their defects by values sampled at
integer multiples of a time step. All bounds are uniform in the
length $0<S<\infty$ of the time interval.

\subsection{Damping the conserved modes}
All coefficients and solutions are real and transversely even. For the spectral analysis
we complexify, extend
$Q$ complex bilinearly, and write $\langle\cdot,\cdot\rangle$ for the
inner product of $\HH$, extended to the pairing of $\mathcal V'$ with
$\mathcal V$. Let
\begin{equation}\label{form-spaces}
 \mathbf P=\DM\M ,
\end{equation}
where $\DM$ is the derivative of $U\mapsto M_U$ at $\bar U$. Then
$\M\DM=\mathbf I$, and the range of $\DM$ is
$\mu\operatorname{span}\{1,\xi_1,|\xi|^2\}$, the orthogonal
complement of $\ker\M$ in $\HH$. Thus $\mathbf P$ is the orthogonal
projection of $\HH$ onto the even part of the kernel in
\eqref{eq_null}. The rows of $\M$ are continuous on $\mathcal V'$ and
the columns of $\DM$ lie in $\mathcal V$, so \eqref{form-spaces} also
defines a bounded map $\mathcal V'\to\mathcal V$, and
$\langle\mathbf Pf,g\rangle=\langle f,\mathbf Pg\rangle$ for
$f\in\mathcal V'$, $g\in\mathcal V$. With the normalization
\eqref{eq:linearization}, the spectral gap for hard spheres, see
(1.21) of \cite{EGKM}, gives
\begin{equation}\label{est-gap}
 \operatorname{Re}\langle(\nu-K_\mu)g,g\rangle
 \ge c_{\rm gap}\|(\mathbf I-\mathbf P)g\|_{\mathcal V}^2,\qquad g\in\mathcal V .
\end{equation}

For $\Omega=I\times I_j$ with $I=(n,n+1)\cap(0,S)$, $0\le n<S$ and
$n,j\in\mathbb Z$, put
\begin{equation}\label{norm-cells}
\begin{aligned}
 \|g\|_{\mathcal B(\Omega)}^2
 &=\|g\|_{L^\infty(I;H^1(I_j;\HH))}^2
   +\|g\|_{L^2(I;H^1(I_j;\mathcal V))}^2,\\
 \|g\|_{\mathcal B}^2&=\sum_\Omega\|g\|_{\mathcal B(\Omega)}^2 .
\end{aligned}
\end{equation}
As in \eqref{kg16-X}, the first-order norms require a weak
derivative in $y$ that is locally square integrable across cell
boundaries.

\begin{lemma}\label{lem_damping}
There are $c_0>0$ and $C$ such that the following holds for all
$0<\kappa\le1$ and $S>0$. Let $F$ be real with
\begin{equation}\label{small-coefficient}
 \sup_\Omega\|F-\mu\|_{\mathcal B(\Omega)}\le c_0\sqrt\kappa .
\end{equation}
For $g_0\in H^1_y\HH$ and $G\in L^2_sH^1_y\mathcal V'$ the problem
\begin{equation}\label{eqtn-damping}
 \partial_s g+\xi_1\partial_y g+\kappa\mathbf Pg
 =2Q(F,g)+G,\qquad g(0)=g_0,
\end{equation}
has a unique distributional solution in $C([0,S];H^1_y\HH)$ with
finite $\mathcal B$ norm, and
\begin{align}
 &\sup_{0\le s\le S}\|g(s)\|_{H^1_y\HH}^2
 +\|(\mathbf I-\mathbf P)g\|_{L^2_sH^1_y\mathcal V}^2
 +\kappa\|g\|_{\mathcal B}^2\notag\\
 &\quad\le C\big(\|g_0\|_{H^1_y\HH}^2
 +\|(\mathbf I-\mathbf P)G\|_{L^2_sH^1_y\mathcal V'}^2
 +\kappa^{-1}\|\mathbf PG\|_{L^2_sH^1_y\mathcal V'}^2\big).
 \label{est_damped}
\end{align}
Call a smooth weight $w(s,y)>0$ admissible if $\log w$ is bounded and
\[
 \|\nabla\log w\|_\infty+\|\partial_y\nabla\log w\|_\infty
 \le c_0\kappa,\qquad \nabla=(\partial_s,\partial_y).
\]
Then \eqref{est_damped} holds with $g,G,g_0$ replaced by
$wg,wG,w(0,\cdot)g_0$, with $C$ independent of $w$. The boundedness of
$\log w$ is used only qualitatively.

The conclusions hold on subintervals, with the original cells cut
at the endpoints and data at the left endpoint. At spatial order
zero replace $H^1_y$ by $L^2_y$ for $g,G,g_0$, also in
\eqref{norm-cells} for $g$, and omit the bound on
$\partial_y\nabla\log w$. Keep \eqref{small-coefficient} unchanged.
\end{lemma}

Since $F$ is real, \eqref{eqtn-damping} acts separately on the real
and imaginary parts of $g$, so the lemma also holds for complex data.

\begin{proof}
\emph{The case $F=\mu$.} With $f=G+(K_\mu-\kappa\mathbf P)g$,
\eqref{eq:linearization} turns \eqref{eqtn-damping} into
$(\partial_s+\xi_1\partial_y+\nu)g=f$, that is,
\begin{equation}\label{free-flight}
 g(s,y,\xi)=e^{-s\nu}g_0(y-s\xi_1,\xi)
 +\int_0^s e^{-(s-r)\nu}f(r,y-(s-r)\xi_1,\xi)\,dr .
\end{equation}
Since $K_\mu-\kappa\mathbf P$ is bounded on $\HH$, \eqref{est_free} applied
to $g$ and $g_y$ makes the map defined by \eqref{free-flight} a
contraction in $C(J;H^1_y\HH)$ on every interval $J$ of a fixed small
length. Iteration gives a solution in
$C([0,S];H^1_y\HH)\cap L^2_sH^1_y\mathcal V$.

Conversely, let $g$ be a distributional solution in this class and
$k\in\{0,1\}$. The function $\partial_y^kg(s,y+s\xi_1,\xi)$ lies in
$L^2_{s,y}\mathcal V$, and its time derivative, the translate of
$\partial_y^k(f-\nu g)$, lies in $L^2_{s,y}\mathcal V'$. Hence $g$
satisfies \eqref{free-flight}. Lemma~\ref{kg152:transport} at both
orders and \eqref{est-gap} give
\begin{align}
 &\tfrac12\partial_s\|\partial_y^kg\|_{L^2_y\HH}^2
 +\kappa\|\mathbf P\partial_y^kg\|_{L^2_y\HH}^2
 +c\|(\mathbf I-\mathbf P)\partial_y^kg\|_{L^2_y\mathcal V}^2\notag\\
 &\qquad\le\operatorname{Re}\int
 \langle\partial_y^kG,\partial_y^kg\rangle\,dy .
 \label{ineq:micro}
\end{align}
Split the pairing into the parts $\mathbf P$ and $\mathbf I-\mathbf P$
of both factors; the cross terms vanish. Since
$\|\mathbf Pg\|_{\mathcal V}\le C\|\mathbf Pg\|_\HH$, Young's
inequality gives \eqref{est_damped} with $\|g\|_{L^2_sH^1_y\mathcal V}$
in place of $\|g\|_{\mathcal B}$.

Let $\chi$ be a smooth cutoff equal to one on the closed unit square and supported in
its unit neighborhood. For each cell, use the translate of $\chi$ to that cell,
restricted to the time interval. Apply \eqref{est_free} to
$\chi\partial_y^kg$, with data $\chi(0)\partial_y^kg_0$ and source
\[
 \chi\partial_y^kf+(\chi_s+\xi_1\chi_y)\partial_y^kg .
\]
Since $1+|\xi_1|\le C\nu$, taking the supremum on each cell and using
bounded overlap in space-time and on the initial slice gives
\begin{equation}\label{est-cell-sum}
 \|g\|_{\mathcal B}^2\le C\big(\|g_0\|_{H^1_y\HH}^2+
 \|G\|_{L^2_sH^1_y\mathcal V'}^2+
 \|g\|_{L^2_sH^1_y\mathcal V}^2\big).
\end{equation}
Multiplying by $\kappa\le1$ completes \eqref{est_damped} for $F=\mu$.

\emph{General $F$.} The additional source $2Q(F-\mu,g)$ is
microscopic: $\M Q(F-\mu,g)=0$ by \eqref{eq_moments} and density,
since $Q$ maps $\mathcal V\times\mathcal V$ to $\mathcal V'$ by
\eqref{est_formQ} and $\M$ is continuous on $\mathcal V'$. Moreover,
\begin{equation}\label{est:cellproduct}
 2\|Q(F-\mu,g)\|_{L^2_sH^1_y\mathcal V'}
 \le C\sup_\Omega\|F-\mu\|_{\mathcal B(\Omega)}\,\|g\|_{\mathcal B}.
\end{equation}
Indeed, apply \eqref{est_formQ} before and after differentiation,
put the $\mathcal V$ factor in $L^2_s$, the $\HH$ factor in
$L^\infty_s$ and an undifferentiated factor in $L^\infty_y$ on $I_j$,
square and sum. At order zero put $F-\mu$ in $L^\infty_y$. By
\eqref{est_damped} for $F=\mu$ and \eqref{est:cellproduct}, the map
taking $g$ to the solution with zero data and source $2Q(F-\mu,g)$
has norm on $\mathcal B$ at most
\begin{equation}\label{kg26:perturb}
 C\kappa^{-1/2}\sup_\Omega\|F-\mu\|_{\mathcal B(\Omega)}\le Cc_0 .
\end{equation}
For small $c_0$, contraction in $\mathcal B$ gives existence and
uniqueness, and \eqref{free-flight} with the additional source gives
continuity in $H^1_y\HH$.

\emph{Weights.} For admissible $w$, $wg$ lies in the same class and
solves \eqref{eqtn-damping} with $F=\mu$, data $w(0,\cdot)g_0$ and
source
\[
 wG+2Q(F-\mu,wg)+[(\partial_s+\xi_1\partial_y)\log w]\,wg .
\]
By \eqref{est:cellproduct}, the microscopic second term costs at most
$Cc_0^2\kappa\|wg\|_{\mathcal B}^2$ on the right of \eqref{est_damped}.
The third term may have a macroscopic part and is charged with the
factor $\kappa^{-1}$. Since $\|\xi_1g\|_{\mathcal V'}\le C\|g\|_{\mathcal V}$,
it costs at most $C\kappa^{-1}(c_0\kappa)^2\|wg\|_{\mathcal B}^2$. For
small $c_0$ the left side of \eqref{est_damped} absorbs both terms.
The case $w=1$ gives \eqref{est_damped} for $F$. At order zero no
derivative falls on $\nabla\log w$.
\end{proof}

\subsection{The flux with memory}\label{sec:flux-memory}
Assume \eqref{small-coefficient}. For $V\in L^2_sH^1_y(\mathbb C^3)$
let $T_\kappa V$ be the solution of \eqref{eqtn-damping} with zero
initial value and source $\kappa\DM V$, and for $g_0\in H^1_y\HH$ let
$E_\kappa g_0$ be the solution with initial value $g_0$ and zero
source. A solution of \eqref{eqtn-linearized} in the class of
Lemma~\ref{lem_damping} solves \eqref{eqtn-damping} with
$G=\kappa\mathbf Pg=\kappa\DM\M g$. By uniqueness,
\begin{equation}\label{exact-split}
 g=T_\kappa\M g+E_\kappa g(0).
\end{equation}
For fixed $\kappa$ and sufficiently small data, this applies on
$[0,\tau]$ to $F_y$ and to $-F_s$ of Proposition~\ref{prop-local}.
Indeed, by
\eqref{est:localBV} and the cell bounds on $M^{\rm in}-\mu$ in its
proof,
\begin{equation}\label{est-first-strip}
 \sup_\Omega\|F-\mu\|_{\mathcal B(\Omega)}
 \le C\big(\mathfrak n(F^{\rm in})
 +X_2(e^{3\varrho|\xi|^2/2}(F-M^{\rm in}))\big)
 \le C\mathfrak n(F^{\rm in}).
\end{equation}
Set
\begin{equation}\label{flux-split}
 \flux_\perp g=\M\big(\xi_1(\mathbf I-\mathbf P)g\big),\qquad
 \mathcal A_\kappa=\DF+\flux_\perp T_\kappa .
\end{equation}
Differentiating $\flux(U)=\M(\xi_1M_U)$ at $\bar U$ gives
$\M(\xi_1\DM)=\DF$, so $\M(\xi_1g)=\DF\M g+\flux_\perp g$. Hence
\eqref{eq-current-sign} and \eqref{exact-split} yield
\begin{equation}\label{eq:retardedflux}
 -U_s=\mathcal A_\kappa U_y+\flux_\perp E_\kappa F_y(0).
\end{equation}
The map $\flux_\perp:\HH\to\mathbb C^3$ is bounded. Thus
\eqref{est_damped} with $w=e^{c_0\kappa s}$ and \eqref{new:geninput}
give
\begin{equation}\label{est_initial_layer}
 \|(\flux_\perp E_\kappa F_y(0))(s)\|_{H^1_y}
 \le C e^{-c_0\kappa s}\mathfrak v(F^{\rm in}).
\end{equation}

Give $\mathbb C^3$ the inner product
$(U,V)\mapsto\langle\DM U,\DM V\rangle$. Since
$\langle\DM\DF U,\DM V\rangle=\langle\xi_1\DM U,\DM V\rangle$, the
matrix $\DF$ is self-adjoint for this inner product. Its eigenvalues are
\[
 \lambda_1=\bar u-\bar c,\quad \lambda_2=\bar u,\quad
 \lambda_3=\bar u+\bar c .
\]
Let $r_i$ be real orthonormal eigenvectors and $l_i$ the dual rows,
so that $r_il_i$ is the orthogonal projection onto the $i$th
eigenspace. Let $\Gamma_i$ be the positively oriented circle of
radius $\bar c/4$ about $\lambda_i$.

\begin{proposition}\label{prop-projections}
Let $0<\kappa\le1$ and assume \eqref{small-coefficient}. On each
finite interval $[0,S]$ the spectrum of $\mathcal A_\kappa$ on
$L^2_sH^1_y(\mathbb C^3)$ is $\{\lambda_1,\lambda_2,\lambda_3\}$. The
corresponding Riesz projections $\Pi_i$ are real, causal and
complementary. For $V\in L^2_sH^1_y$ and every polynomial $P$,
$[P(\mathcal A_\kappa)\Pi_i-P(\lambda_i)r_il_i]V$ is continuous in
$H^1_y$. If $\kappa$ is sufficiently small and
$\max_{\Gamma_i}|P|\le1$, then
\[
 \big\|([P(\mathcal A_\kappa)\Pi_i-P(\lambda_i)r_il_i]V)(s)
       \big\|_{H^1_y}^2
 \le C\kappa\int_0^s e^{-2c_0\kappa(s-r)}\|V(r)\|_{H^1_y}^2\,dr .
\]
In particular, $\Pi_i$ acts boundedly on $C([0,S];H^1_y)$, uniformly
in $S$ for small $\kappa$, and $(\Pi_iV)(0)=r_il_i V(0)$.
\end{proposition}

\begin{proof}
The source $\kappa\DM V$ is macroscopic and $\flux_\perp\mathbf P=0$.
Thus \eqref{est_damped} gives, for every admissible $w$,
\begin{equation}\label{est-flux}
 \|w\flux_\perp T_\kappa V\|_{L^2_sH^1_y}
 +\|w\flux_\perp T_\kappa V\|_{C([0,S];H^1_y)}
 \le C\sqrt\kappa\,\|wV\|_{L^2_sH^1_y}.
\end{equation}
By uniqueness $T_\kappa$ commutes with restriction to $[0,s_1]$,
$0<s_1\le S$. Apply \eqref{est-flux} with $w=1$ on $[0,s]$. For $\vartheta>0$,
\[
 \int_0^S e^{-2\vartheta s}\|(\flux_\perp T_\kappa V)(s)\|_{H^1_y}^2\,ds
 \le C\kappa\int_0^S e^{-2\vartheta s}\int_0^s\|V(r)\|_{H^1_y}^2\,dr\,ds
 \le \frac{C\kappa}{2\vartheta}\|e^{-\vartheta s}V\|_{L^2_sH^1_y}^2 .
\]
For $z\notin\{\lambda_1,\lambda_2,\lambda_3\}$ choose $\vartheta$ so large
that $(z-\DF)^{-1}\flux_\perp T_\kappa$ is a contraction in this
equivalent norm. Hence
\begin{equation}\label{resolvent-series}
 (z-\mathcal A_\kappa)^{-1}
 =\sum_{n\ge0}\big[(z-\DF)^{-1}\flux_\perp T_\kappa\big]^n(z-\DF)^{-1}.
\end{equation}
The series commutes termwise with restriction. Outside the three
open disks bounded by the $\Gamma_i$, $(z-\DF)^{-1}$ is uniformly
bounded. For small $\kappa$, \eqref{est-flux} gives uniform convergence
there in operator norm for $\|w\,\cdot\,\|_{L^2_sH^1_y}$, independently
of $S$ and $w$.

The Riesz projections
\begin{equation}\label{Riesz-projections}
 \Pi_i=\frac1{2\pi\mathrm i}\int_{\Gamma_i}(z-\mathcal A_\kappa)^{-1}\,dz
\end{equation}
are causal, commute with $\mathcal A_\kappa$ and satisfy
$\Pi_i\Pi_k=\delta_{ik}\Pi_i$ and $\sum_i\Pi_i=\mathbf I$. Since
$\mathcal A_\kappa$ is real and each $\Gamma_i$ is symmetric under
conjugation, each $\Pi_i$ is real. In
\begin{equation}\label{eq-resolvent-trace}
 (z-\mathcal A_\kappa)^{-1}V
 =(z-\DF)^{-1}\big[V+\flux_\perp T_\kappa(z-\mathcal A_\kappa)^{-1}V\big],
\end{equation}
the second term in brackets depends continuously on $z$ in
$C([0,S];H^1_y)$ by \eqref{est-flux} and vanishes at $s=0$.
Integration against $P(z)\,dz/(2\pi\mathrm i)$ on $\Gamma_i$ gives
$P(\mathcal A_\kappa)\Pi_i V$ as $P(\lambda_i)r_il_i V$ plus a
continuous term vanishing at $s=0$. Taking $P=1$ and a nonzero
input in $\operatorname{ran}(r_il_i)$ independent of time shows
that $\Pi_i\ne0$. Hence each $\lambda_i$ belongs to the spectrum.

For piecewise continuous inputs apply this decomposition at both
traces. With $\Delta_t V=V(t+)-V(t-)$ and $0<s_1\le S$,
\begin{equation}\label{kg26:causal}
\begin{aligned}
 \big((z-\mathcal A_\kappa)^{-1}V\big)\big|_{[0,s_1]}
 &=(z-\mathcal A_\kappa)^{-1}\big(V|_{[0,s_1]}\big),\\
 \Delta_t(P(\mathcal A_\kappa)\Pi_i V)
 &=P(\lambda_i)r_il_i\,\Delta_t V,\qquad 0<t\le S,
\end{aligned}
\end{equation}
where the operator on the right of the first line acts on $[0,s_1]$.
The first identity holds on $L^2_sH^1_y$ for every
$z\notin\{\lambda_1,\lambda_2,\lambda_3\}$. At $t=S$ the value
$V(S+)$ is prescribed and enters only through the instantaneous term
$P(\lambda_i)r_il_iV$. At $t=0$ the decomposition gives
$(P(\mathcal A_\kappa)\Pi_iV)(0+)=P(\lambda_i)r_il_iV(0+)$.

Finally, for small $\kappa$ apply \eqref{est-flux} to
$(z-\mathcal A_\kappa)^{-1}V$ on $[0,s]$ with $w(r)=e^{c_0\kappa r}$.
By \eqref{resolvent-series} the weighted input norm is at most
$C\|wV\|_{L^2(0,s;H^1_y)}$ on $\Gamma_i$. Divide by $w(s)$ and
integrate the second term of \eqref{eq-resolvent-trace} against
$P(z)\,dz/(2\pi\mathrm i)$ to obtain the estimate.
\end{proof}

\subsection{Columns with prescribed defects}\label{sec:commutator}
From here through Section~\ref{sec:close} we work on $[0,S]$ with a
real coefficient $F$, allowing finitely many jumps in time, including
updates at $0$ and $S$. A step is an open interval between successive
jumps or endpoints. Write $\Delta_t f=f(t+)-f(t-)$; the two traces are
equal in the absence of an update.

Fix $\kappa$ sufficiently small as in Proposition~\ref{prop-projections},
and then $\varrho$ sufficiently small. For real $G$ and real or complex $u$,
\begin{equation}\label{kg16-tilt}
\begin{aligned}
 &\big\|2e^{3\varrho|\xi|^2/2}Q(G,u)-(K_\mu-\nu)(e^{3\varrho|\xi|^2/2}u)\big\|_{\mathcal V'}\\
 &\quad\le C\big(\varrho+\|e^{3\varrho|\xi|^2/2}(G-\mu)\|_\HH\big)
   \|e^{3\varrho|\xi|^2/2}u\|_{\mathcal V}
 +C\|e^{3\varrho|\xi|^2/2}(G-\mu)\|_{\mathcal V}
   \|e^{3\varrho|\xi|^2/2}u\|_\HH ,
\end{aligned}
\end{equation}
and the same bound holds with $e^{\varrho|\xi|^2}$ in place of
$e^{3\varrho|\xi|^2/2}$. Indeed, write $2Q(G,u)=2Q(G-\mu,u)+2Q(\mu,u)$. Apply
\eqref{kg16-weight} to the first term and \eqref{kg42:tilt} to the
second. In
particular, if $|G-\mu|\le r e^{-4\varrho|\xi|^2}\mu^{1/2}$, the right
side is at most $(C\varrho+C_\varrho r)\|e^{3\varrho|\xi|^2/2}u\|_{\mathcal V}$.

\emph{The two derivatives.}
On each step put, in distributions,
\begin{align}
 L_F f&=(\partial_s+\xi_1\partial_y)f-2Q(F,f),&
 a&=F_y,\quad d=\xi_1 F_y-Q(F,F),\notag\\
 R&=\partial_s F+d,&
 \M d&=\M(\xi_1 a) .
 \label{new:columns}
\end{align}
The last identity holds since $\M Q(F,F)=0$. We define $a$ and $d$ by
the same spatial formulas at both traces, so $\M d=\M(\xi_1a)$
survives every update. We require $R$ to be a function, not a measure,
on each step. Then
\begin{align}
 L_Fa&=R_y,& L_Fd&=\xi_1 R_y-2Q(F,R),\notag\\
 \Delta_t a&=\partial_y\Delta_t F,&
 \Delta_t d&=\xi_1\partial_y\Delta_t F-
                 Q(F(t+)+F(t-),\Delta_t F).
 \label{new:two}
\end{align}
Indeed, differentiation on steps gives $L_Fa=R_y$ and
$L_F F_s=\partial_s R$ in distributions. Since $d=R-F_s$, subtracting
the latter identity from $L_F R$ eliminates $\partial_s R$. The jump
formula follows by polarization.

A column is a real function $f$ on $[0,S]$ that on each step has
finite $\mathcal B$ norm, is continuous in $H^1_y\HH$ up to the ends,
and has $L_Ff\in L^2_sH^1_y\mathcal V'$, computed in distributions on
each step. In \eqref{kg16-X} we include both traces on the
closure of each time strip. For the residual $R$ we take
essential suprema in time and require no traces. Let
$\mathcal B_{\rm tr}$ denote \eqref{norm-cells} with both traces
included, with exterior traces in $H^1_y\HH$ for columns. A causal response
has zero incoming trace at injection. A subscript $0$ on $\mathcal B$ or $\mathcal B_{\rm tr}$ replaces $H^1_y$
by $L^2_y$.

For a column $f$ put
\begin{align}
 B_f&=\sup_{0\le s\le S}|f(s)|_0,\qquad
 D_f=|f(0-)|_1+\sum_t|\Delta_t f|_1+\sum_JY_1(L_Ff;J),\notag\\
 D_*&=D_a+D_d+\sum_t|e^{\varrho|\xi|^2}\Delta_t F|_1+\sum_J X_1(R;J).
 \label{new:size}
\end{align}
The supremum includes both traces, and each update is counted once.
For $a$ and $d$ we use the sources and jumps in \eqref{new:two}; in
particular the two $Y_1$ costs are required separately. Throughout
the strip argument we assume
\begin{equation}\label{new:stop}
 \sup_{s,y}\|e^{\varrho|\xi|^2}(F-\mu)\|_{\mathcal V}
 +X_1(e^{\varrho|\xi|^2}a)+B_a+B_d+D_*\le \delta_* .
\end{equation}
We may assume $c_0\le1$. Let $\gamma=c_0\kappa/64$. If $\delta_*$ is
small enough, the first two terms alone give
\[
 \sup_\Omega\|F-\mu\|_{\mathcal B(\Omega)}
 \le C\delta_*\le c_0\sqrt\gamma .
\]
We decrease $\delta_*$ further after fixing the sampling interval.
Section~\ref{sec_global} removes \eqref{new:stop} for the exact
solution.

\emph{Regularity on a finite strip.}
As coefficients we admit piecewise classical paths with three spatial
derivatives and a Gaussian margin, and coefficients in the class
\begin{equation}\label{new:class}
 X_2\big(e^{3\varrho|\xi|^2/2}(F-M^{\rm ref})\big)<\infty,\qquad
 \sum_J X_2(e^{3\varrho|\xi|^2/2} R;J)<\infty ,
\end{equation}
with $e^{3\varrho|\xi|^2/2}(F-M^{\rm ref})$ piecewise continuous in
$H^2_y\HH$. Here $M^{\rm ref}=M_{U^{\rm ref}}$ is independent of time
and $\|U^{\rm ref}-\bar U\|_\infty+|\partial_y U^{\rm ref}|_1$ is small. We justify \eqref{new:two} and the traces under \eqref{new:stop}
without assuming a bound on $B_a+B_d$. By \eqref{kg16-weight} with
$e^{\varrho|\xi|^2}$ and the boundedness of $\nu^{3/2}e^{-\varrho|\xi|^2}$,
$a$ and $d$ are bounded in $L^\infty_s H^1(I_j;\mathcal V)$ uniformly
in $j$. Indeed, in $\partial_y Q(F,F)=2Q(F,a)$ put $e^{\varrho|\xi|^2}F$
in $L^\infty_{s,y}\HH$ and $e^{\varrho|\xi|^2}a$ in
$L^\infty_s H^1(I_j;\HH)$. Thus $F_s=R-d$ gives absolute continuity
of $F$ on each closed step in $H^1_{\rm loc}(\R;\mathcal V)$. The
product rules in \eqref{new:two} follow from \eqref{est_formQ}, with
the traces of $F_y$ and $Q(F,F)$ taken in distributions.

Given $f(0-)$, the jumps and the source on each step with
$D_f<\infty$, there is a unique column $f$ with these data. Indeed,
by Lemma~\ref{lem_damping}, moving $\kappa\mathbf Pf$ to the right of
\eqref{eqtn-damping} costs $C\sqrt{\kappa\delta}\sup_s\|f(s)\|_{H^1_y\HH}$
in the continuous norm on an interval of length $\delta$. Iterate on
short intervals and add the jumps.

To identify $a$ and $d$ with these solutions, let $f$ be the
difference on a step with zero incoming difference. For $\eta>0$,
$u=e^{-\eta\langle y\rangle}f$ lies in $L^2_{s,y}\mathcal V$ and
$L_Fu=-\eta\xi_1 y\langle y\rangle^{-1}u$. Along characteristics as
in \eqref{ineq:micro}, $u$ has a continuous $L^2_y\HH$ trace, initially
zero. Apply Lemma~\ref{kg152:finite-energy} with $A=F$,
$b=-\eta\xi_1 y/\langle y\rangle$ and $G=0$. The smallness
required there follows from \eqref{new:stop} and
$|b|\le C\eta\nu$. Gronwall's inequality gives $u=0$, hence
$f=0$. The jumps agree by \eqref{new:two}, so $f=0$ on every step. In particular,
$F_s=R-d\in L^2_sH^1_y\mathcal V$ between jumps.

\subsection{The contour equation}
Here we need only \eqref{small-coefficient}. For $z\in\Gamma_i$ set
\begin{align}
 T_{\kappa,z}&=T_\kappa(z-\mathcal A_\kappa)^{-1},\notag\\
 \mathcal L_z g&=L_F g+\kappa\mathbf P g-\kappa\DM(z-\DF)^{-1}\flux_\perp g .
 \label{eq-contour}
\end{align}
By \eqref{eq-resolvent-trace},
\begin{equation}\label{eqtn_lift}
 \mathcal L_z T_{\kappa,z}V=\kappa\DM(z-\DF)^{-1}V,\qquad
 (T_{\kappa,z}V)(0)=0 .
\end{equation}
Thus if $(L_F+\kappa\mathbf P)u=G$, then
$g=u+T_{\kappa,z}\flux_\perp u$ solves $\mathcal L_zg=G$ with the same
initial value and jumps, since the correction is continuous. In
\eqref{est_damped} the last term of $\mathcal L_z$ costs at most
\begin{equation}\label{est_absorb}
 C\kappa\|w\flux_\perp g\|_{L^2_sH^1_y}^2
 \le C\kappa\|(\mathbf I-\mathbf P)wg\|_{L^2_sH^1_y\mathcal V}^2 .
\end{equation}
Absorption gives uniqueness and \eqref{est_damped} uniformly on the
circles for continuous solutions. Prescribed jumps are included by
superposition of the responses to them. The formula for $g$ gives
continuous dependence on $z$. At spatial order zero,
Lemma~\ref{lem_damping} gives \eqref{est-flux} with $L^2_y$ in place of
$H^1_y$. Hence \eqref{resolvent-series} and the same argument apply,
with \eqref{small-coefficient} kept at order one.

For a cell $\Omega$ with lower left corner $(l,j)$ set
\begin{equation}\label{w-local}
 w_\Omega(s,y)=\exp\big[-4\gamma(\langle s-l\rangle+\langle y-j\rangle)\big] .
\end{equation}
We also use corners $(l,j)$ beyond the last strip. Estimate
\eqref{est_damped} holds for $w=w_\Omega$ and $w=w_\Omega^2$. Indeed,
replace $\log w$ by $L\tanh((\log w)/L)$, $L\ge1$. For $w_\Omega^2$ the
two quantities in the definition of admissibility then sum to at most
$8(\sqrt2+1)\gamma+256\gamma^2/L\le c_0\kappa$. Let $L\to\infty$, using
dominated convergence for the data and Fatou's lemma for the solution.

\subsection{Local recovery from the moments}
For $w=w_\Omega$ put
\[
 B_\Omega(f)=\|w\M f\|_{L^1_{s,y}},\qquad
 D_\Omega(f)=\|w(0)f(0-)\|_{H^1_y\HH}
  +\sum_t\|w(t)\Delta_t f\|_{H^1_y\HH}
  +\|wL_Ff\|_{L^2_sH^1_y\mathcal V'} .
\]
On the cell $\Omega_{nk}$ with corner $(n,k)$ we have
$w+|w_y|\le C e^{-4\gamma(|l-n|+|j-k|)}$. Hence
\begin{equation}\label{new:weights}
 \sum_\Omega D_\Omega(f)\le C_\kappa D_f,\qquad
 \sup_l\sum_j B_{(l,j)}(f)
 \le C_\kappa\sup_J\|\M f\|_{L^1(J\times\R)}\le C'_\kappa B_f .
\end{equation}
In the first bound assign each update to one closed strip. In the
second bound sum over $j$ before integrating in time.

For solutions with jumps, take square roots in \eqref{est_damped} and
replace $\mathcal B$ by $\mathcal B_{\rm tr}$. The right side then
acquires the term $C\sum_t\|w(t)\Delta_t g\|_{H^1_y\HH}$. Superpose the continuous solution from $g(0-)$ and the
homogeneous responses starting at each update, extended by zero to
the left. Use the original cells cut at the injection time. A cell ending at that time also contains the outgoing trace, which is charged to the
same datum. This covers both endpoints, including an update at $S$
with no subsequent evolution. The argument applies also to
\eqref{eq-contour} and at spatial order zero.

\begin{lemma}[Averaging with scalar Fourier updates]\label{kg151:averaging}
Let $r\in\{0,1\}$ and let $v$ be piecewise continuous in
$H^r_y\HH$ on a finite time partition of $[0,S]$, including both
endpoint traces. Suppose
\[
 E_r=\sup_s\|v(s)\|_{H^r_y\HH}+\|v\|_{L^2_sH^r_y\mathcal V}<\infty,
 \qquad G=(\partial_s+\xi_1\partial_y)v\in L^2_sH^r_y\mathcal V'
\]
on the open steps. At the updates let
$v(s_j+)=A_jv(s_j-)+b_j$, where the spatial Fourier multiplier
$A_j$ has a scalar symbol of modulus at most one, independent
of velocity. Set $J_r=\sum_j\|b_j\|_{H^r_y\HH}$.
Then, uniformly in $S$ and the updates,
\begin{equation}\label{kg151:average-product}
 \|\M v\|_{L^2_sH^{r+1/2}_y}^2
 \le C E_r\big(E_r+J_r+\|G\|_{L^2_sH^r_y\mathcal V'}\big).
\end{equation}
\end{lemma}
\begin{proof}
Write
\[
 \M'v(s,y,\xi_1)=\int_{\R^2}
 (1,\xi_1,\tfrac12|\xi|^2)^{\mathsf T}v(s,y,\xi)\,d\xi_2\,d\xi_3 .
\]
By Cauchy--Schwarz in the two transverse velocities,
\[
 |\M'v(\xi_1)|^2\le
 C\left(\int_{\R^2}\nu\mu\langle\xi\rangle^4\,d\xi_2\,d\xi_3\right)
 \int_{\R^2}\frac{|v|^2}{\nu\mu}\,d\xi_2\,d\xi_3 .
\]
The first factor times $\langle\xi_1\rangle^2$ is bounded by
Gaussian decay and \eqref{eq_null}. Thus
$\M':\mathcal V'\to L^2(\langle\xi_1\rangle^2\,d\xi_1)$
is bounded, as is $\M$ by Cauchy--Schwarz in $\xi_1$.
These bounds also hold for complex data.
Transform in $(y,\xi_1)$ with kernel $e^{-\mathrm i(ky+\eta\xi_1)}$
and write $p=\widehat{\M'v}$ and $q=\widehat{\M'G}$.
Then $(\partial_s-k\partial_\eta)p=q$ on the open steps and
$p(s,k,0)=\widehat{\M v}(s,k)$.
For a.e.\ $k$, both $\partial_\eta p$ and $\partial_s p$
are square integrable on each step, by the marginal bound and
the transport equation. At $\eta=0$ the trace agrees with the
velocity integral, by the weighted marginal bound.
Integrating the energy identity on $k\eta>0$ gives
\[
 \partial_s\int_{k\eta>0}|p|^2\,d\eta+|k||p(s,k,0)|^2
 =2\operatorname{Re}\int_{k\eta>0}q\cdot\overline p\,d\eta .
\]
This integration is valid in $H^1$ on each half-line; the term at
infinity vanishes. At a.e.\ spatial frequency the time
$H^1_sL^2_\eta$ representative on each step has endpoint traces.
Piecewise continuity in $H^r_y\HH$ identifies these with the given
transformed traces: take an endpoint-approaching sequence with
convergence in $L^2_kL^2_\eta$, then an a.e.\ $k$ subsequence.
There are only finitely many endpoints.
At an update the scalar symbol $\alpha_j(k)$ acts also on $p$.
Since $p^+-\widehat{\M'b_j}=\alpha_j(k)p^-$, the increase in the
half-line energy is at most
$2\|p^+\|_{L^2_\eta}\|\widehat{\M'b_j}\|_{L^2_\eta}$.
Summing on the steps, discarding the nonnegative final energy,
we obtain for a.e.\ $k$
\begin{equation}\label{kg151:boundary}
 \begin{aligned}
 |k|\int_0^S|p(s,k,0)|^2\,ds
 &\le\|p(0-,k)\|_{L^2_\eta}^2
 +2\sum_j\|p(s_j+,k)\|_{L^2_\eta}\|\widehat{\M'b_j}(k)\|_{L^2_\eta}\\
 &\quad+2\|p(\cdot,k)\|_{L^2_{s,\eta}}\|q(\cdot,k)\|_{L^2_{s,\eta}}.
 \end{aligned}
\end{equation}
The initial and final updates, if present, are included here.
Integrate against $\langle k\rangle^{2r}dk$ and use
Cauchy--Schwarz and Plancherel at each trace and in space-time.
The marginal bound gives a right side at most
$C E_r(E_r+J_r+\|G\|_{L^2_sH^r_y\mathcal V'})$.
The low-frequency contribution is bounded by
$C\|v\|_{L^2_sH^r_y\mathcal V}^2$, proving
\eqref{kg151:average-product}.
\end{proof}

\begin{lemma}[Local moment recovery]\label{kg151:local}
Under \eqref{small-coefficient}, let $f$ be a column on the finite
strip, with $D_\Omega(f)<\infty$. Then
\begin{equation}\label{kg151:local-est}
 \|w_\Omega f\|_{\mathcal B_{\rm tr}}\le
 C_\kappa(D_\Omega(f)+B_\Omega(f)).
\end{equation}
No $\ell^1$ spatial summation of the initial norms or sources
(as in $D_f$) is required.
\end{lemma}
\begin{proof}
Write $w=w_\Omega$.
Adding $\kappa\mathbf P f$ to both sides of
the equation gives
\[
 \|wf\|_{\mathcal B_{\rm tr}}
 \le C_\kappa\big(D_\Omega(f)+\|w\M f\|_{L^2_sH^1_y}\big).
\]
For $v=wf$ the regular transport source is
\[
 (\partial_s+\xi_1\partial_y)v=2Q(F,v)+wL_Ff+
 [ (\partial_s+\xi_1\partial_y)\log w]v .
\]
Write $2Q(F,v)=(K_\mu-\nu)v+2Q(F-\mu,v)$.
By \eqref{est:cellproduct}, the boundedness of $\nu-K_\mu$
from $\mathcal V$ to $\mathcal V'$, and $1+|\xi_1|\le C\nu$,
its $L^2_sH^1_y\mathcal V'$ norm is at most
$C(\|v\|_{\mathcal B_{\rm tr}}+D_\Omega(f))$.
Here the derivative in $y$ of the weight term satisfies the same bound.
Apply Lemma~\ref{kg151:averaging} at $r=1$ with $A_j=\mathbf I$,
$b_j=w(s_j)\Delta_{s_j} f$ and
$E_1\le C\|v\|_{\mathcal B_{\rm tr}}$. This gives
\begin{equation}\label{kg26:moment}
 \|w\M f\|_{L^2_sH^{3/2}_y}^2
 \le C\|wf\|_{\mathcal B_{\rm tr}}\big(\|wf\|_{\mathcal B_{\rm tr}}+D_\Omega(f)\big).
\end{equation}
Sobolev embedding on each cell gives
$\|w\M f\|_\infty\le C\|wf\|_{\mathcal B_{\rm tr}}$. Interpolation and
Young's inequality now give, for every $\delta>0$,
\[
 \|w\M f\|_{L^2_sH^1_y}
 \le C B_\Omega(f)^{1/6}\|wf\|_{\mathcal B_{\rm tr}}^{1/2}
 \big(\|wf\|_{\mathcal B_{\rm tr}}+D_\Omega(f)\big)^{1/3}
 \le \delta\|wf\|_{\mathcal B_{\rm tr}}+C_\delta(B_\Omega(f)+D_\Omega(f)).
\]
Take $\delta$ small depending on $\kappa$.
\end{proof}

\begin{lemma}\label{lem_local_moments}
Under \eqref{small-coefficient}, every column $f$ with $D_f<\infty$
satisfies
\begin{equation}\label{est-local-moments}
 \|w_\Omega f\|_{\mathcal B_{\rm tr}}\le C_\kappa(D_\Omega(f)+B_\Omega(f)),
 \qquad X_1(f)\le C_\kappa\big(D_f+\sup_J\|\M f\|_{L^1(J\times\R)}\big).
\end{equation}
The constants are independent of $S$ and of the number and spacing
of the jumps.
\end{lemma}
\begin{proof}
First, $X_1(f)<\infty$ on each finite strip. Indeed,
\eqref{est_damped} for $e^{-\kappa s}f$ absorbs the additional
microscopic source $-\kappa(\mathbf I-\mathbf P)e^{-\kappa s}f$
for small $\kappa$. Thus
$\|we^{-\kappa s}f\|_{\mathcal B_{\rm tr}}\le C_\kappa D_\Omega(f)$,
and \eqref{new:weights} gives finiteness.

Apply Lemma~\ref{kg151:local} on each cell.
On the cell $\Omega$ the
functions $w^{-1}$ and $\partial_yw^{-1}$ are uniformly bounded. Sum in
space and apply \eqref{new:weights}.
\end{proof}

\emph{The velocity weight.}
Assume \eqref{new:stop} and $X_1(f)<\infty$, and let $V=\M f$ or
$V=\M(\xi_1f)$. Uniformly on the three circles,
\begin{equation}\label{new:tiltedlift}
 X_1(e^{\varrho|\xi|^2}T_{\kappa,z}V)\le C_\kappa X_1(f),\qquad
 e^{\varrho|\xi|^2}T_{\kappa,z}V\in C([0,S];H^1_y\HH).
\end{equation}
We solve
$e^{\varrho|\xi|^2}\mathcal L_ze^{-\varrho|\xi|^2}U
=\kappa e^{\varrho|\xi|^2}\DM(z-\DF)^{-1}V$ with zero initial value,
using the contour operator at $F=\mu$ as reference. For $w=1$ and
$w=w_\Omega$ the perturbation satisfies
\[
 \big\|w\big(e^{\varrho|\xi|^2}\mathcal L_ze^{-\varrho|\xi|^2}
 -\mathcal L_z|_{F=\mu}\big)U\big\|_{L^2_sH^1_y\mathcal V'}
 \le C(\varrho+\delta_*)\|wU\|_{\mathcal B}.
\]
Indeed, \eqref{kg16-tilt} at $G=\mu$ with $e^{\varrho|\xi|^2}$ applies
to $wU$ and $\partial_y(wU)$. For
$2e^{\varrho|\xi|^2}Q(F-\mu,e^{-\varrho|\xi|^2}wU)$ use
\eqref{kg16-weight} in the proof of \eqref{est:cellproduct}, with
$\sup_\Omega\|e^{\varrho|\xi|^2}(F-\mu)\|_{\mathcal B(\Omega)}\le C\delta_*$
by \eqref{new:stop}. Conjugating the terms of finite rank costs
$C\kappa\varrho$ by Gaussian decay and
$|e^{\pm\varrho|\xi|^2}-1|\le\varrho|\xi|^2e^{\varrho|\xi|^2}$.

By \eqref{est_damped} and \eqref{est_absorb} the perturbation
contributes at most $C_\kappa(\varrho+\delta_*)\|wU\|_{\mathcal B}$ to
$\|wU\|_{\mathcal B}$.
Choose $\varrho$ and then $\delta_*$ to make this factor less than $1/2$.
For $w=1$ the contraction gives $U\in C([0,S];H^1_y\HH)$,
continuously in $z$. By \eqref{eqtn_lift} and uniqueness,
$e^{-\varrho|\xi|^2}U=T_{\kappa,z}V$. Applying the weighted estimate
to this solution and absorbing gives
\begin{equation}\label{kg26:lift}
 \|w_{(l,j)}U\|_{\mathcal B}
 \le C_\kappa\|w_{(l,j)}V\|_{L^2_sH^1_y}
 \le C_\kappa\sum_{n,k}e^{-4\gamma(|l-n|+|j-k|)}
           \|f\|_{\mathcal B(\Omega_{nk})}.
\end{equation}
Restrict to the cells $\Omega=(l,j)$, sum over $j$ and take the
supremum over $l$ to obtain \eqref{new:tiltedlift}.

\subsection{The commutator at a change of trace}\label{sec-families}
Let $f,g$ be real columns for the same $F$ with $D_f,D_g<\infty$. We
use the union of their jump sets, inserting zero increments where
needed. With independent space-time variables in the two factors, put
\begin{equation}\label{def-history-interaction}
 I_\Omega(f,g)=\|(w_\Omega\M f)\otimes(w_\Omega\M g)
                  -(w_\Omega\M g)\otimes(w_\Omega\M f)\|_{L^1},
 \qquad \mathcal I(f,g)=\sum_\Omega I_\Omega(f,g).
\end{equation}
The norm integrates the Euclidean tensor norm over two copies of
$(0,S)\times\R$, and the sum runs over the cells of \eqref{norm-cells}.

\emph{Alternating products.}
Fix a cell $\Omega$ and write $w=w_\Omega$. Put
\[
 \mathcal C_\M(f,g)=2Q(f,T_{\kappa,z}\M g),\qquad
 \mathcal C_{\M\xi_1}(f,g)=2Q\big(f,T_{\kappa,z}\M(\xi_1g)\big).
\]
Uniformly on the three circles, for both $\mathcal C=\mathcal C_\M$
and $\mathcal C=\mathcal C_{\M\xi_1}$,
\begin{equation}\label{new:rank}
 \|w^2(\mathcal C(f,g)-\mathcal C(g,f))\|_{L^2_sH^1_y\mathcal V'}
 \le C_\kappa\{I_\Omega(f,g)+D_\Omega(f)B_\Omega(g)+B_\Omega(f)D_\Omega(g)
 +D_\Omega(f)D_\Omega(g)\}.
\end{equation}
Indeed, by \eqref{eqtn_lift}, \eqref{est_damped} and \eqref{est_absorb},
\[
 \|wT_{\kappa,z}\M g\|_{\mathcal B}
 \le C_\kappa\|w\M g\|_{L^2_sH^1_y}\le C_\kappa\|wg\|_{\mathcal B},
\]
and likewise for $\M(\xi_1g)$. Applying \eqref{est:cellproduct} to
$wf$ and $wT_{\kappa,z}\M g$ bounds each weighted product by
$C_\kappa\|wf\|_{\mathcal B}\|wg\|_{\mathcal B}$. It therefore suffices
to prove \eqref{new:rank} with $\|\Lambda(f,g)\|$ on the left for every
alternating bilinear map $\Lambda$ satisfying
\[
 \|\Lambda(f,g)\|\le\|wf\|_{\mathcal B_{\rm tr}}\|wg\|_{\mathcal B_{\rm tr}} .
\]
Set
\[
 \check g=\big(B_\Omega(f)+D_\Omega(f)\big)g
 -\left(\int_{\{\M f\ne0\}}\frac{w\M f\cdot w\M g}{|w\M f|}\right)f ,
\]
and contract the first factor in \eqref{def-history-interaction}
against the unit field $w\M f/|w\M f|$, set to zero where $\M f=0$.
Since the two coefficients in the definition of $\check g$ are
constants,
\begin{align*}
 B_\Omega(\check g)&\le I_\Omega(f,g)+D_\Omega(f)B_\Omega(g),\\
 D_\Omega(\check g)&\le \big(B_\Omega(f)+D_\Omega(f)\big)D_\Omega(g)
 +B_\Omega(g)D_\Omega(f).
\end{align*}
By alternation and Lemma~\ref{lem_local_moments},
\[
 \big(B_\Omega(f)+D_\Omega(f)\big)\|\Lambda(f,g)\|=\|\Lambda(f,\check g)\|
 \le C_\kappa\big(B_\Omega(f)+D_\Omega(f)\big)
 \big(B_\Omega(\check g)+D_\Omega(\check g)\big).
\]
The common factor cancels unless it vanishes, in which case
\eqref{est-local-moments} gives $f=0$.

\emph{Projected columns.}
For a polynomial $P$ set
\begin{equation}\label{eqn-family-lifts}
 V_i^g[P]=P(\mathcal A_\kappa)\Pi_i\M g,\quad
 g_i[P]=T_\kappa V_i^g[P],\quad Z_i^g[P]=V_i^g[P]-\M g_i[P].
\end{equation}
The initial values of $V_i^g[P]$ and $Z_i^g[P]$ are both
$P(\lambda_i)r_il_i\M g(0+)$ by \eqref{eq-resolvent-trace}. Let
$\mathcal Z_g$ be the supremum of $\int_0^S |Z_i^g[P](s)|_0\,ds$ over
$i$ and all polynomials $P$ with $\max_{\Gamma_i}|P|\le1$.

\begin{proposition}\label{new:cost}
Assume \eqref{new:stop}. For every column $g$ with $D_g<\infty$,
\begin{equation}\label{bound-input}
 \mathcal Z_g\le C\{D_g+D_*B_g+\mathcal I(a,g)+\mathcal I(d,g)\}.
\end{equation}
\end{proposition}
\begin{proof}
Put
\begin{equation}\label{new:remainder}
 \widetilde g=g-T_\kappa\M g,\qquad
 \widetilde g_z=\widetilde g+T_{\kappa,z}\flux_\perp \widetilde g .
\end{equation}
Then $(L_F+\kappa\mathbf P)\widetilde g=\mathcal L_z \widetilde g_z=L_Fg$ on steps by
\eqref{eqtn_lift}. Both fields have the incoming value and all jumps
of $g$, since the lifts are continuous and vanish at zero. By
\eqref{est_damped} and \eqref{est_absorb}, each weighted norm below is
bounded by $C_\kappa D_\Omega(g)$. Summing by \eqref{new:weights} gives
\begin{equation}\label{new:layers}
 \sum_\Omega(\|w_\Omega \widetilde g\|_{\mathcal B_{\rm tr}}
          +\|w_\Omega \widetilde g_z\|_{\mathcal B_{\rm tr}})\le C_\kappa D_g .
\end{equation}
This controls $\partial_y\widetilde g_z$ in the sum of the cell
$L^\infty_sL^2_y\HH$ norms using only one spatial derivative of each
jump. Since $\M(\xi_1g)=\DF\M g+\flux_\perp g$, \eqref{flux-split} and
\eqref{eq-resolvent-trace} give
\begin{equation}\label{new:res}
 \M(\xi_1g)=\mathcal A_\kappa\M g+\flux_\perp \widetilde g,\qquad
 (z-\mathcal A_\kappa)^{-1}\flux_\perp \widetilde g=(z-\DF)^{-1}\flux_\perp \widetilde g_z.
\end{equation}
Both identities hold at $0+$ and at both traces for $0<t\le S$.

\emph{Differentiation of the lift.}
By \eqref{new:tiltedlift}, $e^{\varrho|\xi|^2}T_{\kappa,z}\M g$ and
$e^{\varrho|\xi|^2}T_{\kappa,z}\M(\xi_1g)$ lie in $C([0,S];H^1_y\HH)$. By
\eqref{eqtn_lift}, for each unit spatial interval $I$,
\begin{align}
 \partial_sT_{\kappa,z}\M g-\kappa\DM(z-\DF)^{-1}\M g
 &=-\xi_1\partial_yT_{\kappa,z}\M g+2Q(F,T_{\kappa,z}\M g)
   -\kappa\mathbf P T_{\kappa,z}\M g\notag\\
 &\quad+\kappa\DM(z-\DF)^{-1}\flux_\perp T_{\kappa,z}\M g ,
 \label{kg26:derivative}
\end{align}
\begin{equation}\label{kg26:margin}
 \big\|\partial_sT_{\kappa,z}\M g-\kappa\DM(z-\DF)^{-1}\M g\big\|_{L^2(I;\mathcal V)}
 \le C_\varrho\|e^{\varrho|\xi|^2}T_{\kappa,z}\M g\|_{H^1(I;\HH)} .
\end{equation}
For \eqref{kg26:margin} use the boundedness of
$\nu^{3/2}e^{-\varrho|\xi|^2}$ and the last bound of \eqref{kg16-weight}
with $e^{\varrho|\xi|^2}$, where $\|e^{\varrho|\xi|^2}F\|_\HH$ is
uniformly bounded. It follows that
$T_{\kappa,z}\M g\in W^{1,\infty}(0,S;L^2_y\mathcal V)$. On each closed
step $F$ is absolutely continuous in $L^\infty_y\mathcal V$, since
$F_s=R-d\in L^2_sH^1_y\mathcal V$. Hence \eqref{est_formQ} gives
continuity of $\partial_sT_{\kappa,z}\M g$ there in $L^2_y\mathcal V'$,
and interpolation with \eqref{kg26:margin} gives continuity in
$L^2_y\HH$.

For $C_z=\partial_sT_{\kappa,z}\M g+\partial_yT_{\kappa,z}\M(\xi_1g)$ we have
\begin{align}
 \mathcal L_z C_z
 &=\kappa\DM(z-\DF)^{-1}\M L_Fg
   -\mathcal C_\M(d,g)+\mathcal C_\M(g,d)
   +\mathcal C_{\M\xi_1}(a,g)-\mathcal C_{\M\xi_1}(g,a)\notag\\
 &\quad+2Q(R,T_{\kappa,z}\M g),\notag\\
 C_z(0+)&=\kappa\DM(z-\DF)^{-1}\M g(0+),\notag\\
 \Delta_t C_z&=\kappa\DM(z-\DF)^{-1}\M\Delta_t g
   +2Q\big(\Delta_t F,(T_{\kappa,z}\M g)(t)\big),\qquad 0<t\le S .
 \label{new:pulse}
\end{align}
The first identity holds on steps. For the distributional calculation
on $(-\infty,S)$, extend $g$, $T_{\kappa,z}\M g$ and $T_{\kappa,z}\M(\xi_1g)$ by zero
to the past and $F$ by $F(0+)$. Then, in distributions,
\begin{equation}\label{eq:moment-measure}
 \partial_s\M g+\partial_y\M(\xi_1g)
 =\M\Big(\one_{(0,S)}L_Fg\,ds+g(0+)\delta_0
                     +\sum_{0<t<S}\Delta_t g\,\delta_t\Big).
\end{equation}
The lift equations acquire no atom since $T_{\kappa,z}\M g$ and
$T_{\kappa,z}\M(\xi_1g)$ vanish at zero. By continuity of $T_{\kappa,z}\M g$,
integration by parts on each step gives
\begin{equation}\label{kg26:average}
 \partial_s Q(F,T_{\kappa,z}\M g)
 =\big[Q(R-d,T_{\kappa,z}\M g)+Q(F,\partial_sT_{\kappa,z}\M g)\big]\,ds
    +\sum_{0<t<S}Q\big(\Delta_t F,(T_{\kappa,z}\M g)(t)\big)\,\delta_t ,
\end{equation}
with regular terms extended by zero. Here \eqref{est_formQ} gives
$Q:L^\infty_y\mathcal V\times L^2_y\mathcal V\to L^2_y\mathcal V'$.
Likewise
$\partial_y Q(F,T_{\kappa,z}\M(\xi_1g))=Q(a,T_{\kappa,z}\M(\xi_1g))+Q(F,\partial_yT_{\kappa,z}\M(\xi_1g))$
by local $H^1_y$ regularity. Differentiating the two lift equations
in $s$ and $y$ and adding, we obtain
\[
\begin{aligned}
 \mathcal L_z C_z&=\kappa\DM(z-\DF)^{-1}(\partial_s\M g+\partial_y\M(\xi_1g))\\
 &\quad+2\big[Q(R-d,T_{\kappa,z}\M g)+Q(a,T_{\kappa,z}\M(\xi_1g))\big]\,ds\\
 &\quad+2\sum_{0<t<S}Q\big(\Delta_t F,(T_{\kappa,z}\M g)(t)\big)\,\delta_t .
\end{aligned}
\]
This gives \eqref{new:pulse}, since $\M d=\M(\xi_1a)$ throughout and
hence $\mathcal C_\M(g,d)=\mathcal C_{\M\xi_1}(g,a)$. The initial atom in $\mathcal L_z C_z$ is
$\kappa\DM(z-\DF)^{-1}\M(g(0-)+\Delta_0g)\,\delta_0$. At $S$ define
$(\partial_sT_{\kappa,z}\M g)(S+)$ by \eqref{kg26:derivative} with the
outgoing data. Continuity of $T_{\kappa,z}\M g$, $\partial_yT_{\kappa,z}\M g$
and $\partial_yT_{\kappa,z}\M(\xi_1g)$ gives the same jump law.

\emph{Regularity after cancellation.}
By \eqref{kg26:margin} and \eqref{new:tiltedlift},
$X_0(C_z)\le C_{\kappa,\varrho} X_1(g)$, including both traces.
In the time derivative use also the explicit moment term in
\eqref{kg26:derivative}. The
regular source in \eqref{new:pulse} lies in $L^2_sH^1_y\mathcal V'$ by
\eqref{est:cellproduct}, and the initial value and jumps lie in
$H^1_y\HH$. More precisely, on each cell $I'\times I_k$,
\begin{equation}\label{kg26:products}
\begin{aligned}
 \big\|Q\big(\Delta_t F,(T_{\kappa,z}\M g)(t)\big)\big\|_{H^1(I_k;\HH)}
 &\le C_\varrho\|e^{\varrho|\xi|^2}\Delta_t F\|_{H^1(I_k;\HH)}
   X_1(e^{\varrho|\xi|^2}T_{\kappa,z}\M g),\\
 Y_{1,k}(Q(R,T_{\kappa,z}\M g);I')&\le C X_{1,k}(R;I')X_1(T_{\kappa,z}\M g;I').
\end{aligned}
\end{equation}
Use \eqref{kg16-weight} with $e^{\varrho|\xi|^2}$ and the boundedness of
$\nu e^{-\varrho|\xi|^2}$ in the first line, and \eqref{est_formQ} in the
second, putting the undifferentiated factor in $L^\infty_y$. Thus the
problem \eqref{new:pulse} has a solution at order one. On the finite
strip $X_0(C_z)<\infty$ gives $C_z\in\mathcal B_{0,{\rm tr}}$, and
uniqueness at order zero identifies this solution with $C_z$.

For each integer $l$ write $\Omega=(l,k)$ in sums over $k$. With the
supremum over the three circles,
\begin{equation}\label{kg26:center}
\begin{aligned}
 \sum_k\sup_z\|w_\Omega^2 C_z\|_{\mathcal B_{\rm tr}}
 &\le C\sum_k\big[D_\Omega(g)+I_\Omega(a,g)+I_\Omega(d,g)\big]\\
 &\quad+C(B_g+D_g)\bigg[\sum_k\big(D_\Omega(a)+D_\Omega(d)\big)\\
 &\qquad+\sum_{0<t\le S}e^{-4\gamma|l-t|}|e^{\varrho|\xi|^2}\Delta_t F|_1
  +\sum_{I'}e^{-4\gamma|l-\inf I'|}X_1(R;I')\bigg].
\end{aligned}
\end{equation}
Here $I'$ ranges over the time strips of \eqref{kg16-X}. Apply \eqref{est_damped} and \eqref{est_absorb} with
$w_\Omega^2$. The moment inputs cost $CD_\Omega(g)$. For $f=a,d$,
\eqref{new:weights} and \eqref{new:stop} give $B_\Omega(f)\le C$, and
$B_\Omega(g)+D_\Omega(g)\le C(B_g+D_g)$ in \eqref{new:rank}. In
\eqref{kg26:products} bound
$X_1(T_{\kappa,z}\M g)+X_1(e^{\varrho|\xi|^2}T_{\kappa,z}\M g)$ by
$C(B_g+D_g)$ using \eqref{est-local-moments} and \eqref{new:tiltedlift}.
Each cell bound is now independent of $z$. Sum over $k$ before summing
over the input cells, using
\[
 \sup_{I_p}(w_\Omega^2+|\partial_y w_\Omega^2|)(s,\cdot)
 \le C e^{-4\gamma(|l-s|+|k-p|)} .
\]

\emph{The transport measure.}
With the same extension by zero we have, on $(-\infty,S)$,
\begin{equation}\label{new:Zlaw}
\begin{aligned}
 (\partial_s+\DF\partial_y+\kappa)Z_i^g[P]
 &=P(\lambda_i)r_il_i(\partial_s\M g+\partial_y\M(\xi_1g))\\
 &\quad+\frac1{2\pi\mathrm i}\int_{\Gamma_i}P(z)(z-\DF)^{-1}\flux_\perp
                      (C_z-\partial_y\widetilde g_z)\,dz\,ds .
\end{aligned}
\end{equation}
Indeed, $\M(\xi_1g_i[P])=V_i^g[zP]-\DF Z_i^g[P]$ since
$V_i^g[zP]=\mathcal A_\kappa V_i^g[P]$. Taking moments in the equation
for $g_i[P]$ gives
\begin{equation}\label{new:two-resolvents}
 (\partial_s+\DF\partial_y+\kappa)Z_i^g[P]
 =\partial_s V_i^g[P]+\partial_y V_i^g[zP].
\end{equation}
Apply \eqref{eq-resolvent-trace} to $\M g$ and to
$\mathcal A_\kappa\M g=\M(\xi_1g)-\flux_\perp \widetilde g$. By \eqref{new:res},
\[
\begin{aligned}
 (V_i^g[P],V_i^g[zP])&=P(\lambda_i)r_il_i\big(\M g,\M(\xi_1g)\big)\\
 &\quad+\frac1{2\pi\mathrm i}\int_{\Gamma_i}P(z)(z-\DF)^{-1}\flux_\perp
 \big(T_{\kappa,z}\M g,T_{\kappa,z}\M(\xi_1g)-\widetilde g_z\big)\,dz .
\end{aligned}
\]
Taking the space-time divergence proves \eqref{new:Zlaw}. Only the
first term contributes atoms, since $T_{\kappa,z}\M g$ is continuous and
vanishes at zero. In particular,
$\Delta_t Z_i^g[P]=P(\lambda_i)r_il_i\Delta_t\M g$ for $0<t\le S$,
including the prescribed trace at $S$ by \eqref{kg26:causal}.

Write $\sigma_i^g[P]$ for the right side of \eqref{new:Zlaw}, an
$L^2_y$-valued measure in time, and $|\sigma_i^g[P]|_0$ for its total
variation measured in $|\cdot|_0$. For $\Omega=(l,k)$ with $0\le l<S$
and $\max_{\Gamma_i}|P|\le1$, its total variation in $L^2(I_k)$
satisfies
\begin{equation}\label{kg26:measure}
 |\sigma_i^g[P]|_{L^2(I_k)}([l,l+1)\cap[0,S))
 \le C\left(D_\Omega(g)+
       \sup_z\|w_\Omega^2 C_z\|_{\mathcal B_{\rm tr}}\right).
\end{equation}
Indeed, on the cell $\Omega$ the functions $w_\Omega^{-1}$ and
$\partial_yw_\Omega^{-1}$ are bounded. Thus $CD_\Omega(g)$ controls the
moment measure \eqref{eq:moment-measure}, including $\M g(0+)$ for $l=0$,
and, by the proof of \eqref{new:layers}, the $L^1_sL^2_y\HH$ norm of
$\partial_y\widetilde g_z$. The fields $C_z$ and $\widetilde g_z$ depend continuously
on $z$ in $\mathcal B_{\rm tr}$ by \eqref{est_damped} and
\eqref{est_absorb}, using \eqref{kg26:lift}, \eqref{est:cellproduct} and
\eqref{kg26:products} for differences of the data in \eqref{new:pulse}.
Summing \eqref{kg26:measure} over the cells and using
\eqref{kg26:center} and \eqref{new:weights} gives
\[
 |\sigma_i^g[P]|_0([0,S))\le C\{D_g+D_*(B_g+D_g)
                      +\mathcal I(a,g)+\mathcal I(d,g)\}.
\]
Translations have norm at most two in $|\cdot|_0$. Integration along
the three characteristics of $\DF$ therefore gives
\[
 \int_0^S|Z_i^g[P](s)|_0\,ds
 \le C\int_{[0,S)}\int_r^S e^{-\kappa(s-r)}ds\,d|\sigma_i^g[P]|_0(r)
 \le C\kappa^{-1}|\sigma_i^g[P]|_0([0,S)).
\]
Since $D_*\le1$, this proves \eqref{bound-input}.
\end{proof}

\subsection{Two times and one sample}\label{sec:equal-times}
For a positive integer $h$ set $t_n=nh$, $N=\lfloor S/h\rfloor$ and
$J_n=[t_n,\min(t_{n+1},S)]$, $0\le n\le N$. We sample at $t_n+$,
including $S+$ if $t_N=S$. Suprema on $J_n$ include both traces, even
when $J_N=\{S\}$. The norm $\ell^1 L^2$ sums over unit spatial cubes
the $L^2$ norms with values in $\HH$, in $\HH^{\otimes m}$ for functions
of $m$ velocities, and in $\R^3$ for moment fields. In $\ell^1 L^\infty(J;L^2)$
we take the supremum on each cube before summing. At a singleton
we use the trace norm.

\emph{Restarting a column.}
For the restart estimates we need only
$\sup_\Omega\|F-\mu\|_{\mathcal B(\Omega)}\le c_0\sqrt\gamma$, which
follows from \eqref{new:stop}. Fix $0<4\vartheta_*<c_0\gamma$ and set
$\chi_i(y)=e^{-2\vartheta_*\langle y-i\rangle}$. Let $E_0(s,r)$ denote
propagation by $L_F$ with zero source and continuous traces through
coefficient jumps. For $0\le r\le s\le S$,
\begin{equation}\label{est:restart}
 \|\chi_i E_0(s,r)u\|_{L^2_y\HH}
 \le C e^{\gamma(s-r)}\|\chi_i u\|_{L^2_y\HH}.
\end{equation}
Indeed, on $[r,s_1]\subset[0,S]$,
\[
 (L_F+\gamma\mathbf P)\big(e^{-\gamma(s-r)}f\big)
 =e^{-\gamma(s-r)}\big(L_Ff-\gamma(\mathbf I-\mathbf P)f\big)
\]
on steps. Apply \eqref{est_damped} at order zero with $\kappa$
replaced by $\gamma$, cutting the original cells at $r$ and $s_1$ and
truncating $\log\chi_i$ as after \eqref{w-local}. We have
$|(\log\chi_i)'|\le2\vartheta_*$. The microscopic source costs at most
$C\gamma^2\|e^{-\gamma(s-r)}\chi_i(\mathbf I-\mathbf P)f\|_{L^2_{s,y}\mathcal V}^2$,
which the microscopic dissipation absorbs. Superposing the responses
to the jumps as before Lemma~\ref{lem_local_moments} gives
\[
 \begin{aligned}
 \sup_{r\le s\le s_1}e^{-\gamma(s-r)}\|\chi_i f(s)\|_{L^2_y\HH}
 \le C\Big(&\|\chi_i f(r+)\|_{L^2_y\HH}
 +\gamma^{-1/2}\|\chi_i L_Ff\|_{L^2((r,s_1)\times\R;\mathcal V')}\\
 &+\sum_{r<t\le s_1}\|\chi_i\Delta_t f\|_{L^2_y\HH}\Big).
 \end{aligned}
\]
Here we take only the trace $r+$ at $r$ and both traces thereafter.
This proves \eqref{est:restart} and extends the homogeneous operator
by density to $L^2(\chi_i^2\,dy;\HH)$.

For two columns with the same coefficient define
\begin{equation}\label{new:W}
 W_n(f,g)=\sum_{j,k}e^{-\vartheta_*|j-k|}
 \|(f\otimes g-g\otimes f)(t_n+)\|_{L^2(I_j\times I_k;\HH^{\otimes2})},
 \qquad W(f,g)=\sum_{n=0}^N W_n(f,g).
\end{equation}
\begin{lemma}[Localized two-time propagation]\label{kg153:homogeneous}
Assume $\sup_\Omega\|F-\mu\|_{\mathcal B(\Omega)}\le c_0\sqrt\gamma$
as in \eqref{est:restart}. For any
$A\in L^2_{y,y'}\HH^{\otimes2}$ and $0\le r\le s,s'\le S$,
\begin{align}
 &\sum_i\big\|e^{-4\gamma(\langle y-i\rangle+\langle y'-i\rangle)}
 (\M\otimes\M)(E_0(s,r)\otimes E_0(s',r))A\big\|_{L^1_{y,y'}}\notag\\
 &\qquad\le Ce^{\gamma(s+s'-2r)}\sum_{j,p}e^{-\vartheta_*|j-p|}
                  \|A\|_{L^2(I_j\times I_p;\HH^{\otimes2})}.
 \label{kg153:hom-bound}
\end{align}
The constant may depend on $\kappa,\vartheta_*$, but not on the
times or $S$.
\end{lemma}
\begin{proof}
In the Hilbert tensor square of $L^2(\chi_i^2\,dy;\HH)$ the
operator norm is at most $Ce^{\gamma(s+s'-2r)}$ by \eqref{est:restart}.
Taking moments in both velocities and applying Cauchy--Schwarz
gives the weighted $L^1_{y,y'}$ bound, since
$e^{-4\gamma\langle y-i\rangle}/\chi_i\in L^2_y$ uniformly in $i$.
The extensions of $E_0$ to the weighted spaces agree on unweighted
$L^2_y\HH$ by density (the unweighted bound follows by the same
proof of \eqref{est:restart} with weight one). Decompose the input
into spatial cell pairs and use the triangle inequality and
\[
 \sum_i\sup_{I_j}\chi_i\,\sup_{I_p}\chi_i
 \le C(1+|j-p|)e^{-2\vartheta_*|j-p|}
 \le Ce^{-\vartheta_*|j-p|}.
\]
This proves \eqref{kg153:hom-bound}, first with finitely many cell
pairs and then by $L^2$ convergence and Fatou's lemma.
\end{proof}

For integers $0\le l<S$ put
\[
 e_l(f)=Y_0(L_Ff;[l,l+1]\cap[0,S])
       +\sum_{l<t\le\min(l+1,S)}|\Delta_t f|_0 .
\]
For $r=t_k\le s_1\le S$ write $v_f(s)=f(s)-E_0(s,r)f(r+)$, with the same
trace convention. Since $\inf_{I_i}\chi_i\ge c$ and
$\sup_{I_j}\chi_i\le Ce^{-2\vartheta_*|i-j|}$, summing the preceding
estimate for $v_f$ over $i$ gives
\begin{equation}\label{kg28:restart}
 \sum_i\sup_{r\le s\le s_1}e^{-\gamma(s-r)}
       \|\chi_i v_f(s)\|_{L^2_y\HH}
 \le C\sum_{r\le l<s_1}e_l(f).
\end{equation}
Each jump in $(r,s_1]$ belongs to exactly one interval $(l,l+1]$ with
$r\le l<s_1$. Restoring the homogeneous term and the trace at $t_k-$
gives
\begin{equation}\label{kg28:block}
 \sum_i\sup_{s\in J_k}\|f(s)\|_{L^2(I_i;\HH)}
 \le C_h\left(|f(t_k+)|_0+|\Delta_{t_k} f|_0+
         \sum_{t_k\le l<\min(t_{k+1},S)} e_l(f)\right).
\end{equation}
For $r=0$ and $s_1=S$ the same argument bounds the sum of the cell
suprema on $[0,S]$ by $Ce^{\gamma S}D_f$, which is used only for
finiteness.

\begin{proposition}[Recovery from a common sample]\label{kg31:sample}
Let $f,g$ be columns for the same $F$ with finite $D_f,D_g$, where $F$
satisfies \eqref{small-coefficient} with $\gamma$ in place of
$\kappa$. Uniformly in $S$ and the jump set,
\begin{align}
 B_f&\le C_h\big(D_f+\max_n|f(t_n+)|_0\big),\notag\\
 \mathcal I(f,g)&\le C_h\big\{W(f,g)+D_f B_g+D_g B_f\big\}.
 \label{est-sample-interaction}
\end{align}
More precisely, for each integer $n$,
\begin{equation}\label{local:twotimes}
\begin{aligned}
 \sum_i I_{(n,i)}(f,g)\le C_h&\sum_{k:\,t_k<S} e^{-\gamma|n-t_k|}W_k(f,g)\\
  {}+C_h&\sum_{0\le l<S}e^{-\gamma|n-l|}
             \big(e_l(f)B_g+e_l(g)B_f\big).
\end{aligned}
\end{equation}
Both interaction estimates hold with the additional factor
$e^{2\gamma|s-s'|}$ in the integrand of \eqref{def-history-interaction}.
Under \eqref{new:stop} the projected defect satisfies
\begin{equation}\label{new:Z}
 \mathcal Z_g\le C_h\{D_g+D_* B_g+W(a,g)+W(d,g)\}.
\end{equation}
\end{proposition}
\begin{proof}
The first bound follows from \eqref{kg28:block} and
$\sum_l e_l(f)\le D_f$. For $s\le s'<S$ take $r=t_k=h\lfloor s/h\rfloor$.
Expanding one factor at a time gives
\begin{align*}
 &f(s)\otimes g(s')-g(s)\otimes f(s')\\
 &\quad=(E_0(s,r)\otimes E_0(s',r))(f\otimes g-g\otimes f)(r+)\\
 &\qquad+v_f(s)\otimes g(s')-v_g(s)\otimes f(s')\\
 &\qquad+E_0(s,r)f(r+)\otimes v_g(s')-E_0(s,r)g(r+)\otimes v_f(s').
\end{align*}
Apply Lemma~\ref{kg153:homogeneous} to the first term.
For a separated product, the same spatial Cauchy--Schwarz
estimate in the two factors bounds its weighted moment norm by
$C\|\chi_i u\|_{L^2_y\HH}\|\chi_i v\|_{L^2_y\HH}$.
For each error term use \eqref{kg28:restart} up to $s_1=s'$ and the
bounds
\[
 \|\chi_i g(s')\|_{L^2_y\HH}\le B_g,\qquad
 \|\chi_i E_0(s,r)g(r+)\|_{L^2_y\HH}\le Ce^{\gamma h}B_g ,
\]
with the same bounds for $f$.

Since $s+s'-2r\le 2h+s'-s$ and $s'-s\le |s-n|+|s'-n|$, the spatial
integral summed over $i$, including the factor $e^{2\gamma(s'-s)}$, is
bounded by
\[
 C_h e^{-\gamma(|s-n|+|s'-n|)}
 \left[W_k(f,g)+\sum_{r\le l<s'}(e_l(f)B_g+e_l(g)B_f)\right].
\]
Both indices $r$ and $l$ in this expression lie in $[s-h,s']$. For
fixed $l$ the regions for different $k$ are disjoint in $s$. Thus the
time integral attached to $l$ is bounded by
\[
 \int_{-\infty}^{l+h} e^{-\gamma|s-n|}\,ds
 \int_l^\infty e^{-\gamma|s'-n|}\,ds'
 \le 4\gamma^{-2}e^{\gamma h-\gamma|n-l|},
\]
and likewise for $r$.
Exchanging the copies proves \eqref{local:twotimes}. Summing in $n$
gives \eqref{est-sample-interaction}. Apply it to $(a,g)$ and $(d,g)$
in \eqref{bound-input} under \eqref{new:stop}. Since $D_a+D_d\le D_*$
and $B_a+B_d\le1$, this gives \eqref{new:Z}.
\end{proof}

\subsection{Propagation of the projected columns}\label{sec:sampled-families}
Here, in the next subsection and in Section~\ref{sec-spectrum}, we use the
coefficient bound
\begin{equation}\label{coef18}
 \sup_\Omega\|F-\mu\|_{\mathcal B(\Omega)}\le c_0\sqrt\gamma ,
\end{equation}
that is, \eqref{small-coefficient} with $\gamma$ in place of $\kappa$,
where $c_0$ is small enough for translated strips. We take the columns of
Subsection~\ref{sec:commutator} with the same $F$ and finite
$B_g,\mathcal Z_g$; no bound on $X_1(e^{\varrho|\xi|^2}a)$ is needed. We
suppress the input $g$ in $V_i^g[P]$ and $Z_i^g[P]$. Since
$V_i[zP]=\mathcal A_\kappa V_i[P]=\DF V_i[P]+\flux_\perp g_i[P]$,
\eqref{eqtn-damping} and \eqref{flux-split} give
\begin{align}
 L_F g_i[P]&=\kappa\DM Z_i[P],\qquad g_i[P](0)=0,
 \label{eq:forced-lifts}\\
 \M(\xi_1g_i[P])-\M g_i[zP]&=Z_i[zP]-\DF Z_i[P].
 \label{eqtn_flux_link}
\end{align}
The lifts are continuous through every update, and the jumps on the
right of \eqref{eqtn_flux_link} cancel by \eqref{kg26:causal}.

By $\sum_i\Pi_i=\mathbf I$, \eqref{new:remainder} and \eqref{new:res}, at both traces,
\begin{equation}\label{eq-recover-columns}
 g=\sum_i g_i[1]+\widetilde g,\qquad
 d=\sum_i a_i[z]+\widetilde d+T_\kappa\flux_\perp \widetilde a .
\end{equation}
The second identity uses
$\M d=\M(\xi_1a)=\mathcal A_\kappa\M a+\flux_\perp \widetilde a$
for the derivative columns. If $D_g<\infty$, then
\begin{equation}\label{est:sample-layers}
 \sum_{n=0}^N\big(\|\widetilde g\|_{\ell^1 L^\infty(J_n;L^2)}
    +\|T_\kappa\flux_\perp \widetilde g\|_{\ell^1 L^\infty(J_n;L^2)}\big)
 \le C_\kappa D_g .
\end{equation}
Indeed, $\widetilde g_z=\widetilde g+T_{\kappa,z}\flux_\perp \widetilde g$, so
\[
 T_\kappa\flux_\perp \widetilde g=\frac1{2\pi\mathrm i}\sum_i
                  \int_{\Gamma_i} \widetilde g_z\,dz .
\]
In \eqref{new:layers}, which is uniform on the circles under
\eqref{small-coefficient}, restrict each weight to its own cell, where
it is bounded below. Each closed unit strip meets at most three blocks
$J_n$. This counts both traces at every sample, including $S+$ when
$J_N=\{S\}$.

\emph{Two representations.}
Let $E_{\kappa,z}(s,r)$ propagate the homogeneous equation for
$\mathcal L_z$, as $E_0(s,r)$ does for $L_F$. For $0\le r\le s\le S$,
\begin{align}
 g_i[P](s)&=\int_0^s(T_\kappa\Pi_i)(s,u)V_i[P](u)\,du,\notag\\
 (T_\kappa\Pi_i)(s,u)&=\frac{\kappa}{2\pi\mathrm i}
      \int_{\Gamma_i} E_{\kappa,z}(s,u)\DM(z-\DF)^{-1}\,dz,\qquad 0\le u\le s,
 \label{duhamel-outer}\\
 g_i[P](s)&=E_0(s,r)g_i[P](r)
       +\kappa\int_r^s E_0(s,v)\DM Z_i[P](v)\,dv .
 \label{duhamel-inner}
\end{align}
The kernel in \eqref{duhamel-outer} does not depend on $P$.
Equivalently, one may integrate against $\M g$ and insert $P(z)$ in the
contour integral.

To justify these formulas, first take $w=e^{\pm\vartheta y}$ with
$0\le\vartheta\le c_0\gamma$. On $L^2(w^2\,dy;\HH)$,
\begin{equation}\label{est-two-flows}
 \|E_{\kappa,z}(s,r)\|_w\le Ce^{-16\gamma(s-r)},\qquad
 \|E_0(s,r)\|_w\le Ce^{\gamma(s-r)}.
\end{equation}
For the first bound use \eqref{est_damped} at order zero on $[r,S]$
with the original cells cut at $r$, the weight $we^{16\gamma(s-r)}$ and
\eqref{est_absorb}; here $16\gamma+\vartheta\le c_0\kappa$. The first
bound also holds for $L_F+\kappa\mathbf P$. For $E_0$ use the proof of
\eqref{est:restart} with $w$. Truncate the logarithms as after
\eqref{w-local}, pass to the limit on data of compact support and
extend by density. Retaining the cell terms on $[r,S]$ gives
\[
 \|we^{16\gamma(\cdot-r)}E_{\kappa,z}(\cdot,r)f\|_{\mathcal B_0}
 +\|we^{-\gamma(\cdot-r)}E_0(\cdot,r)f\|_{\mathcal B_0}
 \le C_\kappa\|wf\|_{L^2_y\HH}.
\]

Both evolutions are jointly strongly continuous on $L^2_y\HH$. For
$\mathcal L=L_F$ or $\mathcal L=\mathcal L_z$ and $f$ smooth with
compact support, $E(s,r)f-f$ has zero datum and source $-\mathcal Lf$.
By \eqref{est:cellproduct}, $L_Ff\in L^2_{s,y}\mathcal V'$ on the fixed
strip, and the terms of finite rank in velocity are uniformly bounded
in $L^2_y\mathcal V'$. Thus \eqref{est_damped} and the proof of
\eqref{est:restart} give $E(s,r)f\to f$ uniformly in $r$ and $z$ as
$s-r\downarrow0$. Density and the evolution law give joint continuity
in $s$ and $r$. For continuity in $z$ apply \eqref{est_absorb} to the
difference source $\kappa\DM\big[(z-\DF)^{-1}-(z'-\DF)^{-1}\big]
\flux_\perp E_{\kappa,z'}(\cdot,r)f$. For $0\le u<S$, extension by zero
gives
\[
 \mathcal L(\one_{\{s\ge u\}}E(s,u)f)=f\delta_u
 \quad\text{on }(-\infty,S).
\]
Replace $f$ by the source at time $u$ and integrate in $u$ at fixed
$s$. The cell bound of order zero in \eqref{est_damped} and
\eqref{est:cellproduct} justify Fubini's theorem in the weak equation
for sources in $L^2_{s,y}\HH$ on the finite strip. Uniqueness now
gives \eqref{duhamel-inner} from \eqref{eq:forced-lifts}, and
\eqref{duhamel-outer} from \eqref{eqtn_lift}, \eqref{Riesz-projections}
and $\Pi_i V_i[P]=V_i[P]$. The kernel is strongly continuous for
$0\le u\le s\le S$, with $(T_\kappa\Pi_i)(u,u)=\kappa\DM r_il_i$.

For $0\le r\le u\le\sup J_n$, with $x_+=\max(x,0)$,
\begin{equation}\label{est_history_cell}
 \big\|\one_{\{s\ge u\}}(T_\kappa\Pi_i)(s,u)\M
        E_0(u,r)f\big\|_{\ell^1 L^\infty(J_n;L^2)}
 \le C e^{-16\gamma(t_n-u)_++\gamma(u-r)}
                      \|f\|_{\ell^1 L^2}.
\end{equation}
Indeed, from $I_k$ to $I_j$ apply \eqref{est-two-flows} to the
composition with the same weight $e^{\pm c_0\gamma y}$, choosing the
sign of $j-k$. This gives the factor $C\kappa e^{-c_0\gamma|j-k|}$ in
the cell estimate. Take the supremum on each output cell and sum,
using $\kappa\sum_j e^{-c_0\gamma|j-k|}\le C$. The same estimate holds
for the kernel alone on moment data with $r=u$, and inserting $P(z)$
costs $\max_{\Gamma_i}|P|$. Apply Minkowski's inequality at fixed $s$
before taking each supremum. This gives
\begin{equation}\label{est-projected-partner}
\begin{aligned}
 \|g_i[P]\|_{\ell^1 L^\infty(J_n;L^2)}
 &\le C\max_{\Gamma_i}|P|\int_0^{\sup J_n}
       e^{-16\gamma(t_n-u)_+}|\M g(u)|_0\,du\\
 &\le C\big(h+(16\gamma)^{-1}\big)\max_{\Gamma_i}|P|
       \sup_{0\le u\le\sup J_n}|g(u)|_0 .
\end{aligned}
\end{equation}

\subsection{A common initial time}
Let $m\in\{1,2\}$ and, for $1\le \alpha\le m$, $g_\alpha=g_{i_\alpha}[p_\alpha]$ and
$Z_\alpha=Z_{i_\alpha}[p_\alpha]$. For $s\in J_n$ we split $[0,s]^m$ according to
\begin{equation}\label{eq-common-cut}
 k_n(u)=\min\big\{(n-1)_+,\lfloor\min_\alpha u_\alpha/h\rfloor\big\}
\end{equation}
and set, for $0\le k\le(n-1)_+$,
\begin{equation}\label{eq:history-block}
 \mathcal T_{nk}(s)=\int_{\{u\in[0,s]^m:\,k_n(u)=k\}}
 \bigotimes_{\alpha=1}^m
 \big((T_\kappa\Pi_{i_\alpha})(s,u_\alpha)\M E_0(u_\alpha,t_k)\big)\,du .
\end{equation}
In the region $k_n(u)=k$ every $u_\alpha\ge t_k$. For $n\ge1$ the last
region is $[t_{n-1},s]^m$, and in an earlier region some $u_\alpha<t_{k+1}$.

\begin{proposition}\label{prop-history-remainder}
On every $J_n$ with $0\le n\le N$,
\begin{equation}\label{eq:sampled-history}
 \bigotimes_\alpha g_\alpha(s)=
 \sum_{0\le k<n}\mathcal T_{nk}(s)\bigotimes_\alpha g_\alpha(t_k)
 +\mathcal R_n(s),
\end{equation}
where the operators $\mathcal T_{nk}$ do not depend on the polynomials
$p_\alpha$. Moreover,
\begin{align}
 &\sum_{0\le n\le N}\|\mathcal R_n\|_{\ell^1 L^\infty(J_n;L^2)}
 \notag\\
 &\qquad\le C_{\kappa,h}\sum_{\alpha=1}^m
 \left(\int_0^{S}|Z_\alpha(r)|_0\,dr\right)
 \prod_{\alpha'\ne \alpha}\max_{0\le n'\le N}\|g_{\alpha'}\|_{\ell^1 L^\infty(J_{n'};L^2)}.
 \label{est_forced_sum}
\end{align}
\end{proposition}

\begin{proof}
Write $\|\cdot\|_{J_n}$ for the norm in
\eqref{est_forced_sum} on one block, with values in $\HH^{\otimes m}$.
We prove
\begin{equation}\label{local:history}
 \|\mathcal R_n\|_{J_n}\le C_{\kappa,h}\sum_\alpha
 \left(\int_0^{\sup J_n}e^{-14\gamma(t_n-v)_+}|Z_\alpha(v)|_0\,dv\right)
 \prod_{\alpha'\ne \alpha}\max_{n'\le n}\|g_{\alpha'}\|_{J_{n'}}.
\end{equation}

In \eqref{duhamel-outer} replace $V_{i_\alpha}[p_\alpha]$ by $\M g_\alpha$ one factor
at a time, before partitioning the box. The difference is
$\int_0^s (T_\kappa\Pi_{i_\alpha})(s,v)Z_\alpha(v)\,dv$, bounded in the block norm by
$C\int_0^{\sup J_n} e^{-16\gamma(t_n-v)_+}|Z_\alpha(v)|_0\,dv$ by
\eqref{est_history_cell}. An unchanged factor is $g_{\alpha'}(s)$. A
replaced factor costs at most $C_{\kappa,h}\max_{n'\le n}\|g_{\alpha'}\|_{J_{n'}}$
by the same estimate. The block norm of a tensor product is at most
the product of the block norms.

With $k=k_n(u)$ as in \eqref{eq-common-cut}, replace $g_\alpha(u_\alpha)$ in turn
by $E_0(u_\alpha,t_k)g_\alpha(t_k)$ under the integral. The resulting integrals
give the sum in \eqref{eq:sampled-history}; for $n=0$ the only region
contributes zero, since every $g_\alpha(0)=0$. By \eqref{duhamel-inner} the difference in
factor $\alpha$ is
\[
 \kappa\int_{t_k}^{u_\alpha} (T_\kappa\Pi_{i_\alpha})(s,u_\alpha)\M E_0(u_\alpha,v)\DM Z_\alpha(v)\,dv .
\]
Apply Minkowski's inequality at fixed $s$, then take the supremum on
each cube, retaining the restrictions $u_{\alpha'}\le s$ in
\eqref{est_history_cell}. For fixed $u\in[0,\sup J_n]^m$ the cost of this
replacement is at most
\[
 C_\kappa e^{-16\gamma\sum_{\alpha'}(t_n-u_{\alpha'})_++2\gamma(\sup J_n-t_k)}
 \left(\int_{t_k}^{\sup J_n}|Z_\alpha(v)|_0\,dv\right)
 \prod_{\alpha'\ne \alpha}\max_{n'\le n}\|g_{\alpha'}\|_{J_{n'}},
\]
since there are at most two factors, each propagated from a time $\ge t_k$.

For $\vartheta>0$ and $r\ge0$, integration in a coordinate attaining the
maximum gives
\begin{equation}\label{est-lag-integral}
 \int_{\{u\in[0,\sup J_n]^m:\,\max_\alpha(t_n-u_\alpha)_+\ge r\}}
 e^{-\vartheta\sum_\alpha(t_n-u_\alpha)_+}\,du
 \le m(h+\vartheta^{-1})^m e^{-\vartheta r}.
\end{equation}
On the region indexed by $k$,
\[
 (t_n-t_k-h)_+=(n-k-1)_+h\le\max_\alpha(t_n-u_\alpha)_+,\qquad
 \sup J_n-t_k\le (2+(n-k-1)_+)h .
\]
On the whole box we use
\[
 -16\gamma\sum_\alpha(t_n-u_\alpha)_++2\gamma(\sup J_n-t_k)
 \le 4\gamma h-14\gamma\sum_\alpha(t_n-u_\alpha)_+ .
\]
At fixed $v$ the condition $t_k\le v$ allows $r=(t_n-v-h)_+$. Tonelli's
theorem and \eqref{est-lag-integral} with $\vartheta=14\gamma$ give
\eqref{local:history}. Finally,
\[
 \sup_{0\le v\le S}\sum_{n:\,v\le \sup J_n}e^{-14\gamma(t_n-v)_+}
 \le 1+(1-e^{-14\gamma h})^{-1},
\]
which proves \eqref{est_forced_sum}, also when $J_N=\{S\}$.
\end{proof}

\section{Heat flow along the characteristic families}\label{sec-spectrum}

We compare the projected equations of Section~\ref{sec:history} with
heat flows along the three characteristic families. The comparison
rests on the low-frequency expansion of the linearized Boltzmann
operator, which goes back to Ellis and Pinsky~\cite{EP}. For the
separation of particle and fluid waves in the Green's function,
see Liu and Yu \cite{LY04,LYGreen}. For cutoff kernels with
velocity exponent in $[0,1)$, Chang, Wang and Wu resolved nonlinear diffusion
waves and compared the macroscopic fields at large times with
compressible Navier--Stokes flow in Theorems~1.1--1.2 of \cite{CWW}. Their small initial perturbation
has compact spatial support and need not be differentiable in space.
Here the comparison with heat flow is made anew on each sampling
interval for the hard-sphere kernel. At the Maxwellian the latest
sample in \eqref{eq:sampled-history} selects
one characteristic family, up to an error that decays exponentially
in a complex strip of frequencies. On each sampling interval, the kinetic endpoint, the smoothed moments and the
smoothed currents then follow the heat flow from the sampled moment, and one Taylor
expansion gives the first correction for all three. Projection onto fixed directions
turns these local comparisons into bounds that can be summed over the history.

\subsection{Fourier multipliers at the Maxwellian}
We work in the complexification of $\HH$. At $F=\mu$, the Fourier
transform in $y$ with kernel $e^{-\mathrm iky}$ turns $L_\mu$ and
$\mathcal L_z$ into $\partial_s+\mathcal L(k)$ and
$\partial_s+\mathcal L_z(k)$, where
\begin{equation}\label{eqn-generators}
 \mathcal L(k)=\nu-K_\mu+\mathrm ik\xi_1,\qquad
 \mathcal L_z(k)=\mathcal L(k)+\kappa\DM (z-\DF)^{-1}\M(z-\xi_1).
\end{equation}
Indeed, $\kappa\mathbf P-\kappa\DM(z-\DF)^{-1}\flux_\perp
=\kappa\DM(z-\DF)^{-1}\M(z-\xi_1)$, since
$\M(\xi_1g)=\DF\M g+\flux_\perp g$, and the row $\M(z-\xi_1)$ is
bounded on $\HH$. Over a time $t$ the multipliers of $E_0$ and
$E_{\kappa,z}$ are $e^{-t\mathcal L(k)}$ and $e^{-t\mathcal L_z(k)}$.
For $n\ge1$ the last region in \eqref{eq:history-block} is
$[t_{n-1},s]^m$. Hence, by \eqref{duhamel-outer}, the multiplier of
$\mathcal T_{n,n-1}(s)$ for one factor is, with $t=s-t_{n-1}$,
\begin{equation}\label{eq:spectral-history}
 \widehat{\mathcal T}_i^\mu(t,k)=
 \frac{\kappa}{2\pi\mathrm i}\int_{\Gamma_i}\int_0^t
 e^{-(t-u)\mathcal L_z(k)}\DM (z-\DF)^{-1}\M e^{-u\mathcal L(k)}\,du\,dz .
\end{equation}
For two factors we take the tensor product at independent
frequencies. With $r_i$ as in Subsection~\ref{sec:flux-memory}, put
\begin{equation}\label{def_diffusion}
 \mathfrak D_i=\big\langle(\nu-K_\mu)^{-1}(\mathbf I-\mathbf P)\xi_1\DM r_i,\,
                       (\mathbf I-\mathbf P)\xi_1\DM r_i\big\rangle ,
\end{equation}
where $(\nu-K_\mu)^{-1}$ is the inverse of $\nu-K_\mu$ on $\ker\M$.

The coefficient in \eqref{def_diffusion} is the dissipation
coefficient in Lemma~5.4, (5.13) of Liu and Yu \cite{LYGreen}.
Indeed, in $L^2_\xi$ coordinates the unit fluid vector is
$\mu^{-1/2}\DM r_i$, the microscopic projection is conjugate to
$\mathbf I-\mathbf P$, and their collision generator has the sign
of $K_\mu-\nu$. With the same units of velocity and collision time
the two quadratic forms agree. For a related factorization
in entropy variables for finite-dimensional relaxation systems,
see (2.44)--(2.46) of Chen, Levermore and Liu \cite{CLL}.
Here it is the multiplier \eqref{eq:spectral-history} that must
select a single branch with an exponentially small remainder.
This gives the current estimate \eqref{bound-current-mult} even
after multiplication by $\sqrt t$.

\subsection{The three branches}

\begin{proposition}\label{prop:frequency}
There are $k_0,\delta_0,c>0$ such that for $t\ge0$,
$|\operatorname{Im}k|\le\delta_0$ and $i=1,2,3$,
\begin{align}
 \|e^{-t\mathcal L(k)}\|+\|\widehat{\mathcal T}_i^\mu(t,k)\|
 &\le Ce^{-ct} &&(|\operatorname{Re}k|\ge k_0),
 \label{est-away}\\
 \|\widehat{\mathcal T}_i^\mu(t,k)-
 e^{-\mathrm i kt\lambda_i(k)}\mathbf P_i(k)\|
 &\le Ce^{-ct} &&(|\operatorname{Re}k|\le k_0).
 \label{est:branch}
\end{align}
The speeds $\lambda_i(k)$ and the projections $\mathbf P_i(k)$ of
rank one are analytic near the closed rectangle
$\{|\operatorname{Re}k|\le k_0,\ |\operatorname{Im}k|\le\delta_0\}$,
and
\begin{align}
 \lambda_i(k)&=\lambda_i-\mathrm i \mathfrak D_i k+O(k^2),\qquad \mathfrak D_i>0,\notag\\
 \mathbf P_i(0)&=\DM r_i l_i\M,\qquad
 \M\xi_1\mathbf P_i(k)=\lambda_i(k)\M\mathbf P_i(k).
 \label{eqtn-modes}
\end{align}
\end{proposition}

\begin{proof}
We may take $c=\delta_0=c''\kappa$ with $c''$, $k_0$ and $C$ independent
of $\kappa$ for small $\kappa$. Write $k=\omega+\mathrm i\vartheta$.
By the symmetry of collisions and \eqref{eq_null}, $\nu-K_\mu$ is
self-adjoint on $\{f:\nu f\in\HH\}$. On a fixed strip about the real
axis, $\nu-\vartheta\xi_1\ge\nu/2$. Both operators in
\eqref{eqn-generators} have this domain and differ from
$\nu+\mathrm ik\xi_1$ by bounded operators, uniformly on the circles.
Their Duhamel series give the multipliers above and are analytic in
$k$ in operator norm for fixed $t$. Indeed, by $|\xi_1|\le C\nu$ the
free multiplier is contractive and analytic in operator norm, and the
$n$th iterated integral is bounded by $(Ct)^n/n!$. We prove the
energy bounds on the common domain and extend them by density.

Since $\flux_\perp\mathbf P=0$, \eqref{est-gap} gives
\[
 \operatorname{Re}\langle\mathcal L_z(k)f,f\rangle
 \ge c_{\rm gap}\|(\mathbf I-\mathbf P)f\|_{\mathcal V}^2
   +\tfrac\kappa2\|\mathbf Pf\|^2
   -C\kappa\|(\mathbf I-\mathbf P)f\|^2-C|\vartheta|\|f\|_{\mathcal V}^2 .
\]
The mixed term is bounded by
$C\kappa\|(\mathbf I-\mathbf P)f\|\|\mathbf Pf\|$.
Since $\|\mathbf Pf\|_{\mathcal V}\le C\|\mathbf Pf\|$, there is $c'>0$
such that for $|\vartheta|\le c'\kappa$
\begin{equation}\label{est-contour-flow}
 \sup_{z\in\Gamma_1\cup\Gamma_2\cup\Gamma_3}\|e^{-t\mathcal L_z(k)}\|
 \le e^{-c'\kappa t}.
\end{equation}
Consequently, on any invariant subspace on which $e^{-t\mathcal L(k)}$
is bounded by $Ce^{-\eta t}$ with a fixed $\eta>0$, the restriction of
$\widehat{\mathcal T}_i^\mu(t,k)$ has norm at most
\[
 C\kappa e^{-c'\kappa t}\int_0^t e^{-(\eta-c'\kappa)u}\,du
 \le C_\eta\kappa e^{-c'\kappa t}
 \qquad (2c'\kappa\le\eta).
\]

\emph{Frequencies away from zero.}
For every fixed $k_0>0$,
\begin{equation}\label{bound:angle}
 \sup_{|\omega|\ge k_0}\|\mathbf P e^{-\mathrm i\omega\xi_1/2}\mathbf P\|<1 .
\end{equation}
Indeed, the matrix entries of
$\mathbf Pe^{-\mathrm i\omega\xi_1/2}\mathbf P$ are continuous in $\omega$ and vanish at infinity. If the norm were one
at some $\omega\ne0$, then $e^{-\mathrm i\omega\xi_1/2}$ would map a
nonzero element of $\operatorname{ran}\mathbf P$ into
$\operatorname{ran}\mathbf P$. Thus $e^{-\mathrm i\omega\xi_1/2}$ times a
nonzero polynomial would be a polynomial, which is impossible on almost
every line parallel to the first axis.

For a unitary $U$, the map $f\mapsto(\mathbf Pf,\mathbf PUf)$ has
squared norm at most $1+\|\mathbf PU\mathbf P\|$, as one sees by
composing it with its adjoint. Pairing $u\in[0,1/2]$ with $u+1/2$,
we obtain from \eqref{bound:angle} a number $0<\sigma<1$ with
\begin{equation}\label{est_free_moment}
 \int_0^1\|\mathbf P e^{-\mathrm i\omega u\xi_1}f\|^2\,du
 \le\sigma^2\|f\|^2,\qquad |\omega|\ge k_0 .
\end{equation}
For $g(u)=e^{-u\mathcal L(\omega)}f$ with $\|f\|=1$, \eqref{est-gap}
gives
\begin{equation}\label{est:loss-unit}
 \int_0^1\|(\mathbf I-\mathbf P)g(u)\|_{\mathcal V}^2\,du
 \le C(1-\|g(1)\|^2).
\end{equation}
Since $(\nu-K_\mu)\mathbf P=0$, $\nu-K_\mu:\mathcal V\to\mathcal V'$ is
bounded and $\|\mathbf P e^{-\mathrm i\omega u\xi_1}\sqrt\nu\|\le C$,
the projected Duhamel formula gives
\[
 \sup_{0\le u\le1}\|\mathbf P(g(u)-e^{-\mathrm i\omega u\xi_1}f)\|
 \le C\int_0^1\|(\nu-K_\mu)g(v)\|_{\mathcal V'}\,dv
 \le C(1-\|g(1)\|^2)^{1/2}.
\]
Here one tests the equation against the freely transported vectors
in $\operatorname{ran}\mathbf P$. These vectors are uniformly bounded
in $\mathcal V$, so the collision source need only lie in
$L^1(0,1;\mathcal V')$. The formula follows first on the generator
domain and then by density and the energy estimate.
Since $\|g(u)\|$ is nonincreasing, \eqref{est_free_moment} and
\eqref{est:loss-unit} yield
\[
 \|g(1)\|\le\|g\|_{L^2(0,1;\HH)}
 \le\sigma+C(1-\|g(1)\|^2)^{1/2}.
\]
Since $\sigma<1$, it follows that
$\sup_{|\omega|\ge k_0}\|e^{-\mathcal L(\omega)}\|<1$. Cauchy's
estimate on the fixed strip gives
$\|e^{-\mathcal L(k)}-e^{-\mathcal L(\omega)}\|\le C|\vartheta|$ on its
middle half, uniformly in $\omega$. Iteration on a narrower strip,
with the Duhamel bound on the fractional step, gives decay
$Ce^{-\eta t}$ with $\eta$ independent of $\kappa$. This proves
\eqref{est-away} by \eqref{est-contour-flow} and the convolution
bound above.

\emph{The three small eigenvalues.}
On a small circle about zero, the resolvent of $\nu-K_\mu$ is bounded
into the graph domain by \eqref{est-gap}. Since $|\xi_1|\le C\nu$ and
$K_\mu$ is bounded, the Neumann series gives the rank-three Riesz
projection $\mathbf P(k)=\mathbf P+O(k)$ of $\mathcal L(k)$,
analytic into this domain. Its range is parametrized by
\[
 \Phi(k)=\mathbf P(k)\DM\big(\M\mathbf P(k)\DM\big)^{-1}.
\]
Invariance and $\M(\nu-K_\mu)=0$ give
\begin{equation}\label{eq-graph}
 \M\Phi(k)=\mathbf I,\qquad
 \mathcal L(k)\Phi(k)=\mathrm ik\Phi(k)\M\xi_1\Phi(k).
\end{equation}
The matrix $\M\xi_1\Phi(k)$ equals $\DF$ at zero, so its eigenvalues
$\lambda_j(k)$ are simple and, together with the spectral projections,
analytic near zero. Lifting the latter gives
\[
 \mathbf P_j(k)=\Phi(k)\left(\frac1{2\pi\mathrm i}\int_{\Gamma_j}
 (z-\M\xi_1\Phi(k))^{-1}\,dz\right)\M\mathbf P(k).
\]
These projections sum to $\mathbf P(k)$ and satisfy
$\mathcal L(k)\mathbf P_j(k)=\mathbf P_j(k)\mathcal L(k)
=\mathrm ik\lambda_j(k)\mathbf P_j(k)$ on the common domain. This
proves the second line of \eqref{eqtn-modes}, also at $k=0$.

Differentiating \eqref{eq-graph} at zero gives $\M\Phi'(0)=0$ and
\[
 \Phi'(0)=-\mathrm i(\nu-K_\mu)^{-1}(\mathbf I-\mathbf P)\xi_1\DM,\qquad
 \lambda_j'(0)=l_j\M\xi_1\Phi'(0)r_j=-\mathrm i \mathfrak D_j .
\]
By \eqref{est-gap}, $\mathfrak D_j=0$ would imply $(\xi_1-\lambda_j)\DM r_j=0$,
which is impossible in $\HH$. On $\ker\mathbf P(k)$ we have
$\|\mathbf Pf\|_{\mathcal V}\le C|k|\|f\|$, so the gap absorbs
$C|\vartheta|\|f\|_{\mathcal V}^2$. Since $\ker\mathbf P(k)$ is
invariant,
\begin{equation}\label{est-complement}
 \|e^{-t\mathcal L(k)}(\mathbf I-\mathbf P(k))\|\le Ce^{-\eta t}
\end{equation}
for some fixed $\eta>0$ and all sufficiently small $|k|$.

\emph{Selection of the characteristic family.}
Fix $k_0$ so small that for $|k|\le 2k_0$ the preceding bounds hold
and $|\lambda_j(k)-\lambda_j|\le\bar c/8$. By \eqref{eqn-generators}
and \eqref{eqtn-modes},
\begin{equation}\label{eq:select-generator}
 \big(\mathcal L_z(k)-\mathrm ik\lambda_j(k)\big)\mathbf P_j(k)
 =\kappa(z-\lambda_j(k))\DM (z-\DF)^{-1}\M\mathbf P_j(k).
\end{equation}
Hence on the range of $\mathbf P_j(k)$ the integrand of
\eqref{eq:spectral-history}, including the factor $\kappa$, equals
\[
 \frac1{z-\lambda_j(k)}\frac d{du}
 \Big(e^{-(t-u)\mathcal L_z(k)}e^{-\mathrm iku\lambda_j(k)}
 \mathbf P_j(k)\Big).
\]
Integration in $u$, followed by the contour integral, gives
\begin{equation}\label{eqtn-selection}
 \widehat{\mathcal T}_i^\mu(t,k)\mathbf P_j(k)
 =\delta_{ij}e^{-\mathrm ikt\lambda_j(k)}\mathbf P_j(k)
 -\frac1{2\pi\mathrm i}\int_{\Gamma_i}
 \frac{e^{-t\mathcal L_z(k)}\mathbf P_j(k)}{z-\lambda_j(k)}\,dz .
\end{equation}
The integral is $O(e^{-c'\kappa t})$ by \eqref{est-contour-flow}. The
complementary part costs $O(\kappa e^{-c'\kappa t})$ by
\eqref{est-complement} and the convolution bound. This proves
\eqref{est:branch} for $c''$ sufficiently small. At $k=0$ we have
$\M e^{-u(\nu-K_\mu)}=\M$ and $\mathcal L_z(0)\DM=\kappa\DM$, so
\eqref{eq:spectral-history} gives
$\widehat{\mathcal T}_i^\mu(t,0)=(1-e^{-\kappa t})\mathbf P_i(0)$.
Thus the decay rate in \eqref{est:branch} cannot exceed $\kappa$.
\end{proof}

\begin{corollary}\label{cor_diffusive}
Fix $\vartheta_0>0$. For $t$ sufficiently large and $|\operatorname{Im}k|\le\vartheta_0/\sqrt t$,
\begin{align}
 \big\|e^{\mathrm i kt\lambda_i}\widehat{\mathcal T}_i^\mu(t,k)
        -e^{-\mathfrak D_itk^2}\mathbf P_i(0)\big\|&\le C_{\vartheta_0} t^{-1/2},
 \label{est_heat_multiplier}\\
 \big\|\sqrt t\,e^{\mathrm i kt\lambda_i}\M(\xi_1-\lambda_i)
       \widehat{\mathcal T}_i^\mu(t,k)
     +\mathrm i \mathfrak D_i\sqrt t\,k\,e^{-\mathfrak D_itk^2}\M\mathbf P_i(0)\big\|
 &\le C_{\vartheta_0} t^{-1/2}.
 \label{bound-current-mult}
\end{align}
\end{corollary}

\begin{proof}
For small $\kappa$ the bounds hold uniformly once
$t\ge C_{\vartheta_0}\kappa^{-2}$. Put $\omega=\operatorname{Re}k$, and choose
$k_0$ in Proposition~\ref{prop:frequency} small before fixing the
strip. The fast terms in \eqref{est-away}--\eqref{est:branch}, even
after translation and application of the current row, cost at most
$C\sqrt t\,e^{-c''\kappa t+C_{\vartheta_0}\sqrt t}\le Ce^{-\sqrt t}$ once the time
threshold is increased. For $|\omega|\ge k_0$ the heat terms are
exponentially small as well.

For $|\omega|\le k_0$ put
$\Theta_i(k)=-\mathrm ik(\lambda_i(k)-\lambda_i)$. By \eqref{eqtn-modes}
and $t|k|^3\le4k_0t\omega^2+4\vartheta_0^3/\sqrt t$,
\begin{equation}\label{kg29:seg}
 |\Theta_i(k)+\mathfrak D_i k^2|\le C|k|^3,\qquad
 t\max\{\operatorname{Re}\Theta_i(k),-\mathfrak D_i\operatorname{Re}(k^2)\}
 \le C_{\vartheta_0}-\tfrac12\mathfrak D_i t\omega^2 .
\end{equation}
Integration along the segment between the two exponents gives
\[
 \|e^{t\Theta_i(k)}\mathbf P_i(k)-e^{-\mathfrak D_itk^2}\mathbf P_i(0)\|
 \le C_{\vartheta_0}(|k|+t|k|^3)e^{-\mathfrak D_i t\omega^2/2},
\]
which proves \eqref{est_heat_multiplier}. By \eqref{eqtn-modes}, the
contribution of the branch to the left side of \eqref{bound-current-mult},
divided by $\sqrt t$, is
\begin{equation}\label{kg29:row}
\begin{aligned}
 &(\lambda_i(k)-\lambda_i+\mathrm i\mathfrak D_i k)e^{t\Theta_i(k)}\M\mathbf P_i(k)\\
 &\qquad-\mathrm i\mathfrak D_i k\,\M
 \big(e^{t\Theta_i(k)}\mathbf P_i(k)-e^{-\mathfrak D_itk^2}\mathbf P_i(0)\big).
\end{aligned}
\end{equation}
Hence the error in the current on this branch is at most
$C_{\vartheta_0}\sqrt t\,(|k|^2+t|k|^4)e^{-\mathfrak D_i t\omega^2/2}\le C'_{\vartheta_0} t^{-1/2}$.
\end{proof}

\subsection{Local comparison with the heat flow}\label{sec-local-heat}
We compare the kinetic endpoint, the smoothed moments and the
smoothed currents with the heat flow from the sampled moment at the
start of a sampling interval. From here through
Section~\ref{sec:close} and in the appendix, $q\in(0,1)$ denotes a
geometric ratio; it is unrelated to the entropy flux $q(U)$.

Fix $m\in\{1,2\}$ and the families $i_1,\dots,i_m$ in
\eqref{eq:history-block}. In copy $\alpha$ of phase space write
$y_\alpha$ for the position and $\xi^{(\alpha)}$ for the velocity, and set
\begin{equation}\label{eq-scaled-frame}
 X_\alpha=\frac{y_\alpha-\lambda_{i_\alpha}s}{\sqrt h},\qquad
 \Delta_{\mathfrak D}=\sum_{\alpha=1}^m \mathfrak D_{i_\alpha}\partial_{X_\alpha}^2 ,
\end{equation}
with $\mathfrak D_i$ from \eqref{def_diffusion}. Functions of $y$ at time $s$ are written in the variables $X$ with the factor
$h^{m/2}$; this preserves $L^1$ norms, and in $L^2$ the change of variables and its
inverse have norms $h^{m/4}$ and $h^{-m/4}$. We suppress the
velocities and put
\begin{equation}\label{def-product-rows}
 \mathbf l=\bigotimes_{\alpha=1}^m(l_{i_\alpha}\M),\qquad
 \mathbf r=\bigotimes_{\alpha=1}^m(\DM r_{i_\alpha}),\qquad
 \mathbf l\mathbf r=1 .
\end{equation}
The kinetic $L^2$ norm in $X$ uses the measure
$\prod_\alpha\mu(\xi^{(\alpha)})^{-1}d\xi^{(\alpha)}$. For $j\in\mathbb Z^m$ write
$I_j=I_{j_1}\times\cdots\times I_{j_m}$.

For a continuous kinetic $L^2$ path $g(\tau)$, $0\le\tau\le1$, let
\begin{equation}\label{eq:smoothed-moments}
 u_g(\tau)=e^{\Delta_{\mathfrak D}/2}\mathbf l g(\tau),\qquad
 J_\alpha[g](\tau)=\sqrt h\, e^{\Delta_{\mathfrak D}/2}\mathbf l
              \big((\xi^{(\alpha)}_1-\lambda_{i_\alpha})g(\tau)\big),
\end{equation}
and collect the three errors
\begin{align}
 \mathfrak E_j(g)
 &=\|g(1)-\mathbf r e^{\Delta_{\mathfrak D}/2}u_g(0)\|_{L^2(I_j)}
 +\sup_{0\le\tau\le1}\|u_g(\tau)-e^{\tau\Delta_{\mathfrak D}}u_g(0)\|_{W^{1,\infty}(I_j)}
 \notag\\
 &\quad+\sup_{0\le\tau\le1}\sum_\alpha\|J_\alpha[g](\tau)+\mathfrak D_{i_\alpha}\partial_{X_\alpha}
                 e^{\tau\Delta_{\mathfrak D}}u_g(0)\|_{W^{1,\infty}(I_j)} .
 \label{def_heat_errors}
\end{align}
The two half steps in the first term give $\mathbf re^{\Delta_{\mathfrak D}}\mathbf lg(0)$.
Even at $\tau=0$, all derivatives fall on heat kernels of time at
least $1/2$.

Put $\delta=h^{-1/2}$, $c_i=\tfrac12\lambda_i''(0)$, and let
$\Delta_{\mathfrak D}(\zeta)=-\sum_\alpha\mathfrak D_{i_\alpha}\zeta_\alpha^2$ be the symbol of $\Delta_{\mathfrak D}$
at the Fourier frequency $\zeta\in\mathbb C^m$. For $|x\zeta|$ small
let $\mathbf r(x)$ be the vector in the range of
$\bigotimes_\alpha\mathbf P_{i_\alpha}(x\zeta_\alpha)$ normalized by
$\mathbf l\mathbf r(x)=1$. At $x=0$ this projection is
$\mathbf r\mathbf l$, so $\mathbf r(0)=\mathbf r$, and $\mathbf r(x)$ is
analytic in $x\zeta$. For $r=0,1$ let $\mathfrak E_j^{[r]}$ be the sum
in \eqref{def_heat_errors} in which the predictions for $g(1)$,
$u_g(\tau)$ and $J_\alpha[g](\tau)$ are replaced by the following
multipliers applied to $u_g(0)$:
\begin{equation}\label{kg29:predict}
\begin{aligned}
 \mathsf E^{[r]}&=e^{\Delta_{\mathfrak D}(\zeta)/2}\Big[\mathbf r+r\delta
           \Big(\mathbf r'(0)-\mathrm i\mathbf r\sum_bc_{i_b}\zeta_b^3\Big)\Big],\\
 \mathsf M_\tau^{[r]}&=e^{\tau\Delta_{\mathfrak D}(\zeta)}
   \Big(1-\mathrm i r\delta\tau\sum_bc_{i_b}\zeta_b^3\Big),\\
 \mathsf J_{\tau,\alpha}^{[r]}&=e^{\tau\Delta_{\mathfrak D}(\zeta)}\Big[-\mathrm i \mathfrak D_{i_\alpha}\zeta_\alpha+
 r\delta\Big(c_{i_\alpha}\zeta_\alpha^2-\tau \mathfrak D_{i_\alpha}\zeta_\alpha\sum_bc_{i_b}\zeta_b^3\Big)\Big].
\end{aligned}
\end{equation}
Thus $\mathfrak E_j^{[0]}=\mathfrak E_j$. Complex conjugation and
simplicity give $\lambda_i(-\bar k)=\overline{\lambda_i(k)}$ and
$\mathbf P_i(-\bar k)=\overline{\mathbf P_i(k)}$, so all three
multipliers preserve real functions. The last two satisfy
\begin{equation}\label{kg29:balance}
 \mathsf M_0^{[r]}=1,\qquad
 \partial_\tau\mathsf M_\tau^{[r]}+\sum_\alpha\mathrm i\zeta_\alpha\mathsf J_{\tau,\alpha}^{[r]}=0 .
\end{equation}
Indeed, the derivative of $-\mathrm ir\delta\tau\sum_bc_{i_b}\zeta_b^3$
cancels $\mathrm ir\delta\sum_\alpha c_{i_\alpha}\zeta_\alpha^3$, and the heat equation
cancels the remaining terms. Write
\begin{equation}\label{def-epsF}
 \epsilon_F=\sup_\Omega\|F-\mu\|_{\mathcal B(\Omega)} .
\end{equation}

\begin{proposition}\label{prop-local-heat}
Assume \eqref{coef18}, and fix $\vartheta>0$ and $0<q<1$. For all
sufficiently large integers $h$, all $0\le k<n<N$ and all kinetic
$f\in L^2$, define $f_k$ and $g$ by
\begin{equation}\label{eqn-moving-block}
 \begin{aligned}
 f_k(y)&=h^{-m/2}f\big((y_\alpha-\lambda_{i_\alpha}t_k)_{\alpha=1}^m/\sqrt h\big),\\
 g(\tau,X)&=h^{m/2}(\mathcal T_{nk}(s)f_k)(y),\qquad s=t_n+h\tau ,
 \end{aligned}
\end{equation}
where $X$ and $y$ are related by \eqref{eq-scaled-frame}. Then
\begin{equation}\label{est-local-heat}
 \mathfrak E_j(g)
 \le \big(C_{\vartheta,q}h^{-1/2}+C_{\vartheta,h}\epsilon_F\big)
 q^{n-k-1}
 \sum_{j'\in\mathbb Z^m}e^{-\vartheta|j-j'|_1}\|f\|_{L^2(I_{j'})} .
\end{equation}
More precisely, for $r=0,1$,
\begin{equation}\label{kg29:corrected}
 \mathfrak E_j^{[r]}(g)\le
 \big(C_{\vartheta,q}h^{-(1+r)/2}
       +C_{\vartheta,h}\epsilon_F\one_{\{k=n-1\}}\big)
 q^{n-k-1}\sum_{j'}e^{-\vartheta|j-j'|_1}\|f\|_{L^2(I_{j'})}.
\end{equation}
The constants may depend on $\kappa$ and are independent of $S$. If every slot belongs to the contact family, the last two terms of
\eqref{def_heat_errors} satisfy the bound for $r=1$ without the correction.
\end{proposition}

\begin{proof}
The path in \eqref{eqn-moving-block} is continuous in $L^2$ by the
strong continuity of the operators in \eqref{eq:history-block} and
dominated convergence, since the moving faces have measure zero.
First take $f$ supported in $I_{j'}$. With
$\vartheta_\alpha=\vartheta\operatorname{sgn}(j_\alpha-j'_\alpha)$ put
$w_X=e^{\sum_\alpha\vartheta_\alpha(X_\alpha-j'_\alpha)}$. This weight is bounded on
$I_{j'}$, and $\|w_X^{-1}\|_{W^{1,\infty}(I_j)}
\le C_\vartheta e^{-\vartheta|j-j'|_1}$. We estimate the weighted
differences on $\R^m$.

\emph{The latest sample at the Maxwellian.}
Take $k=n-1$ and $F=\mu$. Conjugation by $w_X$ replaces each real
frequency $\omega_\alpha$ by $\zeta_\alpha=\omega_\alpha+\mathrm i\vartheta_\alpha$, and the
multiplier bounds below hold for all $|\vartheta_\alpha|\le\vartheta$. For
one factor the resulting multiplier is
\begin{equation}\label{eq:tilted-sample}
 \widetilde{\mathcal T}_i(\tau,\zeta)=e^{\mathrm i\lambda_i\zeta\sqrt h(1+\tau)}
 \widehat{\mathcal T}_i^\mu\big(h(1+\tau),\zeta/\sqrt h\big).
\end{equation}
Indeed, in $y_\alpha$ the exponential weight shifts the frequency by
$\mathrm i\vartheta_\alpha/\sqrt h$. The free multiplier with loss remains
contractive since $\nu-\vartheta_\alpha\xi_1/\sqrt h\ge\nu/2$, and the
bounded perturbations in \eqref{eqn-generators} commute with the
weight, so the Duhamel series gives the shift for both evolutions.
The dilations cancel, and the translation over the time $h(1+\tau)$
gives the phase in \eqref{eq:tilted-sample}.

Apply Corollary~\ref{cor_diffusive} with $t=h(1+\tau)$ and
$\vartheta_0=\sqrt2\vartheta$, which is admissible since
$\sqrt{t/h}\,|\operatorname{Im}\zeta|\le\vartheta_0$. Applying $l_i$ in
\eqref{bound-current-mult}, multiplying by $\sqrt{h/t}$ and using
\eqref{est_heat_multiplier}, we obtain
\begin{align}
 &\|\widetilde{\mathcal T}_i(\tau,\zeta)-e^{-(1+\tau)\mathfrak D_i\zeta^2}\mathbf P_i(0)\|
 \notag\\
 &\quad+\|\sqrt h\,l_i\M(\xi_1-\lambda_i)\widetilde{\mathcal T}_i(\tau,\zeta)
       +\mathrm i \mathfrak D_i\zeta e^{-(1+\tau)\mathfrak D_i\zeta^2}l_i\M\|
 \le C_\vartheta h^{-1/2}.
 \label{est_scaled_rows}
\end{align}
Put $T_\tau=\bigotimes_\alpha\widetilde{\mathcal T}_{i_\alpha}(\tau,\zeta_\alpha)$. The
starting moment has the row $e^{\Delta_{\mathfrak D}(\zeta)/2}\mathbf l T_0$. We
claim that
\begin{equation}\label{bound-kinetic-end}
 \|T_1-\mathsf E^{[r]}e^{\Delta_{\mathfrak D}(\zeta)/2}\mathbf l T_0\|\le C_\vartheta\delta^{1+r},
\end{equation}
\begin{equation}\label{est_heat_rows}
\begin{aligned}
 |e^{\Delta_{\mathfrak D}(\zeta)/2}|\Big(&\|\mathbf l T_\tau-\mathsf M_\tau^{[r]}\mathbf l T_0\|\\
 &+\sum_\alpha\|\sqrt h\,\mathbf l(\xi_1^{(\alpha)}-\lambda_{i_\alpha})T_\tau
      -\mathsf J_{\tau,\alpha}^{[r]}\mathbf l T_0\|\Big)
 \le C_\vartheta\delta^{1+r}e^{-c|\omega|^2},
\end{aligned}
\end{equation}
in the operator norms on the kinetic Hilbert space.

Suppose first that $|\delta\omega_\alpha|\le k_0$ for every $\alpha$, with $k_0$
sufficiently small. For $0\le x\le\delta$ set
\[
 \Lambda_\alpha(x)=\frac{\lambda_{i_\alpha}(x\zeta_\alpha)-\lambda_{i_\alpha}}{x},
 \qquad \Theta(x)=-\mathrm i\sum_\alpha\zeta_\alpha\Lambda_\alpha(x),
\]
extended analytically to $x=0$. By \eqref{est:branch},
\[
 T_\tau=e^{(1+\tau)\Theta(\delta)}
       \bigotimes_\alpha\mathbf P_{i_\alpha}(\delta\zeta_\alpha)+O(e^{-ch}).
\]
Indeed, \eqref{kg29:seg} bounds the translated slow factors
uniformly, and the fast decay absorbs the factor
$C\sqrt h\,e^{C_\vartheta\sqrt h}$.
The operator $\mathbf r(\delta)\mathbf l$ is the identity on the range of
the product projection. Comparing with $\tau=0$ and using
\eqref{eqtn-modes} in the current row gives
\begin{equation}\label{kg29:evolve}
\begin{aligned}
 T_1&=e^{\Theta(\delta)}\mathbf r(\delta)\mathbf l T_0+O(e^{-ch}),\\
 \mathbf l T_\tau&=e^{\tau\Theta(\delta)}\mathbf l T_0+O(e^{-ch}),\\
 \sqrt h\,\mathbf l(\xi_1^{(\alpha)}-\lambda_{i_\alpha})T_\tau
 &=\Lambda_\alpha(\delta)e^{\tau\Theta(\delta)}\mathbf l T_0+O(e^{-ch}).
\end{aligned}
\end{equation}

Keep $\mathbf l T_0$ fixed and expand
\[
 \Big(e^{\Theta(x)}\mathbf r(x),\quad e^{\Delta_{\mathfrak D}(\zeta)/2}e^{\tau\Theta(x)},\quad
 e^{\Delta_{\mathfrak D}(\zeta)/2}\Lambda_\alpha(x)e^{\tau\Theta(x)}\Big)
\]
at $x=0$. Since $\Lambda_\alpha(0)=-\mathrm i\mathfrak D_{i_\alpha}\zeta_\alpha$,
$\Lambda_\alpha'(0)=c_{i_\alpha}\zeta_\alpha^2$, $\Theta(0)=\Delta_{\mathfrak D}(\zeta)$ and
$\Theta'(0)=-\mathrm i\sum_bc_{i_b}\zeta_b^3$, the Taylor polynomials
of degree $r$ evaluated at $x=\delta$ are $e^{\Delta_{\mathfrak D}(\zeta)/2}$ times
the multipliers in \eqref{kg29:predict}. For $p=0,1,2$, analyticity
gives
\[
 \|\partial_x^p\mathbf r(x)\|\le C|\zeta|^p,\qquad
 |\partial_x^p\Lambda_\alpha(x)|\le C|\zeta|^{p+1}.
\]
By \eqref{kg29:seg} with $t=x^{-2}$ and frequency $x\zeta_\alpha$,
$\operatorname{Re}\Theta(x)\le C_\vartheta-c|\omega|^2$, also at
$x=0$ by continuity. We have $|\Theta'(x)|\le C|\zeta|^3$
and $|\Theta''(x)|\le C|\zeta|^4$, so the second derivative
of the exponential has a polynomial factor of degree at most six. For the
moment and current, the factor $e^{\Delta_{\mathfrak D}(\zeta)/2}$
provides Gaussian decay even at $\tau=0$. Hence the first two derivatives
of the displayed triple are bounded by $C_\vartheta(1+|\omega|)^7e^{-c|\omega|^2}$,
uniformly in $\tau$. Taylor's formula and \eqref{est_scaled_rows}
prove \eqref{bound-kinetic-end} and \eqref{est_heat_rows}.

If $|\delta\omega_\alpha|>k_0$ for some $\alpha$, \eqref{est-away} in that factor
and \eqref{est_scaled_rows} in the other give
$\|T_\tau\|\le C_\vartheta e^{-ch}$. The current row costs at most
$C\sqrt h$, and $e^{\Delta_{\mathfrak D}(\zeta)/2}$ absorbs all polynomial factors
in the predictions. This proves both bounds at all frequencies.

Each prediction acts on $\mathbf lg(0)$ through a heat kernel of time
at least $1/2$, so the shifted predictions are the conjugated
operators. Plancherel's theorem gives the endpoint bound. For the
smoothed differences and their first derivatives, Fourier inversion
gives the bound
\[
 C_\vartheta\delta^{1+r}
 \|(1+|\omega|)e^{-c|\omega|^2}\|_2\,\|w_X f\|_2 .
\]

\emph{The contact family.}
The reflection $\xi_1\mapsto2\bar u-\xi_1$ is unitary on $\HH$ and
commutes with $\nu-K_\mu$ by \eqref{eqtn-hard-spheres}, with the same reflection
of $\xi_*$ and $n_1\mapsto-n_1$ on the sphere. It conjugates $\mathcal L(k)-\mathrm ik\bar u$ to
$\mathcal L(-k)+\mathrm ik\bar u$. The unique branch with zero centered
speed therefore satisfies $\lambda_2(k)-\bar u=-(\lambda_2(-k)-\bar u)$,
so that $c_2=0$. If all slots belong to the contact family, the two smoothed predictions for $r=1$
coincide with those for $r=0$, while the endpoint prediction still contains $\mathbf
r'(0)$.

\emph{Change of coefficient.} Write $E_0^\mu$ and $E_{\kappa,z}^\mu$ for
the evolutions in \eqref{est-two-flows} with $F$ replaced by $\mu$.
Let $w=e^{\vartheta_\alpha y_\alpha/\sqrt h}$ in one variable, and take $h$ so
large that $\vartheta/\sqrt h\le c_0\gamma$. Then
\begin{align}
 &e^{-\gamma(s-s_0)}\|E_0(s,s_0)-E_0^\mu(s,s_0)\|_w
 +e^{16\gamma(s-s_0)}\|E_{\kappa,z}(s,s_0)-E_{\kappa,z}^\mu(s,s_0)\|_w
 \le C_\kappa\epsilon_F .
 \label{est-two-differences}
\end{align}
For either evolution let $v$ be the solution at $\mu$, and let
$\widetilde w$ be the product of $w$ with the corresponding time weight
on the left. The difference has zero datum and the microscopic source
$2Q(F-\mu,v)$. By \eqref{est:cellproduct} at order zero and the cell
bound in the proof of \eqref{est-two-flows},
\[
 \|2Q(F-\mu,\widetilde wv)\|_{L^2_{s,y}\mathcal V'}
 \le C\epsilon_F\|\widetilde wv\|_{\mathcal B_0}
 \le C_\kappa\epsilon_F\|wv(s_0)\|_{L^2_y\HH}
\]
on $[s_0,S]$. The same weighted estimate for the difference gives
\eqref{est-two-differences}, with truncation as in the proof of
\eqref{est-two-flows}.

\emph{The remaining terms.}
Put $l=n-k-1$. For $l=0$ let $g_*$ be the difference of the paths at
$F$ and at $\mu$; for $l\ge1$ take $g_*=g$. Then
\[
 \sup_\tau\|w_Xg_*(\tau)\|_2
 \le C_{\kappa,\vartheta}
 e^{C_\vartheta(l+2)\sqrt h+2\gamma(l+2)h-16\gamma lh}
 \|f\|_{L^2(I_{j'})}
 \begin{cases}\epsilon_F,&l=0,\\1,&l\ge1.\end{cases}
\]
Indeed, for $l=0$ replace one evolution at a time in the integrand of
\eqref{eq:history-block}; then \eqref{est-two-differences} supplies
$\epsilon_F$ with exactly the time weights of \eqref{est-two-flows}.
For $l\ge1$ use only \eqref{est-two-flows}. The two dilations cancel,
the translation costs $e^{C_\vartheta(s-t_k)/\sqrt h}$, and the inner
evolutions cost at most $Ce^{2\gamma(s-t_k)}$. At fixed $s$ the proof
of \eqref{est-lag-integral} gives the sharper bound
\[
 \int_{\{u\in[0,s]^m:\ k_n(u)=k\}}
 e^{-16\gamma\sum_\alpha(s-u_\alpha)}\,du
 \le m(16\gamma)^{-m}e^{-16\gamma lh},
\]
since for $l\ge1$ some $s-u_\alpha\ge lh$. Finally, $s-t_k\le(l+2)h$.

For $r=0,1$ the weighted differences cost at most
$C_\vartheta\sqrt h\sup_\tau\|w_Xg_*(\tau)\|_2$: the velocity rows are
bounded once the factor $\sqrt h$ is extracted, and all smoothed terms
use derivatives of order at most five of tilted heat kernels with
times in $[1/2,3/2]$, which are uniformly bounded in $L^2$. For the
endpoint prediction we use their $L^1$ bounds. For $l=0$ this gives
$C_{\vartheta,h}\epsilon_F$ times the norm of the input. For $l\ge1$
use $l+2\le3l$, and take $h$ so large that $C_\vartheta/\sqrt h\le2\gamma/3$
and $h^{3/2}e^{-8\gamma h}\le q$. Then
\[
 C_\vartheta(l+2)\sqrt h+2\gamma(l+2)h-16\gamma lh
 \le-8\gamma lh,\qquad
 \sqrt h\,e^{-8\gamma lh}\le h^{-1}q^l.
\]
Finally, remove the weight and sum over $j'$; the weighted sum of the
input cell norms converges by the Cauchy--Schwarz inequality. For
fixed $h$, $n$ and $k$, truncations of $f$ to finitely many cells
converge in the unweighted path norm by \eqref{est-two-flows} and
\eqref{eq:history-block}. Their limits give \eqref{kg29:corrected},
and hence \eqref{est-local-heat}.
\end{proof}

Write $\mathfrak E_j^+=\mathfrak E_j^{[0]}+\mathfrak E_j^{[1]}$.
\begin{corollary}\label{cor:scaled-remainder}
For $\mathcal R_n$ in \eqref{eq:sampled-history} on a full interval,
let $g_n(\tau)$ be $\mathcal R_n(t_n+h\tau)$ written in the variables
$X$. Then
\begin{equation}\label{est-sum-split}
 \sum_{n<N}\sum_j\mathfrak E_j^+(g_n)
 \le C_h\sum_{n<N}\|\mathcal R_n
                    \|_{\ell^1L^\infty([t_n,t_{n+1}];L^2)} .
\end{equation}
\end{corollary}
\begin{proof}
One can take $C_h=Ch$. Fix $n$ and restrict $\mathcal R_n$ to one
physical unit cube $I_p$. Its image in $X$ has side $h^{-1/2}$, and
its center traces a segment $L_p$ of length at most $C\sqrt h$; it
therefore meets at most $C(1+\sqrt h)$ unit cubes over the interval.
By the Cauchy--Schwarz inequality, the $L^1_X$ norm of the rescaled
field, with values in the velocity space, is bounded by the original
$L^2$ norm on $I_p$. By the Gaussian bounds through order five, each
smoothed term on $I_j$ thus costs at most
\[
 C\sqrt h\,e^{-c\,\operatorname{dist}(I_j,L_p)^2}
 \sup_{s\in J_n}\|(\mu^{\otimes m})^{-1/2}\mathcal R_n(s)\|_{L^2(I_p)} .
\]
Cover $L_p$ by $O(1+\sqrt h)$ unit balls and sum over $j$ to obtain
$Ch$ times the displayed supremum. The unsmoothed endpoint meets at
most $2^m$ cubes up to null sets and costs $Ch^{m/4}$ times that
supremum. Summing first over $p$ and then over $n$ proves
\eqref{est-sum-split}.
\end{proof}

\subsection{Directional estimates}\label{sec-directions}
The operators in \eqref{eq:sampled-history} depend on the ordered
families and on the coefficient $F$, but not on the polynomials or
the input columns. We therefore project onto a fixed direction
throughout the history before estimating the heat error.

For $i\in\{1,2,3\}$ let
\[
 p_{i,0}(z)=1,\qquad p_{i,1}(z)=\sqrt h\,(z-\lambda_i).
\]
With $g_i[p]$ from \eqref{eqn-family-lifts} we define vectors of
kinetic functions indexed by $\beta\in\{0,1\}^m$. In one variable take
\begin{equation}\label{eq-single-array}
 G^{\beta}=g_i[p_{i,\beta}].
\end{equation}
For an ordered pair of families $(i_1,i_2)$ take
\begin{align}
 G^{\beta}
 &=g_{i_1}[p_{i_1,\beta_1}]\otimes g_{i_2}[z p_{i_2,\beta_2}]
 -g_{i_1}[z p_{i_1,\beta_1}]\otimes g_{i_2}[p_{i_2,\beta_2}] .
 \label{eq:pair-array}
\end{align}
For the column $F_y$ we take all three single arrays
\eqref{eq-single-array} and all nine ordered pairs \eqref{eq:pair-array}.
For two real columns $f,g$ with the same coefficient $F$ and for
$p=1,z$, take
\begin{align}
 G^\beta={}& f_{i_1}[p\,p_{i_1,\beta_1}]
                 \otimes g_{i_2}[p_{i_2,\beta_2}]
       - g_{i_1}[p_{i_1,\beta_1}]
                 \otimes f_{i_2}[p\,p_{i_2,\beta_2}] .
 \label{new:mixed}
\end{align}
In both terms the polynomial $p$ acts on $f$. In particular,
$f=g$ and $p=z$ give the negative of \eqref{eq:pair-array}. We allow
independent sources and take the union of the jump sets, extending
the increments by zero. Interchanging the two copies of phase space,
positions and velocities together, maps both pair arrays for the
families $(i_1,i_2)$ to the negatives of those for $(i_2,i_1)$:
\begin{equation}\label{kg28:swap}
 G_{i_1i_2}^{\beta_1\beta_2}(y_2,\xi^{(2)},y_1,\xi^{(1)})
 =-G_{i_2i_1}^{\beta_2\beta_1}(y_1,\xi^{(1)},y_2,\xi^{(2)}).
\end{equation}
The lifts are real, since the contour integrals are invariant under
conjugation. The cost of an array is
\begin{equation}\label{new:budget}
 \mathfrak C=
 \begin{cases}
 \mathcal Z_g &\text{for a single array from }g,\\
 B_g\mathcal Z_g&\text{for a pair array from }g,\\
 B_g\mathcal Z_f+B_f\mathcal Z_g&\text{for a mixed array}.
 \end{cases}
\end{equation}

The factors are evaluated at the same time and at independent
positions. Using \eqref{eq-scaled-frame} and \eqref{eq:smoothed-moments}
componentwise, set
\begin{equation}\label{def-sample-vector}
 G_n(\tau,X)=h^{m/2}G(t_n+h\tau,y),\qquad
 u_n=u_{G_n}(0)=e^{\Delta_{\mathfrak D}/2}\mathbf lG_n(0),
\end{equation}
for $0\le n<N$ and $0\le\tau\le1$, and also for $n=N$ and $\tau=0$.
The lifts are continuous across updates, so $G_n(1)=G_{n+1}(0)$, and
$G_0(0)=0$ by \eqref{eq:forced-lifts}. When $i_1=i_2$, the two changes
of coordinates agree and the heat operator commutes with the
interchange of the variables. Hence, by \eqref{kg28:swap},
\begin{equation}\label{eq:diagonal-zero}
 u_{n,00}(X_1,X_2)=-u_{n,00}(X_2,X_1),\qquad
 \int_{I_{(j,j)}}u_{n,00}\,dX=0 .
\end{equation}

For $0<q<1$ and $e\in\R^{2^m}$ write
\begin{equation}\label{def-past-direction}
 P_{nj}(e)=\sum_{k=0}^n q^{n-k}
 \sum_{j'\in\mathbb Z^m}e^{-2|j-j'|_1}\int_{I_{j'}}|e\cdot u_k|\,dX .
\end{equation}
Let $e_\beta$ be the coordinate vector indexed by $\beta$. If
$\beta_\alpha=0$, let $\beta^{(\alpha)}$ be obtained by changing this entry to
$1$.

\begin{proposition}\label{prop-direction}
Assume \eqref{coef18} and finite $B_g,\mathcal Z_g$ for each input column $g$.
Given $0<q<1$ and $0<\iota<1$, take $h$ sufficiently large and then
$\epsilon_F$ sufficiently small. There are nonnegative numbers
$Z_{nj}$, independent of $e$, with
\begin{equation}\label{est:total-direction}
 \sum_{n=0}^N\sum_j Z_{nj}
 \le C_{\kappa,h,q}\mathfrak C ,
\end{equation}
such that for every $e\in\R^{2^m}$ and $0\le n\le N$,
\begin{equation}\label{est-sample-direction}
 \|e\cdot G_n(0)\|_{L^2(I_j)}
 \le C_q P_{nj}(e)+|e|Z_{nj}.
\end{equation}
On each full interval, $n<N$, set
\[
 \bar J_{n,\alpha}=\int_0^1\big(J_\alpha[G_n](\tau)
          +\mathfrak D_{i_\alpha}\partial_{X_\alpha}e^{\tau\Delta_{\mathfrak D}}u_n\big)\,d\tau .
\]
Then
\begin{equation}\label{eq:heat-balance}
 \int_{I_j}\Big|u_{n+1}-e^{\Delta_{\mathfrak D}}u_n+\sum_\alpha\partial_{X_\alpha}\bar J_{n,\alpha}\Big|\,dX
 \le Z_{nj},
\end{equation}
and, for every $e$,
\begin{equation}\label{est-direction-flux}
 \|e\cdot(u_{n+1}-e^{\Delta_{\mathfrak D}}u_n)\|_{W^{1,\infty}(I_j)}
 +\sum_\alpha\|e\cdot\bar J_{n,\alpha}\|_{W^{1,\infty}(I_j)}
 \le\iota P_{nj}(e)+|e|Z_{nj}.
\end{equation}
For $0\le n\le N$ and $\beta_\alpha=0$,
\begin{align}
 &\|u_{n,\beta^{(\alpha)}}+\mathfrak D_{i_\alpha}\partial_{X_\alpha}u_{n,\beta}\|_{L^\infty(I_j)}
 \notag\\
 &\qquad\le\iota\big(P_{nj}(e_{\beta^{(\alpha)}})+P_{nj}(e_\beta)\big)
             +Z_{nj}.
 \label{est:adjacent-component}
\end{align}
With the same $Z_{nj}$, for $r=0,1$ and $n<N$,
\begin{equation}\label{kg29:alldir}
 \mathfrak E_j^{[r]}(e\cdot G_n)
 \le (C_q h^{-(1+r)/2}+C_{h,q}\epsilon_F)P_{nj}(e)+|e|Z_{nj}.
\end{equation}
The constants and smallness thresholds are independent of $S$. If all
slots belong to the contact family, $\iota$ may be replaced by
$C_q h^{-1}+C_{h,q}\epsilon_F$ in \eqref{est-direction-flux} and
\eqref{est:adjacent-component}.
\end{proposition}

For any choice of families we also prove the following refinement of
\eqref{est:adjacent-component}, with the same indices and the same
$Z_{nj}$:
\begin{equation}\label{kg55:adjacent}
\begin{aligned}
 &\left\|u_{n,\beta^{(\alpha)}}+\mathfrak D_{i_\alpha}\partial_{X_\alpha}u_{n,\beta}
 -\frac{c_{i_\alpha}}{\mathfrak D_{i_\alpha}\sqrt h}\partial_{X_\alpha}u_{n,\beta^{(\alpha)}}\right\|_{L^\infty(I_j)}\\
 &\qquad\le (C_q h^{-1}+C_{h,q}\epsilon_F)
 \big(P_{nj}(e_{\beta^{(\alpha)}})+P_{nj}(e_\beta)\big)+Z_{nj}.
\end{aligned}
\end{equation}
If $i_\alpha=2$, the correction term vanishes, even when the other family
is acoustic.

\begin{proof}
\emph{The moment equations.}
Since $l_i\DF=\lambda_i l_i$, \eqref{eq:forced-lifts} and
\eqref{eqtn_flux_link} give
\begin{align}
 (\partial_s+\lambda_i\partial_y)l_i\M g_i[p]
 +\partial_y l_i\M\big((\xi_1-\lambda_i)g_i[p]\big)
 &=\kappa l_i Z_i[p],\notag\\
 \sqrt h\,l_i\M\big((\xi_1-\lambda_i)g_i[p]\big)
 -l_i\M g_i[p_{i,1}p]
 &=\sqrt h\,l_i Z_i[(z-\lambda_i)p].
 \label{eq:two-moment-laws}
\end{align}
In the moving variables the half heat step acts separately on each
factor. By the first equation, the smoothed moment in each slot lies
in $W^{1,1}([0,1];L^2)$: the flux is continuous in $L^2$, the source
lies in $L^1_\tau L^2$, and the spatial derivative falls on the
Gaussian. The product rule for tensor products and the second
equation yield
\begin{align}
 \partial_\tau u_{G_n}+\sum_\alpha\partial_{X_\alpha}J_\alpha[G_n]&=\varphi_n,\notag\\
 (J_\alpha[G_n])_\beta-(u_{G_n})_{\beta^{(\alpha)}}
 &=\psi_{n,\alpha,\beta}\qquad(\beta_\alpha=0).
 \label{eq:scaled-laws}
\end{align}
To obtain $\varphi_n$, replace in $\mathbf lG_n$ each moment
$l_i\M g_i[p]$ in turn by $h\kappa l_i Z_i[p]$, sum, and apply the
half heat step. To obtain $\psi_{n,\alpha,\beta}$, replace only the moment
in slot $\alpha$ by $\sqrt h\,l_i Z_i[(z-\lambda_i)p]$ and smooth.
Multiplication by $p_{i,1}$ changes $\beta_\alpha=0$ to $\beta_\alpha=1$ in each
term and preserves the sign and every other polynomial factor.

Let $\mathcal R_{n,\beta}$ be the signed sum of the remainders in
\eqref{eq:sampled-history} for $G^\beta$, scaled as in
\eqref{def-sample-vector}. For $n<N$ put
\begin{align}
 Z^{\rm loc}_{nj}={}&\sum_\beta\mathfrak E_j^+(\mathcal R_{n,\beta})
 +\int_0^1\Big(\|\varphi_n\|_{L^\infty(I_j)}
 +\sum_{\alpha,\beta:\,\beta_\alpha=0}\|\psi_{n,\alpha,\beta}\|_{L^\infty(I_j)}
 \Big)\,d\tau ,
 \label{def-source-mass}
\end{align}
and set $Z^{\rm loc}_{Nj}=0$. Summing over the product terms in all
components, with input column $f_\alpha$ and polynomial $p_\alpha$ in slot $\alpha$,
put
\[
 \mathfrak c(v)=\sum_{\rm terms}\sum_\alpha
 \big(|Z_{i_\alpha}^{f_\alpha}[p_\alpha](v)|_0+|Z_{i_\alpha}^{f_\alpha}[zp_\alpha](v)|_0\big)
 \prod_{\alpha'\ne \alpha}B_{f_{\alpha'}}.
\]
Then
\begin{equation}\label{local:source}
 \sum_j Z^{\rm loc}_{nj}
 \le C_h\int_0^{t_{n+1}}e^{-14\gamma(t_n-v)_+}\mathfrak c(v)\,dv
 \quad(n<N),\qquad
 \int_0^S\mathfrak c(v)\,dv\le C_h\mathfrak C .
\end{equation}
Indeed, \eqref{local:history}, \eqref{est-projected-partner} and the
bound on one interval in the proof of \eqref{est-sum-split} give the
first inequality for the remainders. For the sources use
\[
 \sum_j\|e^{\Delta_{\mathfrak D}/2}f\|_{L^\infty(I_j)}\le C\|f\|_1 .
\]
The spatial Jacobian cancels $h^{m/2}$, and $d\tau=ds/h$ leaves the
factor $\kappa$ or $h^{-1/2}$ on the defect. Each partner costs
$C_hB_{f_{\alpha'}}$ by \eqref{est-projected-partner}. The polynomials form
a finite list with norms on the circles bounded by $C_h$, which gives
the second inequality by the definition of $\mathcal Z_g$. Since
\[
 \sum_{n<N:\,t_{n+1}\ge v}e^{-14\gamma(t_n-v)_+}
 \le 1+(1-e^{-14\gamma h})^{-1},
\]
we have $\sum_{n,j}Z^{\rm loc}_{nj}\le C_{\kappa,h}\mathfrak C$.

\emph{A common bound for all directions.}
Define
\begin{equation}\label{eq:common-remainder}
 \bar Z_{nj}=\sum_{k=0}^n q^{n-k}\sum_{j'}e^{-2|j-j'|_1} Z^{\rm loc}_{kj'} .
\end{equation}
Then $\sum_{n,j}\bar Z_{nj}\le C_q\sum_{n,j}Z^{\rm loc}_{nj}$. Let
$C_0\ge1$ be a constant depending only on $m$ and the diffusivities,
fixed below in the estimate for adjacent components. We prove that
\begin{equation}\label{est:all-directions}
 \mathfrak E_j(e\cdot G_n)\le\frac{q\iota}{C_0}P_{nj}(e)+2|e|\bar Z_{nj}
 \qquad (n<N).
\end{equation}
For $k\le n$,
\begin{equation}\label{est:weight-shift}
 \sum_{j'}e^{-4|j-j'|_1}P_{kj'}(e)
 \le C q^{k-n}P_{nj}(e),
\end{equation}
and the same inequality holds with $\bar Z$ in place of $P(e)$. This
follows from the triangle inequality and $\sum_{j'}e^{-2|j'|_1}<\infty$.

Fix $e$ and put $\eta_r=C_q h^{-(1+r)/2}+C_{h,q}\epsilon_F$ for
$r=0,1$. In \eqref{eq:sampled-history}, the input to $\mathcal T_{nk}$
after contraction with $e$ is precisely $e\cdot G_k(0)$ in the frame
at $t_k$, also for \eqref{new:mixed}. By subadditivity the contracted
remainder costs at most $|e|Z^{\rm loc}_{nj}$. Apply
\eqref{kg29:corrected} with $\vartheta=4$ and the ratio $q/2$. Since
$G_0(0)=0$, for $n<N$
\begin{align}
 \mathfrak E^{[r]}_j(e\cdot G_n)
 &\le |e|Z^{\rm loc}_{nj}+\eta_r\sum_{k=1}^{n-1}(q/2)^{n-k-1}
 \sum_{j'}e^{-4|j-j'|_1}\|e\cdot G_k(0)\|_{L^2(I_{j'})}.
 \label{ineq-direction-return}
\end{align}
Only the uncorrected error is needed to recover the kinetic input. For
$1\le k\le N$, the endpoint term in \eqref{def_heat_errors} and the
Gaussian bound for the half step give
\begin{equation}\label{est:kinetic-return}
 \|e\cdot G_k(0)\|_{L^2(I_j)}
 \le C P_{k-1,j}(e)+\mathfrak E_j(e\cdot G_{k-1}).
\end{equation}

Assume \eqref{est:all-directions} for all rows before $n$. Then the
right side of \eqref{est:kinetic-return} is at most
$(C+1)P_{k-1,j}(e)+2|e|\bar Z_{k-1,j}$ for $k\le n$. Insert this bound
in \eqref{ineq-direction-return} and use \eqref{est:weight-shift} and
\[
 \sum_{k=1}^{n-1}(q/2)^{n-k-1}q^{k-1-n}\le 2q^{-2}.
\]
Since $Z^{\rm loc}\le\bar Z$, we obtain for $r=0,1$
\begin{equation}\label{kg29:directions}
 \mathfrak E^{[r]}_j(e\cdot G_n)\le C_q\eta_r P_{nj}(e)
             +(1+C_q\eta_r)|e|\bar Z_{nj} .
\end{equation}
The sums are empty for $n=0,1$. In particular, the estimate for
row $n$ uses only error bounds from earlier rows and the already
known masses through $u_n$; neither the endpoint at $n+1$ nor
the flux of the current row is an input to this induction. Choose the constants common to both
orders and all families, and then $h$ large and $\epsilon_F$ small so
that $C_q\eta_1\le C_q\eta_0\le q\iota/C_0$. This closes the induction
for \eqref{est:all-directions} and proves \eqref{kg29:alldir} with
$2\bar Z$. In \eqref{est:kinetic-return} use $qx_{k-1,j}\le x_{kj}$ for
$x=P(e)$ and $x=\bar Z$ to obtain \eqref{est-sample-direction} up to
$k=N$. No division by $P_{nj}(e)$ occurs, and the direction may vary
from one output cube to the next.

\emph{The flux.}
Integrate \eqref{eq:scaled-laws} in $\tau$ and subtract the heat
equation. Since $u_{G_n}(1)=u_{n+1}$,
\begin{equation}\label{eq:directional-flux}
 u_{n+1}-e^{\Delta_{\mathfrak D}}u_n+\sum_\alpha\partial_{X_\alpha}\bar J_{n,\alpha}
 =\int_0^1\varphi_n(\tau)\,d\tau .
\end{equation}
By \eqref{kg29:balance} the same identity holds with $\mathsf M_1^{[r]}$
and $\int_0^1(J_\alpha[G_n]-\mathsf J_{\tau,\alpha}^{[r]}u_n)\,d\tau$ in place of
$e^{\Delta_{\mathfrak D}}$ and $\bar J_{n,\alpha}$. Thus \eqref{def-source-mass} gives
\eqref{eq:heat-balance}. After contraction, the endpoint moment and
the integrated currents in \eqref{est-direction-flux} together cost at
most $\mathfrak E_j(e\cdot G_n)$. If every $i_\alpha=2$, then
$c_{i_\alpha}=0$ for all $\alpha$, and $\mathfrak E^{[1]}_j(e\cdot G_n)$ suffices
as well. In either case apply \eqref{kg29:directions}. These bounds
hold pointwise for all directions at once.

\emph{Adjacent components.}
For $\beta_\alpha=0$ write $\beta'=\beta^{(\alpha)}$. By \eqref{eq:scaled-laws},
\[
 \mathsf M_\tau^{[r]}u_{n,\beta'}-\mathsf J_{\tau,\alpha}^{[r]}u_{n,\beta}
 =(\mathsf M_\tau^{[r]}u_n-u_{G_n})_{\beta'}
   +(J_\alpha[G_n]-\mathsf J_{\tau,\alpha}^{[r]}u_n)_\beta-\psi_{n,\alpha,\beta}.
\]
For $r=0$ the left side is
$e^{\tau\Delta_{\mathfrak D}}(u_{n,\beta'}+\mathfrak D_{i_\alpha}\partial_{X_\alpha}u_{n,\beta})$, so the
ordinary time average after applying $e^{(1-\tau)\Delta_{\mathfrak D}}$ suffices.
For either order we recover the left side at time one by applying
$e^{(1-\tau)\Delta_{\mathfrak D}}$ and integrating against $6(1-\tau)(4\tau-1)\,d\tau$.
Indeed, $e^{(1-\tau)\Delta_{\mathfrak D}}\mathsf M_\tau^{[r]}$ and
$e^{(1-\tau)\Delta_{\mathfrak D}}\mathsf J_{\tau,\alpha}^{[r]}$ are affine in $\tau$, and
\[
 \int_0^16(1-\tau)(4\tau-1)\,d\tau=\int_0^16\tau(1-\tau)(4\tau-1)\,d\tau=1 .
\]

Apply $1-r c_{i_\alpha}(\mathfrak D_{i_\alpha}\sqrt h)^{-1}\partial_{X_\alpha}$ to the result. The
zero of the weight at $\tau=1$ absorbs the derivative falling on the
heat kernel, so only time integrability of $\psi_{n,\alpha,\beta}$ is
needed. For $0\le\tau<1$,
\[
 6(1-\tau)|4\tau-1|\,
 \big\|\big(1-r c_{i_\alpha}(\mathfrak D_{i_\alpha}\sqrt h)^{-1}\partial_{X_\alpha}\big)
 e^{(1-\tau)\Delta_{\mathfrak D}}f\big\|_{L^\infty(I_j)}
 \le C\sum_{j'}e^{-4|j-j'|_1}\|f\|_{L^\infty(I_{j'})}
\]
by the Gaussian bounds for $e^{t\Delta_{\mathfrak D}}$ and $\sqrt t\,\partial_{X_\alpha}e^{t\Delta_{\mathfrak D}}$,
$t=1-\tau$. By \eqref{kg29:predict},
\[
 \big(1-\mathrm ir\delta c_{i_\alpha}\mathfrak D_{i_\alpha}^{-1}\zeta_\alpha\big)\mathsf J_{1,\alpha}^{[r]}
 +\mathrm i\mathfrak D_{i_\alpha}\zeta_\alpha\mathsf M_1^{[r]}
 =-\mathrm ir\delta c_{i_\alpha}\mathfrak D_{i_\alpha}^{-1}\zeta_\alpha
 \big(\mathsf J_{1,\alpha}^{[r]}+\mathrm i\mathfrak D_{i_\alpha}\zeta_\alpha e^{\Delta_{\mathfrak D}(\zeta)}\big).
\]
The right side is $rh^{-1}$ times a linear combination of derivatives
of the Gaussian at time one. Acting on $u_{n,\beta}$, it costs at most
$Crh^{-1}P_{nj}(e_\beta)$ on $I_j$. Replacing $\mathsf M_1^{[r]}u_n$ by
$u_{n+1}$ costs only the endpoint errors in $W^{1,\infty}$. Hence
\begin{align*}
 &\Big\|u_{n+1,\beta'}-\frac{rc_{i_\alpha}}{\mathfrak D_{i_\alpha}\sqrt h}\partial_{X_\alpha}u_{n+1,\beta'}
 +\mathfrak D_{i_\alpha}\partial_{X_\alpha}u_{n+1,\beta}\Big\|_{L^\infty(I_j)}\\
 &\quad\le C\sum_{j'}e^{-4|j-j'|_1}
 \Big(\mathfrak E^{[r]}_{j'}(e_{\beta'}\cdot G_n)+\mathfrak E^{[r]}_{j'}(e_\beta\cdot G_n)
     +Z^{\rm loc}_{nj'}+r h^{-1}P_{nj'}(e_\beta)\Big).
\end{align*}
Apply \eqref{est:weight-shift} from $n$ to $n+1$. For $r=0$,
\eqref{est:all-directions} gives \eqref{est:adjacent-component} once
$C_0$ is at least the fixed constant multiplying $q^{-1}$ in this
estimate. For $r=1$, \eqref{kg29:directions} gives \eqref{kg55:adjacent}.
At $n=0$ both components vanish. Taking $Z_{nj}=C_q\bar Z_{nj}$ with a
single sufficiently large constant proves all the bounds, including
\eqref{est:total-direction} by \eqref{eq:common-remainder}.
\end{proof}

\section*{Part II. Wave interactions and global kinetic evolution}
Proposition~\ref{prop-direction} supplies the heat balance, directional
flux bounds and relations between adjacent components. We use these
three inputs to control directional dissipation in
Section~\ref{sec:dissipation}. Section~\ref{sec-occupation} estimates
the mass near the diagonal in the moving characteristic coordinates.
Its arbitrary-width estimate is used in Appendix~\ref{sec-commutator}
to obtain \eqref{est-stopped-BV} for exact solutions without
\eqref{new:stop}. At fixed width, Lemma~\ref{kg11-paid} instead
uses the local dissipation estimates and the Gaussian reflection
and drift bounds to control the increments of an interaction
functional. Lemma~\ref{c33:aux} treats additional component errors
at quadratic cost, for use in Section~\ref{c33:section}.
Sections~\ref{sec:close} and~\ref{sec_global} give the uniform
bounds and global continuation.

\section{Directional dissipation}\label{sec:dissipation}

The fluxes in \eqref{eq:heat-balance} need not be summable in time.
Their projections are small relative to the past mass in the same
direction, up to the summable errors $Z_{nj}$. We show that these
errors alone control the increase of $\|u_n\|_1$ from its initial
value. A later starting time requires a term from the preceding
history, even when $Z_{nj}=0$.

\begin{figure}[htbp]
\centering
\begin{tikzpicture}[font=\small,line cap=round,line join=round,
  radiusline/.style={line width=.55pt,-{Stealth[length=4pt,width=3.7pt]}},
  guide/.style={densely dashed,black!65,line width=.4pt}]
 \begin{scope}[x=2.65cm,y=2.65cm]
  \draw[black!55,line width=.5pt] (1,0) arc[start angle=0,end angle=180,radius=1];
  \draw[guide] (-.8,.6)--(.8,.6);
  \draw[radiusline] (0,0)--(-.8,.6) node[above left,inner sep=2pt] {$v_1$};
  \draw[radiusline] (0,0)--(.8,.6) node[above right,inner sep=2pt] {$v_2$};
  \draw[radiusline] (0,0)--(0,.6);
  \draw[line width=1.55pt] (0,.6)--(0,1);
  \fill (0,0) circle[radius=1.1pt] node[below] {$0$};
  \fill (0,1) circle[radius=1.25pt] node[above] {$\sigma$};
  \draw[fill=white] (0,.6) circle[radius=1.75pt] node[below left,inner sep=3pt] {$\bar v$};
  \node at (0,-.39) {$(a)\quad 1-|\bar v|=\tfrac14\sum_{i=1}^2|v_i-\sigma|^2$};
 \end{scope}
 \begin{scope}[shift={(7.45cm,0)},x=2.65cm,y=2.65cm]
  \draw[black!55,line width=.5pt] (1,0) arc[start angle=0,end angle=180,radius=1];
  \draw[guide] (-.65,1)--(1.05,1);
  \draw[radiusline] (0,0)--(0,1) node[above] {$v$};
  \draw[radiusline] (0,0)--(.8,.6) node[right,inner sep=4pt] {$\sigma$};
  \draw[line width=.7pt] (0,1)--(.8,.6);
  \draw[line width=1.55pt] (.8,.6)--(.8,1);
  \draw[line width=.4pt] (.72,1)--(.72,.92)--(.8,.92);
  \fill (0,0) circle[radius=1.1pt] node[below] {$0$};
  \node at (0,-.39) {$(b)\quad 1-v\cdot\sigma=\tfrac12|v-\sigma|^2$};
 \end{scope}
\end{tikzpicture}
\caption{Quadratic cancellation. In (a) the unit vectors $v_1,v_2$
have mean $\bar v$, and $\sigma=\bar v/|\bar v|$. The heavy segment is
the loss of norm under averaging. In (b) it is the distance from $\sigma$ to the tangent line at $v$, which equals half
the squared chord length.}\label{fig:unit-sphere}
\end{figure}
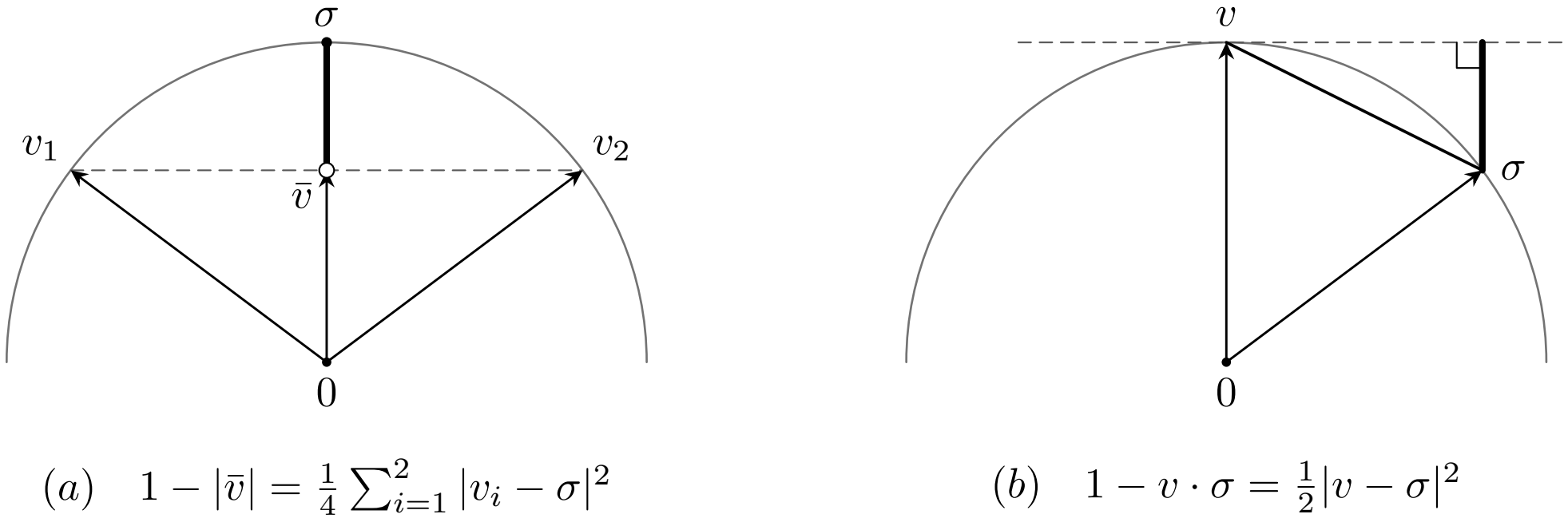

Figure~\ref{fig:unit-sphere} illustrates the two cancellations.
In an exact heat step the loss of mass is half the integral of
the squared change of direction against the transported mass. We smooth the output direction with the same
heat kernel before testing the flux. Projection onto a past
direction then gives a quadratic error. To compare past and present mass we use \eqref{est:adjacent-component} twice. This
estimate bounds the gradient of $u_{n,\mathbf0}$ by the other components, and a cubic
test bounds these components wherever the direction varies little. Together they give
\eqref{kg11-excess}.

\subsection{Hypotheses}
Fix $0<q<1$, $m\in\{1,2\}$ and the families $i_1,\ldots,i_m$.
Use the unit cubes $I_j$, $j\in\mathbb Z^m$, and the directional
masses $P_{nj}(e)$ of \eqref{def-past-direction}. For $\Delta_{\mathfrak D}$
as in \eqref{eq-scaled-frame}, write $G=e^{\Delta_{\mathfrak D}}$ and denote
its kernel by $G(X,Y)$. Spatial integrals are over $\R^m$ unless
otherwise indicated.

Let $u_0,\dots,u_N\in W^{1,1}(\R^m;\R^{2^m})$, with components
indexed by $\beta\in\{0,1\}^m$. We allow arbitrary $u_0$.
Choose measurable unit vectors $\sigma_n$ with $u_n=|u_n|\sigma_n$,
arbitrarily on the zero set. Define the directional dissipation by
\begin{equation}\label{def-dissipation}
 \mathfrak d_n(X)=\frac12\int G(X,Y)\,|u_n(Y)|\,
 |\sigma_{n+1}(X)-\sigma_n(Y)|^2\,dY,\qquad
 \mathcal D_N=\sum_{n<N}\int\mathfrak d_n .
\end{equation}
Choose $\vartheta$ maximal in $(0,1/2]$ such that, for all singles
and pairs,
\begin{equation}\label{eq:weight-retention}
 \int G(0,X)\,e^{-\vartheta|X|_1}\,dX\ge\frac{1+q}2 .
\end{equation}
Such $\vartheta$ exists since the left side tends to $1$ as
$\vartheta\downarrow0$ and there are finitely many diffusivities. For $w_j(X)=e^{-\vartheta|X-j|_1}$ set
\begin{equation}\label{def-past-mass}
 P^+_{nj}=\sum_{k=0}^nq^{n-k}\int w_j|u_k| .
\end{equation}
On $I_i$, $w_j\asymp e^{-\vartheta|i-j|_1}$. Thus $\sum_jw_j\le C$,
and since $\vartheta<2$, for every $e\in\R^{2^m}$,
\begin{equation}\label{est:sum-past}
 \sum_{i\in\mathbb Z^m}e^{-\vartheta|i-j|_1}P_{ni}(e)\le C|e|\,P^+_{nj}.
\end{equation}
Indeed, for $Y\in I_l$,
\[
 \sum_i e^{-\vartheta|i-j|_1-2|i-l|_1}
 \le e^{-\vartheta|l-j|_1}\sum_i e^{-(2-\vartheta)|i-l|_1}
 \le Cw_j(Y).
\]

Let $\bar J_{n,\alpha}\in W^{1,1}(\R^m;\R^{2^m})$, $1\le \alpha\le m$,
$0\le\iota\le1$, and $Z_{nj}\ge0$ with $Z_*=\sum_{n<N,j}Z_{nj}<\infty$.
On each step $0\le n<N$ assume the following.
\begin{enumerate}
\item[(i)] The balance \eqref{eq:heat-balance} holds on every cube.
\item[(ii)] For all $j$ and $e\in\R^{2^m}$,
\eqref{est-direction-flux} holds with $L^\infty(I_j)$ in place
of $W^{1,\infty}(I_j)$.
\item[(iii)] For each $\beta\ne\mathbf0$ there is a choice of
$\beta',\alpha$ with $\beta=\beta'^{(\alpha)}$, independent of $j$, such
that \eqref{est:adjacent-component} holds for $(\beta',\alpha)$ on
every cube with $L^1(I_j)$ in place of $L^\infty(I_j)$.
\end{enumerate}
In (ii) a single set of full measure suffices for the pointwise
bounds in all directions. Take rational directions first and use
\[
 |P_{nj}(e)-P_{nj}(e')|\le P_{nj}(e-e')\le C|e-e'|P^+_{nj}
\]
by \eqref{est:sum-past}. A measurable direction chosen at $X$ is
held fixed throughout the history in $P_{nj}$.

For a nonnegative sequence $x$, write
\begin{equation}\label{kg11-history}
 (R_r x)_n=\sum_{k\le n}r^{n-k}x_k,\qquad
 (H_r x)_n=\sum_{k<n}r^{n-1-k}x_k,\qquad 0<r<1 ,
\end{equation}
with indices starting at zero. In particular,
$\Delta H_r x=x-(1-r)H_r x$, where $\Delta f_n=f_{n+1}-f_n$.
For $0<r<u<1$ we have $R_rR_u x\le(1-r/u)^{-1}R_u x$.

\subsection{Local comparisons}
\emph{The polar identity.}
Since $\mathfrak d_n=G|u_n|-\sigma_{n+1}\cdot Gu_n$,
\begin{equation}\label{eq:polar-step}
 |u_{n+1}|+\mathfrak d_n
 =G|u_n|+\sigma_{n+1}\cdot(u_{n+1}-Gu_n).
\end{equation}
It also holds on $\{u_{n+1}=0\}$, for every choice of unit vector there.

\emph{Localization of the dissipation.}
By symmetry of $G$, smoothing the output direction gives an exact
decomposition of the dissipation over the input cubes.
\begin{equation}\label{def-near-variance}
 \tau_n=G\sigma_{n+1},\qquad
 d_{nj}=\int_{I_j}(|u_n|-u_n\cdot\tau_n),\qquad
 \sum_jd_{nj}=\int\mathfrak d_n .
\end{equation}
We have $|\tau_n|\le1$, $\|\nabla\tau_n\|_\infty\le C$, and
\begin{align}
 &\int_{I_j}|u_n(Y)|\,
       \|\tau_n-\sigma_n(Y)\|_{W^{1,\infty}(I_j)}^2\,dY
 +\|u_n\|_{L^1(I_j)}\|\sigma_{n+1}-\tau_n\|_{L^2(I_j)}^2
 \le C d_{nj}.
 \label{est_near_angles}
\end{align}
Indeed, for $X,Y\in\overline I_j$,
\[
 \frac{G(X,Z)^2}{G(Y,Z)}
 =G(2X-Y,Z)\exp\!\left(\sum_\alpha\frac{(X_\alpha-Y_\alpha)^2}{2\mathfrak D_{i_\alpha}}\right).
\]
Thus $\int|\partial_X^\gamma G(X,Z)|^2/G(Y,Z)\,dZ\le C$ for
$|\gamma|\le1$. For any unit vector $v$, Cauchy--Schwarz gives
\[
 \|\tau_n-v\|_{W^{1,\infty}(I_j)}^2
 \le C\int G(Y,Z)|\sigma_{n+1}(Z)-v|^2\,dZ
 =2C(1-v\cdot\tau_n(Y)).
\]
Since $G\ge c>0$ on $I_j\times I_j$, the integral also controls
$\|\sigma_{n+1}-v\|_{L^2(I_j)}^2$. The triangle inequality followed
by integration with $v=\sigma_n(Y)$ against $|u_n(Y)|\,dY$ gives
\eqref{est_near_angles}.

\emph{Past and present mass.}
Let $L_{nj}=\int w_j|u_n|$.
Since $w_j(X+Y)\ge w_j(X)e^{-\vartheta|Y|_1}$,
\eqref{eq:weight-retention} gives $Gw_j\ge\frac{1+q}2w_j$.
Test \eqref{eq:polar-step} against $w_j$ and use (ii) in the
coordinate directions on each cube. By \eqref{est:sum-past},
\begin{equation}\label{ineq-time-mass}
 L_{n+1,j}\ge\tfrac{1+q}2L_{nj}-\int w_j\mathfrak d_n
 -C\iota P^+_{nj}-C\sum_i e^{-\vartheta|i-j|_1}Z_{ni}.
\end{equation}
With $C$ from \eqref{ineq-time-mass}, take $c_q=2(1+q)/(1-q)$
and $\iota$ so small that
\[
 s=q+(c_q-1)C\iota\le\tfrac{1+3q}4=(1-1/c_q)\tfrac{1+q}2 .
\]
Since $P^+_{n+1,j}=L_{n+1,j}+qP^+_{nj}$, \eqref{ineq-time-mass}
gives
\[
 P^+_{n+1,j}-c_q L_{n+1,j}
 \le s(P^+_{nj}-c_q L_{nj})+
 C\int w_j\mathfrak d_n+C\sum_i e^{-\vartheta|i-j|_1}Z_{ni}.
\]
Taking positive parts and using $s\le(1+q)/2$ yields
\begin{equation}\label{est-time-excess}
 E_{n+1,j}\le\tfrac{1+q}2E_{nj}+C\int w_j\mathfrak d_n
  +C\sum_i e^{-\vartheta|i-j|_1}Z_{ni},\qquad
 E_{nj}=(P^+_{nj}-c_q L_{nj})_+ .
\end{equation}
As $E_{0j}=0$ and $\sum_jw_j\le C$, summing the geometric series gives
\begin{equation}\label{est-temporal-mass}
 \sum_{n=0}^N\sum_j\Big(P^+_{nj}-c_q\int w_j|u_n|\Big)_+
 \le C(\mathcal D_N+Z_*).
\end{equation}

\emph{Spatial localization.}
For $f\in W^{1,1}(\R^m)$,
\begin{equation}\label{est:weighted-anchor}
 \int w_j|f|\le C\Big(\int_{I_j}|f|+\int w_j|\nabla f|\Big).
\end{equation}
Translate $j$ to zero. In one dimension integration on the two
half-lines gives
\[
 \vartheta\int w_0|f|\le 2|f(0)|+\int w_0|f'|,
 \qquad |f(0)|\le\int_0^1(|f|+|f'|).
\]
In two dimensions apply the one-dimensional estimate in $X_1$,
then in $X_2$ on the strip $0<X_1<1$, where
$e^{-\vartheta|X_2|}\le e^\vartheta w_0$.

For $n<N$, the only predecessor of $\mathbf0^{(\alpha)}$ is $\mathbf0$.
Thus (iii) gives
\[
 \mathfrak D_{i_\alpha}\|\partial_{X_\alpha}u_{n,\mathbf0}\|_{L^1(I_i)}
 \le\|u_{n,\mathbf0^{(\alpha)}}\|_{L^1(I_i)}
 +\iota\big(P_{ni}(e_{\mathbf0})+P_{ni}(e_{\mathbf0^{(\alpha)}})\big)+Z_{ni}.
\]
Multiply by $\sup_{I_i}w_j\le e^{m\vartheta}\inf_{I_i}w_j$ and sum.
By \eqref{est:sum-past} and \eqref{est:weighted-anchor} for $u_{n,\mathbf0}$,
\begin{equation}\label{est:space-anchor}
 \int w_j|u_n|\le C\|u_n\|_{L^1(I_j)}
 +C\sum_{\beta\ne\mathbf0}\int w_j|u_{n,\beta}|
 +C\iota P^+_{nj}+C\sum_ie^{-\vartheta|i-j|_1}Z_{ni}.
\end{equation}

Write
\[
 \delta_n=u_{n+1}-Gu_n,\quad M_{nj}=\int_{I_j}|u_n|,
 \quad d(n)=\int\mathfrak d_n,\quad z(n)=\sum_j Z_{nj}.
\]
Set $\rho_1=(2+q)/3$ and $Y_n=(R_{\rho_1}(d+z))_n$ for $n<N$.
Then $q<(1+q)/2<\rho_1<1$.

\begin{lemma}[Change of direction along the history]\label{kg153:turn}
Use the heat kernel, masses and directions above, also allowing
vectors with any fixed number of components and $P^+_{-1,j}=0$.
No relations between components are required. In this lemma only,
let $\rho_1$ be any fixed number in $(q,1)$ and $Y_n\ge0$ any majorant
with $Y_n\ge\rho_1 Y_{n-1}$ for $n>0$. Suppose
\[
 d(n)+\sum_j Z'_{nj}+\sum_j(P^+_{nj}-C_*M_{nj})_+\le C Y_n ,
 \qquad Z'_{nj}\ge0,
\]
for $n<N$, and on each $I_j$ suppose that
$|\delta_n|\le C_0(\epsilon_0 P^+_{nj}+Z'_{nj})$ a.e.,
where $\epsilon_0$ is sufficiently small in terms of $C_*,C_0$
and the heat kernel. Then for $0\le n<N$ the following direction
estimates hold with constants depending on the heat kernel, $q,\rho_1$
and the constants in the hypotheses, but not on $N$:
\begin{align}
 &\sum_j P^+_{nj}\left(\|\nabla\tau_n\|_{\infty,I_j}^2+
      \int_{I_j}|\sigma_{n+1}-\tau_n|^2\right)
 +\sum_j P^+_{n-1,j}\int_{I_j}|\sigma_n-\tau_n|^2
 \le C Y_n .\label{kg11-turn}
\end{align}
\begin{equation}\label{kg11-turnpast}
 \mathfrak a_n^2:=\sum_{k\le n}q^{n-k}\iint e^{-2|X-Y|_1}|u_k(Y)|
 |\sigma_{n+1}(X)-\sigma_k(Y)|^2\,d X\,d Y\le CY_n .
\end{equation}
\end{lemma}
\begin{proof}
Here $P^+_{-1,j}=0$. For the first sum in \eqref{kg11-turn}
use \eqref{est_near_angles} on $C_*M_{nj}$ and boundedness on
the excess. For $n\ge1$, positivity of $G$ on $I_j\times I_j$
and \eqref{eq:polar-step} imply a.e.\ on $I_j$
\[
 cM_{n-1,j}\le |u_n|+\mathfrak d_{n-1}
                  +C_0(\epsilon_0 P^+_{n-1,j}+Z'_{n-1,j}).
\]
Insert this bound in $P^+_{n-1,j}\le C_*M_{n-1,j}
 +(P^+_{n-1,j}-C_*M_{n-1,j})_+$ and absorb the $\epsilon_0$
term. Multiply by $|\sigma_n-\tau_n|^2$ and integrate.
The contribution of $|u_n|$ is bounded by $2d(n)$, and the
others by $CY_{n-1}$ since $|\sigma_n-\tau_n|\le2$.
For $n=0$ the second sum vanishes. This proves \eqref{kg11-turn}.
Set $\mathfrak a_{-1}=0$ and take $\mathfrak a_n\ge0$.
For $X\in I_j$ we have $e^{-2|X-Y|_1}\le Cw_j(Y)$. On the rows $k<n$
insert $\sigma_n(X)$. The difference $\sigma_n(X)-\sigma_k(Y)$
has squared norm $q\mathfrak a_{n-1}^2$. The squared cost of
$\sigma_{n+1}(X)-\sigma_n(X)$ is at most
\[
 Cq\sum_jP^+_{n-1,j}\int_{I_j}|\sigma_{n+1}-\sigma_n|^2\le CY_n
\]
by inserting $\tau_n$ and using $qP^+_{n-1,j}\le P^+_{nj}$
in \eqref{kg11-turn}.

On the row $k=n$ insert $\tau_n(X)$ and $\tau_n(Y)$.
The two end differences cost at most $CY_n$ in squared norm by
\eqref{kg11-turn}, \eqref{est_near_angles} and $\int e^{-2|X-Y|_1}\,dX=1$.
Every cube meeting $[X,Y]$ satisfies
$w_j(Y)\ge e^{-\vartheta(m+|X-Y|_1)}$. Hence
\[
 |\tau_n(X)-\tau_n(Y)|^2\le |X-Y|^2e^{\vartheta(m+|X-Y|_1)}
       \sum_j w_j(Y)\|\nabla\tau_n\|_{\infty,I_j}^2 .
\]
Integration against $e^{-2|X-Y|_1}|u_n(Y)|$ gives at most
$C\sum_jL_{nj}\|\nabla\tau_n\|_{\infty,I_j}^2\le CY_n$
by $\vartheta<2$ and \eqref{kg11-turn}. The triangle inequality
in the weighted $L^2$ space of \eqref{kg11-turnpast} now gives
\begin{equation}\label{kg30:time}
 \mathfrak a_n\le\sqrt q\,\mathfrak a_{n-1}+C\sqrt{Y_n}
 \le C\sum_{k=0}^n q^{(n-k)/2}\sqrt{Y_k}
 \le \frac{C\sqrt{Y_n}}{1-\sqrt{q/\rho_1}} ,
\end{equation}
since $Y_n\ge\rho_1^{n-k}Y_k$.

\end{proof}

\begin{lemma}\label{kg11-step}
For fixed $q$ there is a constant $K_1$, independent of the array
and of $\iota$, such that for all sufficiently small $\iota$
and every $0\le n<N$
\begin{align}
 &\sum_j(P^+_{nj}-C M_{nj})_+
 +\sum_{\beta\ne0}\int |u_n|
     (|\sigma_{n,\beta}|-K_1\iota)_+^4\le C Y_n ,
 \label{kg11-excess}\\
 &\left|\int\chi\,\sigma_{n+1}\cdot\delta_n\right|
 \le C\|\chi\|_\infty\{\iota Y_n+z(n)\}
   +C\sum_j\|\nabla\chi\|_{L^\infty(I_j)}
             (\iota P^+_{nj}+Z_{nj})
 \label{kg11-flux}
\end{align}
for bounded Lipschitz $\chi$. There is also a bound involving
only earlier dissipation,
\begin{equation}\label{kg11-retain}
 \sum_jP^+_{nj}\le C\|u_n\|_1+C(H_{\rho_1}(d+z))_n .
\end{equation}
\end{lemma}

\begin{proof}
Since $E_{0j}=0$, iteration of \eqref{est-time-excess} gives
$\sum_jE_{nj}\le C(H_{(1+q)/2}(d+z))_n$. Summing
$L_{nj}\le P^+_{nj}\le c_q L_{nj}+E_{nj}$ proves \eqref{kg11-retain}
as $\sum_jw_j\le C$ and $(1+q)/2<\rho_1$.

\emph{The cubic test.}
Fix $n<N$. Put $g_\beta=(|\tau_{n,\beta}|-b)_+$ and
$A_p=\sum_{\beta\ne\mathbf0}\int |u_n|g_\beta^p$.
For $b_*,\iota$ sufficiently small we have, uniformly in $0\le b\le b_*$,
\begin{equation}\label{kg11-anchor}
 \sum_j(P^+_{nj}-C_*M_{nj})_+\le C(A_4+Y_n).
\end{equation}
Indeed, since $|\sigma_n-\tau_n|\le2$,
\[
 (|\sigma_{n,\beta}|-b)_+^4\le8g_\beta^4+32|\sigma_n-\tau_n|^2 .
\]
Use $t\le b+\epsilon+\epsilon^{-3}(t-b)_+^4$ for $t=|\sigma_{n,\beta}|$
in \eqref{est:space-anchor}. As $L_{nj}\le P^+_{nj}\le c_q L_{nj}+E_{nj}$,
\begin{align*}
 P^+_{nj}&\le C M_{nj}+C(b+\epsilon+\iota)P^+_{nj}
   +E_{nj}+C\sum_i e^{-\vartheta|i-j|_1}Z_{ni}\\
 &\quad+C_\epsilon\int w_j|u_n|
       \Big(\sum_{\beta\ne\mathbf0}g_\beta^4+|\sigma_n-\tau_n|^2\Big).
\end{align*}
Fix $\epsilon,b_*>0$ and then restrict $\iota$ so that
$C(b_*+\epsilon+\iota)\le1/2$. Absorb, subtract $C_*M_{nj}$ and
sum positive parts. Now \eqref{est_near_angles} and
$(H_{(1+q)/2}(d+z))_n\le Y_n/\rho_1$ give \eqref{kg11-anchor}.

For each $\beta\ne\mathbf0$ take $\beta',\alpha$ from (iii).
Set $T_\beta=\operatorname{sgn}(\tau_{n,\beta})g_\beta^3$.
Then $T_\beta\tau_{n,\beta}=g_\beta^4+bg_\beta^3$ and
$\partial_\alpha T_\beta=3g_\beta^2\partial_\alpha\tau_{n,\beta}$,
including at the thresholds. Integrating by parts on $\R^m$ gives
\begin{align}
 \int |u_n|T_\beta\tau_{n,\beta}
 &=\int |u_n|T_\beta(\tau_{n,\beta}-\sigma_{n,\beta})
    +3\mathfrak D_{i_\alpha}\int u_{n,\beta'}g_\beta^2\partial_\alpha\tau_{n,\beta}\notag\\
 &\quad+\int T_\beta
          (u_{n,\beta}+\mathfrak D_{i_\alpha}\partial_\alpha u_{n,\beta'}).
 \label{eq:cubic-test}
\end{align}
Here $u_{n,\beta'}\in W^{1,1}$ and $T_\beta\in W^{1,\infty}$.
By \eqref{est_near_angles}, $|u_{n,\beta'}|\le|u_n|$ and
$g_\beta^6\le g_\beta^4$, the first two terms sum in absolute
value to at most $C\sqrt{A_4d(n)}$.
For $Y\in I_j$, $\sup_{I_j}g_\beta\le g_\beta(Y)+
\sqrt m\|\nabla\tau_n\|_{\infty,I_j}$. Cubing and using
$\|\nabla\tau_n\|_\infty\le C$ and \eqref{est_near_angles} yields
\[
 M_{nj}\sup_{I_j}g_\beta^3\le4\int_{I_j}|u_n|g_\beta^3+C d_{nj}.
\]
On the excess in \eqref{kg11-anchor} use $g_\beta\le1$. Since $A_4\le A_3$,
\[
 \sum_{j,\beta\ne\mathbf0} P^+_{nj}\sup_{I_j}g_\beta^3
 \le C(A_3+d(n)+A_4+Y_n)\le C(A_3+Y_n).
\]
Thus (iii) and \eqref{est:sum-past} bound the last term in
\eqref{eq:cubic-test}, summed over $\beta$, by $C_0\iota A_3+CY_n$
with $C_0\ge1$ independent of $b,\iota$. Young's inequality gives
\begin{equation}\label{kg30:cubic}
 \tfrac34 A_4+(b-C_0\iota)A_3\le C Y_n .
\end{equation}
Take $K_1=2C_0$ and $\iota$ small enough that $b=K_1\iota\le b_*$.
Then $A_4+bA_3\le CY_n$, even at $\iota=0$. By \eqref{kg11-anchor},
the inequality immediately below it and \eqref{est_near_angles},
this proves \eqref{kg11-excess}.

\emph{The change of direction.}
The excess bound \eqref{kg11-excess} and (ii) on the coordinate
vectors give the hypotheses of Lemma~\ref{kg153:turn} with
$Z'=Z$, $\epsilon_0=\iota$ and the present $Y_n$.
In particular \eqref{kg11-turn} and \eqref{kg11-turnpast} hold.

\emph{The flux.}
For a fixed unit vector $v$ put $S_v(X)=|\sigma_{n+1}(X)-v|^2$.
By \eqref{def-near-variance},
\[
 2v\cdot(\sigma_{n+1}-\tau_n)=GS_v-S_v,\qquad
 2v\cdot\partial_\alpha\tau_n=-\partial_\alpha GS_v.
\]
For $X\in I_j$, $Y\in I_l$ we have $e^{-2|j-l|_1}\le e^{2m}e^{-2|X-Y|_1}$.
Moreover,
\[
 \int e^{-2|X-Y|_1}\big(G(X,Z)+|\nabla_XG(X,Z)|\big)\,dX\le Ce^{-2|Z-Y|_1}
\]
since $e^{-2|X-Y|_1}\le e^{2|X-Z|_1}e^{-2|Z-Y|_1}$. Set $v=\sigma_k(Y)$
after smoothing. By \eqref{def-past-direction} and Tonelli's theorem,
\begin{equation}\label{kg30:project}
 \sum_j\int_{I_j}\left[P_{nj}(\sigma_{n+1}(X)-\tau_n(X))
       +\sum_\alpha P_{nj}(\partial_\alpha\tau_n(X))\right]dX
 \le C \mathfrak a_n^2 .
\end{equation}

For bounded Lipschitz $\chi$, integration by parts gives
\begin{equation}\label{kg30:test}
\begin{aligned}
 \int\chi\,\sigma_{n+1}\cdot\delta_n
 &=\int\chi(\sigma_{n+1}-\tau_n)\cdot\delta_n+\int\chi\tau_n\cdot\Big(\delta_n+\sum_\alpha\partial_\alpha\bar J_{n,\alpha}\Big)\\
 &\quad+\sum_\alpha\int(\chi\,\partial_\alpha\tau_n+(\partial_\alpha\chi)\tau_n)
                        \cdot\bar J_{n,\alpha}.
\end{aligned}
\end{equation}
The second integral costs at most $\|\chi\|_\infty z(n)$ by (i).
Apply (ii) on its common set of full measure. By
\eqref{kg30:project} and \eqref{kg11-turnpast}, the terms with
$\sigma_{n+1}-\tau_n$ and $\partial_\alpha\tau_n$ cost at most
$C\|\chi\|_\infty(\iota Y_n+z(n))$. On the terms with $\partial_\alpha\chi$
use $P_{nj}(\tau_n(X))\le CP^+_{nj}$ by \eqref{est:sum-past}.
This proves \eqref{kg11-flux}.
\end{proof}

\subsection{The dissipation estimate}
\begin{mainthm}[Directional dissipation]\label{thm:directional}
Assume \textup{(i)}--\textup{(iii)}. There are $C,\iota_0>0$,
depending only on $q$ and the diffusivities, such that for
$\iota\le\iota_0$ and arbitrary $u_0$,
\begin{gather}
 \|u_l\|_1+\tfrac12\mathcal D_l
 \le \|u_0\|_1+C\sum_{n<l,\,j}Z_{nj}
 \qquad(0\le l\le N),\label{est-direction-diss}\\
 \sum_{n<N,\,j}\big(P^+_{nj}-C\|u_n\|_{L^1(I_j)}\big)_+
 +\sum_{n<N}\sum_{\beta\ne\mathbf0}\int|u_n|
 \big(|\sigma_{n,\beta}|-C\iota\big)_+^4
 \le C(\mathcal D_N+Z_*).\label{est:local-mass-diss}
\end{gather}
Moreover, for $\chi_n\in W^{1,\infty}(\R^m)$ with $|\chi_n|\le1$,
\begin{align}
 &\sum_{n<N}\Big|\int\chi_n\sigma_{n+1}\cdot
 \big(u_{n+1}-e^{\Delta_{\mathfrak D}}u_n\big)\Big|\notag\\
 &\qquad\le C(\iota\mathcal D_N+Z_*)
 +C\sum_{n<N,\,j}\|\nabla\chi_n\|_{L^\infty(I_j)}
 \big(\iota P^+_{nj}+Z_{nj}\big).
 \label{est-weighted-sign}
\end{align}
More precisely, set
$X_n=(H_{\rho_1}(d+z))_n$, including $X_0=0$.
There are $C_2,C_3,C>0$, depending only on $q$ and the diffusivities,
with $C_3\iota_0\le1/2$ such that
\begin{equation}\label{kg30:storage}
 \Delta(\|u_n\|_1+C_2\iota X_n)+(1-C_3\iota)d(n)+\iota X_n\le C z(n),
 \qquad 0\le n<N.
\end{equation}
In particular, for $0\le s\le l\le N$,
\begin{equation}\label{kg30:interval}
 \|u_l\|_1+(1-C_3\iota)(\mathcal D_l-\mathcal D_s)
 \le \|u_s\|_1+C_2\iota X_s+C\sum_{s\le n<l}z(n).
\end{equation}
The sum of all positive increments satisfies
\begin{equation}\label{kg30:growth}
 \sum_{s\le n<l}(\Delta\|u_n\|_1)_+
 \le\sum_{s\le n<l}|\Delta\|u_n\|_1+d(n)|
 \le C\iota(\|u_s\|_1+X_s)+C\sum_{s\le n<l}z(n).
\end{equation}
In \eqref{kg30:storage}--\eqref{kg30:growth} one may replace
$\rho_1$ in $X_n$ by any fixed $\rho\in(q,1)$, allowing the
constants and $\iota_0$ to depend also on $\rho$.
\end{mainthm}
\begin{proof}
Summing \eqref{kg11-excess} and \eqref{kg11-flux} gives
\eqref{est:local-mass-diss} and \eqref{est-weighted-sign}, since
$\sum_{n<N}Y_n\le(\mathcal D_N+Z_*)/(1-\rho_1)$ and $\iota\le1$.

Fix $q<\rho<1$ and put $X_n=(H_\rho(d+z))_n$.
Estimate \eqref{kg11-flux} holds with $X_{n+1}$ in place of $Y_n$.
Indeed, for small $\iota$ the coefficient $q+(c_q-1)C\iota$
preceding \eqref{est-time-excess} is at most
$\min\{\rho,(1+3q)/4\}$. Retaining it gives
$\sum_jE_{nj}\le C X_n$. In the cubic test of Lemma~\ref{kg11-step}
use $X_n\le X_{n+1}/\rho$ in \eqref{kg11-anchor}.
Lemma~\ref{kg153:turn} applies with majorant $X_{n+1}$ and
ratio $\rho$, giving the directional bounds with that majorant.

By \eqref{eq:polar-step} and \eqref{kg11-flux} with $\chi=1$,
\[
 |\Delta\|u_n\|_1+d(n)|\le C_1\iota X_{n+1}+C_1z(n),\qquad
 X_{n+1}=d(n)+z(n)+\rho X_n .
\]
Take $C_3=(1+C_1)/(1-\rho)$ and $C_2=C_3-C_1$, and reduce $\iota_0$
so that $C_3\iota_0\le1/2$. Since
$C_1 X_{n+1}+C_2\Delta X_n+X_n=C_3(d(n)+z(n))$, summation gives
\[
 \sum_{s\le n<l}\bigl(|\Delta\|u_n\|_1+d(n)|+\iota X_n\bigr)
 +C_2\iota(X_l-X_s)
 \le C_3\iota(\mathcal D_l-\mathcal D_s)+C\sum_{s\le n<l}z(n).
\]
Bounding $|\Delta\|u_n\|_1+d(n)|$ from below by $\Delta\|u_n\|_1+d(n)$
gives \eqref{kg30:storage} on one step and \eqref{kg30:interval}
on every interval. Taking $s=0$ and $\rho=\rho_1$ yields
\eqref{est-direction-diss}. Applying \eqref{kg30:interval} to
$\mathcal D_l-\mathcal D_s$ on the right and using
$(\Delta\|u_n\|_1)_+\le|\Delta\|u_n\|_1+d(n)|$ proves \eqref{kg30:growth}.
\end{proof}

\medskip
\noindent\emph{Remark (Insufficiency of finitely many test directions).}
We work with the abstract arrays of this section in one dimension,
with $\mathfrak D=\mathfrak D_{i_1}$ and $G=e^{\mathfrak D\partial_X^2}$.

No fixed finite list in (ii) suffices for \eqref{est-direction-diss}.
Fix $0<\iota<1$ and choose $c\in(\iota/8,\iota/4)$ so that
$e\cdot(1,c)\ne0$ for each nonzero vector on the list. Take $u_0=0$ and
\[
 g_R(X)=R^{-1}\exp\big(-\sqrt{1+(X/R)^2}\big),\qquad
 u_n=g_R(X)(1,c+R^{-1}\sin X),\quad 1\le n\le N.
\]
Set $\bar J_{0,1}=0$, $Z_{0j}=C\sup_{I_j}g_R$ and, for $1\le n<N$,
\[
 \bar J_{n,1}=\mathfrak D\int_0^1 e^{t\mathfrak D\partial_X^2}\partial_Xu_n\,dt,\qquad
 Z_{nj}=0 .
\]
Then $\partial_X\bar J_{n,1}=Gu_n-u_{n+1}$ for $1\le n<N$.
Since $|g_R'|\le g_R/R$ and $|g_R''|\le2g_R/R^2$,
$Z_*\le C$ for $R\ge1$ and the first step satisfies (i)--(iii).
For $n\ge1$ the component residual is bounded by
$(c+(1+\mathfrak D)/R)g_R$, so (iii) holds for large $R$.

For a listed $e\ne0$ put $v=e\cdot u_n$, $n\ge1$. For large $R$,
$|v|\ge |e\cdot(1,c)|g_R/2$ and $|v'|+|v''|\le C|e|g_R/R$.
Use $v-Gv=-\mathfrak D\int_0^1 e^{t\mathfrak D\partial_X^2}v''\,dt$ and
$\partial_X(v-Gv)=v'-Gv'$. Since $g_R(X-Y)\le e^{|Y|/R}g_R(X)$
and $\sup_{I_j}g_R\le e^{1/R}\int_{I_j}g_R$,
\[
 \|v-Gv\|_{W^{1,\infty}(I_j)}
 +\|e\cdot\bar J_{n,1}\|_{W^{1,\infty}(I_j)}
 \le C|e|R^{-1}\sup_{I_j}g_R\le\iota P_{nj}(e)
\]
for $1\le n<N$, with one $R$ for the entire list.
On each full period in $[-R,R]$ restrict to $\sin X\ge1/2$,
$\sin Y\le-1/2$. There $G(X,Y)\ge c_{\mathfrak D}>0$,
$|u_n(Y)|\ge e^{-\sqrt2}/R$ and
$|\sigma_{n+1}(X)-\sigma_n(Y)|\ge1/(3R)$ since
$(t/\sqrt{1+t^2})'\ge1/3$ on $[-1,1]$.
There are at least $R/(2\pi)$ such periods for large $R$, so $\mathcal D_N\ge c_{\mathfrak D}(N-1)/R^2$.
Let $N\to\infty$ with $R$ fixed.

\section{Occupation of the diagonal}\label{sec-occupation}

The right side of \eqref{est-sample-interaction} sums the norms of antisymmetric
tensors at the sample times, with a weight concentrated near $y_1=y_2$. In
the frames \eqref{eq-scaled-frame} at time $t_n$ the diagonal is the
line
\[
 X_1-X_2+n\sqrt h\,(\lambda_{i_1}-\lambda_{i_2})=0 .
\]
For equal speeds we use the oddness in \eqref{eq:diagonal-zero}
to estimate the mass near the fixed diagonal. The two heat kernels
centered at reflected points have a common part on which the odd
component cancels. For distinct speeds we test the heat balance
against a translate of the viscous interaction potential.

For identity viscosity, the area functional (8.10) of \cite{BB}
measures interactions within one family. Its time derivative is
estimated in Lemma~8.1 of \cite{BB}. For the Jin--Xin model,
Bianchini derives in Section~6.3.1 of \cite{JX} a system for four
determinants and estimates the diagonal trace of the mixed
component $P^{-+}$.
Here the occupation estimate concerns the smoothed moment
arrays \eqref{def-sample-vector}. It sums over pairs of cells
with a weight on their separation. The passage back to the
kinetic tensors, with both velocities retained, takes place in
\eqref{est:sampled-pair}--\eqref{new:return}.

\begin{mainthm}[Occupation at arbitrary widths]\label{thm-occupation}
Assume the hypotheses of Theorem~\ref{thm:directional} with $m=2$, and
let $R\ge1$. There are $c,C>0$, depending only on $q$ and the
diffusivities, with the following properties.

\smallskip
\noindent\textup{(i)} If $\mathfrak D_{i_1}=\mathfrak D_{i_2}$,
$u_{n,00}(X_1,X_2)=-u_{n,00}(X_2,X_1)$ for $n<N$, and $R\iota\le c$, then
\begin{equation}\label{est_fixed_strip}
 \sum_{n=0}^N\sum_{j\in\mathbb Z^2}e^{-|j_1-j_2|/R}P^+_{nj}
 \le CR^2\big(\|u_0\|_1+Z_*\big).
\end{equation}

\noindent\textup{(ii)} Let $0<d\le1$ and let the shifts $x_0,\ldots,x_N\in\R$ satisfy
either $x_{n+1}-x_n\ge d$ for every $n<N$ or
$x_{n+1}-x_n\le-d$ for every $n<N$. If $\iota\le cd$, then
\begin{equation}\label{est-moving-strip}
 \sup_{r\in\R}\sum_{n=0}^N\sum_{j\in\mathbb Z^2}
 e^{-|j_1-j_2+x_n-r|/R}P^+_{nj}
 \le\frac{CR}d\big(\|u_0\|_1+Z_*\big).
\end{equation}
\end{mainthm}

Part (ii) requires no antisymmetry.

\subsection{Transfer, reflection and drift}
\begin{lemma}[Transfer and testing]\label{kg31:transfer}
Under the hypotheses of Theorem~\ref{thm:directional} with $m=2$
and $\iota\le\iota_0$, for $0\le c_{nj}\le1$,
\begin{equation}\label{est-strip-transfer}
 \sum_{n=0}^N\sum_j c_{nj}P^+_{nj}
 \le C\sum_{n<N,\,j}c_{nj}\|u_n\|_{L^1(I_j)}+C(\|u_0\|_1+Z_*).
\end{equation}
For nonnegative $\chi_0,\ldots,\chi_N\in W^{1,\infty}(\R^2)$,
\begin{align}
 &\sum_{n<N}\int(\chi_n-e^{\Delta_{\mathfrak D}}\chi_{n+1})|u_n|\notag\\
 &\quad\le C\max_{n\le N}\|\chi_n\|_\infty(\|u_0\|_1+Z_*)
 +C\sum_{n<N,\,j}\|\nabla\chi_{n+1}\|_{L^\infty(I_j)}
 (\iota P^+_{nj}+Z_{nj}).
 \label{ineq:occupation-test}
\end{align}
\end{lemma}
\begin{proof}
By \eqref{def-past-mass}, $\sum_j w_j\le C$ and \eqref{est-direction-diss},
\[
 \sum_j P^+_{Nj}\le C\sum_{k=0}^Nq^{N-k}\|u_k\|_1
 \le C(\|u_0\|_1+Z_*).
\]
On $n<N$ use $c_{nj}P^+_{nj}\le Cc_{nj}M_{nj}+
(P^+_{nj}-CM_{nj})_+$ and apply
\eqref{est:local-mass-diss} and \eqref{est-direction-diss}.
This proves \eqref{est-strip-transfer}.

Testing \eqref{eq:polar-step} by $\chi_{n+1}$ and using heat
kernel symmetry gives
\begin{align*}
 \sum_{n<N}\int(\chi_n-e^{\Delta_{\mathfrak D}}\chi_{n+1})|u_n|
 &=\int\chi_0|u_0|-\int\chi_N|u_N|\\
 &\quad+\sum_{n<N}\int\chi_{n+1}
      (\sigma_{n+1}\cdot\delta_n-\mathfrak d_n).
\end{align*}
Discard the two nonpositive terms. Apply \eqref{est-weighted-sign}
to the sequence $(\chi_{n+1})_{n<N}$ by homogeneity and use
\eqref{est-direction-diss} to obtain \eqref{ineq:occupation-test}.
\end{proof}

\begin{lemma}[Reflection in odd components]\label{kg153:reflection}
For equal diffusivities $\mathfrak D>0$ let
$G=e^{\mathfrak D(\partial_{X_1}^2+\partial_{X_2}^2)}$, $Y^*=(Y_2,Y_1)$,
$z=|Y_1-Y_2|$ and $p_{\mathfrak D}(z)=\Pr(Z\ge z)$ for
$Z\sim N(0,4\mathfrak D)$. If $u_n\in L^1(\R^2;\R^{d_*})$
and the components indexed by a set $O$ are odd under $Y\mapsto Y^*$,
then for the dissipation \eqref{def-dissipation} and any unit
output direction,
\begin{align}
 \int p_{\mathfrak D}(z)|u_n|\sum_{\beta\in O}|\sigma_{n,\beta}|^2
 &\le d(n),\label{kg153:odd-reflection}\\
 \int p_{\mathfrak D}(z)|u_n|
 &\le d_*d(n)+16d_*^2\sum_{\beta\notin O}
       \int |u_n|(|\sigma_{n,\beta}|-b)_+^4,
 \quad 0\le b\le\frac1{2\sqrt{d_*}}.\label{kg153:odd-charge}
\end{align}
\end{lemma}
\begin{proof}
Write $G=e^{\Delta_{\mathfrak D}}$. The log ratio of $G(X,Y)$
and $G(X,Y^*)$ is $(X_1-X_2)(Y_1-Y_2)/(2\mathfrak D)$.
Their minimum has integral $2p_{\mathfrak D}(z)$ in $X$:
for $Y_1>Y_2$ the smaller kernel on $X_1<X_2$ is $G(X,Y)$,
with mass $p_{\mathfrak D}(z)$, and reflection gives the other half.
The case $Y_1=Y_2$ follows from $2p_{\mathfrak D}(0)=1$.
Retain the components in $O$ in \eqref{def-dissipation} and
replace $G$ by this minimum. For each $X$ the cross terms
integrate to zero under $Y\mapsto Y^*$, since
$|u_n|\sigma_{n,\beta}=u_{n,\beta}$ is odd for $\beta\in O$.
Discard the output squares. The integral of the minimum gives
\eqref{kg153:odd-reflection}.
For a unit vector some component has modulus at least
$1/\sqrt{d_*}$, so
\[
 1\le d_*\sum_{\beta\in O}|\sigma_\beta|^2+
 16d_*^2\sum_{\beta\notin O}(|\sigma_\beta|-b)_+^4 .
\]
Multiply by $p_{\mathfrak D}(z)|u_n|$ and integrate, using
\eqref{kg153:odd-reflection} and $p_{\mathfrak D}\le1$.
\end{proof}

\begin{lemma}[Gaussian reflection and drift]\label{kg31:reflection}
Let $\mathfrak D_{i_1}=\mathfrak D_{i_2}=\mathfrak D>0$, $G=e^{\Delta_{\mathfrak D}}$,
$Y^*=(Y_2,Y_1)$, $z=|Y_1-Y_2|$, and $p_{\mathfrak D}(z)=\Pr(Z\ge z)$ for
$Z\sim N(0,4\mathfrak D)$. Then
\begin{equation}\label{eq-reflection}
 \int_{\R^2}\min\{G(X,Y),G(X,Y^*)\}\,dX=2p_{\mathfrak D}(z).
\end{equation}
Let $u_n\in L^1(\R^2;\R^4)$ with $u_{n,00}(Y^*)=-u_{n,00}(Y)$.
For any measurable unit output direction $\sigma_{n+1}$ in
\eqref{def-dissipation} and $0\le b\le1/4$,
\begin{equation}\label{est:crossing}
 \int p_{\mathfrak D}(z)|u_n|\,|\sigma_{n,00}|^2\le\int\mathfrak d_n ,
\end{equation}
\begin{equation}\label{kg31:charge}
 \int p_{\mathfrak D}(z)|u_n|\le 4\int\mathfrak d_n+
 256\sum_{\beta\ne00}\int|u_n|(|\sigma_{n,\beta}|-b)_+^4 .
\end{equation}
Independently, for $R\ge1$ and $\chi(Y)=1-e^{-z/R}$,
\begin{equation}\label{ineq:fixed-drift}
 (\chi-G\chi)(Y)\ge c_1R^{-2}e^{-z/R}-CR^{-1}p_{\mathfrak D}(z).
\end{equation}
\end{lemma}
\begin{proof}
The kernel computation in the proof of Lemma~\ref{kg153:reflection}
gives \eqref{eq-reflection}. The two bounds
\eqref{est:crossing}--\eqref{kg31:charge} follow from
\eqref{kg153:odd-reflection}--\eqref{kg153:odd-charge} with
$d_*=4$ and $O=\{00\}$.

For the drift use $e^{-s}-1+s\ge\tfrac12e^{-2}s^2\one_{[0,2]}(s)$
for all real $s$. Apply this with
$s=(|z+Z|-z)/R$. On $1\le Z\le2$ we have $1/R\le s\le2$. Thus
\[
 e^{z/R}(\chi-G\chi)(Y)=\mathbb E(e^{-s}-1)
 \ge c_1R^{-2}-R^{-1}(\mathbb E|z+Z|-z).
\]
By symmetry,
$\mathbb E|z+Z|-z=2\int_0^\infty p_{\mathfrak D}(z+t)\,dt\le C p_{\mathfrak D}(z)$,
since translating the Gaussian density gives
$p_{\mathfrak D}(z+t)\le e^{-t^2/(8\mathfrak D)}p_{\mathfrak D}(z)$ for $z,t\ge0$.
This proves \eqref{ineq:fixed-drift}.
\end{proof}

\begin{proof}[Proof of Theorem~\ref{thm-occupation}]
Choose $c\le\iota_0$ so that $Cc\le1/4$ for the constant in
\eqref{est:local-mass-diss}. The terminal estimate of Lemma~\ref{kg31:transfer}
settles $N=0$. Suppose $N\ge1$.

\smallskip\noindent
\emph{(i) A fixed diagonal.} Use $\chi_n=\chi$ of
Lemma~\ref{kg31:reflection} for every $n$. Write $z=|Y_1-Y_2|$.
Sum \eqref{kg31:charge} with $b=C\iota\le1/4$ and use
\eqref{est:local-mass-diss} to obtain
\begin{equation}\label{est_crossing_mass}
 \sum_{n<N}\int p_{\mathfrak D}(z)|u_n|\le C(\mathcal D_N+Z_*).
\end{equation}
On $I_j$, $\big|z-|j_1-j_2|\big|<1$ and
$|\nabla\chi|\le\sqrt2 R^{-1}e^{-z/R}$ almost everywhere.
Thus \eqref{ineq:fixed-drift}, \eqref{ineq:occupation-test},
\eqref{est_crossing_mass} and \eqref{est-direction-diss} give
\[
 R^{-2}\sum_{n<N,\,j} e^{-|j_1-j_2|/R} M_{nj}
 \le C(\|u_0\|_1+Z_*)
 +\frac{C\iota}R\sum_{n<N,\,j}e^{-|j_1-j_2|/R}P^+_{nj}.
\]
By \eqref{est-strip-transfer}, the left side of \eqref{est_fixed_strip}
is bounded by $CR^2(\|u_0\|_1+Z_*)$ plus $CR\iota$ times itself.
Choose $c$ so that $CR\iota\le1/2$.

\smallskip\noindent
\emph{(ii) A moving diagonal.} The relative heat displacement has
law $N(0,2\mathfrak D_{\rm rel})$ with $\mathfrak D_{\rm rel}=\mathfrak D_{i_1}+\mathfrak D_{i_2}$.
Write $\zeta_n(X)=\operatorname{sgn}(x_N-x_0)(X_1-X_2+x_n)$,
so $\zeta_{n+1}\ge\zeta_n+d$.
For the bounded solution of
$\mathfrak D_{\rm rel}\Psi''+d\Psi'=-e^{-|\zeta|/R}$ with $\Psi(+\infty)=0$,
we have
\begin{equation}\label{eq-adjoint-strip}
 -\Psi'(\zeta)=\frac1{\mathfrak D_{\rm rel}}\int_0^\infty
 e^{-dt/\mathfrak D_{\rm rel}}e^{-|\zeta-t|/R}\,dt,\qquad
 \Psi(\zeta)=\int_\zeta^\infty\big(-\Psi'(t)\big)\,dt .
\end{equation}
Equivalently, $\Psi$ is the convolution of $e^{-|\cdot|/R}$ with
$d^{-1}\min\{1,e^{-d\zeta/\mathfrak D_{\rm rel}}\}$, the kernel in (7.8) of
\cite{BB} after reversing the relative coordinate and adjusting the
diffusivity. Substituting $v=\zeta-t$ in \eqref{eq-adjoint-strip}
and differentiating verifies the equation. Tonelli's theorem gives
$\|\Psi\|_\infty=2R/d$ and $\|\Psi'\|_\infty\le1/d$.
For $Z\sim N(0,2\mathfrak D_{\rm rel})$ the heat semigroup with drift $d$ gives
\begin{equation}\label{eq-drift-one}
 \Psi(\zeta)-\mathbb E\,\Psi(\zeta+d+Z)
 =\int_0^1\mathbb E\,e^{-|\zeta+dt+\sqrt t\,Z|/R}\,dt
 \ge c_2 e^{-|\zeta|/R}.
\end{equation}
Indeed, $\Psi\in C^2$ with bounded derivatives, and on $|Z|\le1$
the displacement is at most two.

For $r\in\R$ choose in \eqref{ineq:occupation-test}
\[
 \chi_0=\Psi(\zeta_0-r),\qquad
 \chi_{n+1}=\Psi(\zeta_n-r+d)\quad(0\le n<N).
\]
Since $\Psi$ decreases and $\zeta_{n-1}+d\le\zeta_n$ for $n\ge1$,
we have $\chi_n\ge\Psi(\zeta_n-r)$ for all $n$. The shift $d$ in
$\chi_{n+1}$ is the same for all $n$, even for unequal increments.
By \eqref{eq-drift-one} and \eqref{eq-adjoint-strip}, on $I_j$,
\begin{align}
 \chi_n-e^{\Delta_{\mathfrak D}}\chi_{n+1}&\ge c_2e^{-1}e^{-|\zeta_n(j)-r|/R},
 \notag\\
 \|\nabla\chi_{n+1}\|_{L^\infty(I_j)}
 &\le\frac{\sqrt2\,e}{\mathfrak D_{\rm rel}}\int_0^\infty e^{-dt/\mathfrak D_{\rm rel}}
 e^{-|\zeta_n(j)-(r-d+t)|/R}\,dt .
 \label{est:offset-gradient}
\end{align}
The cell comparison uses $|\zeta_n(X)-\zeta_n(j)|<1$.
Restricting \eqref{eq-adjoint-strip} to $0\le t\le\zeta$ shows that
$|\Psi'(\zeta)|e^{\zeta/R}$ is unbounded as $\zeta\to+\infty$
when $Rd\le \mathfrak D_{\rm rel}$.

Let $\mathcal O$ denote the left side of \eqref{est-moving-strip},
finite for fixed $N$ by \eqref{def-past-mass}. For each $t$,
the offset $r-d+t$ in \eqref{est:offset-gradient} is common to
all rows. Reversing its sign if $x_N<x_0$, we obtain
\[
 \sum_{n<N,\,j}\|\nabla\chi_{n+1}\|_{L^\infty(I_j)}P^+_{nj}
 \le\frac{\sqrt2\,e}{\mathfrak D_{\rm rel}}\int_0^\infty
 e^{-dt/\mathfrak D_{\rm rel}}\mathcal O\,dt=\frac{\sqrt2\,e}d\,\mathcal O .
\]
The gradient terms with $Z_{nj}$ cost at most $\sqrt2 Z_*/d$.
By \eqref{ineq:occupation-test}, \eqref{est:offset-gradient}
and \eqref{est-strip-transfer}, taking the supremum in $r$ gives
\[
 \mathcal O\le\frac{CR}d(\|u_0\|_1+Z_*)+\frac{C\iota}d\,\mathcal O .
\]
Absorb the last term for $\iota\le cd$.
\end{proof}

\medskip
\noindent\emph{Remark (Necessity of antisymmetry and the current relations).}
First take a smooth, rapidly decreasing scalar function $f_0$ and
set $f_n=e^{n\Delta_{\mathfrak D}}f_0$. Define
\[
 u_{n,\beta}=\prod_{l:\,\beta_l=1}\big(-\mathfrak D_{i_l}\partial_{X_l}\big)f_n ,
\]
so that $u_{n,00}=f_n$. Then \eqref{eq:heat-balance}--\eqref{est:adjacent-component}
hold with zero fluxes, $\iota=0$ and $Z_{nj}=0$. By the last summand in
\eqref{def-past-mass}, for each $n$ and any shift $x_n\in\R$,
\begin{equation}\label{ineq:lower-width}
 \sum_je^{-|j_1-j_2+x_n|/R}P^+_{nj}
 \ge e^{-1-2\vartheta}\int e^{-|X_1-X_2+x_n|/R}|f_n(X)|\,dX .
\end{equation}

Without antisymmetry, the centered kernel
$f_0=e^{\Delta_{\mathfrak D}}(\cdot,0)$ already gives a divergent sum at $R=1$,
since its mass in the unit strip at time $n$ is at least
$c(1+n)^{-1/2}$.

Without \eqref{est:adjacent-component}, exchange symmetry does not suffice. In the order $00,10,01,11$, consider instead
\[
 u_n=(0,f_n,-f_n,0),\qquad f_n=e^{(1+n)\Delta_{\mathfrak D}}(\cdot,0).
\]
For equal diffusivities,
$u_{n,\beta_1\beta_2}(X_1,X_2)=-u_{n,\beta_2\beta_1}(X_2,X_1)$.
The direction is constant, so $\mathcal D_N=0$. The heat step is
exact, and (i) and (ii) of Theorem~\ref{thm:directional} hold with
zero fluxes, $\iota=0$ and $Z_{nj}=0$. But
$u_{n,10}+\mathfrak D_{i_1}\partial_{X_1}u_{n,00}=f_n$, in violation of (iii).
Since $|u_n|=\sqrt2 f_n$, the term $k=n$ in \eqref{def-past-mass} gives
\[
 \sum_{n=0}^N\sum_j e^{-|j_1-j_2|}P^+_{nj}
 \ge c\sum_{n=0}^N\int_{|X_1-X_2|\le1} f_n(X)\,dX
 \ge c'\sum_{n=0}^N(1+n)^{-1/2}.
\]

\section{Interaction estimates for the sampled arrays}\label{kg11-strip}

Take $q=1/4$, so $\rho_1=3/4$. Consider a finite collection of
single and pair arrays satisfying \textup{(i)}--\textup{(iii)} of
Section~\ref{sec:dissipation}. For equal families assume
\eqref{eq:diagonal-zero} on the input rows $n<N$.
Sum $\|u_n\|_1,d(n),z(n)$ over arrays of order $m$ to obtain
$M_n^{(m)},d_n^{(m)},z_n^{(m)}$, respectively. Fix $0<\alpha_*\le1$
with $\alpha_*(\mathfrak D_i+\mathfrak D_j)<1$ for distinct families. Put
\[
 A_n=\sum_{i,j}\iint e^{-\alpha_*|X-Y+n\sqrt h(\lambda_i-\lambda_j)|}
                   |u_{ij,n}(X,Y)|\,d X\,d Y,\qquad p_n=d_n^{(2)}+A_n .
\]
Each pair array contributes once, including repeated family pairs.
For $i\ne j$ assume $v_{ij}=\sqrt h|\lambda_i-\lambda_j|\ge1$ and write
$z=\operatorname{sgn}(\lambda_i-\lambda_j)(X-Y)+nv_{ij}$. Set
\begin{equation}\label{kg11-chi}
 \chi_{ii,n}=1-e^{-\alpha_*|X-Y|},\qquad
 \chi_{ij,n}=\int_{z-v_{ij}+1}^\infty e^{-\alpha_*|s|}\,d s \quad(i\ne j).
\end{equation}
The lower limit for $\chi_{ij,n+1}$ is $z+1$, independently of $v_{ij}$.
For $\rho_1\le r\le7/8$ define
\begin{equation}\label{kg11-P}
 P_n=M_n^{(2)}+\tfrac14(H_r d^{(2)})_n+\lambda\sum_{i,j}\iint\chi_{ij,n}|u_{ij,n}|.
\end{equation}

\subsection{Summation over the steps}
\begin{lemma}\label{kg11-paid}
Let $\delta_1=1/4$. For sufficiently small $\lambda>0$ and
$\iota\ge0$, chosen independently, there are $\delta_2,c_1,c_2>0$
such that for $0\le n<N$,
\begin{align}
 \Delta M_n^{(1)}+c_1(R_r d^{(1)})_n
       +\Delta(\delta_1 H_r d^{(1)})_n
      &\le C (R_{\rho_1} z^{(1)})_n,\notag\\
 \Delta P_n+c_2(R_r p)_n+\Delta(\delta_2 H_r p)_n
      &\le C (R_{\rho_1} z^{(2)})_n .
 \label{kg11-paidineq}
\end{align}
For fixed $\alpha_*$ and diffusivities the estimates are uniform in
$r,h,N$ and the number of arrays.
\end{lemma}
\begin{proof}
Testing \eqref{eq:polar-step} by one and using \eqref{kg11-flux} gives
\begin{equation}\label{kg11-plain}
 \Delta M_n^{(m)}+d_n^{(m)}
 \le C\iota(R_{\rho_1} d^{(m)})_n+C(R_{\rho_1} z^{(m)})_n .
\end{equation}
For a pair write $G$ for its heat operator and let $B_{ij}$ be
centered Gaussian of variance $2(\mathfrak D_i+\mathfrak D_j)$. For $i\ne j$,
\[
 \chi_{ij,n}-G\chi_{ij,n+1}
 \ge\mathbb E\int_0^{1+B_{ij}} e^{-\alpha_*|z+s|}\,d s
 \ge e^{-\alpha_*|z|}\,\frac{1-e^{-\alpha_*+\alpha_*^2(\mathfrak D_i+\mathfrak D_j)}}{\alpha_*} .
\]
Indeed, $s\mapsto s-|z+s|$ is nondecreasing, so replacing the
integrand by $e^{-\alpha_*|z|}e^{-\alpha_*s}$ gives a lower bound for either
orientation. The coefficient is optimal uniformly in $v_{ij}\ge1$.
For $v_{ij}=1$ the first inequality is an equality. After division by
$e^{-\alpha_*|z|}$ the integral tends to $\int_0^{1+B_{ij}}e^{-\alpha_*s}\,d s$
as $z\to+\infty$, with integrable majorant
$|1+B_{ij}|e^{\alpha_*|1+B_{ij}|}$.

For $i=j$, Lemma~\ref{kg31:reflection} with $R=1/\alpha_*$ gives
\begin{equation}\label{kg11-refl}
 \chi_{ii,n}-G\chi_{ii,n+1}
 \ge c e^{-\alpha_*|X-Y|}-C\Pr(B_{ii}\ge |X-Y|).
\end{equation}
By \eqref{kg31:charge} with threshold $K_1\iota\le1/4$ and
\eqref{kg11-excess},
$\int\Pr(B_{ii}\ge |X-Y|)|u_n|\le4d(n)+CY_n$.

Test \eqref{eq:polar-step} by $1+\lambda\chi_{ij,n+1}$,
retaining the unweighted dissipation. In both cases
$|\nabla\chi_{ij,n+1}|$ is bounded by $C$ times the weight in
$A_n$, which varies by at most $e^{2\alpha_*}$ on each cell.
Thus by \eqref{kg11-excess} the gradient terms in \eqref{kg11-flux}
sum to at most
\[
 C\lambda\big[\iota A_n+\iota(R_{\rho_1}d^{(2)})_n+
                          (R_{\rho_1}z^{(2)})_n\big].
\]
Since $0\le\chi_{ij,n}\le2/\alpha_*$, absorbing $C\lambda\iota A_n$
in the drift gives
\[
 \Delta\big(P_n-\tfrac14(H_r d^{(2)})_n\big)+d_n^{(2)}+c\lambda A_n
 \le C(\iota+\lambda)(R_{\rho_1}d^{(2)})_n+C(R_{\rho_1}z^{(2)})_n .
\]

By \eqref{kg11-history}, for $x\ge0$,
\[
 2x_n-\Delta(H_r x)_n=x_n+(1-r)(H_r x)_n\ge(1-r)(R_r x)_n .
\]
Take $C(\iota+\lambda)\le1/64\le(1-r)/8$ and $c\lambda\le1/2$.
Since $R_{\rho_1}\le R_r$, taking $x=d^{(1)}/4$ in
\eqref{kg11-plain} gives the first line of \eqref{kg11-paidineq}.
For pairs take $x=d^{(2)}/4+\delta p$ with $0\le2\delta\le c\lambda$.
Then $2x_n\le d_n^{(2)}+2\delta A_n$, whence
\begin{equation}\label{kg11-twostage}
 \Delta\big(P_n+\delta(H_r p)_n\big)
 +(1-r)\big[\tfrac18(R_r d^{(2)})_n+\delta(R_r p)_n\big]
 +(c\lambda-2\delta)A_n\le C(R_{\rho_1}z^{(2)})_n .
\end{equation}
Taking $\delta=\delta_2=c\lambda/2$ proves \eqref{kg11-paidineq}
with $c_1=1/64$ and $c_2=\delta_2/8$. For summation alone,
$\delta=0$ in \eqref{kg11-twostage} suffices.
\end{proof}

\begin{corollary}[Summation on a prefix]\label{kg31:prefix}
Under the hypotheses of Lemma~\ref{kg11-paid}, for $m=1,2$ and $0\le l\le N$,
\begin{equation}\label{new:occupation}
 \max_{k\le l}M_k^{(m)}+\sum_{n<l}d_n^{(m)}
 +\one_{\{m=2\}}\sum_{n<l}A_n
 \le C\Big(M_0^{(m)}+\sum_{n<l}z_n^{(m)}\Big).
\end{equation}
\end{corollary}
\begin{proof}
Sum \eqref{kg11-paidineq} over $n<k$.
The histories vanish initially, $P_0\le(1+2\lambda/\alpha_*)M_0^{(2)}$
and $P_k\ge M_k^{(2)}$. Use $R_r x\ge x$ and
$\sum_{n<k}(R_{\rho_1}x)_n\le4\sum_{n<k}x_n$ for $x\ge0$.
Take the maximum over $k\le l$ for the mass, and $k=l$ for the sums.
\end{proof}

\subsection{An auxiliary component in the heat estimate}

Use the hypotheses of Section~\ref{sec:dissipation} with $q=1/4$
and a fixed finite number of copies of the same ordered families.
Take the Euclidean norm over all copies. For a subvector
$u^o$ consisting of whole copies write
\[
 P^o_{nj}=\sum_{k=0}^n q^{n-k}\sum_i e^{-2|i-j|_1}\int_{I_i}|u_k^o|.
\]
Retain $P^+$ from \eqref{def-past-mass}. Since $e^{-2|i-j|_1}\le C
e^{-\vartheta|X-j|_1}$ on $I_i$, $P^o_{nj}\le CP^+_{nj}$. The superscript $o$ selects the same
copies in a kinetic array.

\begin{lemma}\label{c33:aux}
Keep \textup{(i)} unchanged. In \textup{(ii)}
allow the additional error $|e|r_{nj}$ in every direction.
In \textup{(iii)} take predecessors within each copy and allow
the additional error $\iota P^+_{nj}+r_{nj}$. Here $r_{nj}\ge0$.
For pairs let $\mathcal A_n$ be their contribution to $A_n$ in
Section~\ref{kg11-strip}, with the same $\alpha_*$. Require oddness of
each $00$ entry on input rows for equal families and
$\sqrt h|\lambda_i-\lambda_j|\ge1$ for distinct families.
Set $\mathcal A_n=0$ for singles.

Assume $\iota$ is sufficiently small. If $u_0=0$ and $r=\alpha P^o$
with $\alpha\ge0$, then
\begin{equation}\label{c33:auxest}
 \max_{n\le N}\|u_n\|_1+\mathcal D_N+\sum_{n<N}\mathcal A_n
 \le C\left(Z_*+\alpha^2\sum_{n<N}\|u_n^o\|_1\right).
\end{equation}
For arbitrary $u_0,r$ and $1\le l\le N$,
\begin{equation}\label{kg35:price}
 \max_{n\le l}\|u_n\|_1+\mathcal D_l+\sum_{n<l}\mathcal A_n
 \le C\left(\|u_0\|_1+
 \sum_{n<l,j}\left(Z_{nj}+\frac{r_{nj}^2}{P^+_{nj}+r_{nj}}\right)\right),
 \qquad \frac00=0 .
\end{equation}
The constants depend only on the diffusivities, $\alpha_*$ and the
number of copies.
\end{lemma}
\begin{proof}
Fix $0<\delta<1$ sufficiently small and take $\iota\le\delta$.
For $P,r,t\ge0$, with zero quotients when $P+r=0$,
\[
 rt=\frac{rP}{P+r}\,t+\frac{r^2}{P+r}\,t
 \le\delta Pt^2+\left(t+\frac1{4\delta}\right)\frac{r^2}{P+r}.
\]
We use this first with $t=1$, then with the angular error. Put
\[
 Z'_{nj}=Z_{nj}+\delta^{-1}\frac{r_{nj}^2}{P^+_{nj}+r_{nj}},
 \qquad z'(n)=\sum_j Z'_{nj},\qquad Y=R_{\rho_1}(d+z').
\]
If the right side of \eqref{kg35:price} is infinite, there is nothing to prove.
All constants before the final summation are independent of $\delta$.

\emph{Local estimates.}
Let $\widehat P$ be \eqref{def-past-mass} with $\vartheta/2$
in place of $\vartheta$. This exponent satisfies \eqref{eq:weight-retention},
and
\[
 \sum_i e^{-\vartheta|i-j|_1/2} P^+_{ni}
 \le \widehat P_{nj}\sup_X\sum_i e^{-\vartheta|X-i|_1/2}
 \le C\widehat P_{nj}.
\]
By \eqref{est:sum-past} and the case $t=1$, the coordinate bounds
in \textup{(ii)} and \textup{(iii)} cost $C(\delta P^+_{nj}+Z'_{nj})$.
Thus \eqref{est-time-excess} holds with the halved exponent and
$CZ'$ in place of $Z$. In particular,
\[
 \sum_j\left(\widehat P_{nj}-c_q\int e^{-\vartheta|X-j|_1/2}|u_n|\right)_+
 \le C Y_n
\]
since the initial excess vanishes and $(1+q)/2<\rho_1$.

Let $O$ be the set of zero indices, one per copy.
Apply \eqref{est:weighted-anchor} to each such component.
For each first derivative use \textup{(iii)} with the corresponding
one-index component of that copy.
The convolution bound yields \eqref{est:space-anchor} with the
halved exponent, $C\delta\widehat P_{nj}$ and $CZ'$, summing over
$\beta\notin O$. For $g_\beta=(|\tau_{n,\beta}|-b)_+$ write
$A_s=\sum_{\beta\notin O}\int |u_n|g_\beta^s$.
As in \eqref{kg11-anchor}, use
\[
 |\sigma_{n,\beta}|\le b+\epsilon+
 \epsilon^{-3}(|\sigma_{n,\beta}|-b)_+^4,\qquad
 \int|u_n||\sigma_n-\tau_n|^2\le2d(n).
\]
Fixing $\epsilon$ and absorbing $C(b+\epsilon+\delta)\widehat P_{nj}$ for small
$b,\delta$, we obtain
$\sum_j(\widehat P_{nj}-C M_{nj})_+\le C(A_4+Y_n)$.
In \eqref{eq:cubic-test} the first two terms cost
$C\sqrt{A_4d(n)}$. For the last, \eqref{est_near_angles} gives
\[
 \begin{aligned}
 M_{nj}\sup_{I_j}g_\beta^3
 &\le4\int_{I_j}|u_n|g_\beta^3+C d_{nj},\\
 \sum_{j,\beta\notin O}(\delta P^+_{nj}+Z'_{nj})\sup_{I_j}g_\beta^3
 &\le C\delta(A_3+A_4+Y_n)+Cz'(n).
 \end{aligned}
\]
Since $A_4\le A_3$, this yields
$\tfrac34 A_4+(b-C\delta)A_3\le C Y_n$.
Take $b=K\delta$ with $K$ fixed sufficiently large.
Since $(|\sigma_{n,\beta}|-b)_+^4\le
8g_\beta^4+32|\sigma_n-\tau_n|^2$ and $P^+\le\widehat P$,
\begin{equation}\label{kg35:local}
 \sum_j(P^+_{nj}-C_*M_{nj})_+
 +\sum_{\beta\notin O}\int |u_n|(|\sigma_{n,\beta}|-b)_+^4
 \le C Y_n \qquad(n<N).
\end{equation}

\emph{Directional flux.}
Return to the original exponent $\vartheta$.
The coordinate bounds from (ii) and the inequality at the start
of the proof with $t=1$ give the pointwise error required by
Lemma~\ref{kg153:turn}, with $\epsilon_0=\delta$, the modified $Z'$
and this $Y_n$. The local excess bound is \eqref{kg35:local}.
Apply the lemma at the original exponent $\vartheta$ to obtain
\eqref{kg11-turn} and $\mathfrak a_n^2\le CY_n$.

For $a_n=|\sigma_{n+1}-\tau_n|+|\nabla\tau_n|$ we have
$\|a_n\|_\infty\le C$. The opening inequality with $t=a_n$
and \eqref{kg11-turn} give
\begin{equation}\label{kg35:young}
 \sum_j r_{nj}\int_{I_j}a_n
 \le \delta\sum_j P^+_{nj}\int_{I_j}a_n^2+Cz'(n)
 \le C\delta Y_n+Cz'(n).
\end{equation}
In \eqref{kg30:test} use \textup{(i)} for the balance and
\textup{(ii)} on the common set of full measure, holding each
direction fixed throughout its history.
By \eqref{kg30:project} and \eqref{kg35:young}, for bounded Lipschitz $\chi$,
\[
 \left|\int\chi\,\sigma_{n+1}\cdot\delta_n\right|
 \le C\|\chi\|_\infty(\delta Y_n+z'(n))
 +C\sum_j\|\nabla\chi\|_{\infty,I_j}(\delta P^+_{nj}+Z'_{nj}).
\]
Take $\chi=1$ in \eqref{eq:polar-step}. For $k\le l$,
\[
 \|u_k\|_1+\mathcal D_k
 \le\|u_0\|_1+C\delta\sum_{n<k}Y_n+C\sum_{n<k} z'(n),\qquad
 \sum_{n<k}Y_n\le4\left(\mathcal D_k+\sum_{n<k}z'(n)\right).
\]
Choose $4C\delta\le1/2$ to absorb half the dissipation.

\emph{Pair occupation.}
For equal families use \eqref{kg153:odd-charge} with the
set $O$ of the zero indices of the whole copies.
Writing $d_*$ for the dimension of the vector, choose $\delta$
small enough at the start that $b=K\delta\le1/(2\sqrt{d_*})$.
Then the crossing term in \eqref{kg11-refl} costs $CY_n$
by \eqref{kg35:local}. For distinct families use the drift following
\eqref{kg11-plain}. In both cases the gradient of $\chi_{ij,n+1}$
in \eqref{kg11-chi} is bounded by $C$ times the weight in
$\mathcal A_n$, which varies by at most $e^{2\alpha_*}$ on each cube.
Testing \eqref{eq:polar-step} by $\chi_{ij,n+1}$ and using
\eqref{kg35:local} in the gradient term gives
\[
 \Delta\int\chi_{ij,n}|u_n|+c\mathcal A_n
 \le C\delta\mathcal A_n+C Y_n .
\]
With $C\delta\le c/2$, summation and $0\le\chi_{ij,n}\le2/\alpha_*$ prove
\eqref{kg35:price}. For $r=\alpha P^o$,
\[
 \sum_{n<N,j}\frac{r_{nj}^2}{P^+_{nj}+r_{nj}}
 \le C\alpha^2\sum_{n<N,j}P^o_{nj}
 \le C\alpha^2\sum_{n<N}\|u_n^o\|_1
\]
since $P^o\le CP^+$. This proves \eqref{c33:auxest}.
\end{proof}

\section{Uniform estimates for the two derivatives and forced columns}\label{sec:close}
\subsection{The derivative and forced columns}

For a space-time cell $\Omega=J\times I$ let
\[
 [f,g]_\Omega=\sup_{s,s'\in\bar J}
  \|f(s)\otimes g(s')-g(s)\otimes f(s')\|_{H^1(I;\HH)\otimes_2 H^1(I;\HH)} .
\]
Here $\otimes_2$ is the Hilbert tensor product, with independent
positions and velocities. The one-sided traces at $s$ and $s'$ are chosen independently, with the same trace
for $f$ and $g$ in each slot.
The spatial norm contains the mixed derivative, with at most
one derivative in each copy.

\begin{mainthm}[Uniform estimates for the derivative and forced columns]\label{new:intrinsic}
Choose $\kappa$ sufficiently small, then the fixed integer $h$
sufficiently large, and $\delta_*$ in \eqref{new:stop} sufficiently
small. For a coefficient satisfying that condition,
\begin{align}
 X_1(a)+X_1(d)+\mathcal Z_a+\mathcal Z_d&\le C D_*,
 & W(a,d)+\mathcal I(a,d)&\le C D_*^2,\label{new:intrinsicest}\\
 X_1(f)+\mathcal Z_f&\le C D_f,
 & W(a,f)+W(d,f)&\le C D_* D_f .
 \label{new:inject}
\end{align}
For any two real columns with the same coefficient and finite
input costs,
\begin{equation}\label{kg28:pair}
 W(f,g)+\mathcal I(f,g)+\sum_\Omega [f,g]_\Omega
 \le C D_f\inf_{c\in\R}D_{g-cf}.
\end{equation}
For the single arrays of $a$ the sum of the directional losses
is at most $C D_*$. For their ordered pairs this sum and the
occupation in \eqref{new:occupation} are at most $C D_*^2$.
All bounds are independent of the length of the strip and the
number and spacing of the jumps. They still hold if $B_a+B_d$ is
omitted from \eqref{new:stop} and the threshold is decreased.
\end{mainthm}

\begin{proof}
The terms $B_a+B_d$ in \eqref{new:stop} are redundant.
Without them the coefficient still satisfies \eqref{small-coefficient}
and Subsection~\ref{sec:commutator} identifies $d$ with the energy
solution of \eqref{new:two}. Since $\M d=\M(\xi_1a)$ by \eqref{new:columns},
\eqref{est-local-moments} gives
\[
 B_a\le X_1(e^{\varrho|\xi|^2}a),\qquad
 B_d\le X_1(d)\le C_\kappa\big(D_d+\sup_J\|\M(\xi_1a)\|_{L^1(J\times\R)}\big)
 \le C_\kappa(D_d+B_a).
\]
Thus it suffices to prove the estimates under \eqref{new:stop}.

Take $q=1/4$ and the exponent $\alpha_*$ of Section~\ref{kg11-strip}, with
$0<\alpha_*\le1$ and $\alpha_*(\mathfrak D_i+\mathfrak D_j)\le1/2$ for all pairs.
Choose $\lambda,\iota>0$ as in Lemmas~\ref{kg11-step} and~\ref{kg11-paid}.
Take $h$ large enough for Proposition~\ref{prop-direction}, with
$\vartheta_*\sqrt h\ge1$ and $\sqrt h|\lambda_i-\lambda_j|\ge1$
for $i\ne j$, then reduce $\delta_*$ for \eqref{coef18} and that proposition.

For finiteness alone, \eqref{kg28:restart} with the homogeneous
term restored gives $B_f\le Ce^{\gamma S}D_f$.
Since $W(f,g)\le2(N+1)B_fB_g$ by \eqref{new:W},
\eqref{new:Z} gives $\mathcal Z_f<\infty$.
These two bounds only establish finiteness on the strip; their
constants are not used in the estimates below. In particular,
\eqref{new:Z} was proved before assuming finite $\mathcal Z_f$
in the history and heat estimates.

\emph{One array.}
By \eqref{est-projected-partner} the velocity moments in
\eqref{eq:smoothed-moments} are bounded in $L^1_X$ throughout
each full step and at the last sample. The half heat step gives
$u_n\in W^{2,1}$ for $n\le N$ and $\bar J_{n,\alpha}\in W^{1,1}$ for $n<N$. By \eqref{eq:forced-lifts}
and \eqref{def-sample-vector}, $u_0=0$. Proposition~\ref{prop-direction}
gives \textup{(i)}--\textup{(iii)} of Section~\ref{sec:dissipation}
since the cubes have volume one. For equal families the common
frame, moment row and heat kernel preserve the oddness of the
$00$ component in \eqref{kg28:swap}. Corollary~\ref{kg31:prefix}
and \eqref{est:total-direction} give, with $A_n=0$ for a single,
\begin{equation}\label{new:arr}
 \max_{n\le N}\|u_n\|_1+\mathcal D_N+\sum_{n<N} A_n
 \le C\sum_{n<N,j}Z_{nj}\le C_h\mathfrak C .
\end{equation}

\emph{Kinetic samples.}
By \eqref{est-sample-direction} in the coordinate directions and
\eqref{est:sum-past}, $\|G_n(0)\|_{L^2(I_j)}\le C(P^+_{nj}+Z_{nj})$.
Thus \eqref{def-past-mass}, \eqref{kg11-excess},
\eqref{est:total-direction} and \eqref{new:arr} yield
\begin{align*}
 \sum_j\|G_n(0)\|_{L^2(I_j)}
 &\le C\sum_{k\le n} q^{n-k}\|u_k\|_1+C\sum_j Z_{nj}
 \le C_h\mathfrak C,\quad n\le N,\\
 \sum_j\big(\|G_n(0)\|_{L^2(I_j)}-C M_{nj}\big)_+
 &\le C Y_n,\quad n<N .
\end{align*}
Only the first bound uses $Z_{Nj}$; the last sample is controlled by
\eqref{est:kinetic-return} on step $N-1$ if $N>0$, and vanishes if $N=0$.

\emph{Single columns.}
Each scaled cell meets at most $\sqrt h+2$ unit cells in $y$.
Cauchy--Schwarz and \eqref{eq-scaled-frame} give
\[
 |f_i[1](t_n)|_0
 \le(\sqrt h+2)^{1/2}h^{-1/4}\sum_j\|G_n^0(0)\|_{L^2(I_j)}
 \le C_h\mathcal Z_f .
\]
Sum \eqref{est:restart} over the centers and apply \eqref{duhamel-inner}
to the continuous lift. For $0\le n\le N$ and $s\in J_n$,
\[
 |f_i[1](s)|_0\le C_h\Big(|f_i[1](t_n)|_0
      +\kappa\int_{t_n}^s |Z_i^f[1](v)|_0\,dv\Big)\le C_h\mathcal Z_f .
\]
By \eqref{eq-recover-columns} and
\eqref{est:sample-layers}, $f=\sum_if_i[1]+\widetilde f$ at both traces and
$\sup_s|\widetilde f(s)|_0\le C_\kappa D_f$. Hence \eqref{est-local-moments}
with $\sup_J\|\M f\|_{L^1(J\times\R)}\le C B_f$ gives the first bound in
\begin{equation}\label{new:recover}
 B_f+X_1(f)\le C_\kappa D_f+C_h\mathcal Z_f,\qquad
 \sup_{0\le s\le S}\Big|\sum_if_i[1](s)\Big|_0\le C_\kappa B_f .
\end{equation}
The second follows from \eqref{est-projected-partner} on unit time
blocks since $f_i[1]$ is independent of $h$.

\emph{Pairs.}
Put $x_n=n\sqrt h(\lambda_{i_1}-\lambda_{i_2})$. On $I_j$,
$e^{-|j_1-j_2+x_n|}\le e^{\alpha_*}e^{-\alpha_*|X_1-X_2+x_n|}$.
Use the positive parts above for $n<N$ and the unweighted
bound at $N$. Since $\sum_{n<N}Y_n\le4(\mathcal D_N+Z_*)$,
\eqref{new:arr} gives
\begin{equation}\label{est:sampled-pair}
\begin{aligned}
 \sum_j e^{-|j_1-j_2+x_n|}\|G_n(0)\|_{L^2(I_j)}
 &\le C(A_n+Y_n),\quad n<N,\\
 \sum_{n=0}^N\sum_j e^{-|j_1-j_2+x_n|}\|G_n(0)\|_{L^2(I_j)}
 &\le C_h\mathfrak C .
\end{aligned}
\end{equation}

\emph{Two arbitrary inputs.}
Use \eqref{new:mixed} with $p=1$. At $t_n+$ in the original
variables, with $v\wedge w=v\otimes w-w\otimes v$,
\[
 f\wedge g=\sum_{i_1,i_2}G_{i_1i_2}^{00}+\widetilde f\wedge g+\Big(\sum_if_i[1]\Big)\wedge \widetilde g ,
 \qquad \sum_{i_1,i_2}G_{i_1i_2}^{00}=\Big(\sum_if_i[1]\Big)\wedge\Big(\sum_ig_i[1]\Big) .
\]
For each ordered pair of families, suppose the image of the scaled
cell $I_j$ meets $I_k\times I_l$. By \eqref{eq-scaled-frame},
\[
 |(k-l)/\sqrt h-(j_1-j_2+x_n)|\le1+h^{-1/2},\qquad
 e^{-\vartheta_*|k-l|}\le e^2 e^{-|j_1-j_2+x_n|}.
\]
Cauchy--Schwarz over at most $(\sqrt h+2)^2$ intersections and
the inverse $L^2$ scaling give the factor $(\sqrt h+2)h^{-1/2}$.
Thus \eqref{est:sampled-pair} and \eqref{new:budget} bound the
first sum in the norm of \eqref{new:W} by
$C_h(B_g\mathcal Z_f+B_f\mathcal Z_g)$.
Dropping the weight for the two remaining terms gives at most
\[
 2\sum_{n=0}^N\Big(|\widetilde f(t_n+)|_0 B_g+\Big|\sum_if_i[1](t_n)\Big|_0|\widetilde g(t_n+)|_0\Big)
 \le C_\kappa(D_fB_g+B_fD_g)
\]
by \eqref{est:sample-layers} and \eqref{new:recover}.
Proposition~\ref{kg31:sample} now gives
\begin{equation}\label{new:return}
 W(f,g)+\mathcal I(f,g)
 \le C_h\big[B_g(D_f+\mathcal Z_f)+B_f(D_g+\mathcal Z_g)\big].
\end{equation}

\emph{Absorption.}
Insert \eqref{new:return} for $(a,f)$ and $(d,f)$ in \eqref{new:Z}.
Since $D_a+D_d\le D_*$, absorbing
$C_h(B_a+B_d)\mathcal Z_f$ for small $\delta_*$ gives
\begin{equation}\label{kg28:linear}
 \mathcal Z_f\le C_h\big[D_f+B_f(D_*+\mathcal Z_a+\mathcal Z_d)\big].
\end{equation}
Sum this inequality for $f=a,d$. Reducing $\delta_*$ so that
$C_h(B_a+B_d)\le1/2$ yields $\mathcal Z_a+\mathcal Z_d\le C_h D_*$.
Thus by \eqref{new:recover},
\[
 \mathcal Z_f\le C_h(D_f+D_* B_f)\le C'_h(D_f+D_*\mathcal Z_f).
\]
Take $C'_h \delta_*\le1/2$. This proves \eqref{new:intrinsicest}
and \eqref{new:inject} by \eqref{new:recover} and \eqref{new:return}.
For the arrays of $a$ apply \eqref{new:arr} with costs
$\mathcal Z_a$ and $B_a\mathcal Z_a$, respectively.

\emph{Independent traces.}
For each choice of times and sides, the tensor defining
$[f,g]_\Omega$ is alternating and bilinear, with norm at most
$C\|w_\Omega f\|_{\mathcal B_{\rm tr}}\|w_\Omega g\|_{\mathcal B_{\rm tr}}$
since $w_\Omega^{-1}$ and its spatial derivative are bounded on
$\bar\Omega$. Apply the alternating estimate following \eqref{new:rank},
take the supremum and sum by \eqref{new:weights} to obtain
\[
 \sum_\Omega [f,g]_\Omega
 \le C_\kappa\big[\mathcal I(f,g)+D_f B_g+B_f D_g+D_f D_g\big].
\]
Together with \eqref{new:return} and \eqref{new:inject} this bounds
the left side of \eqref{kg28:pair} by $CD_fD_g$. Extend the increments
by zero to the union of the jump sets. For constant $c$, the column
$g-cf$ has source $L_Fg-cL_Ff$ and increments $\Delta_t g-c\Delta_t f$.
All three alternating tensors are unchanged. Taking the infimum over
$c\in\R$ proves \eqref{kg28:pair}. By $H^1(I;\HH)\hookrightarrow
C(\bar I;\HH)$ the trace bound persists under evaluation in both
spatial slots, even at coincident points.
\end{proof}

\subsection{A uniform estimate for the linear equation}

On $[0,S]$ set
\[
 N(u)=\sup_s\|u(s)\|_{L^2_y\HH}+\|u\|_{L^2_{s,y}\mathcal V},
 \qquad w_{li}=e^{-\beta(\langle s-l\rangle+\langle y-i\rangle)},
 \qquad 0<\beta\le1.
\]
Both traces are included, also at the endpoints. For integer centers
$0\le l<S$, $i\in\mathbb Z$,
\begin{equation}\label{kg27:cells}
 e^{-2\sqrt2}X_0(f)\le\sup_l\sum_i N(w_{li}f)\le C_\beta X_0(f).
\end{equation}
Restrict to the center cell for the lower bound. For the upper bound
sum over $\Omega_{nk}$ with weights $e^2e^{-\beta(|l-n|+|i-k|)}$.
The same sum bounds the $L^2_{s,y}\mathcal V'$ term alone by
$C_\beta\sup_JY_0(f;J)$. At time $t$,
$\sum_i\|w_{li}(t)f(t)\|_{L^2_y\HH}\le
 C_\beta e^{-\beta|t-l|}|f(t)|_0$.

Take $c=\xi_1$ or its truncation to $[-L,L]$, $L\ge1$.
At distinct times $0\le s_1<\cdots<s_m\le S$ allow spatial
Fourier multipliers $A_k$ with scalar symbols $|\alpha_k(\eta)|\le1$
independent of velocity. We work in the complexification for this
Fourier argument. Suppose $N(u)<\infty$, with continuous
$L^2_y\HH$ traces on each closed step, and
\begin{equation}\label{kg16-aux}
 (\partial_s+c\partial_y)u=(K_\mu-\nu)u+\varphi,\qquad
 u(s_k+)=A_ku(s_k-)+j_k .
\end{equation}
Traces agree in the absence of an update. Write
$N_0=\|u(0-)\|_{L^2_y\HH}+\sum_k\|j_k\|_{L^2_y\HH}$ and
$\|\varphi\|_*=\|\varphi\|_{L^2_{s,y}\mathcal V'}$. Uniformly in $S$, the
update times and the multipliers,
\begin{equation}\label{kg16-energy}
 N(u)\le C\big(N_0+\|\varphi\|_*+\|\M u\|_{L^2_{s,y}}\big).
\end{equation}
Indeed, Lemma~\ref{kg152:transport} supplies the energy identity
and the upper bound $2N(u)\|j_k\|_{L^2_y\HH}$ on each energy
increment. Summing to either trace at $t$ and using \eqref{est-gap} gives
\[
 \|u(t)\|_{L^2_y\HH}^2+
 c_1\|(\mathbf I-\mathbf P)u\|_{L^2((0,t)\times\R;\mathcal V)}^2
 \le C\big(N_0^2+(N_0+\|\varphi\|_*)N(u)\big).
\]
Take the supremum in the first term and $t=S$ in the second.
Use $\|\mathbf Pu\|_{\mathcal V}\le C|\M u|$ and Young's inequality.

\emph{Averaging.}
Let $P_{>M}$ project to $|\eta|>M\ge1$. For full streaming
set $\epsilon_c=0$. For clipped streaming set
$\epsilon_c=L\exp\bigl[-(L-|\bar u|)^2/(4\bar\theta)\bigr]$.
In both cases
\begin{equation}\label{kg16-avg}
 \|P_{>M}\M u\|_{L^2_{s,y}}
 \le C(M^{-1/2}+\epsilon_c)(N_0+\|K_\mu u+\varphi\|_*).
\end{equation}

Fix a spatial frequency $\eta$ and put $U=\widehat u(\cdot,\eta)$,
$G=\widehat{K_\mu u+\varphi}(\cdot,\eta)$.
Let
\[
 H_\eta=\|U(0-)\|_\HH+\sum_k\|\widehat j_k(\eta)\|_\HH+
                   \|G\|_{L^2_s\mathcal V'} .
\]
The free equation $(\partial_s+\mathrm i\eta c+\nu)U=G$
and the contractive scalar updates give
\begin{equation}\label{kg151:free-loss}
 \sup_s\|U(s)\|_\HH+\|U\|_{L^2_s\mathcal V}\le C H_\eta .
\end{equation}
Indeed, for a.e.\ $\eta$, $U\in L^2_s\mathcal V$,
$\partial_sU\in L^2_s\mathcal V'$ on each step since $|c|\le C\nu$,
so the Hilbert triple gives continuous $\HH$ traces on each step.
They agree with the Fourier transforms of the given traces
by the endpoint subsequence argument in Lemma~\ref{kg151:averaging}.
Apply the frequency version of \eqref{kg152:loss}.

For full streaming take $v=u$; for clipped streaming take
$v=\one_{\{ |\xi_1|\le L\}}u$.
On its support streaming is exactly $\xi_1$.
The scalar spatial updates commute with this velocity restriction.
The transport source of $v$ at frequency $\eta$ is the restriction
of $G-\nu U$, not $K_\mu\widehat v+\widehat\varphi-\nu\widehat v$.
No commutator with $K_\mu$ is introduced. Restriction is contractive
in $\mathcal V'$ and the source norm is at most $CH_\eta$ by
\eqref{kg151:free-loss}. Apply the frequency-wise estimate
\eqref{kg151:boundary} to $v$ (the spatial frequency there is $k=\eta$),
and use \eqref{kg151:free-loss} for the marginal norms at the
traces and in space-time. Adding the elementary $L^2_s$ bound
for the moment gives
\[
 \|\M\widehat v(\cdot,\eta)\|_{L^2_s}
 \le C\langle\eta\rangle^{-1/2}H_\eta .
\]
For clipped streaming the omitted tail satisfies
\[
 \begin{aligned}
 \|\M(U-\widehat v)\|_{L^2_s}
 &\le C\left(\int_{|\xi_1|>L}
        \frac{\mu\langle\xi\rangle^4}{\nu}\,d\xi\right)^{1/2}
       \|U\|_{L^2_s\mathcal V}\le C\epsilon_c H_\eta .
 \end{aligned}
\]
The Gaussian tail bound follows from
$\int_L^\infty x^3 e^{-(x-|\bar u|)^2/(2\bar\theta)}\,dx
\le C\epsilon_c^2$ by $x=L+z/L$ for $L\ge2|\bar u|+1$
and boundedness otherwise. Thus, for a.e.\ $\eta$,
\[
 \frac{\|\M\widehat u(\cdot,\eta)\|_{L^2_s}}
      {(\langle\eta\rangle^{-1}+\epsilon_c^2)^{1/2}}
 \le C H_\eta .
\]
Taking $L^2_\eta$ proves \eqref{kg16-avg} and, for full streaming,
$\|\M u\|_{L^2_sH^{1/2}_y}\le C(N_0+\|K_\mu u+\varphi\|_*)$.

Since $\|K_\mu u\|_*\le C N(u)$, choose $M$ large and then, for clipped
streaming, $L$ large so that the coefficient of $N(u)$ from
\eqref{kg16-avg} in \eqref{kg16-energy} is at most $1/2$. Thus
\begin{equation}\label{kg27:low}
 N(u)\le C\big(N_0+\|\varphi\|_*+\|P_{\le M}\M u\|_{L^2_{s,y}}\big),
 \qquad P_{\le M}=1-P_{>M} .
\end{equation}

\subsection{A weighted right inverse}
For the weighted estimate in Part III assume \eqref{new:stop} and
$X_1(e^{3\varrho|\xi|^2/2} a)\le \delta_*$. For prescribed data put
\[
 D_2(f)=|e^{3\varrho|\xi|^2/2} f(0-)|_2+\sum_t|e^{3\varrho|\xi|^2/2}\Delta_t f|_2
                         +\sum_JY_2(e^{3\varrho|\xi|^2/2} L_Ff;J).
\]

\begin{proposition}\label{new:inverse}
For prescribed $L_Ff$ between
jumps, incoming value $f(0-)$ and increments $\Delta_t f$ with
$D_2(f)<\infty$, there is a unique solution with $X_2(e^{3\varrho|\xi|^2/2} f)<\infty$. Uniformly in
$S$ and in the number and spacing of the jumps,
\begin{equation}\label{new:inversebound}
 X_2(e^{3\varrho|\xi|^2/2} f)\le C D_2(f).
\end{equation}
This proposition and Theorem~\ref{new:intrinsic}, each under its own
smallness assumptions, apply also to coefficients in the class
\eqref{new:class} with $D_*<\infty$. For prepared data one may take
$M^{\rm ref}=F(0-)$.
\end{proposition}

\begin{proof}
\emph{The coefficient.}
At each $s$, including either trace, $F(s,-\infty)$ exists in
$\HH$ since $a(s)\in L^1_y\HH$. By \eqref{est_recovery} and \eqref{new:columns},
\[
 \|F-M_{\M F}\|_\HH\le C(\|a\|_\HH+\|d\|_\HH).
\]
The right side is integrable in $y$ by \eqref{new:stop}.
Thus the limit is a Maxwellian with moments within $C\delta_*$ of $\bar U$. By the Gaussian margin,
$\|e^{3\varrho|\xi|^2/2}(F(s,-\infty)-\mu)\|_{\mathcal V}\le C\delta_*$.
Since $F(s,y)=F(s,-\infty)+\int_{-\infty}^y a(s,z)\,dz$ in
$\HH$, on each unit strip $J$ we obtain
\begin{equation}\label{new:weaktilt}
 \|e^{3\varrho|\xi|^2/2}(F-\mu)\|_{L^\infty_{s,y}\HH}
 +\|e^{3\varrho|\xi|^2/2}(F-\mu)\|_{L^2(J;L^\infty_y\mathcal V)}
 \le C\delta_* .
\end{equation}
Indeed, the integral of $e^{3\varrho|\xi|^2/2} a$ is bounded in these norms by
\[
 \sup_s|e^{3\varrho|\xi|^2/2} a(s)|_0\quad\text{and}\quad
 \sum_i\|e^{3\varrho|\xi|^2/2} a\|_{L^2(J\times I_i;\mathcal V)},
\]
respectively.
The first bound includes both traces. Since $F_y=a$, this gives
\begin{equation}\label{kg26:line}
 \sup_{J,i} X_{2,i}(e^{3\varrho|\xi|^2/2}(F-\mu);J)\le C\delta_* .
\end{equation}

\emph{Construction.}
On any interval $I$ of length at most one within $J$,
\eqref{local:product} and \eqref{kg26:line} give
\begin{equation}\label{kg26:short}
 Y_2(e^{3\varrho|\xi|^2/2} Q(F-\mu,f);I)\le C\delta_* X_2(e^{3\varrho|\xi|^2/2} f;I).
\end{equation}
For $Q(F_{yy},f)$ put $f$ in the first slot of
\eqref{local:product} and $F_{yy}$ in the second.
Between jumps solve
\[
\begin{aligned}
 (\partial_s+\xi_1\partial_y+\nu)(e^{3\varrho|\xi|^2/2} f)
 &=e^{3\varrho|\xi|^2/2} L_Ff+K_\mu(e^{3\varrho|\xi|^2/2} f)+2e^{3\varrho|\xi|^2/2} Q(F-\mu,f)\\
 &\quad+2e^{3\varrho|\xi|^2/2} Q(\mu,f)-(K_\mu-\nu)(e^{3\varrho|\xi|^2/2} f).
\end{aligned}
\]
By \eqref{eq_null}, \eqref{kg42:tilt} and \eqref{kg26:short},
the terms linear in $f$ cost at most
$C(|I|^{1/2}+\varrho+\delta_*)X_2(e^{3\varrho|\xi|^2/2} f;I)$ in $Y_2$.
Thus \eqref{local:loss} gives a contraction in $X_2$ for
$\varrho,\delta_*$ and $|I|$ small. By \eqref{est_free} every solution
of finite norm has $e^{3\varrho|\xi|^2/2} f\in C(\bar I;H^2_y\HH)$ with the
interior traces. Their $|\cdot|_2$ norms are finite by
\eqref{local:loss}. Iterate on short intervals cut at grid points
and jumps, adding each increment once, including those at $0$ and
$S$. This gives a unique solution of finite norm on the strip.

\emph{Regularity of the coefficient.}
Under \eqref{new:class} alone,
$X_1(e^{3\varrho|\xi|^2/2} a)<\infty$ by $a=\partial_y(F-M^{\rm ref})+\partial_y M^{\rm ref}$.
At every trace $|e^{3\varrho|\xi|^2/2}(F-M^{\rm ref})|_2<\infty$ and $e^{3\varrho|\xi|^2/2}(F-M^{\rm ref})$ vanishes at
$-\infty$. Hence
\[
 \sup_{s\in\bar J,i}\|e^{3\varrho|\xi|^2/2}(F+M^{\rm ref})(s)\|_{H^1(I_i;\HH)}
 \le C(1+X_1(e^{3\varrho|\xi|^2/2} a;J))
\]
by integration from the left. Since $Q(F,F)=Q(F+M^{\rm ref},F-M^{\rm ref})$,
the last bound of \eqref{kg16-weight}, the $H^1$ product rule and
$\nu^{3/2}e^{-\varrho|\xi|^2/2}\in L^\infty$ give
\begin{equation}\label{new:qualitative-d}
 X_1(e^{\varrho|\xi|^2}d;J)\le C_\varrho\big[X_1(e^{3\varrho|\xi|^2/2} a;J)
       +(1+X_1(e^{3\varrho|\xi|^2/2} a;J))X_1(e^{3\varrho|\xi|^2/2}(F-M^{\rm ref});J)\big].
\end{equation}
The same product bound on differences gives piecewise continuity
of $e^{\varrho|\xi|^2}a$ and $e^{\varrho|\xi|^2}d$ in $H^1_y\HH$ from that of
$e^{3\varrho|\xi|^2/2}(F-M^{\rm ref})$ in $H^2_y\HH$.
Under \eqref{new:stop}, Subsection~\ref{sec:commutator} gives
\eqref{new:two} and
$F_s=R-d\in L^2_sH^1_y\mathcal V$ on each step. Thus the increments
of $F$ are absolutely continuous in $L^\infty_y\mathcal V$ there.

\emph{Uniform estimate.}
Use \eqref{kg27:low} with $c=\xi_1$ and all $A_k=I$. Fix its cutoff $M$. For $w=w_{li}$ in \eqref{kg27:cells}
set $u_j=we^{3\varrho|\xi|^2/2}\partial_y^j f$, $0\le j\le2$.
Since $\M(e^{3\varrho|\xi|^2/2}\,\cdot)$ is bounded on $\HH$ uniformly for small
$\varrho$ and
$\M u_2=\partial_y\M u_1-(\partial_y\log w)\M u_1$, we have
\begin{equation}\label{kg27:lowrow}
 \sum_{j=0}^2\|P_{\le M}\M u_j\|_{L^2_{s,y}}
 \le C(1+M)\sum_{j=0}^1\|w\partial_y^j f\|_{L^2_{s,y}\HH}.
\end{equation}
Here $\|P_{\le M}\partial_y\|_{2\to2}\le M$ and
$|\partial_y\log w|\le\beta\le1$. By \eqref{kg27:cells} and
\eqref{new:inject}, summing in $i$ and taking the supremum in $l$
costs at most $C_{\beta,M}X_1(f)\le C_{\beta,M}D_f$.
By \eqref{new:size}, $D_f\le D_2(f)$.

In \eqref{kg16-aux} the regular input for $u_j$ is
\[
\begin{aligned}
 &we^{3\varrho|\xi|^2/2}\partial_y^j\big(L_Ff+2Q(F-\mu,f)\big)
    +(\partial_s+\xi_1\partial_y)(\log w)\,u_j\\
 &\qquad +2we^{3\varrho|\xi|^2/2} Q(\mu,\partial_y^j f)-(K_\mu-\nu)u_j .
\end{aligned}
\]
By $1+|\xi_1|\le C\nu$ and \eqref{kg42:tilt}, the transport and
Maxwellian errors cost $C(\beta+\varrho)N(u_j)$ in the starred norm.
Choose $\beta,\varrho$ small and absorb these terms in
\eqref{kg27:low} at each center. The trace data are
$w(0)e^{3\varrho|\xi|^2/2}\partial_y^j f(0-)$ and $w(t)e^{3\varrho|\xi|^2/2}\partial_y^j\Delta_t f$.
Summing as above and using both bounds in \eqref{kg27:cells} and
the corresponding source and trace bounds gives
\begin{equation}\label{new:absorb-tilt}
\begin{aligned}
 X_2(e^{3\varrho|\xi|^2/2} f)&\le C_{\beta,M}D_2(f)
       +C_\beta\sup_J Y_2(e^{3\varrho|\xi|^2/2} Q(F-\mu,f);J)\\
 &\le C_{\beta,M}D_2(f)+C_\beta \delta_* X_2(e^{3\varrho|\xi|^2/2} f)
\end{aligned}
\end{equation}
by \eqref{kg26:short}. Take $C_\beta \delta_*\le1/2$.
\end{proof}

\section{Global kinetic evolution}\label{sec_global}

\subsection{General initial data}
Let $F^{\rm in}=M_{\M F^{\rm in}}+k$ be as in \eqref{new:generaldata}.
For the solution of \eqref{local:problem} write
$U=\M F$, $a=F_y$ and $d=-F_s=\xi_1a-Q(F,F)$.
Both derivatives satisfy \eqref{eqtn-linearized}. Thus the cost
in \eqref{new:size} reduces by \eqref{new:geninput} to
\begin{equation}\label{kg31:entry}
 D_*=|F^{\rm in}_y|_1+|\xi_1 F^{\rm in}_y-Q(F^{\rm in},F^{\rm in})|_1\le C\mathfrak v(F^{\rm in}).
\end{equation}

\begin{mainthm}[Global evolution]\label{global:energy}
Let $F^{\rm in}$ satisfy \eqref{new:generaldata} with $\mathfrak n(F^{\rm in})$
sufficiently small. The solution $F=F[F^{\rm in}]$ of \eqref{local:problem}
with $F(0)=F^{\rm in}$ is global and is nonnegative if $F^{\rm in}\ge0$.
It is unique on every finite interval in the class
\eqref{local:unique} with sufficiently small
$\sup_{s,y}\|e^{3\varrho|\xi|^2/2}(F-\mu)\|_\HH$.
On each $[0,S]$ we have $e^{3\varrho|\xi|^2/2}(F-M^{\rm in})\in C([0,S];H^2_y\HH)$ and
\begin{align}
 X_2(e^{3\varrho|\xi|^2/2}(F-M^{\rm in}))&<\infty,\notag\\
 \sup_{s,y}\|e^{3\varrho|\xi|^2/2}(F-\mu)\|_{\HH}+X_1(e^{3\varrho|\xi|^2/2} F_y)
 &\le C\mathfrak n(F^{\rm in}).\label{new:genclass}
\end{align}
Uniformly in $S$,
\begin{align}
 X_1(e^{3\varrho|\xi|^2/2} F_y)+X_2(e^{3\varrho|\xi|^2/2}(F-M_U))+X_1(\nu^{-1}e^{3\varrho|\xi|^2/2} F_s)
   &\le C\mathfrak v(F^{\rm in}),\label{global:bound}\\
 X_1(a)+X_1(d)+X_2(F-M_U)&\le C D_*,\notag\\
 W(a,d)+\mathcal I(a,d)&\le C D_*^2,\label{global:inter}\\
 \sup_s\mathfrak n(F(s))&\le C\mathfrak n(F^{\rm in}).\label{global:reset}
\end{align}
In particular, $X_1(e^{\varrho|\xi|^2}F_s)\le C_\varrho\mathfrak v(F^{\rm in})$.
\end{mainthm}

\begin{lemma}\label{global:recover}
Let $F$ be a transversely even solution of \eqref{local:problem}
on $[0,S]$ such that $\mathfrak n(F^{\rm in})$ and
$X_2(e^{3\varrho|\xi|^2/2}(F-M^{\rm in}))$ are finite.
If $\|\M F^{\rm in}-\bar U\|_\infty+X_0(e^{3\varrho|\xi|^2/2} a)$
is sufficiently small, then $U$ lies in the state ball and, for
$G=F-M_U$,
\begin{align}
 \sup_{s,y}\|e^{3\varrho|\xi|^2/2}(F-\mu)\|_\HH
 &\le C(\|\M F^{\rm in}-\bar U\|_\infty+X_0(e^{3\varrho|\xi|^2/2} a)),\label{kg42:end}\\
 X_2(e^{3\varrho|\xi|^2/2} G)+X_1(\nu^{-1}e^{3\varrho|\xi|^2/2} d)
 &\le C\big(|e^{3\varrho|\xi|^2/2} k|_0+X_1(e^{3\varrho|\xi|^2/2} a)\big),\label{kg42:g2}\\
 \sup_{J,i} X_{1,i}(e^{3\varrho|\xi|^2/2}(F-\mu);J)
 &\le C(\|\M F^{\rm in}-\bar U\|_\infty+X_0(e^{3\varrho|\xi|^2/2} a)).\label{global:cells}
\end{align}
Under the same hypothesis \eqref{kg42:g2} also holds with
$e^{3\varrho|\xi|^2/2}$ replaced by $1$. All bounds are uniform in $S$.
\end{lemma}
\begin{proof}
The right side of \eqref{kg42:loc} has finite $Y_2$ on each strip
by \eqref{eq_null}, \eqref{kg42:tilt}--\eqref{local:product}
and the Gaussian margin. Thus
$e^{3\varrho|\xi|^2/2}(F-M^{\rm in})\in C([0,S];H^2_y\HH)$ by \eqref{local:loss}.
Since $\partial_y\M F^{\rm in}\in L^1$ and $e^{3\varrho|\xi|^2/2}(F-M^{\rm in})$ vanishes at $-\infty$,
$F(s,y)=M_{\M F^{\rm in}(-\infty)}+\int_{-\infty}^y a(s,z)\,dz$.
The weighted integral is bounded by
$X_0(e^{3\varrho|\xi|^2/2} a;J)$ in each of $L^\infty_{s,y}\HH$ and
$L^2_sL^\infty_y\mathcal V$ on $J$, by summation over unit cells.
This proves \eqref{kg42:end} and \eqref{global:cells}, and places
$U$ in the state ball. The bound \eqref{global:cells} holds also
for $M_U$ in place of $F$ by the Gaussian margin and $U_y=\M a$.
Moreover $U-\phi*\M F^{\rm in}=\M(F-M^{\rm in})$, so $X_0(e^{3\varrho|\xi|^2/2} G)<\infty$.

Since $U_s=-\M(\xi_1a)$ by \eqref{eq-current-sign},
\begin{align}
 X_1(e^{3\varrho|\xi|^2/2}\partial_y M_U)&\le C X_1(a),\notag\\
 \sup_J Y_0\big(e^{3\varrho|\xi|^2/2}(\partial_s+\xi_1\partial_y)M_U;J\big)
 &\le C X_0(a).\label{kg42:mom}
\end{align}
Indeed, $\partial_y^2 M_U=DM_U\,\M a_y+D^2M_U[\M a,\M a]$.
On $I_i$ the quadratic term after weighting has $L^2_y\mathcal V$
norm at most $C\|\M a\|_{L^2_y}\|\M a\|_{H^1_y}$, with the first
factor uniformly small. Each strip has length at most one.

For transversely even $v$ with $X_0(e^{3\varrho|\xi|^2/2} v)<\infty$,
taking $L_\mu v$ in distributions on $(0,S)$ and using continuous traces,
\begin{equation}\label{kg66:weight}
 X_0(e^{3\varrho|\xi|^2/2} v)\le C\left[|e^{3\varrho|\xi|^2/2} v(0)|_0+
 \sup_J\left(Y_0(e^{3\varrho|\xi|^2/2} L_\mu v;J)+
 \sum_i\|\M v\|_{L^2(J\times I_i)}\right)\right].
\end{equation}
Indeed, for $w=w_{li}$ in \eqref{kg27:cells} and $u=we^{3\varrho|\xi|^2/2} v$,
\[
 \|L_\mu u-we^{3\varrho|\xi|^2/2} L_\mu v\|_*\le C(\beta+\varrho)N(u),
 \qquad |\M u-w\M v|\le C\varrho\|u\|_\HH
\]
by \eqref{kg42:tilt}, $1+|\xi_1|\le C\nu$ and
\eqref{kg152:moment-tilt}.
If the right side of \eqref{kg66:weight} is finite,
\eqref{est_free} gives the continuous $L^2_y\HH$ representative of $u$.
Absorb both errors in \eqref{kg16-energy} for small $\beta,\varrho$
at each center, then sum in $i$ and take the supremum in $l$ by
\eqref{kg27:cells}, using the same geometric sum for the moments.

Now $\M G=0$, $G(0)=k$ and
\[
 L_\mu G=Q(F+M_U-2\mu,G)-(\partial_s+\xi_1\partial_y)M_U .
\]
By \eqref{local:product} and \eqref{global:cells} the collision term
in \eqref{kg66:weight} costs at most
\[
 C\big(\|\M F^{\rm in}-\bar U\|_\infty+X_0(e^{3\varrho|\xi|^2/2} a)\big)X_0(e^{3\varrho|\xi|^2/2} G).
\]
Absorption and \eqref{kg42:mom} give
\begin{equation}\label{kg66:micro}
 X_0(e^{3\varrho|\xi|^2/2} G)\le C\big(|e^{3\varrho|\xi|^2/2} k|_0+X_0(a)\big).
\end{equation}
Since $G_y=a-\partial_y M_U$, this proves the $X_2$ bound in
\eqref{kg42:g2}. For $d$ use $|\xi_1|\le C\nu$ and
\[
 X_{1,i}(\nu^{-1}e^{3\varrho|\xi|^2/2} Q(F,F);J)
 \le C X_{1,i}(e^{3\varrho|\xi|^2/2}(F+M_U);J)\,X_{1,i}(e^{3\varrho|\xi|^2/2} G;J).
\]
Indeed, $Q(F,F)=Q(F+M_U,G)$. Use the last bound of \eqref{kg16-weight}
for the supremum and $\|\nu^{-1}b\|_{\mathcal V}=\|b\|_{\mathcal V'}$
with \eqref{local:product} for the integral, interchanging factors
when the derivative falls on $F+M_U$. The first factor is uniformly
bounded by \eqref{global:cells}. Sum in $i$.
For weight $1$ both velocity weight errors vanish.
Use \eqref{est:bilinear} and \eqref{est_formQ} in place of
\eqref{kg16-weight} in the preceding estimates.
\end{proof}

\begin{proof}[Proof of Theorem~\ref{global:energy}]
Concatenate finitely many intervals of Proposition~\ref{prop-local}.
At each junction the two references differ by a field of finite
$|e^{3\varrho|\xi|^2/2}\,\cdot\,|_2$ by the common trace and \eqref{kg42:initial}.
Their moments therefore differ by a field of finite $|\cdot|_2$.
By \eqref{new:chain} and the Gaussian margin the weighted difference
is summable also in $H^2(I_i;\mathcal V)$. Thus \eqref{new:class}
holds with the original reference $M^{\rm in}$ and $R=0$.
The spatial formulas for $a,d$ agree across each junction,
so \eqref{eqtn-linearized} holds throughout.

On a prefix with $\mathfrak n(F^{\rm in})+X_1(e^{3\varrho|\xi|^2/2} a)$ small,
Lemma~\ref{global:recover} and \eqref{kg31:entry} give
\begin{equation}\label{kg32:stop}
 \sup_{s,y}\|e^{\varrho|\xi|^2}(F-\mu)\|_{\mathcal V}+X_1(e^{\varrho|\xi|^2}a)+B_a+B_d+D_*
 \le C_\varrho\big(\mathfrak n(F^{\rm in})+X_1(e^{3\varrho|\xi|^2/2} a)\big)
\end{equation}
since $\sqrt\nu e^{-\varrho|\xi|^2/2}$ and $\nu e^{-3\varrho|\xi|^2/2}$ are bounded.
Thus \eqref{new:stop} holds and Theorem~\ref{new:intrinsic}
gives \eqref{new:intrinsicest}. By \eqref{est_recovery},
\begin{equation}\label{kg42:unw}
 \|F-M_U\|_\HH\le C\|\langle\xi\rangle^{-1}(\xi_1a-d)\|_\HH
 \le C(\|a\|_\HH+\|d\|_\HH).
\end{equation}
At $s=0$ this gives $|k|_0\le C D_*$. Thus \eqref{kg42:g2}
with weight $1$ yields $X_2(F-M_U)\le C D_*$, completing
\eqref{global:inter}. With the weight, \eqref{kg66:micro} gives
$X_0(e^{3\varrho|\xi|^2/2}(F-M_U))\le C(|e^{3\varrho|\xi|^2/2} k|_0+D_*)$.

To recover the weight apply \eqref{kg66:weight} to $a$ and $a_y$.
By \eqref{eqtn-linearized},
\begin{equation}\label{kg42:three}
 L_\mu a=2Q(F-\mu,a),\qquad
 L_\mu a_y=2Q(F-\mu,a_y)+2Q(a,a).
\end{equation}
Hence \eqref{local:product} and \eqref{global:cells} give
\begin{equation}\label{kg42:source}
 \sup_J Y_1(e^{3\varrho|\xi|^2/2} L_\mu a;J)
 \le C\big(\|\M F^{\rm in}-\bar U\|_\infty+X_0(e^{3\varrho|\xi|^2/2} a)\big) X_1(e^{3\varrho|\xi|^2/2} a).
\end{equation}
For $Q(a,a)$ use $X_{1,i}(e^{3\varrho|\xi|^2/2} a;J)$ on one factor and
$X_{0,i}(e^{3\varrho|\xi|^2/2} a;J)$ on the other. By \eqref{global:inter},
\begin{equation}\label{kg42:tail}
 \sup_J\sum_i\|\M a\|_{L^2(J;H^1(I_i))}
 \le C X_1(a)\le C D_* .
\end{equation}
Absorb \eqref{kg42:source} in \eqref{kg66:weight}.
By \eqref{kg42:tail}, \eqref{kg42:initial} and \eqref{kg31:entry},
\begin{equation}\label{kg42:close}
 X_1(e^{3\varrho|\xi|^2/2} a)\le C\big(|e^{3\varrho|\xi|^2/2} F^{\rm in}_y|_1+D_*\big)
 \le C\mathfrak v(F^{\rm in}).
\end{equation}

Fix $\kappa$, then $\varrho,\beta$ small, $h$ large and $\delta_*$ small
as in \eqref{kg66:weight} and Theorem~\ref{new:intrinsic}.
Choose $r>0$ so that the argument applies
whenever $\mathfrak n(F^{\rm in})+X_1(e^{3\varrho|\xi|^2/2} a)\le r$.
For sufficiently small data, \eqref{kg42:close} improves this to $r/2$.
The prefix norm $X_1(e^{3\varrho|\xi|^2/2} a)$ starts at $|e^{3\varrho|\xi|^2/2} F^{\rm in}_y|_1$ and is
continuous by $H^1_y\HH$ continuity of $e^{3\varrho|\xi|^2/2} a$ and domination
by the cell sums on each available strip. At each new grid point the incoming norm is controlled by the preceding closed strip,
so the bound cannot be violated for a first time.

Now \eqref{kg42:end}, \eqref{kg42:g2} and \eqref{kg42:close} give
\eqref{new:genclass}, \eqref{global:bound} and \eqref{global:reset}
since $U_y=\M a$ and
$\nu e^{-\varrho|\xi|^2/2}$ is bounded. For small enough initial data, every trace
lies in the local existence ball. Proposition~\ref{prop-local}
therefore extends the solution by a fixed time at each step and
gives positivity and uniqueness. All estimates apply on $[0,S]$ from time zero.
\end{proof}

\medskip
\noindent\emph{Remark (Necessity of the initial velocity norm).}
The power of $\nu$ in \eqref{global:bound} is sharp even for
positive data. For $L\ge2$ let $\psi_L$ be the third $\xi_1$
derivative of a smooth, transversely even bump supported in
$L<\xi_1<L+1$, $|\xi_\perp|<1$, normalized so that
$\|e^{3\varrho|\xi|^2/2}\psi_L\|_\HH=1$. Integration by parts gives $\M\psi_L=0$.
Fix $\chi\in C_c^\infty((-1,1))$ with $\chi(0)=0$, $\chi'(0)=1$.
Then $F^{\rm in}_L=\mu+\delta_L\chi\psi_L$ satisfies
$\mathfrak n(F^{\rm in}_L)=\mathfrak v(F^{\rm in}_L)=\delta_L|\chi|_2$.
Choose $\delta_L>0$ small enough for $F^{\rm in}_L\ge\mu/2$ and
Theorem~\ref{global:energy}. At $y=0$ the collision term vanishes.
Restricting velocities to the indicated region before taking the
$H^1(0,1)$ trace at zero gives, for $\alpha<1$,
\[
 |\nu^{-\alpha}e^{3\varrho|\xi|^2/2} d(0)|_1\ge
 c\delta_L\|\nu^{-\alpha}e^{3\varrho|\xi|^2/2}\xi_1\psi_L\|_\HH
 \ge c_\alpha L^{1-\alpha}\delta_L .
\]
Moreover $D_*\le C_\varrho\delta_L e^{-\varrho L^2/2}$ by
$\|e^{\varrho|\xi|^2}\psi_L\|_\HH\le e^{-\varrho L^2/2}$, $\nu e^{-\varrho|\xi|^2}\in L^\infty$ and
\eqref{kg16-weight} applied to $Q(F^{\rm in}_L+\mu,F^{\rm in}_L-\mu)$ and its derivative.
Thus $D_*$ cannot replace $\mathfrak v(F^{\rm in})$ in \eqref{global:bound},
even for the microscopic term alone.

\subsection{Gaussian bounds for prepared data}
\begin{mainthm}[Global Gaussian bounds]\label{thm-kinetic}
Under the data assumptions of Theorem~\ref{thm.main}, conclusions
\textup{(i)} and \textup{(ii)} hold for sufficiently small $\delta$.
For each $0<\beta<1/(4\bar\theta)$ the solution has a continuously
differentiable representative in $(t,x)$ satisfying, with $\delta$
and $C$ allowed to depend also on $\beta$,
\begin{align}
 \sup_{t\ge0}\|e^{\beta|\xi|^2}\mu^{-1/2}(F^\eps(t)-\mu)\|_{L^\infty_{x,\xi}}
 &\le C D_0(U_0),\label{est:global-max}\\
 \sup_{t\ge0}\int_\R\sup_\xi e^{\beta|\xi|^2}\mu^{-1/2}
 \left(|\partial_x F^\eps|+|\partial_t F^\eps|
       +\eps^{-1}|F^\eps-M_{U^\eps}|\right)(t,x,\xi)\,dx
 &\le C\,\TV_x(U_0).\label{est-global-variation}
\end{align}
In collision variables, with $\mathcal I$ defined in
\eqref{def-history-interaction},
\begin{equation}\label{est_global_interaction}
 \sup_{S>0}\mathcal I(F_y,-F_s)\le C\,\TV_x(U_0)^2 .
\end{equation}
Moreover, on every finite strip,
\begin{equation}\label{kg32:exact}
 X_1(e^{3\varrho|\xi|^2/2} F_y)+X_1(F_s)\le C \TV_x(U_0),\qquad
 X_2\big(e^{3\varrho|\xi|^2/2}(F-M_{U(0)})\big)<\infty .
\end{equation}
The first bound is uniform in the strip length.
\end{mainthm}

\emph{Continuation from a positive time.}
Take $\varrho$ sufficiently small and fix
\[
 \max\{\beta,4\varrho\}+1/(4\bar\theta)<b<\inf_U1/(2\theta(U))
\]
by shrinking the state ball. Write $w=e^{b|\xi|^2}$ and
$F^{\rm in}=M_{U(0)}$ throughout the continuation. Constant data give the
stationary Maxwellian, so assume $\TV_x(U_0)>0$.
Fix $C_1$ with $|\xi_1|\le C_1\nu/2$ and put
$\psi=\psi_{\ell+C_1\eps}^\eps$. By \eqref{est-envelope},
\begin{equation}\label{est-flight-envelope}
 \psi_\ell^\eps\le(1+C_1/\ell_0)\psi,\qquad
 \psi(y-u\xi_1)\le e^{u\nu/2}\psi(y)\quad(u\ge0).
\end{equation}
Thus $0<\psi\le1$ for small data and
$\sum_j\sup_{I_j}\psi\le C\TV_x(U_0)$ by comparison with cell integrals.
By \eqref{initial-profile},
\begin{equation}\label{est-trace-weight}
 \|w(F^{\rm in}-\mu)\|_\infty\le CD_0(U_0),\qquad
 \sum_{j=1}^4\|\psi^{-1}w\partial_y^j F^{\rm in}\|_\infty\le C .
\end{equation}
The same bounds hold with $\nu w$ since $b$ can be increased slightly.

\begin{lemma}\label{lem_restart}
For each sufficiently small $r>0$ there exist $\tau,\delta>0$
with the following property. Let $D_0(U_0)\le\delta$, $s_0\ge0$,
and let $F^{\rm in}+f_{\rm in}$ be nonnegative and transversely even,
with $\partial_y^j f_{\rm in}$ continuous for $0\le j\le3$. If
\begin{equation}\label{cond-incoming}
 \|wf_{\rm in}\|_\infty\le r/4,\qquad
 \sum_{j=0}^3\|\psi^{-1}w\partial_y^j f_{\rm in}\|_\infty<\infty ,
\end{equation}
there is a nonnegative, transversely even solution with
$F(s_0)=F^{\rm in}+f_{\rm in}$ on $[s_0,s_0+\tau]$.
The difference $f=F-F^{\rm in}$ has the same regularity and satisfies
\eqref{cond-incoming} on this interval with $r/4$ replaced by $r$.
The time $\tau$ is independent of the sum in \eqref{cond-incoming}.
\end{lemma}

\begin{proof}
Since $Q(F^{\rm in},F^{\rm in})=0$, \eqref{eq:linearization} gives
\begin{equation}\label{eqtn-restart}
 (\partial_s+\xi_1\partial_y+\nu)f
 = K_\mu f+2Q(F^{\rm in}-\mu,f)+Q(f,f)-\xi_1 F^{\rm in}_y .
\end{equation}
For $0<\delta_1\le1$ use the norm
\begin{equation}\label{norm_restart}
 \|f\|_{\delta_1}=\|wf\|_\infty+
 \delta_1\|\psi^{-1}wf\|_\infty+
 \sum_{j=1}^3\delta_1^j\|\psi^{-1}w\partial_y^j f\|_\infty
\end{equation}
over the interval, or on its initial section for the datum.
The free term has norm at most $\|f_{\rm in}\|_{\delta_1}$ by
\eqref{est-flight-envelope}. Since $\int_0^\tau\nu e^{-u\nu/2}\,du\le2$,
\[
 \left\|\int_0^{s-s_0}e^{-u\nu(\xi)}G(s-u,y-u\xi_1,\xi)\,du\right\|_{\delta_1}
 \le\min\{\tau\|G\|_{\delta_1},2\|\nu^{-1}G\|_{\delta_1}\}.
\]
The four terms on the right of \eqref{eqtn-restart} satisfy
\begin{align}
 \|K_\mu f\|_{\delta_1}&\le C\|f\|_{\delta_1},\qquad
 \|\nu^{-1}Q(f,g)\|_{\delta_1}\le C\|f\|_{\delta_1}\|g\|_{\delta_1},
 \label{est:restart-product}\\
 \|\nu^{-1} Q(F^{\rm in}-\mu,f)\|_{\delta_1}
 &\le C(D_0(U_0)+\delta_1)\|f\|_{\delta_1},\notag\\
 \|\nu^{-1}\xi_1 F^{\rm in}_y\|_{\delta_1}
 &\le C(\TV_x(U_0)+\delta_1).\notag
\end{align}
Use \eqref{est:gain-weight}--\eqref{est-linear-weight} and Leibniz's
rule. At order zero put $\delta_1/\psi$ on $f$. At positive
order put $\delta_1^k/\psi$ on each differentiated factor of order
$k$ and use $\psi^2\le\psi$. A derivative on $F^{\rm in}$ supplies $\psi$
by \eqref{est-trace-weight} and leaves a factor $\delta_1$.

On the closed ball of radius $r$ in \eqref{norm_restart}, the
integral map has Lipschitz constant at most
$C(\tau+D_0(U_0)+\delta_1+2r)$ and its value at zero has norm at most
$\|f_{\rm in}\|_{\delta_1}+C(\TV_x(U_0)+\delta_1)$.
Fix $r$, then $\tau,\delta$ small, and finally $\delta_1$ small
enough for the given trace in \eqref{cond-incoming} to make these
bounds at most $1/4$ and $3r/4$, respectively. The space of
transversely even functions with continuous spatial derivatives
through order three and finite norm is complete by local uniform
convergence. The map preserves this regularity by Gaussian domination
on compact sets. This proves existence.

Since $\|w(F-\mu)\|_\infty\le2r$, we have $\nu_F\ge\nu/2$.
Along characteristics use the loss $\nu_F$ and
\begin{equation}\label{lower-gain}
 Q^+(F,F)\ge-2Q^+(F_-,F_+)
 \ge-2Q^+(F_-,\mu+|F-\mu|).
\end{equation}
By \eqref{est-linear-weight} for $\mu$ and \eqref{est:gain-weight}
for the difference, the nonnegative incoming trace gives
$\|wF_-\|_\infty\le C(\tau+r)\|wF_-\|_\infty$.
This norm is finite since $F_-\le|F-\mu|$. Hence $F\ge0$.
\end{proof}

\emph{The two derivatives on a finite interval.}
Start from $F^{\rm in}$ at zero. On any finite concatenation $[0,S]$ of
intervals of Lemma~\ref{lem_restart}, \eqref{eqtn-restart} gives
\begin{equation}\label{est:qualitative}
 \sum_{j=0}^3|w\partial_y^j(F-F^{\rm in})|
 +\sum_{j=0}^2|\nu^{-1}w\partial_y^j F_s|
 \le C_S\psi(y).
\end{equation}
For $0\le j\le2$ differentiate the characteristic formula $j$
times in space. Gaussian domination gives a continuous derivative
along each flight. Subtracting $\xi_1\partial_y^{j+1}F$ gives
$\partial_s\partial_y^j F$, with matching traces at junctions.
The bounds follow from \eqref{est:restart-product} and
\eqref{est-trace-weight}, with $C_S$ depending on the choices of $\delta_1$.

Thus $g=F_y,F_s$ satisfies \eqref{eqtn-linearized} by differentiation
under the collision integral, with traces $F^{\rm in}_y,-\xi_1 F^{\rm in}_y$ at zero.
Since $\nu^m\mu^{-1/2}/w$ decays like a Gaussian for every $m$ and
$\sum_j\sup_{I_j}\psi<\infty$, dominated convergence gives
\begin{equation}\label{reg-finite}
 g\in C([0,S];H^1_y\HH),\qquad \|g\|_{\mathcal B}<\infty .
\end{equation}
On the first interval $\delta_1$ can be fixed independently of
the data since $f_{\rm in}=0$. Hence \eqref{est:qualitative} and
\eqref{est-trace-weight} give
\begin{equation}\label{cell_data}
 \sum_j\sup_{0\le s\le\tau}\big(
 \|F_y(s)\|_{H^2(I_j;\HH)}+\|F_s(s)\|_{H^1(I_j;\HH)}\big)
 \le C\TV_x(U_0).
\end{equation}
In particular, $F-F^{\rm in}\in C^1([0,\tau];W^{1,1}(\R;\HH))$.
For this local assertion one may take $b=3/(8\bar\theta)$.

\begin{proof}[Proof of Theorem~\ref{thm-kinetic}]
By \eqref{prepared:cost}, \eqref{global:bound} and
\eqref{global:inter}, the solution $F[F^{\rm in}]$ of Theorem~\ref{global:energy}
satisfies \eqref{est_global_interaction} and \eqref{kg32:exact}. Indeed, $F^{\rm in}-M^{\rm in}$ has finite weighted $X_2$
by \eqref{kg42:initial} and the Gaussian margin. In particular,
for the time strips of \eqref{norm-cells},
\begin{equation}\label{est-strip-variation}
 \sup_I\sum_j\big(\|F_y\|_{\mathcal B(I\times I_j)}
                   +\|F_s\|_{\mathcal B(I\times I_j)}\big)
 \le C\,\TV_x(U_0).
\end{equation}

On any finite concatenation from zero the solution of
Lemma~\ref{lem_restart} agrees with $F[F^{\rm in}]$. Indeed,
\eqref{est:qualitative} and $\psi\in L^2$ give \eqref{local:unique}
after the change of reference from $F^{\rm in}$ to $M^{\rm in}$. Since
$e^{3\varrho|\xi|^2/2}/w\in\HH$, the bound $\|w(F-\mu)\|_\infty\le2r$ gives
the smallness required for uniqueness in Proposition~\ref{prop-local}.
Thus \eqref{est-strip-variation} holds on the concatenation.
We claim that uniformly on each such $[0,S]$,
\begin{equation}\label{est-restore-trace}
 \|w(F-F^{\rm in})\|_\infty\le C\TV_x(U_0),\qquad
 \|w(F-\mu)\|_\infty\le CD_0(U_0).
\end{equation}

\emph{Variation along characteristics.}
For $g=F_y,F_s$ first use the weight $e^{b'|\xi|^2}$ with
$b'<b$ close to $b$. All constants in
\eqref{est:gain-weight}--\eqref{ineq_velocity_split} are uniform
on a compact interval ending at $b$ by the strict Gaussian margins.
Using only $\|w(F-\mu)\|_\infty\le2r$, we obtain at each $(s,y)$
\begin{equation}\label{est:derivative-source}
 \|\nu^{-1}e^{b'|\xi|^2}(K_\mu g+2Q(F-\mu,g))\|_{L^\infty_\xi}
 \le C_L\|g\|_\HH+C(L^{-2}+r)\|e^{b'|\xi|^2}g\|_{L^\infty_\xi}.
\end{equation}
Let $\Omega_{nj}=([n,n+1]\cap[0,S])\times\overline I_j$ for $0\le n<S$.
In the Duhamel formula for \eqref{eqtn-linearized} with loss $\nu$, substitute
$\lambda=\nu(\xi)u$ for a flight of duration $u$; the source, divided by $\nu$, is
then integrated against $e^{-\lambda}\,d\lambda$.
From $\Omega_{nj}$ a backward flight to $\Omega_{mk}$ requires
\[
 n-m+|j-k|\le 2+u(1+|\xi_1|)\le 2+C\lambda .
\]
Hence the integral over this cell costs at most
$Ce^{-c(n-m+|j-k|)}$, uniformly in $\xi$. The initial term obeys
the same bound with $m=0$. Taking the velocity supremum after
integration and using $H^1(I_k)\subset L^\infty(I_k)$ in
\eqref{est:derivative-source} gives
\begin{equation}\label{ineq:flight-cells}
\begin{aligned}
 \|e^{b'|\xi|^2}g\|_{L^\infty(\Omega_{nj}\times\R^3)}
 &\le C\sum_k e^{-c(n+|j-k|)}\sup_{I_k\times\R^3}w|g(0)|\\
 &\quad+C\sum_{m=0}^n\sum_k e^{-c(n-m+|j-k|)}
 \big(C_L\|g\|_{\mathcal B(\Omega_{mk})}\\
 &\hspace{40mm}+(L^{-2}+r)\|e^{b'|\xi|^2}g\|_{L^\infty(\Omega_{mk}\times\R^3)}\big).
\end{aligned}
\end{equation}
In \eqref{ineq:flight-cells} sum in $j$, then take the supremum in $n$. The left side so
obtained is finite by \eqref{est:qualitative} since
$\nu e^{-(b-b')|\xi|^2}$ is bounded. The initial sum is at most
$C\TV_x(U_0)$ by \eqref{est-trace-weight}, also for $-\xi_1 F^{\rm in}_y$.
The geometric sums are uniform even on the last strip.
Choose $L$ large and then $r$ small to absorb the last term,
independently of $b'$ and $S$.
By \eqref{est-strip-variation} and monotone convergence as $b'\uparrow b$,
\begin{equation}\label{kg67:cells}
 \sup_n\sum_j\sup_{\Omega_{nj}\times\R^3}w(|F_y|+|F_s|)
 \le C\TV_x(U_0).
\end{equation}

Since $\psi(y)\to0$ as $y\to-\infty$, \eqref{est:qualitative} gives
\[
 F(s,y)-F^{\rm in}(y)=\int_{-\infty}^y(F_y(s,z)-F^{\rm in}_y(z))\,dz .
\]
Thus \eqref{kg67:cells} and \eqref{est-trace-weight} prove
\eqref{est-restore-trace}. Fix the above $r$ before choosing
$\tau,\delta$ in Lemma~\ref{lem_restart}. Decrease $\delta$ so that
$C\TV_x(U_0)\le r/4$ in \eqref{est-restore-trace}. The other
condition in \eqref{cond-incoming} follows from \eqref{est:qualitative}.
We can therefore continue by the same time $\tau$ at each step.

Rescaling gives \eqref{eq:mild} and \eqref{Gaussian_class}.
Uniqueness follows from \eqref{est:uniqueness}.
By \eqref{est-strip-variation} we have \eqref{est-two-derivatives} with $\eta=C\TV_x(U_0)$,
so Proposition~\ref{prop_derivatives} gives \textup{(i)} and
\textup{(ii)} of Theorem~\ref{thm.main}.

\emph{Relaxation.}
At fixed $(s,y)$ put $G=F-M_U$. By \eqref{est-amplitude},
\eqref{est-restore-trace} and the choice of $b$,
$\|w(F+M_U-2\mu)\|_\infty\le CD_0(U_0)$.
Equations \eqref{eqtn_remainder}, \eqref{est:gain-weight} and
\eqref{ineq_velocity_split} give, in velocity,
\[
 \|wG\|_\infty\le C_L\|G\|_\HH+
 \|\nu^{-1}wQ(F,F)\|_\infty+
 C(L^{-2}+D_0(U_0))\|wG\|_\infty .
\]
By \eqref{est_recovery} and $\mu^{-1/2}/w\in L^2$ the first term
is bounded by $C_L\|\nu^{-1}wQ(F,F)\|_\infty$.
After absorption,
$\|wG\|_\infty\le C(\|wF_s\|_\infty+\|wF_y\|_\infty)$.
Thus \eqref{kg67:cells} also holds with $|G|$ added on the left.
Since $e^{\beta|\xi|^2}\mu^{-1/2}\le Cw$, this and
\eqref{est-restore-trace} give \eqref{est:global-max} and
\eqref{est-global-variation} by \eqref{eq_lab}. For \textup{(i)}
and \textup{(ii)} alone fix $\beta=1/(8\bar\theta)$.
\end{proof}

\subsection{The interaction of the two derivatives}
For the real columns of Theorem~\ref{new:intrinsic} on
$\Omega=J\times I$, Cauchy--Schwarz and the Gram identity give
\begin{equation}\label{kg68:diag}
\begin{aligned}
 \int_\Omega\|f\wedge g\|_{\HH^{\otimes2}}\,dy\,ds
 &\le\sqrt2\,\|f\|_{L^2(\Omega;\HH)}
    \inf_{c\in\R}\|g-cf\|_{L^2(\Omega;\HH)}\\
 &=\|f\otimes g-g\otimes f\|_{L^2(\Omega^2;\HH^{\otimes2})}
 \le |J|[f,g]_\Omega .
\end{aligned}
\end{equation}
Indeed, $f\wedge g=f\wedge(g-cf)$ pointwise. The tensor on $\Omega^2$
has independent arguments. Integrating its squared spatial $L^2$
norm over $J^2$ gives the last inequality. No trace is needed.

For $F=F[F^{\rm in}]$ in Theorem~\ref{global:energy}, $a=F_y$ and $d=-F_s$
solve \eqref{eqtn-linearized} without jumps. By \eqref{new:size},
\[
 D_a=|F^{\rm in}_y|_1,\qquad D_{d-\sigma a}=|(\xi_1-\sigma)F^{\rm in}_y-Q(F^{\rm in},F^{\rm in})|_1
 \quad(\sigma\in\R).
\]
Estimates \eqref{kg32:stop} and \eqref{global:bound} allow us to
sum \eqref{kg68:diag} by \eqref{kg28:pair} on $[0,T/\eps]$,
where $|J|\le\min\{1,T/\eps\}$. For
$F^\eps[F^{\rm in}](t,x)=F[F^{\rm in}](t/\eps,x/\eps)$ the Jacobian cancels the factor
$\eps^{-2}$ from the derivatives. Thus for $0<T\le\infty$,
by monotone convergence at infinity,
\begin{equation}\label{new:globalarea}
\begin{aligned}
 &\int_0^T\!\!\int_\R
 \|\partial_x F^\eps[F^{\rm in}]\wedge\partial_t F^\eps[F^{\rm in}]\|_{\HH^{\otimes2}}
 \,dx\,dt\\
 &\qquad\le C\min\{1,T/\eps\}\,|F^{\rm in}_y|_1
 \inf_{\sigma\in\R}|(\xi_1-\sigma)F^{\rm in}_y-Q(F^{\rm in},F^{\rm in})|_1
 \le C\min\{1,T/\eps\}\,D_*^2 .
\end{aligned}
\end{equation}
For \eqref{eq-preparation}, \eqref{kg31:entry} and \eqref{prepared:cost}
give \eqref{new:lead-area}.

\subsection{Two decreasing functionals of the kinetic history}
Take the solution of Theorem~\ref{global:energy}, with
$a=F_y$, $d=-F_s$ and $D_*$ as in \eqref{kg31:entry}.
Use the three singles and nine ordered pairs of $a$ in
\eqref{eq-single-array}--\eqref{eq:pair-array}. Write $u_{i,n}=(v_{i,n},w_{i,n})$
and $v^\pm=(|v|\pm v)/2$. Use the constants of Lemma~\ref{kg11-paid}
with $K_1\iota\le1/4$, $q=1/4$, $\rho_1=3/4$, $r=7/8$.
Choose the integer $h$ as in Theorem~\ref{new:intrinsic}, also requiring
$e^{-\gamma h/2}\le1/2$ and $\sqrt h|\lambda_i-\lambda_j|\ge8$ for $i\ne j$.
Then reduce the data radius. Write $t_n=nh$. Define
\[
\begin{aligned}
 C_n&=2\sum_i\int\min\{e^{\mathfrak D_i\partial_X^2}v_{i,n}^+,
                             e^{\mathfrak D_i\partial_X^2}v_{i,n}^-\}\,dX,\\
 T_n&=\sum_{i<j}\sum_{\sigma,\tau\in\{+,-\}}\iint
 e^{-\alpha_*|X-Y+n\sqrt h(\lambda_i-\lambda_j)|}
 v_{i,n}^{\sigma}(X)v_{j,n}^{\tau}(Y)\,dX\,dY,\\
 J_n^\wedge&=\int_{t_n}^{t_{n+1}}\!\!\int_\R
 \|a(s,y)\wedge d(s,y)\|_{\HH^{\otimes2}}\,dy\,ds .
\end{aligned}
\]
The signs refer to the projected, heat-averaged components.
The single-family loss $C_n$ measures cancellation in the heat step.

\begin{mainthm}\label{kg100b:pot}
There are nonnegative functionals $\mathcal G_n,\mathcal Q_n$ of the
kinetic history through $t_n$, with $\mathcal G_0\le C_hD_*$ and
$\mathcal Q_0\le C_hD_*^2$, such that for every $n\ge0$,
\begin{align*}
 \Delta\mathcal G_n+c_h(d_n^{(1)}+C_n+d_n^{(2)}+A_n+T_n+W_n(a,d)+J_n^\wedge)&\le0,\\
 \Delta\mathcal Q_n+c_h\big[D_*(d_n^{(1)}+C_n)+d_n^{(2)}+A_n+T_n+W_n(a,d)+J_n^\wedge\big]&\le0 .
\end{align*}
\end{mainthm}

\begin{proof}
\emph{One step.}
Use $W_n=W_n(a,d)$ from \eqref{new:W}, and $Z_{nj}=C_q\bar Z_{nj}$
from \eqref{eq:common-remainder}, with the same constant on all prefixes.
Fix the first coordinate vector as direction at zero.
On $[0,t_{n+1}]$, \eqref{kg32:stop}, \eqref{global:bound} and
\eqref{new:intrinsicest} give $B_a+B_d\le C_hD_*$.
By \eqref{kg26:causal}, \eqref{eq:sampled-history} and
\eqref{def-source-mass}, extending the prefix preserves every completed
row $k\le n$. The convention for the last row (Section~\ref{sec:equal-times}) is never applied to
row $n+1$.
If $D_*=0$, the bounds force $a=d=0$ and we take both
functionals zero. Assume $D_*>0$. We claim
\begin{align}
 z_n^{(m)}&\le C_hD_*^{m-1}\big[D_*\rho_1^n+(R_{\rho_1}W)_n\big],
                       \qquad m=1,2,\label{kg100b:row1}\\
 W_n&\le C_h\big[D_*^2\rho_1^n+(R_{\rho_1}(p+z^{(2)}))_n\big].\label{kg100b:row2}
\end{align}

Indeed, $L_Fa=L_Fd=0$, with no jumps. For $0\le l<t_{n+1}$,
\eqref{new:weights} and \eqref{local:twotimes} give
\[
\begin{aligned}
 \sum_j(D_{(l,j)}(a)+D_{(l,j)}(d))&\le C D_*e^{-4\gamma l},\\
 \sum_j I_{(l,j)}(d,a)&\le C_h\sum_{k=0}^{n}e^{-\gamma|l-t_k|}W_k .
\end{aligned}
\]
The first line uses the decay of $w_\Omega(0)$ in \eqref{w-local}.
The last sample is excluded by $t_k<t_{n+1}$. For every polynomial
in \eqref{local:source}, let $\sigma_i^a[P]$ be the measure in
\eqref{new:Zlaw}. The only atom is
$P(\lambda_i)r_il_i\M a(0)$ at zero. By \eqref{kg26:center}
and \eqref{kg26:measure}, since $I_\Omega(a,a)=0$,
\[
 |\sigma_i^a[P]|_0([l,l+1))\le C_h\left[D_*e^{-4\gamma l}
            +\sum_{k=0}^ne^{-\gamma|l-t_k|}W_k\right].
\]
Put $\omega(v)=e^{-14\gamma(t_n-v)_+}$. Diagonalize $\DF$ in
\eqref{new:Zlaw}. Translations have norm at most two on $|\cdot|_0$,
and $\omega(s)\le e^{14\gamma(s-v)}\omega(v)$ for $s\ge v$.
Since $14\gamma<\kappa$, integration along characteristics gives
\[
 \int_0^{t_{n+1}}\omega(s)|Z_i^a[P](s)|_0\,ds
 \le\frac{C}{\kappa-14\gamma}
 \int_{[0,t_{n+1})}\omega(v)\,d|\sigma_i^a[P]|_0(v).
\]
Since $(n-k)h\le(t_n-l)_++|l-t_k|$,
\[
 \sum_{l=0}^{t_{n+1}-1}\sup_{[l,l+1]}\omega\, e^{-\gamma|l-t_k|}
 \le e^{14\gamma}2^{-(n-k)}\sum_{l\in\mathbb Z}e^{-\gamma|l-t_k|/2}
 \le C_\gamma 2^{-(n-k)}.
\]
Each additional factor costs $B_a\le C_hD_*$. Sum
\eqref{local:source} and \eqref{eq:common-remainder} over the cells
and use $R_{1/4}R_{1/2}\le2R_{1/2}$ to get \eqref{kg100b:row1}.

At $t_n$, the terms $\widetilde a,\widetilde d,T_\kappa\flux_\perp \widetilde a$ in
\eqref{eq-recover-columns} have combined $|\cdot|_0$ norm at most
$C_h D_* e^{-4\gamma t_n}$ by the individual cell bounds preceding
\eqref{new:layers} and the contour identity following
\eqref{est:sample-layers}. Their contribution to $W_n$ is at most
$C_hD_*^2 e^{-4\gamma t_n}$. The remaining tensor is the sum of
the $00$ pairs in \eqref{eq:pair-array}. On each scaled square,
the change of cells following \eqref{est:sampled-pair} costs at most
$(\sqrt h+2)h^{-1/2}e^2$ times its exponential weight. The first
bound in \eqref{est:sampled-pair} applies since $n<n+1$, giving
\[
 W_n\le C_h[D_*^2e^{-4\gamma t_n}+A_n+
                       (R_{\rho_1}(d^{(2)}+z^{(2)}))_n].
\]
This proves \eqref{kg100b:row2}.

\emph{Absorption.}
Apply $R_r$ to \eqref{kg100b:row1} and \eqref{kg100b:row2}, using $R_rR_{\rho_1}\le7R_r$.
Substituting \eqref{kg100b:row1} with $m=2$ in \eqref{kg100b:row2} costs $C_hD_*(R_rW)_n$.
Absorb it for small $D_*$. Substitution back into \eqref{kg100b:row1} gives
\begin{align*}
 (R_rW)_n&\le C_h[(R_rp)_n+D_*^2r^n],\\
 (R_rz^{(m)})_n&\le C_hD_*^{m-1}[(R_rp)_n+D_*r^n].
\end{align*}
Define
\[
\begin{aligned}
 \mathcal P_n&=P_n+\delta_2(H_rp)_n+J_2D_*^2r^n,\\
 \mathcal L_n&=M_n^{(1)}+\delta_1(H_rd^{(1)})_n+J_1D_*r^n .
\end{aligned}
\]
By \eqref{kg11-paidineq}, after imposing $C_hD_*\le c_2/2$
and $(1-r)J_m\ge C_h+1$,
\[
\begin{aligned}
 \Delta\mathcal P_n&\le-\tfrac{c_2}2(R_rp)_n-D_*^2r^n,\\
 \Delta\mathcal L_n&\le-c_1(R_rd^{(1)})_n-D_*r^n+C_h(R_rp)_n .
\end{aligned}
\]

Take $Kc_2/4\ge C_h+1$ and put
\[
\mathcal G_n=\mathcal L_n+K\mathcal P_n,
\qquad
\mathcal Q_n=\mathcal P_n+D_*\mathcal G_n.
\]
Then
\[
\begin{aligned}
\Delta\mathcal G_n
&=\Delta\mathcal L_n
+\frac K2\Delta\mathcal P_n
+\frac K2\Delta\mathcal P_n\\
&\le -c_1(R_rd^{(1)})_n-D_*r^n
-(R_rp)_n+\frac K2\Delta\mathcal P_n.
\end{aligned}
\]
In particular,
\[
0\le -\Delta\mathcal P_n
\le -\frac2K\Delta\mathcal G_n.
\]The initial rows vanish by \eqref{eq:forced-lifts}. Each $H_r$ at
$t_n$ uses only indices $k<n$, so both functionals depend only on
the history through $t_n$. At zero they are
\[
 \mathcal G_0=J_1D_*+KJ_2D_*^2,\qquad
 \mathcal Q_0=J_2D_*^2+D_*\mathcal G_0 .
\] In particular, $M_n^{(1)}\le\mathcal G_n\le C_hD_*$ and
\[
 (R_{\rho_1}(d^{(1)}+z^{(1)}))_n\le-C_h\Delta\mathcal G_n,\quad
 (R_rp)_n+W_n\le-C_h\Delta\mathcal P_n .
\]

\emph{Signs.}
By \eqref{kg11-excess}, the total single mass on
$|\sigma_{n,0}|<1/2$ is at most $C(R_{\rho_1}(d^{(1)}+z^{(1)}))_n$,
since $|\sigma_{n,1}|\ge\sqrt3/2$ there. For each output point
use the sign of $\sigma_{n+1,0}$, taking $+$ at zero.
The smaller incoming mass is at most the mass of the opposite sign.
Outside the exceptional set, this costs at most eight times the
directional loss by \eqref{def-dissipation}, before the factor two
in $C_n$. Hence
\[
 C_n\le C(R_{\rho_1}(d^{(1)}+z^{(1)}))_n .
\]
For $i<j$, factorization of the heat kernel in \eqref{def-sample-vector}
and $z=\lambda_i+h^{-1/2}p_{i,1}(z)$ give
\[
 (u_{ij,n})_{00}=(\lambda_j-\lambda_i)v_i v_j+
              h^{-1/2}(v_i w_j-w_i v_j)
\]
at independent positions on row $n$. Off the two exceptional sets
$|w_i|\le2|v_i|$ and $|w_j|\le2|v_j|$. Thus $h^{-1/2}|v_iw_j-w_iv_j|\le
\tfrac12|\lambda_i-\lambda_j|\,|v_iv_j|$. On the exceptional sets drop the
weight and use the total single mass in the other variable. Thus
\[
 T_n\le C A_n+C M_n^{(1)}(R_{\rho_1}(d^{(1)}+z^{(1)}))_n
 \le -C_h(\Delta\mathcal P_n+D_*\Delta\mathcal G_n).
\]

\emph{The diagonal.}
Write $D(s)=a(s)\otimes d(s)-d(s)\otimes a(s)$ at independent
positions and $\|\cdot\|_{ik}$ for the tensor norm on $I_i\times I_k$.
Since $D(s)=E_0(s,t_n)^{\otimes2}D(t_n)$, \eqref{est:restart} in
both factors gives, on $[t_n,t_{n+1}]$,
\[
 \|D(s)\|_{jj}\le C_h\sum_{i,k}
 e^{-2\vartheta_*(|i-j|+|k-j|)}\|D(t_n)\|_{ik}.
\]
At each time the Gram identity in \eqref{kg68:diag}, applied in
$L^2(I_j;\HH)$, bounds the diagonal integral on $I_j$ by
$\|D(s)\|_{jj}$. Summing in $j$ costs $Ce^{-\vartheta_*|i-k|}$
by the triangle inequality and a geometric sum. Hence
$J_n^\wedge\le C_hW_n$. The two claims follow since
\[
0\le -\Delta\mathcal P_n
\le -\frac2K\Delta\mathcal G_n,
\qquad
-\Delta\mathcal Q_n
=-\Delta\mathcal P_n-D_*\Delta\mathcal G_n,
\]
and $D_*\le1$.
\end{proof}

\emph{Dependence on the initial trace.}
For the preparation \eqref{eq-preparation}, $D_*\le C\TV_x(U_0)$
by \eqref{kg31:entry} and \eqref{prepared:cost}, uniformly for $\ell\ge\ell_0\eps$.
Take a nonconstant Riemann step $V$ and set
$A_b=M_{\phi_b*V}$ in collision coordinates. Then $A_b(y)=A_1(y/b)$ and
\[
 D_*(A_b)\ge\|\partial_y^2 A_b\|_{L^2_y\HH}
 =b^{-3/2}\|\partial_y^2 A_1\|_{L^2_y\HH}.
\]
The last norm is positive since $A_1$ has distinct constant tails.
Thus this estimate gives no uniform initial bound as $b\downarrow0$.

\section*{Part III. Stability and initial layers}
We first vary the kinetic trace and then the length of the
initial smoothing. In Subsection~\ref{n:restart} we compare the
solution with a path that has a residual and finitely many jumps.
The estimate is uniform in the time horizon and the number of
jumps. Subsection~\ref{kg100c:section} constructs interaction
potentials from a single time slice. Section~\ref{n:layersec}
applies the path estimate to the relaxation at
each fixed position and proves the kinetic assertions of
Theorems~\ref{kg80:main} and~\ref{n:main}. The estimates in
Theorem~\ref{intro:flow}\textup{(iii)}--\textup{(iv)} follow in
Section~\ref{sec:construction}.

\section{Stability and interaction potentials}\label{new:nonmax}
\subsection{The kinetic semigroup}
Write $\mathsf S_s F^{\rm in}=F[F^{\rm in}](s)$ for the flow of Theorem~\ref{global:energy}.
We allow signed real data and perturbations even in each transverse velocity.

\begin{mainthm}[Stability of the kinetic flow]\label{new:general}
For $\mathfrak n(F^{\rm in})$ small and $0<S<\infty$,
$g\mapsto F[F^{\rm in}+g]-F[F^{\rm in}]$ is real analytic near zero
in the norms $|e^{3\varrho|\xi|^2/2}\,\cdot\,|_2$ and $X_2(e^{3\varrho|\xi|^2/2}\,\cdot\,)$.
If $\mathfrak n(\widetilde F^{\rm in})$ is also small and
$|e^{3\varrho|\xi|^2/2}(F^{\rm in}-\widetilde F^{\rm in})|_2<\infty$, then uniformly in $S$,
\begin{equation}\label{new:genstab}
 X_2\big(e^{3\varrho|\xi|^2/2}(F[F^{\rm in}]-F[\widetilde F^{\rm in}])\big)
       \le C|e^{3\varrho|\xi|^2/2}(F^{\rm in}-\widetilde F^{\rm in})|_2 .
\end{equation}
In particular,
\begin{equation}\label{new:compared}
 X_2(e^{3\varrho|\xi|^2/2}(F[F^{\rm in}]-F[M^{\rm in}]))\le C\mathfrak v(F^{\rm in}).
\end{equation}
Let $U_0(x)=\M F^{\rm in}(x/\eps)$ and $F^\eps[F^{\rm in}](t,x)=F[F^{\rm in}](t/\eps,x/\eps)$.
For $T>0$ and $0<\eps\le1$ we have
\begin{equation}\label{new:genlimit}
 \sup_{0\le t\le T}\|F^\eps[F^{\rm in}](t)-M_{\mathcal K_t U_0}\|_{L^1_x\HH}
 \le C\eps\,\mathfrak v(F^{\rm in})+\omega_T(\eps)\TV_x(U_0),
\end{equation}
with the modulus for $\ell_0=1$. We prove \eqref{new:genlimit}
in Section~\ref{sec:construction}.
\end{mainthm}

\begin{proof}[Proof of analyticity and \eqref{new:genstab}--\eqref{new:compared}]
Fix $0<S<\infty$ and $F=F[F^{\rm in}]$. By \eqref{new:genclass},
\eqref{global:bound} and \eqref{kg32:stop}, Proposition~\ref{new:inverse}
applies with $M^{\rm ref}=M^{\rm in}$ and $R=0$. Write $\mathcal R_F(g,\varphi)$
for the solution of $L_F v=\varphi$, $v(0)=g$, without jumps.
Work in the Banach space of $z$ with $e^{3\varrho|\xi|^2/2} z\in C([0,S];H^2_y\HH)$
and norm $X_2(e^{3\varrho|\xi|^2/2} z)<\infty$. By \eqref{new:inversebound} and
\eqref{local:product} at order two, summed over $\lceil S\rceil$ strips,
\begin{equation}\label{kg42:diff}
 X_2\big(e^{3\varrho|\xi|^2/2}\mathcal R_F(g,Q(u,v))\big)
 \le C|e^{3\varrho|\xi|^2/2} g|_2+C\lceil S\rceil X_2(e^{3\varrho|\xi|^2/2} u)X_2(e^{3\varrho|\xi|^2/2} v).
\end{equation}
Thus $z\mapsto z-\mathcal R_F(g,Q(z,z))$ is a polynomial map whose derivative at the
origin is the identity. The analytic implicit function theorem yields
a local branch $z=z(g)$ through the origin.

By \eqref{new:chain} and convolution,
\[
 \begin{aligned}
 &\mathfrak n(F^{\rm in}+g)
 +|e^{3\varrho|\xi|^2/2}(M_{\phi*\M(F^{\rm in}+g)}-M^{\rm in})|_2\\
 &\qquad\le\mathfrak n(F^{\rm in})+C|e^{3\varrho|\xi|^2/2}g|_2.
 \end{aligned}
\]
Since $L_F z=Q(z,z)$, $F+z$ solves \eqref{local:problem}
with trace $F^{\rm in}+g$. It satisfies \eqref{local:unique} relative to
$M_{\phi*\M(F^{\rm in}+g)}$ since $\sqrt\nu\le Ce^{3\varrho|\xi|^2/2}$, and
$e^{3\varrho|\xi|^2/2}(F+z-\mu)$ is small in $L^\infty_{s,y}\HH$ by Sobolev embedding.
Thus $F+z(g)=F[F^{\rm in}+g]$ by Proposition~\ref{prop-local}.
Differentiating at zero and using \eqref{kg42:diff} gives, uniformly in $S$,
\[
 D F[F^{\rm in}]g=\mathcal R_F(g,0),\qquad
 X_2(e^{3\varrho|\xi|^2/2} D F[F^{\rm in}]g)\le C|e^{3\varrho|\xi|^2/2} g|_2 .
\]

Set $g=\widetilde F^{\rm in}-F^{\rm in}$. Interpolate linearly between the
moments $\M F^{\rm in}$ and $\M\widetilde F^{\rm in}$ and between the
microscopic parts $k$ and $\widetilde k$, obtaining $U_\theta$ and
$k_\theta$. Since $\M k_\theta=0$, $F^{\rm in}_\theta=M_{U_\theta}+k_\theta$
stays in the small ball by convexity.
By \eqref{new:chain}--\eqref{new:chain-rule}, $F^{\rm in}_\theta-F^{\rm in}$ is $C^1$ and
\[
 |e^{3\varrho|\xi|^2/2}\dot F^{\rm in}_\theta|_2
 =|e^{3\varrho|\xi|^2/2}(DM_{U_\theta}\M g+\widetilde k-k)|_2
 \le C|\M g|_2+|e^{3\varrho|\xi|^2/2}(\widetilde k-k)|_2\le C|e^{3\varrho|\xi|^2/2} g|_2 .
\]
Integrating $D F[F^{\rm in}_\theta]\dot F^{\rm in}_\theta$ from zero to one proves
\eqref{new:genstab}. Since $\mathfrak n(M^{\rm in})\le C\mathfrak n(F^{\rm in})$
by convolution, \eqref{kg42:initial} gives \eqref{new:compared}.
\end{proof}

\begin{lemma}\label{n:flow}
There are $\delta_1,C>0$ such that for $\mathfrak n(F^{\rm in})\le\delta_1$,
\begin{equation}\label{n:restartbound}
 \sup_{s\ge0}\mathfrak n(\mathsf S_s F^{\rm in})\le C\mathfrak n(F^{\rm in}),
 \qquad \mathsf S_t\mathsf S_s F^{\rm in}=\mathsf S_{s+t}F^{\rm in} .
\end{equation}
Estimate \eqref{new:genstab} holds under the same finiteness
condition after arbitrary restarts.
\end{lemma}
\begin{proof}
By \eqref{global:reset} all traces lie in the stability ball.
At time $s$, \eqref{new:genclass} and \eqref{kg42:initial} give
$|e^{3\varrho|\xi|^2/2}(M^{\rm in}-M_{\phi*\M(\mathsf S_s F^{\rm in})})|_2<\infty$.
Since $\sqrt\nu\le Ce^{3\varrho|\xi|^2/2}$, the translate satisfies \eqref{local:unique}
with the new reference. Apply Proposition~\ref{prop-local} and
\eqref{new:genstab}. A grid shift costs at most a factor of two.
\end{proof}

For later use, with $G=F-M_{\M F}$ and $J_n=[n,n+1]$,
\begin{align}
 \sup_s|e^{3\varrho|\xi|^2/2} G(s)|_2&\le C\mathfrak v(F^{\rm in}),\label{n:micro}\\
 X_2(e^{3\varrho|\xi|^2/2}(F-M_{\M F^{\rm in}});J_n)&\le C(1+n)\mathfrak v(F^{\rm in}).\label{n:drift}
\end{align}
Use \eqref{global:bound} for $G$ and write $U=\M F$.
By \eqref{new:chain}, \eqref{eq-current-sign} and the Gaussian margin,
\[
 X_1(e^{3\varrho|\xi|^2/2}\partial_y(M_U-M_{\M F^{\rm in}}))
 +\sup_s\sum_i\|e^{3\varrho|\xi|^2/2}\partial_sM_U(s)\|_{L^2(I_i;\mathcal V)}
 \le C\mathfrak v(F^{\rm in}).
\]
Integrate $\partial_s M_U$ from $0$ to $s\in J_n$ on each cell before summing.
For $F^{\rm in}=M_{\phi_l*u}$, $l\ge\ell_0$, use
$\mathfrak v(F^{\rm in})\le C_{\ell_0}\TV_y(u)$ by \eqref{prepared:cost}.

\subsection{Data and preparation length}\label{new:stability}

\begin{mainthm}[Stability under changes of data and length]\label{new:stable}
Let $(U_0,\ell)$ and $(\widetilde U_0,\widetilde\ell)$ satisfy the
data assumptions of Theorem~\ref{thm.main} at the same $\eps$, with
$U_0-\widetilde U_0\in L^1(\R)$. Write $F,\widetilde F$ in collision
coordinates and take $X_2$ over all unit strips in $[0,\infty)$.
For sufficiently small data, with the threshold depending on $\ell_0$,
\begin{equation}\label{new:stability-strong}
 \eps X_2\big(e^{3\varrho|\xi|^2/2}(F-\widetilde F)\big)
 \le C(1+\ell_0^{-5/2})\big(\|U_0-\widetilde U_0\|_{L^1_x}
 +|\ell-\widetilde\ell|\min\{\TV_x(U_0),\TV_x(\widetilde U_0)\}\big),
\end{equation}
with $C$ independent of $\ell_0$. In physical variables,
\begin{equation}\label{new:stability-global}
 \sup_{t\ge0}\|e^{3\varrho|\xi|^2/2}(F^\eps_\ell[U_0](t)
       -F^\eps_{\widetilde\ell}[\widetilde U_0](t))\|_{L^1_x\HH}
 \le\eps X_2\big(e^{3\varrho|\xi|^2/2}(F-\widetilde F)\big).
\end{equation}
\end{mainthm}

\begin{proof}
Assume $\TV_x(U_0)\le\TV_x(\widetilde U_0)$ and put
$u=U_0(\eps\,\cdot)$, $v=\widetilde U_0(\eps\,\cdot)$,
$l=\ell/\eps$ and $\tilde l=\widetilde\ell/\eps$.
Since $\partial_r\phi_r=-\partial_y\psi_r$ for
$\psi(z)=z\phi(z)$ and $\psi_r(y)=r^{-1}\psi(y/r)$,
the initial moments in \eqref{eq_scaled_data} satisfy
\begin{equation}\label{new:length-deriv}
 \phi_l*u-\phi_{\tilde l}*v=\phi_{\tilde l}*(u-v)-\int_{\tilde l}^{l}\psi_r*Du\,dr .
\end{equation}
For $\zeta=\phi,\psi$, at most $2r+2$ cells meet the support of
any translate of $\zeta_r$. Hence
\[
 \sup_z|\zeta_r(\cdot-z)|_2
 \le (2r+2)^{1/2}\|\zeta_r\|_{H^2(\R)}
 \le C(1+r^{-5/2}).
\]
Minkowski's inequality in \eqref{new:length-deriv} gives
\begin{equation}\label{new:incoming}
 |\phi_l*u-\phi_{\tilde l}*v|_2\le C\big[(1+\tilde l^{-5/2})\|u-v\|_{L^1_y}
 +(|l-\tilde l|+|l^{-3/2}-\tilde l^{-3/2}|)\TV_y(u)\big].
\end{equation}
By \eqref{prepared:cost} both initial Maxwellians lie in the stability
ball. Their evolutions are $F,\widetilde F$ by the proof of
Theorem~\ref{thm-kinetic}. By \eqref{new:genstab} and \eqref{new:chain}
in one direction and by taking moments at time zero in the other,
\[
 X_2(e^{3\varrho|\xi|^2/2}(F-\widetilde F))\asymp|\phi_l*u-\phi_{\tilde l}*v|_2 .
\]
Now \eqref{new:incoming} gives \eqref{new:stability-strong} since
$|l^{-3/2}-\tilde l^{-3/2}|\le\tfrac32\ell_0^{-5/2}|l-\tilde l|$,
$\eps\|u-v\|_1=\|U_0-\widetilde U_0\|_1$ and $\TV_y(u)=\TV_x(U_0)$.
Cellwise Cauchy--Schwarz gives \eqref{new:stability-global}.

\end{proof}

\subsection{Comparison with a path}\label{n:restart}

Let $P$ be real and even in each transverse velocity, piecewise
continuous in $H^2_{\rm loc}(\R;\HH)$ on $[0,S]$, $S>0$, with finitely
many jumps, possibly at $0$ and $S$. Write $P(0)=P(0-)$ and
$\Delta_tP=P(t+)-P(t-)$. Both traces enter the suprema in
\eqref{kg16-X}. Between jumps set
\begin{equation}\label{n:defect}
 \mathsf R(P)=P_s+\xi_1P_y-Q(P,P)
\end{equation}
in distributions.

\begin{proposition}\label{n:telescope}
Suppose $\mathfrak n(P(s\pm))\le\delta_1$ with $\delta_1$ small.
If $\mathsf R(P)=R_1+R_2$ and
\begin{equation}\label{n:cost}
 E=\int_0^S|e^{3\varrho|\xi|^2/2} R_1|_2\,ds+
 \sum_n Y_2(e^{3\varrho|\xi|^2/2} R_2;J_n)+\sum_{0\le t\le S}|e^{3\varrho|\xi|^2/2}\Delta_tP|_2<\infty ,
\end{equation}
where $J_n=[n,\min\{n+1,S\}]$, $0\le n<S$, then uniformly in $S$ and the jumps,
\begin{equation}\label{n:teles}
 X_2\big(e^{3\varrho|\xi|^2/2}(P-\mathsf S_{\cdot}P(0))\big)\le CE .
\end{equation}
\end{proposition}

\begin{proof}
For $(\partial_s+\xi_1\partial_y+\nu)Z=f+g$ between jumps on
$I=[s_1,s_2]$, $s_2-s_1\le1$, we have
\begin{equation}\label{n:short}
 X_2(Z;I)\le C\Big(|Z(s_1-)|_2+\int_I|f|_2\,ds+
 Y_2(g;I)+\sum_{t\in I}|\Delta_t Z|_2\Big).
\end{equation}
Apply \eqref{local:loss} to $g$ and to each homogeneous response
to the incoming trace, a jump, or the datum $f(s)$ at time $s$.
Extend each response by zero to earlier times and apply Minkowski's inequality
cell by cell in Duhamel's formula. For finite $X_2(Z;I)$ one may
replace $\nu$ by $\nu-K_\mu$. The extra cost on $[s_1,t]$ is at most
$C\int_{s_1}^t|Z(s)|_2\,ds$ by \eqref{eq_null}, so Gronwall applies.

Fix $J_m$. For $0\le n\le m$ let $L_n(s)=\mathsf S_{s-n}P(n-)$,
$s\ge n$, with $L_n(n-)=P(n-)$. For $n<m$ the interval $J_n$ ends at $(n+1)-$, so the jump at $n+1$ is excluded; on
$J_m$ both traces are retained.
The corresponding costs $E_n$ in \eqref{n:cost} sum to at most $E$.

By \eqref{n:restartbound} and \eqref{n:drift} on
the first unit after restart,
\[
 \sup_i X_{2,i}(e^{3\varrho|\xi|^2/2}(L_n-\mu);J_n)
 +\sup_i\sup_{s\in J_n}\|e^{3\varrho|\xi|^2/2}(P-L_n)(s)\|_{H^2(I_i;\HH)}
 \le C\delta_1 .
\]
For the second term we used \eqref{new:chain} and the Gaussian
margin, which give for any admissible $F^{\rm in}$, uniformly in $i$,
\[
 \|e^{3\varrho|\xi|^2/2}(F^{\rm in}-\mu)\|_{H^2(I_i;\HH)}
 +\|e^{3\varrho|\xi|^2/2}(M_{\M F^{\rm in}}-\mu)\|_{H^2(I_i;\mathcal V)}
 \le C\mathfrak n(F^{\rm in}).
\]

For $0<\lambda<\varrho/2$ put
$w=e^{-\lambda\langle y\rangle}$ and
$Z=we^{(3\varrho/2-\lambda)|\xi|^2}(P-L_n)$. Then $X_2(Z;J_n)<\infty$ since $\sqrt\nu\,e^{-\lambda|\xi|^2}$ is
bounded and $\sum_i\sup_{I_i}w<\infty$. Between jumps,
\[
 (\partial_s+\xi_1\partial_y+\nu-K_\mu)Z=we^{(3\varrho/2-\lambda)|\xi|^2}(R_1+R_2)+G,
 \qquad
 Y_2(G;J_n)\le [C(\lambda+\varrho)+C_\varrho\delta_1]X_2(Z;J_n).
\]
Indeed, $\xi_1(\log w)'Z$ costs $C\lambda X_2(Z;J_n)$ since
$|\xi_1|\le C\nu$ and $\|(\log w)'\|_{W^{2,\infty}}\le C\lambda$.
Use \eqref{kg42:tilt} for $2e^{(3\varrho/2-\lambda)|\xi|^2}Q(\mu,w(P-L_n))+(\nu-K_\mu)Z$ and
\eqref{local:product} for $2e^{(3\varrho/2-\lambda)|\xi|^2}Q(L_n-\mu,w(P-L_n))$; both hold
with the exponent $3\varrho/2-\lambda\in[\varrho,2\varrho]$ by \eqref{kg16-weight}.
The remaining term satisfies
\[
\begin{aligned}
 &Y_{2,i}\big(we^{(3\varrho/2-\lambda)|\xi|^2}Q(P-L_n,P-L_n);J_n\big)\\
 &\qquad\le C\sup_{s\in J_n}\|e^{(3\varrho/2-\lambda)|\xi|^2}(P-L_n)(s)\|_{H^2(I_i;\HH)}
       \|Z\|_{L^2(J_n;H^2(I_i;\mathcal V))}.
\end{aligned}
\]
In \eqref{kg16-weight} place $w$ on the $\mathcal V$ factor and
the lower derivative in $L^\infty_y$, using
$|\partial_y^j w^{\pm1}|\le Cw^{\pm1}$ for $j\le2$.
Since $Z(n-)=0$, absorption in \eqref{n:short} gives
$X_2(Z;J_n)\le CE_n$. Fatou's lemma as $\lambda\downarrow0$ gives
$X_2(e^{3\varrho|\xi|^2/2}(P-L_n);J_n)\le CE_n$.

For $n<m$, \eqref{n:restartbound} and \eqref{new:genstab} give
\[
 X_2(e^{3\varrho|\xi|^2/2}(L_n-L_{n+1});J_m)
 \le C|e^{3\varrho|\xi|^2/2}(L_n(n+1)-P((n+1)-))|_2\le CE_n .
\]
Summing and using the local bound on $J_m$ gives
$X_2(e^{3\varrho|\xi|^2/2}(P-L_0);J_m)\le CE$.
\end{proof}

\subsection{An interaction potential on the space of distributions}\label{kg100c:section}
Continuous Glimm functionals for conservation laws measure
interactions between waves in a spatial profile
\cite{Schatzman} (see also Section~14.10 of \cite{DafBook}).
For discrete velocity models with small total mass, Ha and
Tzavaras \cite{HT} constructed Lyapunov functionals equivalent to
the $L^1$ distance between solutions. For continuous velocities,
Ha \cite{Ha,HaSurvey} counted potential encounters along free
trajectories to control variation and $L^1$ stability near vacuum.
Ha and Yun \cite{HY} used cancellation about an exponential
local Maxwellian. A count of all encounters would diverge at
the spatially uniform equilibrium considered here. Moreover, an
entire traveling shock must have zero interaction cost, even
though collisions persist throughout the layer.

The two functionals of Theorem~\ref{kg100b:pot} retain the history of
the projected waves. For the interaction of the kinetic derivatives
one can dispense with this history. We give a variational formula
involving only spatial profiles and the collision operator.

For a state $A$ as in \eqref{new:generaldata}, set
$a=A_y$, $d=\xi_1 A_y-Q(A,A)$ and use $D_*(A)=|a|_1+|d|_1$ from
\eqref{kg31:entry}. Put
\begin{equation}\label{kg100c:obs}
 D_{\min}(A)=\min_{\alpha^2+\beta^2=1}|\alpha a+\beta d|_1.
\end{equation}
Recall $W(A)$ defined in \eqref{WA}. By the Gram identity on each cell,
\begin{equation}\label{kg100c:gram}
 \int_\R\|a(y)\wedge d(y)\|_{\HH^{\otimes2}}\,dy
 \le W(A)\le 2D_*(A)D_{\min}(A).
\end{equation}
For the upper bound rotate the two columns so that the first
realizes the minimum and drop the spatial weight.

\begin{mainthm}[Interaction potential of the current state]\label{kg100c:main}
For each sufficiently small $\delta>0$ there is a translation
invariant function $\Phi_\delta$ on $\mathfrak n(A)<\delta$, with
constants independent of $\delta$, such that
\begin{align}
 cD_*(A)D_{\min}(A)&\le\Phi_\delta(A)\le C D_*(A)D_{\min}(A),\label{kg100c:size}\\
 |\Phi_\delta(B)-\Phi_\delta(A)|
 &\le C\delta\,|e^{\varrho|\xi|^2}(B-A)|_2
 \quad\text{if } |e^{3\varrho|\xi|^2/2}(B-A)|_2<\infty .
 \label{kg100c:lip}
\end{align}
Along solutions of Theorem~\ref{global:energy} with
$\mathfrak n(F(0))\le c\delta$ for sufficiently small $c>0$,
\begin{equation}\label{kg100c:drop}
 \Phi_\delta(F(t))+c\int_s^t W(F(r))\,dr
 \le\Phi_\delta(F(s)),\qquad 0\le s\le t .
\end{equation}
The potential vanishes exactly on traveling profiles, including
constant equilibria. It decreases strictly on any interval
starting at any other state.
\end{mainthm}

\begin{proof}
Write $w=e^{\varrho|\xi|^2}$ and $w_+=w^{3/2}$.
In the construction use the ball $\mathfrak n(A)<4\delta$.
Two states $A,B$ are linked if $|w_+(B-A)|_2<\infty$.
Choose one of the two costs
\begin{align}
 &L\delta\,|w(B-A)|_2,\label{kg100c:link}\\
 &\int_0^1\big[L\delta\,|w(B-A+\tau d(A_\theta))|_2
                         -\tau W(A_\theta)\big]\,d\theta ,
 \qquad A_\theta=(1-\theta)A+\theta B .\label{kg100c:chord}
\end{align}
In \eqref{kg100c:chord} take $\tau>0$, require the segment to stay
in the ball and $|w_+ A_y|_2+|w_+ B_y|_2<\infty$.
The constants $K,L$ below are fixed and sufficiently large.
Define
\begin{equation}\label{kg100c:formula}
 P(A)=\inf_{A_0,\ldots,A_N=A}
 \left[K D_*(A_0)D_{\min}(A_0)+\sum_{j=1}^N
             \operatorname{cost}(A_{j-1},A_j)\right]
\end{equation}
over all finite lists and choices of links, including $N=0$.
We prove $P(A)\ge D_*(A)D_{\min}(A)$. The choice $N=0$ gives the upper
bound, and appending \eqref{kg100c:link} in either direction gives
the Lipschitz bound.

\emph{Exact evolution with jumps.}
Concatenate finitely many exact solutions, allowing jumps of
finite $|w_+\cdot|_2$ norm also at the endpoints. Suppose
$\mathfrak n(F)\le C_0\delta$ at both traces throughout, where
$C_0$ includes the restart constant in \eqref{n:restartbound}
times four. With $A=F(0-)$, $B=F(S+)$, put
$E=\sum_u|w\Delta_u F|_2$. We first prove
\begin{equation}\label{kg100c:path}
 D_*(B)D_{\min}(B)+\int_0^S W(F(r))\,dr
 \le K D_*(A)D_{\min}(A)+L\delta E .
\end{equation}

Suppose $E\le\delta$. By \eqref{new:two}, \eqref{kg16-weight}
and the velocity margin,
\[
 \sum_u(|\Delta_u a|_1+|\Delta_u d|_1)\le CE,\qquad
 D_*\ \text{in \eqref{new:size}}\ \le D_*(A)+CE .
\]
In particular, $|\Delta_u d|_1\le C|w\Delta_u F|_2$ by
$\Delta_u d=\xi_1\partial_y\Delta_u F-Q(F(u+)+F(u-),\Delta_u F)$.
There is a common reference in \eqref{new:class}. Indeed,
\eqref{n:drift} gives finite $X_2$ at weight $w_+$ on each
piece relative to its initial Maxwellian. At junctions the
moment differences have finite $|\cdot|_2$ by \eqref{kg42:initial}
and the jump assumption. By \eqref{new:chain} and the Gaussian
margin the corresponding Maxwellian differences are summable
in $H^2(I_i;\mathcal V)$ with weight $w_+$. Here $R=0$ between jumps.

The instantaneous bounds in \eqref{kg42:initial}--\eqref{new:geninput}
give the terms of \eqref{new:stop} except for $X_1(wa)$.
On each unit strip $J$ with left endpoint $b$, \eqref{local:loss}
and superposition as in \eqref{n:short} give
\[
 X_1(wa;J)\le C\left(|wa(b-)|_1+E+
       \int_J|w(2Q(F,a)+\nu a)|_1\,dr\right)\le C\delta .
\]
Here $\nu$ was added on both sides of the equation for $wa$,
and $\nu w/w_+$ is bounded. Apply the last bound of
\eqref{kg16-weight} with $w_+$, using
$\sup_i\|w_+ F\|_{H^2(I_i;\HH)}\le C$ and $|w_+ a|_1\le C\delta$.
Thus Theorem~\ref{new:intrinsic} applies with constants
independent of the number of pieces.

Rotate $(a,d)$ by a fixed rotation to $(f,g)$ with
$|f(0-)|_1=D_{\min}(A)$. Both columns solve the homogeneous linearized
equation between jumps. By \eqref{new:inject},
\[
 \sup_r |f(r)|_1\le C(D_{\min}(A)+E),\qquad
 \sup_r (|f(r)|_1+|g(r)|_1)\le C(D_*(A)+E).
\]
On the suffix starting at $u\in[0,\min(h,S))$ outside the jump set,
the input costs are bounded by the same respective right sides
up to constants. The shifted strips cost at most twice the original bound,
with both endpoint traces retained. Apply \eqref{kg28:pair} on this suffix.
The alternating tensor is unchanged by the rotation, so
\[
 \sum_{k\ge0:\,u+kh\le S} W(F(u+kh))
 \le C(D_{\min}(A)+E)(D_*(A)+E).
\]
Integration in $u$ counts the interval once. The same product
bounds $D_*(B)D_{\min}(B)$ since $D_{\min}(B)\le |f(S+)|_1$. Thus
\[
 (D_{\min}(A)+E)(D_*(A)+E)\le D_*(A)D_{\min}(A)+C\delta E ,
\]
proving \eqref{kg100c:path} for $E\le\delta$.
For $E>\delta$, cut at the first jump that would bring
the running sum above $\delta$, omit that jump and
repeat from its right trace. Each retained piece has
cost at most $\delta$. Except for the last piece,
the cost of each piece together with the omitted jump
immediately following it exceeds $\delta$. Since these
groups carry disjoint parts of the total cost, the
number of pieces is at most $1+E/\delta$. The
$C\delta^2$ bound per piece therefore gives
\[
C\delta^2(1+E/\delta)\le 2C\delta E,
\]
which yields \eqref{kg100c:path} after
increasing $L$. For a piece of length zero use
$D_*(B)\le D_*(A)+CE$ and $D_{\min}(B)\le D_{\min}(A)+CE$.

\emph{From lists to exact pieces.}
For the segment in \eqref{kg100c:chord}, uniformly in $\theta$,
\begin{equation}\label{kg100c:tangent}
 |w(\mathsf S_r A_\theta-A_\theta+r d(A_\theta))|_2=o(r)
 \quad(r\downarrow0).
\end{equation}
To see this, $\mathsf S_r A_\theta-A_\theta\to0$ in
$|w_+\cdot|_2$ by \eqref{new:genclass} and domination of the
cell sums on a finite strip. The convergence is uniform by
\eqref{new:genstab} and compactness of the segment in this affine
space. Put $w'=w^{5/4}$. The collision term is continuous into
$|w'\cdot|_2$ by \eqref{kg16-weight}, the product rule and
$Q(H,H)=Q(H-M_{\M H},H+M_{\M H})$.
Free transport $T_r g(y,\xi)=g(y-r\xi_1,\xi)$ satisfies
\[
 \sup_{0\le r\le1}|wT_rg|_2\le C|w'g|_2,\qquad
 |w(T_rg-g)|_2\longrightarrow0 .
\]
Indeed, a displacement from cell $j$ to cell $i$ costs
$Ce^{-c(|i-j|-1)_+^2}$ from $w/w'$. Sum this kernel and use
translation continuity on bounded velocity sets. Now use
$T_rA_\theta-A_\theta=-\int_0^rT_v(\xi_1\partial_y A_\theta)\,dv$
and Duhamel's formula. Both limiting integrands range over
compact sets in $|w'\cdot|_2$, proving \eqref{kg100c:tangent}.

Divide the segment into $k$ equal parts. From $A_{j/k}$ run the
exact solution for $\tau/k$, then jump to $A_{(j+1)/k}$.
The restart bound gives the required $C_0\delta$ ball.
The jump has finite $|w_+\cdot|_2$ norm by the affine continuity
just proved.
By \eqref{kg100c:tangent} the jump cost in $E$ is
\[
 k^{-1}|w(B-A+\tau d(A_{j/k}))|_2+o(k^{-1}).
\]
The time integral of $W$ tends to $\tau\int_0^1W(A_\theta)\,d\theta$
by continuity of the two columns in $|\cdot|_1$.
Realize \eqref{kg100c:link} by a jump. Consecutive jumps at
one time can be merged by the triangle inequality.
Apply \eqref{kg100c:path} once to the entire list and pass to
the limit. In particular, every closed list has nonnegative cost; this also follows by repeating
the list. This proves the lower bound in \eqref{kg100c:formula}.

\emph{From lists to the flow.}
Suppose $\mathfrak n(F)<3\delta$ on $[s,t]$. Smooth only
in space, $F_b=\phi_b*F$. Uniformly on this interval,
\begin{equation}\label{kg100c:smooth}
 |w_+(F_b-F)|_2+|w(\partial_r F_b+d(F_b))|_2\longrightarrow0 .
\end{equation}
For the first term use \eqref{n:drift} and continuity of translations
on the summable cell space. For the stationary reference $M_{\M F(s)}$
the zeroth order difference is bounded by $Cb|w_+\partial_yM_{\M F(s)}|_0$,
and the differentiated terms converge by translation continuity.
For the second term the transport cancels, leaving
$\phi_b*Q(F,F)-Q(F_b,F_b)$. Use the collision continuity above.
Thus the smoothed path stays in the construction ball for small $b$ by \eqref{new:chain}.

For fixed $b$, $F_b$ has continuous increments of class $C^1$ in
$|w\cdot|_2$ by the convolved equation, and
$w_+\partial_y F_b$ is continuous in $|\cdot|_2$.
Join consecutive samples by \eqref{kg100c:chord}, with $\tau$
the time increment. The affine interpolants converge uniformly
in $|w_+\cdot|_2$ differences and in $|w_+\partial_y\cdot|_2$.
Their slopes converge
in $|w\cdot|_2$ to $\partial_rF_b$. Hence, by appending the links
in \eqref{kg100c:formula},
\[
 P(F_b(t))-P(F_b(s))\le
 \int_s^t\big[L\delta |w(\partial_rF_b+d(F_b))|_2-W(F_b)\big]\,dr .
\]
Use \eqref{kg100c:link} at the endpoints and let $b\downarrow0$
in \eqref{kg100c:smooth}.

Finally, set
\begin{equation}\label{kg100c:shift}
 \Phi_\delta(A)=\sup_{z\in\R}P(A(\cdot+z)).
\end{equation}
Translation changes the cell norms by at most a factor two,
and $W$ by bounded factors in both directions, by subdividing
at the translated cell boundaries in each slot. This gives
\eqref{kg100c:size} and \eqref{kg100c:lip}. By \eqref{n:restartbound}
a sufficiently small initial ball keeps all translated trajectories
with $\mathfrak n(F(r,\cdot+z))<3\delta$ and $\mathfrak n(F(r))<\delta$.
Use $W(F(r,\cdot+z))\ge c W(F(r))$ before taking the supremum
in $z$ to get \eqref{kg100c:drop}. The potential
is continuous in time by \eqref{kg100c:lip} and \eqref{n:drift}.
All weights in $W$ are positive. Thus $W(A)=0$ exactly when
$a,d$ are linearly dependent in $L^2_y\HH$. If $a=0$, the spatial
constant is Maxwellian by \eqref{new:generaldata}. Otherwise
$d=\sigma a$ for a constant $\sigma$, and $A(y-\sigma t)$ solves
the equation. Uniqueness and continuity of $W(F(t))$ conclude
the proof.
\end{proof}

\emph{Evaluation on a fixed set of profiles.}
In each class of finite $|w_+\cdot|_2$ differences choose a
countable dense set in the construction ball, including a set
dense among the regular endpoints of \eqref{kg100c:chord} in
the additional norm $|w_+\partial_y\cdot|_2$. Both spaces are separable, since their norms are cell sums of separable norms. For a finite subset $E$ define
$p_E(B)$ by \eqref{kg100c:formula} with all vertices in $E$.
For ordered endpoints take the infimum over the allowed link
costs. There are no negative cycles, so at most $\# E-1$ links
are needed. Along any increasing finite exhaustion $E_n$,
\begin{equation}\label{kg100c:static}
 P(A)=\lim_{n\to\infty}\min_{B\in E_n}
             \{p_{E_n}(B)+L\delta\,|w(A-B)|_2\}.
\end{equation}
Appending a jump gives one inequality. For the other, approximate
a fixed finite list vertex by vertex, keeping its durations.
Regular segments remain admissible by compactness and openness,
and their costs converge by \eqref{kg16-weight}. The last jump
to $A$ costs $o(1)$. Thus the numbers $p_E(B)$ do not depend on the state at which $\Phi_\delta$ is
evaluated within the class.
All translates belong to this class by \eqref{kg42:initial}.
Integer translations preserve the costs and the ball. By translation
continuity and \eqref{kg100c:link}, it suffices in \eqref{kg100c:shift}
to take rational $z\in[0,1]$.

\emph{A separation criterion for instantaneous moment currents.}
For the left eigenvectors of $\DF$, put $b_i=l_i\M a$ and $j_i=l_i\M d$.
For $i\ne j$ and $\lambda>0$ let
\[
 E_{ij}=\{(y,z):|j_i(y)b_j(z)-b_i(y)j_j(z)|
                         \ge\lambda |b_i(y)b_j(z)|\}.
\]
Writing $b^\pm=(|b|\pm b)/2$, we have for $\sigma,\tau\in\{+,-\}$,
\[
 \lambda\iint_{E_{ij}} e^{-\vartheta_*|y-z|}
       b_i^\sigma(y)b_j^\tau(z)\,dy\,dz\le C W(A).
\]
Apply $l_i\M\otimes l_j\M$ to the alternating tensor and sum
by cells. This criterion concerns instantaneous moment currents.
Theorem~\ref{kg100b:pot} treats the projected waves without this
separation condition.

\medskip
\noindent\emph{Remark (Insufficiency of macroscopic moments).}
The moments alone cannot determine a nonnegative potential
satisfying \eqref{kg100c:drop} and vanishing at equilibrium.
Take $A=\mu+\eta\chi(y)\psi(\xi)$ with $\chi,\psi$ smooth
and compactly supported, $\chi(0)=0$, $\chi'(0)=1$,
$\psi\ne0$ transversely even and $\M\psi=0$.
For small nonzero $\eta$ this trace is positive and $\M A=\bar U$.
At $y=0$, $a=\eta\psi$ and $d=\eta\xi_1\psi$ are independent.
Hence $W(A)>0$, contradicting \eqref{kg100c:drop} at small times.

Write $\rho,m$ for the density and momentum of $A$.
With primes denoting spatial derivatives, set
\begin{equation}\label{kg100f:fields}
\begin{aligned}
 C_A(x,y)&=m'(x)\rho'(y)-\rho'(x)m'(y),\\
 J_A&=\rho'\,\partial_y\int_{\R^3}\xi_1^2 A\,d\xi-(m')^2 .
\end{aligned}
\end{equation}

\begin{corollary}[Ordered interactions]\label{kg100f:ordered}
Under the hypotheses of Theorem~\ref{kg100c:main}, a single
nonnegative correction $R_\delta(A)$ gives two translation
invariant potentials
\begin{equation}\label{kg100f:pot}
 \mathcal Q^\sigma_\delta(A)
 =\iint_{x<y}[\sigma C_A(x,y)]_+\,dx\,dy+R_\delta(A)
 \asymp\Phi_\delta(A),\qquad \sigma=\pm1 .
\end{equation}
For $0\le s\le t$,
\begin{equation}\label{kg100f:loss}
 \mathcal Q^\sigma_\delta(F(t))
 +\int_s^t\left(cW(F(r))+2\int_\R[\sigma J_{F(r)}]_+\,dy\right)dr
 \le\mathcal Q^\sigma_\delta(F(s)).
\end{equation}
\end{corollary}

\begin{proof}
Write $q=\int\xi_1^2F\,d\xi$. By \eqref{eq-current-sign},
$\partial_s\rho=-m'$ and $\partial_s m=-q'$.
The three spatial derivatives $\rho',m',q'$ are continuous in
$W^{1,1}(\R)$ on finite time intervals by \eqref{new:genclass}
and \eqref{n:drift}. Integration by parts therefore gives
\begin{equation}\label{kg100f:balance}
 \frac{d}{ds}\iint_{x<y}C_F\,dx\,dy
 =-\iint_{\R^2}\operatorname{sgn}(y-x)
 \big(q''(x)\rho'(y)+m'(x)m''(y)\big)\,dx\,dy
 =-2\int_\R J_F\,dy .
\end{equation}
Since $\M Q(A,A)=0$, the mass of $a(x)\otimes d(y)-d(x)\otimes a(y)$
is $-C_A(x,y)$. At one point, contraction of $a\wedge d$ against
$1\otimes(\xi_1-\bar u)$ gives $J_A$. Rotating as in
\eqref{kg100c:gram} and using symmetry of $|C_A|$ gives
\[
 \iint_{x<y}|C_A|\,dx\,dy\le\bar\rho D_*(A)D_{\min}(A),\qquad
 \int_\R|J_A|\,dy\le\bar\rho\sqrt{\bar\theta}\,W(A).
\]
By \eqref{kg100c:size} we may fix $K$ independently of $\delta$ so that
\[
 K\Phi_\delta(A)\ge\iint_{x<y}|C_A|\,dx\,dy,\qquad
 Kc\ge1+\bar\rho\sqrt{\bar\theta},
\]
where $c$ is the constant in \eqref{kg100c:drop}. Set
\[
 R_\delta(A)=K\Phi_\delta(A)-\tfrac12\iint_{x<y}|C_A|\,dx\,dy,\qquad
 \mathcal Q^\sigma_\delta(A)
 =K\Phi_\delta(A)+\tfrac{\sigma}{2}\iint_{x<y}C_A\,dx\,dy .
\]
Thus $\tfrac12 K\Phi_\delta\le\mathcal Q^\sigma_\delta\le
\tfrac32 K\Phi_\delta$. Combining \eqref{kg100c:drop} and
\eqref{kg100f:balance} gives \eqref{kg100f:loss} since
$|J|+\sigma J=2[\sigma J]_+$.
\end{proof}

\emph{The sign of the interaction.}
Equation \eqref{kg100f:balance} is the interaction identity for
two conservation laws in Section~2 of \cite{GP}, applied to the spatial
derivatives of mass and momentum. Up to normalization, its
left-hand functional is the continuous-velocity form of Bony's
functional \cite{Bony,Cercignani} evaluated on a signed density.
Indeed, by exchange of particles,
\[
 \iint_{x<y} C_F\,dx\,dy
 =\tfrac12\int_{\R^2\times\R^6}\operatorname{sgn}(y-x)
  (\xi_1-\zeta_1)\,\partial_x F(x,\xi)\,\partial_y F(y,\zeta)
  \,dx\,dy\,d\xi\,d\zeta .
\]
For the undifferentiated moments of $F\ge0$,
$\rho\int\xi_1^2 F\,d\xi-m^2\ge0$ by Cauchy--Schwarz.
The matrix with rows $(\rho,m)$ and $(m,q)$ is positive
semidefinite and divergence free in space-time. For the relation
of Bony's functional to compensated integrability see Serre
\cite{SerreTensor}.
For large-data estimates based on particle interactions see
Biryuk, Craig and Panferov \cite{BCPkin} and Wynter \cite{Wynter}
for kernels with a relative velocity cutoff, and Section~3 of Zhu
\cite{Zhu} for hard spheres.
For isentropic flow the corresponding inviscid determinant
is the product of density and pressure. It supplies the positive
term in the local integrability estimate of Chen and Perepelitsa
\cite{CP}, where the viscous stress and cutoff terms are estimated
separately. Here
\[
 2J_F=\iint_{\R^3\times\R^3}(\xi_1-\zeta_1)^2
           F_y(y,\xi)F_y(y,\zeta)\,d\xi\,d\zeta .
\]
Even for a local Maxwellian the sign is undetermined,
since $J_{M_U}=\rho'\pi'-\rho^2(u')^2$, with $\pi=\rho\theta$.
The estimate for both signs in \eqref{kg100f:loss} uses the
control of $|J_F|$ by the antisymmetric product.

\section{Microscopic data of small variation}\label{n:layersec}
Let $U^{\rm in}=\phi_l*u$, where $u(y)=U_0(\eps y)$ and $l=\ell/\eps\ge\ell_0$.
For the trace $M_{U^{\rm in}}+k$ with $\M k=0$, put
\begin{equation}\label{n:trace}
 \beta\in\{3\varrho/2,2\varrho\},\qquad g_*=\sup_y\|e^{\beta|\xi|^2}k(y)\|_\HH,\qquad
 W_* = |e^{\beta|\xi|^2}k_y|_2 .
\end{equation}
Assume $D_0(U_0)+g_*+W_*$ small and use the continuous representative of $k$.
No $L^1_y$ bound on $k$ is required.

\subsection{The layer at a fixed position}
\begin{lemma}\label{n:layer}
At each $y$ the problem $K_s=2Q(M_{U^{\rm in}},K)+Q(K,K)$, $K(0)=k$, has a unique
microscopic solution with
$e^{\beta|\xi|^2}K\in C_s\HH\cap L^2_{s,\mathrm{loc}}\mathcal V$ on $[0,\infty)$.
The pointwise solution $K(U,k)$ for $K_s=2Q(M_U,K)+Q(K,K)$
is defined for any state $U$ in the small ball and any small
microscopic $k\in\HH_\beta$ in the transversely even class, with no
spatial regularity assumption. For two such pairs,
\begin{equation}\label{kg80:two}
 \|K(U,k)(s)-K(V,h)(s)\|_{\HH_\beta}
 \le Ce^{-cs}\big(\|k-h\|_{\HH_\beta}+\|h\|_{\HH_\beta}|U-V|\big).
\end{equation}
The map is continuous, hence gives measurable layers for measurable data.
For $J_n=[n,n+1]$, $n\ge0$,
\begin{align}
 \|e^{\beta|\xi|^2}K(s,y)\|_\HH&\le Ce^{-cs}\|e^{\beta|\xi|^2}k(y)\|_\HH,\notag\\
 X_2(e^{\beta|\xi|^2}K_y;J_n)&\le Ce^{-cn}(W_*+g_*\TV_x(U_0)),\notag\\
 \sup_i X_{2,i}(e^{\beta|\xi|^2}K;J_n)&\le Ce^{-cn}(g_*+W_*).
 \label{n:Kder}
\end{align}
\end{lemma}
\begin{proof}
For $U$ in the state ball write $L_U=2Q(M_U,\cdot)$. For
$w=e^{\beta|\xi|^2}z\in\mathcal V$ with $\M z=0$, \eqref{form-spaces} gives
$\mathbf P w=\DM\M((1-e^{-\beta|\xi|^2})w)$, whence
$\|\mathbf P w\|_{\mathcal V}\le C\varrho\|w\|_\HH$
by \eqref{kg152:moment-tilt}.
By \eqref{kg42:tilt}, \eqref{kg16-weight} and the Gaussian margin,
\[
 \|e^{\beta|\xi|^2}L_{U^{\rm in}}z-L_{\bar U}w\|_{\mathcal V'}
 \le C(\varrho+\|e^{\beta|\xi|^2}(M_{U^{\rm in}}-\mu)\|_{\mathcal V})\|w\|_{\mathcal V}
 \le C(\varrho+|U^{\rm in}-\bar U|)\|w\|_{\mathcal V}.
\]
Thus \eqref{est-gap} and
$\|(\mathbf I-\mathbf P)w\|_{\mathcal V}\ge(1-C\varrho)\|w\|_{\mathcal V}$
give, for some $c_0'>0$,
\begin{equation}\label{n:layergap}
 -\langle e^{\beta|\xi|^2}L_{U^{\rm in}}z,w\rangle
 \ge \big(c_0'-C(\varrho+|U^{\rm in}-\bar U|)\big)\|w\|_{\mathcal V}^2 .
\end{equation}

Put $N(z)=\|e^{cs}e^{\beta|\xi|^2}z\|_{C_b\HH\cap L^2_s\mathcal V}$.
For small fixed $c>0$ and microscopic data,
\[
 z_s=L_{\bar U}z+\varphi\quad\Longrightarrow\quad
 N(z)\le C\big(\|e^{\beta|\xi|^2}z(0)\|_\HH+\|e^{cs}e^{\beta|\xi|^2}\varphi\|_{L^2_s\mathcal V'}\big).
\]
Indeed, solve for $e^{cs}w$ by the bounded coercive form of
\[
 -e^{\beta|\xi|^2}L_{\bar U}e^{-\beta|\xi|^2}-c\quad\text{on}\quad
 \mathcal V\cap(e^{-\beta|\xi|^2}\operatorname{ran}\mathbf P)^{\perp_\HH}.
\]
The equation holds also against $e^{-\beta|\xi|^2}\operatorname{ran}\mathbf P\subset\mathcal V$
since $\M z=\M\varphi=\M L_{\bar U}z=0$.

With trace $k$ and source $2Q(M_{U^{\rm in}}-\mu,v)+Q(v,v)$, the solution
depends smoothly on $(U^{\rm in},k,v)$ in the energy norm. Indeed, the source
is microscopic and has weighted norm at most $C(|U^{\rm in}-\bar U|+N(v))N(v)$
by \eqref{kg16-weight}. Smoothness follows by bilinearity and the
Gaussian margin. The derivative in $v$ vanishes at $(\bar U,0,0)$,
so the implicit function theorem gives a fixed point $K=K(U^{\rm in},k)$ depending smoothly on $(U^{\rm in},k)$.
For any other solution $K+z$ with the same trace,
\[
 N(z)\le C\big(|U^{\rm in}-\bar U|+2N(K)+N(z)\big)N(z)
\]
with all norms restricted to $[0,T]$. The left side vanishes at $T=0$ and hence for all $T$ by continuity and the smallness of $N(K)$.

Since $K(U,0)=0$, integrating $D_kD_U^mK$ along the segment from $0$ to $k$ gives
$N(D_U^mK(U,k))\le C\|e^{\beta|\xi|^2}k\|_\HH$ for $0\le m\le3$.
The derivative $D_kK$ is bounded in the same norm on a sufficiently
small ball, by the smooth dependence at $(\bar U,0)$.
Vary $k$ to $h$ at fixed $U$, then $U$ to $V$ at fixed $h$.
Since $N$ bounds the time supremum with weight $e^{cs}$, this gives
\eqref{kg80:two}. The construction to this point is independent of $y$.
By \eqref{est-envelope}--\eqref{est_W},
$\sum_i\|U^{\rm in}_y\|_{H^2(I_i)}\le C_{\ell_0}\TV_x(U_0)$.
This and $W_*$ bound the first two derivatives of $U^{\rm in}$ and $k$.
The Sobolev chain rule on the line gives, for $1\le j\le3$,
\[
 N(\partial_y^j K)\le C\sum_{m=1}^j
 \big(\|e^{\beta|\xi|^2}\partial_y^m k\|_\HH+g_*|\partial_y^m U^{\rm in}|\big).
\]
In each term containing derivatives of $k$, keep a factor of highest order in $L^2$
and put the others in $L^\infty$.
In the other terms use the bound for $D_U^mK$.
Taking $L^2(I_i)$ outside $N$ controls both time norms in \eqref{kg16-X}
and gives continuous traces of $e^{\beta|\xi|^2}K$ in $H^3(I_i;\HH)$ by dominated convergence.
Summing over cells for $j\ge1$ and restricting to $J_n$ proves \eqref{n:Kder}.
\end{proof}

\subsection{Comparison on the line}
\begin{proposition}\label{n:large}
For either weight in \eqref{n:trace}, \eqref{local:problem} has a global solution $F_k$ with trace $M_{U^{\rm in}}+k$.
For $F(s)=\mathsf S_s M_{U^{\rm in}}$ and $Z=F_k-K-F$,
\begin{equation}\label{n:largeest}
 e^{3\varrho|\xi|^2/2} Z\in C([0,\infty);H^2_y\HH),\qquad
 X_2(e^{3\varrho|\xi|^2/2} Z)\le C(W_*+g_*\TV_x(U_0)).
\end{equation}
The solution is unique among distributional solutions $\widetilde F$ with
$\|e^{3\varrho|\xi|^2/2}(\widetilde F-\mu)\|_{L^\infty_{s,y}\HH}$ sufficiently small.
If $M_{U^{\rm in}}+k\ge0$, then $F_k\ge0$.
\end{proposition}
\begin{proof}
Since $\beta\ge3\varrho/2$, \eqref{n:Kder} also bounds $K$ and $K_y$
with weight $e^{3\varrho|\xi|^2/2}$. Subtracting the equation for $K$ gives
\begin{equation}\label{n:layerid}
 \mathsf R(F+Z)=L_F Z-Q(Z,Z)=2Q(F-M_{U^{\rm in}}+Z,K)-\xi_1K_y=:G(Z),\qquad Z(0)=0 .
\end{equation}
Since $\|\xi_1 f\|_{\mathcal V'}\le C\|f\|_{\mathcal V}$,
\eqref{local:product} at order two gives on $J_n=[n,n+1]$
\begin{align}
 Y_2(e^{3\varrho|\xi|^2/2} G(v);J_n)
 &\le C X_2(e^{3\varrho|\xi|^2/2} K_y;J_n)\notag\\
 &\quad+C\sup_i X_{2,i}(e^{3\varrho|\xi|^2/2} K;J_n)\,
 X_2(e^{3\varrho|\xi|^2/2}(F-M_{U^{\rm in}}+v);J_n)\notag\\
 &\le Ce^{-cn}\big[W_*+g_*\TV_x(U_0)+(g_*+W_*)X_2(e^{3\varrho|\xi|^2/2} v;J_n)\big].
 \label{n:force}
\end{align}
Here \eqref{n:drift} and \eqref{prepared:cost} give
$X_2(e^{3\varrho|\xi|^2/2}(F-M_{U^{\rm in}});J_n)\le C(1+n)\TV_x(U_0)$.
Decrease the exponent in \eqref{n:Kder} to absorb $1+n$.

Suppose $Z$ is constructed through $n$ with
$X_2(e^{3\varrho|\xi|^2/2} Z;J_j)\le r$ for $j<n$.
By \eqref{n:restartbound}, $F(n+s)=\mathsf S_s F(n)$ and
$\mathfrak n(F(n))\le CD_0(U_0)$. On $J_n$ solve
\[
 L_F(\mathcal T v)=Q(v,v)+G(v),\qquad (\mathcal T v)(n)=Z(n).
\]
Use the norm $\|v\|=X_2(e^{3\varrho|\xi|^2/2} v;J_n)$ with $e^{3\varrho|\xi|^2/2} v\in C(J_n;H^2_y\HH)$.
Apply \eqref{new:inversebound} to the restarted $F$ as in \eqref{kg42:diff}.
By \eqref{n:force} and $G(v)-G(u)=2Q(v-u,K)$,
\[
 \|\mathcal T(0)\|\le C_0\big(|e^{3\varrho|\xi|^2/2} Z(n)|_2+W_*+g_*\TV_x(U_0)\big),
 \qquad \operatorname{Lip}_{\|v\|\le r}\mathcal T\le C(2r+g_*+W_*).
\]
For $r$ small and then the data small,
\[
 |e^{3\varrho|\xi|^2/2} Z(n)|_2\le r/(4C_0)
 \ \Longrightarrow\ \|\mathcal T(0)\|\le r/2,\quad
 \operatorname{Lip}_{\|v\|\le r}\mathcal T\le1/2 .
\]
The fixed point solves \eqref{n:layerid} on $J_n$ with the prescribed trace.

Thus $X_2(e^{3\varrho|\xi|^2/2} Z)\le r$ on $[0,n+1]$ and, by
\eqref{new:chain} and \eqref{n:restartbound},
\[
 \sup_s\mathfrak n(F(s)+Z(s))
 \le C\big(D_0(U_0)+\sup_s|e^{3\varrho|\xi|^2/2} Z(s)|_2\big)\le C(D_0(U_0)+r).
\]
Require $C(D_0(U_0)+r)\le\delta_1$.
Apply Proposition~\ref{n:telescope} to $F+Z$ with $R_1=0$, $R_2=G(Z)$.
By \eqref{n:teles} and \eqref{n:force},
\[
\begin{aligned}
 |e^{3\varrho|\xi|^2/2} Z(n+1)|_2&\le X_2(e^{3\varrho|\xi|^2/2} Z)
 \le C\sum_{j=0}^nY_2(e^{3\varrho|\xi|^2/2} G(Z);J_j)\\
 &\le C'\big(W_*+g_*\TV_x(U_0)+(g_*+W_*)X_2(e^{3\varrho|\xi|^2/2} Z)\big).
\end{aligned}
\]
For $C'(g_*+W_*)\le1/2$ and $2C'(W_*+g_*\TV_x(U_0))\le r/(4C_0)$
this closes the induction from $Z(0)=0$ and proves \eqref{n:largeest}.

By \eqref{new:genclass}, \eqref{n:Kder} and \eqref{n:largeest},
$\|e^{3\varrho|\xi|^2/2}(F_k-\mu)\|_{L^\infty_{s,y}\HH}\le\eta$ with $\eta$ small.
Put $w=e^{-\beta\langle y\rangle}$, $\beta>0$.
For any solution $\widetilde F$ in this ball, \eqref{kg16-weight} and $\nu\le C_\varrho e^{3\varrho|\xi|^2/2}$ give
$w\nu\widetilde F,wQ(\widetilde F,\widetilde F)\in L^\infty_s L^2_y\HH$.
Hence $(\partial_s+\xi_1\partial_y)(w\widetilde F)\in L^\infty_s L^2_y\HH$.
The same holds for $wF_k$. Along characteristics these functions
have continuous $L^2_y\HH$ representatives with the prescribed
incoming values; the weighted amplitude also gives $L^2_{s,y}\mathcal V$
on finite strips. The equation for their difference, with
$A=(F_k+\widetilde F)/2$, gives
\[
 L_A(w(F_k-\widetilde F))=-\beta\xi_1 y\langle y\rangle^{-1}w(F_k-\widetilde F).
\]
Apply Lemma~\ref{kg152:finite-energy} with
$b=-\beta\xi_1 y/\langle y\rangle$ and $G=0$.
Here $\|A-\mu\|_{L^\infty_{s,y}\mathcal V}\le C_\varrho\eta$
by the weighted amplitude bound. For equal traces, small
$\beta,\eta$ give uniqueness by Gronwall's inequality.

For positivity put $z=(F_k)_-$. Along characteristics,
\[
 (\partial_s+\xi_1\partial_y+\nu_{F_k})z\le 2Q^+((F_k)_+,z).
\]
Multiply by $w^2z/\mu$.
Since $\nu_{F_k}\ge\nu/2$ and $|\xi_1w'|\le C\beta\nu w$,
\eqref{eq:linearization} and \eqref{eq-form-integral} give as in \eqref{new:negative}
\[
 \tfrac12\partial_s\|wz\|_{L^2_y\HH}^2+\tfrac12\|wz\|_{L^2_y\mathcal V}^2
 \le C\|wz\|_{L^2_y\HH}^2+(C\beta+C_\varrho\eta)\|wz\|_{L^2_y\mathcal V}^2 .
\]
Take $C\beta+C_\varrho\eta\le1/4$. For nonnegative data
$z(0)=0$, hence $z=0$.
\end{proof}

\begin{proof}[Proof of the initial layer assertions in Theorem~\ref{n:main}]
For either exponent in \eqref{n:trace} and $k(y)=(\phi_\ell*g_0)(\eps y)$,
\[
 \M k=0,\quad g_*\le g,\quad
 \partial_y^{j+1}k=\phi_l^{(j)}*D_y[g_0(\eps\,\cdot\,)],\qquad 0\le j\le2.
\]
For any finite $\HH$-valued measure $\sigma$,
\[
 \sum_i\|\phi_l^{(j)}*\sigma\|_{L^2(I_i)}
 \le\int\sum_i\|\phi_l^{(j)}(\cdot-z)\|_{L^2(I_i)}\,d|\sigma|(z)
 \le C_j(1+l)l^{-1-j}|\sigma|(\R).
\]
With $\sigma=D_y[e^{\beta|\xi|^2}g_0(\eps\,\cdot\,)]$ this gives
\begin{equation}\label{kg80:micro}
 |e^{\beta|\xi|^2}\partial_y[(\phi_\ell*g_0)(\eps\,\cdot\,)]|_2
 \le C_{\ell_0}W_0 .
\end{equation}
Apply Proposition~\ref{n:large}.
For $s=t/\eps$, $y=x/\eps$,
\[
 K^\eps(s,x)=K(s,y),\quad F_g^\eps(t,x)=F_k(s,y),\quad
 \|e^{3\varrho|\xi|^2/2} Z(s,\cdot/\eps)\|_{L^1_x\HH}\le\eps X_2(e^{3\varrho|\xi|^2/2} Z).
\]
This proves \eqref{n:comparison}. By \eqref{n:Kder},
$\|e^{\beta|\xi|^2}K^\eps(s,x)\|_\HH\le Ce^{-cs}(\phi_\ell*\|e^{\beta|\xi|^2}g_0\|_\HH)(x)$,
which gives \eqref{n:K}.

For any small-BV state $V$ and any $a>0$ the Maxwellian averaging defect
$C_a=\phi_a*M_V-M_{\phi_a*V}$ satisfies
\begin{equation}\label{kg149:avg}
 \begin{aligned}
 \|C_a(x)\|_{\HH_{2\varrho}}&\le C|DV|([x-a,x+a])^2,\\
 \|C_a\|_{L^\infty_x\HH_{2\varrho}}&\le C\TV_x(V)^2,\qquad
 \|C_a\|_{L^1_x\HH_{2\varrho}}\le Ca\TV_x(V)^2,\\
 \|C_a\|_{L^2_x\HH_{2\varrho}}^2&\le Ca\TV_x(V)^4 .
 \end{aligned}
\end{equation}
Indeed, Taylor expansion about $(\phi_a*V)(x)$, in the Gaussian
margin \eqref{I:margin}, cancels the linear term under convolution.
The oscillation on $[x-a,x+a]$ bounds the remaining quadratic term.
Integrating and using $\int |DV|([x-a,x+a])\,dx=2a\TV_x(V)$
gives the $L^1$ bound; multiplying it by the supremum gives the
last bound. These estimates require no lower bound on $a$.

For the averaged trace take $\beta=2\varrho$ and let $k=\phi_l*M_u-M_{U^{\rm in}}$, so $\M k=0$.
Fix $i$, put $U_i=U^{\rm in}(i)$ and set
\[
 v_i=|Du|([i-l,i+1+l]),\qquad \mathfrak m_i(U)=M_U-M_{U_i}-DM_{U_i}(U-U_i).
\]
Since $|u-U_i|\le v_i$ a.e.\ on this interval,
\[
 k=\phi_l*\mathfrak m_i(u)-\mathfrak m_i(U^{\rm in}),\qquad
 \sup_{I_i}|\partial_y^j(U^{\rm in}-U_i)|\le C_j l^{-j}v_i\quad(0\le j\le3).
\]
If $v_i=0$ then $k=0$ on $I_i$. Otherwise the Gaussian margin gives
$\|e^{2\varrho|\xi|^2}D^m\mathfrak m_i(U)\|_\HH\le C v_i^{(2-m)_+}$
for $|U-U_i|\le v_i$, $0\le m\le3$.
For $1\le j\le3$ it follows that
\[
 \sup_{I_i}\|e^{2\varrho|\xi|^2}\partial_y^j\mathfrak m_i(U^{\rm in})\|_\HH
 \le C l^{-j}\sum_{m=1}^j v_i^{(2-m)_++m}\le C l^{-j}v_i^2 .
\]
As $\|\phi_l^{(j)}\|_1=C_j l^{-j}$ and each point belongs to at most
$2+2l$ of the enlarged intervals,
\begin{align}
 \sup_{I_i}\|e^{2\varrho|\xi|^2}\partial_y^j k\|_\HH
 &\le C_j l^{-j}v_i^2\quad(0\le j\le3),&
 \sum_i v_i^2&\le(2+2l)\TV_x(U_0)^2 .
 \label{n:commute}
\end{align}
By \eqref{n:commute} and \eqref{kg149:avg},
\[
 g_*+W_*+l^{-1}\|k\|_{L^1_y\HH_{2\varrho}}
 \le C_{\ell_0}\TV_x(U_0)^2 .
\]
Since $M_{U^{\rm in}}+k=\phi_l*M_u\ge0$, \eqref{n:Kder} and \eqref{n:largeest} give
\[
 \|e^{3\varrho|\xi|^2/2}(F_{\rm av}^\eps(t)-F^\eps(t))\|_{L^1_x\HH}
 \le C\eps\big(e^{-cs}\|e^{2\varrho|\xi|^2}k\|_{L^1_y\HH}+W_*+g_*\TV_x(U_0)\big).
\]
This is \eqref{n:average} since $\eps l=\ell$.
\end{proof}

\subsection{Averaging the initial distribution}
\begin{proof}[Averaged estimates in Subsection~\ref{intro:additional}]
Take $\ell\ge\ell_0\eps$ for the spatial estimates.
Put $g_0=F_0-M_{U_0}$. The following estimates hold for either exponent $\beta$ in \eqref{n:trace},
with $\HH_\beta$ in place of $\HH_{3\varrho/2}$ in \eqref{kg80:data}. Boundedness of $\M$
and \eqref{I:margin} give
\[
 \|U_0-\bar U\|_\infty+g\le C\|F_0-\mu\|_{L^\infty_x\HH_\beta},
 \qquad \TV_x(U_0)+W_0\le C\TV_x(F_0;\HH_\beta)
\]
with $g,W_0$ as in \eqref{n:ass}. In collision coordinates,
\[
 k(y)=(\phi_\ell*g_0)(\eps y)+(\phi_l*M_u-M_{U^{\rm in}})(y),
 \qquad \M k=0,\qquad M_{U^{\rm in}}+k=F_0^\ell(\eps y)\ge0 .
\]
By \eqref{kg80:micro} and \eqref{n:commute},
\begin{equation}\label{kg80:cost}
 g_*\le g+C\TV_x(U_0)^2,\qquad
 W_*\le C\big(W_0+\TV_x(U_0)^2\big).
\end{equation}
Proposition~\ref{n:large} gives $G_\ell^\eps(t,x)=F_k(t/\eps,x/\eps)$ and
$K_\ell(s,x)=K(s,x/\eps)$ in Lemma~\ref{n:layer}.
By \eqref{new:genclass}, \eqref{prepared:cost}, \eqref{n:Kder}
and \eqref{n:largeest}, the unit interval embedding gives
$\|F_k-\mu\|_{L^\infty_{s,y}\HH_{3\varrho/2}}\le C\delta$.
The characteristic identity in Proposition~\ref{n:large} gives \eqref{eq:mild}.

For the homogeneous problem no lower bound on $\ell$ is needed.
For each $\ell\ge0$, $F_0^\ell$ satisfies \eqref{kg80:data}, so
Lemma~\ref{n:layer} applied at a.e.\ $x$ gives \eqref{kg80:decay}.
For $z=(f_\ell)_-$ the chain rule in $\HH$ applies by \eqref{kg16-weight}.
Since $\nu_{f_\ell}\ge\nu/2$ and
$\|(f_\ell)_+-\mu\|_{\mathcal V}\le C\delta$, the gain estimate
in \eqref{new:negative} gives
\[
 \tfrac12\partial_s\|z\|_\HH^2+\tfrac12\|z\|_{\mathcal V}^2
 \le 2\langle Q^+((f_\ell)_+,z),z\rangle
 \le C\|z\|_\HH^2+C\delta\|z\|_{\mathcal V}^2 .
\]
Hence $z=0$ since $F_0^\ell\ge0$.

For the remainder $Z=F_k-F-K$, \eqref{n:largeest} gives
\begin{align}
 \|G_\ell^\eps(t)-F^\eps(t)-K_\ell(t/\eps)\|_{L^1_x\HH_{3\varrho/2}}
 &\le \eps X_2(e^{3\varrho|\xi|^2/2}Z)\notag\\
 &\le C\eps\big(W_0+g\TV_x(U_0)+\TV_x(U_0)^2\big).
 \label{kg80:rem}
\end{align}
By \eqref{n:Kder}, \eqref{n:largeest} and \eqref{est-global-variation}
with exponent strictly larger than $3\varrho/2$,
\[
 \|\partial_y F_k(s)\|_{L^1_y\HH_{3\varrho/2}}
 \le C\big(\TV_x(U_0)+W_*+g_*\TV_x(U_0)\big).
\]
Here and below we use Cauchy--Schwarz on unit cells in \eqref{kg16-X}.
Variation is invariant under dilation, giving \eqref{kg80:bv}.

For the time increment, use $\HH_{3\varrho/2}$ in the norms below,
retaining the input exponent $\beta$ in \eqref{n:trace}. Subtraction gives
\[
 Z_s=-\xi_1(Z_y+K_y)+Q(F_k+F+K,Z)+2Q(F-M_{U^{\rm in}},K).
\]
On $J_n$ we have
\[
 \|F-M_{U^{\rm in}}\|_{L^1_y\HH_{3\varrho/2}}\le C(1+n)\TV_x(U_0),\qquad
 \|K\|_{L^\infty_y\HH_{3\varrho/2}}\le Ce^{-cn}g_*
\]
by \eqref{n:drift}, \eqref{prepared:cost} and \eqref{n:Kder}.
For every trace in Proposition~\ref{n:large}, $F_k,F$ are bounded
in $L^\infty_y\HH_{3\varrho/2}$. Thus \eqref{kg16-weight} gives
\begin{equation}\label{kg100:Ztime}
\begin{aligned}
 \|\nu^{-1}Z_s\|_{L^1_y\HH_{3\varrho/2}}
 &\le C\big(\|Z_y\|_{L^1_y\HH_{3\varrho/2}}+\|K_y\|_{L^1_y\HH_{3\varrho/2}}
          +\|Z\|_{L^1_y\HH_{3\varrho/2}}+(1+n)e^{-cn}g_*\TV_x(U_0)\big)\\
 &\le C(W_*+g_*\TV_x(U_0)).
\end{aligned}
\end{equation}
Since $\nu e^{-3\varrho|\xi|^2/2}\le C$, this also bounds $\|Z_s\|_{L^1_y\HH}$.
Integrate from the continuous traces on finite spatial intervals
and exhaust the line. Since $dx=\eps\,dy$ and $s=t/\eps$,
\eqref{est-time} gives \eqref{kg80:time}. Since $Z(0)=0$, this also
replaces $\eps$ in the last line of \eqref{kg80:rem} by
$\min\{t,\eps\}$ in the unweighted $\HH$ norm.

Apply \eqref{kg80:two} to $(B^\eps(x),k(x/\eps))$ and
$(U_0(x),g_0(x))$. By the BV translation bound
and \eqref{kg149:avg},
\[
 \|k(\cdot/\eps)-g_0\|_{L^1_x\HH_\beta}
 \le \ell W_0+C\ell\TV_x(U_0)^2,\qquad
 \|B^\eps-U_0\|_1\le\ell\TV_x(U_0).
\]
Consequently,
\begin{equation}\label{kg80:layers}
 \|K_\ell(s)-K_0(s)\|_{L^1_x\HH_\beta}
 \le C\ell e^{-cs}\big(W_0+g\TV_x(U_0)+\TV_x(U_0)^2\big).
\end{equation}
\end{proof}

\subsection{Two flights and a spatial average}\label{kg81:flights}
We now prescribe the initial distribution itself. A jump transported
at velocity $\xi_1$ generally has infinite variation as a function
of position with values in $\HH$. We take the scalar variation
at each velocity before integrating in velocity.

For the rest of this section set $w=e^{3\varrho|\xi|^2/2}$.
Write $B_i=(i-1,i+2)$ and, on $J_n=[n,n+1]$, put
\begin{align}
 b_{ni}(f)(\xi)&=\mathop{\rm ess\,sup}_{s\in J_n}
 \left(\|f(s,\cdot,\xi)\|_{L^\infty(B_i)}
      +|D_y f(s,\cdot,\xi)|(B_i)\right),\notag\\
 \|f\|_{\mathcal B_\gamma}
 &=\sup_n e^{\gamma n}\sum_i\|b_{ni}(f)\|_{\HH_{3\varrho/2}},&
 \|f\|_{\mathcal C}&=\sup_{n,i}\|b_{ni}(f)\|_{\HH_{3\varrho/2}}.
 \label{kg81:norms}
\end{align}
Use the same definitions on a finite union of consecutive strips
starting at zero. For a trace omit the time supremum and write $b_i$.
We use measurable functions modulo null sets. The variation is a
supremum over a countable dense family of tests. Both spaces are
complete by local $L^1$ convergence of absolutely summable series
and lower semicontinuity. Overlap counts jumps at cell boundaries.
All estimates of variation under an integral follow by testing
the scalar derivative before integration.
The BV product inequality and the positive majorants in
\eqref{kg16-weight} give
\begin{equation}\label{kg81:product}
 \|\nu^{-1}Q(f,g)\|_{\mathcal B_\gamma}
 \le C\|f\|_{\mathcal C}\|g\|_{\mathcal B_\gamma}.
\end{equation}
Indeed, $b_{ni}(Q(f,g))$ is bounded by the sum of the two collision
integrals $Q^\pm$ on $b_{ni}(f),b_{ni}(g)$, up to a fixed factor.
The collision change of variables preserves null sets in the velocity pair.

Let
\[
 \mathcal U(s)h_0=e^{-s\nu}h_0(y-s\xi_1,\xi),\qquad
 \mathcal T q(s)=\int_0^s \mathcal U(s-r)q(r)\,dr .
\]
For fixed sufficiently small $\gamma>0$,
\begin{equation}\label{kg81:free}
 \|\mathcal U(\cdot)h_0\|_{\mathcal B_\gamma}
 +\|\mathcal T q\|_{\mathcal B_\gamma}
 \le C\left(\sum_i\|b_i(h_0)\|_{\HH_{3\varrho/2}}
              +\|\nu^{-1}q\|_{\mathcal B_\gamma}\right).
\end{equation}
Indeed, $B_i-u\xi_1$ is covered by the $B_j$ with
$|i-j|\le3+u|\xi_1|$. For $s\in J_n$, $s-u\in J_m$ on this cover,
$e^{-u\nu/2}\le Ce^{-c(|i-j|+n-m)}$ by \eqref{eq_null}.
Since $\int_0^\infty \nu e^{-u\nu/2}du=2$, at each $s\in J_n$
the integral representative satisfies
\[
 b_i(\mathcal U(s)h_0+\mathcal T q(s))
 \le C\sum_j e^{-c|i-j|}
 \left(e^{-cn}b_j(h_0)+\sum_{m=0}^n e^{-c(n-m)}b_{mj}(\nu^{-1}q)\right).
\]
Apply this with $q=0$ and with $h_0=0$, taking the essential
supremum before the velocity norm.

\begin{lemma}\label{kg81:split}
There is an operator $P$ with a smooth compactly supported
velocity kernel followed by a smooth compactly supported spatial
convolution, preserving transverse symmetry, such that
\begin{align}
 &\|[I-\mathcal T(K_\mu-P)]^{-1}\|_{\mathcal B_\gamma\to\mathcal B_\gamma}
 \le C,\label{kg81:inverse}\\
 &\sum_i\mathop{\rm ess\,sup}_{s\in J_n}
 \|wPf(s)\|_{H^2(I_i;\mathcal V)}
 \le C e^{-\gamma n}\|f\|_{\mathcal B_\gamma}.
 \label{kg81:smooth}
\end{align}
Here $K_\mu$ is the linear collision operator in \eqref{eq:linearization}.
The inverse is causal and the bounds are independent of the number of strips.
\end{lemma}

\begin{proof}
Given $\eta>0$, choose a smooth compactly supported kernel $A$ with
\[
 \|\nu^{-1}|K_\mu-A|\|_{\HH_{3\varrho/2}\to\HH_{3\varrho/2}}\le\eta,\qquad
 \|\nu^{-1}|A|\|_{\HH_{3\varrho/2}\to\HH_{3\varrho/2}}\le C,
\]
where the absolute value is taken on the kernel. To see this, conjugate by $w/\sqrt\mu$.
By the plane formula in \eqref{est-plane-gain} the conjugated
gain kernel is bounded by $Ce^{-c|\xi-\zeta|^2}/|\xi-\zeta|$.
The other kernel is bounded by $Ce^{-c(|\xi|^2+|\zeta|^2)}$.
After division by $\nu(\xi)$, the part $|\xi|>R$ has norm
$O(R^{-1})$ by Young's inequality. For $|\xi|\le R$ the kernel
is square integrable. Approximate this truncation in $L^2$
by smooth compactly supported kernels, average under simultaneous
transverse reflections and undo the weights. The $L^2$ error
controls the operator norm even after taking absolute values.

Write $J_b f=\phi_b*f$ in $y$ and take $P=J_b A$, $0<b\le1$.
A velocity kernel acts on $b_{ni}$ through its absolute value.
Spatial convolution by $\phi_b$ is bounded on \eqref{kg81:norms} by a fixed enlargement
of the cells. Hence $\nu^{-1}P$ is bounded uniformly in $\eta,b$
on $\mathcal B_\gamma$, and \eqref{kg81:free} gives
\[
 \|\mathcal T(K_\mu-A)\|\le C\eta,\qquad
 \|\mathcal T(I-J_b)A\|\le C .
\]
For the second operator on $\mathcal B_\gamma$ we claim
\begin{equation}\label{kg81:square}
 \|[\mathcal T(I-J_b)A]^2\|
 \le C_A b.
\end{equation}
As in Guo's $L^2$--$L^\infty$ estimate \cite{Guo}, we iterate
Duhamel's formula and change the intermediate velocity into a
spatial displacement (cf.\ pp.~275--276 of Vidav \cite{Vidav}).
Both differences then act on the kernel, with no velocity
derivative on the input. For a related transfer of regularity
see Lemma~6.15 of Liu and Yu \cite{LYGreen}.
Commuting the convolutions and extending $f$ by zero to negative times gives
\[
 [\mathcal T(I-J_b)A]^2 f
 =\mathcal T\left[\int_0^\infty
 (I-J_b)^2 A \mathcal U(\theta) A f(\cdot-\theta)\,d\theta\right].
\]
For $\theta>0$ and fixed $\xi,\zeta$ the spatial kernel of $A \mathcal U(\theta) A$ is
\[
 H(z)=\theta^{-1}\int_{\R^2}
 A(\xi,v)e^{-\theta\nu(v)}A(v,\zeta)\,dv_2\,dv_3,
 \qquad v_1=z/\theta .
\]
It vanishes for $|z|>C_A\theta$. Since $\nu$ is smooth and bounded
below by a positive constant,
\[
 \|H\|_1+\theta^2\|H''\|_1
 \le C_A(1+\theta)^2 e^{-\theta\inf\nu}\le C_A e^{-c\theta},
 \qquad
 \|(I-J_b)^2H\|_1\le\min\{4\|H\|_1,b^2\|H''\|_1\}.
\]
The second bound integrates the mixed difference with steps
$p,q$ against $\phi_b(p)\phi_b(q)$, using $|pq|\le b^2$.
The resulting kernel is supported on $|z|\le C_A\theta+2$.
For each $\theta$, $J_n-\theta$ meets at most two strips in
positive length. Each input cell occurs at most $C_A(1+\theta)$
times in the sum over output cells. Thus, by scalar translation
of the function and its variation measure, and Cauchy--Schwarz
on the compact velocity supports,
\[
 \|(I-J_b)^2 A \mathcal U(\theta) A f(\cdot-\theta)\|_{\mathcal B_\gamma}
 \le C_A(1+\theta)e^{-(c-\gamma)\theta}
 \min\{1,b^2/\theta^2\}\|f\|_{\mathcal B_\gamma}.
\]
Integrate the scalar bounds, use $\gamma<c$ and
$\int_0^\infty\min\{1,b^2/\theta^2\}\,d\theta=2b$, and apply
\eqref{kg81:free} to the outer flight. This proves \eqref{kg81:square}.
Consequently, $\|[\mathcal T(K_\mu-P)]^2\|\le C(\eta+\eta^2)+C_A b$.
Fix $\eta$ first and then $b$ to make this at most $1/2$.
The Neumann series gives \eqref{kg81:inverse}.
Differentiating the fixed spatial kernel proves \eqref{kg81:smooth}.
\end{proof}

For a coefficient $V$ with $\|V\|_{\mathcal C}$ sufficiently small,
solve
\begin{equation}\label{kg81:rough}
 R=\mathcal U(\cdot)h_0+\mathcal T\big((K_\mu-P)R+2Q(V,R)+Q(R,R)\big).
\end{equation}
By \eqref{kg81:product}, \eqref{kg81:free} and \eqref{kg81:inverse},
the map obtained by applying $[I-\mathcal T(K_\mu-P)]^{-1}$ to the free term and the two collision terms has Lipschitz
constant at most $C(\|V\|_{\mathcal C}+r)$ on the radius $r$
ball in $\mathcal B_\gamma$, since
$\|R\|_{\mathcal C}\le\|R\|_{\mathcal B_\gamma}$.
Fix this radius small, and then take the trace norm small.
Contraction gives
\begin{align}
 \|R[V]\|_{\mathcal B_\gamma}
 &\le C_1\sum_i\|b_i(h_0)\|_{\HH_{3\varrho/2}},\notag\\
 \|R[V]-R[\widetilde V]\|_{\mathcal B_\gamma}
 &\le C_1\|R[\widetilde V]\|_{\mathcal B_\gamma}
           \|V-\widetilde V\|_{\mathcal C}.
 \label{kg81:lipschitz}
\end{align}
Restriction to an earlier interval preserves the equation and
decreases the norm. Uniqueness in the ball therefore gives causality. The first estimate holds also for the traces on each strip
by \eqref{kg81:rough} and \eqref{kg81:free}. They are continuous
in $L^2_y\HH$ by the free formula, since the sources belong locally
in time to $L^2_y\HH$ by the Gaussian weight. In particular, $R(s)$ has the stated
cell bounds at every time, including the strip endpoints.

\subsection{The original trace}
\begin{proof}[Proof of Theorem~\ref{kg80:main}\textup{(i)}, \textup{(ii)} and \eqref{kg82:joint}]
Work in collision coordinates. Only in this construction do we average at length one, using the prepared estimates
with $\ell_0=1$. Set
\[
 A_0(y)=F_0(\eps y),\quad h_0=A_0-\phi*A_0,\quad
 U^{\rm in}=\M(\phi*A_0),\quad k=\phi*A_0-M_{U^{\rm in}} .
\]
By \eqref{kg80:cost}, $g_*\le C\delta$ and
$W_*+\TV_x(U_0)\le C\TV_x(F_0;\HH_{3\varrho/2})$. We also have
\begin{equation}\label{kg81:tracecost}
 \sum_i\|b_i(h_0)\|_{\HH_{3\varrho/2}}\le C\TV_x(F_0;\HH_{3\varrho/2}).
\end{equation}
Indeed, write $D_yA_0=p\,d\sigma$ in polar form in $\HH_{3\varrho/2}$.
For almost every velocity the derivative is $p(y,\xi)d\sigma(y)$,
by testing and Fubini. Both the oscillation controlling $h_0$ and
the variation of $h_0$ on $B_i$ are bounded by
$2\int_{i-2}^{i+3}|p(y,\xi)|\,d\sigma(y)$, including the endpoints.
Apply Minkowski's inequality and bounded overlap.

Write $F=\mathsf S_s M_{U^{\rm in}}$ and $L=K_\eps(s,\eps y)$
for the homogeneous layer of the averaged trace, with initial value $k$.
We seek the solution in the form $F+L+Z+R$. Take $R$ from \eqref{kg81:rough}
with this $h_0$ and coefficient $F+L+Z-\mu$, and solve
\begin{equation}\label{kg81:slow}
 L_F Z=Q(Z,Z)+G(Z)+PR,\qquad Z(0)=0,
 \qquad G(Z)=2Q(F-M_{U^{\rm in}}+Z,L)-\xi_1L_y .
\end{equation}
By \eqref{eq:linearization} and $L_s=Q(2M_{U^{\rm in}}+L,L)$,
\[
 \mathsf R(F+L+Z)=PR,\quad
 (\partial_s+\xi_1\partial_y)R=2Q(F+L+Z,R)+Q(R,R)-PR.
\]
Hence the sum solves the equation with trace $\phi*A_0+h_0=A_0$.

\emph{Norm of the coefficient.}
On each $J_n$, for $wv\in C(J_n;H^2_{\rm loc}(dy;\HH))$,
\begin{equation}\label{kg81:embedding}
 \|b_{ni}(v)\|_{\HH_{3\varrho/2}}\le C
 \sum_{|j-i|\le1}\big(X_{2,j}(wv;J_n)+Y_{1,j}(wv_s;J_n)\big).
\end{equation}
When the right side is finite, $wv(\cdot,\cdot,\xi)$ belongs to
$H^1(J_n;H^1(B_i))$ for almost every $\xi$ by Fubini.
Its trace agrees with the given trace by continuity in $L^2$.
By the one-dimensional Sobolev inequality,
\[
 w^2 b_{ni}(v)^2
 \le C\sup_{J_n}\|wv\|_{H^1(B_i)}^2
 \le C\|wv(n)\|_{H^1(B_i)}^2+
 C\int_{J_n}\|wv\|_{H^1(B_i)}\|wv_s\|_{H^1(B_i)}\,ds .
\]
Integrate against $\mu^{-1}d\xi$, pairing $\nu^{1/2}$ with
$\nu^{-1/2}$. This proves \eqref{kg81:embedding}.

For $F-\mu$ the right side of \eqref{kg81:embedding} is $O(\delta)$
uniformly in $i,n$. Indeed, \eqref{est:global-max} with exponent
larger than $3\varrho/2$ controls order zero and \eqref{kg32:exact}
controls the spatial derivatives. Use the equation for $F$,
$|\xi_1|\le C\nu$ and \eqref{local:product} with $F-\mu,F+\mu$
for the time derivative. For $L$ use \eqref{n:Kder} and its equation.

\emph{Continuation.}
With the past fixed through $n$, for a real, transversely even
source $q$ on $J_n$ solve
\[
 L_Fv=q\ \text{on }J_n,\qquad v(n)=Z(n),\qquad v=Z\ \text{on }[0,n].
\]
By \eqref{n:restartbound} and \eqref{new:inversebound}, as in
\eqref{kg42:diff}, $wv$ is continuous in $H^2_y\HH$ and
\[
 X_2(wv;J_n)+Y_1(wv_s;J_n)
 \le C\big(|wZ(n)|_2+Y_2(wq;J_n)\big).
\]
For the time derivative use $v_s=q-\xi_1v_y+2Q(F,v)$
and \eqref{local:product}. The same estimate holds for differences
with zero incoming trace.

Assume $|wZ(n)|_2\le r$ and that on each completed strip
$Y_2(wL_F Z;J_j)\le r$ and $|wZ(j)|_2\le r$.
For $Y_2(wq;J_n)\le r$, \eqref{kg81:embedding} gives
$\|F+L+v-\mu\|_{\mathcal C}\le C(\delta+r)$ through $n+1$.
Take $R_v$ from \eqref{kg81:rough} with this coefficient.
By \eqref{kg81:tracecost}, \eqref{kg81:lipschitz} and \eqref{kg81:smooth},
\begin{align}
 \|R_v\|_{\mathcal B_\gamma}&\le C\TV_x(F_0;\HH_{3\varrho/2}),\notag\\
 Y_2(wPR_v;J_n)&\le Ce^{-\gamma n}\TV_x(F_0;\HH_{3\varrho/2}),\notag\\
 Y_2(wP(R_v-R_{\tilde v});J_n)&\le
 Ce^{-\gamma n}\TV_x(F_0;\HH_{3\varrho/2})Y_2(w(q-\tilde q);J_n).
 \label{kg81:feed}
\end{align}
The past cancels in the last estimate. The source space is
complete since its derivatives are taken on the whole line before
restriction to the cells. On the closed source ball set
\[
 \Phi(q)=Q(v,v)+G(v)+PR_v .
\]
By \eqref{n:force}, $G(v)-G(\tilde v)=2Q(v-\tilde v,L)$,
\eqref{local:product} and \eqref{kg81:feed},
\[
 Y_2(w\Phi(q);J_n)\le C(r^2+\delta),\qquad
 \operatorname{Lip}\Phi\le C(r+\delta)
\]
in the same norm. Fix $r$ small, then $\delta$ small, so the
bounds are at most $r$ and $1/2$, respectively. The fixed point
gives $Z=v$ on $J_n$ and satisfies \eqref{kg81:slow}.
Causality leaves every earlier strip unchanged.

On the extended prefix, $\mathfrak n(F+Z)\le C(\delta+r)$ by
\eqref{new:chain} and \eqref{n:restartbound}.
Choose $r,\delta$ so this is at most $\delta_1$.
The path $F+Z$ is continuous in $H^2_{\rm loc}(dy;\HH)$ and
starts at $F(0)$. Apply Proposition~\ref{n:telescope} with
$R_1=0$, $R_2=G(Z)+PR_Z$ on $[0,n+1]$. By \eqref{n:force} and \eqref{kg81:feed},
\begin{align}
 |wZ(n+1)|_2\le X_2(wZ)
 &\le C\sum_{j=0}^nY_2(w(G(Z)+PR_Z);J_j)\notag\\
 &\le C\big(\TV_x(F_0;\HH_{3\varrho/2})+\delta X_2(wZ)\big).
 \label{kg81:close}
\end{align}
For $C\delta\le1/2$ and $2C\delta\le r$ the endpoint
again satisfies the entrance bound. This proves global existence from $Z(0)=0$.
The rough term enters this comparison only through $PR_Z$.

\emph{Estimates for the sum.}
The integral representative of $R=R_Z$ and the other three terms
give a solution continuous in $L^2_{\rm loc}(dy;\HH)$, uniformly
$O(\delta)$ from $\mu$ in $L^\infty_{s,y}\HH_{3\varrho/2}$.
The characteristic, uniqueness and negative-part arguments of
Proposition~\ref{n:large} require only this bound and the initial
trace. They give a nonnegative mild solution, unique in the stated class.
For $s=t/\eps$ we have
\[
 G^\eps(t,x)= (F+L+Z+R)(s,x/\eps).
\]
The derivative bound proving \eqref{kg80:bv} applies to $F+L+Z$ by
\eqref{kg81:close}. For a map of bounded variation in $\HH_{3\varrho/2}$,
the velocity norm of the scalar variation is at most its variation
in $\HH_{3\varrho/2}$, by the polar argument in \eqref{kg81:tracecost}.
For $R$ sum \eqref{kg81:norms} and use \eqref{kg81:feed}.
This proves \eqref{kg81:bv}. Bounded velocity moments follow by
Cauchy--Schwarz. In particular, the conservation law gives
\[
 \|\M G^\eps(t)-\M G^\eps(u)\|_1
 \le\int_u^t\TV_x(\M(\xi_1G^\eps(r)))\,dr\qquad(0\le u\le t)
\]
by testing against compactly supported functions bounded by one.

Write $F^\eps_\eps[U_0]$ for the prepared solution at length $\eps$.
By \eqref{kg81:close}, \eqref{kg81:feed} and \eqref{kg80:layers},
\begin{equation}\label{kg81:comparison}
 \|G^\eps(t)-K_0(t/\eps)-F^\eps_\eps[U_0](t)\|_{L^1_x\HH_{3\varrho/2}}
 \le C\eps\TV_x(F_0;\HH_{3\varrho/2}).
\end{equation}
Indeed, the first two estimates bound $Z,R$ in $L^1_y\HH_{3\varrho/2}$ and
$dx=\eps\,dy$. The third compares the two layers.

\emph{Joint increments.}
We prove \eqref{kg82:joint} in collision coordinates. The spatial
variation of $F+L+Z-K_0(s,\eps\,\cdot)$ in $\HH_{3\varrho/2}$ and the
$L^1_y\HH_{3\varrho/2}$ norm of its time derivative divided by $\nu$ are bounded by
$C\TV_x(F_0;\HH_{3\varrho/2})$. Indeed, for $K_0$ use
\eqref{kg80:two} for the variation. For the time derivative apply \eqref{est-global-variation} with exponent greater
than $3\varrho/2$ to $F$. For \eqref{kg81:slow} use the first inequality
in \eqref{kg100:Ztime} with $F_k$ replaced by $F+L+Z$ and $K$ by $L$.
Including the source $PR$, we obtain on $J_n$
\[
 \begin{aligned}
 \|\nu^{-1}Z_s\|_{L^1_y\HH_{3\varrho/2}}
 &\le C\big(X_2(wZ)+X_2(wL_y;J_n)
      +(1+n)e^{-cn}g_*\TV_x(U_0)\big)
      +\|\nu^{-1}PR\|_{L^1_y\HH_{3\varrho/2}}\\
 &\le C\TV_x(F_0;\HH_{3\varrho/2})
 \end{aligned}
\]
by \eqref{n:Kder}, \eqref{kg80:cost}, \eqref{kg81:smooth}
and \eqref{kg81:feed}--\eqref{kg81:close}.
For $L-K_0(s,\eps\,\cdot)$ subtract the homogeneous equations.
The full homogeneous distributions differ in $L^1_y\HH_{3\varrho/2}$ by
at most $C\TV_x(F_0;\HH_{3\varrho/2})$ by \eqref{kg80:layers} and
$\|U^{\rm in}-U_0(\eps\,\cdot)\|_1\le\TV_x(U_0)$.
Apply \eqref{kg16-weight}. Since $\nu/w$ is bounded,
the increment of this part costs at most
$C(|\zeta|+\tau)\TV_x(F_0;\HH_{3\varrho/2})/\eps$ in $L^1_y\HH$.

Write $p=\zeta/\eps$, $u=\tau/\eps$, $d=|p|+u$ and
$\lambda=p-u\xi_1$. It remains to bound
$R(s+u,y+p)-R(s,y)$ for $0<d\le1$,
since $\sup_s\|R(s)\|_{L^1_y\HH_{3\varrho/2}}\le C\TV_x(F_0;\HH_{3\varrho/2})$.
Put $q=(\partial_s+\xi_1\partial_y)R$. By \eqref{kg81:rough},
\eqref{kg81:product} and \eqref{kg81:feed},
\[
 \sum_i\left(\|b_i(R(r))\|_{\HH_{3\varrho/2}}
          +\|b_i(\nu^{-1}q(r))\|_{\HH_{3\varrho/2}}\right)
 \le Ce^{-\gamma r}\TV_x(F_0;\HH_{3\varrho/2})
\]
for almost every $r$, with the bound on $R$ valid for every $r$.

For $0\le\theta\le1$, $Y=y-\theta\xi_1$, we use
\begin{equation}\label{kg82:shear}
 \|f(Y)\|_{L^1_y\HH}
 +d^{-1/2}\|f(Y+\lambda)-f(Y)\|_{L^1_y\HH}
 \le C\sum_j\|b_j(\nu^{-1}f)\|_{\HH_{3\varrho/2}}.
\end{equation}
Indeed, for $y\in I_i$ all intermediate points lie in the union
of the $B_j$ with $|j-i|\le 4+2|\xi_1|$. At fixed velocity the
$L^2(I_i)$ norm of the difference is bounded by
\[
 (2|\lambda|)^{1/2}\nu\sum_{|j-i|\le4+2|\xi_1|} b_j(\nu^{-1}f)
\]
by the scalar BV translation bound and the supremum bound.
The undifferenced term costs the same sum times $\nu$.
Use $|\lambda|\le d(1+|\xi_1|)$ and
$(1+|\xi_1|)^{1/2}\nu/w\le Ce^{-c|i-j|}$ on this range,
then sum in $i$.

Integrate along characteristics starting at $\sigma=\max(0,s-1)$.
At $r\in[\sigma,s]$ the two positions are $y-(s-r)\xi_1$
and $y-(s-r)\xi_1+\lambda$. Thus the source integrals on $[\sigma,s]$ differ by at most
$Ce^{-\gamma s}\min(s,1)\sqrt d\,\TV_x(F_0;\HH_{3\varrho/2})$ by
\eqref{kg82:shear}. The remaining integral on $[s,s+u]$ costs
$Cu\TV_x(F_0;\HH_{3\varrho/2})$ by the first term of \eqref{kg82:shear}
and translation invariance in $y$.
For $s\ge1$ apply \eqref{kg82:shear} also to $R(\sigma)$.

For $0\le s<1$ the incoming term is the translate of $h_0=R(0)$.
Write $D_yh_0=\omega\,d|D_yh_0|$ in $\HH_{3\varrho/2}$.
For $|D_yh_0|$-almost every $b$ the difference of translates
restricts $y$ to the interval $E_b(\xi)$ between $b+s\xi_1$
and $b+s\xi_1-\lambda$. Since $|E_b|=|\lambda|$ and
$|y-b|\le(s+d)(1+|\xi_1|)$ there, Cauchy--Schwarz gives
\[
\begin{aligned}
 \int_\R\|\one_{E_b(\xi)}(y)\omega(b,\xi)\|_\HH\,dy
 &\le C\sqrt{s+d}\,
 \left(\int |\lambda|e^{1+|\xi_1|}|\omega(b,\xi)|^2\mu^{-1}d\xi\right)^{1/2}\\
 &\le C\sqrt{d(s+d)} .
\end{aligned}
\]
Here the integrable factor in the squared estimate is
$e^{-|y-b|/(s+d)}$ and $\|\omega(b)\|_{\HH_{3\varrho/2}}=1$.
Apply Minkowski's inequality with $|D_yh_0|$, of mass at most
$2\TV_x(F_0;\HH_{3\varrho/2})$. Thus the increment of $R$ costs at most
\[
 C\big(d+e^{-\gamma s}\sqrt{d\min(s,1)}\big)\TV_x(F_0;\HH_{3\varrho/2}).
\]
Multiplying by $\eps$ proves \eqref{kg82:joint}. In particular,
at the initial time with zero spatial shift,
\begin{equation}\label{kg81:short}
 \|G^\eps(\eps s)-K_0(s)-M_{U_0}\|_{L^1_x\HH}
 \le C\eps s\TV_x(F_0;\HH_{3\varrho/2}).
\end{equation}

\noindent
\textit{Microscopic relaxation.}
Put $G=G^\varepsilon(t)$. Since $\mathcal M K_0=0$,
boundedness of the moment map and \eqref{I:margin} give, for every
state field $B$ in the reference ball,
\[
\|G-K_0(t/\varepsilon)-M_{\mathcal M G}\|_{\mathcal H}
\leq C\|G-K_0(t/\varepsilon)-M_B\|_{\mathcal H}
\]
pointwise in $x$. Taking $B=U_0$ and applying \eqref{kg81:short}
gives the bound
$Ct\operatorname{TV}_x(F_0;\mathcal H_{3\varrho/2})$
in $L^1_x\mathcal H$.
Taking instead $B=\mathcal M F^\varepsilon_\varepsilon[U_0](t)$
and applying \eqref{kg81:comparison} and \eqref{est:relaxation} gives the bound
$C\varepsilon\operatorname{TV}_x(F_0;\mathcal H_{3\varrho/2})$.
Taking the minimum proves \eqref{relaxtion}.

\emph{Velocity weights at the initial time.}
For $0\le\beta<3\varrho/2$ we have, uniformly in $\beta$,
\begin{equation}\label{kg100:short}
 \|G^\eps(\eps s)-K_0(s)-M_{U_0}\|_{L^1_x\HH_\beta}
 \le \frac{C\eps s}{\sqrt{3\varrho/2-\beta}}\TV_x(F_0;\HH_{3\varrho/2}).
\end{equation}
For $F+L+Z-K_0(s,\eps\,\cdot)$ integrate the time derivative
estimate above using $\nu\exp(-(3\varrho/2-\beta)|\xi|^2)\le C/\sqrt{3\varrho/2-\beta}$.

For $N\ge1$ we claim
\[
 \|\one_{|\xi|\le N}(R(s)-h_0)\|_{L^1_y\HH_{3\varrho/2}}
 \le CsN\TV_x(F_0;\HH_{3\varrho/2}).
\]
For $sN\ge1$ use \eqref{kg81:tracecost} and \eqref{kg81:feed}.
Otherwise the incoming difference at $y$ is bounded in $\HH_{3\varrho/2}$
by $|D_yh_0|([y-sN,y+sN])$ by the polar representation above.
Its integral is at most $2sN|D_yh_0|(\R)$. For $0\le r\le s$,
$y\in I_i$ and $|\xi|\le N$, $y-(s-r)\xi_1\in B_i$, so
\[
\begin{aligned}
 \int_0^s\|\one_{|\xi|\le N}q(r,y-(s-r)\xi_1,\xi)\|_{L^1_y\HH_{3\varrho/2}}\,dr
 &\le CN\int_0^s\sum_i\|b_i(\nu^{-1}q(r))\|_{\HH_{3\varrho/2}}\,dr\\
 &\le CsN\TV_x(F_0;\HH_{3\varrho/2}).
\end{aligned}
\]
The claim follows along characteristics. Integrate it by Minkowski's inequality
with $N=\max\{1,u\}$ against
\[
 2(3\varrho/2-\beta)u\exp(-(3\varrho/2-\beta)u^2)\,du\qquad\text{on }u>0.
\]
The integrated cutoff dominates $\exp(-(3\varrho/2-\beta)|\xi|^2)$.
The mean of $N$ is at most $C(3\varrho/2-\beta)^{-1/2}$.
Rescaling gives \eqref{kg100:short}.
\end{proof}

\subsection{Loss of variation at a kinetic jump}\label{kg81:jump}
For the original trace and $0<h\le\eps$,
\begin{equation}\label{kg81:half}
 \|G^\eps(t,\cdot+h)-G^\eps(t)\|_{L^1_x\HH_{3\varrho/2}}
 \le C\big(h+e^{-\gamma t/\eps}\sqrt{\eps h}\big)\TV_x(F_0;\HH_{3\varrho/2}).
\end{equation}
Indeed, the smooth part has variation at most $C\TV_x(F_0;\HH_{3\varrho/2})$.
By the trace assertion following \eqref{kg81:lipschitz}, for $s\in J_n$,
\[
 \sum_i\|b_i(R(s))\|_{\HH_{3\varrho/2}}\le Ce^{-\gamma n}\TV_x(F_0;\HH_{3\varrho/2}).
\] For $0<d\le1$, at almost every velocity,
\[
 \int_{I_i}|R(s,y+d)-R(s,y)|^2\,dy
 \le 2d\,b_i(R(s))^2.
\]
Integrate in velocity, take square roots and sum over cells.
Now $d=h/\eps$ gives \eqref{kg81:half}.

The joint bound \eqref{kg82:joint} is sharp in every direction.
Take $\eps=1$, $F_0=(1+\alpha\one_{x>0})\mu$, $0<\alpha\ll1$,
and let $f$ start from $F_0^\ell$, $\ell\ge0$.
The frozen layer vanishes. Uniformly for $s,\tau\ge0$,
$0<h=|\zeta|+\tau\le s_*$, $s\le s_*$ and $4\ell\le h$,
\begin{equation}\label{kg81:jumpbound}
 \|f(s+\tau,\cdot+\zeta)-f(s)\|_{L^1_x\HH}
 \asymp \alpha(h+\sqrt{sh}).
\end{equation}
The upper bound follows by applying \eqref{kg82:joint}
to $F_0^\ell$. For the lower bound let $\sigma=1$ for $\zeta\ge0$ and $-1$ otherwise. Restrict to
\[
 D=\{-2\le\sigma\xi_1\le-1,\ |\xi_2|,|\xi_3|\le1\},
 \qquad -3h/4<\sigma(x-s\xi_1)<-h/4 .
\]
Since $h\le\sigma(\zeta-\tau\xi_1)\le2h$, the free traces lie on
opposite plateaus. Their absolute difference integrates over this
set to $\alpha h\int_D\mu/2$.

Write $q=Q(f-\mu,f+\mu)$. For almost every velocity,
$\|f-\mu\|_{L^\infty_x}$ is bounded by its mean absolute value on
$(0,1)$ plus its scalar variation. Hence \eqref{kg81:bv} and the
amplitude bound with data radius $C\alpha$, followed by the BV
product estimate in \eqref{kg81:product} on the line, give
\[
 \int_D\big(\TV_x(q(r,\cdot,\xi))+\|q(r,\cdot,\xi)\|_\infty\big)\,d\xi
 \le C\alpha .
\]
The difference of the two source integrals up to $s$ costs at most
$C\alpha sh$ by translation through $\zeta-\tau\xi_1$. The extra
interval costs at most $C\alpha \tau h$. Fix $s_*$ small.
The integral of the absolute increment is then at least $c\alpha h$.
At each $x$ the velocity section has measure at most $Ch/(s+h)$.
Cauchy--Schwarz gives \eqref{kg81:jumpbound}.

Thus for $\ell=0$ the $\HH$-valued spatial variation is infinite
at every $0<s\le s_*$ and the solution is nowhere Lipschitz in
time on that interval. For $0<4\ell\le s\le s_*$, taking $h=4\ell$
gives a lower bound $c\alpha\sqrt{s/\ell}$ for both the pure
space and pure time difference quotients.

Yu \cite{YuLayer} distinguished the initial, formation and
shock layers for data corresponding to an Euler shock.
Liu \cite{LiuSing} compared the initial layers of three gas
models. For a Green's function analysis of the propagation of
initial discontinuities in space and velocity see Kuo, Liu
and Yu \cite{KLY}. In nonconvex domains
Kim \cite{KimJump} proved formation of discontinuities at grazing
and propagation along characteristics. Guo, Kim, Tonon and
Trescases \cite{GKTT} proved phase-space BV regularity under
diffuse reflection. By contrast, kinetic equations with velocity diffusion
exhibit a different grazing regularity mechanism (see \cite{KS2026}). Here the jump comes from the initial trace on
the line. Its persistence at fixed velocity determines the sharp
square-root order of the corrected increment in every space-time
direction.

\begin{proposition}[Persistence of a jump]\label{kg82:persist}
Let $f=G^1$ in Theorem~\ref{kg80:main}. Fix $b\in\R$ and denote
the right trace minus the left trace of $f(s,\cdot,\xi)$ at
$b+s\xi_1$ by $J(s,\xi)$. For each $s\ge0$ and almost every $\xi$,
\begin{equation}\label{kg82:atom}
 J(s,\xi)=J(0,\xi)
 \exp\left(-\int_0^s\nu_f(r,b+r\xi_1,\xi)\,dr\right),
\end{equation}
where the common spatial trace of $\nu_f$ exists for almost every $r,\xi$.
If $F_0(b+)\ne F_0(b-)$ in $\HH_{3\varrho/2}$, then for each fixed $s>0$,
uniformly in $\zeta\in\R$, $\tau\ge0$ as $h=|\zeta|+\tau\downarrow0$,
\begin{equation}\label{kg82:positive}
 \|(f(s+\tau)-K_0(s+\tau))(\cdot+\zeta)-(f(s)-K_0(s))\|_{L^1_x\HH}
 \asymp_{s,F_0}\sqrt h .
\end{equation}
\end{proposition}

\begin{proof}
Following the estimate of the source in \eqref{kg81:jumpbound}, put
$A_r(\xi)=\|f(r,\cdot,\xi)\|_\infty+\TV_x(f(r,\cdot,\xi))$.
By \eqref{kg81:bv} and \eqref{kg16-weight},
\[
 \sup_r\big(\|A_r\|_{\HH_{3\varrho/2}}
    +\|\nu^{-1}Q^\pm(A_r,A_r)\|_{\HH_{3\varrho/2}}\big)\le C.
\]
In particular, the positive majorants are locally integrable in
time for almost every output velocity. Traces are defined by one-sided averages. The scalar BV traces of the factors and dominated convergence
then allow passage under the collision and time integrals.

Fix $r>0$. For almost every $v$, $f(r,\cdot,v)$ has at most
countably many jumps. Hence the pairs $(v,x)$ at which the
one-sided traces fail to agree form a null set, measurable by
the average formulas. For $0<|n_1|<1$,
each map
\[
 (\xi,\xi_*)\longmapsto(v,b+r\xi_1),\qquad
 v=\xi_*,\ \xi',\ \xi_*',
\]
has rank four. Indeed, in the primed coordinates
$\xi_1=(e_1-n_1n)\cdot\xi'+n_1n\cdot\xi_*'$,
with both coefficients nonzero. Each inverse image of the
exceptional set is therefore null. Fubini and \eqref{eqtn-hard-spheres}
therefore give equal traces of $\nu_f$ and of $Q^+(f,f)$ at
$b+r\xi_1$ for almost every $\xi$. In \eqref{eq:mild},
$x=b+s\xi_1\pm0$ corresponds at time $r$ to $b+r\xi_1\pm0$.
Only $-\nu_f f$ contributes to the jump of the source, so
\[
 J(s,\xi)=J(0,\xi)-\int_0^s\nu_f(r,b+r\xi_1,\xi)J(r,\xi)\,dr .
\]
This holds first for each $s$ almost everywhere in $\xi$.
Fubini gives the scalar integral equation almost everywhere in
$s$ for almost every $\xi$. Solve for its absolutely continuous
representative and substitute back at each fixed $s$ to get
\eqref{kg82:atom}.

By the polar decomposition used in \eqref{kg81:tracecost},
$J(0)=F_0(b+)-F_0(b-)$ in $\HH_{3\varrho/2}$. Since $\nu_f\le C\nu$,
choose a ball $D=\{|\xi|\le M\}$ with $\int_D|J(s,\xi)|\,d\xi>0$.
Put $B=1+M$. In the region
\[
 \xi\in D,\qquad |x-b-s\xi_1|\le Bh
\]
the integral of $|f(s+\tau,x+z,\xi)-f(s,x,\xi)|$ in $x,\xi$ equals
\begin{equation}\label{kg82:strip}
 \int_D |z-\tau\xi_1|\,|J(s,\xi)|\,d\xi+o(h).
\end{equation}
Indeed, the source after $s$ costs $O_D(h\tau)$ by the preceding
supremum bound. Replace $f(s,\cdot,\xi)$ by the step of its two
traces at $b+s\xi_1$. Both replacement errors are bounded by the
integral of the absolute error on the interval of radius $2Bh$
about this point, integrated over $D$. This is $o(h)$ by the
trace property and dominated convergence, independently of direction.
The step gives the displayed integral exactly.

The minimum of $\int_D|p-u\xi_1|\,|J(s,\xi)|\,d\xi$ over
$|p|+u=1$, $u\ge0$, is positive by compactness, since no plane
carries this nonzero density. The velocity section at fixed $x$
has measure at most $C_Dh/s$. Cauchy--Schwarz now gives a lower
bound $c_{s,F_0}\sqrt h$ in $L^1_x\HH$ on a fixed bounded spatial
interval containing the region for $h\le1$.
On this interval the increment of $K_0$ costs $O(h)$ by its
spatial variation and $\|\partial_sK_0\|_{L^\infty_x\HH}\le C$
from \eqref{kg80:hom} and \eqref{kg16-weight}. This proves the
lower bound. The upper bound is \eqref{kg82:joint}.
\end{proof}

The same conclusions hold in collision coordinates for each
$\eps>0$ with initial value $F_0(\eps\,\cdot)$.
At each positive time, a single initial jump thus rules out
$BV_{\rm loc}(\R;\HH)$ in space and a Lipschitz bound in time
with values in $L^1_{\rm loc}(\R;\HH)$.

\subsection{Stability without spatial averaging}

\begin{mainthm}[Stability of the original traces]\label{kg83:stab}
Let $G^\eps,\widetilde G^\eps$ be the solutions of
Theorem~\ref{kg80:main} for data in a sufficiently small ball.
Suppose $D=\|F_0-\widetilde F_0\|_{L^1_x\HH_{3\varrho/2}}<\infty$.
For $t\ge0$ and $0<\eps\le1$,
\begin{align}
 \left\|\int_\R |G^\eps(t)-\widetilde G^\eps(t)|\,dx\right\|_{\HH_{5\varrho/4}}
 &\le CD, \label{kg83:weak}\\
 \|G^\eps(t)-\widetilde G^\eps(t)\|_{L^1_x\HH}
 &\le CD+Ce^{-ct/\eps}\sqrt{\min(t,\eps)D}\notag\\
 &\quad{}\times
 \big(\TV_x(F_0;\HH_{3\varrho/2})+\TV_x(\widetilde F_0;\HH_{3\varrho/2})\big)^{1/2}.
 \label{kg83:strong}
\end{align}
In particular, $\sup_t\|\M(G^\eps-\widetilde G^\eps)(t)\|_1\le CD$.
The exponent $1/2$ in the second term is sharp at every fixed
positive time.
\end{mainthm}

\begin{proof}
Use collision coordinates. Write $H=F+Z+L$, so the solution is
$H+R$ in the notation of \eqref{kg81:slow}. Tildes refer to the
second datum. On a finite interval $[0,S]$ put
\[
 v=\widetilde H-H,\qquad r=\widetilde R-R,\qquad
 d=\|\widetilde A_0-A_0\|_{L^1_y\HH_{3\varrho/2}}=D/\eps .
\]
The equations for $H$ and $R$ give
\begin{align}
 L_{F+Z}v&=2Q(L,v)+Q(v,v)+Pr,\notag\\
 (\partial_s+\xi_1\partial_y+\nu)r
 &=(K_\mu-P)r+Q(2H-2\mu+R+\widetilde R,r)+2Q(\widetilde R,v),
 \label{kg83:pair}\\
 v(0)&=\phi*(\widetilde A_0-A_0),\qquad
 r(0)=\widetilde A_0-A_0-v(0).\notag
\end{align}
Thus no difference estimate for derivatives of two homogeneous
layers is needed.

\emph{The coefficient.}
Put $\alpha=5\varrho/4$, $W=e^{\alpha|\xi|^2}$. We apply
Proposition~\ref{new:inverse} to $F+Z$ with parameter $5\varrho/6$
and reference $M_{U^{\rm in}}$. We detail the weight margin.
By \eqref{kg81:slow} its residual is $G(Z)+PR$.
On $J_n$,
\begin{equation}\label{kg83:defect}
 X_2(W(G(Z)+PR);J_n)\le C\delta e^{-cn}.
\end{equation}
Indeed, $\nu^{3/2}W/w$ is bounded. At each time use
the last estimate of \eqref{kg16-weight} with weight $w$ and
the $H^2$ product rule on each cell. The sum of the cell
suprema for $w(F-M_{U^{\rm in}}+Z)$ in $H^2_y\HH$ is at most
$C(1+n)\delta$ by \eqref{n:drift} and \eqref{kg81:close}.
For $wL$ the largest such supremum is $C\delta e^{-cn}$,
and for $wL_y$ their sum has the same bound by \eqref{n:Kder}.
Use \eqref{kg81:smooth} for $PR$, decreasing $c$.
This proves \eqref{kg83:defect} and \eqref{new:class}, including
continuity of the weighted difference from the reference.

The bound on $X_1(W\partial_y(F+Z))$ follows from
\eqref{global:bound} and \eqref{kg81:close}. In \eqref{new:columns}
the changes in the two columns from $F$ are
$Z_y$ and $\xi_1Z_y-Q(2F+Z,Z)$. Their $B_f$ costs are $O(\delta)$
by \eqref{kg81:close} and \eqref{kg16-weight}. The initial columns
are unchanged. By \eqref{new:two}, the two source costs on $J_n$
are bounded by $C$ times the left side of \eqref{kg83:defect},
using the $H^1$ product rule and the Gaussian margin to absorb
$\xi_1$ and $\nu$. Hence \eqref{new:stop} follows from
\eqref{kg32:stop} for $F$ and the preceding bounds. All constants
are uniform in $S$.

\emph{Integrating in position first.}
For a function $g$ define
\[
 m_{ni}(g)(\xi)=\mathop{\rm ess\,sup}_{s\in J_n}
       \int_{B_i}|g(s,y,\xi)|\,dy,\qquad
 N(g)=\sup_n e^{\gamma n}\sum_i\|m_{ni}(g)\|_{\HH_\alpha}.
\]
For traces write $m_i$ without the time supremum. The estimates
\eqref{kg81:free}--\eqref{kg81:smooth} hold with $N$ and $m_i$
in place of $\mathcal B_\gamma$ and $b_i$, and $W$ in place of $w$.
Indeed, the covering in \eqref{kg81:free} applies to the integral
of the absolute value. In \eqref{kg81:square} a translated
integral uses exactly the same cells. The kernel bounds are
unchanged, and each of the first two derivatives of the fixed
convolution kernel, as well as the kernel itself, is bounded.
One can take the same $P$ throughout the construction. Truncate
$K_\mu$ on a common velocity box in both weighted spaces by the tail
estimate in Lemma~\ref{kg81:split} and the Gaussian bound for
bounded output and large input. On the box the two weights are
equivalent. Approximate in both norms, then choose the convolution
radius and the data radius for both estimates. In particular, the
one-flight remainder is small and the square of the other term
is $O_A(b)$ also for $N$, so the Neumann series acts on both
spaces. We use the smaller admissible $\gamma$ throughout.

At a fixed velocity pair the integral of a product is bounded by
the supremum of one factor times the integral of the other.
Thus, for $j=0$ or $\gamma$,
\[
 e^{jn}\sum_i\|m_{ni}(\nu^{-1}Q(f,g))\|_{\HH_\alpha}
 \le C\sup_i e^{jn}\|b_{ni}(f)\|_{\HH_{3\varrho/2}}
               \sum_i\|m_{ni}(g)\|_{\HH_\alpha}
\]
by the positive majorants in \eqref{kg16-weight}.
Here $\alpha\in[\varrho,2\varrho]$.
Use $j=0$ for $2H-2\mu+R+\widetilde R$ and $j=\gamma$
for $\widetilde R$. Their respective first factors are $O(\delta)$
by \eqref{kg81:embedding}--\eqref{kg81:close} and the construction
of $R$. Given $X_2(Wv)<\infty$,
\[
 \sup_n\sum_i\|m_{ni}(v)\|_{\HH_\alpha}
 \le C\big(X_2(Wv)+N(r)\big).
\]
In fact, \eqref{kg81:embedding} with $W$ applies since
$v_s=-\xi_1v_y+Q(H+\widetilde H,v)+Pr$,
and \eqref{local:product} and the smoothing estimate bound
$Y_1(Wv_s;J_n)$ by the same right side.
Since $N(r)$ is finite by \eqref{kg81:feed}, applying the
inverse to \eqref{kg83:pair} and absorbing gives
\begin{equation}\label{kg83:fast}
 N(r)\le C(d+\delta X_2(Wv)),\qquad
 Y_2(WPr;J_n)\le Ce^{-\gamma n}N(r).
\end{equation}
The first bound also controls $e^{\gamma n}\sum_i
\|m_i(r(s))\|_{\HH_\alpha}$ at each $s\in J_n$ by the integral formula.

\emph{Removal of the time factor.}
The norm $X_2(Wv)$ is finite on every finite interval.
Indeed, $|Wv(0)|_2\le Cd$ by convolution, and the linear equation
with coefficient $(H+\widetilde H)/2$ and source $Pr$ is solvable
on short intervals by the construction following \eqref{kg26:short}.
It only uses the small uniform cell bound \eqref{kg26:line},
here supplied by \eqref{n:Kder}, \eqref{kg81:close} and the
corresponding bound for $F,\widetilde F$. Here $\sum_nY_2(WPr;J_n)$
is already finite by \eqref{kg81:smooth} applied to each
remainder separately. The solution agrees
with $v$ by the exponentially localized uniqueness argument
following \eqref{new:stop}, which requires only small amplitude
and local continuity.

By \eqref{new:inversebound}, \eqref{n:Kder}, \eqref{local:product}
and \eqref{kg83:fast}, for $0<T\le S$ and
$A(T)=X_2(Wv;[0,T])$,
\[
 A(T)\le C d+C\delta A(T)+C\lceil S\rceil A(T)^2 .
\]
Here $\sum_n e^{-cn}<\infty$ controls $Q(L,v)$ and $Pr$,
while only $Q(v,v)$ costs the number of strips.
All estimates above apply on the prefix. The function $A$ is
continuous within each strip by dominated convergence in the
cell sum. At an integer the new strip starts with the trace already
bounded by the preceding strip. Thus, after absorption,
$A(S)\le C' d$ whenever $\lceil S\rceil d$ is sufficiently small,
by continuity from $|Wv(0)|_2\le Cd$.
Subdivide the line segment between the original distributions
into equal parts to meet this condition. Nonnegativity, symmetry
and \eqref{kg80:data} are preserved, the construction uses the
same $P$, and the incoming distances sum to $d$. Telescoping
$v$ and $r$ separately gives
\begin{equation}\label{kg83:slow}
 X_2(Wv)+N(r)\le Cd
\end{equation}
without restriction on $S$ or $d$. This proves \eqref{kg83:weak}
since $dx=\eps\,dy$.

\emph{Reversing the order of integration.}
On an interval $I$ of length $l$, the scalar BV bound gives
\[
 \|r\|_{L^2(I)}^2
 \le l^{-1}\|r\|_{L^1(I)}^2+|D_yr|(I)\|r\|_{L^1(I)} .
\]
For a partition into such intervals put
$M_l(s)=\sum_I\|\int_I|r(s)|\,dy\|_\HH$. By Cauchy--Schwarz
first in velocity and then in the cell sum,
\begin{equation}\label{kg83:cell}
 \|r(s)\|_{L^1_y\HH}
 \le M_l(s)+
 \left(l M_l(s)\sum_I\||D_yr(s)|(I)\|_\HH\right)^{1/2}.
\end{equation}
For $l=1$ the two sums are bounded by $Ce^{-\gamma s}d$
and $Ce^{-\gamma s}$ times the sum of the initial variations by \eqref{kg83:fast}--\eqref{kg83:slow}
and \eqref{kg81:feed}. This suffices for $s\ge1$.

For $0<s<1$ use $l=s$ and the equation along characteristics,
with $q=(\partial_s+\xi_1\partial_y)r$. The product bounds
above and \eqref{kg83:slow} give
$\sum_i\|m_{0i}(\nu^{-1}q)\|_{\HH_\alpha}\le Cd$.
For $0\le u\le s$, a cell $sI_i-u\xi_1$ meets only unit cells
$I_j$ with $|si-j|\le2+|\xi_1|$. On this range
$\nu/W\le Ce^{-c|si-j|}$. Hence
\[
 \sum_i\left\|\int_{sI_i}|q(s-u,y-u\xi_1,\xi)|\,dy\right\|_\HH
 \le C\sum_{i,j} e^{-c|si-j|}
          \|m_{0j}(\nu^{-1}q)\|_{\HH_\alpha}
 \le Cd/s
\]
for almost every $u$. For the incoming term use cells $sI_j$
also at time zero. The covering now has $|i-j|\le2+|\xi_1|$,
so its cost is at most $C\|r(0)\|_{L^1_y\HH_\alpha}\le Cd$.
Integration over $0<u<s$ yields $M_s(s)\le Cd$.

For the variation sum at this finer scale one must retain the
order of the norms. For $R$ and $\widetilde R$ separately,
the incoming derivatives are Hilbert-valued measures of mass at
most twice the corresponding initial variation by \eqref{kg81:tracecost}.
Use their polar decompositions on the cells $sI_j$ enlarged to
$sB_j$ and the preceding incoming covering. For the transported
source derivatives use the same unit-cell estimate as for $q$,
with $b_{0j}$ in place of $m_{0j}$. For each solution the sum
of these source envelopes after division by $\nu$ is bounded
by $C$ times its initial variation by \eqref{kg81:product}
and \eqref{kg81:feed}.
The factor $1/s$ again cancels upon integration. Thus the
variation sum in \eqref{kg83:cell} is bounded by $C$ times
the sum of the initial variations.
This proves \eqref{kg83:strong} after rescaling. Finally, translate
the density step in \eqref{kg81:jumpbound} by $\zeta$. Its incoming
distance is proportional to $|\zeta|$, whereas \eqref{kg82:positive}
gives order $\sqrt{|\zeta|}$ at each fixed positive time.
\end{proof}

\subsection{Interaction at a thin transition}

The square of the variation in \eqref{kg80:data} does not
control the time integral of either interaction in \eqref{kg100c:gram}. This already
occurs for local Maxwellians with constant velocity and temperature.

\begin{proposition}\label{kg100c:jump}
Let $\eps=1$ and
$F(0,y)=(1+\alpha(\phi_b*\one_{(0,\infty)})(y))\mu$
with $\alpha>0$ sufficiently small. There are $c,s_0>0$
independent of $\alpha,b$ such that for $0<b<s_0$ and
almost every $b\le s\le s_0$,
\begin{equation}\label{kg100c:log}
 \int_\R\|F_y(s,y)\wedge F_s(s,y)\|_{\HH^{\otimes2}}\,dy
 \ge c\alpha^2/s,\qquad W(F(s))\ge c\alpha^2/b .
\end{equation}
Consequently, the time integral of the first quantity up to $s_0$ is at least
$c\alpha^2\log(s_0/b)$. This holds even in the ball of
Theorem~\ref{global:energy} if $\alpha$ is sufficiently small
compared with $b^{3/2}$.
\end{proposition}

\begin{proof}
On $[0,s_0]$ put
\[
 \|g\|=\left\|\operatorname*{ess\,sup}_s
 \left(\|g(s,\cdot,\xi)\|_\infty+\|\partial_y g(s,\cdot,\xi)\|_{L^1_y}\right)
 \right\|_{\HH_{3\varrho/2}}.
\]
Use locally absolutely continuous spatial sections.
In the notation of \eqref{kg81:free},
\[
 \|\mathcal T K_\mu g\|\le Cs_0\|g\|,\qquad
 \|\mathcal T Q(g,h)\|\le\|\nu^{-1}Q(g,h)\|\le C\|g\|\|h\|.
\]
The first bound uses the integrable majorant of the conjugated
kernel in Lemma~\ref{kg81:split}. For the second, translations
preserve both spatial norms at fixed velocity. Integrate the
loss exponential and use the product rule and the positive
majorants in \eqref{kg16-weight}. Thus
\[
 g=\mathcal U(\cdot)g(0)+\mathcal T(K_\mu g+Q(g,g)),\qquad g=F-\mu,
\]
is a contraction on a ball of radius $C\alpha$ for small $s_0,\alpha$,
uniformly in $b$. Local uniqueness as in Proposition~\ref{n:large}
identifies the solution. The fixed point depends differentiably
on the trace. For fixed $b$ the translated traces are differentiable
in the spatial norm above, hence $\|F_y\|<\infty$ and
$F_s=Q(F,F)-\xi_1F_y$ locally in $L^\infty_{s,y}\HH$.
This last regularity need not be uniform in $b$.

Put $q=Q(g,2\mu+g)$ and $u^0=\alpha\phi_b(y-s\xi_1)\mu$.
Since $\|\nu^{-1}q\|\le C\alpha$, for $D=[-3,3]\times[-1,1]^2$,
\begin{equation}\label{kg100c:errors}
 \int_D\sup_y|q(s,y,\xi)|\,d\xi\le C\alpha,\qquad
 \int_{\R\times D}|F_y-u^0|\,dy\,d\xi\le C\alpha s .
\end{equation}
For the second bound differentiate the undamped Duhamel formula
and integrate $|\partial_y q|$ over $[0,s]\times\R\times D$.

Choose disjoint closed intervals $I_1,I_2\subset(-1,1)$
at positive distance with $\int_{I_j}\phi>0$. For $0<y<s$ put
\[
 E_j(y)=\{\xi\in D:(y-s\xi_1)/b\in I_j\}.
\]
Then $|E_j(y)|\asymp b/s$, $\int_{E_j(y)}u^0\,d\xi\asymp\alpha/s$,
and the two velocity intervals are separated by at least $cb/s$.
Fix a small $\eta>0$. Outside a set of $y$ of length at most
$Cs^2/\eta$, for both $j$,
\[
 \int_{E_j(y)} |F_y-u^0|\,d\xi\le\eta\alpha/s,\qquad
 \int_{E_j(y)} |q|\,d\xi\le\eta\alpha b/s^2 .
\]
For the first assertion use \eqref{kg100c:errors}. For the second
each fixed $\xi$ belongs to the window over a set of $y$ of length
at most $2b$, so its integrated cost is at most $C\alpha b$.

Write $u=F_y$, $d=-F_s$. On the remaining set the integral over
$E_1(y)\times E_2(y)$ of
\[
 (u\wedge d)(\xi,\zeta)
 =(\zeta_1-\xi_1)u(\xi)u(\zeta)
     -u(\xi)q(\zeta)+q(\xi)u(\zeta)
\]
has absolute value at least $(c-C\eta)\alpha^2 b/s^3$.
Indeed, the leading term with $u^0$ has one sign, and
$|\zeta_1-\xi_1|\le2b/s$ bounds the replacement error.
Cauchy--Schwarz costs $C b/s$ on this product of windows.
Choose $\eta$ first and then $s_0$ so the remaining length is at
least $s/2$. This proves the first bound in \eqref{kg100c:log}.

For the second bound use independent positions. Take
\[
 B_\pm=\{(y,\xi):\xi\in D,\ 1\le\pm\xi_1\le2,\
                        |y-s\xi_1|\le b\}.
\]
Each set has measure $O(b)$ and
$\int_{B_\pm}u^0\asymp\alpha$.
On $B_-\times B_+$ the speed difference is at least two.
Replacing $u^0$ by $u$ costs $C\alpha^2s$ in the tensor integral
by \eqref{kg100c:errors}, and the terms containing $q$ cost
$C\alpha^2 b$. The integral is therefore at least $c\alpha^2$
for small $s_0$. Both positions lie in $[-3s_0,3s_0]$.
Cauchy--Schwarz on the product, with the spatial weights in
\eqref{new:W} bounded below there, gives $W(F(s))\ge c\alpha^2/b$.
The cell sum in \eqref{new:W} is understood in $[0,\infty]$.

Finally, $\mathfrak n(F(0))\le C\alpha b^{-3/2}$
by direct differentiation, whereas the variation of $F(0)$ in
$\HH_{3\varrho/2}$ is $\alpha\|\mu\|_{\HH_{3\varrho/2}}$.
\end{proof}

In particular, taking $\alpha=\eta b^{3/2}$ with $\eta$ fixed
sufficiently small keeps all traces in the domain of
Theorem~\ref{kg100c:main}. No nonnegative potential on this domain
with a uniform initial bound $C\TV_y(F(0);\HH_{3\varrho/2})^2$ can satisfy
\eqref{kg100c:drop}, even if $W$ is replaced by the diagonal
integral in \eqref{kg100c:gram}.

\section*{Part IV. The Euler flow from the Boltzmann equation}
Section~\ref{sec:entropy-limit} derives the conservation laws and the entropy
inequality for every local limit. Section~\ref{c33:section} compares solutions at two
positive Knudsen numbers and obtains a single limit on the line.
Section~\ref{sec:construction} constructs its semigroup, and
Section~\ref{sec:identification} proves uniqueness for the Euler equations.

\section{Conservation laws and entropy inequalities}\label{sec:entropy-limit}

This section treats the Maxwellian data \eqref{eq-preparation}. Nonequilibrium data,
including distributions with zeros and the entropy released in the initial layer, are
treated in Section~\ref{i:sec}. Let $F^\eps$ be the solution of
Theorem~\ref{thm-kinetic} in physical variables, and let
$w=e^{|\xi|^2/(8\bar\theta)}\mu^{-1/2}$, the weight of \eqref{est:global-max} with
$\beta=1/(8\bar\theta)$; $\delta$ is decreased accordingly.

\subsection{A uniform lower bound}
\begin{lemma}\label{lem_gaussian_bounds}
For the continuous representative of the solution with data
\eqref{eq-preparation},
\begin{equation}\label{est-maxwellian-bounds}
 c e^{-C|\xi|^2}\le F^\eps(t,x,\xi)\le C e^{-c|\xi|^2}
 \qquad(t\ge0,\ x\in\R,\ \xi\in\R^3).
\end{equation}
The constants are independent of $\eps$ and $\ell$.
\end{lemma}

\begin{proof}
By Lemma~\ref{lem_restart} and Theorem~\ref{thm-kinetic} we may use
\eqref{eq:mild} and \eqref{est:global-max} pointwise.
Writing $r=|\xi|$, we obtain
\[
 F^\eps\le Ce^{-cr^2},\qquad
 \nu_{F^\eps}\le Cr\quad(r\ge2),\qquad
 F^\eps\ge\mu/2\quad(r\le2)
\]
for small $\delta$. By \eqref{Maxwellian} and \eqref{eq-preparation},
$F^\eps(0,x,\xi)\ge c e^{-Cr^2}$. Thus for all sufficiently large $A$,
\[
 \underline F(\xi)=e^{A(1-2r^2)}\le F^\eps(t,x,\xi)
 \quad\text{if }1\le r\le2\ \text{or if }t=0,\ r\ge1.
\]

Fix such an $A$ with $\pi^2 c_* e^{A/2}/12\ge C$, where $C$ is the constant in $\nu_{F^\eps}\le Cr$.
We use a fixed angular band in the spreading argument
(cf.~\cite{Mouhot}). Suppose $F^\eps\ge \underline F$ on $1\le r\le R$ for all
$t,x$, where $R\ge2$. For $R<r\le 2R/\sqrt3$ restrict the gain integral to
\[
 |\xi_*|\le\tfrac12,\qquad
 |(\xi+\xi_*)\cdot\sigma|\le\tfrac13|\xi+\xi_*|,\qquad
 \sigma=\frac{\xi'-\xi_*'}{|\xi-\xi_*|}.
\]
On each hemisphere $\pm\alpha>0$ we have
$d\sigma=4|\alpha|\,dn/|\xi-\xi_*|$. The band has area $4\pi/3$,
so the integral of $|\alpha|\,dn$ over its preimage is
$2\pi|\xi-\xi_*|/3\ge\pi r/2$. Moreover,
\[
 \big||\xi'|^2-|\xi_*'|^2\big|
 =|\xi-\xi_*|\,|(\xi+\xi_*)\cdot\sigma|
 \le\tfrac13(r^2+|\xi_*|^2).
\]
By energy conservation, for $\zeta\in\{\xi',\xi_*'\}$,
\[
 1\le r^2/3\le|\zeta|^2
 \le\tfrac23(r^2+\tfrac14)\le\tfrac34r^2\le R^2 .
\]
The induction hypothesis at the two primed velocities gives
\[
 F^\eps(\xi')F^\eps(\xi_*')\ge \underline F(\xi')\underline F(\xi_*')
 =\underline F(\xi)\underline F(\xi_*)\ge e^{A/2}\underline F(\xi).
\]
Consequently,
\[
 Q^+(F^\eps,F^\eps)\ge c_*\,\frac{\pi r}{2}\,\frac{\pi}{6}\,e^{A/2}\underline F
 \ge Cr\underline F,\qquad
 \eps(\partial_t+\xi_1\partial_x)F^\eps\ge Cr(\underline F-F^\eps).
\]
Integration along characteristics yields
\begin{equation}\label{ineq:gain-iteration}
 F^\eps(t,x,\xi)-\underline F(\xi)
 \ge e^{-Crt/\eps}\big(F^\eps(0,x-t\xi_1,\xi)-\underline F(\xi)\big)\ge0 .
\end{equation}
Iterating $R\mapsto2R/\sqrt3$ from $R=2$ proves the lemma.
\end{proof}

\subsection{The entropy balance}
Recall $\eta(U)=\int M_U\log M_U\,d\xi$ and $q(U)=u\eta(U)$.
By \eqref{Maxwellian}, $1+\log M_U$ is a combination of the invariants in
\eqref{eq_moments}; testing it on $DM_Uz$ and using $\M(DM_Uz)=z$ identifies the
coefficients:
\begin{equation}\label{eq_entropy_variables}
 \int(1+\log M_U)g\,d\xi=D\eta(U)\M g .
\end{equation}
Since $(\xi_1-u)M_U\log M_U$ is odd in $\xi_1-u$, $\int\xi_1M_U\log M_U\,d\xi=q(U)$,
and \eqref{eq_entropy_variables} with $g=\xi_1DM_Uz$ gives $Dq(U)=D\eta(U)D\flux(U)$. For any
$z\in\R^3$, $\M(D^2 M_U[z,z])=0$, whence
\[
 D^2\eta(U)[z,z]=\int\frac{|DM_U z|^2}{M_U}\,d\xi\ge c|z|^2 .
\]
The lower bound follows from $\M(DM_U z)=z$, Cauchy--Schwarz, and a
uniform bound on the fourth moment of $M_U$ on the state ball.

For \eqref{eqtn_kinetic_balances} and the initial layer in
Section~\ref{i:sec} we use a common relative entropy identity.
Set
\begin{equation}\label{i:rel}
 h_b(a)=a\log(a/b)-a+b,\qquad
 \Psi(a,b)=(a-b)(\log a-\log b)\qquad(a,b>0).
\end{equation}
For $b>0$ set $h_b(0)=b$, $\Psi(0,b)=\Psi(b,0)=+\infty$ and
$\Psi(0,0)=0$. With $\mu$ fixed, let
\begin{align}
 (\mathcal E(f),\mathcal J(f))
 &=\int(1,\xi_1)h_\mu(f)\,d\xi,\label{i:curr}\\
 D_{\rm H}(f)
 &=\frac{c_*}{4}\iiint\Psi(f'f_*',ff_*)\,|\alpha|\,dn\,d\xi_*\,d\xi .
 \label{i:prod}
\end{align}

\begin{lemma}\label{i:H}
Let $f\ge0$ solve $(\partial_t+\lambda\xi_1\partial_x)f=kQ(f,f)$
in distributions, where $\lambda\in\{0,1\}$ and $k>0$. Suppose
on each finite strip $[0,T]\times\R$ that
\[
 f\in L^\infty_{t,x}\HH\cap C([0,T];L^2_{\rm loc}(\R;\HH)).
\]
Then $D_{\rm H}(f)\in L^1_{\rm loc}([0,T]\times\R)$ and
\begin{equation}\label{i:balance}
 \partial_t\mathcal E(f)+\lambda\partial_x\mathcal J(f)
 =-kD_{\rm H}(f)
\end{equation}
in the following integrated form: for $0\le a<b\le T$ and $\chi\in
C_c^1([a,b]\times\R)$,
\[
 k\int_a^b\!\!\int\chi D_{\rm H}(f)\,dx\,dt
 =-\left[\int\chi\mathcal E(f)\,dx\right]_a^b
   +\int_a^b\!\!\int(\chi_t\mathcal E(f)+\lambda\chi_x\mathcal J(f))\,dx\,dt .
\]
For $\lambda=0$ the assertion holds also without the space variable.
\end{lemma}

\begin{proof}
Write $L=\log(f/\mu)$, $L_\pm=\max\{\pm L,0\}$ and
$Q^\pm=Q^\pm(f,f)$, with $\log0=-\infty$ and $0\cdot\infty=0$.
Since $\mu L_+^2\le4e^{-2}f$ and $fL_-\le\mu/e$,
\begin{equation}\label{i:major}
 \|\langle\xi\rangle\sqrt\mu\,L_+\|_2^2
 \le C\int\langle\xi\rangle^2 f\,d\xi\le C\|f\|_\HH,\qquad
 Q^-L_-\le\nu_f\mu/e .
\end{equation}
By Cauchy--Schwarz, \eqref{est:bilinear} and $h_\mu(f)\le\mu+fL_+$,
\[
 \int\big[\langle\xi\rangle h_\mu(f)+(Q^++Q^-)L_++Q^-L_-\big]\,d\xi
 \le C(1+\|f\|_\HH^{5/2}).
\]
Here $\nu_f\le C\langle\xi\rangle\|f\|_\HH$.
The $L^\infty_x\HH$ bound extends to each time by local $L^2$ continuity.

Set $T_N(z)=\max(-N,\min(z,N))$ and
\[
 H_N(f,\xi)=\int_{\mu(\xi)}^f T_N(\log(r/\mu(\xi)))\,dr ,
 \qquad 0\le H_N\uparrow h_\mu(f).
\]
On bounded velocity sets $Q^\pm\in L^2_{\rm loc}$ up to $t=0$ and $t=T$ by
\eqref{est:bilinear}. Hence $f(t,x+\lambda t\xi_1,\xi)$ lies locally in
$L^2_{x,\xi}H^1(0,T)$, and its traces are those of $f$, since the shear is continuous
on $L^2_{\rm loc}$ for bounded velocities.
For $0\le a<b\le T$ and smooth $\chi\ge0$ of compact spatial
support, the chain rule along characteristics gives
\begin{align}
 k\int_a^b\!\!\iint\chi Q(f,f)T_N(L)\,d\xi\,dx\,dt
 &=\left[\iint\chi H_N\,d\xi\,dx\right]_a^b\notag\\
 &\quad-\int_a^b\!\!\iint H_N
   (\chi_t+\lambda\xi_1\chi_x)\,d\xi\,dx\,dt .
 \label{i:trunc}
\end{align}
For fixed $N$, $\partial_fH_N=T_N(L)$ is bounded by $N$ and continuous up to $f=0$,
so \eqref{est:bilinear} and \eqref{i:major} allow the velocity cutoff to be removed. As $N\to\infty$, \eqref{i:major} and dominated convergence give the limit of every
term in \eqref{i:trunc} except $\int\chi Q^+\min(L_-,N)$; by \eqref{i:trunc} this
term converges as well, and monotone convergence gives
\[
 \int_a^b\!\!\iint\chi Q^+ L_-\,d\xi\,dx\,dt<\infty .
\]

Thus, by particle exchange and collision reversal,
\[
 \iiint(ff_*+f'f_*')\big(|L|+|L_*|+|L'|+|L_*'|\big)
             |\alpha|\,dn\,d\xi_*\,d\xi\in L^1_{\rm loc}([0,T]\times\R).
\]
Hence, for a.e.\ $(t,x)$, the set where exactly one of $ff_*$ and $f'f_*'$ vanishes
has collision measure zero. Setting the integrand to zero where both vanish and using
$\mu\mu_*=\mu'\mu_*'$, we obtain
\begin{equation}\label{i:symm}
 -\int Q(f,f)L\,d\xi
 =\frac{c_*}{4}\iiint(ff_*-f'f_*')(L+L_*-L'-L_*')
       |\alpha|\,dn\,d\xi_*\,d\xi
 =D_{\rm H}(f).
\end{equation}
Passing to the limit in \eqref{i:trunc} and removing the sign condition on $\chi$ by
linearity proves the lemma.
\end{proof}

Define the kinetic entropy, its flux and the rate of entropy production by
\begin{align}
 (\eta^\eps,q^\eps)&=\int(1,\xi_1)F^\eps\log F^\eps\,d\xi,\qquad
 \mathcal P^\eps=-\eps^{-1}\int Q(F^\eps,F^\eps)\log F^\eps\,d\xi .
 \label{def-kinetic-entropy}
\end{align}

\begin{proposition}\label{prop:production}
The following balances hold with the initial traces:
\begin{equation}\label{eqtn_kinetic_balances}
 \partial_t U^\eps+\partial_x\M(\xi_1 F^\eps)=0,\qquad
 \partial_t\eta^\eps+\partial_x q^\eps=-\mathcal P^\eps\le0 .
\end{equation}
Uniformly for $t\ge0$,
\begin{align}
 \|\M(\xi_1F^\eps)-\flux(U^\eps)\|_{L^1_x}
 +\|q^\eps-q(U^\eps)\|_{L^1_x}
 &\le C\eps\,\TV_x(U_0),\label{est:flux-defect}\\
 \|\eta^\eps-\eta(U^\eps)\|_{L^1_x}
 &\le C\eps\,\TV_x(U_0)^2,\label{est_entropy_density}\\
 \int_\R\mathcal P^\eps(t,x)\,dx
 &\le C\,\TV_x(U_0)^2.\label{est-production-rate}
\end{align}
\end{proposition}

\begin{proof}
By \eqref{est:global-max} and dominated convergence, Lemma~\ref{i:H}
applies to $F^\eps$, with $\lambda=1$ and $k=\eps^{-1}$. By
\eqref{est-maxwellian-bounds}, $|\log F^\eps|\le C\langle\xi\rangle^2$
and both collision products are bounded by
$Ce^{-c(|\xi|^2+|\xi_*|^2)}$. Thus \eqref{i:symm} gives
$D_{\rm H}(F^\eps)=\eps\mathcal P^\eps$ at every $(t,x)$.
The first balance follows by taking moments of the equation.
Since $1+\log\mu$ is a collision invariant, this balance cancels
the affine terms of $h_\mu$ in \eqref{i:balance}, giving the second
with $\eta^\eps(0)=\eta(U^\eps(0))$ by \eqref{eq-preparation}.

Fix $t\ge0$ and put $M=M_{U^\eps}$, $G=F^\eps-M$. We have
\begin{equation}\label{est_microscopic_sup}
 \|wG\|_{L^\infty_{x,\xi}}+\eps^{-1}\|wG\|_{L^1_xL^\infty_\xi}
 \le C\,\TV_x(U_0).
\end{equation}
Indeed, \eqref{est-global-variation} gives the second bound.
At each velocity $wG$ is integrable in $x$, so
\[
 \|wG\|_{L^\infty_{x,\xi}}
 \le\|w\partial_x G\|_{L^1_xL^\infty_\xi}
 \le\|w\partial_x F^\eps\|_{L^1_xL^\infty_\xi}
       +C\TV_x(U^\eps)\le C\TV_x(U_0)
\]
by \eqref{est-global-variation}, \eqref{est_BV} and the uniform
bound on $wDM_U$.

On the state ball, with $\delta$ sufficiently small,
\begin{equation}\label{ineq:weight-margin}
 \frac1{w^2M_U}
 =e^{-|\xi|^2/(4\bar\theta)}\frac{\mu}{M_U}
 \le C e^{-|\xi|^2/(8\bar\theta)} .
\end{equation}
Indeed, $|1/(2\theta)-1/(2\bar\theta)|\le1/(16\bar\theta)$ and the
linear term in $\log(\mu/M_U)$ is at most $|\xi|^2/(16\bar\theta)+C$.

Since $\M G=0$, \eqref{eq_entropy_variables} gives
\[
 \begin{pmatrix}\eta^\eps-\eta(U^\eps)\\
 q^\eps-q(U^\eps)-D\eta(U^\eps)\M(\xi_1G)\end{pmatrix}
 =\int\begin{pmatrix}1\\\xi_1\end{pmatrix}h_M(F^\eps)\,d\xi .
\]
Since $0\le h_M(F^\eps)\le G^2/M$, \eqref{ineq:weight-margin} bounds the right side
by $C\|wG\|_{L^\infty_\xi}^2$. With $|\M(\xi_1G)|\le C\|wG\|_{L^\infty_\xi}$ and
\eqref{est_microscopic_sup}, this proves \eqref{est:flux-defect} and
\eqref{est_entropy_density}.

Finally, $Q(M,M)=0$ and $\log M$ is a collision invariant. Hence
\begin{equation}\label{eq:production}
 \eps\mathcal P^\eps
 =-\int Q(G,F^\eps+M)\log(F^\eps/M)\,d\xi .
\end{equation}
For $z>0$, $|\log z|\le(1+|\log z|)|z-1|$. Thus
\eqref{est-maxwellian-bounds} and \eqref{est:gain-weight} give
\[
 |\log(F^\eps/M)|\le C\langle\xi\rangle^2 |G|/M,\qquad
 \|\nu^{-1}wQ(G,F^\eps+M)\|_\infty\le C\|wG\|_\infty
\]
in velocity, since $\|w(F^\eps+M)\|_\infty\le C$.
By \eqref{ineq:weight-margin},
\begin{equation}\label{kg76:quadratic}
 0\le\eps\mathcal P^\eps(t,x)
 \le C\|wG\|_{L^\infty_\xi}^2
       \int\frac{\nu\langle\xi\rangle^2}{w^2M}\,d\xi
 \le C\|wG\|_{L^\infty_\xi}^2 .
\end{equation}
Integrating in $x$ and using \eqref{est_microscopic_sup} yields
\[
 \int_\R\mathcal P^\eps(t,x)\,dx
 \le\frac C\eps\|wG\|_{L^\infty_{x,\xi}}\|wG\|_{L^1_xL^\infty_\xi}
 \le C\,\TV_x(U_0)^2 .\qedhere
\]
\end{proof}

\subsection{Passage to the limit}
\begin{proposition}\label{prop_local_Euler}
Let $\eps\downarrow0$ along a sequence, and for each $\eps$ let $U_0^\eps$ and
$\ell_\eps$ satisfy the hypotheses of Theorem~\ref{thm-kinetic}. Write
$F^\eps=F^\eps_{\ell_\eps}[U_0^\eps]$.
There are a subsequence and $U\in C([0,\infty);L^1_{\rm loc}(\R;\R^3))$
such that, for every bounded interval $I$ and $0<T<\infty$,
\begin{equation}\label{conv-local-Euler}
 \sup_{0\le t\le T}
 \left(\|U^\eps(t)-U(t)\|_{L^1(I)}
 +\|w(F^\eps(t)-M_{U(t)})\|_{L^1(I;L^\infty_\xi)}\right)\longrightarrow0 .
\end{equation}
Here $U(0)$ is the local $L^1$ limit of $\phi_{\ell_\eps}*U_0^\eps$; if
$\ell_\eps\to0$ and $U_0^\eps\to U_0$ in $L^1_{\rm loc}$, then $U(0)=U_0$. Moreover,
\begin{align}
 \sup_{t\ge0}\|U(t)-\bar U\|_\infty
 &\le C\liminf_{\eps\to0}D_0(U_0^\eps),\notag\\
 \sup_{t\ge0}\TV_x(U(t))+\sup_{0\le s<t}
 \frac{\|U(t)-U(s)\|_{L^1(\R)}}{t-s}
 &\le C\liminf_{\eps\to0}\TV_x(U_0^\eps).
 \label{est_Euler_time}
\end{align}
Moreover,
\begin{equation}\label{eq:Euler-entropy-limit}
 \partial_t U+\partial_x\flux(U)=0,\qquad
 \partial_t\eta(U)+\partial_x q(U)=-\mathcal P
\end{equation}
with a nonnegative Radon measure $\mathcal P$ on $[0,\infty)\times\R$,
and for every bounded Borel set $B\subset[0,\infty)$,
\begin{equation}\label{est:limit-production}
 \mathcal P(B\times\R)
 \le C|B|\liminf_{\eps\to0}\TV_x(U_0^\eps)^2 .
\end{equation}
All lower limits are taken along the subsequence.
For each $\chi\in L^1(0,T;C_0(\R))$,
\begin{equation}\label{kg77:windows}
 \sup_{0\le s\le t\le T}
 \left|\int_s^t\!\!\int_\R\chi\,\mathcal P^\eps\,dx\,dr
        -\int_{[s,t]\times\R}\chi\,d\mathcal P\right|\longrightarrow0 .
\end{equation}
Here $C_0(\R)$ consists of continuous functions vanishing at infinity.
\end{proposition}

\begin{proof}
By \eqref{est-amplitude}, \eqref{est_BV} and \eqref{est-time},
$U^\eps$ takes values in a bounded subset of $BV(I)$ and is
uniformly Lipschitz in time into $L^1(I)$. Compactness of
$BV(I)\hookrightarrow L^1(I)$ and diagonal extraction on
$[0,k]\times[-k,k]$ give convergence in $C([0,T];L^1(I))$.
Lower semicontinuity on $(-k,k)$ at each time and for each
pair of times, followed by $k\to\infty$, gives \eqref{est_Euler_time}.
By \eqref{est_microscopic_sup} and the uniform bound on $wDM_U$,
\[
 \|w(F^\eps(t)-M_{U(t)})\|_{L^1(I;L^\infty_\xi)}
 \le C\eps\,\TV_x(U_0^\eps)+C\|U^\eps(t)-U(t)\|_{L^1(I)} .
\]
Both terms are measurable in $x$ with values in $C_0(\R^3)$ by
Lemma~\ref{lem_restart} and \eqref{est-restore-trace} with $b>3/(8\bar\theta)$, so
the $L^1(I;L^\infty_\xi)$ norm is defined. This proves \eqref{conv-local-Euler}.
At $t=0$, \eqref{eq-preparation} and the BV translation bound
\begin{equation}\label{est-mollified-data}
 \|\phi_{\ell_\eps}*U_0^\eps-U_0^\eps\|_{L^1(\R)}
 \le \ell_\eps\,\TV_x(U_0^\eps)\int |z|\phi(z)\,dz .
\end{equation}

By \eqref{conv-local-Euler}, \eqref{est:flux-defect} and
\eqref{est_entropy_density}, uniformly on $[0,T]$ in $L^1(I)$,
\[
 \big(U^\eps,\M(\xi_1 F^\eps),\eta^\eps,q^\eps\big)
 \longrightarrow \big(U,\flux(U),\eta(U),q(U)\big).
\]
For $\chi\in C_c^1([0,\infty)\times\R)$, \eqref{eqtn_kinetic_balances}
therefore gives
\[
 \lim_{\eps\to0}\int_0^\infty\!\!\int_\R\chi\,\mathcal P^\eps\,dx\,dr
 =\int_0^\infty\!\!\int_\R
   (\eta(U)\partial_r\chi+q(U)\partial_x\chi)\,dx\,dr
    +\int_\R\eta(U(0))\chi(0,x)\,dx .
\]
By positivity and \eqref{est-production-rate} this functional is a
Radon measure $\mathcal P$ satisfying
\[
 \left|\int\chi\,d\mathcal P\right|
 \le C\left(\liminf_{\eps\to0}\TV_x(U_0^\eps)^2\right)
         \int_0^\infty\|\chi(r,\cdot)\|_\infty\,dr .
\]
Take $\chi(r,x)=\psi(r)\zeta(x/R)$ with arbitrary
$0\le\psi\in C_c^1([0,\infty))$ and a smooth compactly supported
cutoff $\zeta$ such that $\zeta(x/R)\uparrow1$ as $R\to\infty$.
The time marginal is thus dominated by
$C(\liminf_{\eps\to0}\TV_x(U_0^\eps)^2)\,dr$, proving
\eqref{est:limit-production} even at $r=0$.

By \eqref{est-production-rate} and \eqref{est:limit-production}, both measures
define functionals on $L^1(0,T;C_0(\R))$ of norm at most $C\delta^2$,
independent of the time representative. They converge on the dense subspace $C^1_c((0,T)\times\R)$, hence
uniformly on compact subsets of $L^1(0,T;C_0(\R))$. Since
$(s,t)\mapsto\one_{[s,t]}\chi$ is continuous into this space, \eqref{kg77:windows}
follows.
Passing to the limit in \eqref{eqtn_kinetic_balances} on $[s,t]$
gives, for $\chi\in C^1([s,t]\times\R)$ of compact spatial support,
\begin{align}
 \int_s^t\!\!\int_\R (U\partial_r\chi+\flux(U)\partial_x\chi)\,dx\,dr
 &=\left[\int_\R U\chi\,dx\right]_s^t,\label{weak-Euler}\\
 \int_s^t\!\!\int_\R (\eta(U)\partial_r\chi+q(U)\partial_x\chi)\,dx\,dr
 &=\left[\int_\R \eta(U)\chi\,dx\right]_s^t
   +\int_{[s,t]\times\R}\chi\,d\mathcal P .
 \label{weak_entropy}
\end{align}
For $\chi\ge0$ vanishing at $t$, \eqref{weak_entropy} gives the
entropy inequality with trace $U(s)$.
\end{proof}

\section{Comparison at two Knudsen numbers}\label{c33:section}

We first compare two kinetic solutions with the same physical
trace. For a common Maxwellian preparation the gain of
$\eps^{1/4}$ in \eqref{c33:rate} makes the estimate integrable
against $d\eps/\eps$ at zero. For general traces the size of the
microscopic part in collision coordinates may grow as $\eps$
decreases. Estimate \eqref{kg81:comparison} separates the
homogeneous relaxation and reduces the comparison for rough
data to that for a Maxwellian preparation up to an $O(\eps)$
error in physical variables.
The proof of \eqref{c33:rate} uses only Parts I and II.
Section~\ref{sec:construction} treats the joint limit as the
Knudsen number and the preparation length tend to zero.

\begin{mainthm}[Variation in the Knudsen number]\label{c33:main}
Fix $T>0$ and $0<\eps_1<\eps_2\le1$. Let $B=\phi_\ell*U_0$, and write
$F^\eps_\ell$ for the solution with trace $M_B$ at Knudsen number $\eps$.
For $D_0(U_0)$ sufficiently small and $\ell\ge\ell_0 \eps_2$,
\begin{equation}\label{c33:rate}
 \sup_{0\le t\le T}\|F^{\eps_2}_\ell(t)-F^{\eps_1}_\ell(t)\|_{L^1_x\HH}
 \le C \TV_x(U_0)\int_{\eps_1}^{\eps_2}
       \min\{T,T^{3/4}\eps^{1/4}\}\,\frac{d\eps}{\eps}.
\end{equation}

More generally, let $F_0$ be a fixed real kinetic trace, even in
each transverse velocity, with $\mathfrak n(F_0(\eps_j\,\cdot))$
in \eqref{new:generaldata} sufficiently small for $j=1,2$.
For $\eps_1\le \eps\le \eps_2$ let $G^\eps$ be the physical solution from
$F_0$ given by Theorem~\ref{global:energy}.
Then $G^\eps-F_0$ is real analytic in $-\log \eps$ with values in
$C([0,T];L^1_x\HH_{3\varrho/2})$ and, with $D_*$ as in \eqref{kg31:entry},
\begin{equation}\label{kg94:comparison}
 \sup_{0\le t\le T}\|G^{\eps_2}(t)-G^{\eps_1}(t)\|_{L^1_x\HH}
 \le C\int_{\eps_1}^{\eps_2}D_*(F_0(\eps\,\cdot))
       \min\{T,T^{3/4}\eps^{1/4}\}\,\frac{d\eps}{\eps}.
\end{equation}
At fixed $\ell>0$, $F_\ell^\eps-M_B$ converges as $\eps\downarrow0$
in $C([0,T];L^1_x\HH)$ to $M_U-M_B$ for an Euler entropy
solution $U$ with trace $B$. The error satisfies \eqref{c33:prelimit}.
\end{mainthm}

\begin{lemma}\label{kg108:weighted-energy}
Let $L_Av=G$ and let $\omega(y)>0$ be
bounded with $\log\omega$ Lipschitz. If
$\|A-\mu\|_{L^\infty_{s,y}\mathcal V}+\|(\log\omega)'\|_\infty$
is small, then, for $u=\omega v\in C_sL^2_y\HH\cap L^2_{s,y}\mathcal V$ and $\omega G\in L^2_{s,y}\mathcal V'$, writing $\|\cdot\|_2$ for $L^2_y\HH$,
\begin{equation}\label{kg37:energy}
 \frac{d}{ds}\|\omega v\|_2^2+c\|\omega v\|_{L^2_y\mathcal V}^2
 \le C\|\omega v\|_2^2+C\|\omega G\|_{L^2_y\mathcal V'}^2 .
\end{equation}
\end{lemma}
\begin{proof}
Indeed, $u=\omega v$ satisfies
\[
 (\partial_s+\xi_1\partial_y+\nu)u
 =K_\mu u+2Q(A-\mu,u)+\xi_1(\log\omega)'u+\omega G .
\]
Since $|\xi_1|\le C\nu$, Lemma~\ref{kg152:finite-energy} applies with
$b=\xi_1(\log\omega)'$ and source $\omega G$.
\end{proof}

We work in collision coordinates on $[0,S]$. Take the solution of
Theorem~\ref{global:energy}, $a=F_y$, $d=-F_s$.
Write $A_i[p]=a_i[p]$, $D_i^*[p]=d_i[p]$ for the lifts
in \eqref{eqn-family-lifts}. Products of two labeled factors have independent
positions and velocities, in the order indicated. Thus
$[A,D^*]=A_1D_2^*-D_1^*A_2$, where subscripts on products
denote slots, with their respective families and polynomials.
Use the analogous notation for unprojected fields. Put
\begin{equation}\label{c33:scales}
 k=(1+S)^{1/4},\qquad L=k^2,\qquad b=k^{-3}.
\end{equation}
Constants with subscript $h$ may depend on the fixed choices of
$\kappa,h$ and the velocity weight. We take $q=1/4$ and choose
$h$ sufficiently large before reducing the data radius.

\subsection{Relative speed over a growing interval}

For a pair field $H$ set
\[
 \|H\|_{n,R}=\sum_{|j-l|\le R}\sup_{s\in J_n}
 \|H(s)\|_{L^2(I_j\times I_l;\HH^{\otimes2})}.
\]
Use the same notation at an isolated sample.
All polynomials below belong to a fixed finite list, with
coefficients bounded in terms of $h$.

\begin{lemma}\label{c33:speed}
Let $F$ be any solution given by Theorem~\ref{global:energy} with
$\mathfrak n(F^{\rm in})$ sufficiently small. With $a=F_y$ and
$d=-F_s$, for every fixed $C_0\ge0$,
\begin{equation}\label{c33:meso}
 \begin{aligned}
 &\sum_{n=0}^N\left(\|[a,d]\|_{n,C_0 L}
    +\sum_{i,j,p,p'} \|[A,D^*]\|_{n,C_0 L}\right)\\
 &\qquad\le C_{h,C_0}\Big(k^3D_a^2+D_a\inf_{\sigma\in\R}D_{d-\sigma a}\Big).
 \end{aligned}
\end{equation}
For \eqref{eq-preparation} with $\ell\ge\ell_0\eps$ the bound is $C_{h,C_0}k^3\TV_x(U_0)^2$.
\end{lemma}

\begin{proof}
By \eqref{eqtn-linearized} and \eqref{new:size},
\[
 D_a=|F^{\rm in}_y|_1,\qquad
 D_{d-\sigma a}=|(\xi_1-\sigma)F^{\rm in}_y-Q(F^{\rm in},F^{\rm in})|_1 .
\]
The last assertion thus follows from \eqref{kg31:entry} and
\eqref{prepared:cost} with $\sigma=0$.
Choose $\iota$ as in the proof of Theorem~\ref{new:intrinsic},
with $K_1\iota\le1/2$ in Lemma~\ref{kg11-step}, then fix $h$.
By \eqref{new:genclass} and \eqref{kg32:stop}, reducing the data
radius ensures \eqref{new:stop} and \eqref{coef18} on every strip.
For $f=a$ and $f=d-\sigma a$, \eqref{new:recover} and \eqref{new:inject} give
\[
 B_f+\mathcal Z_f\le C_h D_f\qquad(\sigma\in\R).
\]
Only $a$ enters the transport estimate.

\emph{Discrete transport.}
Take a single array \eqref{eq-single-array} of $a$ in the moving
frame of family $i$. Write $u_n=(v_n,w_n)$ and set
\[
 s_n=\operatorname{sgn}v_n,\quad m_n=|v_n|,\quad
 p_n=s_nw_n,\quad R_n=(m_n,p_n),\quad
 c_n=\max\{-2,\min\{2,w_n/v_n\}\}.
\]
Take $s_n=1$, $c_n=0$ at $v_n=0$ and $\sigma_n=(1,0)$ at
$u_n=0$ on every row. Use $Y_n$ of
Lemma~\ref{kg11-step} with $Z_{nj}=C_q\bar Z_{nj}$ as in
\eqref{eq:common-remainder}, so $Z_{nj}\ge Z^{\rm loc}_{nj}$.
Since $\rho_1=3/4$ and $q=1/4$, \eqref{kg11-history} gives
\[
 \sum_{n<N}Y_n\le4\Big(\mathcal D_N+\sum_{n<N,j} Z_{nj}\Big),\qquad
 \sum_{l\le n}q^{n-l}Y_l\le\tfrac32Y_n\quad(n<N).
\]
By \eqref{new:budget}, \eqref{new:arr}, \eqref{est:total-direction}
and \eqref{kg11-excess},
\begin{equation}\label{c33:bad}
 \begin{aligned}
 \max_{n\le N}\|u_n\|_1+\sum_{n<N}Y_n&\le C_hD_a,\\
 \int_{\{|\sigma_{n,0}|<1/2\}}|u_n|+\|p_n-c_nm_n\|_1
 &\le CY_n\qquad(n<N).
 \end{aligned}
\end{equation}
On $\{|\sigma_{n,0}|\ge1/2,\ v_n\ne0\}$,
$|w_n/v_n|\le\sqrt3<2$; on $\{|\sigma_{n,0}|\ge1/2,\ v_n=0\}$
the chosen convention gives $u_n=0$. Thus $p_n=c_nm_n$ on
$\{|\sigma_{n,0}|\ge1/2\}$, while $|\sigma_{n,1}|>\sqrt3/2$ on the complement.
Hence, for small $\iota$,
\[
 |p_n-c_nm_n|\le 3|u_n|\one_{\{|\sigma_{n,0}|<1/2\}}
 \le C |u_n| (|\sigma_{n,1}|-K_1\iota)_+^4 .
\]
For $n<N$ and $\phi\in C_b^2(\R)$ we claim
\begin{equation}\label{c33:weak}
 \left|\int\phi(R_{n+1}-R_n)-\int\phi' c_n R_n\right|
 \le C_h\left(Y_n\|\phi\|_\infty+\sqrt{D_aY_n}\|\phi'\|_\infty
                  +D_a\|\phi''\|_\infty\right).
\end{equation}

Write $H=e^{\Delta_{\mathfrak D}}$, $\tau=H\sigma_{n+1}$.
Choose a smooth odd $\chi$ bounded by one, zero on $[-1/8,1/8]$
and equal to the sign for $|t|\ge1/4$. On the closed unit ball put
\[
 \mathsf T(z)=\chi(z_0)(1,z_1/z_0),\qquad
 (\theta,\eta)=\mathsf T(\tau),\qquad e=(-\eta,\theta),
\]
extending by zero at $z_0=0$. Then $e\cdot\tau=0$ and
$\mathsf T(\sigma_n)w_n=c_n R_n$ on $\{|\sigma_{n,0}|\ge1/2\}$.

Let $\pi_X$ be the $X$-marginal of the measure in \eqref{kg11-turnpast},
\[
 d\pi(l,X,Y)=q^{n-l}e^{-2|X-Y|}|u_l(Y)|\,dX\,dY,\qquad l=0,\ldots,n .
\]
By \eqref{c33:bad}, $\int d\pi\le C_hD_a$. Moreover,
\[
 \int\!\left(\one_{\{|\sigma_{l,0}(Y)|<1/2\}}
   +|\sigma_l(Y)-\sigma_{n+1}(X)|^2
   +|\sigma_l(Y)-\tau(X)|^2+|\tau'(X)|^2\right)d\pi\le CY_n .
\]
The first two terms follow from \eqref{c33:bad}, the history bound
above and \eqref{kg11-turnpast}. For the others, fix $v=\sigma_l(Y)$.
Since $\int\partial_X H(X,Z)\,dZ=0$, Cauchy--Schwarz gives
\[
 |v-\tau(X)|^2+|\tau'(X)|^2
 \le C\int e^{-3|X-Z|}|v-\sigma_{n+1}(Z)|^2\,dZ .
\]
Integrate against $d\pi$ and use
$\int e^{-2|X-Y|-3|X-Z|}\,dX\le2e^{-2|Z-Y|}$.

If $|\sigma_{l,0}(Y)|\ge1/2$ and $\sigma_{n+1}(X)$, $\tau(X)$ lie within $1/4$ of
$\sigma_l(Y)$, then $|\tau_0(X)|\ge1/4$ and $\theta(X)=s_l(Y)=s_{n+1}(X)$,
$\theta'(X)=0$. On the complement,
\[
 \one_{\{|\sigma_{l,0}(Y)|<1/2\}}
 +16|\sigma_l(Y)-\sigma_{n+1}(X)|^2
 +16|\sigma_l(Y)-\tau(X)|^2\ge1 .
\]
Since $|\theta|\le1$ and $\|\theta'\|_\infty\le C$, we obtain
\begin{equation}\label{c33:sign}
 \int\big(|\theta'(X)|+|\theta(X)-s_{n+1}(X)|
                    +|\theta(X)-s_l(Y)|\big)\,d\pi\le CY_n .
\end{equation}
Also, by \eqref{def-past-direction} and Cauchy--Schwarz,
\begin{equation}\label{c33:align}
 \sum_j\int_{I_j}P_{nj}(e(X))\,dX
 \le C\int|\sigma_l(Y)-\tau(X)|\,d\pi
 \le C_h\sqrt{D_aY_n}.
\end{equation}
Here $|e|\le8$, $|e(X)\cdot u_l(Y)|=|u_l(Y)|\,|e(X)\cdot(\sigma_l(Y)-\tau(X))|$ since
$e\cdot\tau=0$, and $e^{-2|j-k|}\le e^2e^{-2|X-Y|}$ on $I_j\times I_k$. By the remark
following (iii) in the hypotheses of Section~\ref{sec:dissipation}, $e(X)$ may be
selected on a common set of full measure and held fixed throughout
its history. Note also $Y_n\le C_h\sqrt{D_aY_n}$ by
\eqref{c33:bad}.

Put $\bar J_n=\bar J_{n,1}$. On $I_j$, the same comparison,
\eqref{est-direction-flux} and $H(X,Y)\le Ce^{-2|X-Y|}$ give
\[
 (|u_{n+1}|+|\bar J_n|)\,dX\le C\,d\pi_X+C Z_{nj}\,dX.
\]
Testing \eqref{eq:directional-flux} by $\phi\theta$ gives
\[
 \int\phi\theta u_{n+1}-\int H(\phi\theta)u_n-\int\phi'\theta\bar J_n
 =\int\phi\left(\theta'\bar J_n+\theta\int_0^1\varphi_n(r)\,dr\right).
\]
By \eqref{c33:sign}, using $l=n$ for the heat term, and by
\eqref{est-direction-flux} and \eqref{c33:align},
\[
 \begin{aligned}
 \|\theta u_{n+1}-R_{n+1}\|_1+\|\theta'\bar J_n\|_1&\le CY_n,\\
 \left|\int H(\phi\theta)u_n-\int(H\phi)R_n\right|&\le CY_n\|\phi\|_\infty,\\
 \|\theta\bar J_n-\mathsf T(\tau)(\bar J_n)_0\|_1
 =\|e\cdot\bar J_n\|_1&\le C_h\sqrt{D_aY_n}.
 \end{aligned}
\]
Since $\|H\phi-\phi\|_\infty\le C\|\phi''\|_\infty$ and
$\sum_j Z_{nj}^{\rm loc}\le Y_n$, we obtain
\begin{equation}\label{kg34:test}
 \left|\int\phi(R_{n+1}-R_n)-\int\phi' \mathsf T(\tau)(\bar J_n)_0\right|
 \le C_h\big(Y_n\|\phi\|_\infty+\sqrt{D_aY_n}\|\phi'\|_\infty
                         +D_a\|\phi''\|_\infty\big).
\end{equation}

Write $J=J_1[G_n]$. Test component $1$ of \eqref{eq:scaled-laws}
in time against $1-r$. Since $(J)_0=(u_{G_n})_1+\psi_{n,1,0}$,
we obtain in distributions
\begin{equation}\label{kg34:primitive}
 \begin{aligned}
 (\bar J_n)_0-w_n
 &=\int_0^1\big(\psi_{n,1,0}(r)+(1-r)(\varphi_n)_1(r)\big)\,dr+\partial_X P,\\
 P&=\int_0^1\big(\mathfrak D_i e^{r\Delta_{\mathfrak D}}v_n
                         -(1-r)(J(r))_1\big)\,dr .
 \end{aligned}
\end{equation}
By \eqref{def-source-mass} and $Z^{\rm loc}_{nj}\le Z_{nj}$, the source has $L^1$
norm at most $z(n)\le Y_n$.
On $I_j$ we have
\[
 |P|\,dX\le C_h\,d\pi_X+C_h Z_{nj}\,dX .
\]
Indeed, \eqref{def_heat_errors} and \eqref{est:all-directions} give the same bound
for the error in replacing $(J(r))_1$ by
$-\mathfrak D_i\partial_X e^{r\Delta_{\mathfrak D}}w_n$.
For the heat kernel $H_r$ of $e^{r\Delta_{\mathfrak D}}$ use
\[
 \int_0^1(H_r(z)+|H_r'(z)|)\,dr
 \le C\left(e^{-z^2/(4\mathfrak D_i)}
         +\int_{|z|}^\infty e^{-s^2/(4\mathfrak D_i)}\,ds\right)
 \le Ce^{-2|z|}.
\]
Thus $\|P\|_1\le C_hD_a$ and
\[
 \begin{aligned}
 \int |P|\,|\partial_X\mathsf T(\tau)|
 &\le C_h\left(\int|\tau'|\,d\pi+Y_n\right)
 \le C_h\sqrt{D_aY_n},\\
 \|\mathsf T(\tau)w_n-c_nR_n\|_1
 &\le C\int |u_n||\tau-\sigma_n|+CY_n
 \le C_h\sqrt{D_aY_n}
 \end{aligned}
\]
by the angular bound above and
$\int|u_n||\tau-\sigma_n|^2\le2\int\mathfrak d_n$
from \eqref{def-near-variance}. In particular,
\[
 \left|\int\phi'\mathsf T(\tau)\,\partial_X P\right|
 \le \|\phi''\|_\infty\|\mathsf T(\tau)P\|_1
   +\|\phi'\|_\infty\int |P|\,|\partial_X\mathsf T(\tau)|.
\]
Here $P\in W^{1,1}$ by \eqref{kg34:primitive}. Substitution in
\eqref{kg34:test} proves \eqref{c33:weak}.

\emph{Relative speed.}
Keep the two moving frames. For $R\ge1$ put $K(z)=R\arctan(z/R)$.
Then
\[
 \|K\|_\infty\le2R,\qquad K'(z)=\frac1{1+(z/R)^2},\qquad
 |(\log K')'|\le R^{-1},\qquad K'(z)\ge e^{-|z|/R}.
\]
Let $R_{i,n}$ and $c_{i,n}$ denote $R_n$ and $c_n$ for family $i$.
If $\phi\in C_b^2(\R)$ satisfies
$\|\phi\|_\infty\le 2R$, $\|\phi'\|_\infty\le1$ and
$\|\phi''\|_\infty\le R^{-1}$, then for $n<N$
\begin{equation}\label{kg35:frame}
 \left|\int\phi R_{i,n+1}
 -\int\phi(X+c_{i,n}(X))R_{i,n}(X)\,dX\right|
 \le C_h\left(RY_{i,n}+\frac{D_a}R\right).
\end{equation}
By \eqref{c33:bad} and \eqref{c33:weak}, this follows from
\[
 |\phi(X+c)-\phi(X)-c\phi'(X)|\le \frac{c^2}{2R}\quad(|c|\le2),\qquad
 2\sqrt{D_aY_{i,n}}\le RY_{i,n}+\frac{D_a}R .
\]

Fix an ordered pair $(i,j)$. Write $m_i,p_i,c_i,s_i$ for the
quantities in the first slot at $(n,X)$ and $m_j,p_j,c_j,s_j$
for those in the second at $(n,Y)$, also when $i=j$.
By \eqref{eq-scaled-frame}, the scaled separation at $s=nh$ and
its increment under the two shifts are
\[
 x_n=n\sqrt h(\lambda_i-\lambda_j),\qquad
 z_n=X-Y+x_n=\frac{y_1-y_2}{\sqrt h},\qquad
 V_n=\sqrt h(\lambda_i-\lambda_j)+c_i(X)-c_j(Y) .
\]
The identity $z=\lambda_i+h^{-1/2}p_{i,1}(z)$ and the product
heat kernel in \eqref{def-sample-vector} give, by \eqref{eq:pair-array},
\begin{equation}\label{kg11-factor}
 \begin{aligned}
 D_n&:=p_i m_j-m_i p_j+\sqrt h(\lambda_i-\lambda_j)m_i m_j\\
 &=-\sqrt h\,s_i s_j(u_{ij,n})_{00}(X,Y).
 \end{aligned}
\end{equation}
Indeed, $m_i=s_i v_i$ and $p_i=s_i w_i$ even at $v_i=0$.
Since $D_n-V_nm_i m_j=(p_i-c_i m_i)m_j-m_i(p_j-c_jm_j)$,
\eqref{c33:bad} gives
\[
 \begin{aligned}
 \|D_n\|_1&\le C_hD_a^2 &&(n\le N),\\
 \|D_n-V_nm_i m_j\|_1&\le C_hD_a(Y_{i,n}+Y_{j,n}) &&(n<N).
 \end{aligned}
\]

Set $F_n^{ij}=\iint K(z_n)D_n\,dX\,dY$. In $F_{n+1}^{ij}$ apply
\eqref{kg35:frame} first in $X$ with $Y$ fixed, then in $Y$
with $X$ fixed. The successive arguments are
\[
 X-Y+x_{n+1},\qquad X+c_i(X)-Y+x_{n+1},\qquad z_n+V_n .
\]
Both tests are translates of $K$ or its reflection in the
variable of integration. The other factors, $R_{j,n+1}$ and
$R_{i,n}$ in turn, have $L^1$ norm at most $C_hD_a$. Hence
\[
 \left|F_{n+1}^{ij}-\iint K(z_n+V_n)D_n\,dX\,dY\right|
 \le C_hD_a
 \left(R(Y_{i,n}+Y_{j,n})+\frac{D_a}R\right).
\]
Since $|V_n|\le C_h$ and $\|K''\|_\infty\le1/R$,
\[
 |K(z_n+V_n)-K(z_n)-K'(z_n)V_n|\le C_h/R .
\]
Use the two bounds on $D_n$ and $D_n-V_nm_i m_j$ to obtain
\[
 \iint K'(z_n)m_i m_j V_n^2\,dX\,dY
 \le F_{n+1}^{ij}-F_n^{ij}+C_hD_a
 \left(R(Y_{i,n}+Y_{j,n})+\frac{D_a}R\right)
\]
after increasing $C_h$. Sum over $n<N$ and use
$\max_n|F_n^{ij}|\le C_h RD_a^2$ and \eqref{c33:bad} to obtain
\begin{equation}\label{c33:square}
 \sum_{n<N}\iint K'(z_n)m_i m_j V_n^2\,dX\,dY
 \le C_h(R+N/R)D_a^2 .
\end{equation}
Choose $\zeta>0$ so that
\[
 \zeta<c_0\gamma/2,\qquad \zeta\sqrt h\le1,\qquad
 q\exp\big(\zeta h\max_{i,j}|\lambda_i-\lambda_j|\big)\le\sqrt q .
\]
Fix such $\zeta$, independent of $S$, and let $R=L/(\zeta\sqrt h)$. Since
$\sum_{n<N}\|m_i\|_1\|m_j\|_1\le C_hND_a^2$, $R\asymp_hk^2$ and $N\le k^4$,
\eqref{c33:square} and Cauchy--Schwarz give
\[
 \sum_{n<N}\iint K'(z_n)m_i m_j |V_n|\,dX\,dY
 \le C_h\sqrt{N(R+N/R)}\,D_a^2
 \le C_h k^3D_a^2 ,
\]
since $\sum_{n<N}\|m_i\|_1\|m_j\|_1\le C_h ND_a^2$,
$R\asymp_h k^2$ and $N\le k^4$. Adding
$\sum_{n<N}\|D_n-V_nm_im_j\|_1+\|D_N\|_1\le C_hD_a^2$
and using \eqref{kg11-factor}, we obtain
\begin{equation}\label{kg35:zero}
 \sum_{n\le N}\iint e^{-|z_n|/R}|(u_{ij,n})_{00}|\,dX\,dY
 \le \sum_{n\le N}\iint\frac{|(u_{ij,n})_{00}|}{1+(z_n/R)^2}\,dX\,dY
 \le C_h k^3D_a^2 .
\end{equation}

\emph{The kinetic samples.}
Retain the weight $K'$ in \eqref{kg35:zero}. For the ordered
pair $(i,j)$ put $W_n(l)=K'(l_1-l_2+x_n)$, $l\in\mathbb Z^2$.
Since $|(\log K')'|\le1/R$, for $r\le n$
\[
 \frac{W_n(l)}{W_r(l')}\le
 \exp\!\left(\frac{|l-l'|_1}{R}
      +\frac{\zeta h}{L}|\lambda_i-\lambda_j|(n-r)\right),
 \qquad
 W_r(l')\le e\,K'(z_r)\quad\text{on }I_{l'} .
\]
Thus $q^{n-r}e^{-2|l-l'|_1}W_n(l)\le
q^{(n-r)/2}e^{-|l-l'|_1}W_r(l')$.
For the array $G_{ij}$ of \eqref{eq:pair-array}, scaled as
in \eqref{def-sample-vector}, apply \eqref{est-sample-direction}
in direction $e_{00}$. Sum \eqref{def-past-direction} first in
$l,n$ and use \eqref{est:total-direction} to obtain
\[
 \begin{aligned}
 \sum_{n=0}^N\sum_l W_n(l)\|(G_{ij,n})_{00}(0)\|_{L^2(I_l)}
 &\le C\sum_{r=0}^N\iint K'(z_r)|(u_{ij,r})_{00}|\,dX\,dY
       +C_h B_a\mathcal Z_a\\
 &\le C_h k^3D_a^2
 \end{aligned}
\]
by \eqref{kg35:zero}, \eqref{new:budget} and \eqref{new:inject}.

In the $y$ variables write $\|H\|_{I_l}$ for the $L^2(I_l;\HH^{\otimes2})$
norm and put
\[
 \mathcal N(H)=\sum_{l\in\mathbb Z^2}K'\big((l_1-l_2)/\sqrt h\big)\|H\|_{I_l}.
\]
If the image of the scaled cell $I_{l'}$ meets $I_l$, then
$|(l_1-l_2)/\sqrt h-(l'_1-l'_2+x_n)|\le1+h^{-1/2}$.
By Cauchy--Schwarz over at most $(\sqrt h+2)^2$ intersections
and the scaling in \eqref{eq-scaled-frame} and \eqref{def-sample-vector},
\[
 \mathcal N(G_{ij}^{00}(t_n))\le
 e^2(\sqrt h+2)h^{-1/2}
 \sum_{l'}W_n(l')\|(G_{ij,n})_{00}(0)\|_{L^2(I_{l'})}.
\]
Summing \eqref{eq:pair-array} over all ordered pairs gives
$\sum_{i,j}G_{ij}^{00}=(\sum_i A_i[1])\wedge(\sum_j A_j[z])$.
Thus for any constant $\sigma$, \eqref{eq-recover-columns} gives
\[
 \begin{aligned}
 a\wedge d
 &=\sum_{i,j}G_{ij}^{00}+\widetilde a\wedge(d-\sigma a)
   +\Big(\sum_i A_i[1]\Big)\wedge
       (\widetilde d-\sigma\widetilde a+T_\kappa\flux_\perp \widetilde a).
 \end{aligned}
\]
Indeed, $\sum_i A_i[1]=a-\widetilde a$, so the two terms in $\sigma$ cancel.
By $\mathcal N(f\wedge g)\le2|f|_0|g|_0$, \eqref{est:sample-layers},
\eqref{new:recover} and \eqref{new:inject}, the last two terms
summed over the samples cost at most
\[
 C_\kappa\big(D_aB_{d-\sigma a}+B_a(D_{d-\sigma a}+D_a)\big)
 \le C_h D_a(D_{d-\sigma a}+D_a).
\]
Hence
\begin{equation}\label{kg35:sample}
 B_p=\mathcal N([a,d](t_p,t_p)),\qquad
 \sum_{p=0}^N B_p\le C_h\Big(k^3D_a^2+D_a\inf_{\sigma\in\R}D_{d-\sigma a}\Big).
\end{equation}

\emph{Two independent times.}
The two slots are evaluated at $s$ and $t$, respectively. Set
\[
 \mathcal N_{nm}(H)=\sum_{l\in\mathbb Z^2}
 K'\big((l_1-l_2)/\sqrt h\big)
 \sup_{(s,t)\in J_n\times J_m}\|H(s,t)\|_{I_l}.
\]
We claim
\begin{equation}\label{kg35:two}
 \sum_{n,m=0}^N e^{-2\gamma h|n-m|}
 \left(\mathcal N_{nm}([a,d])+
       \sum_{i,j,P,Q}\mathcal N_{nm}([A,D^*])\right)
 \le C_h\sum_{p=0}^N B_p .
\end{equation}

Insert $P(z)$ in the contour integral of \eqref{duhamel-outer}
and denote the resulting kernel by $\mathcal K_i^P$.
For $u\le s$, $v\le t$, \eqref{est-two-flows} gives
\[
 \begin{aligned}
 \|E_0(s,u)\otimes E_0(t,v)\|_{I_{l'}\to I_l}
 &\le C e^{-c_0\gamma|l-l'|_1}e^{\gamma(s-u+t-v)},\\
 \|\mathcal K_i^P(s,u)\M\otimes\mathcal K_j^Q(t,v)\M\|_{I_{l'}\to I_l}
 &\le C_h e^{-c_0\gamma|l-l'|_1}e^{-16\gamma(s-u+t-v)} .
 \end{aligned}
\]
Use $e^{\pm c_0\gamma y_\alpha}$ with the sign of
$l_\alpha-l'_\alpha$ in each slot and multiply the operator
norms. The spatial kernel remains summable since
\[
 \frac{K'((l_1-l_2)/\sqrt h)}{K'((l'_1-l'_2)/\sqrt h)}
 e^{-c_0\gamma|l-l'|_1}
 \le e^{-(c_0\gamma-\zeta/L)|l-l'|_1}
 \le e^{-c_0\gamma|l-l'|_1/2}.
\]

For $(s,t)\in J_n\times J_m$ take $p=\min(n,m)$.
By \eqref{eqtn-linearized}, with no sources or jumps,
\[
 [a,d](s,t)=(E_0(s,t_p)\otimes E_0(t,t_p))[a,d](t_p,t_p).
\]
Since $s+t-2t_p\le h(2+|n-m|)$, the first bound gives
\[
 \mathcal N_{nm}([a,d])\le C_h e^{\gamma h|n-m|} B_{\min(n,m)} .
\]

In \eqref{duhamel-outer} the polynomials stay in their slots.
Thus
\[
 \begin{aligned}
 {}[A,D^*](s,t)
 &= A_i[P](s)\otimes D_j^*[Q](t)-D_i^*[P](s)\otimes A_j[Q](t)\\
 &=\int_0^s\!\int_0^t
 \big(\mathcal K_i^P(s,u)\M\otimes\mathcal K_j^Q(t,v)\M\big)
 [a,d](u,v)\,dv\,du .
 \end{aligned}
\]
Split the integral over $J_r\times J_{r'}$ with $r\le n$, $r'\le m$,
intersected with the integration rectangle. Each piece has area
at most $h^2$ and $s-u+t-v\ge h(n-r+m-r'-2)$ there.
Minkowski's inequality on each output cell, followed by the
supremum on $J_n\times J_m$ and spatial summation, gives
\[
 \mathcal N_{nm}([A,D^*])\le C_h
 \sum_{r\le n,\,r'\le m} e^{-16\gamma h(n-r+m-r')}
                         \mathcal N_{rr'}([a,d]).
\]
Since $|r-r'|\le |n-m|+n-r+m-r'$, grouping by $p=\min(r,r')$ yields
\begin{equation}\label{kg35:lag}
 \mathcal N_{nm}([A,D^*])\le
 C_h e^{\gamma h|n-m|}
 \sum_{p\le\min(n,m)}e^{-15\gamma h(\min(n,m)-p)}B_p .
\end{equation}
Indeed, either $r=p$ or $r'=p$, so
\[
 \sum_{\substack{r\le n,\ r'\le m\\\min(r,r')=p}}
 e^{-15\gamma h(n-r+m-r')}
 \le\frac{e^{-15\gamma h(n-p)}+e^{-15\gamma h(m-p)}}
          {1-e^{-15\gamma h}} .
\]
For fixed $p$,
\[
 \sum_{n,m\ge p} e^{-\gamma h|n-m|-15\gamma h(\min(n,m)-p)}
 =\frac{1+e^{-\gamma h}}{(1-e^{-\gamma h})(1-e^{-15\gamma h})}.
\]
This proves \eqref{kg35:two} for both terms.
The input boundaries have measure zero. All output suprema
include the continuous traces, even when $J_N=\{S\}$.
On $|l_1-l_2|\le C_0 L$ the weight is at least
$(1+\zeta^2 C_0^2)^{-1}$. Restricting to $m=n$, $t=s$ in
\eqref{kg35:two}, we obtain \eqref{c33:meso} from \eqref{kg35:sample}.
\end{proof}

\medskip
\noindent\emph{Remark (Necessity of the mixed derivative cost).}
The bound $C_hD_a^2$ fails even for $S=1$, $C_0=0$ and constant
initial moments. Take $0\ne\chi\in C_c^\infty(I_0)$.
For $M>2$ let $g_M$ be the sum of two smooth, transversely even
unit vectors in $\HH$ with zero moments, supported in the unit
balls about $\pm M e_1$, respectively. Normalized third
$\xi_1$-derivatives of bumps suffice. Set
\[
 F^{\rm in}=\mu+\delta\chi g_M .
\]
For each $M$ choose $\delta>0$ so small that $F^{\rm in}\ge\mu/2$,
Theorem~\ref{global:energy} applies and
$\delta\|Q(g_M,g_M)\|_\HH\le1$. Here $Q(g_M,g_M)$ is bounded and compactly supported by energy conservation. By \eqref{eq:linearization} and
\eqref{eq_null}, $D_a\asymp\delta$ and $D_d\le C M\delta$.
At $s=0$ project each spatial slot on $I_0$ onto $\chi'/\|\chi'\|_2$.
Since $\chi'\perp\chi,\chi^2$, both collision terms vanish under
this projection. Thus
\[
 \begin{aligned}
 {}\|[a,d]\|_{0,0}
 &\ge \delta^2\|\chi'\|_2^2\,
       \|g_M\wedge(\xi_1g_M)\|_{\HH^{\otimes2}}\\
 &\ge (2M-2)\delta^2\|\chi'\|_2^2 ,
 \end{aligned}
\]
by restricting the velocities to opposite balls. The same projection
on $d(0)-\sigma a(0)$ gives
\[
 D_{d-\sigma a}\ge\delta\|\chi'\|_2\|(\xi_1-\sigma)g_M\|_\HH
 \ge (M-1)\delta\|\chi'\|_2 .
\]
Thus the mixed term in \eqref{c33:meso} has the correct order $M\delta^2$.

\subsection{The derivative of the dilation}

Let $g$ be the continuous column with zero initial value and source
$bQ(F,F)$. Define $f$ and the centered outputs by
\begin{align}
 f&=b(ya-sd)-g,\qquad L_Fg=b(\xi_1a-d),\qquad g(0)=0,
 \label{c33:dilation}\\
 G_i[p]&=b(yA_i[p]-sD_i^*[p])-f_i[p],\notag\\
 Z_i^G[p]&=b(yZ_i^a[p]-sZ_i^d[p])-Z_i^f[p].\notag
\end{align}
Thus $L_Ff=0$ and $f(0)=bya(0)$. We interpret the lifts of $f$
locally, as justified below. Put
$Z_G=\sum_{i,p}\int_0^S|Z_i^G[p]|_0\,ds$, with
$p=1,\sqrt h(z-\lambda_i)$ and their products by $z$.

For $r=y_2-y_1$ let $\lambda(r)=\max(-2L,\min(r,2L))$ and set
\begin{equation}\label{c33:pair}
 \mathsf B_U=[U,G]-b\lambda(r)\mathsf S_U,\qquad
 \mathsf S_U=(U_1 A_2+A_1 U_2)/2,\qquad U=A,D^* .
\end{equation}
Define $\mathsf B_u,\mathsf S_u$ with $(u,g,a)$ in place of
$(U,G,A)$, $u=a,d$. Write $\mathcal I_{\rm cent}$ for the sum in
\eqref{new:W} with the alternating tensor replaced in turn by
$\mathsf B_a$ and $\mathsf B_d$. For a traveling profile, $d=\sigma a$ and $b(ya-sd)=b(y-\sigma s)a$, whose
contribution to $[a,\cdot]$ is $b[a,(y-\sigma s)a]=b\,r\,\mathsf S_a$. The
subtraction in \eqref{c33:pair} removes it for $|r|\le2L$.

\begin{lemma}\label{c33:center}
For every solution in Theorem~\ref{global:energy} with
$\mathfrak n(F^{\rm in})$ sufficiently small and every $S>0$,
\begin{equation}\label{c33:centerest}
 Z_G\le C_h(bD_*+D_*B_g+\mathcal I_{\rm cent}),\qquad
 \sup_n\sum_{i,p}\|G_i[p]\|_{J_n}\le C_h(B_g+bD_*).
\end{equation}
The block norm is that of \eqref{local:history} in one slot.
For \eqref{eq-preparation} with $\ell\ge\ell_0\eps$ one may
replace $D_*$ by $\TV_x(U_0)$.
\end{lemma}
\begin{proof}
By \eqref{new:genclass} and \eqref{kg32:stop}, \eqref{new:stop}
holds on every strip. Here $D_*=D_a+D_d$ by \eqref{kg31:entry},
so the last assertion follows from \eqref{prepared:cost}.
By \eqref{global:inter},
\eqref{new:intrinsicest} and $|\xi_1|\le C\nu$,
\[
 X_1(a)+X_1(d)+\mathcal Z_a+\mathcal Z_d\le CD_*,
 \qquad D_g\le Cb(1+S)D_* .
\]
By \eqref{new:inject} and \eqref{new:recover}, these bounds give
$X_1(g)+B_g+\mathcal Z_g<\infty$ and $B_a+B_d\le CD_*$.
Only finiteness of the bounds for $g$ is needed here.

\emph{Localization.}
Take $\eta\in C_c^\infty(\R)$ equal to one near zero and
$f_R=\eta(y/R)f$. For each $c=(l,j)$ of \eqref{w-local},
\[
 L_Ff_R=R^{-1}\xi_1\eta'(y/R)f,\qquad
 \|w_c(f_R-f)\|_{\mathcal B_{\rm tr}}+D_c(f_R-f)\longrightarrow0 .
\]
Indeed, $\|f\|_{\mathcal B(\Omega_{lj})}\le C_S(1+|j|)$ and
$\xi_1:\mathcal V\to\mathcal V'$ is bounded. The same majorant
gives $B_c(f_R-f)\to0$. By \eqref{eqtn_lift}, \eqref{est_damped},
\eqref{est_absorb} and \eqref{eq-resolvent-trace}, the lifts and
layers converge with weight $w_c$, uniformly on the contours.
Applying the same estimate to the difference of two cutoffs shows that
the limits do not depend on the cutoff.
For the commutator in \eqref{new:pulse} use $w_c^2$ and
\eqref{est:cellproduct} on the two weighted factors.
Hence \eqref{new:rank} and \eqref{new:Zlaw} hold for $f$, and for every fixed linear
combination of $f,a,d$, on each cell.
The estimate preceding \eqref{kg28:restart} gives homogeneous
propagation in the weight $\chi_j$, since $\chi_j L_F f_R\to0$
in $L^2_{s,y}\mathcal V'$.

On each $I_j$ the same weighted estimates give, uniformly in $R\ge1$,
\[
 \sup_s\big(\|(f_R)_i[p](s)\|_{L^2(I_j;\HH)}
   +\|V_i^{f_R}[p](s)\|_{L^2(I_j)}+\|Z_i^{f_R}[p](s)\|_{L^2(I_j)}\big)
 \le C_{S,h}(1+|j|).
\]
Hence \eqref{duhamel-outer} and \eqref{duhamel-inner} pass to the
limit on each output cell by the exponential decay in
\eqref{est-two-flows}.

Let $K$ act on moments as in \eqref{duhamel-outer} with
$p(z)$ inserted in the contour integral. The integrand for $G_i[p](s)$ is
\[
 K(s,v)\M g(v)+b[y,K(s,v)]\M a(v)-b(s-v)K(s,v)\M d(v).
\]
Subtracting $q$ from both multipliers on $I_j\times I_q$ gives
$\|[y,K]_{jq}\|\le(2+|j-q|)\|K_{jq}\|$. By \eqref{est_history_cell}
and its proof, the block norm is bounded by
\[
 C_h\int_0^{\sup J_n}e^{-8\gamma(t_n-v)_+}
  (|g(v)|_0+b|a(v)|_0+b|d(v)|_0)\,dv
 \le C_h(B_g+bD_*).
\]

\emph{The common sample.}
At fixed $c=(l,j)$ use the homogeneous column
\[
 g^c=b(ja-ld)-f=g+b((j-y)a+(s-l)d).
\]
By \eqref{w-local} and $g^c(0)=b((j-y)a(0)-ld(0))$,
\[
 \sup_l\sum_j B_c(g^c)\le C(B_g+bD_*),\qquad
 \sum_c D_c(g^c)\le CbD_* .
\]
Indeed, the linear factors and their first derivatives cost at most
half the exponential in each weight.

For $u=a,d$ propagate both slots from
$t_m=h\lfloor\min(s,s')/h\rfloor$. As in \eqref{local:twotimes},
\[
 I_c(u,g^c)\le C_h\sum_{t_m<S}e^{-2\gamma|t_m-l|}
 \|(\chi_j\otimes\chi_j)[u,g^c](t_m,t_m)\|_{L^2}.
\]
In fact, $s+s'-2t_m\le 2h+|s-s'|$, so \eqref{est:restart}
leaves $C_he^{-3\gamma(|s-l|+|s'-l|)}$ in time. Integrate on
$\min(s,s')\in J_m$, using $|t_m-l|\le h+|\min(s,s')-l|$.
At $t=t_m$,
\begin{equation}\label{c33:freeze}
 [u,g^c]=\mathsf B_u+b(\lambda(r)-r)\mathsf S_u
  +b\big(j-(y_1+y_2)/2\big)[u,a]+b(t-l)[u,d].
\end{equation}
Since $\sup_{I_i}\chi_j\le Ce^{-2\vartheta_*|i-j|}$, we use
\[
 \sum_j(1+|j-i|+|j-i'|)e^{-2\vartheta_*(|j-i|+|j-i'|)}
 \le C(1+|i-i'|)^2e^{-2\vartheta_*|i-i'|} .
\]
On $I_i\times I_{i'}$, $|\lambda(r)-r|=(|r|-2L)_+$
vanishes for $|i-i'|\le2L-1$ and is at most $1+|i-i'|$.
Summing first in $l,j$ and using $1+S=L^2$ yields
\[
 \sum_{c,u}I_c(u,g^c)
 \le C_h\big(\mathcal I_{\rm cent}+bW(a,d)+b(1+S)e^{-c_h L}D_*^2\big)
 \le C_h(\mathcal I_{\rm cent}+bD_*^2).
\]

\emph{The transport measure.}
Write $C_z[v]$ for the commutator in \eqref{new:pulse}.
Since $g^c,a,d$ are continuous homogeneous columns, there are no jumps
or residuals. The local bound in the proof of
\eqref{new:layers} and \eqref{est_damped}, \eqref{est_absorb}
applied to \eqref{new:pulse} give
\begin{equation}\label{kg34:fixed}
 \begin{aligned}
 \sum_c\big(\|w_c\widetilde{g^c}\|_{\mathcal B_{\rm tr}}
    +\sup_z\|w_c\widetilde{g^c}_z\|_{\mathcal B_{\rm tr}}\big)&\le CbD_*,\\
 \sum_c\sup_z\|w_c^2 C_z[g^c]\|_{\mathcal B_{\rm tr}}
 &\le C_h(bD_*+D_*B_g+\mathcal I_{\rm cent}).
 \end{aligned}
\end{equation}
Indeed, the traces cost $C\sum_cD_c(g^c)$. Besides the interactions,
\eqref{new:rank} costs at most
\[
 C\sum_{c,u}\big(D_c(u)(B_c(g^c)+D_c(g^c))+B_c(u)D_c(g^c)\big)
 \le CD_*(B_g+bD_*)
\]
by \eqref{new:weights}. All bounds precede the contour integration.

Fix $i,p$ and denote the measure in \eqref{new:Zlaw} by $\sigma[v]$.
Let $|\sigma|_c$ be its variation on $[l,l+1)\cap[0,S)$ in $L^2(I_j)$.
By \eqref{kg26:measure}, \eqref{kg34:fixed} and, for $a,d$,
\eqref{kg26:center} and \eqref{global:inter},
\[
 \sum_c|\sigma[g^c]|_c\le C_h(bD_*+D_*B_g+\mathcal I_{\rm cent}),\qquad
 \sum_c(|\sigma[a]|_c+|\sigma[d]|_c)\le C_hD_* .
\]
Extend by zero to the past. Suppressing $i,p$, differentiation
before restricting to cells gives
\[
 (\partial_s+\DF\partial_y+\kappa)Z^G
 =b(y\sigma[a]-s\sigma[d])-\sigma[f]+b(\DF Z^a-Z^d)\,ds .
\]
The atom vanishes since $s\delta_0=0$ and
$p(\lambda_i)r_il_i\M(bya(0)-f(0))=0$.
On cell $c$ the first three terms equal
$\sigma[g^c]+b((y-j)\sigma[a]-(s-l)\sigma[d])$.
The causal solution is unique by translation along the three characteristics.
For a measure source $d\zeta(v)$ extended by zero to the past,
the causal solution is $\int_{[0,s]}e^{-\kappa(s-v)}T_{s-v}\,d\zeta(v)$,
where $T$ translates along those characteristics. Translation costs at most
a bounded factor in $|\cdot|_0$, including the fixed characteristic
projections. The time integral of this norm is at most
$C\kappa^{-1}$ times the variation of the source, including its initial atom.
Applying this to the preceding balance gives
\[
 Z_G\le C_h\left(\sum_{i,p,c}|\sigma_i^{g^c}[p]|_c+
 b(D_*+\mathcal Z_a+\mathcal Z_d)\right).
\]
This proves \eqref{c33:centerest}.
\end{proof}

\subsection{Propagation of the centered products}

For each family or ordered pair of families, insert
$p_{i_\alpha,\beta_\alpha}$ in slot $\alpha$ as in
Subsection~\ref{sec-directions}. Use the arrays
\begin{equation}\label{c33:arrays}
 (G,bkA,bkD^*),\qquad
 \big(\mathsf B_U,(b/k)\lambda(r)\mathsf S_U,bk[A,D^*]\big)
 \quad(U=A,D^*).
\end{equation}
The last two copies are auxiliary. Write $\mathcal U_n$ and $u_n$
for the scaled array and its smoothed moment in \eqref{def-sample-vector}. All lifts vanish at zero.
For equal families each $00$ component of a pair is odd under
interchange of the two slots, since $\mathsf S_U$ is symmetric
and $\lambda$ is odd. This persists under scaling and smoothing.

Put $\psi(r)=r-\lambda(r)$. For $D\ge|r-r'|$,
\begin{equation}\label{c33:cut}
 |\lambda(r)-\lambda(r')|\le D,\qquad
 |\psi(r)-\psi(r')|\le D\frac{|\lambda(r')|+D}{2L}.
\end{equation}
Indeed, both functions are $1$-Lipschitz, and $\psi(r)\ne\psi(r')$ forces
$|\lambda(r')|+D\ge2L$. Note $b/k=(1+S)^{-1}$ and $(b/k)\|\lambda\|_\infty=2bk$. Let
\[
 E_1=Z_G+D_*,\qquad E_2=D_*(Z_G+B_g+D_*).
\]

\begin{lemma}\label{c33:prop}
Fix $\iota>0$ as in Lemma~\ref{c33:aux}. For $h$ sufficiently
large and $\mathfrak n(F^{\rm in})$ sufficiently small, the
solution of Theorem~\ref{global:energy} has the following property
on every $[0,S]$. The smoothed arrays $u_n$ from \eqref{c33:arrays}
satisfy the hypotheses of Lemma~\ref{c33:aux} with
$r_{nj}=(C_h/k)P^o_{nj}$. In \textup{(iii)} every predecessor
is admissible with the additional error $r_{nj}$ alone.
The same errors $Z_{nj}$ can be chosen to satisfy
\begin{equation}\label{c33:back}
 \|\mathcal U_n(0)\|_{L^2(I_j)}
 \le C_h P^+_{nj}+Z_{nj}\quad(0\le n\le N),\qquad
 \sum_{n\le N,j} Z_{nj}\le C_h E_m .
\end{equation}
Here $m\in\{1,2\}$ is the order of the array.
For \eqref{eq-preparation} with $\ell\ge\ell_0\eps$ one may replace
$D_*$ by $\TV_x(U_0)$ in $E_m$.
\end{lemma}

\begin{proof}
Choose $h$ large enough that $\sqrt h|\lambda_i-\lambda_j|\ge1$
for $i\ne j$.

\emph{The flux correction.}
By \eqref{c33:dilation} and \eqref{eq:forced-lifts},
\[
 L_FG_i[p]=\kappa\DM Z_i^G[p]+b(\xi_1 A_i[p]-D_i^*[p]).
\]
The identity \eqref{eqtn_flux_link} holds for $G_i$ with $Z_i^G$
by linearity at the output. Since
$\M d=\mathcal A_\kappa\M a+\flux_\perp \widetilde a$ by \eqref{new:res},
\[
 D_i^*[p]-A_i[zp]
 =T_\kappa p(\mathcal A_\kappa)\Pi_i\flux_\perp \widetilde a
 =\frac1{2\pi\mathrm i}\int_{\Gamma_i}p(z)\widetilde a_z\,dz .
\]
Here we used $[\Pi_i,\mathcal A_\kappa]=0$ and, in \eqref{Riesz-projections},
$T_{\kappa,z}\flux_\perp \widetilde a=\widetilde a_z-\widetilde a$ and $\oint_{\Gamma_i}p(z)\,dz=0$. By
\eqref{eqtn_flux_link},
\begin{equation}\label{c33:moment}
 \M(\xi_1 A_i[p]-D_i^*[p])
 =Z_i^a[zp]-\DF Z_i^a[p]
 -\frac1{2\pi\mathrm i}\int_{\Gamma_i}p(z)\M \widetilde a_z\,dz .
\end{equation}
Restricting each weight in \eqref{new:layers} to its own cell
and using \eqref{new:inject} for $a$, we obtain
\[
 \int_0^S|\M(\xi_1 A_i[p]-D_i^*[p])|_0\,ds
 \le C_h\left(\mathcal Z_a+\sup_{z\in\Gamma_i}
                   \int_0^S|\widetilde a_z|_0\,ds\right)\le C_hD_a .
\]

\emph{The pair balance.}
Write $v=\xi_1$ and $v_\alpha=\xi_1^{(\alpha)}$.
Each factor has moment in $W^{1,1}_sL^2_{\rm loc}$, by its equation and the local
$H^1_y$ bound on its flux; hence the product balances hold at independent positions,
and multiplying the balance for $\mathsf S_U$ by the Lipschitz function $\lambda(r)$
adds the term
\[
 (v_1\partial_{y_1}+v_2\partial_{y_2})\lambda(r)
 =(v_2-v_1)\one_{\{|r|<2L\}} .
\]
Apart from the terms containing $Z$, the three sources are
$b\mathbf l$ applied to
\begin{equation}\label{c33:prodsource}
 \left(
 [U,vA-D^*]-\lambda'(v_2-v_1)\mathsf S_U,\quad
 k^{-1}\lambda'(v_2-v_1)\mathsf S_U,\quad 0
 \right).
\end{equation}
Here the velocity in $vA$ acts in the slot of $A$.

On the whole plane, \eqref{c33:moment} and \eqref{est-projected-partner}
give
\[
 \int_0^S\|\mathbf l[U,vA-D^*]\|_{L^1_{y_1,y_2}}\,ds
 \le C_hD_*D_a .
\]
For instance the first product becomes
$(l_{i_1}\M U_1)\otimes(l_{i_2}\M(v_2 A_2-D_2^*))$
before taking absolute values.
On $|r|<2L$ the first entry of \eqref{c33:prodsource} is
\[
 \tfrac12(v_1+v_2)[U,A]-[U,D^*]
 =
 \begin{cases}
 -[A,D^*],&U=A,\\
 -\tfrac12(v_1+v_2)[A,D^*],&U=D^* .
 \end{cases}
\]
The rows $\mathbf l$ and $\mathbf l v_\alpha$ are bounded on
$\HH^{\otimes2}$. The strip meets only cells with $|j-j'|\le3L$.
Hence the $L^1_{s,y_1,y_2}$ norm of the projected first entry
on the strip is at most $C_h(k^3D_a^2+D_aD_d)$ by
\eqref{c33:meso} with $C_0=3$, $\sigma=0$ and $|J_n|\le h$.
The first entry plus $k$ times the second equals $[U,vA-D^*]$.
Thus, including $b$, the two integrated costs are bounded by
\[
 C_h(D_a^2+bD_aD_*),\qquad C_h k^{-1}(D_a^2+bD_aD_*),
\]
respectively.

\emph{Passage to the heat balance.}
To form the remaining terms of $\varphi_n$ in \eqref{eq:scaled-laws},
replace one moment at a time by $h\kappa l_i Z_i[p]$, using the
defect of that factor. For $\psi_{n,\alpha,\beta}$ only slot
$\alpha$ changes. By \eqref{eq:two-moment-laws} its error is
$\sqrt h\,l_i Z_i[z-\lambda_i]=l_i Z_i[p_{i,1}]$.
Keep all multipliers inside the half heat step and use
\[
 \sum_j\|e^{\Delta_{\mathfrak D}/2}w\|_{L^\infty(I_j)}
 \le C\|w\|_1 .
\]
The spatial Jacobian cancels $h^{m/2}$, and $d\tau=ds/h$ leaves
$\kappa$ and $h^{-1/2}$ on the respective defects $Z_i[p]$
and $Z_i[z-\lambda_i]$.
By \eqref{new:inject}, \eqref{est-projected-partner} and
\eqref{c33:centerest}, the total contributions containing a defect,
including the adjacent errors, are bounded by
\[
 \begin{array}{ll}
 C_h(Z_G+bkD_*), &m=1,\\
 C_h\big(D_* Z_G+(B_g+bD_*)D_*+b(L+k)D_aD_*\big), &m=2 .
 \end{array}
\]
In the auxiliary pair components the multipliers are bounded by
$2bk$ and $bk$. Their total moment error, including
\eqref{c33:prodsource}, is therefore at most $C_h D_aD_*/k$.

Thus the source terms in \eqref{def-source-mass} satisfy
\[
 \sum_{n<N,j}\int_0^1\left(\|\varphi_n\|_{L^\infty(I_j)}
 +\sum_{\alpha,\beta:\,\beta_\alpha=0}
   \|\psi_{n,\alpha,\beta}\|_{L^\infty(I_j)}\right)d\tau\le C_h E_m .
\]
The kinetic arrays
are continuous in $L^2$ on each block by local continuity and
the summable cell suprema in \eqref{est-projected-partner} and
\eqref{c33:centerest}. The same bounds give spatial $L^1$ for
their moments and currents. Hence $u_n,\bar J_{n,\alpha}\in W^{1,1}$
by Gaussian smoothing. Since $\mathcal U_n(1)=\mathcal U_{n+1}(0)$
for $n<N$, integration as in \eqref{eq:directional-flux} gives
\eqref{eq:heat-balance} with the local source integral above.
This proves \textup{(i)}.

\emph{History with moving coefficients.}
Put $K^o_{nj}=\|\mathcal U_n^o(0)\|_{L^2(I_j)}$. Write
\[
 (H_{\rho,c}x)_{nj}=\sum_{p\le n}\rho^{n-p}
       \sum_{j'}e^{-c|j-j'|_1}x_{pj'} .
\]
For the unscaled array $\mathcal U$ put
\[
 \mathcal R_n(s)=\mathcal U(s)-
          \sum_{0\le p<n}\mathcal T_{np}(s)\mathcal U(t_p).
\]
After scaling as in \eqref{def-sample-vector}, the $L^\infty_\tau L^2(I_j)$
norm of $\mathcal R_n$ for $n<N$ is bounded by
\begin{equation}\label{c33:history}
 z_{nj}+C_h k^{-1}(H_{q/8,8}K^o)_{nj},\qquad
 z_{nj}\ge0,\qquad \sum_{n<N,j}z_{nj}\le C_h E_m .
\end{equation}
Only $p<n$ is needed in the history term.
For the auxiliary copies alone the bound is $z_{nj}$.

\emph{The two replacements.}
Keep the multipliers at the output $(s,y)$. For a field or defect
at time $v$ in the $G$ slot, $X^G=b(yX^a-vX^d)-X^f$, whence
\begin{equation}\label{c33:rowD}
 byP X^a-bsP X^d-P X^f
 =P X^G+b[y,P]X^a-b(s-v)P X^d .
\end{equation}
Here $P$ acts from time $v$ to $s$. For $P_{ij}=\one_{I_i}P\one_{I_j}$,
subtracting $j$ from both multipliers gives
$\|[y,P]_{ij}\|\le(2+|i-j|)\|P_{ij}\|$.
As in Lemma~\ref{c33:center}, combine the three terms on each
cell before summing.

Write $g_\alpha$ for a lift of $a,d$ or $f$ in slot $\alpha$
and $V_\alpha,Z_\alpha$ for its projected moment and defect.
Use the same operators for every polynomial,
\[
 K_\alpha(s,u)=(T_\kappa\Pi_{i_\alpha})(s,u),\qquad
 T_\alpha(v)=K_\alpha(s,u_\alpha)\M E_0(u_\alpha,v).
\]
First replace $V_\alpha$ by $\M g_\alpha$ in \eqref{duhamel-outer}.
The difference is $\int_0^s K_\alpha(s,v)Z_\alpha(v)\,dv$.
Next cut the product integral at $p=k_n(u)$ as in \eqref{eq-common-cut}.
By \eqref{duhamel-inner},
\[
 K_\alpha(s,u_\alpha)\M g_\alpha(u_\alpha)
 =T_\alpha(t_p)g_\alpha(t_p)+
   \kappa\int_{t_p}^{u_\alpha}T_\alpha(v)\DM Z_\alpha(v)\,dv .
\]
Retain the first term. At either replacement, if $Y_\alpha$ becomes
$R_\alpha$, expand
\[
 Y_1\otimes Y_2-R_1\otimes R_2
 =(Y_1-R_1)\otimes Y_2+R_1\otimes(Y_2-R_2).
\]
Each error contains one explicit defect. In the $G$ slot use
\eqref{c33:rowD} with $P=K_\alpha(s,v)$ or $\kappa T_\alpha(v)\DM$
for a defect, and with $K_\alpha(s,u_\alpha)\M$ or $T_\alpha(t_p)$
for a propagated partner, at time $u_\alpha$ or $t_p$, respectively.
The retained products give \eqref{eq:history-block} with multipliers
still at the output. For $n=0$ they vanish since all lifts start at zero.

\emph{Summing the defects.}
Over the polynomials in \eqref{c33:arrays} put
\[
 \begin{aligned}
 z_0(v)&=\sum_{i,P}(|Z_i^a[P](v)|_0+|Z_i^d[P](v)|_0),
 & z_g(v)&=\sum_{i,P}|Z_i^G[P](v)|_0,\\
 D_1&=z_g+bkz_0,
 & D_2&=D_*z_g+(B_g+bL D_*)z_0 .
 \end{aligned}
\]
By \eqref{new:inject}, $\int_0^S z_0\le C_hD_*$, so
$\int_0^S D_m\le C_h E_m$.
To see why these densities suffice, \eqref{c33:rowD} gives
$z_g+bz_0$ for a $G$ defect apart from the kernel and its first
space and time factors. In a pair the partner then costs $C_hD_*$.
A $G$ partner costs $C_h(B_g+bD_*)$ against $z_0$, by
\eqref{est-projected-partner} and \eqref{c33:centerest}.
All other terms carry factors bounded by $2bL$ for pairs and
$bk$ for singles.

For $v\le u_\alpha\le s\in J_n$, \eqref{est-two-flows} with the
same exponential weight on both operators gives
\[
 \|T_\alpha(v)_{ij}\|
 \le C e^{-c|i-j|-16\gamma(t_n-u_\alpha)_++\gamma(u_\alpha-v)} .
\]
The bound for $K_\alpha(s,u_\alpha)$ omits the last exponent.
The spatial commutator costs half the spatial exponent.
For the first replacement the factor $1+s-v$ in \eqref{c33:rowD}
is absorbed by reducing $16\gamma$ to $14\gamma$ in the kernel
decay. This also bounds the replaced partner by the same block
bound as the original one, since
$\int_0^{\sup J_n}e^{-14\gamma(t_n-v)_+}dv\le h+(14\gamma)^{-1}$.

For the second replacement let $\tau_\alpha=(t_n-u_\alpha)_+$.
The cut gives
\[
 (t_n-t_p-h)_+\le\max_\alpha\tau_\alpha,\qquad
 u_\alpha-t_p\le 2h+\max_\beta\tau_\beta-\tau_\alpha .
\]
In particular, $\sum_\alpha(u_\alpha-t_p)\le4h+\max_\alpha\tau_\alpha$
since $m\le2$. Even with two powers for the commutators below,
\[
 (1+\sup J_n-t_p)^2
 e^{-16\gamma\sum_\alpha\tau_\alpha+\gamma\sum_\alpha(u_\alpha-t_p)}
 \le C_h e^{-14\gamma\sum_\alpha\tau_\alpha}.
\]
Apply Minkowski's inequality at fixed $s$, take each cell supremum with
$u_\alpha\le s$, and sum the spatial exponentials. The resulting
bound for the second replacement in the norm of \eqref{local:history} is
\begin{equation}\label{kg34:cut}
 C_h\int_{[0,\sup J_n]^m} e^{-14\gamma\sum_\alpha\tau_\alpha}
       \int_{t_{k_n(u)}}^{\sup J_n}D_m(v)\,dv\,du
 \le C'_h\int_0^{\sup J_n}e^{-14\gamma(t_n-v)_+}D_m(v)\,dv .
\end{equation}
Indeed, at fixed $v$ the condition $t_p\le v$ implies
$\max_\alpha\tau_\alpha\ge(t_n-v-h)_+$. Apply
\eqref{est-lag-integral} on the whole box. The first replacement
has the same final bound. Since
\[
 \sup_{v\in[0,S]}\sum_{n:\,v\le\sup J_n} e^{-14\gamma(t_n-v)_+}
 \le 1+(1-e^{-14\gamma h})^{-1},
\]
both errors are summable, including on a last partial block.

\emph{Commutator at the common sample.}
For $p<n$ let $T=\mathcal T_{np}(s)$. Moving the multipliers to
$t_p$ costs $b[y,T]A(t_p)-b(s-t_p)TD^*(t_p)$ for the first
single component. For a pair, with $f_{\rm lift}$ denoting the
lifts of $f$, expand
\begin{equation}\label{c33:affine}
 \mathsf B_U=-[U,f_{\rm lift}]
 +b\big(\bar y[U,A]-s[U,D^*]+\psi(r)\mathsf S_U\big),
 \qquad \bar y=(y_1+y_2)/2 .
\end{equation}
The error in the first component is therefore
\begin{equation}\label{c33:extra}
 b[\bar y,T][U,A]-b(s-t_p)T[U,D^*]+b[\psi,T]\mathsf S_U ,
\end{equation}
with inputs at $t_p$. The other errors are
$(b/k)[\lambda,T]\mathsf S_U$ and zero. Both $[U,A]$ and
$[U,D^*]$ are zero or $\pm[A,D^*]$.

On physical cells $i,i'$ put $D'=4+|i-i'|_1+\sup J_n-t_p$.
For pairs let $r'$ minimize $|\lambda|$ over separations in
$\overline{I_{i'}}$ and put $m_{i'}=|\lambda(r')|$. On both cells
$|r-r'|\le D'$. Subtracting $\psi(r')$ and $\lambda(r')$ in the
respective commutators gives, by \eqref{c33:cut},
\begin{equation}\label{kg34:op}
 \|[\psi,T]_{ii'}\|
 \le C\|T_{ii'}\|D'(m_{i'}+D')/L,\qquad
 \|[\lambda,T]_{ii'}\|\le C D'\|T_{ii'}\| .
\end{equation}
Since $m_{i'}\|\mathsf S_U\|_{I_{i'}}\le
\|\lambda\mathsf S_U\|_{I_{i'}}$ and $b/L=(b/k)/k$, the full error
on this block is bounded by
\[
 C(D')^2\|T_{ii'}\|\left(k^{-1}\|\mathcal U^o(t_p)\|_{I_{i'}}
     +(b/k)\|\mathsf S_U(t_p)\|_{I_{i'}}\right).
\]
For the auxiliary copies only the last term occurs, and for singles only the first. By the preceding exponential
bound and \eqref{est-lag-integral} with threshold $(n-p-1)h$,
\[
 (D')^2\|T_{ii'}\|\le C_h
 e^{-c|i-i'|_1-14\gamma h(n-p-1)}
\]
with $c>0$ independent of $h$. Summing the last term of the error
first in $i,n$ and then in $i',p$ costs at most
$C_h(b/k)(1+S)D_*^2=C_h D_*^2$ by \eqref{est-projected-partner}.

During one block a moving cube of \eqref{eq-scaled-frame} stays in a box of side
$\sqrt h+h\max_i|\lambda_i|$, so each physical cell meets at most $C_h$ moving cubes
and conversely; the $L^2$ scaling factors $h^{\pm m/4}$ cancel for operators.
For output and input cubes $j,j'$ meeting $i,i'$,
\[
 \sqrt h\,|j-j'|_1\le |i-i'|_1+C\sqrt h+C h(n-p+1).
\]
For large $h$, $8/\sqrt h<c$ and
$14\gamma h-8C\sqrt h\ge\log(8/q)$. Hence the exponential bound
is at most $C_h e^{-8|j-j'|_1}(q/8)^{n-p}$.
This proves \eqref{c33:history} by bounded overlap.

\emph{From history to the step bounds.}
Write $e=(e',e^o)$ in the first and auxiliary copies. Put
\[
 K_{nj}(e)=\|e\cdot\mathcal U_n(0)\|_{L^2(I_j)},\qquad
 E_{nj}(e)=\mathfrak E_j(e\cdot\mathcal U_n),\qquad H=H_{q/4,6}.
\]
For the scaled remainder in \eqref{c33:history}, the kinetic
endpoint in \eqref{def_heat_errors} is local. All other terms
have at least half a heat step on the kinetic input. Convolve
the cell bounds with $C_h e^{-8|\cdot|_1}$. Since
$e^{-8|\cdot|_1}*e^{-8|\cdot|_1}\le C e^{-6|\cdot|_1}$, only
the first copy contributes a history term, bounded after contraction
by $\alpha_0|e'|HK^o$, $\alpha_0=C_h/k$.
Include the convolved summable errors and the source integrals
in \eqref{def-source-mass} in $z$. Set $z_{Nj}=0$.
Then $\sum_{n,j}z_{nj}\le C_h E_m$.

Hold $e$ fixed throughout the history. The same operator
\eqref{eq:history-block} acts on every entry, so its input at
$p<n$ contracts to $e\cdot\mathcal U_p(0)$ in the frame at $t_p$.
Apply \eqref{est-local-heat} with exponent $6$ and ratio $q/4$.
Together with \eqref{est:kinetic-return} this gives, for $n<N$,
\begin{equation}\label{c33:rec}
 \begin{aligned}
 E_{nj}(e)&\le \delta_0(HK(e))_{nj}+|e|z_{nj}
                        +\alpha_0|e'|(HK^o)_{nj},\\
 K_{n+1,j}(e)&\le C P_{nj}(e)+E_{nj}(e),\qquad K_{0j}(e)=0 .
 \end{aligned}
\end{equation}
Here $\delta_0=(4/q)(C_{6,q/4}h^{-1/2}+C_{6,h}\epsilon_F)$, with
$\epsilon_F$ as in \eqref{def-epsF}, since the lag in \eqref{est-local-heat} is $n-p-1$.
The second line uses only the Gaussian half step in \eqref{def_heat_errors}.

For $Y=H_{q,2}x$, $x\ge0$, summing the intermediate lags and
using the triangle inequality in space gives
\begin{equation}\label{kg37:dom}
 HY\le L_qY,\qquad L_q=\sum_{\ell\ge0}4^{-\ell}
                  \sum_{j\in\mathbb Z^m}e^{-4|j|_1},\qquad
 qY_n\le Y_{n+1}\quad(n<N).
\end{equation}
For $2\delta_0L_q\le q$ we have
\[
 K_{n+1}(e)\le C Y_n+\delta_0(HK(e))_n\quad(0\le n<N)
 \quad\Longrightarrow\quad K(e)\le(2C/q)Y .
\]
Indeed, if the conclusion holds through $n$, the right side is at
most $C(1+2\delta_0 L_q/q)Y_n\le(2C/q)Y_{n+1}$.

Set $\bar z=H_{q,2}z$. For $e'=0$ take $Y=P(e)+|e|\bar z$
in this induction and sum over auxiliary coordinate vectors.
This gives $K^o\le C(P^o+\bar z)$. Hence by \eqref{kg37:dom},
$HK^o\le C(P^o+\bar z)$. For arbitrary $e$ take
\[
 Y=P(e)+|e|\bar z+\alpha_0|e'|(P^o+\bar z).
\]
Now \eqref{c33:rec} gives $K(e)\le C Y$ through row $N$ and
\begin{equation}\label{c33:polar}
 E_{nj}(e)\le C\delta_0 P_{nj}(e)+C\alpha_0 |e'|P^o_{nj}
              +C(1+\alpha_0)|e|\bar z_{nj}.
\end{equation}
All unindexed constants here are independent of $h,k,S$.
No division by a directional mass occurs.

The endpoint moment and integrated current in \textup{(ii)} are
bounded together by $E_{nj}(e)$. For \textup{(iii)} take any
$\beta_\alpha=0$ and $\beta'=\beta^{(\alpha)}$ in the same copy. By \eqref{eq:scaled-laws},
\[
 \begin{aligned}
 &e^{\tau\Delta_{\mathfrak D}}
 (u_{n,\beta'}+\mathfrak D_{i_\alpha}\partial_\alpha u_{n,\beta})\\
 &\quad=(e^{\tau\Delta_{\mathfrak D}}u_n-u_{\mathcal U_n}(\tau))_{\beta'}
  +\big(J_\alpha[\mathcal U_n](\tau)
      +\mathfrak D_{i_\alpha}\partial_\alpha e^{\tau\Delta_{\mathfrak D}}u_n\big)_\beta
      -\psi_{n,\alpha,\beta}(\tau).
 \end{aligned}
\]
Apply $e^{(1-\tau)\Delta_{\mathfrak D}}$ and average over $0<\tau<1/2$.
Replacing $e^{\Delta_{\mathfrak D}}u_n$ by $u_{n+1}$ costs the two
endpoint errors in $W^{1,\infty}$. Thus
\[
 \|u_{n+1,\beta'}+\mathfrak D_{i_\alpha}\partial_\alpha u_{n+1,\beta}\|_{L^\infty(I_j)}
 \le C\sum_{j'}e^{-4|j-j'|_1}
 \big(E_{nj'}(e_{\beta'})+E_{nj'}(e_\beta)+z_{nj'}\big).
\]
By \eqref{est:weight-shift} from $n$ to $n+1$, applied also to
$P^o$ and $\bar z$, \eqref{c33:polar} gives the right side of
\eqref{est:adjacent-component} plus $r_{n+1,j}$, with
$C\delta_0$ in place of $\iota$. For both \textup{(ii)} and
\textup{(iii)} take
\[
 r=C\alpha_0 P^o,\qquad Z=C(1+\alpha_0)\bar z .
\]
At zero all components vanish. Since $z\le\bar z$, this $Z$ also
suffices in \textup{(i)}. Summing $K(e)\le CY$ over the coordinate
vectors gives \eqref{c33:back} after increasing $C$, since
$P^o\le CP^+$, $\sum\bar z\le C\sum z$ and
$\alpha_0\le C_h$ by \eqref{c33:scales}.

Choose $h$ large, then reduce the data radius using
\eqref{new:genclass} and \eqref{kg32:stop} to ensure \eqref{coef18},
$2\delta_0L_q\le q$ and $C\delta_0\le\iota$.
Lemma~\ref{c33:aux} allows every nonnegative coefficient of $P^o$.
For prepared data use \eqref{kg31:entry} and \eqref{prepared:cost}.
\end{proof}

\subsection{Closing the comparison}

\begin{lemma}[Passage to the Euler limit]\label{kg150:passage}
Let $F_j=F_{\ell_j}^{\eps_j}[U_j]$ be solutions under the
hypotheses of Theorem~\ref{thm.main}, with $\eps_j\to0$, uniformly small
$D_0(U_j)$ and a common lower length ratio $\ell_0>0$.
Write $B_j=\phi_{\ell_j}*U_j$ and assume that
$B_j-V\to0$ in $L^1_x$ for a BV state $V$, and that
$\M F_j-V$ converges to $U-V$ in $C([0,T];L^1_x)$.
Then $U(0)=V$ and $U$ is an Euler entropy solution.
The amplitude, spatial variation and temporal Lipschitz bounds
for $\M F_j$ pass to $U$ by lower semicontinuity. Moreover
\begin{equation}\label{kg150:limit-passage}
 \sup_{0\le t\le T}\|F_j(t)-M_{U(t)}\|_{L^1_x\HH}
 \le C\eps_j\TV_x(U_j)+C\sup_{0\le t\le T}\|\M F_j(t)-U(t)\|_1 .
\end{equation}
\end{lemma}
\begin{proof}
We use only the kinetic bounds of parts \textup{(i)}--\textup{(ii)}
of Theorem~\ref{thm.main} and the balances in
Proposition~\ref{prop:production}.
The trace and bounds follow from the assumed moment convergence
and \eqref{est-amplitude}--\eqref{est-time}.
Split at $M_{\M F_j(t)}$; \eqref{est:relaxation} and
\eqref{I:margin} give \eqref{kg150:limit-passage}.
For the currents, \eqref{est:flux-defect}--\eqref{est_entropy_density}
and local Lipschitz continuity of $(\flux,\eta,q)$ on the state ball
give convergence to $(\flux(U),\eta(U),q(U))$ in $L^1_x$ difference,
uniformly on $[0,T]$. Thus \eqref{eqtn_kinetic_balances} passes
to the Euler conservation laws and entropy inequality with trace $V$.
\end{proof}

\begin{proof}[Proof of Theorem~\ref{c33:main}]
The core of the proof is the bound \eqref{c33:derivative} below for the solutions of
Theorem~\ref{global:energy}. Take $\vartheta_*$ in \eqref{est:restart} with
$|\xi_1\chi_i'|\le\nu\chi_i/2$, then $h$ as in Lemma~\ref{c33:prop} with
$\vartheta_*\sqrt h\ge1$, and finally $\mathfrak n(F^{\rm in})$ small.

\emph{Recovery on the moving grid.}
In \eqref{c33:arrays} the auxiliary multipliers are bounded by
$2bk$ since $L=k^2$. By \eqref{global:inter} and
\eqref{est-projected-partner}, each factor $A$ or $D^*$ costs
$C_h D_*$ in $L^1_y\HH$. The positions are independent,
scaling preserves the spatial $L^1$ norm and heat averaging is
contractive. Thus $\|u_n^o\|_1\le C_h bk D_*^m$ and, with
$r=\alpha P^o$ as in Lemma~\ref{c33:prop},
\begin{equation}\label{c33:price}
 \alpha^2\sum_{n<N}\|u_n^o\|_1
 \le C_h k^{-2}(1+S)bkD_*^m=C_h D_*^m .
\end{equation}
For $Y_n$ in \eqref{kg35:local}, use $\rho_1=3/4$ and
$r^2/(P^++r)\le C\alpha^2P^o$. By \eqref{c33:auxest},
\eqref{c33:back} and \eqref{c33:price},
\[
 \begin{aligned}
 \sum_{n<N}Y_n&\le4\Big(\mathcal D_N+Z_*+
                    C\alpha^2\sum_{n<N}\|u_n^o\|_1\Big)\le C_h E_m,\\
 \max_{n\le N}\|u_n\|_1+\sum_{n<N}\mathcal A_n&\le C_h E_m .
 \end{aligned}
\]
For $n<N$ apply \eqref{kg35:local} in \eqref{c33:back}.
At $N$ use $\sum_j P^+_{Nj}\le C\max_{n\le N}\|u_n\|_1$.
Thus, with $M_{nj}=\int_{I_j}|u_n|$,
\[
 \sum_{n=0}^N\sum_j
 \big(\|\mathcal U_n(0)\|_{L^2(I_j)}-C_h M_{nj}\big)_+
 \le C_h E_m .
\]

For a pair put $x_n=n\sqrt h(\lambda_i-\lambda_j)$.
If the image of a scaled cube meets $I_l\times I_{l'}$, then
throughout that cube
\[
 e^{-\vartheta_*|l-l'|}
 \le e^{\vartheta_*+2\alpha_*}e^{-\alpha_*|X_1-X_2+x_n|},
\]
since $y_1-y_2=\sqrt h(X_1-X_2+x_n)$ at the sample and
$\alpha_*\le1$. Thus the weighted mass costs $C\mathcal A_n$
for $n<N$ and $C\|u_N\|_1$ at $N$. In either dimension,
Cauchy--Schwarz over the intersections and \eqref{eq-scaled-frame}
cost at most $(\sqrt h+2)^{m/2}h^{-m/4}$. Taking the constant
polynomials in each slot gives
\begin{align}
 \max_{n\le N}\sum_i |G_i[1](t_n)|_0&\le C_h E_1,\notag\\
 \sum_{n=0}^N\sum_{i,j,U}\sum_{l,l'} e^{-\vartheta_*|l-l'|}
 \|\mathsf B_U(t_n)\|_{L^2(I_l\times I_{l'};\HH^{\otimes2})}
 &\le C_h E_2 .
 \label{c33:read}
\end{align}

\emph{Recovery of the columns.}
Write $\widehat g=\sum_i G_i[1]$ and
$\widehat u=\sum_i u_i[1]=u-\widetilde u$ for $u=a,d$.
For $t_n\in[l,l+1]$, $0\le l<S$, and $y\in I_j$, take
$c=(l,j)$. By \eqref{eq-recover-columns} applied locally as in
Lemma~\ref{c33:center},
\[
 (g-\widehat g)(t_n)=\widetilde{g^c}(t_n)
       +b\big((y-j)\widetilde a(t_n)-(t_n-l)\widetilde d(t_n)\big).
\]
Each closed unit interval contains at most two samples and
$w_c$ is bounded below on its cell. Hence \eqref{kg34:fixed}
and \eqref{est:sample-layers} give
\[
 \sum_{n=0}^N\big(|g-\widehat g|_0+b|\widetilde a|_0+b|\widetilde d|_0\big)(t_n)
 \le C bD_* .
\]
Sum over the ordered family pairs with $U=A$ for $u=a$ and
$U=D^*$ for $u=d$. By \eqref{c33:pair},
\[
 \begin{aligned}
 \mathsf B_u-\sum_{i,j}\mathsf B_U
 &=[\widetilde u,g]+[\widehat u,g-\widehat g]\\
 &\quad-\tfrac b2\lambda(r)
 \big(\widetilde u\otimes a+\widehat u\otimes \widetilde a+
             \widetilde a\otimes u+\widehat a\otimes \widetilde u\big).
 \end{aligned}
\]
Since $|\widehat u|_0+|a|_0\le C D_*$, dropping the weight
in \eqref{new:W} on these errors and using \eqref{c33:read} yields
\[
 \mathcal I_{\rm cent}\le C_h E_2+C\big(D_*B_g+b(1+L)D_*^2\big)
 \le C_h E_2 .
\]

\emph{The collision source.}
At fixed time let $U=\M F$. By \eqref{eq:linearization},
\[
 (\nu+\xi_1\partial_y)(F-M_U)
 =d-\xi_1\partial_y M_U+K_\mu(F-M_U)+Q(F+M_U-2\mu,F-M_U).
\]
For $\nu v\in H^1_y\HH$, integration by parts gives
\[
 \tfrac12\|\chi_i\nu v\|_{L^2_y\HH}^2
 \le \langle(\nu+\xi_1\partial_y)v,\chi_i^2\nu v\rangle_{L^2_y\HH},
 \qquad |\nu v|_0\le C|(\nu+\xi_1\partial_y)v|_0 ,
\]
since $\sum_i\|\chi_i f\|_{L^2_y\HH}\asymp|f|_0$.
Energy conservation gives
$\langle\xi\rangle\le\langle\xi'\rangle\langle\xi_*'\rangle$.
Thus \eqref{est:bilinear} and \eqref{eq_null} give
\[
 |Q^\pm(f,g)|\le C\nu^{-1}Q^\pm(\nu|f|,\nu|g|),\qquad
 \|Q(f,g)\|_\HH\le C\|\nu f\|_\HH\|\nu g\|_\HH .
\]
By \eqref{global:bound}, $|\nu(F-M_U)|_1$ is finite.
Since $\sup_{s,y}\|\nu(F+M_U-2\mu)\|_\HH\le C\mathfrak n(F^{\rm in})$
by \eqref{new:genclass}, we can absorb the last term of the
spatial equation. Using $U_y=\M a$, boundedness of $K_\mu$ and
\eqref{global:inter}, we obtain
\[
 |\nu(F-M_U)|_0+|Q(F,F)|_0
 \le C\big(|d|_0+|a|_0+|F-M_U|_0\big)\le C D_* .
\]

\emph{Absorption.}
For $s\in J_n$, sum \eqref{est:restart} over $i$ and apply
Duhamel's formula as in \eqref{duhamel-inner} to obtain
\[
 |g(s)|_0\le C_h\left(|g(t_n)|_0+
 b\int_{t_n}^s |Q(F,F)(v)|_0\,dv\right)
 \le C_h\big(|g(t_n)|_0+b(s-t_n)D_*\big).
\]
Thus \eqref{c33:read} and the trace estimate give
$B_g\le C_h E_1$. All terms are finite on each strip by
Lemma~\ref{c33:center} and its proof. Hence by \eqref{c33:centerest},
\[
 \begin{aligned}
 \mathcal I_{\rm cent}&\le C_h D_*(D_*+Z_G),\\
 Z_G&\le C_h D_*(b+D_*+Z_G).
 \end{aligned}
\]
Take $C_hD_*\le1/2$ by \eqref{kg31:entry}. Then
$Z_G\le 2C_hD_*(b+D_*)$ and $B_g\le C_h D_*$.
For $S\le1$ the first block alone gives $B_g\le C_h bS D_*$.
Consequently, $w=g/b$, the solution of $L_Fw=Q(F,F)$ with $w(0)=0$,
satisfies
\begin{equation}\label{c33:derivative}
 \sup_{0\le s\le S}|w(s)|_0
 \le C D_*\min\{S,S^{3/4}\}.
\end{equation}

\emph{Differentiation at fixed physical trace.}
For $\lambda>0$, splitting the intervals $\lambda I_i$ at the
integers and applying Cauchy--Schwarz on each input cell gives
\[
 |f(\lambda\,\cdot)|_0
 \le \lambda^{-1/2}(2+\lambda^{-1})^{1/2}|f|_0 .
\]
Use $\lambda=\eps/\eps_1$ for the undifferentiated microscopic term
in \eqref{new:generaldata} and $\lambda=\eps/\eps_2$ for each derivative
of order $j\ge1$, with the factor $\lambda^j$. Thus
\[
 \sup_{\eps_1\le \eps\le \eps_2}\mathfrak n(F_0(\eps\,\cdot))
 \le C\max_{j=1,2}\mathfrak n(F_0(\eps_j\,\cdot)).
\]
Dilation is strongly continuous in $|\cdot|_0$ by density.
Applied to each term in \eqref{kg31:entry}, with
\eqref{kg42:initial} and \eqref{new:geninput}, this gives continuity
of $D_*(F_0(\eps\,\cdot))$.

Fix $\eps$, put $S=T/\eps$, $F(s,y)=G^\eps(\eps s,\eps y)$ and keep these coordinates
fixed. For $H_\theta(s,y)=G^{\eps\exp(-\theta)}(\eps s,\eps y)$ the collision
multiplier is $\exp(\theta)$ and the trace is $F_0(\eps y)$.
The equation for the increment $z=H_\theta-F$ is
\begin{equation}\label{kg37:diff}
 L_F z=(\exp(\theta)-1)\big(Q(F,F)+2Q(F,z)\big)
          +\exp(\theta)Q(z,z),\qquad z(0)=0 .
\end{equation}
Use the subspace of $C([0,S];H^2_y\HH_{3\varrho/2})$
with finite norm $X_2(\exp(3\varrho|\xi|^2/2)\,z)$. By \eqref{new:genclass},
\eqref{global:bound} and \eqref{kg32:stop}, Proposition~\ref{new:inverse}
applies with reference $M^{\rm in}$ and zero residual.
On this finite strip the right side is analytic in $(\theta,z)$
in the source norm of \eqref{new:inversebound}. Indeed, apply
\eqref{local:product} at order two, using
\[
 Q(F,F)=Q(F+M^{\rm in},F-M^{\rm in}),\qquad
 \sup_{J,i}X_{2,i}(\exp(3\varrho|\xi|^2/2)(F+M^{\rm in});J)<\infty
\]
by \eqref{kg26:line}, \eqref{I:margin} and the convolution in \eqref{new:generaldata}.
In each product sum the second factor over cells, then sum over
the $\lceil S\rceil$ strips. After applying the
inverse with zero initial value, the right side has zero $z$-derivative at
$(0,0)$. The analytic implicit function theorem gives a branch
$z_\theta$ through zero with $\partial_\theta z_\theta|_{\theta=0}=w$
by \eqref{kg37:diff} and linear uniqueness.

Apply \eqref{kg37:energy} with $v=H_\theta-F-z_\theta$,
$A=\exp(\theta)(H_\theta+F+z_\theta)/2$, $G=0$ and
$\omega=\exp(-\rho\langle y\rangle)$ for small $\rho>0$.
Since $\omega\in L^2_y$, \eqref{new:genclass} gives the weighted
class after rescaling. The same bound and Sobolev embedding give
\[
 \|A-\mu\|_{L^\infty_{s,y}\mathcal V}
 \le C\left(|\theta|+\sup_{\eps_1\le r\le \eps_2}\mathfrak n(F_0(r\,\cdot))
        +X_2(\exp(3\varrho|\xi|^2/2)\,z_\theta)\right).
\]
Thus $v(0)=0$ gives $v=0$ for all sufficiently small admissible $|\theta|$.

The branch space embeds into $C([0,S];L^1_y\HH_{3\varrho/2})$
by summation of the cell suprema. Apply this embedding to
$F-M^{\rm in}+z_\theta$ and subtract its initial value in
$L^1_y\HH_{3\varrho/2}$. Rescaling at fixed $\eps$ proves
analyticity, with local extensions at both endpoints. By \eqref{c33:derivative}, in physical variables,
\[
 \begin{aligned}
 \left.\partial_\theta G^{\eps\exp(-\theta)}(t,x)\right|_{\theta=0}
 &=w(t/\eps,x/\eps),\\
 \eps\sup_{s\le T/\eps}\|w(s)\|_{L^1_y\HH}
 &\le C D_*(F_0(\eps\,\cdot))\min\{T,T^{3/4}\eps^{1/4}\}.
 \end{aligned}
\]
Integration in $-\log \eps$ gives \eqref{kg94:comparison}.
For $F_0=M_B$, \eqref{prepared:cost} and \eqref{kg31:entry}
give \eqref{c33:rate}.

\emph{The kinetic limit at fixed length.}
For the common preparation $F_0=M_B$, integrating
$T^{3/4}r^{-3/4}$ in \eqref{c33:rate} and also using
\eqref{est-time} with the common initial trace gives
\begin{equation}\label{kg150:fixed-pair}
 \sup_{t\le T}\|F_\ell^{\eps_2}(t)-F_\ell^{\eps_1}(t)\|_{L^1_x\HH}
 \le C\TV_x(U_0)\min\{T,T^{3/4}(\eps_2^{1/4}-\eps_1^{1/4})\},
 \qquad \ell\ge\ell_0\eps_2 .
\end{equation}
Now fix $\ell>0$. By \eqref{kg150:fixed-pair}
and \eqref{est-time}, $F_\ell^\eps-M_B$ is Cauchy in
$C([0,T];L^1_x\HH)$ as $\eps\downarrow0$. Taking moments gives
$U^\eps-B\to U-B$ in $C([0,T];L^1_x)$.
Lemma~\ref{kg150:passage}, with $V=B$ and constant preparation
length, gives the Euler entropy solution with trace $B$, its
amplitude, variation and time bounds, and uniform convergence of
$F_\ell^\eps-M_U$ in $L^1_x\HH$.
Let $\eps_1\downarrow0$ in \eqref{kg150:fixed-pair}. Thus
\begin{equation}\label{c33:prelimit}
 \sup_{0\le t\le T}\|F_\ell^{\eps_2}(t)-M_{U(t)}\|_{L^1_x\HH}
 \le C\TV_x(U_0)\min\{T,T^{3/4}\eps_2^{1/4}\}.
\end{equation}

\emph{Localization.}
Let $F,\widetilde F$ be two prepared solutions at Knudsen number
$\eps$ whose traces agree for $\operatorname{dist}(x,J)<d$, where
$J$ is a compact interval and $d>0$. In collision coordinates
apply \eqref{kg37:energy} to their difference with coefficient
$(F+\widetilde F)/2$, zero source and
$\omega(y)=\exp(-\rho\,\operatorname{dist}(\eps y,J)/\eps)$ for small
$\rho>0$. Since $\omega\in L^2_y$, \eqref{est:global-max} gives
the required smallness and weighted regularity. The squared initial
norm is at most $C\int_{d/\eps}^\infty\exp(-2\rho r)\,dr$.
Gronwall's inequality and $dx=\eps\,dy$ give
\begin{equation}\label{kg95:local}
 \sup_{0\le t\le T}\|F(t)-\widetilde F(t)\|_{L^2(J;\HH)}^2
 \le C_\rho \eps\,\exp\big((CT-2\rho d)/\eps\big).
\end{equation}
\end{proof}

\section{Construction of the limiting semigroup}\label{sec:construction}

For an open interval $J$ and a propagation speed $\Lambda$ set
\[
 J(r)=\{x\in J:\operatorname{dist}(x,\R\setminus J)>\Lambda r\},
 \qquad r\ge0 .
\]
\begin{mainthm}[Kinetic construction of the limiting flow]\label{kg37:selection}
For small $D_0(U_0)$ the kinetic estimates alone determine an
Euler entropy solution $\mathcal K_t U_0$ with initial trace $U_0$.
For $T>0$ write $\|G\|_T=\sup_{0\le t\le T}\|G(t)\|_{L^1_x\HH}$.
If $0<\eps_1\le \eps_2\le1$ and $\ell_i\ge\ell_0 \eps_i$, then
\begin{equation}\label{kg37:joint}
 \|F_{\ell_2}^{\eps_2}-F_{\ell_1}^{\eps_1}\|_T
 \le C\TV_x(U_0)\Big(|\ell_2-\ell_1|+
      \min\{T,T^{3/4}(\eps_2^{1/4}-\eps_1^{1/4})\}\Big).
\end{equation}
For $0<\eps\le1$, $\ell\ge\ell_0 \eps$ and $B=\phi_\ell*U_0$,
\begin{equation}\label{kg37:direct}
 \|F_\ell^\eps-M_{\mathcal K_\cdot U_0}\|_T
 \le C\|B-U_0\|_1+C\TV_x(U_0)\min\{T,T^{3/4}\eps^{1/4}\}.
\end{equation}
The limit satisfies
\[
 \begin{aligned}
 \sup_t D_0(\mathcal K_t U_0)&\le C D_0(U_0),\\
 \sup_t\TV_x(\mathcal K_t U_0)
 +\sup_{s<t}\frac{\|\mathcal K_t U_0-\mathcal K_s U_0\|_1}{t-s}
 &\le C\TV_x(U_0).
 \end{aligned}
\]
For small $D_0(W_0)$ with $U_0-W_0\in L^1$,
\[
 \sup_t\|\mathcal K_t U_0-\mathcal K_t W_0\|_1
 \le C\|U_0-W_0\|_1.
\]
No Euler existence or uniqueness theorem is used.
\end{mainthm}

\begin{proof}
Use the lower length ratio $\min\{1,\ell_0\}$ throughout and
decrease the data radius accordingly.

\emph{The two parameters.}
Since $\ell_2\ge\ell_0 \eps_2\ge\ell_0 \eps_1$, we may change the
Knudsen number at length $\ell_2$ and the length at $\eps_1$.
Use \eqref{kg150:fixed-pair} for the first difference.
By \eqref{new:stability-strong}--\eqref{new:stability-global},
\[
 \|F_{\ell_2}^{\eps_1}-F_{\ell_1}^{\eps_1}\|_T
 \le C\TV_x(U_0)|\ell_2-\ell_1|.
\]
Adding gives \eqref{kg37:joint}.

By \eqref{est-time} and the BV translation bound
\[
 \sup_{t\le T}\|\M F_\ell^\eps(t)-U_0\|_1
 \le CT\TV_x(U_0)+\|B-U_0\|_1
 \le C(T+\ell)\TV_x(U_0).
\]
Thus $\M F_\ell^\eps-U_0\in C([0,T];L^1_x)$. By \eqref{kg37:joint}
these differences are Cauchy as $(\eps,\ell)\to(0,0)$ in the admissible
region. To identify the limit, take $F_0=M_{U_0}$ in
\eqref{kg81:comparison}. Then $K_0=0$ and
$\TV_x(M_{U_0};\HH_{3\varrho/2})\le C\TV_x(U_0)$ by
\eqref{I:margin} and the choice of $\varrho$. Thus
\[
 \sup_{t\ge0}\|\M G^\eps[M_{U_0}](t)-\M F^\eps_\eps[U_0](t)\|_1
 \le C\eps\TV_x(U_0).
\]
By \eqref{kg81:time},
$\M G^\eps[M_{U_0}]-U_0\in C([0,T];L^1_x)$. Hence \eqref{intro:rawflow} and
\eqref{kg100b:def} have the same limit, consistent under restriction
in $T$, and $\mathcal K_0 U_0=U_0$.
Apply Lemma~\ref{kg150:passage} with $V=U_0$ along any sequence
in the admissible region. The BV translation bound gives the trace
convergence. This proves the stated variation, amplitude and time
bounds, the convergence to $M_{\mathcal K_tU_0}$ in $L^1_x\HH$
uniformly on $[0,T]$, and the Euler equations and entropy inequality.
For small $D_0(U_0)$ and $D_0(W_0)$, take moments in
\eqref{new:stability-strong}--\eqref{new:stability-global} at
length $\eps$ and let $\eps\downarrow0$ at each fixed time. This gives
\[
 \sup_{t\ge0}\|\mathcal K_t U_0-\mathcal K_t W_0\|_1
 \le C\|U_0-W_0\|_1\qquad(U_0-W_0\in L^1).
\]

\emph{Fixed preparation length.}
By commutativity of convolution and kinetic uniqueness \eqref{est:uniqueness},
\[
 \phi_\eps*B=\phi_\ell*(\phi_\eps*U_0)
 \quad\Longrightarrow\quad F_\eps^\eps[B]=F_\ell^\eps[\phi_\eps*U_0].
\]
Since convolution does not increase $D_0$, \eqref{new:stability-strong}--\eqref{new:stability-global}
at common length $\ell$ give
\begin{equation}\label{kg37:bridge}
 \sup_{t\ge0}\|F_\ell^\eps[U_0](t)-F_\eps^\eps[B](t)\|_{L^1_x\HH}
 \le C\|\phi_\eps*U_0-U_0\|_1\le C\eps\TV_x(U_0).
\end{equation}
Letting $\eps\downarrow0$ at fixed $\ell$ identifies $U(t)$ in
\eqref{c33:prelimit} with $\mathcal K_t B$. Hence
\begin{equation}\label{kg150:same-H}
 \|F_\ell^\eps[U_0]-M_{\mathcal K_\cdot B}\|_T
 \le C\TV_x(U_0)\min\{T,T^{3/4}\eps^{1/4}\}.
\end{equation}
For any velocity norm $E$ in which $U\mapsto M_U$ is Lipschitz
on the state ball, global stability of $\mathcal K$ gives
\begin{equation}\label{kg150:transfer}
 \sup_{t\ge0}\|M_{\mathcal K_t B}-M_{\mathcal K_t V}\|_{L^1_x E}
 \le C_E\|B-V\|_1
\end{equation}
for small $D_0(B),D_0(V)$ with $B-V\in L^1_x$.
For $E=\HH$, use \eqref{I:margin}; then \eqref{kg150:same-H}
and \eqref{kg150:transfer} at $V=U_0$ give \eqref{kg37:direct}.
The term $\|B-U_0\|_1$ is necessary up to
a constant by taking moments at $t=0$.

\end{proof}

\begin{proposition}[Semigroup and finite propagation]\label{kg108:semigroup}
Let $\mathcal K$ be the flow of Theorem~\ref{kg37:selection}.
For every sufficiently small $r>0$ one may take
$\Lambda=|\bar u|+\bar c+C_*r$, where $\bar c=\sqrt{5\bar\theta/3}$.
If $D_0(U_0),D_0(W_0)\le r$, $s,t\ge0$ and $I=(a,b)$, then
\begin{align}
 \mathcal K_t(\mathcal K_s U_0)&=\mathcal K_{t+s}U_0,
 \label{kg37:composition}\\
 \|\mathcal K_t U_0-\mathcal K_t W_0\|_{L^1(a+\Lambda t,b-\Lambda t)}
 &\le C\|U_0-W_0\|_{L^1(I)}
 \quad (2\Lambda t<b-a).\label{kg37:cone}
\end{align}
Every speed valid in \eqref{kg37:cone} on this ball is at least
$|\bar u|+\bar c+cr$ for some $c>0$ independent of $r$.
For $0<\eps\le1$, $d\ge\Lambda t$ and $2d<b-a$,
\begin{equation}\label{kg99:finite}
\begin{aligned}
 &\|F_\eps^\eps[U_0](t)-F_\eps^\eps[W_0](t)\|_{L^1((a+d,b-d);\HH)}\\
 &\qquad\le C\|U_0-W_0\|_{L^1(I)}
 + C\frac{\eps}{r}\exp\big(-r(d-\Lambda t)/\eps\big)
     \|U_0-W_0\|_{L^\infty(\R\setminus I)} .
\end{aligned}
\end{equation}
The flow is defined for $D_0\le5r$ and, by taking $r$ sufficiently small,
on a larger ball containing the intermediate states.
It restricts to a Lipschitz semigroup on an invariant domain closed in
$L^1_{\rm loc}$ and containing a smaller ball, with the $L^1$ distance
on each class of data at finite distance. These conclusions require
no Euler existence or uniqueness theorem.
\end{proposition}

\begin{proof}
Use the lower length ratio $\min\{1,\ell_0\}$ as in the preceding proof.
\emph{Restart.}
Let $F^{\rm in}$ be transversely even and satisfy
\eqref{new:generaldata} with $\mathfrak n(F^{\rm in})$ sufficiently small.
For $0<\eps\le1$ put
\[
 G(s,x)=(\mathsf S_{s/\eps}F^{\rm in})(x/\eps),\qquad
 U_s^\eps=\M G(s),\qquad A_s(y)=G(s,\eps y).
\]
By \eqref{kg16-X}, \eqref{global:bound} and \eqref{global:reset},
at every $s\ge0$,
\[
 \begin{aligned}
 \TV_x(U_s^\eps)\le\mathfrak v(A_s)
 &\le C\big(|\exp(3\varrho|\xi|^2/2)\partial_y A_s|_1+
      |\exp(3\varrho|\xi|^2/2)(A_s-M_{\M A_s})|_2\big)
 \le C\mathfrak v(F^{\rm in}),\\
 D_0(U_s^\eps)&\le\mathfrak n(A_s)\le C\mathfrak n(F^{\rm in}).
 \end{aligned}
\]
Thus all restarts lie in the stability and construction domains
after one reduction of the data radius. By \eqref{n:restartbound},
$G(s+t,\eps y)=(\mathsf S_{t/\eps}A_s)(y)$. The reference state for $A_s$ is
\[
 M_{(\phi*\M A_s)(y)}=M_{(\phi_\eps*U_s^\eps)(\eps y)}.
\]
By the proof of Theorem~\ref{thm-kinetic} its evolution in physical variables
is $F_\eps^\eps[U_s^\eps]$. Since $\|f\|_{L^1_y\HH_{3\varrho/2}}\le|\exp(3\varrho|\xi|^2/2)f|_2$
by Cauchy--Schwarz on each cell, \eqref{new:compared} at $A_s$
and $dx=\eps\,dy$ give
\begin{equation}\label{kg37:reset}
 \sup_{s,t\ge0}\|G(s+t)-F_\eps^\eps[U_s^\eps](t)\|_{L^1_x\HH_{3\varrho/2}}
 \le C\eps\,\mathfrak v(F^{\rm in}).
\end{equation}

Take moments in \eqref{kg37:reset} and apply \eqref{kg37:direct}
to $U_s^\eps$ at length $\eps$, with
$\|\phi_\eps*U_s^\eps-U_s^\eps\|_1\le\eps\TV_x(U_s^\eps)$.
This gives
\[
 \|U_{s+t}^\eps-\mathcal K_t U_s^\eps\|_1
 \le C\eps\,\mathfrak v(F^{\rm in})
    +C(\eps+t^{3/4}\eps^{1/4})\TV_x(U_s^\eps).
\]
On the other hand, by \eqref{eq-current-sign} and \eqref{global:bound},
\[
 \|U_{s+t}^\eps-U_s^\eps\|_1
 \le\int_s^{s+t}\|\M(\xi_1\partial_y A_r)\|_{L^1_y}\,dr
 \le Ct\,\mathfrak v(F^{\rm in}).
\]
Using the time bound for $\mathcal K$ when $t\le \eps$, we obtain
\begin{equation}\label{kg98:mom}
 \sup_{s\ge0}\|U_{s+t}^\eps-\mathcal K_t U_s^\eps\|_1
 \le C\min\{t,t^{3/4}\eps^{1/4}\}\mathfrak v(F^{\rm in}).
\end{equation}

Now take $G=F_\eps^\eps[U_0]$. By \eqref{prepared:cost},
$\mathfrak v(F^{\rm in})\le C\TV_x(U_0)$.
For $D_0(U_0)\le r$ with $r$ sufficiently small, $U_s^\eps$ and
$\mathcal K_s U_0$ lie in the domain of global stability. Hence
\[
 \begin{aligned}
 \|\mathcal K_{s+t}U_0-\mathcal K_t(\mathcal K_sU_0)\|_1
 &\le\|\mathcal K_{s+t}U_0-U_{s+t}^\eps\|_1
     +\|U_{s+t}^\eps-\mathcal K_t U_s^\eps\|_1\\
 &\quad+C\|U_s^\eps-\mathcal K_s U_0\|_1
 \longrightarrow0
 \end{aligned}
\]
by the defining convergence and \eqref{kg98:mom}, uniformly for bounded
$s,t\ge0$. This proves \eqref{kg37:composition}.

\emph{Domain of dependence.}
Take $r$ small enough for the kinetic estimates on the $5r$-ball.
First allow $D_0(U_0),D_0(W_0)\le5r$ and assume $U_0=W_0$
on a bounded interval $I$.
Write $v=F_\eps^\eps[U_0]-F_\eps^\eps[W_0]$ and let $A$ be the mean of the
two solutions. We claim that for $0\le d<(b-a)/2$,
\begin{equation}\label{kg37:tail}
\begin{aligned}
 &\|v(t)\|_{L^2((a+d,b-d);\HH)}^2
 +\frac r \eps\|v(t)\|_{L^1((a+d,b-d);\HH)}^2\\
 &\qquad\le C\frac \eps r\exp\big(2r(\Lambda t-d)/\eps\big)
       \|U_0-W_0\|_\infty^2 .
\end{aligned}
\end{equation}
Put $m(x)=\min\{x-a,b-x\}$ and
$w(s,y)=\exp(rm(\eps y)/\eps)v(\eps s,\eps y)$.
By \eqref{est:global-max}, $\|A-\mu\|_{L^\infty_{t,x}\mathcal V}\le Cr$.
For fixed $I,\eps,r$ the weight is bounded and square integrable.
Thus $w\in C_sL^2_y\HH\cap L^2_{s,y}\mathcal V$ on finite strips.
Apply the energy identity of Lemma~\ref{kg152:transport} to
\[
 (\partial_s+\xi_1\partial_y+\nu-K_\mu)w
 =2Q(A(\eps s,\eps y)-\mu,w)+r m'(\eps y)\xi_1 w .
\]
Write $p=\mathbf P w$, $q=w-p$.
The compression of $\xi_1$ to $\mathbf P\HH$ is self-adjoint
with eigenvalues $\bar u,\bar u\pm\bar c$, since
$\mathbf P\xi_1\DM=\DM\DF$.
Thus $|\langle\xi_1p,p\rangle|\le(|\bar u|+\bar c)\|p\|_\HH^2$.
Since $\mathbf P Q=0$, \eqref{est_formQ} and $|\xi_1|\le C\nu$ give
\[
 \begin{aligned}
 &2|\langle Q(A-\mu,w),q\rangle|
 +r|\langle\xi_1 w,w\rangle-\langle\xi_1 p,p\rangle|\\
 &\qquad\le Cr(\|p\|_\HH+\|q\|_{\mathcal V})\|q\|_{\mathcal V}.
 \end{aligned}
\]
By \eqref{est-gap} and Young's inequality, for $r$ small,
\[
 \tfrac12\frac{d}{ds}\|w\|_{L^2_y\HH}^2+c\|q\|_{L^2_y\mathcal V}^2
 \le \big(r(|\bar u|+\bar c)+C_*r^2\big)\|p\|_{L^2_y\HH}^2
 \le r\Lambda\|w\|_{L^2_y\HH}^2 .
\]
By \eqref{eq-preparation} and \eqref{I:margin}, $v(0)=0$ on $\{m>\eps\}$
and $\|v(0)\|_{L^\infty_x\HH}\le C\|U_0-W_0\|_\infty$.
Hence
\[
 \begin{aligned}
 \int_\R\exp(2rm/\eps)\|v(t)\|_\HH^2\,dx
 &\le C\exp(2r\Lambda t/\eps)\|U_0-W_0\|_\infty^2
       \int_{m\le \eps}\exp(2rm/\eps)\,dx,\\
 \int_{m\le \eps}\exp(2rm/\eps)\,dx&\le(\eps/r)\exp(2r),\\
 \int_{m>d}\exp(-2rm/\eps)\,dx&\le(\eps/r)\exp(-2rd/\eps).
 \end{aligned}
\]
This proves \eqref{kg37:tail} by restriction and Cauchy--Schwarz.
Exhaustion gives the same estimate on unbounded intervals.

Now let $D_0(U_0),D_0(W_0)\le r$ and put $Z=U_0$ on $I$ and $Z=W_0$ elsewhere.
Charging the endpoint jumps of $W_0$ to its variation gives
\[
 \TV_x(Z)\le\TV_x(U_0)+\TV_x(W_0)+2\|U_0-W_0\|_\infty,
 \qquad D_0(Z)\le5r .
\]
Apply \eqref{kg37:tail} to $U_0,Z$ and
\eqref{new:stability-strong}--\eqref{new:stability-global} to $Z,W_0$
when $\|Z-W_0\|_1=\|U_0-W_0\|_{L^1(I)}<\infty$.
This proves \eqref{kg99:finite}. Take moments at $d=\Lambda t$
and let $\eps\downarrow0$ at fixed $r$. The defining convergence gives
\eqref{kg37:cone}.

\emph{The speed.}
Let $L$ be any speed in \eqref{kg37:cone}.
Let $V$ be constant with $D_0(V)<r$, and let $\lambda$ be an
eigenvalue of $D\flux(V)$ with left and right eigenvectors $l,R$,
$lR=1$. For $f\in C_c^\infty(\R)$ put
$Y(t)=\mathcal K_t(V+h fR)-V$ for small $h>0$.
Constant states are fixed. Global stability and the variation
bound inherited from \eqref{est_BV} give
$\sup_t(\|Y(t)\|_1+\|Y(t)\|_\infty)\le C_f h$.
The conservation law gives
\[
 (\partial_t+\lambda\partial_x)lY
 =-\partial_x l\big(\flux(V+Y)-\flux(V)-D\flux(V)Y\big).
\]
Test against $f(x-\lambda t)$ on $[0,1]$. Since
$\sup_t\|Y(t)\|_2^2\le C_f h^2$, Taylor's formula gives
\[
 \int_\R f(x-\lambda)lY(1,x)\,dx
 =h\int_\R f^2\,dx+O_f(h^2).
\]
If $L<|\lambda|$, choose $f\ne0$ supported in $[\alpha,\beta]$
with $\beta-\alpha<|\lambda|-L$. By \eqref{kg37:cone}, $Y(1)=0$
on $(\beta+L,\infty)$ and $(-\infty,\alpha-L)$.
The support of $f(\cdot-\lambda)$ lies in the former if $\lambda>0$
and the latter if $\lambda<0$. This contradicts the last display
for small $h$. Since the characteristic speeds at $V$ are
$u,u\pm\sqrt{5\theta/3}$, keep density and temperature fixed at
$\bar\rho,\bar\theta$ and increase the absolute velocity by $cr$
with $c>0$ sufficiently small. Then $D_0(V)<r$ and
$\max|\lambda|=|\bar u|+\bar c+cr$.

\emph{Invariant domain.}
The uniform bound on $D_0$ gives
\[
 \{U:D_0(U)\le r/C\}\subset
 \{U:D_0(U)\le r,\ \sup_{s\ge0}D_0(\mathcal K_s U)\le r\}.
\]
The larger set is invariant by \eqref{kg37:composition}.
For each $s$, \eqref{kg37:cone} on enlarged bounded intervals
gives continuity in $L^1_{\rm loc}$. Hence the set is closed
by lower semicontinuity of $D_0$.
Each trajectory stays at finite distance from its initial value, and
\[
 \|\mathcal K_t U-\mathcal K_s W\|_1
 \le C\|U-W\|_1+Cr|t-s|
 \qquad(U-W\in L^1).
\]
\end{proof}

\emph{Restart without spatial smoothing.}
Under \eqref{kg80:data} with the symmetry and nonnegativity of
Theorem~\ref{kg80:main}, let $V_s=\M G^\eps(s)$ and
$U_s^\eps=\M F_\eps^\eps[U_0](s)$, where $U_0=\M F_0$.
Decrease the data radius as above.
Since $\M K_0=0$, \eqref{kg81:comparison} gives
$\sup_s\|V_s-U_s^\eps\|_1\le C\eps\TV_x(F_0;\HH_{3\varrho/2})$.
Both profiles remain in the construction domain by
\eqref{kg81:bv}--\eqref{kg81:time}, the amplitude bound for $G^\eps$
and \eqref{est-amplitude}--\eqref{est_BV}. The amplitude bound for $V_s$
extends to every $s$ by \eqref{kg81:time}.
Using \eqref{kg81:comparison} at $s+t$, \eqref{kg37:reset} for
$F_\eps^\eps[U_0]$ and \eqref{new:stability-strong}--\eqref{new:stability-global}
at length $\eps$, we obtain
\begin{equation}\label{kg98:rough}
 \sup_{s,t\ge0}
 \|G^\eps(s+t)-K_0((s+t)/\eps)-F_\eps^\eps[V_s](t)\|_{L^1_x\HH_{3\varrho/2}}
 \le C\eps\TV_x(F_0;\HH_{3\varrho/2}).
\end{equation}
For $t\ge\eps$, global stability of $\mathcal K$ gives
\[
 \|V_{s+t}-\mathcal K_t V_s\|_1
 \le C\eps\TV_x(F_0;\HH_{3\varrho/2})+\|U_{s+t}^\eps-\mathcal K_t U_s^\eps\|_1.
\]
Apply \eqref{kg98:mom} and \eqref{prepared:cost} to the last term.
For $t\le\eps$, use \eqref{kg81:bv}--\eqref{kg81:time} and
the time bound for $\mathcal K$. Thus
\begin{equation}\label{kg98:roughmom}
 \sup_{s\ge0}\|V_{s+t}-\mathcal K_t V_s\|_1
 \le C\min\{t,\eps\}\TV_x(F_0;\HH_{3\varrho/2})
    +C\min\{t,t^{3/4}\eps^{1/4}\}\TV_x(U_0).
\end{equation}

\begin{lemma}[Bounds and scaling of the limiting flow]\label{kg31:cone}
For $D_0(V),D_0(W)$ sufficiently small, $\mathcal K_t V$ is an entropy
solution for the pair $(\eta,q)$ of Section~\ref{sec:entropy-limit}.
There are uniform $C,L,\Lambda>0$ such that for all $J$ and $t\ge0$,
\begin{align}
 \TV_x(\mathcal K_t V)&\le C\TV_x(V),\notag\\
 \|\mathcal K_t V-\mathcal K_t W\|_{L^1(J(t))}
 &\le L\|V-W\|_{L^1(J)} .
 \label{est-Euler-cone}
\end{align}
The flow fixes constants and commutes with translations. For $s,t\ge0$ and $T>0$,
\begin{equation}\label{kg31:time}
 \|\mathcal K_tV-\mathcal K_sV\|_{L^1(\R)}\le C|t-s|\TV_x(V),
\end{equation}
\begin{equation}\label{kg31:scale}
 \mathcal K_t[V(T\,\cdot)]=(\mathcal K_{Tt}V)(T\,\cdot).
\end{equation}
\end{lemma}
\begin{proof}
Theorem~\ref{kg37:selection} gives the entropy inequality and the
variation and time bounds. Proposition~\ref{kg108:semigroup} gives
\eqref{kg37:cone}. Exhaustion
covers unbounded intervals. Constant traces give stationary Maxwellians.
For $b>0$, $y\in\R$ and $0<\eps\le\min(1,b)$, kinetic uniqueness
\eqref{est:uniqueness} gives
\[
 F_{\eps/b}^{\eps/b}[V(y+b\,\cdot)](t,x,\xi)
 =F_\eps^\eps[V](bt,y+bx,\xi).
\]
Indeed, the rescaling divides both lengths by $b$. Take moments and let $\eps\downarrow0$ in \eqref{kg37:direct}
at fixed $b,y,t$, using $\|\phi_\eps*V-V\|_1\le\eps\TV_x(V)$. Thus
\[
 \mathcal K_t[V(y+b\,\cdot)]=(\mathcal K_{bt}V)(y+b\,\cdot).
\]
\end{proof}

\begin{corollary}[Comparison from the same initial moments]\label{k23:sametrace}
Under the data assumptions of Theorem~\ref{thm.main}, let
$B^\eps=\phi_\ell*U_0$ and $F^\eps(0)=M_{B^\eps}$.
Fix $0<\beta<1/(4\bar\theta)$ and set $w_\beta=e^{\beta|\xi|^2}\mu^{-1/2}$.
After decreasing the data radius depending on $\beta$, uniformly
for $\ell\ge\ell_0\eps$ and $T>0$,
\begin{align}
 \sup_{0\le t\le T}\Big(
 \|U^\eps(t)-\mathcal K_t B^\eps\|_{L^1_x}
 +\|w_\beta(F^\eps(t)-M_{\mathcal K_t B^\eps})\|_{L^1_xL^\infty_\xi}\Big)
 &\le C_\beta \TV_x(U_0)\min\{T,T^{3/4}\eps^{1/4}\}.
 \label{k23:moment}
\end{align}
\end{corollary}
\begin{proof}
Apply $\M:\HH\to\R^3$ to \eqref{kg150:same-H}
at $B=B^\eps$ to obtain the moment bound.
On a sufficiently small state ball,
\[
 \inf_V\frac1{2\theta(V)}>\beta+\frac1{4\bar\theta},
 \qquad \sup_V\|w_\beta DM_V\|_\infty<\infty
\]
by \eqref{Maxwellian}. Integrating at fixed $(x,\xi)$ before
taking the velocity supremum, we obtain from
\eqref{est-global-variation} and \eqref{est-time}
\[
 \begin{aligned}
 \|w_\beta(F^\eps(t)-M_{U^\eps(t)})\|_{L^1_xL^\infty_\xi}
 &\le \int_0^t\|w_\beta(\partial_t F^\eps)(r)\|_{L^1_xL^\infty_\xi}\,dr
       +C_\beta\|U^\eps(t)-B^\eps\|_1\\
 &\le C_\beta t\,\TV_x(U_0).
 \end{aligned}
\]
By \eqref{est-global-variation} we may replace $t$ by $\eps$.
Splitting at $M_{U^\eps(t)}$ gives
\begin{equation}\label{c33:same}
 \begin{aligned}
 \sup_{0\le t\le T}\|w_\beta(F^\eps(t)-M_{\mathcal K_t B^\eps})\|_{L^1_xL^\infty_\xi}
 &\le C_\beta\Big(\min\{T,\eps\}\TV_x(U_0)
       +\sup_{0\le t\le T}\|U^\eps(t)-\mathcal K_tB^\eps\|_1\Big)\\
 &\le C_\beta\TV_x(U_0)\min\{T,T^{3/4}\eps^{1/4}\}.
 \end{aligned}
\end{equation}
\end{proof}

\subsection{Convergence for general traces}
\begin{proof}[Conclusion of Theorems~\ref{thm.main} and~\ref{n:main}]
Parts \textup{(i)} and \textup{(ii)} of Theorem~\ref{thm.main}
follow from Theorem~\ref{thm-kinetic}.
Fix $0<\beta<1/(4\bar\theta)$ and decrease the data radius as in
Corollary~\ref{k23:sametrace}. Put $w_\beta=\exp(\beta|\xi|^2)\mu^{-1/2}$.
Apply \eqref{kg150:transfer} with the velocity norm
$\|w_\beta\,\cdot\,\|_\infty$, using the bound on $w_\beta DM$
in that corollary, and add \eqref{k23:moment}. This gives
\begin{equation}\label{kg100:prepared}
\begin{aligned}
 &\sup_{0\le t\le T}
 \|w_\beta(F^\eps(t)-M_{\mathcal K_tU_0})\|_{L^1_xL^\infty_\xi}\\
 &\qquad\le C_\beta\big(\|B^\eps-U_0\|_1+
 \min\{T,T^{3/4}\eps^{1/4}\}\TV_x(U_0)\big).
\end{aligned}
\end{equation}
This gives \eqref{strong18}. For \eqref{n:rate} take
$\beta=1/(8\bar\theta)$ and use
$\|f\|_\HH\le\|\exp(-\beta|\xi|^2)\|_2\|w_\beta f\|_\infty$.
Thus \eqref{eqtn_limit} holds with
$\omega_T(\eps)=C\min\{T,T^{3/4}\eps^{1/4}\}$.
Taking $\ell=\ell_\eps\to0$ gives \eqref{uniform-limit}.

For \eqref{n:ass} take $k(y)=(\phi_\ell*g_0)(\eps y)$ in
Proposition~\ref{n:large}. Since $Z(0)=0$, \eqref{kg100:Ztime}
and \eqref{kg80:micro} give
\[
 \|F_g^\eps(t)-K^\eps(t/\eps)-F^\eps(t)\|_{L^1_x\HH}
 \le\eps\int_0^{t/\eps}\|Z_s\|_{L^1_y\HH}\,ds
 \le Ct(W_0+g\TV_x(U_0)).
\]
Take the minimum with \eqref{n:comparison} and apply
\eqref{kg100:prepared} at $T=t$ for $t>0$. At $t=0$ the corrected
trace is $M_{B^\eps}$. This proves \eqref{n:corrected}.
\end{proof}

\begin{proof}[Deduction of \eqref{new:genlimit} in Theorem~\ref{new:general}]
Take $s=0$ in \eqref{kg37:reset}. Its reference solution at
length $\eps$ is $F^\eps[M^{\rm in}]$ for
$U_0(x)=\M F^{\rm in}(x/\eps)$, and the weighted norm there
bounds the $L^1_x\HH$ norm. Add \eqref{eqtn_limit} with
$\ell_0=1$, using $\TV_x(U_0)\le\mathfrak v(F^{\rm in})$ to absorb
the preparation cost.
\end{proof}

The exponent in the upper bound comes from \eqref{c33:derivative}
and the identity
\[
 \int_0^\eps(T/r)^{3/4}\,dr=4T^{3/4}\eps^{1/4}.
\]
We make no claim of optimality for the fourth-root rate.

\begin{proof}[Proof of Theorem~\ref{intro:flow}\textup{(iii)} and the weighted estimate]
At zero the corrected trace is $M_{U_0}$. For $t>0$,
fix $3\varrho/2<\beta'<1/(4\bar\theta)$ once and
use \eqref{kg100:prepared} at exponent $\beta'$ and length $\eps$
with $\ell_0=1$. Since
$\|f\|_{\HH_{3\varrho/2}}\le\|\exp(-(\beta'-3\varrho/2)|\xi|^2)\|_2\|w_{\beta'} f\|_\infty$,
\eqref{kg81:comparison} and $\TV_x(U_0)\le C\TV_x(F_0;\HH_{3\varrho/2})$ give
\[
 \|G^\eps(t)-K_0(t/\eps)-M_{\mathcal K_t U_0}\|_{L^1_x\HH_{3\varrho/2}}
 \le C\min\{t,t^{3/4}\eps^{1/4}\}\TV_x(U_0)
      +C\eps\TV_x(F_0;\HH_{3\varrho/2}).
\]
For $0\le\beta<3\varrho/2$, \eqref{kg100:short} and \eqref{kg31:time}
bound the same error in $L^1_x\HH_\beta$ by
\[
 Ct(3\varrho/2-\beta)^{-1/2}\TV_x(F_0;\HH_{3\varrho/2}).
\]
Taking the minimum gives the weighted assertion and, at $\beta=0$,
\eqref{kg81:limit}.
\end{proof}

\section{Riemann problems and uniqueness}\label{sec:identification}

The $H$-theorem enters the identification of the flow through
the physical entropy inequality. To obtain uniqueness we use
in addition the small variation of both solutions and the
Lipschitz bound for the limiting semigroup. The comparison
applies to every solution in the indicated Euler class, whether
or not it arises as a kinetic limit.

For the full Euler Riemann problem in Lagrangian coordinates,
Chen and Frid proved uniqueness for locally
BV entropy solutions with small state range in Theorem~4.1 of \cite{CF}. Chen, Frid and Li
\cite{CFL} treated large oscillations. For self-similar solutions
see also \cite{ER}. We derive the Riemann property from the
semigroup estimates and the physical entropy inequality in
Eulerian coordinates. We then localize the two comparisons of
Bressan and Guerra in Section~3 of \cite{BG} to intervals without
boundary data, using the propagation argument (15.9) of Bianchini and
Bressan \cite{BB}. The estimate compares two small-BV
solutions in $L^1$. For stability against a wider class of
perturbations in $L^2$ see \cite{CVfull,CFK}.

\subsection{Local uniqueness}
\begin{proposition}[Riemann data and local comparison]\label{prop-Euler-local}
Let $\mathcal S$ be a semigroup of solutions of \eqref{eqtn:Euler}
satisfying the entropy inequality for $(\eta,q)$, defined for all
sufficiently small $D_0$, including data with distinct end states. Assume it
fixes constants, commutes with translations and satisfies
\eqref{est-Euler-cone}--\eqref{kg31:scale} with $\mathcal S$ in
place of $\mathcal K$. Assume that $\Lambda$ strictly exceeds the
absolute eigenvalues of the flux Jacobians averaged along segments
between the states under consideration. Then:

\smallskip\noindent\textup{(i)}
For step data the trajectory is the ordered Riemann fan of
Lax shocks, centered rarefactions and a contact, with waves of
zero strength omitted.

\smallskip\noindent\textup{(ii)}
Let $I$ be a bounded open interval. Suppose $U\in C([0,T];L^1(I;\R^3))$
satisfies
\begin{equation}\label{eqtn_entropy_strip}
 \partial_t U+\partial_x\flux(U)=0,\qquad
 \partial_t\eta(U)+\partial_x q(U)\le0
 \quad\text{in }(0,T)\times I .
\end{equation}
There exists $\delta_{\rm E}>0$, independent of $I$ and $T$,
such that if
\[
 \sup_{0\le t\le T}
 \big(\|U(t)-\bar U\|_{L^\infty(I)}+|D_xU(t)|(I)\big)
 \le\delta_{\rm E},
\]
then for every $V$ with $D_0(V)\le 3\delta_{\rm E}$,
\begin{equation}\label{ineq-domain-dependence}
 \|U(t)-\mathcal S_t V\|_{L^1(I(t))}
 \le L\|U(0)-V\|_{L^1(I)}
 \qquad(0\le t\le T,\ I(t)\ne\varnothing).
\end{equation}
\end{proposition}

\begin{proof}
The extension $\widetilde U(t)$ of $U(t)$ by $\bar U$ off $I$ satisfies
\[
 D_0(\widetilde U(t))\le |D_x U(t)|(I)
          +3\|U(t)-\bar U\|_{L^\infty(I)}\le 3\delta_{\rm E}.
\]
Choose $\delta_{\rm E}$ so that the hypotheses apply also
to all restarts of these extensions. We first reduce the
comparison to the behavior at a step.

\emph{Time slices.}
Testing conservation on $I$ against spatial tests of supremum norm
one, using time continuity
at both endpoints, gives
\begin{equation}\label{est_time_strip}
 \|U(t)-U(s)\|_{L^1(I)}
 \le \sup\|D\flux\|\int_s^t |D_xU(r)|(I)\,dr
 \qquad(0\le s<t\le T).
\end{equation}
In particular, $U\in BV((0,T)\times I)$. By
Theorem~3.78 of \cite{AFP}, the points of neither approximate
continuity nor approximate jump form an $\mathcal H^1$-null set.
Its time projection is null. Fix a Lebesgue point $\tau\in(0,T)$ of the lower semicontinuous
function $t\mapsto |D_xU(t)|(I)$ outside this projection.
We prove
\begin{equation}\label{eq-local-tangent}
 \lim_{s\downarrow0}\frac1s
 \|U(\tau+s)-\mathcal S_s\widetilde U(\tau)\|_{L^1(I(s))}=0 .
\end{equation}

\emph{Comparison at a point.}
For every $y\in I$, $U(\tau+sr,y+sz)$ converges in
$L^1_{\rm loc}(\R^2)$ to a constant or a planar jump $W(r,z)$
as $s\downarrow0$ (cf.\ \cite{BDL}).
Rescaling \eqref{eqtn_entropy_strip} gives both relations for $W$.
A nontrivial jump across $r=0$ violates conservation. Thus,
with brackets denoting right minus left traces,
\[
 W(r,z)=
 \begin{cases}U^-&z<\sigma r,\\ U^+&z>\sigma r,\end{cases}
 \qquad [\flux]=\sigma[U],\quad [q]\le\sigma[\eta],
 \quad |\sigma|<\Lambda .
\]
Indeed, $\sigma$ is an eigenvalue of the averaged flux Jacobian
for a jump. We take $\sigma=0$ for a constant. For each $R>0$,
\begin{equation}\label{conv_jump_slices}
 \sup_{0\le r\le1}\int_{-R}^R
       |U(\tau+sr,y+sz)-W(r,z)|\,dz\longrightarrow0 .
\end{equation}
The integral tends to zero in $L^1(0,1)$ and is uniformly
Lipschitz in $r$, since
\[
 s^{-1}\|U(\tau+sr)-U(\tau+sr')\|_{L^1(I)}
 +|\sigma|\,|[U]|\,|r-r'|\le C\delta_{\rm E}|r-r'|
\]
by \eqref{est_time_strip}. At $r=0$ this identifies
$U^\pm=U(\tau,y\pm)$.

\emph{Riemann data.}
We now prove the assertion about steps. Let $V$ have a single
jump at zero. Dilation covariance gives
\[
 (\mathcal S_t V)(x)=Y(x/t),\qquad Y=\mathcal S_1 V,\qquad t>0.
\]
The cone estimate fixes the exterior states. In fact, the following
argument applies to any self-similar entropy solution of small
variation near $\bar U$ with these end states. In $z=x/t$ the
distributional equations read
\[
 D_z(\flux(Y))-z\,D_zY=0,\qquad D_z(q(Y))-z\,D_z(\eta(Y))\le0 .
\]
Indeed, one may test with $\psi(t)\chi(x/t)$ away from $t=0$.
The atomic parts give the jump relations above with $\sigma=z$.

Choose disjoint open intervals about the three speeds at $\bar U$.
For nearby states $A,B$, each interval contains the corresponding
eigenvalue of both $D\flux(A)$ and
$\int_0^1 D\flux(A+\theta(B-A))\,d\theta$.
Thus every jump lies in the interval of its family.
In primitive coordinates the acoustic directions
$(\rho,\pm c,2\theta/3)$ differentiate $u\pm c$ to $\pm4c/3$,
where $c=\sqrt{5\theta/3}$. Normalize the acoustic eigenvectors
by $D\lambda_i r_i=1$. For the middle field use
$(\rho,0,-\theta)$, along which $u$ and $\rho\theta$ are constant.
We use the corresponding vectors in conserved coordinates below.

For a jump from $A$ to $B$ write $B-A=h r_i(A,B)$, with a smooth
eigenvector of the averaged matrix equal to $r_i(A)$ on the diagonal.
The implicit function theorem gives the entire local branch $B(h)$
and its speed $\sigma(h)$. The middle branch consists of contacts,
since varying the density at fixed velocity and pressure gives
$[\flux]=u[U]$. On either acoustic branch,
\[
 B'(0)=r_i(A),\quad
 \sigma(h)=\lambda_i(A)+h/2+O(h^2),\quad
 \lambda_i(B(h))=\lambda_i(A)+h+O(h^2),
\]
by expansion of the averaged matrix at $A+hr_i(A)/2$.
Differentiating Rankine--Hugoniot and using
\eqref{eq_entropy_variables} gives
\begin{equation}\label{kg78:hugoniot}
 \frac{d}{dh}\big([q]-\sigma(h)[\eta]\big)
 =\sigma'(h)\big(\eta(A)-\eta(B)-D\eta(B)(A-B)\big).
\end{equation}
Since $\sigma'(0)=1/2$, strict convexity makes the derivative
in \eqref{kg78:hugoniot} positive for small nonzero $h$.
The defect vanishes at zero. Thus admissibility forces $h<0$ and
$\lambda_i(B)<z<\lambda_i(A)$.

Write $D^d$ for the nonatomic part of the derivative. By the BV
chain rule,
\[
 (D\flux(Y)-zI)D^dY=0 .
\]
Thus $D^dY$ vanishes off the three intervals. In the $i$th interval
it is carried by the continuity points where $g(z)=\lambda_i(Y(z))-z$
vanishes and is parallel to $r_i(Y)$. For scalar $g\in BV_{\rm loc}$, using its approximate representative
in the diffuse term, $\one_{\{g=0\}}D^dg=0$. Indeed,
\[
 D\big(\delta\arctan(g/\delta)\big)
 =\frac{D^dg}{1+(g/\delta)^2}
 +\sum_{z\in J_g}\big[\delta\arctan(g/\delta)\big](z)\,\delta_z .
\]
As $\delta\downarrow0$ the left side tends to zero in distributions;
on compact subintervals the first term converges in total variation
to $\one_{\{g=0\}}D^dg$ and the jump sum to zero, by domination
by $|D^dg|$ and $|[g]|$, respectively.
In an acoustic interval write
$D^dY=r_i(Y)\,d\alpha$. Then $D^dg=d\alpha-dz$ and
$d\alpha$ is carried by $\{g=0\}$. Hence
\begin{equation}\label{kg100a:sector}
 D^dY=r_i(Y)\one_{\{g=0\}}\,dz,\qquad
 Dg=-\one_{\{g\ne0\}}\,dz+\sum_{z\in J_Y}[g](z)\delta_z ,
\end{equation}
where the sum runs over jumps in that interval. Each jump has
$g(z-)>0>g(z+)$. Thus $g$ is nonincreasing. A shock precludes
any other wave in its interval. In the absence of a shock the
zero set is an interval, possibly empty or a point, and
\eqref{kg100a:sector} gives a centered rarefaction there.
In the middle interval $D^dg=-dz$ and $[g]=0$ at every contact.
Thus $g$ has at most one zero. This excludes diffuse variation
and allows at most one contact, since $u^-=u^+=z$ there.

The three strengths are uniquely determined by the end states.
For $h\ge0$ use the flow of $r_i$ for time $h$ on each acoustic
family, and for $h<0$ use $B(h)$. Use the middle Hugoniot curve
for either sign. The maps are jointly $C^1$ in the base state
and strength since their values and first derivatives agree at
zero. The ordered composition has strength derivative
$[r_1,r_2,r_3]$ at zero, invertible uniformly near $\bar U$.
Each strength is bounded by a constant times the variation in its
interval. The inverse function theorem therefore fixes all three,
including zero strengths. They determine the speeds and the
rarefaction profiles by \eqref{kg100a:sector}.
In particular, the planar tangent above is itself a self-similar
entropy solution for $r>0$, so $W(r)=\mathcal S_r W(0)$.

\emph{Comparison at the cuts.}
By translation, dilation and the cone estimate,
\[
 \int_{-\Lambda}^{\Lambda}
 |(\mathcal S_s\widetilde U(\tau))(y+sz)-W(1,z)|\,dz
 \le L\int_{-2\Lambda}^{2\Lambda}
 |U(\tau,y+sz)-W(0,z)|\,dz
\]
for $2\Lambda s<\operatorname{dist}(y,\R\setminus I)$.
Applying \eqref{conv_jump_slices} at $r=0,1$ gives
\begin{equation}\label{est-jump-agreement}
 \int_{y-\Lambda s}^{y+\Lambda s}
 |U(\tau+s)-\mathcal S_s\widetilde U(\tau)|\,dx=o(s).
\end{equation}

\emph{Recovery of the variation.}
Partition $I$ at finitely many interior points. For every open
component $J$ we claim
\begin{equation}\label{eq_shrinking_variation}
 \lim_{s\downarrow0}\frac1s\int_0^s
 \big|\,|D_xU(\tau+r)|(J(r))-|D_xU(\tau)|(J)\,\big|\,dr=0 .
\end{equation}
By lower semicontinuity on each open $J'\Subset J$,
\[
 \liminf_{r\downarrow0}|D_xU(\tau+r)|(J(r))
 \ge \sup_{J'\Subset J}|D_xU(\tau)|(J')=|D_xU(\tau)|(J).
\]
At every partition point $y$, \eqref{conv_jump_slices} gives
\begin{equation}\label{ineq-atom-recovery}
 \liminf_{r\downarrow0}|D_xU(\tau+r)|((y-\Lambda r,y+\Lambda r))
 \ge |D_z W(1)|((-\Lambda,\Lambda))=|U(\tau,y+)-U(\tau,y-)|
\end{equation}
since $|\sigma|<\Lambda$. Denote these finitely many variations
on intervals and jump neighborhoods by $m_j(r)$ and their respective
lower bounds by $m_j(0)$. In particular, $(m_j(0)-m_j(r))_+\to0$ for every $j$.
By disjointness for small $r>0$ and
$\sum_jm_j(0)=|D_xU(\tau)|(I)$,
\[
 \sum_j|m_j(r)-m_j(0)|
 \le |D_xU(\tau+r)|(I)-|D_xU(\tau)|(I)
        +2\sum_j(m_j(0)-m_j(r))_+ .
\]
Averaging proves \eqref{eq_shrinking_variation}.
By \eqref{ineq-atom-recovery} no continuity assumption at the cuts is needed.

\emph{Comparison between partition points.}
Extend $U(\tau)|_J$ by its interior traces, constant on each
complementary half-line. This preserves its variation on $J$.
By the cone and variation bounds for $\mathcal S$,
\begin{equation}\label{est_local_semigroup_tv}
 |D_x \mathcal S_r\widetilde U(\tau)|(J(r))\le C|D_xU(\tau)|(J).
\end{equation}
Write $Z(r)$ for either $U(\tau+r)$ or $\mathcal S_r\widetilde U(\tau)$,
and let $U_J$ be the mean of $U(\tau)$ on $J$.
For $0\le r\le s<\min\{T-\tau,|J|/(4\Lambda)\}$ we have
$|J(r)|\ge |J|/2$. Comparing means on $J(r)$ and using
\eqref{est_time_strip} and the time bound for $\mathcal S$, we obtain
\begin{align*}
 \|Z(r)-U_J\|_{L^\infty(J(r))}
 &\le |D_x Z(r)|(J(r))+|D_xU(\tau)|(J)
 +\frac{2}{|J|}\|Z(r)-U(\tau)\|_{L^1(J)}\\
 &\le |D_x Z(r)|(J(r))+|D_xU(\tau)|(J)+C\delta_{\rm E}r/|J| .
\end{align*}
Thus
\begin{equation}\label{est_frozen_flux}
 \begin{aligned}
 &|D_x(\flux(Z(r))-D\flux(U_J)Z(r))|(J(r))\\
 &\quad\le C |D_xZ(r)|(J(r))
       \big(|D_xZ(r)|(J(r))+|D_xU(\tau)|(J)+\delta_{\rm E}r/|J|\big).
 \end{aligned}
\end{equation}
For a unit left eigenvector $l$ of $D\flux(U_J)$ with speed $\lambda$
and $\chi\in C_c^1(J(s))$, the test $l\,\chi(x+\lambda(s-r))$
is supported in $J(r)$ at time $r$. Hence
\begin{align*}
 &\int_{J(s)} l\cdot\big(Z(s,x)-U(\tau,x-\lambda s)\big)\chi(x)\,dx\\
 &\quad=-\int_0^s\int_{J(r)}\chi(x+\lambda(s-r))\,
                 l\cdot dD_x\big(\flux(Z(r))-D\flux(U_J)Z(r)\big)\,dr .
\end{align*}
For $Z(r)=U(\tau+r)$, \eqref{eq_shrinking_variation} and boundedness give
\[
 \lim_{s\downarrow0}\frac1s\int_0^s
       |D_x Z(r)|(J(r))^p\,dr=|D_xU(\tau)|(J)^p,\qquad p=1,2 .
\]
For the other trajectory use \eqref{est_local_semigroup_tv}.
Subtract the identities and apply \eqref{est_frozen_flux} with
$J$ fixed. By duality and uniform conditioning of the left eigenbasis,
\begin{equation}\label{ineq-local-linear}
 \limsup_{s\downarrow0}\frac1s
 \|U(\tau+s)-\mathcal S_s\widetilde U(\tau)\|_{L^1(J(s))}
 \le C |D_xU(\tau)|(J)^2 .
\end{equation}

For $k\ge2$ cut at the distinct first crossings of the levels
$j|D_xU(\tau)|(I)/k$, $1\le j<k$, by the cumulative variation
$x\mapsto |D_xU(\tau)|(I\cap(-\infty,x])$. Make no cuts for
zero variation. Each open component has variation at most
$|D_xU(\tau)|(I)/k$, since a larger increase would put a level
strictly between its interior traces. For fixed $k$, the intervals
$J(s)$ and the jump neighborhoods cover $I(s)$ up to endpoints
for all small $s$. By \eqref{est-jump-agreement} and \eqref{ineq-local-linear}
the upper limit in \eqref{eq-local-tangent} is at most
\[
 C\sum_J |D_xU(\tau)|(J)^2\le C|D_xU(\tau)|(I)^2/k .
\]
Let $k\to\infty$.

\emph{Propagation.}
Fix $t$ with $I(t)\ne\varnothing$. As in (15.9) of \cite{BB}, let
\[
 d(r)=\|\mathcal S_{t-r}\widetilde U(r)-\mathcal S_t V\|_{L^1(I(t))},\qquad 0\le r\le t.
\]
Since $(I(r+s))(t-r-s)=I(t)$, the semigroup property and
the cone bound give, for $0<s\le t-r$,
\[
 |d(r+s)-d(r)|
 \le L\|U(r+s)-\mathcal S_s\widetilde U(r)\|_{L^1(I(r+s))}
 \le L\|U(r+s)-\mathcal S_s\widetilde U(r)\|_{L^1(I(s))}.
\]
The last term is $O(\delta_{\rm E}s)$ by \eqref{est_time_strip}
and the time bound, and $o(s)$ for a.e.\ $r$ by \eqref{eq-local-tangent}.
Thus $d$ is Lipschitz with $d'=0$ a.e., and
$d(t)=d(0)\le L\|U(0)-V\|_{L^1(I)}$.
\end{proof}

\subsection{Euler uniqueness from the kinetic flow}

\begin{mainthm}[Kinetic construction and uniqueness for Euler]\label{kg100a:unique}
For sufficiently small $D_0(V)$ the flow $\mathcal K_t V$ is an
Euler entropy solution and resolves every Riemann step into
the ordered elementary waves. Let $I$ be an open interval, possibly
unbounded, and let $U,W$ satisfy \eqref{eqtn_entropy_strip} on
$(0,T)\times I$ with distributional initial traces. Suppose that
for $Z=U,W$,
\[
 \mathop{\rm ess\,sup}_{0<t<T}
 \big(\|Z(t)-\bar U\|_{L^\infty(I)}+|D_xZ(t)|(I)\big)\le\delta
\]
with $\delta>0$ sufficiently small. There are $C,L$ independent of $\delta,I,T$
such that, for $\Lambda=|\bar u|+\bar c+C\delta$ and the continuous
$L^1_{\rm loc}$ representatives,
\begin{equation}\label{kg100a:two}
 \|U(t)-W(t)\|_{L^1(I(t))}
 \le L\|U(0)-W(0)\|_{L^1(I)},\qquad 0\le t\le T .
\end{equation}
On the line $U(t)=\mathcal K_t U(0)$.
\end{mainthm}

\begin{proof}
We apply Proposition~\ref{prop-Euler-local} with
$\mathcal S=\mathcal K$. Proposition~\ref{kg108:semigroup} and
Lemma~\ref{kg31:cone} give
\[
 \sup_{s\ge0}D_0(\mathcal K_s V)\le C_0 D_0(V),\qquad
 \sup_{s\ge0}\TV_x(\mathcal K_s V)\le C_0\TV_x(V).
\]
Take $C_0\ge1$. Apply \eqref{kg37:composition}--\eqref{kg37:cone}
on the ball of radius $3C_0\delta$ to include every restart
from the extensions by $\bar U$.
On the state ball of radius $3C_0^2\delta$ the averaged Jacobians
are $D\flux(\bar U)+O(\delta)$. By simplicity, increasing $C$
makes $\Lambda$ strictly larger than all their absolute speeds.
This proves the Riemann assertion and allows $\delta_{\rm E}=\delta$
in \eqref{ineq-domain-dependence}.

On a bounded $I$, test conservation against a countable dense
set of spatial tests in the unit ball of $C_0(I;\R^3)$, chosen
in $C_c^1$. For $Z=U,W$ this gives
\[
 \|Z(t)-Z(s)\|_{L^1(I)}
 \le C\delta |t-s|
\]
on a common set of times of full measure. Extend by continuity
to $[0,T]$. The traces agree with the prescribed ones and the
bounds persist by lower semicontinuity. Extend $W(0)$ by $\bar U$
off $I$ to $V$, so $D_0(V)\le3\delta$. Applying
\eqref{ineq-domain-dependence} first to $W$ gives
$W(t)=\mathcal K_tV$ on $I(t)$. Applying it to $U$ gives
\eqref{kg100a:two}. Exhaustion proves the unbounded case.
On the line take $V=U(0)$ in \eqref{ineq-domain-dependence}
on each bounded interval.
\end{proof}

\subsection{Vanishing viscosity}
\begin{lemma}\label{kg108:viscosity}
Let $S$ be the vanishing viscosity semigroup of Theorem~1 of \cite{BB}
for \eqref{eqtn:Euler}. For small data it satisfies
\eqref{est-Euler-cone}--\eqref{kg31:scale} (with possibly larger constants)
and the Euler entropy inequality, with the given initial trace.
\end{lemma}
\begin{proof}
On a closed ball about $\bar U$ in the physical region the speeds
$u-c,u,u+c$, $c=\sqrt{5\theta/3}$, are separated. In primitive
variables $(\rho,u,\theta)$ the directions $(\rho,\pm c,2\theta/3)$
differentiate $u\pm c$ to $\pm4c/3$, and $(\rho,0,-\theta)$
annihilates the derivative of $u$. The left limits lie in a
smaller concentric ball, as required in (1.14) of \cite{BB}.

Let $V^\lambda$ denote the approximation with viscosity $\lambda I$.
By Theorem~1, (1.15)--(1.18) of \cite{BB}, both $V^\lambda(t)$ and
$S_tV$ have variation at most $C\TV_x(V)$ and differ from $V$ by
$L^1$ functions. They retain its end states and hence stay in the
ball for small data. Take $\Lambda$ larger than both the speed in
(13.13) of \cite{BB} and $\sup\|D\flux\|$ on the ball.
Applying that estimate on compact subintervals of $J(t)$ gives
\eqref{est-Euler-cone}. Replacing $W$ by $V$ on an interval, as in the proof
of (13.13) of \cite{BB}, costs at most
$\TV_x(V)+\TV_x(W)+2\|V-W\|_\infty$ in total variation, within the same threshold.

By \eqref{eq_entropy_variables} and the convexity proved there,
\begin{equation}\label{visc18}
 \partial_t\eta(V^\lambda)+\partial_x q(V^\lambda)
 =\lambda\partial_{xx}\eta(V^\lambda)
 -\lambda D^2\eta(V^\lambda)[V^\lambda_x,V^\lambda_x]
 \le\lambda\partial_{xx}\eta(V^\lambda).
\end{equation}
The upper bound in \eqref{visc18} tends to zero in distributions.
Local $L^1$ convergence gives the entropy inequality. For $\phi\in C_c^1(\R;\R^3)$,
weak conservation gives
\[
 \left|\int (S_tV-S_sV)\cdot\phi\,dx\right|
 \le \|\phi\|_\infty\int_s^t\TV_x(\flux(S_rV))\,dr
 \le C\|\phi\|_\infty(t-s)\TV_x(V)\qquad(s<t).
\]
This proves \eqref{kg31:time}. Translation invariance and
\eqref{kg31:scale} follow by uniqueness before passage to the
limit, since $V^\lambda(Tt,Tx)$ has viscosity $\lambda/T$.
In particular, finite propagation gives
\begin{equation}\label{Euler-cutoff}
 S_t U_0=\lim_{R\to\infty}S_t\big(\bar U+\mathbf1_{[-R,R]}(U_0-\bar U)\big)
 \quad\text{in }L^1_{\mathrm{loc}}(\R).
\end{equation}
\end{proof}

\begin{corollary}[Agreement with vanishing viscosity]\label{kg100b:visc}
Let $S_t$ be the semigroup of Theorem~1 of \cite{BB} for
\eqref{eqtn:Euler}. For sufficiently small $D_0(U_0)$,
including distinct end states,
\begin{equation}\label{kg100b:agreement}
 \mathcal K_t U_0=S_t U_0,\qquad t\ge0.
\end{equation}
\end{corollary}
\begin{proof}
By Lemma~\ref{kg108:viscosity}, $S_tU_0$ has the required entropy,
trace and variation bounds. Theorem~\ref{kg100a:unique} gives
\eqref{kg100b:agreement}.
\end{proof}

This comparison is a posteriori: the kinetic construction and the
uniqueness argument above do not use the vanishing viscosity
semigroup.

\section*{Part V. Irreversible gas dynamics}
We first compare the kinetic and Euler production measures, including
in shrinking tubes around jump curves. Section~\ref{c:thermo} identifies
production at shocks and its absence at contacts. Section~\ref{i:sec}
separates the initial layer from shock production. We then determine
the time scale of the onset of production in a smooth compression
and recover the entropy gained along mass paths.

\section{Quantitative convergence of entropy production}\label{sec_entropy_line}

\begin{lemma}[Oscillation and end states]\label{kg150:osc}
Let $X=\HH_\beta$ and $Y=\HH$ for $\beta\ge0$, or let $X=Y=\R^3$.
If a measurable $z:\R\to X$ satisfies
$\|z(x)-z(x')\|_X\le A$ for a.e.\ $(x,x')$ and $z\in L^1_xY$, then
\begin{equation}\label{kg150:osc-est}
 \|z\|_{L^\infty_xX}\le A .
\end{equation}
A field of finite $X$-valued variation has essential limits at both
ends. For $X=\HH_\beta$, the same conclusion holds if only
$\|\TV_x(f(\cdot,\xi))\|_X<\infty$ and $f(x)\in X$ a.e.
In this case the $X$-oscillation is at most
$\|\TV_x(f(\cdot,\xi))\|_X$.
Two such fields at finite $L^1_xY$ distance have equal end states.
\end{lemma}
\begin{proof}
Choose $x_j$ in the full-measure set of sections for the oscillation
bound with $\|z(x_j)\|_Y\to0$, using integrability.
For a.e.\ $x$ pass to the limit in
$\|z(x)-z(x_j)\|_X\le A$ by lower semicontinuity of the $X$ norm in $Y$.
For a BV field the variation of each tail tends to zero, giving the
limits by completeness. In the fixed-velocity case scalar BV gives
the limits for a.e.\ $\xi$. By Fubini there is a full-measure set of
$x$ on which the values agree a.e.\ in $\xi$ with scalar BV representatives.
Differences from a fixed value in this set are dominated by
$\TV_x(f(\cdot,\xi))$. Dominated convergence along every sequence
in this set tending to either end gives the essential limits in $X$.
The same domination of pairwise differences gives the oscillation bound. Finally the difference of two end states
must vanish in $Y$ by integrability on the corresponding half-line.
\end{proof}

Put $\mathcal W=\HH_{3\varrho/2}$. Decrease the state ball after
choosing $\varrho$. For every fixed $k\ge0$ and $f\ge0$, $f\in\mathcal W$,
\begin{equation}\label{i:margin}
 \sup_{U,\xi}\langle\xi\rangle^k
 \frac{\mu}{e^{3\varrho|\xi|^2/2} M_U}\le C_k,\qquad
 \int\langle\xi\rangle^k h_{M_U}(f)\,d\xi
 \le C_k\|f-M_U\|_\HH\|f-M_U\|_{\mathcal W}.
\end{equation}
Indeed, take $|1/(2\theta)-1/(2\bar\theta)|<\varrho/2$,
absorb the linear term in the Gaussian and apply Cauchy--Schwarz
to $h_{M_U}(f)\le |f-M_U|^2/M_U$ for $f\ge0$.
In particular, the right side is at most $C_k\|f-M_U\|_{\mathcal W}^2$.

\begin{lemma}[Relative entropy currents]\label{kg149:current}
For states $U,V,B$ in the ball, let $m=M_V$ and $f\ge0$ with $f\in\mathcal W$.
Then
\begin{align}
 h_m(f)-h_m(M_U)&=h_{M_U}(f)+(f-M_U)\log(M_U/m),\label{kg149:curr-id}\\
 \int(1+|\xi_1|)|h_m(f)-h_m(M_U)|\,d\xi
 &\le C\big(\|f-M_U\|_{\mathcal W}+|U-V|\big)\|f-M_U\|_\HH,\label{kg149:curr-est}\\
 \int(1+|\xi_1|)|h_m(M_B)-h_m(M_U)|\,d\xi
 &\le C(|B-V|+|U-V|)|B-U|.\label{kg149:macro-est}
\end{align}
\end{lemma}
\begin{proof}
The identity follows from the definition of $h_m$.
Bound the first term of \eqref{kg149:curr-id} by \eqref{i:margin}
and the second by Cauchy--Schwarz and
$|\log(M_U/m)|\le C\langle\xi\rangle^2|U-V|$.
For \eqref{kg149:macro-est}, differentiate $h_m(M_A)$ along the segment from
$U$ to $B$: its derivative in $A$ is $DM_A\log(M_A/m)$.
Use the same logarithmic bound and the Gaussian margin \eqref{I:margin}.
\end{proof}

\begin{lemma}[Testing a difference of production measures]\label{kg149:measure}
On a strip $[a,b]\times\R$ with $a<b$, let $P_1,P_2$ be nonnegative
locally finite measures, with $P_2$ finite. Suppose for smooth tests
$\chi$ of compact spatial support that
\begin{equation}\label{kg149:balance}
 \int_{[a,b]\times\R}\chi\,d(P_1-P_2)
 =-\left[\int\chi D\,dx\right]_a^b
  +\int_a^b\!\!\int(\chi_tD+\chi_xJ)\,dx\,dt ,
\end{equation}
where $D\in L^1([a,b]\times\R)$, $D(a),D(b)\in L^1_x$ are the
given endpoint traces, and $J=J_1+J_2$ with
$J_1\in L^1([a,b]\times\R)$ and $J_2\in L^1([a,b];L^2_x)$.
Then $P_1$ is finite and \eqref{kg149:balance} holds for $\chi=1$.
If $J_2=0$, it holds for all bounded Lipschitz tests on the strip, with
\begin{equation}\label{kg149:test-est}
 \begin{aligned}
 \left|\int_{[a,b]\times\R}\chi\,d(P_1-P_2)\right|
 &\le \|\chi\|_\infty(\|D(a)\|_1+\|D(b)\|_1)\\
 &\quad+\operatorname{Lip}(\chi)\int_a^b(\|D(t)\|_1+\|J_1(t)\|_1)\,dt .
 \end{aligned}
\end{equation}
\end{lemma}
\begin{proof}
Choose a smooth cutoff $0\le\chi_R(x)=\chi_1(x/R)\le1$, equal to one
on $[-R,R]$, zero off $[-2R,2R]$, increasing to one as $R\to\infty$.
Testing \eqref{kg149:balance} gives
\begin{equation}\label{i:cutoff}
 \begin{aligned}
 \int\chi_R\,dP_1&\le P_2([a,b]\times\R)+\|D(a)\|_1+\|D(b)\|_1\\
 &\quad+C R^{-1}\int_a^b\|J_1(t)\|_1\,dt
      +C R^{-1/2}\int_a^b\|J_2(t)\|_2\,dt .
 \end{aligned}
\end{equation}
Monotone convergence gives finite mass. Both flux terms vanish
as $R\to\infty$, proving the identity for $\chi=1$.
For $J_2=0$ multiply a bounded Lipschitz $\chi$ by $\chi_R$.
Extend constantly in time past the endpoints, then mollify.
On the compact strip the tests converge uniformly and their
derivatives converge almost everywhere with a uniform bound.
Dominated convergence applies to the currents, the endpoint traces
and the finite measures. Remove the spatial cutoff at cost at most
$C R^{-1}\|\chi\|_\infty\int_a^b\|J_1(t)\|_1\,dt$.
The identity now gives \eqref{kg149:test-est}.
\end{proof}

\begin{mainthm}[Comparison of the production measures]\label{thm-production-line}
Under the hypotheses of Theorem~\ref{thm.main}, let $U(t)=\mathcal K_tU_0$ and let
$\mathcal P$ be the entropy production of $U$ in \eqref{eq:Euler-entropy-limit}.
For $\mathcal P^\eps$ defined in \eqref{def-kinetic-entropy} and every $T>0$,
\begin{equation}\label{est-production-total}
 \sup_{0\le s\le t\le T}
 \left|\int_s^t\!\!\int_\R\mathcal P^\eps\,dx\,dr
       -\mathcal P([s,t]\times\R)\right|
 \le C\big(\omega_T(\eps)+\ell\big)\TV_x(U_0)^2 .
\end{equation}
More generally, for every bounded Lipschitz function $\chi$ on $[s,t]\times\R$,
\begin{equation}\label{ineq_production_tests}
 \begin{aligned}
 &\left|\int_s^t\!\!\int_\R \chi\mathcal P^\eps\,dx\,dr
          -\int_{[s,t]\times\R}\chi\,d\mathcal P\right|\\
 &\qquad\le C\big(\|\chi\|_\infty+(t-s)\operatorname{Lip}(\chi)\big)
       \big(\omega_T(\eps)+\ell\big)\TV_x(U_0)^2 .
 \end{aligned}
\end{equation}
Here $\omega_T$ is the modulus in \eqref{eqtn_limit} and $C$ is independent of $T$.
In both bounds one may replace $(\omega_T(\eps)+\ell)\TV_x(U_0)$ by
\[
 \|\phi_\ell*U_0-U_0\|_1+\min\{T,T^{3/4}\eps^{1/4}\}\TV_x(U_0).
\]
\end{mainthm}

\begin{proof}
With data $U_0$ and lengths $\ell_0\eps$, \eqref{kg37:direct}
identifies the local limit in Proposition~\ref{prop_local_Euler}
as $U$. Thus \eqref{weak-Euler}, \eqref{weak_entropy} and
\eqref{est:limit-production} hold for $U$. In particular,
$\mathcal P$ charges no time slice, including $t=0$.
We now take any $\ell\ge\ell_0\eps$.

Put $U_-=U_0(-\infty)$. By \eqref{kg31:time} and \eqref{eqtn_limit},
$U(t)-U_0$ and $U^\eps(t)-U(t)$ are integrable.
Lemma~\ref{kg150:osc} gives their common left end state. By \eqref{est_BV},
\eqref{est-Euler-cone} and \eqref{est_microscopic_sup},
with $w=e^{|\xi|^2/(8\bar\theta)}\mu^{-1/2}$,
\begin{equation}\label{bound_Maxwellian_difference}
 \|U(t)-U_-\|_\infty+\|U^\eps(t)-U_-\|_\infty
 +\|w(F^\eps(t)-M_{U(t)})\|_{L^\infty_{x,\xi}}
 \le C\TV_x(U_0).
\end{equation}
Here we used the uniform bound on $wDM_U$.

Subtract the relative entropy currents before integrating in space.
With $h$ as in \eqref{i:rel}, set
\begin{equation}\label{def:relative-current}
 (\eta^\eps_{\rm rel},q^\eps_{\rm rel})
 =\int(1,\xi_1)\big[h_{M_{U_-}}(F^\eps)-h_{M_{U_-}}(M_U)\big]\,d\xi .
\end{equation}
The choice of $\varrho$ in the proof of Theorem~\ref{thm-kinetic}
ensures $3\varrho/2<1/(8\bar\theta)$.
Thus \eqref{bound_Maxwellian_difference} bounds
$\|F^\eps-M_U\|_{L^\infty_x\mathcal W}$ by $C\TV_x(U_0)$.
Apply \eqref{kg149:curr-est} with $m=M_{U_-}$ and integrate in $x$.
Then \eqref{eqtn_limit} gives
\begin{equation}\label{est_current_difference}
 \sup_{0\le r\le T}\big(\|\eta^\eps_{\rm rel}(r)\|_1+\|q^\eps_{\rm rel}(r)\|_1\big)
 \le C\big(\omega_T(\eps)+\ell\big)\TV_x(U_0)^2 .
\end{equation}

By \eqref{eq_entropy_variables}, the affine terms subtracted
from the entropy and its flux are $D\eta(U_-)$ applied to
$U^\eps-U$ and $\M(\xi_1F^\eps)-\flux(U)$, respectively.
They cancel by conservation. Hence \eqref{eqtn_kinetic_balances},
\eqref{weak-Euler} and \eqref{weak_entropy} give
\begin{equation}\label{eq-production-difference}
 \begin{aligned}
 &\int_s^t\!\!\int_\R\chi\mathcal P^\eps\,dx\,dr
    -\int_{[s,t]\times\R}\chi\,d\mathcal P\\
 &\qquad=\int_s^t\!\!\int_\R
 (\eta^\eps_{\rm rel}\partial_r\chi+q^\eps_{\rm rel}\partial_x\chi)\,dx\,dr
 -\left[\int_\R\chi \eta^\eps_{\rm rel}\,dx\right]_s^t .
 \end{aligned}
\end{equation}
Initially this holds for smooth tests of compact spatial support.
For $s<t$, apply Lemma~\ref{kg149:measure} with
$D=\eta^\eps_{\rm rel}$, $J_1=q^\eps_{\rm rel}$ and $J_2=0$,
using \eqref{est:limit-production} and \eqref{est_current_difference}.
This proves \eqref{ineq_production_tests} and, with $\chi=1$,
\eqref{est-production-total}. Both sides of \eqref{eq-production-difference}
vanish for $s=t$. Using \eqref{kg37:direct} in place of
\eqref{eqtn_limit} in \eqref{est_current_difference} gives
the stated refinement.
\end{proof}

\emph{Proof of \eqref{conv-production-line}.}
For fixed $U_0$ and $\ell=\ell_\eps\to0$, apply
\eqref{ineq_production_tests} to $\min\{1,(|x|-R)_+\}$. Then
\[
 \limsup_{\eps\downarrow0}\int_0^T\!\!\int_{|x|>R+1}
        \mathcal P^\eps\,dx\,dr
 \le \mathcal P\big([0,T]\times\{|x|>R\}\big)
 \longrightarrow0\quad(R\to\infty).
\]
On each compact strip approximate $\chi\in C_b([0,T]\times\R)$
uniformly by Lipschitz functions extended constantly in $x$
past the two sides, with supremum norm at most $\|\chi\|_\infty$.
The total masses are uniformly bounded by
\eqref{est-production-rate} and \eqref{est:limit-production}.
The approximation and tail errors on any subinterval are therefore
uniformly small. Applying \eqref{ineq_production_tests} to each
fixed approximant proves \eqref{conv-production-line}.

\newpage
\subsection{Localization along shock and contact curves}
\begin{corollary}[Production along a Lipschitz curve]\label{cor:production-curve}
Under the hypotheses of Theorem~\ref{thm-production-line}, fix $U_0$ and
a Lipschitz function $X:[a,b]\to\R$, where $0\le a<b\le T$. Write
$[f](r)=f(U(r,X(r)+))-f(U(r,X(r)-))$. For $a\le s\le t\le b$,
\begin{equation}\label{eq:production-graph}
 \mathcal P\big(\{(r,X(r)):s\le r\le t\}\big)
 =\int_s^t\big(\dot X[\eta]-[q]\big)\,dr .
\end{equation}
If $h_\eps\to0$ and $\omega_T(\eps)+\ell=o(h_\eps)$ with $h_\eps>0$, then
\begin{equation}\label{eq:production-tube}
 \lim_{\eps\downarrow0}\ \sup_{a\le s\le t\le b}
 \left|\int_s^t\!\!\int_{|x-X(r)|<h_\eps}\mathcal P^\eps\,dx\,dr
       -\int_s^t\big(\dot X[\eta]-[q]\big)\,dr\right|=0 .
\end{equation}
If the graph has zero $\mathcal P$-mass, as on a contact discontinuity,
\eqref{eq:production-tube} holds for every $h_\eps>0$ tending to zero provided
$\ell\to0$.
\end{corollary}

\begin{proof}
Fix $s<t$. For $h>0$ put $d(r,x)=|x-X(r)|$ and $\chi_h=(1-d/h)_+$.
Use $\chi_h$ in \eqref{weak_entropy} by the approximation in
\eqref{eq-production-difference}. Since
$\partial_r\chi_h=-\dot X\partial_x\chi_h$ almost everywhere, setting
$B(r,x)=q(U(r,x))-\dot X(r)\eta(U(r,x))$ gives
\begin{align*}
 \int_{[s,t]\times\R}\chi_h\,d\mathcal P
 &=\int_s^t\frac1h\int_0^h
 \big(B(r,X(r)-y)-B(r,X(r)+y)\big)\,dy\,dr\\
 &\quad-\left[\int_\R\chi_h\eta(U)\,dx\right]_s^t .
\end{align*}
Since $\int_\R\chi_h(r,x)\,dx=h$, the endpoint term is $O(h)$.
By \eqref{est_Euler_time} the spatial slices are BV. For almost every
$r$ the two averages converge to the one-sided traces, and both are
uniformly bounded. Dominated convergence on both sides gives
\eqref{eq:production-graph}, since $\chi_h$ tends to the indicator of
the graph and \eqref{est:limit-production} gives finite mass.

On $[s,t]\times\R$ we have
\[
 \chi_h\le\mathbf1_{\{d<h\}}\le\min\{1,(2-d/h)_+\}.
\]
Both cutoffs equal one on the graph and have Lipschitz constant at most
$(1+\operatorname{Lip}X)/h$. By positivity, \eqref{ineq_production_tests}
and \eqref{eq:production-graph}, the absolute difference in
\eqref{eq:production-tube} with radius $h$ is at most
\begin{equation}\label{est:production-tube}
 \mathcal P\big(\{a\le r\le b,\ 0<d<2h\}\big)
 +C\left(1+\frac{(b-a)(1+\operatorname{Lip}X)}h\right)
 (\omega_T(\eps)+\ell)\TV_x(U_0)^2 .
\end{equation}
The first term tends to zero by continuity from above, even if other shocks
meet the graph. Taking $h=h_\eps$ proves \eqref{eq:production-tube}.
For a graph of zero mass, enlarge $h_\eps$ to
$\max\{h_\eps,\sqrt{\omega_T(\eps)+\ell}\}$ and use positivity.
On a contact $u^\pm=\dot X$ and $q=u\eta$, so the integrand in \eqref{eq:production-graph} vanishes.
\end{proof}

Equations \eqref{kg76:quadratic} and \eqref{est_microscopic_sup} give
$\eps\mathcal P^\eps\le C\TV_x(U_0)^2$.
Thus a tube of radius $o(\eps)$ captures vanishing production, even
when the graph has positive mass.

\section{Shock entropy production and the cubic law}\label{c:thermo}
Use $\pi=\rho\theta$ for pressure and $\mathfrak s_{\rm ph}$ for
specific physical entropy, in units with gas constant one. Thus
\begin{equation}\label{c:entropy}
 \mathfrak s_{\rm ph}=-\eta/\rho
 =\tfrac32\log\theta-\log\rho+C_{\rm gas},
 \qquad \mathcal P=\partial_t(\rho\mathfrak s_{\rm ph})
                  +\partial_x(m\mathfrak s_{\rm ph}).
\end{equation}
Here $C_{\rm gas}$ is the universal constant fixed by the
normalization in \eqref{Maxwellian}. Adding a constant to
specific entropy has no effect on production by mass conservation.

\begin{proposition}\label{c:flux}
Under the hypotheses of Theorem~\ref{thm.main}, let $U_\pm=U_0(\pm\infty)$.
At each finite $t\ge0$,
\begin{align}
 F^\eps(t,\pm\infty)&=M_{U_\pm}\quad\text{in }\HH,
 &\mathcal K_tU_0(\pm\infty)&=U_\pm.\label{c:ends}
\end{align}
For $f\in\HH$ with physical state $B=\M f$ put
$c=\xi-u(B)e_1$ and define the stress defect and conductive energy flux by
\begin{align}
 \Sigma(f)&=\int c\otimes c\, f\,d\xi-\pi(B) I_3,
 &\mathfrak q_{\rm h}(f)&=\tfrac12\int |c|^2c f\,d\xi .
 \label{c:fields}
\end{align}
Then
\begin{equation}\label{c:fluxbound}
 \sup_{t\ge0}\big(\|\Sigma(F^\eps(t))\|_{L^1_x}
             +\|\mathfrak q_{\rm h}(F^\eps(t))\|_{L^1_x}\big)
 \le C\eps \TV_x(U_0).
\end{equation}
\end{proposition}
\begin{proof}
Apply Lemma~\ref{kg150:osc} with $X=Y=\HH$ to
$F^\eps(t),F^\eps(0)$ and with $X=Y=\R^3$ to $\mathcal K_tU_0,U_0$,
using \eqref{est_BV}, \eqref{est-time}, \eqref{est-Euler-cone} and
\eqref{kg31:time}. Convolution in \eqref{eq-preparation} preserves both end states.

With $u=u(B)$, the vanishing mass, longitudinal momentum and
energy moments of $f-M_B$ give
\begin{align*}
 (\Sigma,\mathfrak q_{\rm h})(f)
 &=\int\big(c\otimes c,\tfrac12|c|^2c\big)(f-M_B)\,d\xi,\\
 \M(\xi_1 f)-\flux(B)
 &=\big(0,\Sigma_{11},u\Sigma_{11}+(\mathfrak q_{\rm h})_1\big)^{\mathsf T}.
\end{align*}
On the state ball, $|\Sigma|+|\mathfrak q_{\rm h}|
\le C\|\langle\xi\rangle^3\sqrt\mu\|_2\|f-M_B\|_\HH$.
Now apply \eqref{est:relaxation}.
\end{proof}

\subsection{The production measure on the jump set}
For the cubic order at weak shocks and the vanishing of entropy
production at contacts see Theorems~8.5.1--8.5.2 of Dafermos
\cite{DafBook}. To identify the production
measure we must also exclude a diffuse part and justify summation
over all jumps on almost every time slice.

Let $D_0(U_0)$ be sufficiently small and $U(t)=\mathcal K_tU_0$.
Write $J_t$ for the jump set of $U(t,\cdot)$ and
\begin{equation}\label{c:jt}
 J_{\rm sh}(t)=\{x\in J_t:[\pi](t,x)\ne0\},
 \qquad [b]=b^+-b^- ,
\end{equation}
with $+$ on the right. For a.e. $t$ each jump has a speed $\sigma$
and a mass flux $j=\rho^\pm(u^\pm-\sigma)$. For $j\ne0$ the upstream
state is $U^-$ if $j>0$ and $U^+$ if $j<0$; the other is downstream.
Set
\begin{align}
 R&=\pi_{\rm out}/\pi_{\rm in},&
 \mathfrak d(R)&=\tfrac32\log R-\tfrac52\log\frac{4R+1}{R+4}.
 \label{c:jumpfunction}
\end{align}

For the classical weak-shock expansion in specific volume
see Section~2 of \cite{BDSV}. On an isentrope $1/\rho$ is
proportional to $\pi^{-3/5}$, so in the units of \eqref{c:entropy}
\[
 \frac{1}{12\theta}
 \left.\frac{\partial^2(1/\rho)}{\partial\pi^2}\right|_{\mathfrak s_{\rm ph}}
 =\frac{2}{25\pi^3}.
\]
Evaluated upstream, this gives the leading specific entropy gain
$2(R-1)^3/25$. The symmetric pressure increment in
\eqref{kg102:fifth} gives a positive remainder of order five.
Multiplication by the mass flux in absolute value converts the
gain per unit mass to production per unit time. This gives the
density $j[\mathfrak s_{\rm ph}]$ appearing for a planar shock
in (3.16) of \cite{YWplane}. Here \eqref{c:kinetic} compares the
collision production with the sum of these densities over the
entire time-dependent jump set.

\begin{mainthm}[Cubic shock law]\label{c:main}
For a.e.\ $t>0$ the jumps in $J_{\rm sh}(t)$ are compressive
acoustic shocks with $R>1$, and all other jumps are contacts.
On every finite strip,
\begin{align}
 d\mathcal P(t,x)&=dt\sum_{y\in J_{\rm sh}(t)}
       |j(t,y)|\mathfrak d(R(t,y))\,\delta_y(dx),\label{c:formula}\\
 c\,d\mathcal C_3\le d\mathcal P&\le C\,d\mathcal C_3,\qquad
 d\mathcal C_3(t,x)=dt\sum_{y\in J_{\rm sh}(t)}
                 |[\pi](t,y)|^3\,\delta_y(dx).\label{c:two}
\end{align}
At each such shock,
\begin{equation}\label{kg102:fifth}
 c z^5\le\mathfrak d(R)-\tfrac{16}{25}z^3\le C z^5,
 \qquad z=\frac{|[\pi]|}{\pi^++\pi^-}.
\end{equation}
There is no production from contacts, the diffuse derivative
or exceptional times. In particular,
\begin{equation}\label{c:cubic}
 \mathcal P([s,t]\times\R)\le C(t-s)\TV_x(U_0)^3
 \qquad (0\le s\le t).
\end{equation}
For data as in Theorem~\ref{thm.main} the finite Knudsen
number production satisfies
\begin{align}
 \left|\int_s^t\!\!\int_\R\mathcal P^\eps\,dx\,dr
  -\int_s^t\sum_{y\in J_{\rm sh}(r)}|j|\mathfrak d(R)\,dr\right|
 &\le C(\omega_T(\eps)+\ell)\TV_x(U_0)^2,\quad t\le T .
 \label{c:kinetic}
\end{align}
For sufficiently small data one may use the quantitative modulus \eqref{n:rate}.
\end{mainthm}

\begin{proof}
\emph{The diffuse derivative.}
On bounded open rectangles $I\times B$ in $t>0$,
\[
 |DU|(I\times B)\le\int_I\big(\TV_x(U(t))+
             \TV_x(\flux(U(t)))\big)\,dt
 \le C|I|\TV_x(U_0)
\]
by $D_tU=-D_x\flux(U)$ and \eqref{est-Euler-cone}. Let $J$ be the
space-time jump set. By Theorems~3.78 and~3.96 of \cite{AFP},
$J$ is countably rectifiable and $D^dU$, the sum of the
absolutely continuous and Cantor parts, vanishes on $J$.
Restrict conservation to $J^c$ and apply Vol'pert's chain rule
\cite{Volpert} at the approximate limit $\widetilde U$. Since $Dq=D\eta\,D\flux$
by \eqref{eq_entropy_variables},
\begin{equation}\label{c:diffuse}
 \begin{aligned}
 D_t^dU+D\flux(\widetilde U)D_x^dU&=0,\\
 D_t^d\eta(U)+D_x^dq(U)
 &=D\eta(\widetilde U)
   \big(D_t^dU+D\flux(\widetilde U)D_x^dU\big)=0 .
 \end{aligned}
\end{equation}
We use smooth compactly supported extensions from the state ball.
Thus both diffuse parts vanish separately in the entropy balance.

\emph{Time sections.}
Orient the unit normal $n=(n_t,n_x)$ towards the plus trace. On $J$,
\begin{equation}\label{c:normal}
 n_t[U]+n_x[\flux]=0,\qquad
 d\mathcal P=-(n_t[\eta]+n_x[q])\,d\mathcal H^1\lfloor J .
\end{equation}
Since $[U]\ne0$, we have $n_x\ne0$ a.e.\ on $J$. Choose $n_x>0$. Then
\[
 \sigma=-n_t/n_x,\quad [\flux]=\sigma[U],\quad
 |\sigma|\le\sup\|D\flux\|,\quad n_x=(1+\sigma^2)^{-1/2},
 \quad \sigma[\eta]-[q]\ge0 .
\]
The exceptional set on $J$, together with the points off $J$
without an approximate limit, is $\mathcal H^1$-null and hence
has null time projection.

Fix $t>0$ outside that projection. At \emph{every} $y$,
$U(t+hr,y+hz)$ converges in $L^1_{\rm loc}(dr\,dz)$
as $h\downarrow0$ to a constant or a step $W$ across $z=\sigma r$.
As in \eqref{conv_jump_slices}, set
\[
 e_h(r)=\int_{-1}^1|U(t+hr,y+hz)-W(r,z)|\,dz .
\]
By \eqref{kg31:time}, $\operatorname{Lip}_{[0,1]}e_h
\le C\TV_x(U_0)+|\sigma|\,|[U]|$ (omit the last term for constant $W$). For $0<\delta<1$,
\[
 e_h(0)\le\delta^{-1}\int_0^\delta e_h(r)\,dr
          +\delta\big(C\TV_x(U_0)+|\sigma|\,|[U]|\big).
\]
Let $h\downarrow0$ and then $\delta\downarrow0$. Taking one-sided BV traces gives
\[
 J_t=\{y:(t,y)\in J\},\qquad
 U(t,y\pm)=U^\pm(t,y)\quad(y\in J_t).
\]
The unit tangent $(n_x,-n_t)$ gives time Jacobian $n_x$.
Rectifiable coarea (Theorem~2.93 and (2.72) of \cite{AFP}) gives,
for nonnegative Borel $b$,
\begin{equation}\label{c:slice}
 \int_J b\,n_x\,d\mathcal H^1
 =\int_0^\infty\sum_{y\in J_t}b(t,y)\,dt .
\end{equation}
Indeed, first restrict to compact rectangles and $|[U]|\ge1/k$,
where the length is bounded by $k|DU|$ on the rectangle,
then exhaust by monotone convergence. Thus \eqref{c:normal}
gives the weight $\sigma[\eta]-[q]$ per jump per unit time.
Equation \eqref{est:limit-production} excludes mass at $t=0$.

\emph{Both directions of propagation.}
Writing $v=u-\sigma$ and $\tau=1/\rho$, the jump conditions
in the moving frame are
\begin{equation}\label{c:rh}
 [\rho v]=0,\qquad [j^2\tau+\pi]=0,\qquad
 [j(\tfrac52\pi\tau+\tfrac12 j^2\tau^2)]=0 .
\end{equation}
Indeed, apply the rows $(1,0,0)$, $(-\sigma,1,0)$ and
$(\sigma^2/2,-\sigma,1)$ to $[\flux-\sigma U]=0$.
By \eqref{c:entropy},
\begin{equation}\label{c:weight}
 \sigma[\eta]-[q]=j[\mathfrak s_{\rm ph}]\ge0 .
\end{equation}
If $j=0$, then $u^\pm=\sigma$, $[\pi]=0$ and the weight vanishes: the jump is a
contact. If $j\ne0$ and $[\pi]=0$, then \eqref{c:rh} gives $[\tau]=0$ and $[v]=0$, so
there is no jump. Hence $J_{\rm sh}(t)=\{j\ne0\}$. For $j\ne0$, eliminate $j^2$ to obtain
\begin{align}
 5[\pi\tau]-(\tau^++\tau^-)[\pi]&=0,\notag\\
 \frac{\tau_{\rm out}}{\tau_{\rm in}}&=\frac{R+4}{4R+1},
 &j^2&=\frac{\pi_{\rm in}}{3\tau_{\rm in}}(4R+1).
 \label{c:hug}
\end{align}
Using $\mathfrak s_{\rm ph}=\tfrac32\log\pi+\tfrac52\log\tau+C_{\rm gas}$ gives
$\mathfrak s_{\rm ph,out}-\mathfrak s_{\rm ph,in}
=\mathfrak d(R)$, so \eqref{c:weight} equals $|j|\mathfrak d(R)$.
The exact derivative is
\begin{equation}\label{c:der}
 \mathfrak d(1)=0,\qquad
 \mathfrak d'(R)=\frac{6(R-1)^2}{R(4R+1)(R+4)} .
\end{equation}
Hence $R>1$. The squared Mach numbers relative to the shock
are $(4R+1)/5$ upstream and $(R+4)/(5R)$ downstream by
\eqref{c:hug} and the sound speed squared $5\pi\tau/3$.
These are Lax shocks of family $1$ for $j>0$ and family $3$ for $j<0$.

\emph{The cubic term.}
Since $z=(R-1)/(R+1)\le z_*<1$ on the state ball,
\begin{equation}\label{c:weak}
 \begin{aligned}
 \mathfrak d(R)&=3\operatorname{arctanh}z
                -5\operatorname{arctanh}(3z/5)\\
 &=3\sum_{k\ge1}\frac{1-(3/5)^{2k}}{2k+1}z^{2k+1}
 =\tfrac2{25}(R-1)^3+O((R-1)^4).
 \end{aligned}
\end{equation}
The first coefficient is $16/25$. The tail lies between
$(1632/3125)z^5$ and $3z^5/(5(1-z_*^2))$, proving
\eqref{kg102:fifth}. Since $|j|$ and both pressures are
bounded above and away from zero, \eqref{c:weight} and
\eqref{c:slice} give \eqref{c:formula}--\eqref{c:two}.
For a.e.\ $r$,
\begin{align}
 \sum_{y\in J_{\rm sh}(r)}|[\pi]|^3
 &\le\left(\sum_{y\in J_{\rm sh}(r)}|[\pi]|\right)^3
 \le\TV_x(\pi(U(r)))^3\le C\TV_x(U_0)^3.
 \label{c:summing}
\end{align}
This proves \eqref{c:cubic}. With exponent five,
\eqref{c:summing} and \eqref{kg102:fifth} give
\[
 0\le\mathcal P([s,t]\times\R)
 -\tfrac{16}{25}\int_s^t\sum_{y\in J_{\rm sh}(r)}|j|z^3\,dr
 \le C(t-s)\TV_x(U_0)^5.
\]
Finally, \eqref{est-production-total} gives \eqref{c:kinetic}.
\end{proof}

\subsection{Contacts: temperature jumps without production}
Fix $u_c$ and $\pi_c>0$ near $\bar u$ and $\bar\rho\bar\theta$.
Choose distinct nearby densities $\rho_\pm$ and put
\begin{equation}\label{p:contact}
 U_\pm=(\rho_\pm,\rho_\pm u_c,
       \tfrac32\pi_c+\tfrac12\rho_\pm u_c^2)^{\mathsf T},
 \qquad \theta_\pm=\pi_c/\rho_\pm .
\end{equation}
For the step from $U_-$ to $U_+$ at the origin the translated
step at $x=u_ct$ satisfies
\[
 [\flux]=u_c[U],\qquad [q]=u_c[\eta],\qquad
 [\mathfrak s_{\rm ph}]=-\tfrac52\log(\rho_+/\rho_-)\ne0 .
\]
Proposition~\ref{prop-Euler-local} identifies this step with
$\mathcal K_tU_0$. Theorem~\ref{thm-production-line} and
Proposition~\ref{c:flux} yield
\begin{align}
 0\le \int_0^T\!\!\int_\R\mathcal P^\eps\,dx\,dt
 &\le C(\omega_T(\eps)+\ell)|\rho_+-\rho_-|^2,\notag\\
 \sup_{t\ge0}\|\mathfrak q_{\rm h}(F^\eps(t))\|_1
 &\le C\eps|\rho_+-\rho_-| .
 \label{p:cold}
\end{align}
The temperatures at infinity remain distinct at each finite
time. The conductive flux vanishes at both ends by \eqref{c:ends}.

\subsection{Two shocks from constant-temperature data}
\begin{corollary}[Two shocks from constant-entropy data]\label{c:example}
Let $\bar u=0$, $\rho_0=\bar\rho$, $\theta_0=\bar\theta$ and
\begin{equation}\label{c:exampledata}
 u_0(x)=a\one_{(-L,0)}(x)-a\one_{(0,L)}(x),\qquad L>0 .
\end{equation}
Put $\pi_0=\bar\rho\bar\theta$.
For all sufficiently small $a>0$ there is a unique $R>1$ with
\begin{equation}\label{c:Rexample}
 a=\frac{\pi_0(R-1)}{j_0},\qquad
 j_0=\sqrt{\bar\rho\pi_0(4R+1)/3}.
\end{equation}
The two shocks $x=\pm\sigma_0t$, $\sigma_0=j_0/\bar\rho-a>0$,
account for all Euler entropy production up to their first
encounter with the rarefactions. For $0<T\le L/(\bar c+j_0/\bar\rho)$,
\begin{equation}\label{c:sharp}
 \lim_{\eps,\ell\to0}\int_0^T\!\!\int_\R\mathcal P^\eps\,dx\,dt
 =2Tj_0\mathfrak d(R)
 =\frac{4\bar\rho^2}{9\pi_0}Ta^3
   \left(1+\frac{a}{6\bar c}+O((a/\bar c)^2)\right).
\end{equation}
Here and below $\ell\ge\ell_0\eps$ in a joint limit.
\end{corollary}
\begin{proof}
In \eqref{c:Rexample}, $a$ increases strictly from zero to infinity
with $R>1$. Between the shocks take the rest state of pressure
$R\pi_0$ and density $\rho_*=\bar\rho(4R+1)/(R+4)$. Then
$j_0(\bar\rho^{-1}-\rho_*^{-1})=a$, so $\sigma_0=j_0/\rho_*$.
The left and right mass fluxes are $j_0$ and $-j_0$.
By \eqref{c:rh}--\eqref{c:hug} both shocks satisfy conservation
and each produces $j_0\mathfrak d(R)>0$ per unit time.

At each $x_0=\pm L$ we have $u_r-u_l=a$. On the common
isentrope $\pi/\pi_0=(\rho/\bar\rho)^{5/3}$, the two centered
fans satisfy $u\mp c=(x-x_0)/t$ and $du=\mp c\,d\rho/\rho=\mp3\,dc$
in families $1$ and $3$. They share the intermediate state
\begin{equation}\label{c:fan}
 u_m=(u_l+u_r)/2,\quad c_m=\bar c-a/6>0,\quad
 \rho_m=\bar\rho(c_m/\bar c)^3,\quad \pi_m=\pi_0(c_m/\bar c)^5 .
\end{equation}
Each fan spans an increase of $2a/3$ in characteristic speed.
The inward edges $x=\pm(L-(a+\bar c)t)$ reach the shocks at
$t=L/(a+\bar c+\sigma_0)$. This exceeds $L/(2\Lambda)$ for fixed
$\Lambda>\bar c$ and small $a$.

Before this encounter the three patterns agree on the intervening
constant states. Their union has trace $U_0$ in $L^1_{\rm loc}$,
satisfies the entropy inequality and has $D_0(U(t))\le Ca$
uniformly in $L$. Hence it equals $\mathcal K_tU_0$ by
Theorem~\ref{kg100a:unique}. By \eqref{c:formula} and
\eqref{c:kinetic}, even at the interaction time,
\[
 \left|\int_0^T\!\!\int_\R\mathcal P^\eps\,dx\,dt
             -2Tj_0\mathfrak d(R)\right|
 \le Ca^2(\omega_T(\eps)+\ell).
\]
Since $R-1=aj_0/\pi_0=5a/(3\bar c)+O((a/\bar c)^2)$,
\eqref{kg102:fifth} gives
\[
 \frac{2j_0\mathfrak d(R)}{4\bar\rho^2a^3/(9\pi_0)}
 =\left(\frac{4R+1}{5}\right)^2\left(\frac2{R+1}\right)^3
 +O((R-1)^2)=1+\frac{R-1}{10}+O((R-1)^2).
\]
This proves \eqref{c:sharp} and, since $\TV_x(U_0)\asymp a$,
sharpness in \eqref{c:cubic}.

The constant temperature and specific entropy refer to $U_0$.
Averaging the conserved variables in \eqref{eq-preparation} gives
\begin{equation}\label{c:moll}
 \theta(\phi_\ell*U_0)
 =\bar\theta+\tfrac13\big(\phi_\ell*u_0^2-(\phi_\ell*u_0)^2\big).
\end{equation}
The excess lies in $[0,a^2/3]$ and vanishes beyond distance
$\ell$ from the three jumps. Thus the initial specific entropy
changes by at most $Ca^2\ell$ in $L^1_x$.
\end{proof}

\section{Initial-layer entropy and the separation of production}\label{i:sec}
Formula \eqref{c:formula} accounts for the Euler production at
positive times. To recover the mass at $t=0$ we integrate the
collision production of the homogeneous flow at each position.
For the initial layer in the analytic Euler limit see
\cite{UA}. Here the data may have spatial jumps and zeros.
It is the integral of the collision production in the layer
that survives even though its duration tends to zero.
Write $\mathcal W=\HH_{3\varrho/2}$ and $\|\cdot\|_{p,\mathcal W}=\|\cdot\|_{L^p_x\mathcal W}$.

\subsection{The two measures}
Assume \eqref{n:ass} with $\beta=3\varrho/2$,
$g_0\in L^1_x\mathcal W$, $\M g_0=0$ and the symmetry of
Theorem~\ref{kg80:main}. With \eqref{i:rel}--\eqref{i:prod} set
\begin{align}
 M^0(x)&=M_{U_0(x)},\qquad f^0(x)=M^0(x)+g_0(x)\ge0,\notag\\
 \mathcal H_0(x)&=\int h_{M^0(x)}(f^0(x))\,d\xi,\qquad
 \mathcal P_g^\eps(t,x)=\eps^{-1}D_{\rm H}(F_g^\eps(t,x)).
 \label{i:trace}
\end{align}
Here and in Section~\ref{m:sec} choose one row, with $B^\eps=\phi_\ell*U_0$.
\begin{equation}\label{kg80:options}
\begin{array}{ll}
 F_g^\eps(0)& B\\ \hline
 M_{B^\eps}+\phi_\ell*g_0 & W_0+g\TV_x(U_0)\\
 \phi_\ell*f^0 & W_0+g\TV_x(U_0)+\TV_x(U_0)^2\\
 f^0 & W_0+\TV_x(U_0)
\end{array}
\end{equation}
In the first row assume in addition that the displayed trace is
nonnegative. In the first two rows $\ell\ge\ell_0\eps$.
In the last row $\ell=\eps$ specifies only the comparison
solution $F^\eps$ of \eqref{eq-preparation}; the same value of $\ell$
is used in the error bounds below. Take $\ell_0\le1$.
In every case let $f^h=M^0+K^0$ solve the homogeneous problem at a.e.\ $x$,
\begin{align}
 \partial_\tau f^h&=Q(f^h,f^h),\qquad f^h(0,x)=f^0(x),\notag\\
 \mathcal D_0(\tau,x)&=D_{\rm H}(f^h(\tau,x)),\qquad
 \mathcal L^\eps(t,x)=\eps^{-1}\mathcal D_0(t/\eps,x).
 \label{i:frozen}
\end{align}
For $T>0$ put $A=\|g_0\|_{L^1_x\mathcal W}$,
$d=D_0(U_0)+g+W_0$ and
\begin{equation}\label{i:cost}
 \begin{aligned}
 \alpha&=(\eps+\ell)\TV_x(U_0),\qquad \beta=(\eps+\ell)B,\\
 E_T&=d\left[\beta\log\left(e+
        \frac{(T+\ell)\TV_x(U_0)+A}{\beta}\right)
       +\min\{\alpha,A\}\left(1+\left|\log\frac{\alpha}{A}\right|\right)\right].
 \end{aligned}
\end{equation}
Use continuous extensions at zero. The data are fixed in the limit statements.
Corollary~\ref{kg107:square} extends \eqref{i:limit} alone to
$g_0\in L^2_x\mathcal W$ for all three traces.

\begin{mainthm}[Separation of the initial layer and the shocks]\label{i:main}
For each row of \eqref{kg80:options}, if $d$ is sufficiently
small independently of $A$, then $\mathcal P_g^\eps,\mathcal L^\eps$
are nonnegative and integrable on $[0,T]\times\R$, and
\begin{equation}\label{i:mass}
 \int_0^\infty\mathcal D_0(\tau,x)\,d\tau=\mathcal H_0(x)
 \quad\text{a.e.},\qquad \|\mathcal H_0\|_1\le Cg A .
\end{equation}
For a bounded Lipschitz function $\chi$ on $[0,T]\times\R$
write $L_\chi=\operatorname{Lip}\chi$. Uniformly for
$0\le a\le b\le T$,
\begin{align}
 &\left|\int_a^b\!\!\int_\R\chi(\mathcal P_g^\eps-\mathcal L^\eps)
          \,dx\,dt-\int_{[a,b]\times\R}\chi\,d\mathcal P\right|
 \notag\\
 &\quad\le C\big(\|\chi\|_\infty+(b-a)L_\chi\big)
       \big((\omega_T(\eps)+\ell)\TV_x(U_0)^2+E_T\big)
         +C\eps d A L_\chi .
 \label{i:resolved}
\end{align}
In particular, as $\eps,\ell\to0$, with $\ell\ge\ell_0\eps$,
against all bounded continuous tests on $[0,T]\times\R$,
\begin{align}
 \mathcal P_g^\eps\,dx\,dt
 &\ \rightharpoonup\
 \mathcal H_0(x)\,dx\,\delta_0(dt)
 +dt\sum_{y\in J_{\rm sh}(t)}|j(t,y)|\mathfrak d(R(t,y))\,\delta_y(dx).
 \label{i:limit}
\end{align}
For a fixed $T>0$, the error in total mass is bounded by
\begin{align}
 &\left|\int_0^T\!\!\int_\R\mathcal P_g^\eps\,dx\,dt
        -\int_\R\mathcal H_0\,dx-\mathcal P([0,T]\times\R)\right|
 \notag\\
 &\qquad\le C\big((\omega_T(\eps)+\ell)\TV_x(U_0)^2+E_T
                             +gA e^{-cT/\eps}\big).
 \label{i:total}
\end{align}
\end{mainthm}
For fixed data and $T$, $E_T=O((\eps+\ell)\log(1/(\eps+\ell)))$
as both lengths vanish. The term involving $\omega_T$ is separate.
For arbitrary $A$ we also have
\[
 E_T\le Cd\left(\beta+\sqrt{\beta((T+\ell)\TV_x(U_0)+A)}
                        +\sqrt{\alpha A}\right).
\]
In \eqref{i:resolved} the layer must be kept at scale $\eps$.
Replacing it by its limiting atom fails on $[0,0]$ when
$\int\chi(0,x)\mathcal H_0(x)\,dx\ne0$, because both terms on the
left of \eqref{i:resolved} vanish there. The same obstruction
holds as $b\downarrow0$ at fixed $\eps$.

\subsection{The frozen flow for rough traces}
\begin{lemma}\label{i:frozenlemma}
For a.e.\ $x$ the solution of \eqref{i:frozen} is nonnegative,
$\M K^0=0$, and
\begin{equation}\label{i:tail}
\begin{aligned}
 \|K^0(\tau,x)\|_{\mathcal W}&\le Ce^{-c\tau}\|g_0(x)\|_{\mathcal W},\\
 \int_\tau^\infty\mathcal D_0(r,x)\,dr
 &=\int h_{M^0}(f^h(\tau,x))\,d\xi
 \le Ce^{-2c\tau}\|g_0(x)\|_{\mathcal W}^2 .
\end{aligned}
\end{equation}
Let $K^\eps$ denote the homogeneous solution from $F_g^\eps(0)$
minus its equilibrium. Then
\begin{equation}\label{i:compareK}
 \|K^\eps(\tau)-K^0(\tau)\|_{L^1_x\mathcal W}\le Ce^{-c\tau}\ell B .
\end{equation}
\end{lemma}
\begin{proof}
Since $DM$ is bounded into $\mathcal W$, all three traces in
\eqref{kg80:options} satisfy \eqref{kg80:data} with radius $Cd$.
Apply Theorem~\ref{kg80:main} to $f^0$ at $\ell=0$ and
Lemma~\ref{i:H} with $\lambda=0$, $k=1$ at fixed $x$.
Lemma~\ref{n:layer} gives time continuity. Since $\M K^0=0$
and $\log(M^0/\mu)$ is a collision invariant,
\[
 \mathcal E(f^h)-\mathcal E(M^0)=\int h_{M^0}(f^h)\,d\xi
 \longrightarrow0
\]
by \eqref{kg80:decay} and \eqref{i:margin}. Integration to infinity
gives \eqref{i:tail}, hence \eqref{i:mass} by
$\int\|g_0(x)\|_{\mathcal W}^2\,dx\le gA$.

For either averaged trace put $k=F_g^\eps(0)-M_{B^\eps}$.
Apply \eqref{kg80:two} at $(B^\eps(x),k(x))$ and $(U_0(x),g_0(x))$.
The BV translation bound gives
\begin{equation}\label{i:moll}
 \|\phi_\ell*g_0-g_0\|_{L^1_x\mathcal W}\le\ell W_0,\qquad
 \|B^\eps-U_0\|_1\le\ell\TV_x(U_0).
\end{equation}
Only the second row adds $\phi_\ell*M^0-M_{B^\eps}$ to
$\phi_\ell*g_0$. Its $L^1_x\mathcal W$ norm is at most
$C\ell\TV_x(U_0)^2$ by \eqref{kg149:avg}. This proves
\eqref{i:compareK}, with zero left side in the last row.
The bounds \eqref{i:tail}--\eqref{i:compareK} also hold with
$\HH_{2\varrho}$ throughout for data satisfying the stronger
weight condition, by the same pointwise estimate of
Lemma~\ref{n:layer}. Finally, Tonelli's theorem gives
\begin{equation}\label{i:firstmoment}
 \int_0^\infty\!\!\int_\R\tau\mathcal D_0(\tau,x)\,dx\,d\tau
 =\int_0^\infty\!\!\int_\R\int_s^\infty
          \mathcal D_0(\tau,x)\,d\tau\,dx\,ds\le CgA .
\end{equation}
\end{proof}

\subsection{A mixed entropy difference}
\begin{lemma}\label{i:rectangle}
For $m>0$, $b,c\ge0$, $D=|b-m|+|c-m|$ and $r\ge1$,
\begin{equation}\label{i:holder}
 m|h_m(b)-h_m(c)|\le C\big(rD|b-c|+e^{-r}D^2\big).
\end{equation}
If $F,G,M+k\ge0$, $M>0$, $Z=G-F-k$ and
$N=|F-M|+|k|+|Z|$, then
\begin{equation}\label{i:mixed}
 \begin{aligned}
 &M|h_M(G)-h_M(F)-h_M(M+k)+h_M(M)|\\
 &\qquad\le C\big(rN|Z|+r|F-M|\,|k|+e^{-r}N^2\big).
 \end{aligned}
\end{equation}
\end{lemma}
\begin{proof}
Scale to $m=1$. For $D\le1/2$, $|\log s|\le2D$ between the
endpoints. Otherwise $\log^+s\le D$ there, and
$\int_0^1(-\log s-r)_+\,ds=e^{-r}$.
Integrating $h_1'=\log s$ proves \eqref{i:holder}.
For \eqref{i:mixed} pair $G$ with $F$ or with $M+k$,
and pair the remaining two values. The smaller sum of
distances is at most $|Z|+2\min\{|F-M|,|k|\}$. Use
\eqref{i:holder} and
$N\min\{|F-M|,|k|\}\le2|F-M|\,|k|+N|Z|$.
\end{proof}

\begin{lemma}\label{i:four}
Write $F=F^\eps$, $G=F_g^\eps$, $M=M^0$,
$k=K^0(t/\eps)$, and set
\begin{align}
 Z&=G-F-k,\qquad
 (D_E,D_J)=(\mathcal E,\mathcal J)(G)-(\mathcal E,\mathcal J)(F)
 \notag\\[-2pt]
 &\hspace{40mm}-(\mathcal E,\mathcal J)(M+k)+(\mathcal E,\mathcal J)(M).
 \label{i:defD}
\end{align}
For $0\le t\le T$,
\begin{align}
 \|D_E(t)\|_1+\|D_J(t)\|_1&\le CE_T,\notag\\
 \|\mathcal J(G(t))-\mathcal J(F(t))\|_1
 &\le C E_T+Cd e^{-ct/\eps}A .
 \label{i:error}
\end{align}
\end{lemma}
\begin{proof}
Theorem~\ref{kg80:main} gives $\|G-\mu\|_{\infty,\mathcal W}\le Cd$
for each row. In the first two rows \eqref{kg80:micro} and
\eqref{kg80:cost}, respectively, place the solutions of
Proposition~\ref{n:large} in the same uniqueness class by
\eqref{n:Kder} and \eqref{n:largeest}.
By \eqref{n:comparison}, \eqref{kg80:rem} and \eqref{kg81:comparison},
respectively, $\|G-F-K^\eps(t/\eps)\|_{1,\mathcal W}\le C\eps B$.
In the last case use $\TV_x(f^0;\mathcal W)\le CB$.
For $F$ integrate \eqref{est-global-variation} with exponent
above $3\varrho/2$ and use \eqref{i:moll} at zero. Thus
\eqref{i:tail}, \eqref{i:compareK} and \eqref{est:global-max} give
\begin{align}
 \|Z\|_{1,\mathcal W}&\le C\beta,&
 \|k\|_{1,\mathcal W}&\le C e^{-ct/\eps} A,\notag\\
 \|F-M\|_{1,\mathcal W}&\le C(t+\ell)\TV_x(U_0),&
 \|N\|_{\infty,\mathcal W}+e^{ct/\eps}\|k\|_{\infty,\mathcal W}
 &\le Cd ,
 \label{i:bounds}
\end{align}
where $N$ is as in Lemma~\ref{i:rectangle}.

Changing the reference from $\mu$ to $M$ in the four entropies
leaves the affine term $Z\log(M/\mu)$, bounded by
$Cd\langle\xi\rangle^2|Z|$. By \eqref{i:margin},
\begin{equation}\label{i:clip}
 \int\frac{1+|\xi_1|}{M}|vw|\,d\xi
 \le C\|v\|_{\mathcal W}\|w\|_{\mathcal W}.
\end{equation}
Thus \eqref{i:mixed} gives, for $r\ge1$,
\begin{equation}\label{i:fourpt}
\begin{aligned}
 \|D_E\|_1+\|D_J\|_1
 &\le Cd\Big[r\big(\beta+e^{-ct/\eps}\min\{(t+\ell)\TV_x(U_0),A\}\big)\\
 &\hspace{18mm}+e^{-r}\big(\beta+(t+\ell)\TV_x(U_0)+A\big)\Big].
\end{aligned}
\end{equation}
Indeed, in $|F-M|\,|k|$ take the spatial supremum of either
factor. In $N|Z|$ and $N^2$ take one supremum of $N$.

Choose
\begin{equation}\label{i:velhold}
 r=\min\left\{
 \log\left(e+\frac{(T+\ell)\TV_x(U_0)+A}{\beta}\right),
 1+\frac t\eps+\left|\log\frac{\alpha}{A}\right|\right\}.
\end{equation}
Bound $r\beta$ by the first entry times $\beta$, and use the
second entry in the mixed term. For the exponential use
$e^{-\min\{u,v\}}\le e^{-u}+e^{-v}$ and
\[
 (t+\ell)\TV_x(U_0)\le(1+t/\eps)\alpha,\qquad
 e^{-|\log(\alpha/A)|}(\alpha+A)\le2\min\{\alpha,A\}.
\]
Since $(1+s)^2e^{-cs}$ is bounded on $s\ge0$,
\eqref{i:fourpt} is at most $CE_T$.
For vanishing parameters apply the bounds with
$B,\TV_x(U_0),A$ increased by $\delta>0$ and let $\delta\downarrow0$.
Finally, \eqref{kg149:curr-est} with $f=M+k$ and $m=\mu$ gives
\[
 \|\mathcal J(M+k)-\mathcal J(M)\|_1
 \le C(\|k\|_{\infty,\mathcal W}+d)\|k\|_{1,\mathcal W}
 \le Cd e^{-ct/\eps}A .
\]
This proves \eqref{i:error}.
\end{proof}

\subsection{Proof of the separation theorem}
\begin{proof}[Proof of Theorem~\ref{i:main}]
Lemma~\ref{i:frozenlemma} gives \eqref{i:mass}.
Write $F=F^\eps$, $G=F_g^\eps$. For every row of
\eqref{kg80:options}, $G\in C([0,T];L^2_{\rm loc}(dx;\HH))$.
Indeed, \eqref{kg82:joint} at zero spatial shift makes the increments
of $G-K^\eps(t/\eps)$ tend to zero in $L^1_x\HH$, hence in
$L^2_x\HH$ by the uniform $L^\infty_x\HH$ bound. For $K^\eps$
use Lemma~\ref{n:layer} and dominated convergence locally.
Apply Lemma~\ref{i:H} to $G,F$ with $\lambda=1$, $k=1/\eps$,
using \eqref{est-time} and \eqref{est-amplitude} for $F$.
By \eqref{i:tail},
\[
 \mathcal E(M^0+K^0(t/\eps))-\mathcal E(M^0)
 =\int_{t/\eps}^\infty\mathcal D_0(r,x)\,dr .
\]
This difference equals $\mathcal H_0$ at $t=0$ and has time derivative $-\mathcal
L^\eps$; it carries no spatial flux. Subtracting it from the balance of $\mathcal
E(G)-\mathcal E(F)$ gives
\begin{align}
 \partial_t D_E+\partial_x(\mathcal J(G)-\mathcal J(F))
 &=-(\mathcal P_g^\eps-\mathcal P^\eps-\mathcal L^\eps).
 \label{i:sub}
\end{align}
The frozen balance contributes no spatial flux.

The compact-test identity has endpoint traces by Lemma~\ref{i:H}
and the frozen balance. Apply Lemma~\ref{kg149:measure} with
$P_1=\mathcal P_g^\eps\,dx\,dt$,
$P_2=(\mathcal P^\eps+\mathcal L^\eps)\,dx\,dt$,
$D=D_E$, $J_1=\mathcal J(G)-\mathcal J(F)$ and $J_2=0$.
The reference measure is finite by \eqref{est-production-rate}
and \eqref{i:mass}; all current bounds follow from \eqref{i:error}.
On $[0,T]$ this proves finite mass of $P_1$, and on each
$[a,b]$ with $a<b$ it gives
\begin{align}
 &\int_a^b\!\!\int\chi(\mathcal P_g^\eps-\mathcal P^\eps-\mathcal L^\eps)
      \,dx\,dt
 =-\left[\int\chi D_E\,dx\right]_a^b\notag\\
 &\qquad+\int_a^b\!\!\int\big(\chi_t D_E+
         \chi_x(\mathcal J(G)-\mathcal J(F))\big)\,dx\,dt .
 \label{i:exact}
\end{align}
For $a=b$ both sides vanish since all three measures have time densities.
The absolute value is at most
$C(\|\chi\|_\infty+(b-a)L_\chi)E_T+C\eps d A L_\chi$.
Apply \eqref{ineq_production_tests} to $\mathcal P^\eps$ to
prove \eqref{i:resolved}.

By \eqref{i:tail} and \eqref{i:firstmoment},
\begin{align}
 &\left|\int_0^T\!\!\int\chi\mathcal L^\eps\,dx\,dt
          -\int\chi(0,x)\mathcal H_0(x)\,dx\right|\notag\\
 &\qquad\le CgA\big(\eps L_\chi+\|\chi\|_\infty e^{-cT/\eps}\big).
 \label{i:collapse}
\end{align}
This proves \eqref{i:total} and convergence on bounded Lipschitz
tests. For fixed data $E_T\to0$ even if $A$ is large.
The limit measure in \eqref{i:limit} is finite by
\eqref{i:mass} and \eqref{c:cubic}. Testing with
$\min(1,(|x|-R)_+)$ bounds the limiting upper mass outside
$[-R-1,R+1]$ by the tail of this finite measure outside
$[-R,R]$. This gives tightness. Approximation on compact
sets by Lipschitz functions and the uniform total mass bound
give convergence for $C_b$. Insert \eqref{c:formula}.
\end{proof}

\begin{corollary}[Separation in time]\label{i:windows}
Let $\chi\in C_b([0,T]\times\R)$,
$0<b_\eps\le T$, $b_\eps\to0$ and
$b_\eps/\eps\to z\in[0,\infty]$. Then
\begin{align}
 \lim_{\eps,\ell\to0}\int_0^{b_\eps}\!\!\int_\R
           \chi\mathcal P_g^\eps\,dx\,dt
 &=\int_\R\chi(0,x)\int_0^z\mathcal D_0(\tau,x)\,d\tau\,dx .
 \label{i:window}
\end{align}
If $z=\infty$, the complementary time interval
$[b_\eps,T]$ gives precisely $\int\chi\,d\mathcal P$ in the limit.
For the first and third traces in \eqref{kg80:options}, the conductive
flux and stress defect of $G=F_g^\eps$ satisfy
\begin{align}
 \|\Sigma(G(t))\|_1+\|\mathfrak q_{\rm h}(G(t))\|_1
 &\le C\big(\eps(\TV_x(U_0)+B)+e^{-ct/\eps}A\big).
 \label{i:flux}
\end{align}
For the trace $\phi_\ell*f^0$ add
$C\ell e^{-ct/\eps}\TV_x(U_0)^2$ to the right of \eqref{i:flux}.
\end{corollary}
\begin{proof}
For Lipschitz $\chi$ apply \eqref{i:resolved} on $[0,b_\eps]$.
The Euler term tends to zero by \eqref{c:cubic}. In the layer integral,
\[
 \one_{\{\tau<b_\eps/\eps\}}\chi(\eps\tau,x)
 \longrightarrow \one_{\{\tau<z\}}\chi(0,x)
 \quad\text{for }\mathcal D_0\,d\tau\,dx\text{-a.e. }(\tau,x),
\]
with the product taken as zero outside the window. Use
\eqref{i:mass} and dominated convergence. The restricted positive
measures inherit tightness and the mass bound from \eqref{i:limit}.
Compact approximation gives \eqref{i:window} for $C_b$.
Subtract from \eqref{i:limit} for the complementary interval.

The fields in \eqref{c:fields} are Lipschitz on the bounded
$\HH$ ball with density bounded below. By the proof of
Lemma~\ref{i:four},
\[
 \|G-F^\eps\|_{1,\mathcal W}
 \le C\eps B+Ce^{-ct/\eps}\|G(0)-M_{\M G(0)}\|_{1,\mathcal W}.
\]
Here we used \eqref{kg80:decay} at the actual trace.
The last norm is at most $A$ in the first and third rows
and $A+C\ell\TV_x(U_0)^2$ in the second by \eqref{n:commute}.
Apply \eqref{c:fluxbound}.
\end{proof}

\subsection{Square-integrable microscopic perturbations}
In the following proposition and corollary the $L^1_x\mathcal W$
assumption on $g_0$ is replaced by $L^2_x\mathcal W$; the small
variation, amplitude and symmetry assumptions are those of
Theorem~\ref{kg80:main}. No $L^1_x\mathcal W$ bound on the
microscopic component is required.

\begin{proposition}\label{p:currentbound}
Let $G^\eps$ be the solution of Theorem~\ref{kg80:main} with
$U_0=\M F_0$ and $F_0-M_{U_0}\in L^2_x\mathcal W$,
$\mathcal W=\HH_{3\varrho/2}$. Decrease the data radius if necessary.
For every $t\ge0$,
\begin{equation}\label{p:smallH}
\begin{aligned}
 &\iint (1+|\xi_1|)h_{M_{\M G^\eps(t)}}(G^\eps(t))\,d\xi\,dx\\
 &\quad\le C\min\{t,\eps\}\TV_x(F_0;\mathcal W)^2
       +Ce^{-ct/\eps}\|F_0-M_{U_0}\|_{L^2_x\mathcal W}^2 .
\end{aligned}
\end{equation}
\end{proposition}
\begin{proof}
Set $G=G^\eps(t)$ and $Z=G-K_0(t/\eps)-M_{\M G}$. We have
\begin{equation}\label{kg107:micro}
 \|Z\|_{L^1_x\HH}\le C\min\{t,\eps\}\TV_x(F_0;\mathcal W),
 \qquad \|Z\|_{L^\infty_x\mathcal W}\le C\TV_x(F_0;\mathcal W).
\end{equation}
The first estimate is \eqref{relaxtion}. For the second, \eqref{kg81:bv} and Lemma~\ref{kg150:osc} bound the
$\mathcal W$-oscillation of $G$ by $C\TV_x(F_0;\mathcal W)$.
The same bound holds for $M_{\M G}$ by \eqref{I:margin} and for $K_0$
by \eqref{kg80:two}, since $U_0$ and $g_0$ have
variation bounded by $C\TV_x(F_0;\mathcal W)$.
Thus $Z$ has this oscillation bound, and its $L^1_x\HH$ bound
allows us to apply \eqref{kg150:osc-est}.

The margin \eqref{i:margin} and $h_m(z)\le(z-m)^2/m$ give
\[
 \int(1+|\xi_1|)h_{M_{\M G}}(G)\,d\xi
 \le C\big(\|Z\|_{\HH}\|Z\|_{\mathcal W}
                  +\|K_0(t/\eps)\|_{\mathcal W}^2\big).
\]
Integrate and use \eqref{kg107:micro} and \eqref{kg80:decay}.
\end{proof}

\emph{The conductive flux.}
The $L^2_x\mathcal W$ hypothesis of Proposition~\ref{p:currentbound}
does not ensure integrability of the conductive flux, even at positive times.
Put $c=\xi-\bar u e_1$ and
\[
 b=c_1(|c|^2-\beta)\one_{\{|c|<1\}},\qquad
 \beta=\frac{\int_{|c|<1}c_1^2|c|^2\mu\,d\xi}
             {\int_{|c|<1}c_1^2\mu\,d\xi}.
\]
Then $\M(\mu b)=0$ by parity and the choice of $\beta$, and
$\int c_1|c|^2\mu b\,d\xi=\int b^2\mu\,d\xi>0$.
Take $F_0=\mu(1+\delta(1+x^2)^{-3/8}b)$ for small
$\delta>0$. This positive trace satisfies the hypotheses of
\eqref{p:smallH} with $U_0=\bar U$.
For $f_0=\mu+K_0$ in \eqref{kg80:hom},
\[
 |\partial_s(\mathfrak q_{\rm h}(f_0))_1|
 \le C\|Q(f_0+\mu,K_0)/\langle\xi\rangle\|_\HH
 \le C\delta(1+x^2)^{-3/8}
\]
by \eqref{est:bilinear} and \eqref{kg80:decay}.
Thus $(\mathfrak q_{\rm h}(f_0(s)))_1\ge c^\prime\,\delta(1+x^2)^{-3/8}$
for $0\le s\le s_*$ with $c^\prime,s_*>0$ independent of $x$.
By \eqref{kg81:comparison}, $G^\eps(t)-f_0(t/\eps)\in L^1_x\HH$.
Since the flux is Lipschitz on this bounded set of distributions
with density bounded below,
$\mathfrak q_{\rm h}(G^\eps(t))\notin L^1_x$ for $0<t\le s_*\eps$.

\begin{corollary}\label{kg107:square}
For the original trace $F_0=M_{U_0}+g_0$ of
Proposition~\ref{p:currentbound}, the convergence \eqref{i:limit}
holds on $[0,T]\times\R$ for every fixed $T>0$.
With $\mathcal P_g^\eps=\eps^{-1}D_{\rm H}(G^\eps)$,
\begin{equation}\label{kg107:mass}
\begin{aligned}
 &\left|\int_0^T\!\!\int\mathcal P_g^\eps\,dx\,dt
       -\int\mathcal H_0\,dx-\mathcal P([0,T]\times\R)\right|\\
 &\qquad\le C\omega_T(\eps)\TV_x(F_0;\mathcal W)^2
              +Ce^{-cT/\eps}\|g_0\|_{L^2_x\mathcal W}^2 .
\end{aligned}
\end{equation}
Here $\omega_T$ is given by \eqref{n:rate}.
For the same original trace, \eqref{kg107:mass} has no logarithmic term,
but $\omega_T(\eps)$ multiplies the square of the full kinetic variation,
rather than just the square of the macroscopic variation.
The convergence \eqref{i:limit} also holds for the first two
traces of \eqref{kg80:options} as $\ell,\eps\to0$ independently,
provided the traces are nonnegative. In this assertion we use
the solution of Theorem~\ref{kg80:main} for each trace.
\end{corollary}
\begin{proof}
Write $U=\mathcal K_tU_0$, $B=\M G^\eps(t)$ and $M_-=M_{U_0(-\infty)}$.
By \eqref{kg81:bv}, \eqref{kg81:limit} and \eqref{est-Euler-cone},
\[
 \|B-U\|_1\le C\omega_T(\eps)\TV_x(F_0;\mathcal W),\qquad
 \|B-U_0(-\infty)\|_\infty+\|U-U_0(-\infty)\|_\infty
 \le C\TV_x(F_0;\mathcal W)
\]
for $t\le T$. The left traces agree by Lemma~\ref{kg150:osc},
since $U-U_0\in L^1_x$ by \eqref{kg31:time} and $B-U\in L^1_x$
by \eqref{kg81:limit} and $\M K_0=0$.
Put $(D,J)=\int(1,\xi_1)[h_{M_-}(G^\eps)-h_{M_-}(M_U)]\,d\xi$.
In the decomposition
\[
 h_{M_-}(G^\eps)-h_{M_-}(M_U)=h_{M_B}(G^\eps)
 +(G^\eps-M_B)\log(M_B/M_-)+h_{M_-}(M_B)-h_{M_-}(M_U),
\]
the middle term has zero integral in velocity. By \eqref{kg149:macro-est} the last term contributes at most
$C\TV_x(F_0;\mathcal W)|B-U|$ to either moment.
Write $G^\eps-M_B=Z+K_0(t/\eps)$ and apply
\eqref{kg107:micro} and \eqref{p:smallH} to get
\[
 \|D(t)\|_1+\|J(t)-J_0(t)\|_1
 \le C\omega_T(\eps)\TV_x(F_0;\mathcal W)^2
       +Ce^{-ct/\eps}\|g_0\|_{L^2_x\mathcal W}^2,
\]
where
\[
 J_0(t)=\int\xi_1 K_0(t/\eps)\log(M_B/M_-)\,d\xi,\qquad
 \|J_0(t)\|_2\le Ce^{-ct/\eps}\TV_x(F_0;\mathcal W)\|g_0\|_{L^2_x\mathcal W}.
\]
Lemma~\ref{i:H} applies by \eqref{kg82:joint}, local continuity
of $K_0$ in $L^2_x\HH$ and the uniform amplitude bound. Hence
\[
 D(0)=\mathcal H_0,\qquad
 \partial_tD+\partial_xJ=-\mathcal P_g^\eps+\mathcal P
\]
with traces, by conservation. Apply Lemma~\ref{kg149:measure} with
$P_1=\mathcal P_g^\eps\,dx\,dt$, $P_2=\mathcal P$,
$J_1=J-J_0$ and $J_2=J_0$. The $L^2$ component costs $O(R^{-1/2})$
in \eqref{i:cutoff}; no $L^1$ bound on $J_0$ is needed.
The identity for $\chi=1$ gives the signed mass difference in
\eqref{kg107:mass} as $-\int D(T)\,dx$, proving the estimate.
For smooth spatially compact tests, the interior errors tend to zero
by the same bounds integrated in time. Since $D(T)\to0$ in $L^1$
and $\mathcal H_0$ is integrable by \eqref{i:margin}, convergence
of total masses gives \eqref{i:limit} for bounded continuous tests.

For either averaged trace write $G^\eps(0)=M_{B^\eps}+k_\ell$
with $B^\eps=\phi_\ell*U_0$. Both traces satisfy \eqref{kg80:data}
uniformly by convolution and the bound on $DM$. In the preceding
argument keep $U=\mathcal K_tU_0$ fixed. Compare $B$ first with $\mathcal K_tB^\eps$.
By \eqref{est-Euler-cone} the cost of replacing this flow by $U$
in $L^1_x$ is at most $C\ell\TV_x(U_0)$.
At zero,
\[
 D(0)=\int h_{M_{B^\eps}}(G^\eps(0))\,d\xi+
      \int [h_{M_-}(M_{B^\eps})-h_{M_-}(M_{U_0})]\,d\xi .
\]
The second term tends to zero in $L^1_x$ by the BV translation
bound. In the first row $k_\ell=\phi_\ell*g_0$. In the second,
the additional term has $L^2_x\mathcal W$ norm at most
$C\ell^{1/2}\TV_x(U_0)^2$ by \eqref{kg149:avg}.
Thus $k_\ell\to g_0$ in $L^2_x\mathcal W$. By Lebesgue differentiation
in $x$ and continuity of $z\log z$ at zero,
$h_{M_{B^\eps}}(G^\eps(0))\to h_{M_{U_0}}(F_0)$ a.e. By \eqref{i:margin},
\[
 0\le h_{M_{B^\eps}}(G^\eps(0))
 \le C e^{3\varrho|\xi|^2}|k_\ell|^2/\mu .
\]
The majorants converge in $L^1_{x,\xi}$ by Cauchy--Schwarz. Generalized
dominated convergence gives $D(0)\to\mathcal H_0$ in $L^1_x$.
Replacing $\mathcal K_t B^\eps$ by $U$ in the two Maxwellian
moments costs at most $C\ell\TV_x(U_0)^2$ in $L^1_x$ by \eqref{kg149:macro-est} applied to the two Euler states.
Since $\|k_\ell\|_{L^2_x\mathcal W}$ stays bounded, the terminal
and interior errors vanish as $\ell,\eps\to0$ independently.
\end{proof}

\subsection{Further consequences for integrable microscopic data}
We return to the $L^1_x\mathcal W$ assumption of Theorem~\ref{i:main}.

\begin{corollary}[Initial and shock production in two examples]\label{i:only}
Let $U_0$ be constant and $g_0\not\equiv0$ satisfy the
hypotheses of Theorem~\ref{i:main}. Then the weak limit equals
$\mathcal H_0(x)\,dx\,\delta_0(dt)$ and has strictly positive
total mass. For the data of Corollary~\ref{c:example} with
an admissible microscopic perturbation, the limiting total
mass on the same interval is
\begin{equation}\label{i:add}
 \int\mathcal H_0\,dx+2Tj_0\mathfrak d(R).
\end{equation}
\end{corollary}
\begin{proof}
In the first case the Euler trajectory is constant.
Strict convexity gives $\int\mathcal H_0>0$.
In the second, the Euler datum is unchanged because
$\M g_0=0$. Use \eqref{c:sharp} and \eqref{i:total}.
\end{proof}

\subsection{Averaging the Maxwellians}
\begin{corollary}\label{i:avg}
Let $G=F_{\rm av}^\eps$ in \eqref{n:average} and
$\mathcal P_{\rm av}^\eps=\eps^{-1}D_{\rm H}(G)$.
For the intervals and tests of Theorem~\ref{i:main},
\begin{equation}\label{i:avgest}
\begin{aligned}
 &\left|\int_a^b\!\!\int_\R\chi
      (\mathcal P_{\rm av}^\eps-\mathcal P^\eps)\,dx\,dt\right|\\
 &\quad\le C\TV_x(U_0)^3\Big[
 \eps\big(\|\chi\|_\infty+(b-a)L_\chi\big)\\
 &\hspace{36mm}+\ell e^{-ca/\eps}
 \big(\TV_x(U_0)\|\chi\|_\infty+\min\{b-a,\eps\}L_\chi\big)\Big].
\end{aligned}
\end{equation}
In particular, \eqref{ineq_production_tests} holds for this
preparation. The limit is \eqref{c:formula} with no initial atom.
\end{corollary}
\begin{proof}
Take the second row of \eqref{kg80:options} with $g_0=0$.
Then $K^0=0$. In \eqref{i:exact} use the reference
$M_{U_-}$ in both currents, where $U_-=U_0(-\infty)$.
This changes the balance by a linear combination of the
conservation laws. The difference of the added currents is
integrable by \eqref{n:average}.

For $z\ge0$ and $r,m>0$, with $\log^+0=0$,
\begin{equation}\label{i:secant}
 m|h_m(z)-h_m(r)|
 \le C(1+|\log(r/m)|)(|r-m|+|z-r|)|z-r|.
\end{equation}
If $r\ge m/2$, then
\[
 h_m(z)-h_m(r)=(z-r)\log(r/m)+h_r(z),\qquad
 mh_r(z)\le 2(z-r)^2,\qquad m|\log(r/m)|\le2|r-m|.
\]
This proves \eqref{i:secant} in this case. If $r<m/2$, the mean of
$|\log(s/m)|$ between the endpoints is at most
$1+|\log(r/m)|+\log^+(z/m)$, by integration down to zero.
Use $m\le2|r-m|$ and $m\log^+(z/m)\le|z-m|$.

Put $F=F^\eps$. We use $M=M_{U^\eps(t,x)}$ only to estimate
the currents pointwise.
By \eqref{n:commute}, \eqref{n:Kder}, \eqref{n:largeest}
and the unit interval embedding,
\[
 \|G-F\|_{\infty,\mathcal W}\le C\TV_x(U_0)^2,\qquad
 \|\M(G-F)\|_1\le C\eps\TV_x(U_0)^2.
\]
Indeed, \eqref{kg80:rem} gives the second estimate since $\M K^\eps=0$.
By \eqref{est-global-variation} with exponent above $3\varrho/2$,
$\|F-M\|_{1,\mathcal W}\le C\eps\TV_x(U_0)$.
Thus \eqref{i:secant} with $r=F$, $m=M$, together with
\eqref{est-maxwellian-bounds}, \eqref{i:margin} and \eqref{n:average},
gives
\begin{equation}\label{i:avgcurr}
 \iint (1+|\xi_1|)|h_M(G)-h_M(F)|\,d\xi\,dx
 \le C\TV_x(U_0)^3\big(\eps+\ell e^{-ct/\eps}\TV_x(U_0)\big).
\end{equation}
Indeed, the left side is at most
$C\|G-F\|_{\infty,\mathcal W}
(\|F-M\|_{1,\mathcal W}+\|G-F\|_{1,\mathcal W})$.
To return to $M_{U_-}$ add $(G-F)\log(M/M_{U_-})$.
The logarithm is a collision invariant with coefficients
$O(\TV_x(U_0))$ by \eqref{bound_Maxwellian_difference}.
Hence the added density costs at most $C\eps\TV_x(U_0)^3$,
and the added flux at most
$C(\eps+\ell e^{-ct/\eps})\TV_x(U_0)^3$.
Insert these bounds in \eqref{i:exact} and use
$\int_a^b e^{-ct/\eps}\,dt\le C e^{-ca/\eps}\min\{b-a,\eps\}$.
The last assertions follow from \eqref{ineq_production_tests}
and \eqref{i:limit}.
\end{proof}

\subsection{Exact Maxwellian data without further averaging}
The following estimate covers regular nonnegative incoming distributions, including those with zeros, and exact local Maxwellians for BV data. In the Maxwellian case no preparation length is needed.

\begin{proposition}\label{p:exact}
Let $F^{\rm in}\ge0$ satisfy the hypotheses of Theorem~\ref{global:energy},
$U_0(x)=\M F^{\rm in}(x/\eps)$ and $G=F^\eps[F^{\rm in}]$.
Write $\mathcal P_{\rm in}^\eps=\eps^{-1}D_{\rm H}(G)$ and
let $\mathcal P$ be the production of $\mathcal K_tU_0$.
On $[s,t]\subset[0,T]$ and for every bounded Lipschitz $\chi$,
\begin{align}
 &\left|\int_s^t\!\!\int_\R\chi\mathcal P_{\rm in}^\eps\,dx\,dr
            -\int_{[s,t]\times\R}\chi\,d\mathcal P\right|\notag\\
 &\qquad\le C\big(\|\chi\|_\infty+(t-s)\operatorname{Lip}\chi\big)
 \big(\omega_T(\eps)\TV_x(U_0)^2+\eps\,\mathfrak v(F^{\rm in})^2\big).
 \label{p:generalP}
\end{align}
Here $\omega_T$ is given by \eqref{n:rate} with $\ell_0=1$.
For $G(0)=M_{U_0}$ and any sufficiently small $D_0(U_0)$,
including BV data with jumps, \eqref{p:generalP} holds with
the last term omitted.
\end{proposition}
\begin{proof}
Write $U=\mathcal K_t U_0$, $U_-=U_0(-\infty)$.
In the first case take $F=F^\eps[M^{\rm in}]$, the prepared
solution at length $\eps$. By \eqref{new:compared},
\eqref{kg16-X} and the unit interval embedding,
\begin{equation}\label{p:exactB}
 \eps^{-1}\|G-F\|_{L^1_x\mathcal W}
 +\|G-F\|_{L^\infty_x\mathcal W}
 \le C\mathfrak v(F^{\rm in}).
\end{equation}
In \eqref{i:secant} take $z=G$, $r=F$ and $m=M_{U_-}$.
We have $|\log(F/m)|\le C\langle\xi\rangle^2$ by
\eqref{est-maxwellian-bounds} and
$\|F-m\|_{L^\infty_x\mathcal W}\le C\TV_x(U_0)$
by integrating \eqref{est-global-variation} from the left
end in \eqref{c:ends}. Thus \eqref{i:margin} gives
\[
 \iint(1+|\xi_1|)|h_m(G)-h_m(F)|\,d\xi\,dx
 \le C\eps\,\mathfrak v(F^{\rm in})^2,
 \qquad \TV_x(U_0)\le\mathfrak v(F^{\rm in}).
\]
Adding \eqref{est_current_difference} at $\ell=\eps$ bounds
the relative current of $G$ against $M_U$.

For the exact Maxwellian trace take the solution of
Theorem~\ref{kg80:main} with $K_0=0$. Equations \eqref{kg81:bv} and \eqref{kg81:limit} give
\begin{equation}\label{p:smallsec}
\begin{aligned}
 \|G-M_U\|_{L^\infty_x\mathcal W}&\le C\TV_x(U_0),\\
 \sup_{t\le T}\|G-M_U\|_{L^1_x\HH}&\le C\omega_T(\eps)\TV_x(U_0).
\end{aligned}
\end{equation}
Indeed, \eqref{kg81:bv}, \eqref{I:margin} and \eqref{est-Euler-cone}
bound the $\mathcal W$-oscillation of $G-M_U$ by $C\TV_x(U_0)$;
use $\TV_x(M_{U_0};\mathcal W)\le C\TV_x(U_0)$.
The second bound of \eqref{p:smallsec} and
Lemma~\ref{kg150:osc} give the first.
Apply \eqref{kg149:curr-est} with $m=M_{U_-}$, integrate in $x$,
and use \eqref{p:smallsec} and the bound on $|U-U_-|$ in
\eqref{bound_Maxwellian_difference}.

In both cases Lemma~\ref{i:H} applies by Theorem~\ref{global:energy}
or the time continuity proved for Theorem~\ref{i:main}.
By conservation the compact-test identity
\eqref{eq-production-difference} holds with $G$ in place of $F^\eps$.
Apply Lemma~\ref{kg149:measure} with the relative current of $G$
against $M_U$ and $J_2=0$ for $s<t$. Finiteness of $\mathcal P$ and the
current bounds prove \eqref{p:generalP}. For $s=t$ use the absence
of time atoms of both production measures.
\end{proof}

\section{Onset of entropy production from smooth compression}\label{p:examples}

\subsection{Compression at a common temperature}
For gradient blowup in systems with linearly degenerate as
well as genuinely nonlinear fields see Liu \cite{LiuBreak}.
For the restricted shock development problem see Christodoulou
\cite{ChDevelopment}. A different singularity occurs when an
existing shock converges to the center of symmetry. Jang, Liu
and Schrecker \cite{JLS1,JLS2} analyze the collapse and reflection
of such self-similar shocks.
For the planar compression below we compare the flow with
the solution from step data. The comparison error in entropy
production is $O(a^2r)$, while the step produces entropy at
rate comparable to $a^3$. Thus the time scale $r/a$ arises in
the integrated comparison itself. The locations of the
individual shocks need not be known.
We keep the initial temperature and density constant and
smooth the velocity in \eqref{c:exampledata}.
Write $v_a$ for that step function, fix a nonnegative even
$\psi\in C_c^\infty((-1,1))$ of integral one and set
\begin{align}
 v_{a,r}&=\psi_r*v_a,\qquad \psi_r(x)=r^{-1}\psi(x/r),\notag\\
 U^{a,r}_0
 &=\big(\bar\rho,\bar\rho v_{a,r},
            \tfrac32\pi_0+\tfrac12\bar\rho v_{a,r}^2\big)^{\mathsf T},
 \quad \pi_0=\bar\rho\bar\theta,\quad \bar u=0 .
 \label{p:data}
\end{align}
The case $r=0$ denotes the original step. The length $r$ is
a physical parameter of the datum. The preparation length $\ell$
in \eqref{eq-preparation} is independent of $r$. In particular,
the temperature correction in \eqref{c:moll} applies with
$v_{a,r}$ in place of $u_0$.

\begin{mainthm}[Onset of entropy production]\label{p:smooth}
Fix a domain-of-dependence speed $\Lambda>\bar c$ in
\eqref{est-Euler-cone} on a fixed small data ball.
Let $U^{a,r}=\mathcal K_t U^{a,r}_0$ and denote its production by
$\mathcal P^{a,r}$. Write $P_r(s,t)=\mathcal P^{a,r}([s,t]\times\R)$,
$T_L=L/(2\Lambda)$ and $J(a)=2j_0\mathfrak d(R)$ with
\eqref{c:Rexample}. There exist positive constants $a_0,c_1,c_2,C_0,C$
independent of $a,r,L$ such that for $0<a<a_0$ and $0<r<L/4$,
\begin{align}
 P_r(0,t)&=0\quad (0\le t\le c_1 r/a),\label{p:delay}\\
 |P_r(s,t)-(t-s)J(a)|&\le C a^2r
                 \quad(0\le s\le t<T_L),\label{p:compare}\\
 P_r(T/2,T)&\ge c_2 T a^3
                 \quad(C_0 r/a\le T<T_L).\label{p:birth}
\end{align}
If $C_0r/a<T_L$, the onset time $\inf\{t>0:P_r(0,t)>0\}$ lies in $[c_1r/a,\,C_0r/a]$. For $0\le s\le t\le T<T_L$ the production of the
prepared Boltzmann solution from \eqref{p:data} satisfies
\begin{align}
 \left|\int_s^t\!\!\int_\R \mathcal P_{a,r}^\eps\,dx\,d\tau
                  -(t-s)J(a)\right|
 &\le C a^2\big(r+\ell+\omega_T(\eps)\big).
 \label{p:kinetic}
\end{align}
In particular, its integral over $[T/2,T]\times\R$ converges
to a strictly positive number under \eqref{p:birth} as $\eps,\ell\to0$.
\end{mainthm}

\begin{proof}
\emph{An interval without production.}
On the isentrope through the
rest state use
\begin{equation}\label{p:diagonal}
 w_\pm=u\pm3c,\qquad
 \lambda_\pm=u\pm c=\tfrac23w_\pm+\tfrac13w_\mp,\qquad
 (\partial_t+\lambda_\pm\partial_x)w_\pm=0 .
\end{equation}
We construct a Lipschitz solution on $[0,c_1r/a]$ with initial values
$w_\pm^0=v_{a,r}\pm3\bar c$.
Let $M=C_\psi a/r>0$ bound both initial Lipschitz constants.
On a strip $[0,b]\times\R$ take the closed set of bounded
continuous pairs with $|w_\pm\mp3\bar c|\le a$ and spatial
Lipschitz constants at most $2M$, in the maximum norm.
For $w$ in this set let $X_\pm^w(\tau;t,x)$ solve
$\dot X=\lambda_\pm(w(\tau,X))$, $X(t)=x$.
Define $(\mathcal T w)_\pm(t,x)=w_\pm^0(X_\pm^w(0;t,x))$.
The sum of the two coefficients in each speed is one.
Integration of the backward equations gives
\begin{align}
 \operatorname{Lip}_x(\mathcal T w)&\le M e^{2Mb},\notag\\
 \|\mathcal T w-\mathcal T\widetilde w\|_\infty
 &\le Mb e^{2Mb}\|w-\widetilde w\|_\infty .
 \label{p:flow}
\end{align}
Take $b=c_1r/a$ with $Mb\le1/8$. The range is invariant
and \eqref{p:flow} gives a contraction. The fixed point is
also Lipschitz in time since the speeds are bounded and the
values are constant on characteristics. At a differentiability
point, differentiation along the characteristic gives
\eqref{p:diagonal}. The initial foot maps are increasing
bijections of the line, whence
$\TV_x w_\pm(t)=\TV_x v_{a,r}\le4a$.

Recover $u=(w_++w_-)/2$, $c=(w_+-w_-)/6$ and set
$\rho=\bar\rho(c/\bar c)^3$, $\pi=\pi_0(c/\bar c)^5$.
Then $c\ge \bar c-a/3>0$. With $D_t=\partial_t+u\partial_x$,
addition and subtraction give
\[
 D_tu=-3c c_x=-\pi_x/\rho,\qquad D_tc=-cu_x/3,\qquad
 D_t\rho=-\rho u_x,\qquad D_t\pi=-\tfrac53\pi u_x .
\]
Consequently, $\rho D_t(3\pi/(2\rho))=-\pi u_x$.
Adding the kinetic energy balance gives \eqref{eqtn:Euler}
and $\mathfrak s_{\rm ph}$ is constant. The Lipschitz chain
rule gives the same identities in distributions. The size
and variation are $O(a)$, so Proposition~\ref{prop-Euler-local}
on increasing intervals identifies this solution with $U^{a,r}$.
This proves \eqref{p:delay}.

\emph{Comparison beyond the regular interval.}
The BV translation bound gives
\[
 \|v_{a,r}-v_a\|_1\le 4ar,\qquad
 \|U^{a,r}_0-U^{a,0}_0\|_1\le Car .
\]
For both data the deviation from rest is compactly supported.
By \eqref{est-Euler-cone} it remains so on each bounded strip,
and for all $t\ge0$,
\begin{equation}\label{p:small}
 \|U^{a,r}(t)-U^{a,0}(t)\|_1\le Car,\qquad
 \max_{h\in\{0,r\}}\|U^{a,h}(t)-\bar U\|_\infty\le Ca .
\end{equation}
Define $\eta_*(U)=\eta(U)-\eta(\bar U)-D\eta(\bar U)(U-\bar U)$
and subtract the matching affine flux
$q(\bar U)+D\eta(\bar U)(\flux(U)-\flux(\bar U))$ from $q(U)$.
By conservation and the entropy balance,
\begin{align}
 P_h(s,t)&=\int_\R\big(\eta_*(U^{a,h}(s))-
                         \eta_*(U^{a,h}(t))\big)\,dx,\notag\\
 |P_r(s,t)-P_0(s,t)|
 &\le Ca\sum_{\tau\in\{s,t\}}
                \|U^{a,r}(\tau)-U^{a,0}(\tau)\|_1\le Ca^2r .
 \label{p:relative}
\end{align}
Indeed, $D\eta_*$ is $O(a)$ on the convex hull in
\eqref{p:small}. The subtraction of the linear part gains
one power of the amplitude. By Corollary~\ref{c:example},
$P_0(s,t)=(t-s)J(a)$ for $t<T_L$ since
$\bar c+j_0/\bar\rho<2\Lambda$ for small $a$. We have
$J(a)=4\bar\rho^2a^3/(9\pi_0)+O(a^4)$. This proves
\eqref{p:compare}. Choose $c_J>0$ such that $J(a)\ge c_J a^3$ and take
$C_0\ge\max(4C/c_J,\, 2c_1)$ with $C$ from
\eqref{p:relative}. For $T\ge C_0 r/a$ this gives
$P_r(T/2,T)\ge c_J Ta^3/4$. Finally,
$\TV_x(U^{a,r}_0)\le Ca$ in \eqref{est-production-total}
gives \eqref{p:kinetic} and convergence to $P_r(s,t)$.
\end{proof}

The timing estimate concerns the onset of positive production.
It does not assert an exact first singularity time or prescribe
the geometry after a shock forms. By \eqref{c:two} and
\eqref{p:birth}, pressure jumps occur for a set of times of
positive measure in the indicated interval.

\subsection{Exact initial Maxwellians for smooth compression}
\begin{corollary}[Exact constant-temperature initial Maxwellians]\label{p:uniform}
In Theorem~\ref{p:smooth}, for every $0<\eps\le1$, the exact trace
\begin{equation}\label{p:raw}
 G(0,x,\xi)=M_{U^{a,r}_0(x)}(\xi)
\end{equation}
gives a global nonnegative solution of Theorem~\ref{kg80:main}.
Its initial density, temperature and specific entropy are constant,
and its initial microscopic part and collision production vanish.
Estimate \eqref{p:kinetic} holds with $\ell=0$ on the right.
The production integrals converge to $P_r(s,t)$ uniformly on
$0\le s\le t\le T$ for fixed data and $T<T_L$.
In particular, \eqref{p:birth} applies to the limit.
For $\eps\le r$ the solution also belongs to the class of
Theorem~\ref{global:energy}.
\end{corollary}
\begin{proof}
Use $\TV_x(U^{a,r}_0)\le Ca$ in Proposition~\ref{p:exact}
and apply \eqref{p:compare}. The initial assertions follow
from \eqref{p:data} and detailed balance. If $l=r/\eps\ge1$,
the first two derivatives of $U^{a,r}_0(\eps y)$ are supported
in three intervals of length $2l$ and bounded by $C_jal^{-j}$
for $j=1,2$. Thus \eqref{new:generaldata} gives
$\mathfrak n(F^{\rm in})\le Ca(1+(1+l)(l^{-1}+l^{-2}))\le Ca$.
Apply Theorem~\ref{global:energy} and uniqueness in Theorem~\ref{kg80:main}.
\end{proof}

\section{Entropy along mass paths and kinetic measurements}\label{m:sec}

In mass coordinates a shock with mass flux $j$ crosses $|j|\,dt$ units of mass in
time $dt$, and each unit gains the jump of specific entropy in the flow direction. We
prove this for the full jump set and approximate it kinetically, uniformly over
material intervals. For the Eulerian and Lagrangian formulations in one
dimension see Wagner~\cite{p:Wagner}.

\subsection{The mass coordinate}
Write $U=\mathcal K_t U_0$. Choose a Lipschitz potential $Y$ satisfying
\begin{equation}\label{m:potential}
 Y_x=\rho,\qquad Y_t=-m,\qquad Y(0,0)=0,\qquad
 Y_0(x)=Y(0,x)=\int_0^x\rho_0(z)\,dz .
\end{equation}
For completeness, convolve $(\rho,m)$ in $x$ at scale $h$.
With the resulting fields $\rho_h,m_h$ set
\[
 Y_h(t,x)=\int_0^x \rho_h(t,z)\,dz-\int_0^t m_h(\tau,0)\,d\tau .
\]
The mass equation gives $(Y_h)_t=-m_h$. Local uniform
compactness and uniqueness up to a constant give \eqref{m:potential}.
The time continuity of $\rho$ in local $L^1$ gives the spatial
primitive at every time. Write $X(t,\cdot)=Y(t,\cdot)^{-1}$,
$X_0=X(0,\cdot)$ and $\Phi(t,x)=(t,Y(t,x))$.
Since $0<c\le\rho\le C$ and $|m|\le C$, both $\Phi$ and
$\Phi^{-1}$ are Lipschitz on each strip. Differentiating
$Y(t,X(t,y))=y$ a.e.\ is legitimate since both maps preserve
null sets. It gives
\[
 X_t(t,y)=u(t,X(t,y)),\qquad X_y(t,y)=1/\rho(t,X(t,y)).
\]
Each label moves with the mean flow, while individual molecules
can cross the path.

Put $s_L(t,y)=\mathfrak s_{\rm ph}(U(t,X(t,y)))$.
Let $J_{\rm sh}$ be the part of the rectifiable jump set of
Section~\ref{c:thermo} with $[\pi]\ne0$, retaining points
with both traces, a tangent and the jump relations.
For almost every $y$ put
\[
 \mathcal T_y=\{t>0:(t,X(t,y))\in J_{\rm sh}\},
 \qquad R_y(t)=R(t,X(t,y)).
\]

\begin{mainthm}[Entropy along the mass paths]\label{m:paths}
For a.e.\ $y$ the set $\mathcal T_y$ is at most countable.
The function $s_L(\cdot,y)$ has a nondecreasing representative
whose distributional derivative on $(0,\infty)$ satisfies
\begin{align}
 \partial_t s_L(\cdot,y)&=
       \sum_{\tau\in\mathcal T_y}\mathfrak d(R_y(\tau))\,\delta_\tau ,
 \label{m:atoms}\\
 \sum_{\tau\in\mathcal T_y}|[\pi](\tau,X(\tau,y))|^3
 &\le C\sum_{\tau\in\mathcal T_y}\mathfrak d(R_y(\tau))\le C\TV_x(U_0) .
 \label{m:bound}
\end{align}
For every $0\le a\le b$ and Borel $I\subset\R$,
\begin{equation}\label{m:gain}
 \int_{[a,b]\times\R}\mathbf1_I(Y(t,x))\,d\mathcal P
 =\int_I\big(s_L(b,y)-s_L(a,y)\big)\,dy .
\end{equation}
The traces in \eqref{m:gain} are the time slices of the
semigroup. In particular, the integrand is nonnegative a.e.\
and bounded by $C\TV_x(U_0)$, and its integral over the line is at
most $C(b-a)\TV_x(U_0)^3$.
\end{mainthm}
\begin{proof}
The physical entropy balance \eqref{c:entropy} tested with
$\zeta(t,Y(t,x))$ for $\zeta\in C_c^1((0,\infty)\times\R)$ gives
\begin{equation}\label{m:test}
 \int\zeta\,d(\Phi_\#\mathcal P)
 =-\iint\rho\mathfrak s_{\rm ph}
 \big(\zeta_t\circ\Phi+(\zeta_y\circ\Phi)(Y_t+uY_x)\big)\,dx\,dt
 =-\iint s_L\zeta_t\,dy\,dt .
\end{equation}
Indeed, the Lipschitz test has bounded support. Its mollifications
converge uniformly with bounded gradients converging a.e., and
$Y_t+uY_x=0$ a.e. The same argument on $[a,b]$, retaining the
endpoint terms, with a time independent test $\zeta(y)$ gives
\eqref{m:gain} first on compactly supported smooth tests.
The entropy balance has no time atoms and $U$ is continuous in
local $L^1$, so these endpoint terms use the stated time slices.
Equivalently, $s_L$ is continuous in local $L^1$ in time.
To see this, the change of variables costs at most $\sup\rho$
on a fixed compact set, and the change of $X$ for a fixed
time slice of $\mathfrak s_{\rm ph}$ tends to zero by continuous
approximation and local uniform continuity of $X$.
Equality of the Radon measures proves \eqref{m:gain}.
The values of $U$ lie within $C\TV_x(U_0)$ of $U_-$ by
\eqref{est-Euler-cone} and \eqref{c:ends}. This and
\eqref{c:cubic} give the two bounds.

We compute the tangential Jacobian of $Y$ on $J_{\rm sh}$.
At a jump point $z$ with normal as in \eqref{c:normal}, choose
the unit tangent $e=(1,\sigma)/\sqrt{1+\sigma^2}$.
The rescalings $(Y(z+h\,\cdot)-Y(z))/h$ are equi-Lipschitz
and vanish at the origin. Their gradients converge in local
$L^1$ to $(-m^\pm,\rho^\pm)$ on the two half-planes by the
definition of the two traces. Every local uniform limit is
therefore linear on each half-plane with these gradients,
continuous across the common line and zero at the origin.
The two linear functions agree on that line by conservation
of mass. This determines the limit uniquely and gives
\begin{equation}\label{m:jac}
 \partial_eY=(-m^\pm+\sigma\rho^\pm)n_x=-j n_x,\qquad
 J^{J_{\rm sh}}_1 Y=|j|n_x .
\end{equation}
The Lipschitz bound transfers this derivative to each rectifiable
chart at points with nonzero tangent. A length-null exceptional
set maps to a null set of labels.

For each integer $k\ge1$ apply the rectifiable area formula
to $Y$ on the part of $J_{\rm sh}$ inside a bounded open
rectangle $D$ with $|[\pi]|\ge1/k$. Its length is at most
$k|D_{t,x}\pi|(D)$ and $|j|n_x\le C$. Hence the sections
of this part are finite for a.e.\ label. Take a countable
exhaustion of space-time and then let $k$ tend to infinity.
Thus the full sections are at most countable a.e.
By \eqref{c:normal}, \eqref{c:weight} and \eqref{m:jac},
for all nonnegative Borel $b$,
\begin{align}
 \int b\,d(\Phi_\#\mathcal P)
 &=\int_{J_{\rm sh}} b(t,Y(t,x))\mathfrak d(R)
                     |j|n_x\,d\mathcal H^1\notag\\
 &=\int_\R\sum_{\tau\in\mathcal T_y}
            b(\tau,y)\mathfrak d(R_y(\tau))\,dy .
 \label{m:disintegration}
\end{align}
Apply \eqref{m:gain} and \eqref{m:disintegration} to $(0,t]$
for all positive rational $t$. On a common full-measure set of labels,
\[
 s_L(t,y)-s_L(0,y)
 =\sum_{\tau\in\mathcal T_y\cap(0,t]}\mathfrak d(R_y(\tau))
 \le C\TV_x(U_0).
\]
Indeed, the end slices have zero $\mathcal P$-mass. Letting
$t\uparrow\infty$ through integers gives \eqref{m:bound} by
\eqref{c:weak}. The sum defines a right-continuous nondecreasing
increment for every $t\ge0$. For each fixed $t$, rational times
decreasing to $t$ give agreement with the semigroup slice in
$L^1_{\rm loc}(dy)$ by dominated convergence and time continuity.
Fubini gives a representative on almost every path.
Termwise distributional differentiation gives \eqref{m:atoms}.
\end{proof}

\subsection{Kinetic recovery on material intervals}
Let $G^\eps=F_g^\eps$ for any row of Theorem~\ref{i:main}.
Maxwellian preparation corresponds to the first with $g_0=0$. Write
$(\rho_g^\eps,m_g^\eps,E_g^\eps)=\M G^\eps$.
To compare the two coordinates, align their labels at the left
end by setting
\begin{equation}\label{m:yg}
 Y_g^\eps(t,x)=Y(t,x)+
       \int_{-\infty}^x(\rho_g^\eps(t,z)-\rho(t,z))\,dz .
\end{equation}
Only the difference of the densities is integrated at infinity.
For $0\le a\le b\le T$ put
\begin{align}
 H_{a,b}^\eps(y)
 &=\frac{1}{\rho_0(X_0(y))}
       \int_{a/\eps}^{b/\eps}\mathcal D_0(\tau,X_0(y))\,d\tau,
 \notag\\
 H_L(y)&=\frac{\mathcal H_0(X_0(y))}{\rho_0(X_0(y))}.
 \label{m:Hl}
\end{align}
These are entropy releases per unit mass.
Use $A,B,d,g,E_T$ of \eqref{i:cost} and \eqref{n:ass} and set
\begin{align}
 \Delta_\eps &=(\omega_T(\eps)+\ell)\TV_x(U_0)+\eps B,\notag\\
 \Gamma_\eps &=(\omega_T(\eps)+\ell)\TV_x(U_0)^2+E_T+\eps d A .
 \label{m:costs}
\end{align}

\begin{mainthm}[Production on intervals of mass labels]\label{m:kinetic}
The Lipschitz representative of $Y_g^\eps$ satisfies
\begin{align}
 (Y_g^\eps)_x=\rho_g^\eps,\qquad (Y_g^\eps)_t=-m_g^\eps,\qquad
 \|Y_g^\eps-Y\|_{L^\infty([0,T]\times\R)}\le C\Delta_\eps .
 \label{m:coordinate}
\end{align}
Let $I$ run over all intervals in $\R$, including unbounded
intervals. For every $h>0$,
\begin{align}
 &\sup_{\substack{0\le a\le b\le T\\ I}}
 \left|\int_a^b\!\!\int_{\{x:Y_g^\eps(t,x)\in I\}}
                 \mathcal P_g^\eps\,dx\,dt
 -\int_I \big(s_L(b,y)-s_L(a,y)+H_{a,b}^\eps(y)\big)\,dy\right|
 \notag\\
 &\hspace{10mm}\le C_T(1+h^{-1})\Gamma_\eps
                         + C(\TV_x(U_0)+g^2)(h+\Delta_\eps).
 \label{m:intervals}
\end{align}
For fixed data the left side tends to zero as $\eps,\ell\to0$.
In particular,
for fixed $T>0$, uniformly over all such $I$,
\begin{align}
 \int_0^T\!\!\int_{\{Y_g^\eps\in I\}}\mathcal P_g^\eps\,dx\,dt
 &\longrightarrow
 \int_I\big(H_L(y)+s_L(T,y)-s_L(0,y)\big)\,dy .
 \label{m:whole}
\end{align}
For $g_0=0$ the terms $H_{a,b}^\eps$ and $H_L$ vanish.
\end{mainthm}
\begin{proof}
All frozen layers have zero moments.
Since $\M$ is bounded on $\HH$, combine \eqref{eqtn_limit} with
\eqref{n:comparison}, \eqref{kg80:rem} or \eqref{kg81:comparison}
in the respective rows to obtain
\begin{equation}\label{m:difference}
 \sup_{t\le T}\|\M G^\eps(t)-U(t)\|_1\le C\Delta_\eps .
\end{equation}
Here we use the quantitative modulus \eqref{n:rate}.
The mass balance for $G^\eps$ follows by velocity truncation
in its equation using \eqref{est:bilinear} and \eqref{i:bounds}.
Write $D=Y_g^\eps-Y$, $\delta m=m_g^\eps-m$.
For $\varphi\in C_c^\infty(\R)$ test the difference of the mass
balances on $[u,v]$ by $\int_x^\infty\varphi(z)\,dz$.
Spatial cutoffs can be removed by \eqref{m:difference}.
The time traces follow from the continuity used for Theorem~\ref{i:main}.
Fubini gives
\[
 \int(D(v,x)-D(u,x))\varphi(x)\,dx
 =-\int_u^v\!\!\int\delta m(t,x)\varphi(x)\,dx\,dt .
\]
Thus $D_t=-\delta m$ with the stated traces.
The fields $\rho_g^\eps,m_g^\eps$ are bounded
and $\rho_g^\eps\ge c>0$ by \eqref{i:bounds} and the estimates
on $F^\eps$. Thus \eqref{m:yg} gives a Lipschitz representative
and \eqref{m:difference} proves \eqref{m:coordinate}.

For $0\le f\le1$ with $\operatorname{Lip}f\le1/h$ use
$\chi(t,x)=f(Y(t,x))$ in \eqref{i:resolved}. The limiting
term is given by \eqref{m:gain}. For the frozen term,
$|Y(t,x)-Y_0(x)|\le Ct$ and \eqref{i:firstmoment} imply
\begin{align}
 \left|\int_a^b\!\!\int f(Y(t,x))\mathcal L^\eps\,dx\,dt
       -\int f(y)H_{a,b}^\eps(y)\,dy\right|
 &\le C\eps h^{-1}gA .
 \label{m:frozen}
\end{align}
Indeed, change variables first by $t=\eps\tau$ and then by
$y=Y_0(x)$. Define a measure on the label line by
\[
 d\lambda_{a,b}^\eps
   =\big(s_L(b,y)-s_L(a,y)+H_{a,b}^\eps(y)\big)\,dy .
\]
By \eqref{m:gain}, \eqref{i:tail} and \eqref{i:mass},
\begin{align}
 0\le d\lambda_{a,b}^\eps&\le C(\TV_x(U_0)+g^2)\,dy,\notag\\
 \left|\int_a^b\!\!\int f(Y)\mathcal P_g^\eps\,dx\,dt
                -\int f\,d\lambda_{a,b}^\eps\right|
 &\le C_T(1+h^{-1})\Gamma_\eps .
 \label{m:testbound}
\end{align}
In particular, the measure on the right is finite, of mass at
most $C((b-a)\TV_x(U_0)^3+gA)$.

Let $\delta=\|Y_g^\eps-Y\|_\infty$. For a proper nonempty
interval $I$, define
\[
 f_+(y)=\left(1-\frac{(\operatorname{dist}(y,I)-\delta)_+}{h}\right)_+,
 \qquad
 f_-(y)=\min\left(1,\frac{(\operatorname{dist}(y,I^c)-\delta)_+}{h}\right).
\]
Then $f_-(Y)\le\mathbf1_I(Y_g^\eps)\le f_+(Y)$.
Both functions agree with $\mathbf1_I$ off the
$(h+\delta)$-neighborhood of the at most two endpoints.
Positivity of the production and \eqref{m:testbound} prove
\eqref{m:intervals}. Constant tests cover the two trivial sets.
For instance take $h=\sqrt{\Gamma_\eps}+\eps$ and let the lengths vanish.
Finally, \eqref{i:tail} gives
$\|H_{0,T}^\eps-H_L\|_1\le CgA e^{-cT/\eps}$, proving
\eqref{m:whole}.
\end{proof}

For the exact trace $G^\eps(0)=M_{U_0}$, including
\eqref{p:raw}, one may take $g=0$ and
\[
 \Delta_\eps=\omega_T(\eps)\TV_x(U_0),\qquad
 \Gamma_\eps=\omega_T(\eps)\TV_x(U_0)^2 .
\]
Indeed, \eqref{kg81:limit} gives \eqref{m:difference} and the
last assertion of Proposition~\ref{p:exact} gives \eqref{m:testbound}
with no frozen term. The same bracketing proves \eqref{m:intervals}.
For \eqref{p:raw} the two costs are at most $Ca\omega_T(\eps)$
and $Ca^2\omega_T(\eps)$, respectively. Taking
$h=\sqrt{a\omega_T(\eps)}$ gives the uniform interval error
$C_T(a^{3/2}\sqrt{\omega_T(\eps)}+a^2\omega_T(\eps))$.

\medskip
\noindent\emph{Remark (Two counterpropagating shocks).}
The two shocks of
Corollary~\ref{c:example} have labels $\pm j_0t$ since
$Y(0,0)=0$ and the middle state has velocity zero and
density $j_0/\sigma_0$.
Equations \eqref{c:formula} and \eqref{m:gain} give
\begin{equation}\label{m:two}
 s_L(T,y)-s_L(0,y)=\mathfrak d(R)\mathbf1_{\{|y|<j_0 T\}}
 \quad\text{for a.e. }y,\qquad 0<T<L/(2\Lambda).
\end{equation}
Thus a mass interval $I$ receives precisely
$\mathfrak d(R)|I\cap(-j_0T,j_0T)|$ from these shocks.
Theorem~\ref{m:kinetic} recovers this quantity from the collision
production, with the additional term $\int_I H_L\,dy$ for a
microscopic perturbation.

\appendix
\section{Estimates from the discrete traces of an exact solution}\label{sec-commutator}
For an exact solution we recover the two derivatives from samples
of $F_y$ and control their interaction with an exponential weight
in the time difference. We use no weighted stopping condition
\eqref{new:stop}. Constants may depend on $\ell_0$.

Fix $\kappa$ sufficiently small for \eqref{est_absorb}.
On $[0,S]$ assume \eqref{small-coefficient}. Let $F$ solve
\eqref{eq:frame} with prepared data $F(0)=M_{U(0)}$ as in
\eqref{eq_scaled_data}, $\ell\ge\ell_0\eps$, and $D_0(U_0)$ small.
Assume the derivatives
$F_y,F_s$ solving \eqref{eqtn-linearized} in the class of
Lemma~\ref{lem_damping}, with
$F_y(0)=\partial_yM_{U(0)}$ and $F_s(0)=-\xi_1\partial_yM_{U(0)}$.
No uniform bound on their $\mathcal B$ norms is assumed.
The lower bound on $\ell$ enters the trace estimates through
$1+(\eps/\ell)^{5/2}$ in \eqref{kg39:trace}.

\begingroup
\spaceskip=3.5pt plus 1.8pt minus 1.6pt
\begin{lemma}\label{lem:commutator}
The distribution $\partial_s(T_{\kappa,z}U_y)-\partial_y(T_{\kappa,z}U_s)$
belongs to the solution class of Lemma~\ref{lem_damping}, and
\begin{equation}\label{eq_commutator}
 \mathcal L_z\big[\partial_s(T_{\kappa,z}U_y)-\partial_y(T_{\kappa,z}U_s)\big]
   =2Q(F_s,T_{\kappa,z}U_y)-2Q(F_y,T_{\kappa,z}U_s),
\end{equation}
with initial value $\kappa\DM(z-\DF)^{-1}U_y(0)$. In particular,
\begin{equation}\label{eq-projected-law}
 \partial_s(\Pi_i U_y)-\partial_y(\Pi_i U_s)
 =\frac1{2\pi\mathrm i}\int_{\Gamma_i}(z-\DF)^{-1}\flux_\perp
 \big[\partial_s(T_{\kappa,z}U_y)-\partial_y(T_{\kappa,z}U_s)\big]\,dz .
\end{equation}
The right side is continuous in $H^1_y$ and vanishes at $s=0$.
\end{lemma}
\endgroup

\begin{proof}
Put $H=T_{\kappa,z}U_y$. Since
$\partial_s U_y=\partial_y U_s\in L^2_{s,y}$, Lemma~\ref{lem_damping}
at order zero, \eqref{est_formQ} and \eqref{est_absorb} give
$W\in C([0,S];L^2_y\HH)\cap L^2_sL^2_y\mathcal V$ solving
\begin{equation}\label{eq_backward}
 \mathcal L_z W=\kappa\DM(z-\DF)^{-1}\partial_y U_s+2Q(F_s,H),
 \qquad W(0)=\kappa\DM(z-\DF)^{-1}U_y(0).
\end{equation}
For $R(s)=\int_0^s W(r)\,dr-H(s)$, integration of
\eqref{eq_backward} and subtraction of \eqref{eqtn_lift} give
\begin{equation}\label{trace-correction}
 \mathcal L_z R(s)=-2\int_0^s Q(F_r,R(r))\,dr,\qquad R(0)=0 .
\end{equation}
Indeed, integrate in $H^{-1}_y\mathcal V'$ and use the product
rule on $Q(F,\int_0^\cdot W)$.
The factors are absolutely continuous in $L^\infty_y\mathcal V$
and $L^2_y\mathcal V$, respectively, since
$F_s\in L^2_sH^1_y\mathcal V$ and $F(0)=M_{U(0)}$.

On any interval $J$ preceded by zero values of $R$, with zero
left trace, \eqref{est_damped}, \eqref{est_absorb} and
\eqref{est_formQ} yield
\[
\begin{aligned}
 &\|R\|_{C(J;L^2_y\HH)}+\|R\|_{L^2(J;L^2_y\mathcal V)}\\
 &\quad\le C_\kappa |J|\|Q(F_s,R)\|_{L^2(J;L^2_y\mathcal V')}\\
 &\quad\le C_{\kappa,F,S}|J|
 \big(\|R\|_{C(J;L^2_y\HH)}+\|R\|_{L^2(J;L^2_y\mathcal V)}\big).
\end{aligned}
\]
Here $F_s\in C([0,S];H^1_y\HH)$. Subdivision gives $R=0$,
hence $\partial_s H=W$. The spatial product rule gives
\begin{equation}\label{eq_space_lift}
 \mathcal L_z\partial_y(T_{\kappa,z}U_s)
 =\kappa\DM(z-\DF)^{-1}\partial_yU_s+2Q(F_y,T_{\kappa,z}U_s)
\end{equation}
with zero trace. Subtraction gives \eqref{eq_commutator}. Its source
has the full spatial regularity required by Lemma~\ref{lem_damping}
by \eqref{est:cellproduct}, so uniqueness in the weaker class gives
the assertion. Finally, insert \eqref{eq-resolvent-trace} in
\eqref{Riesz-projections} for both inputs. The terms with $(z-\DF)^{-1}$
alone cancel, and $\flux_\perp\DM=0$ gives the zero trace.
\end{proof}

\begin{proposition}\label{prop_sum}
With $\nabla U=(U_s,U_y)$,
\begin{align}
 &\sum_{\Omega=I\times I_j}
 \|\partial_s(\Pi_i U_y)-\partial_y(\Pi_i U_s)\|_{L^\infty(I;H^1(I_j))}
 \notag\\
 &\quad\le C_\kappa\,\TV_x(U_0)
 \left(1+\sup_\Omega\|w_\Omega\nabla U\|_{L^2_sH^1_y}\right)\notag\\
 &\qquad+C_\kappa\sum_\Omega
 \|(w_\Omega U_s)\otimes(w_\Omega U_y)
       -(w_\Omega U_y)\otimes(w_\Omega U_s)\|_{(L^2_sH^1_y)^{\otimes 2}}.
 \label{est-comm-sum}
\end{align}
The tensor product is Hilbertian, with independent time and space
variables. The constant is independent of $S$.
\end{proposition}
\begin{proof}
By \eqref{est_damped}, \eqref{eqtn_lift}, and \eqref{est_absorb},
\begin{equation}\label{est-local-lift}
 \|w_\Omega T_\kappa V\|_{\mathcal B}
 +\|w_\Omega T_{\kappa,z}V\|_{\mathcal B}
 \le C\|w_\Omega V\|_{L^2_sH^1_y}.
\end{equation}
Insert \eqref{exact-split} for $F_s,F_y$ in \eqref{eq_commutator}
and multiply the source by $w_\Omega^2$. The terms without $E_\kappa$ are the difference of the two values of
\begin{equation}\label{bilinear-map}
 (V_1,V_2)\longmapsto 2Q(w_\Omega T_\kappa V_1,w_\Omega T_{\kappa,z}V_2)
\end{equation}
at $(U_s,U_y)$ and $(U_y,U_s)$. By \eqref{est:cellproduct} and \eqref{est-local-lift},
the $L^2_sH^1_y\mathcal V'$ norm of the output is bounded by
$C\|w_\Omega V_1\|_{L^2_sH^1_y}\|w_\Omega V_2\|_{L^2_sH^1_y}$.
The tensor $U_s\otimes U_y-U_y\otimes U_s$ has rank at most two.
Expand its first factor in a basis of $\operatorname{span}\{U_s,U_y\}$
orthonormal for $\langle w_\Omega\cdot,w_\Omega\cdot\rangle_{L^2_sH^1_y}$.
The squared weighted norms of the corresponding second factors sum
to the squared tensor norm in \eqref{est-comm-sum}. Cauchy--Schwarz
therefore bounds the difference by $C\sqrt2$ times this tensor norm.

For either $g=F_s$ or $F_y$, the terms with $E_\kappa$ satisfy
\begin{align}
 \|w_\Omega E_\kappa g(0)\|_{\mathcal B}
 &\le C_\kappa\|w_\Omega(0)g(0)\|_{H^1_y\HH},\notag\\
 \sum_\Omega\|w_\Omega(0)g(0)\|_{H^1_y\HH}
 &\le C_\kappa\sum_k\|g(0)\|_{H^1(I_k;\HH)}
 \le C_\kappa\TV_x(U_0),
 \label{est:initial-sum}
\end{align}
since on $I_k$ the weight at $s=0$ and its derivative are at most
$Ce^{-4\gamma(n+|j-k|)}$ by \eqref{w-local}, and the last bound follows
from \eqref{kg39:trace}. By \eqref{est:cellproduct} and \eqref{est-local-lift}
their total contribution is bounded by
\[
 C_\kappa\TV_x(U_0)\sup_\Omega\|w_\Omega\nabla U\|_{L^2_sH^1_y}.
\]

Now apply \eqref{est_damped} with weight $w_\Omega^2$ to
\eqref{eq_commutator}. Its initial term is summable by
\eqref{est:initial-sum} since $U_y(0)=\M F_y(0)$. Since $w_\Omega^{-2}$ is bounded on $\Omega$
with its derivative, summing over $\Omega$ and integrating in
\eqref{eq-projected-law} gives \eqref{est-comm-sum}.
\end{proof}

For a traveling wave, $U_s$ is a constant multiple of $U_y$ and the
tensor term vanishes. The left side of \eqref{est-comm-sum} bounds the
projected source in $L^1_{s,y}$.

\subsection{Equations for the characteristic families}\label{exact:sec-families}

All estimates are uniform in $S$.

\begin{lemma}\label{exact:lem_local_moments}
Let $g$ solve \eqref{eqtn-linearized} in the class of
Lemma~\ref{lem_damping}. For $w=w_\Omega$ in \eqref{w-local},
\begin{equation}\label{exact:est-local-moments}
 \|wg\|_{\mathcal B}\le C_\kappa\left(
 \|w(0)g(0)\|_{H^1_y\HH}+\|w\M g\|_{L^1_{s,y}}\right).
\end{equation}
In particular, with $I$ ranging over the time intervals in \eqref{norm-cells},
\begin{equation}\label{bound_variation}
 \sup_I\sum_j\big(\|F_y\|_{\mathcal B(I\times I_j)}
             +\|F_s\|_{\mathcal B(I\times I_j)}\big)
 \le C_\kappa\left(\TV_x(U_0)+\sup_I\int_I\TV_y(U(s))\,ds\right).
\end{equation}
\end{lemma}

\begin{proof}
Apply Lemma~\ref{kg151:local} with no jumps and $L_Fg=0$;
then $D_\Omega(g)=\|w(0)g(0)\|_{H^1_y\HH}\le\|wg\|_{\mathcal B}$.
The intermediate transport and averaging bounds in its proof
specialize to
\begin{align}
 \|(\partial_s+\xi_1\partial_y+\nu)(wg)\|_{L^2_sH^1_y\mathcal V'}
 &\le C\|wg\|_{\mathcal B},\label{est_flight_average}\\
 \|w\M g\|_{L^2_sH^{3/2}_y}&\le C\|wg\|_{\mathcal B}.\label{avg-moment}
\end{align}
Indeed, the added loss term costs at most $C\|wg\|_{\mathcal B}$,
and \eqref{kg26:moment} gives the second estimate. This proves
\eqref{exact:est-local-moments} without requiring $D_g<\infty$.

For \eqref{bound_variation} let $I$ start at $n$. On $I\times I_j$ the
weight $w_{I\times I_j}$ is bounded below with its derivatives
bounded, so $\|g\|_{\mathcal B(I\times I_j)}\le C\|w_{I\times I_j}g\|_{\mathcal B}$.
Sum \eqref{exact:est-local-moments} over $j$. The initial terms are summed in
\eqref{est:initial-sum}. For the moments use
$\sum_jw_{I\times I_j}(s,y)\le C_\kappa e^{-4\gamma|s-n|}$. For $g=F_y$,
$\|\M F_y(s)\|_{L^1_y}=\TV_y(U(s))$. For $g=F_s$,
$|\M F_s|\le C\|F_y\|_\HH$ by \eqref{eq-current-sign},
and we use the bound just obtained for $F_y$.
\end{proof}

Since the intervals $I_j$ have length one, \eqref{bound_variation}
implies \eqref{est-two-derivatives} with $\eta=C\TV_x(U_0)$ provided
$\sup_I\int_I\TV_y(U(s))\,ds\le C\TV_x(U_0)$.
We now use $\mathcal A_\kappa$ in \eqref{flux-split} to separate the
initial layer from the flux $-U_s$.

\begin{proposition}\label{prop:family-law}
Let $1\le i\le3$, and let $p$ be a polynomial with
$\max_{\Gamma_i}|p|\le1$. Set
\begin{equation}\label{eq-family-law}
 V_i=p(\mathcal A_\kappa)\Pi_i U_y,\qquad
 R_i=\partial_s V_i+\partial_y(\mathcal A_\kappa V_i).
\end{equation}
Then $R_i\in C([0,S];H^1_y)$, and
\begin{align}
 &\sum_{\Omega=I\times I_j}\left(
 \|R_i\|_{L^\infty(I;H^1(I_j))}
 +\|V_i-\M T_\kappa V_i\|_{L^\infty(I;H^1(I_j))}\right)\notag\\
 &\quad\le C_\kappa\TV_x(U_0)+C_\kappa\sum_\Omega
 \|(w_\Omega U_s)\otimes(w_\Omega U_y)
 -(w_\Omega U_y)\otimes(w_\Omega U_s)\|_{L^1_{s,y,s',y'}} ,
 \label{est_family_source}
\end{align}
where the two factors have the independent arguments $(s,y)$ and
$(s',y')$. If $r_i,l_i$ are right and left eigenvectors of $\DF$ with
$l_ir_j=\delta_{ij}$, then
\begin{equation}\label{traces-family}
 V_i(0)=p(\lambda_i)r_i l_i U_y(0),\qquad
 R_i(0)=-p(\lambda_i)r_i l_i\,\partial_y^2\big[\flux(U(0))-\DF U(0)\big].
\end{equation}
\end{proposition}

\begin{proof}
\emph{Local bounds.} By \eqref{eq-current-sign},
$|\nabla U|\le C\|F_y\|_\HH$, which is bounded in $L^2$
of each cell by $\|F-\mu\|_{\mathcal B(\Omega)}$. With
\eqref{est:initial-sum} and \eqref{exact:est-local-moments} this gives
\begin{equation}\label{local_derivative_bound}
 \sup_\Omega\big(\|w_\Omega\nabla U\|_{L^1_{s,y}}
 +\|w_\Omega F_y\|_{\mathcal B}+\|w_\Omega F_s\|_{\mathcal B}\big)
 \le C_\kappa\big(\TV_x(U_0)+\sup_{\Omega'}\|F-\mu\|_{\mathcal B(\Omega')}\big)
 \le C_\kappa .
\end{equation}
In particular, $\|w_\Omega\nabla U\|_{L^2_sH^1_y}\le C_\kappa$.

\emph{The initial layer.} For $z\in\Gamma_i$ let $W_z$ solve
$\mathcal L_zW_z=0$ with $W_z(0)=F_y(0)$, where $\mathcal L_z$ is as in
\eqref{eq-contour}. By the definitions of $T_\kappa$ and $E_\kappa$,
$W_z=E_\kappa F_y(0)+T_\kappa(z-\DF)^{-1}\flux_\perp W_z$. Applying
$\flux_\perp$ and using \eqref{flux-split} we get
$(z-\mathcal A_\kappa)(z-\DF)^{-1}\flux_\perp W_z=\flux_\perp E_\kappa F_y(0)$, so
\begin{equation}\label{eq:initial-resolvent}
 (z-\mathcal A_\kappa)^{-1}\flux_\perp E_\kappa F_y(0)
 =(z-\DF)^{-1}\flux_\perp W_z .
\end{equation}
We have $\partial_yW_z\in C([0,S];L^2_y\HH)$ and, in
distributions,
\begin{equation}\label{eq_layer_derivative}
 \mathcal L_z\partial_y W_z=2Q(F_y,W_z),\qquad
 (\partial_y W_z)(0)=F_{yy}(0).
\end{equation}
For $w=w_\Omega$, \eqref{est:cellproduct} and \eqref{local_derivative_bound} give
\[
 \|wQ(F_y,W_z)\|_{L^2_sH^1_y\mathcal V'}
 \le C\sup_{\Omega'}\|F_y\|_{\mathcal B(\Omega')}\|wW_z\|_{\mathcal B}
 \le C_\kappa\|wW_z\|_{\mathcal B}.
\]
The weak derivative lies in the $L^2_y$ class of the estimate after
\eqref{est_absorb}. Uniqueness there identifies it with the $H^1_y$
solution of \eqref{eq_layer_derivative}. Applying \eqref{est_damped}
successively to $W_z$ and $\partial_y W_z$ gives
\begin{equation}\label{bound-layer}
 \|w W_z\|_{\mathcal B}+\|w\partial_y W_z\|_{\mathcal B}
 \le C_\kappa\|w(0)F_y(0)\|_{H^2_y\HH}.
\end{equation}
Since $|\partial_y^jw|\le Cw$ for $j=1,2$, the right side sums over
$\Omega$ to at most $C_\kappa\TV_x(U_0)$, by \eqref{kg39:trace} as in
\eqref{est:initial-sum}.

\emph{The source.} By \eqref{eq:retardedflux} and commutation,
\[
 \mathcal A_\kappa V_i=-p(\mathcal A_\kappa)\Pi_i
 (U_s+\flux_\perp E_\kappa F_y(0)).
\]
Write $p(\mathcal A_\kappa)\Pi_i=(2\pi\mathrm i)^{-1}
\int_{\Gamma_i}p(z)(z-\mathcal A_\kappa)^{-1}\,dz$ and use
\eqref{eq-resolvent-trace} for $U_y,U_s$ and \eqref{eq:initial-resolvent}.
The mixed derivatives of $U$ cancel, and
\begin{equation}\label{source-contour}
 R_i=\frac1{2\pi\mathrm i}\int_{\Gamma_i}p(z)(z-\DF)^{-1}\flux_\perp
 \big[\partial_s(T_{\kappa,z}U_y)-\partial_y(T_{\kappa,z}U_s)
                  -\partial_y W_z\big]\,dz .
\end{equation}
Continuity follows from Lemma~\ref{lem:commutator} and \eqref{bound-layer}.
At $s=0$ the first two terms in brackets sum to
$\kappa\DM(z-\DF)^{-1}U_y(0)$, annihilated by $\flux_\perp$, and
$\partial_yW_z=F_{yy}(0)$. Since
$\M(\xi_1M_U)=\flux(U)$, we have $\flux_\perp F_{yy}(0)=
\partial_y^2[\flux(U(0))-\DF U(0)]$, which gives $R_i(0)$. The trace
of $V_i$ follows from \eqref{eq-resolvent-trace} in the same way.

\emph{Bound for $R_i$.} Apply \eqref{new:rank} with
$\mathcal C=\mathcal C_\M$ to $F_s,F_y$ in \eqref{eq_commutator}.
Its proof uses only \eqref{small-coefficient} and the local moment
estimate. By \eqref{local_derivative_bound} and \eqref{est:initial-sum},
$B_\Omega(F_s)+B_\Omega(F_y)+D_\Omega(F_s)+D_\Omega(F_y)\le C_\kappa$.
Thus
\begin{equation}\label{est-test-moments}
\begin{aligned}
 &\|w_\Omega^2[Q(F_s,T_{\kappa,z}U_y)-Q(F_y,T_{\kappa,z}U_s)]
          \|_{L^2_sH^1_y\mathcal V'}\\
 &\qquad\le C_\kappa\big(I_\Omega(F_s,F_y)+D_\Omega(F_s)+D_\Omega(F_y)\big).
\end{aligned}
\end{equation}
Use \eqref{est_damped} and \eqref{est_absorb} with $w_\Omega^2$.
The commutator trace costs at most $C_\kappa D_\Omega(F_y)$.
In \eqref{source-contour} the remaining term is bounded by
\eqref{bound-layer}. Sum over $\Omega$ using \eqref{est:initial-sum}
and $|p|\le1$ on the circle. This proves the bound for $R_i$.

\emph{The damped moments.} Taking moments in \eqref{eqtn-damping} for
$T_\kappa V_i$, and using $\M(\xi_1g)=\DF\M g+\flux_\perp g$, we obtain
\begin{equation}\label{eq-damped-moment}
 (\partial_s+\DF\partial_y+\kappa)(V_i-\M T_\kappa V_i)=R_i ,
\end{equation}
with initial value $V_i(0)$. Let $I$ start at $n$ and $I'$ at $m$.
Integration along the characteristics of $\DF$ gives
\begin{align*}
 &\sum_j\|V_i-\M T_\kappa V_i\|_{L^\infty(I;H^1(I_j))}\\
 &\quad\le C_\kappa e^{-\kappa n}\sum_j\|V_i(0)\|_{H^1(I_j)}
 +C_\kappa\sum_{m=0}^n e^{-\kappa(n-m)}
 \sum_j\|R_i\|_{L^\infty(I';H^1(I_j))}.
\end{align*}
Here we used that, for $r\in I'$ and $s\in I$ with $r\le s$, each interval
$I_j-\lambda_k(s-r)$ lies in $I_j-\lambda_k(n-m)$ enlarged by
$|\lambda_k|$ at both ends, and these enlarged intervals overlap
boundedly. Sum in $n$ and use \eqref{traces-family}, $|p(\lambda_i)|\le1$,
and \eqref{kg39:trace}.
\end{proof}

\subsection{Reduction to sample times}\label{exact:sec:equal-times}

Use the sample times, cells and norms of
Subsection~\ref{sec:equal-times}. The two velocity variables
carry the product weight $\mu^{-1}\otimes\mu^{-1}$ in squared norms.

\begin{proposition}\label{prop_equal_time}
Let $\gamma=c_0\kappa/64$. Under the
hypotheses of this appendix assume in addition
$\sup_\Omega\|F-\mu\|_{\mathcal B(\Omega)}\le c_0\sqrt\gamma$.
There is $\vartheta_*>0$, independent of $h$ and $S$, such that
\begin{equation}\label{est_sample_variation}
 \sup_{0\le s\le S}\|F_y(s)\|_{\ell^1L^2}
 \le C_{\kappa,h}\sup_{0\le nh<S}\|F_y(nh)\|_{\ell^1L^2},
\end{equation}
and
\begin{equation}\label{exact:est-sample-interaction}
\begin{aligned}
 &\sum_\Omega\big\|e^{\gamma|s-s'|}\big[(w_\Omega U_s)\otimes(w_\Omega U_y)
 -(w_\Omega U_y)\otimes(w_\Omega U_s)\big]\big\|_{L^1_{s,y,s',y'}}\\
 &\quad\le C_{\kappa,h}\sum_{0\le nh<S}\sum_{j,k} e^{-\vartheta_*|j-k|}
 \big\|(F_s\otimes F_y-F_y\otimes F_s)(nh)
 \big\|_{L^2(I_j\times I_k;\HH^{\otimes2})} .
\end{aligned}
\end{equation}
On the right of \eqref{exact:est-sample-interaction} both factors are
taken at $nh$. Up to a constant depending on $\bar U$, the left side of
\eqref{est_sample_variation} bounds $\TV_y(U(s))$ for every $s$.
In \eqref{exact:est-sample-interaction} one may replace
$e^{\gamma|s-s'|}$ by $e^{\alpha\gamma|s-s'|}$ for any $0\le\alpha<3$,
with constant $C_{\kappa,h}(3-\alpha)^{-2}$.
\end{proposition}

\begin{proof}
Take $\vartheta_*,\chi_j$ as in \eqref{est:restart}. For either
derivative $g$ and $r\le s$,
\begin{equation}\label{exact:est:restart}
 g(s)=E_0(s,r)g(r),\qquad
 \|\chi_j g(s)\|_{L^2_y\HH}\le Ce^{\gamma(s-r)}\|\chi_j g(r)\|_{L^2_y\HH}.
\end{equation}
Taking $r=nh<S$ with $r\le s\le r+h$, summing over $j$ and using
$\sum_j\sup_{I_k}\chi_j\le C_\kappa$ proves \eqref{est_sample_variation},
including $s=S$. By continuity $\partial_yU(s)=\M F_y(s)$ at every $s$.

For $s\le s'$ take the same $r$ and write
$A(s,s')=F_s(s)\otimes F_y(s')-F_y(s)\otimes F_s(s')$. Then
\begin{equation}\label{eq:propagate-pair}
 A(s,s')=(E_0(s,r)\otimes E_0(s',r))A(r,r).
\end{equation}
Apply Lemma~\ref{kg153:homogeneous} with $A=A(r,r)$; the
coefficient bound and the unweighted $L^2$ traces follow from
the hypotheses of this appendix. Here $s+s'-2r\le 2h+s'-s$.
For $d=s'-s$ the time weights satisfy
\[
 \sum_{m\in\mathbb Z} e^{-4\gamma(|s-m|+|s'-m|)}
 \le C_\kappa(1+d)e^{-4\gamma d}.
\]
Hence
\begin{equation}\label{est-pair-lag}
\begin{aligned}
 &\sum_\Omega e^{\alpha\gamma d}
 \|(w_\Omega(s)\otimes w_\Omega(s'))(\M\otimes\M) A(s,s')\|_{L^1_{y,y'}}\\
 &\qquad\le C_{\kappa,h}(1+d)e^{-(3-\alpha)\gamma d}W_n(F_s,F_y).
\end{aligned}
\end{equation}
Integrate in $d\ge0$ and $s\in J_n$, sum over $nh<S$, and exchange
the two copies. The integral in $d$ is
$((3-\alpha)\gamma)^{-1}+((3-\alpha)\gamma)^{-2}$.
\end{proof}

\begin{proposition}\label{prop-coeff-recovery}
Assume the data of Theorem~\ref{thm.main} and the hypotheses of
Section~\ref{sec-commutator} except \eqref{small-coefficient}. For each
positive integer $h$ there is $\delta_{\kappa,h}>0$ such that, if
\[
 D_0(U_0)+\sup_{0\le nh<S}\|F_y(nh)\|_{\ell^1L^2}\le\delta_{\kappa,h},
\]
then the smallness assumption of Proposition~\ref{prop_equal_time}
holds on $[0,S]$, and
\begin{equation}\label{est_coeff_sample}
 \sup_\Omega\|F-\mu\|_{\mathcal B(\Omega)}
 \le C_{\kappa,h}\Big(D_0(U_0)+\sup_{0\le nh<S}
       \|F_y(nh)\|_{\ell^1L^2}\Big).
\end{equation}
\end{proposition}

\begin{proof}
First let $[0,t]$ be an interval on which the smallness assumption of
Proposition~\ref{prop_equal_time} holds. By \eqref{est_sample_variation}
and \eqref{bound_variation}, the right side of \eqref{est_coeff_sample}
bounds $\sup_I\sum_j(\|F_y\|_{\mathcal B(I\times I_j)}+\|F_s\|_{\mathcal B(I\times I_j)})$,
and hence $\|F-\mu\|_{L^\infty_{s,y}\HH}$ by
\eqref{eq-increment}--\eqref{bound-amplitude-collision}. For the
velocity weight, $F_s+\xi_1F_y=Q(F,F)$ and \eqref{eq:linearization} give
\[
 \nu(F-\mu)=K_\mu(F-\mu)+Q(F-\mu,F-\mu)-F_s-\xi_1 F_y .
\]
By \eqref{eq_null} and \eqref{est_formQ},
\begin{equation}\label{est-frequency-recovery}
 \|F-\mu\|_{\mathcal V}
 \le C\big(\|F-\mu\|_\HH
 +\|F_s\|_{\mathcal V'}+\|F_y\|_{\mathcal V}\big),
\end{equation}
where the quadratic term is absorbed since $\|F-\mu\|_\HH$ is
small. Taking $L^2$ on each cell and using \eqref{bound_variation} for
the $y$ derivative gives \eqref{est_coeff_sample} on $[0,t]$.

For $0\le r<t\le S$,
\[
 \|F(t)-F(r)\|_{H^1_y\mathcal V}
 \le (t-r)^{1/2}\|F_s\|_{\mathcal B}.
\]
Together with \eqref{initial-profile} this gives continuity of the left
side of \eqref{est_coeff_sample} on $[0,t]$ as a function of $t$,
uniformly over the spatial cells. At each integer the new time interval
starts with the preceding trace and zero integral. The initial value is
$\sup_j\|F(0)-\mu\|_{H^1(I_j;\HH)}\le CD_0(U_0)$.
Choose $\delta_{\kappa,h}$ so that this value
and the right side of \eqref{est_coeff_sample} are below
$c_0\sqrt\gamma/2$. If the left side reached $c_0\sqrt\gamma$ at a first
time $t$, Proposition~\ref{prop_equal_time} would apply on $[0,t]$, with
samples $nh<t$ only, and \eqref{est_coeff_sample} would contradict this.
\end{proof}

For the rest of the appendix use $g=F_y$ in
\eqref{eqn-family-lifts} and suppress its superscript.
Take $t_n=nh$, $N=\lfloor S/h\rfloor$ and
$J_n=[t_n,\min\{t_{n+1},S\}]$, using the trace if $t_N=S$.
By \eqref{exact-split} and \eqref{eq:retardedflux},
\begin{equation}\label{exact:eq-recover-columns}
 F_y=\sum_i g_i[1]+E_\kappa F_y(0),\qquad
 -F_s=\sum_i g_i[z]-E_\kappa F_s(0)+T_\kappa\flux_\perp E_\kappa F_y(0).
\end{equation}
Since $|I|\le1$ in \eqref{norm-cells}, \eqref{est_family_source} gives,
for $\max_{\Gamma_i}|p|\le1$,
\begin{equation}\label{exact:bound-input}
 \int_0^S\|Z_i[p](s)\|_{\ell^1 L^2}\,ds
 \le C_\kappa\TV_x(U_0)+C_\kappa\sum_\Omega
 \|(w_\Omega U_s)\otimes(w_\Omega U_y)
 -(w_\Omega U_y)\otimes(w_\Omega U_s)\|_{L^1_{s,y,s',y'}} .
\end{equation}

\subsection{The initial terms}
The remainders in \eqref{exact:eq-recover-columns} satisfy
\begin{align}
 &\sum_{n=0}^N\Big(
 \Big\|F_y-\sum_i g_i[1]\Big\|_{\ell^1 L^\infty(J_n;L^2)}
 +\Big\|F_s+\sum_i g_i[z]\Big\|_{\ell^1 L^\infty(J_n;L^2)}
 \Big)\notag\\
 &\hspace{35mm}\le C_{\kappa,h}\TV_x(U_0).
 \label{exact:est:sample-layers}
\end{align}
Indeed, \eqref{est-local-lift} and \eqref{est:initial-sum} give
\[
 \sum_\Omega\|w_\Omega T_\kappa\flux_\perp E_\kappa F_y(0)\|_{\mathcal B}
 \le C_\kappa\sum_\Omega\|w_\Omega E_\kappa F_y(0)\|_{\mathcal B}
 \le C_\kappa\TV_x(U_0).
\]
The same initial estimate applies to $F_s(0)$. Restrict each
weighted norm to its own cell. The supremum on $J_n$ is bounded
by the sum of the suprema on its unit strips. At $t_N=S$ use
the preceding strip once more. This proves
\eqref{exact:est:sample-layers} even with a constant independent of $h$.

\subsection{Closing the estimate for an exact solution}
Assume \eqref{coef18} and take $g=a=F_y$, $d=-F_s$. Hereafter $q=1/2$ in the array estimates.
Write $\mathcal I(S)$ for the sum of the
tensor norms on the right of \eqref{est_family_source}, without
the constant. Thus $\mathcal I(S)=\mathcal I(a,d)$ since
$\M d=-U_s$. The sample convention is that of
Subsection~\ref{sec:equal-times}. For the single and pair arrays
in \eqref{eq-single-array} and \eqref{eq:pair-array}, we have

\[
 \mathcal Z_a\le C_\kappa(\TV_x(U_0)+\mathcal I(S)),\qquad
 B_a\le C_{\kappa,h}\sup_{0\le kh<S}|F_y(kh)|_0 .
\]
The first bound follows by integration over unit strips in
\eqref{est_family_source} and the second from \eqref{est_sample_variation}.
For finiteness use \eqref{exact:est:restart} from zero and
\eqref{kg39:trace}. The exponential growth on a fixed strip
enters no uniform estimate. This supplies precisely
the single and pair costs in \eqref{new:budget}.

\subsection{The two kinetic derivatives}
We return to Proposition~\ref{prop-direction}. There $u_0=0$, since
$G_0(0)=0$.

\begin{corollary}\label{cor-kinetic-diss}
Under the exact-solution hypotheses above and those of Proposition~\ref{prop-direction} with
$\iota\le\iota_0$ from Theorem~\ref{thm:directional},
\begin{equation}\label{est:kinetic-one}
 \sup_{0\le s\le S}\Big(
 \|F_y(s)\|_{\ell^1L^2}+
 \|F_s(s)\|_{\ell^1L^2}\Big)
 \le C_{\kappa,h}\big(\TV_x(U_0)+\mathcal I(S)\big),
\end{equation}
and for every pair of families
\begin{equation}\label{est:sampled-mass}
 \max_{0\le n\le N}\|u_n\|_1+\mathcal D_N
 \le C_{\kappa,h}\big(\TV_x(U_0)+\mathcal I(S)\big)^2 .
\end{equation}
\end{corollary}

\begin{proof}
Fix $\vartheta$ as in \eqref{eq:weight-retention}. Choose
$\iota\le\iota_0$ before $h$ and the coefficient bound in
Proposition~\ref{prop-direction}. The regularity hypotheses of
Theorem~\ref{thm:directional} hold. By \eqref{est-projected-partner}
and the product structure of \eqref{eq:pair-array}, the moments and
currents are integrable in space on each step, and the half heat step
in \eqref{eq:smoothed-moments} makes all their derivatives
integrable. Hence \eqref{est-direction-diss} and
\eqref{est:total-direction} give
\[
 \max_{0\le n\le N}\|u_n\|_1+\mathcal D_N
 \le C_{\kappa,h}\big(\TV_x(U_0)+\mathcal I(S)\big)
 \times\begin{cases}
  1,&m=1,\\
  \sup_{0\le kh<S}\|F_y(kh)\|_{\ell^1L^2},&m=2 .
 \end{cases}
\]

Let $m=1$. Summing \eqref{def-past-direction} over $j$ gives
$\sum_jP_{nj}(e_\beta)\le2\big(\sum_je^{-2|j|}\big)
\max_{k\le n}\|u_k\|_1$. Hence \eqref{est-sample-direction} for the
two coordinate vectors and \eqref{est:total-direction}, which includes
$n=N$, give
\[
 \max_{n\le N}\sum_j\|G_n(0)\|_{L^2(I_j)}
 \le C\max_{n\le N}\|u_n\|_1+C\sum_{n\le N,\,j}Z_{nj}
 \le C_{\kappa,h}\big(\TV_x(U_0)+\mathcal I(S)\big).
\]
At time $t_n$ the image of $I_j$ in $y$ has length $\sqrt h$ and meets
at most $\sqrt h+2$ unit intervals. Splitting at the endpoints and
using Cauchy--Schwarz,
\[
 \sum_{\beta=0}^1
 \|g_i[p_{i,\beta}](t_n)\|_{\ell^1L^2}
 \le C(\sqrt h+2)^{1/2}h^{-1/4}\sum_j\|G_n(0)\|_{L^2(I_j)} .
\]
Since $g_i[z]=\lambda_ig_i[1]+h^{-1/2}g_i[p_{i,1}]$,
\eqref{exact:est:sample-layers} recovers $F_y$ and $F_s$ at the sample
times. For $nh\le s\le\min\{(n+1)h,S\}$ with $nh<S$, apply
\eqref{exact:est:restart} to each derivative and sum over the cells as in
\eqref{est_sample_variation}. This covers the last incomplete interval
and proves \eqref{est:kinetic-one}. Substituting
\eqref{est:kinetic-one} into the case $m=2$ gives
\eqref{est:sampled-mass}.
\end{proof}

\subsection{The kinetic interaction}
We now sum the unsmoothed tensor on the right of
\eqref{exact:est-sample-interaction}. The two copies of velocity space carry
the weights of Section~\ref{exact:sec:equal-times}.

\begin{proposition}\label{prop:kinetic-occupation}
Under the exact-solution hypotheses above and those of Proposition~\ref{prop-direction}, take
$\iota$ sufficiently small, then $h$ sufficiently large,
and finally the coefficient bound sufficiently small. With
$\vartheta_*$ from Proposition~\ref{prop_equal_time},
\begin{align}
 &\sum_{n=0}^N\sum_{p,r\in\mathbb Z}e^{-\vartheta_*|p-r|}
 \big\|(F_s\otimes F_y-F_y\otimes F_s)(nh)\big\|_{L^2(I_p\times I_r;\HH^{\otimes2})}
 \notag\\
 &\hspace{30mm}\le C_{\kappa,h}\big(\TV_x(U_0)+\mathcal I(S)\big)^2 .
 \label{est_kinetic_occupation}
\end{align}
In particular,
\begin{equation}\label{ineq:interaction-quadratic}
 \mathcal I(S)\le C_{\kappa,h}\big(\TV_x(U_0)+\mathcal I(S)\big)^2 .
\end{equation}
The constants and smallness thresholds are independent of $S$.
\end{proposition}

\begin{proof}
\emph{Ordered pairs.} Fix an ordered pair $(i_1,i_2)$ and use
\eqref{eq:pair-array} and \eqref{def-sample-vector}. Take $R=1$ in
Theorem~\ref{thm-occupation} and $d=1$ in part (ii). After fixing
$\iota$ for this theorem and for Corollary~\ref{cor-kinetic-diss},
increase $h$ so that
\[
 h^{-1/2}\le\vartheta_*,\qquad
 \sqrt h\,|\lambda_i-\lambda_{i'}|\ge1\quad(i\ne i').
\]
This is possible since $\vartheta_*$ does not depend on $h$. By
\eqref{est:total-direction}, \eqref{est:kinetic-one} and $u_0=0$,
\[
 \|u_0\|_1+\sum_{n=0}^N\sum_jZ_{nj}
 \le C_{\kappa,h}\big(\TV_x(U_0)+\mathcal I(S)\big)^2 .
\]
If $i_1=i_2$, the antisymmetry required in part (i) is
\eqref{eq:diagonal-zero}. Otherwise apply part (ii) with
$x_n=n\sqrt h(\lambda_{i_1}-\lambda_{i_2})$ and $r=0$. In both cases
\eqref{est-sample-direction} and $P_{nj}(e_{00})\le CP^+_{nj}$ give
\begin{equation}\label{exact:est:sampled-pair}
 \sum_{n=0}^N\sum_{j\in\mathbb Z^2}
 e^{-|j_1-j_2+n\sqrt h(\lambda_{i_1}-\lambda_{i_2})|}
 \|G_n^{00}(0)\|_{L^2(I_j)}
 \le C_{\kappa,h}\big(\TV_x(U_0)+\mathcal I(S)\big)^2 .
\end{equation}
Here and below the $L^2$ norm of a kinetic array includes both velocity
integrals with the weight $\mu^{-1}\otimes\mu^{-1}$.

\emph{Change of variables.} Let $\widetilde I_{nj}$ be the image of
$I_j$ in $(y_1,y_2)$ at time $nh$ under \eqref{eq-scaled-frame}. If
$\widetilde I_{nj}$ meets $I_p\times I_r$, then
\[
 \Big|\frac{p-r}{\sqrt h}
 -\big(j_1-j_2+n\sqrt h(\lambda_{i_1}-\lambda_{i_2})\big)\Big|
 \le1+h^{-1/2},
\]
and hence, since $\vartheta_*\ge h^{-1/2}$,
$e^{-\vartheta_*|p-r|}\le e^2e^{-|j_1-j_2+n\sqrt h(\lambda_{i_1}-\lambda_{i_2})|}$.
For fixed $j$ at most $(\sqrt h+2)^2$ squares $I_p\times I_r$ meet
$\widetilde I_{nj}$. Split each square along the boundaries of
these images. By Cauchy--Schwarz and \eqref{def-sample-vector},
\[
 \sum_{p,r}\|G^{00}(nh)\|_{L^2(\widetilde I_{nj}\cap(I_p\times I_r))}
 \le(\sqrt h+2)\|G^{00}(nh)\|_{L^2(\widetilde I_{nj})}
 =(\sqrt h+2)h^{-1/2}\|G_n^{00}(0)\|_{L^2(I_j)},
\]
since the Jacobian is $h$ and $G_n^{00}(0)=hG^{00}(nh)$. Thus
\eqref{exact:est:sampled-pair} bounds the contribution of $G^{00}$ to the left
side of \eqref{est_kinetic_occupation}.

\emph{Initial terms.} Summed over the nine ordered pairs, the components
$00$ of \eqref{eq:pair-array} give
\[
 \Big(-\sum_ig_i[z]\Big)\otimes\Big(\sum_ig_i[1]\Big)
 -\Big(\sum_ig_i[1]\Big)\otimes\Big(-\sum_ig_i[z]\Big).
\]
To pass to $F_s\otimes F_y-F_y\otimes F_s$ by \eqref{exact:eq-recover-columns},
write $g\otimes f-\widehat g\otimes\widehat f
=(g-\widehat g)\otimes f+\widehat g\otimes(f-\widehat f)$. For these products
we drop the exponential weight and use
\[
 \sum_{p,r}\|g\otimes f\|_{L^2(I_p\times I_r;\HH^{\otimes2})}
 =\|g\|_{\ell^1L^2}\|f\|_{\ell^1L^2}.
\]
By \eqref{exact:est:sample-layers} the differences, summed over the samples,
are at most $C_{\kappa,h}\TV_x(U_0)$. By this estimate, the
triangle inequality and \eqref{est:kinetic-one}, the
sampled norms of $F_y$, $F_s$, $\sum_ig_i[1]$ and $\sum_ig_i[z]$ are
at most $C_{\kappa,h}(\TV_x(U_0)+\mathcal I(S))$. Hence these terms
contribute at most
$C_{\kappa,h}\TV_x(U_0)(\TV_x(U_0)+\mathcal I(S))$. This proves
\eqref{est_kinetic_occupation}, including the first sample and the
last trace. Finally, $e^{\gamma|s-s'|}\ge1$ in
\eqref{exact:est-sample-interaction} and \eqref{def-history-interaction} give
\eqref{ineq:interaction-quadratic}.
\end{proof}

\begin{corollary}\label{cor-small-branch}
Under the hypotheses of Proposition~\ref{prop:kinetic-occupation},
if $\TV_x(U_0)$ is sufficiently small, then
\begin{align}
 \mathcal I(S)&\le C_{\kappa,h}\TV_x(U_0)^2,\notag\\
 \sup_{0\le s\le S}\Big(
 \|F_y(s)\|_{\ell^1L^2}
 +\|F_s(s)\|_{\ell^1L^2}\Big)
 &\le C_{\kappa,h}\TV_x(U_0).
 \label{est-stopped-BV}
\end{align}
\end{corollary}

\begin{proof}
For $0<t\le S$ let $\mathcal I(t)$ be \eqref{def-history-interaction}
on $[0,t]$. Its set of time cells changes at integer times, so we use a
continuous substitute. Let $\widetilde{\mathcal I}(t)$ be defined by
the cells and weights of $[0,S]$, with the time integrals restricted
to $[0,t]^2$. It vanishes at $t=0$ and is continuous by dominated
convergence, which applies since, by Cauchy--Schwarz,
\[
 \widetilde{\mathcal I}(S)
 \le2\sum_\Omega\|w_\Omega\nabla U\|_{L^1_{s,y}}^2
 \le C_\kappa\|\nabla U\|_{L^2_{s,y}}^2<\infty ,
\]
since $\sup_\Omega\int w_\Omega$ and $\sup_{s,y}\sum_\Omega w_\Omega$
are finite. Here \eqref{eq-current-sign} gives
$|\nabla U|\le C\|F_y\|_\HH$, and
$\|F_y\|_{\mathcal B}<\infty$ by the hypotheses of
Section~\ref{sec-commutator}.

Uniformly in $S$,
\begin{equation}\label{est:continuous-interaction}
 \mathcal I(t)\le\widetilde{\mathcal I}(t)\le C_\kappa\mathcal I(t).
\end{equation}
The first inequality follows by inclusion of the index sets. For the second let $l=\lceil t\rceil-1$, so that the cells of
$[0,t]$ start at $0,\dots,l$. For $n>l$ and $0\le s\le t$,
\[
 \langle s-n\rangle-\langle s-l\rangle
 \ge n-l-1-2(s-l)_+\ge n-l-3 .
\]
By \eqref{w-local},
the product of the two weights of the cell starting at $n$ is at most
$e^{24\gamma-8\gamma(n-l)}$ times the product for the same spatial cell
starting at $l$. Sum over $n>l$.

The hypotheses on $[0,S]$ hold on each $[0,t]$ with the same constants.
By \eqref{ineq:interaction-quadratic} on $[0,t]$ and
\eqref{est:continuous-interaction},
\[
 \widetilde{\mathcal I}(t)
 \le C_{\kappa,h}\big(\TV_x(U_0)+\widetilde{\mathcal I}(t)\big)^2 .
\]
If $0<4C_{\kappa,h}\TV_x(U_0)<1$, there is no first time with
$\widetilde{\mathcal I}(t)=\TV_x(U_0)$, so
$\widetilde{\mathcal I}\le4C_{\kappa,h}\TV_x(U_0)^2$. If
$\TV_x(U_0)=0$, continuity excludes every value in
$(0,1/C_{\kappa,h})$, so $\widetilde{\mathcal I}=0$. Since
$\mathcal I(S)=\widetilde{\mathcal I}(S)$, \eqref{est:kinetic-one}
completes the proof.
\end{proof}

In particular, combining \eqref{est_kinetic_occupation} and
\eqref{exact:est-sample-interaction} with \eqref{est-stopped-BV}
gives, for $0\le\alpha<3$,
\begin{equation}\label{kg106:lag}
\begin{aligned}
 &\sum_\Omega\|e^{\alpha\gamma|s-s'|}
 [(w_\Omega U_s)\otimes(w_\Omega U_y)
 -(w_\Omega U_y)\otimes(w_\Omega U_s)]\|_{L^1_{s,y,s',y'}}\\
 &\hspace{30mm}\le \frac{C_{\kappa,h}}{(3-\alpha)^2}\TV_x(U_0)^2 .
\end{aligned}
\end{equation}

\section{Thermodynamic identities}\label{p:thermo}

\subsection{The equilibrium state and its entropy}
Take the specific gas constant to be one. Let $c=\xi-ue_1$
for a distribution $f$ with state $U=\M f$ and the prescribed
symmetries. The moments and \eqref{Maxwellian} give
\begin{align}
 \rho e&=E-\tfrac12\rho u^2=\tfrac12\int |c|^2 f\,d\xi,
 & e&=\tfrac32\theta,\qquad \pi=\rho\theta,\notag\\
 \mathfrak s_{\rm ph}
 &=-\rho^{-1}\int M_U\log M_U\,d\xi
 =\tfrac32\log\theta-\log\rho+C_{\rm gas}.
 \label{p:ideal}
\end{align}
Differentiation in state space, with $\tau=1/\rho$, gives
\begin{equation}\label{p:gibbs}
 \theta\,d\mathfrak s_{\rm ph}
 =\tfrac32\,d\theta-\theta\,d\rho/\rho
 =de+\pi\,d\tau,\qquad
 \mathfrak s_{\rm ph}=\tfrac32\log(\pi/\rho^{5/3})+C_{\rm gas}.
\end{equation}
For background on the kinetic and equilibrium descriptions
see Huang~\cite{p:Huang}.

On a smooth region, multiplication of the momentum equation
by $u$ and subtraction of $u^2/2$ times the mass equation give
\[
 \partial_t(\rho u^2/2)+\partial_x(\rho u^3/2)=-u\pi_x .
\]
Subtract this from total energy conservation. With
$D_t=\partial_t+u\partial_x$ we obtain
\begin{equation}\label{p:smoothlaw}
 \rho D_t e=-\pi u_x,\qquad \rho D_t\tau=u_x,\qquad
 \rho\theta D_t\mathfrak s_{\rm ph}=0 .
\end{equation}
Specific entropy may vary with the mass label: a smooth density translated at
constant speed and pressure solves \eqref{eqtn:Euler} with nonconstant temperature
and entropy. Across jumps we use the conservative energy law, since
\eqref{p:smoothlaw} would multiply the measure $u_x$ by a discontinuous pressure.

\subsection{Shock heating and irreversible entropy production}
In the shock frame let $v=u-\sigma$. Across a shock,
\eqref{c:rh}--\eqref{c:hug} give
\begin{align}
 \tfrac52\theta_{\rm out}+\tfrac12 v_{\rm out}^2
 &=\tfrac52\theta_{\rm in}+\tfrac12 v_{\rm in}^2,\notag\\
 \frac{\theta_{\rm out}}{\theta_{\rm in}}-1
 &=\frac{R(R+4)}{4R+1}-1
 =\frac{(R-1)(R+1)}{4R+1}>0 .
 \label{p:jumpT}
\end{align}
The stagnation enthalpy is conserved and the static temperature
rises. The rise is first order in $R-1$ and the entropy increase
is third order by \eqref{c:weak}. To separate compression from the
part of the heating measured by entropy, let
$\theta_{\rm rev}=\theta_{\rm in}
(\rho_{\rm out}/\rho_{\rm in})^{2/3}$ be the temperature obtained
by reversible adiabatic compression to the same density.
Equations \eqref{p:gibbs} and \eqref{c:weak} give
\begin{align}
 \frac{\theta_{\rm out}}{\theta_{\rm rev}}-1
 &=\exp\big(\tfrac23\mathfrak d(R)\big)-1
 =\tfrac4{75}(R-1)^3+O((R-1)^4).
 \label{p:excess}
\end{align}
There is no external heat source. Adiabatic evolution permits
positive production at a shock. Irreversible heating here
means the positive excess at the same final density. Energy
is conserved throughout, including in the relaxation
\eqref{i:frozen} at fixed mass, momentum and energy.

\subsection{Entropy carried by the gas}
For $f\ge0$ with physical state $U=\M f$ and finite third
absolute moment define
\begin{align}
 (S_{\rm k},J_{\rm k})(f)&=-\int(1,\xi_1)f\log f\,d\xi,\notag\\
 (H_{\rm k},K_{\rm k})(f)&=\int(1,\xi_1)h_{M_U}(f)\,d\xi .
 \label{p:currents}
\end{align}
Wherever these integrals are finite, with $0\log0=0$,
\begin{align}
 S_{\rm k}(f)&=\rho\mathfrak s_{\rm ph}-H_{\rm k}(f),\notag\\
 J_{\rm k}(f)&=m\mathfrak s_{\rm ph}
       +\frac{(\mathfrak q_{\rm h}(f))_1}{\theta}-K_{\rm k}(f).
 \label{p:split}
\end{align}
Indeed, $\int(1+\log M_U)(f-M_U)\,d\xi=0$ by
\eqref{eq_entropy_variables}. For the flux use $\xi_1=u+c_1$
and the same moment cancellation to find
\[
 \int \xi_1(1+\log M_U)(f-M_U)\,d\xi
 =-\frac1{2\theta}\int c_1|c|^2(f-M_U)\,d\xi
 =-\frac{(\mathfrak q_{\rm h}(f))_1}{\theta}.
\]
Thus the Maxwellian maximizes entropy at the given moments.
The excess of equilibrium entropy over kinetic entropy is
exactly $H_{\rm k}(f)$. In particular, $\mathcal H_0$ in
\eqref{i:trace} has this meaning.

\begin{proposition}\label{kg108:currenttest}
Let $G^\eps$ be the solution of Theorem~\ref{kg80:main} with Maxwellian
initial data of sufficiently small variation.
For $F_0=M_{U_0}$, write $(\rho^\eps,m^\eps,E^\eps)=\M G^\eps$,
$s^\eps=\mathfrak s_{\rm ph}(\M G^\eps)$ and
$\mathcal P^\eps=\eps^{-1}D_{\rm H}(G^\eps)$.
For $0\le a<b$ and $\chi\in C_c^1([a,b]\times\R)$,
\begin{align}
 &\left|\int_a^b\!\!\int\chi\mathcal P^\eps\,dx\,dt
  -\left[\int\chi\rho^\eps s^\eps\,dx\right]_a^b
  +\int_a^b\!\!\int(\rho^\eps\chi_t+m^\eps\chi_x)s^\eps\,dx\,dt\right|
 \notag\\
 &\quad\le C\min\{b,\eps\}\TV_x(U_0)
 \Big[\TV_x(U_0)\big(2\|\chi\|_\infty+(b-a)\|\chi_t\|_\infty\big)
      +(b-a)\|\chi_x\|_\infty\Big].
 \label{p:currenttest}
\end{align}
For \eqref{eq-preparation} apply these bounds to $\phi_\ell*U_0$
and use $\TV_x(M_{\phi_\ell*U_0};\mathcal W)\le C\TV_x(U_0)$.
\end{proposition}
\begin{proof}
For $G=G^\eps(t)$, Proposition~\ref{p:currentbound}
gives \eqref{p:smallH}, which bounds the sum of the two norms in
\eqref{p:currents}. Since $K_0=0$, \eqref{c:fields} and
\eqref{kg107:micro} give
$\|\mathfrak q_{\rm h}(G)\|_1\le C\min\{t,\eps\}\TV_x(U_0)$.
Lemma~\ref{i:H} applies by the time continuity used in
Theorem~\ref{i:main}. Conservation removes the affine terms,
giving $\partial_t S_{\rm k}+\partial_x J_{\rm k}=\mathcal P^\eps$.
Insert \eqref{p:split} and integrate by parts to obtain
\eqref{p:currenttest}.
\end{proof}

For the prepared solutions in \eqref{p:kinetic}, the entropy deficit
and the conductive flux vanish in the limit, while the production
has positive mass. The measure limit alone does not determine a
shock profile.

\subsection{Comparison with viscous heat conduction}
We record a calculation for smooth fields only. Write
$\Sigma$ for the longitudinal stress defect $\Sigma_{11}(f)$
in \eqref{c:fields} and $q_{\rm h}=(\mathfrak q_{\rm h}(f))_1$.
The momentum and energy fluxes are
$\rho u^2+\pi+\Sigma$ and $(E+\pi)u+u\Sigma+q_{\rm h}$.
The subtraction used in \eqref{p:smoothlaw} gives
$\rho D_t e=-(\pi+\Sigma)u_x-\partial_x q_{\rm h}$.
By the Gibbs relation,
\begin{equation}\label{p:macro}
 \partial_t(\rho\mathfrak s_{\rm ph})
 +\partial_x(m\mathfrak s_{\rm ph}+q_{\rm h}/\theta)
 =-\Sigma u_x/\theta-q_{\rm h}\theta_x/\theta^2 .
\end{equation}
For a smooth kinetic solution the right side equals
$\mathcal P^\eps+\partial_t H_{\rm k}+\partial_x K_{\rm k}$
by \eqref{p:split}. We infer no pointwise sign for this sum.
For the Navier--Stokes--Fourier laws
$\Sigma=-\eps\mu_{\rm eff}u_x$ and
$q_{\rm h}=-\eps\kappa_{\rm th}\theta_x$ the right
side equals
\begin{equation}\label{p:nsf}
 \eps\frac{\mu_{\rm eff}}{\theta}|u_x|^2+
 \eps\frac{\kappa_{\rm th}}{\theta^2}|\theta_x|^2\ge0
\end{equation}
when both coefficients are nonnegative. These constitutive
laws are not assumed in the Boltzmann argument.

For $U_t+\flux(U)_x=\eps(B(U)U_x)_x$, both translation derivatives
$Z=U_t,U_x$ satisfy
\[
 Z_t+\partial_x(D\flux(U)Z)
 =\eps\partial_x\big(B(U)Z_x+DB(U)[Z]\,U_x\big).
\]
The variable diffusion flux requires additional estimates.
In \eqref{new:columns} the streaming coefficient is constant,
and \eqref{def_diffusion}--\eqref{eqtn-modes} give positive
diffusivity in all three linearized families. No limit theorem
for the full Navier--Stokes--Fourier system is inferred.

\bibliographystyle{amsplain}

\providecommand{\bysame}{\leavevmode\hbox to3em{\hrulefill}\thinspace}
\providecommand{\MR}{\relax\ifhmode\unskip\space\fi MR }
\providecommand{\MRhref}[2]{%
  \href{http://www.ams.org/mathscinet-getitem?mr=#1}{#2}
}
\providecommand{\href}[2]{#2}

\end{document}